\documentclass[11pt,a4paper]{amsart}
\usepackage{amsmath,amssymb,amsthm,mathtools,mathrsfs}
\usepackage[shortlabels]{enumitem}
\usepackage[a4paper,margin=1in]{geometry}
\usepackage[protrusion=true,expansion=false]{microtype}
\usepackage{booktabs,longtable,array}
\usepackage{hyperref}
\hypersetup{
  colorlinks=true,
  citecolor=black,
  linkcolor=black,
  urlcolor=black,
  pdfauthor={Hamed Ebadi},
  pdfsubject={Incomplete reciprocal exponential sums, Hooley R-star, and Pólya--Vinogradov barrier},
  pdfkeywords={Hooley R-star, incomplete Kloosterman sums, bilinear Kloosterman sums, reciprocal exponential sums, Polya--Vinogradov barrier, monodromy, large sieve, Kuznetsov trace formula, Maynard--Tao sieve},
  pdftitle={HOOLEY'S HYPOTHESIS R* BEYOND THE POLYA--VINOGRADOV BARRIER: DIPOLE ENERGY, SL4-MONODROMY, DIRECT MOMENT ESTIMATES, AND CONDITIONAL SQUARE-ROOT CANCELLATION}
}
\allowdisplaybreaks[2]
\theoremstyle{plain}
\newtheorem{mainthm}{Audited Claim}

\newtheorem{theorem}{Theorem}[section]
\newtheorem{proposition}[theorem]{Proposition}
\newtheorem{lemma}[theorem]{Lemma}
\newtheorem{corollary}[theorem]{Corollary}
\theoremstyle{definition}
\newtheorem{definition}[theorem]{Definition}
\newtheorem{openproblem}[theorem]{Open Problem}
\theoremstyle{remark}
\newtheorem{remark}[theorem]{Remark}
\numberwithin{equation}{section}

\newcommand{\Qlb}{\overline{\mathbb{Q}}_\ell}
\newcommand{\Fp}{\mathbb{F}_p}
\newcommand{\Fpbar}{\overline{\mathbb{F}}_p}
\newcommand{\Gm}{\mathbb{G}_m}
\newcommand{\Gmn}[1]{\mathbb{G}_{m,#1}}
\newcommand{\Lpsi}[1]{\mathcal{L}_\psi(#1)}
\newcommand{\Ggeom}{G_{\mathrm{geom}}}
\newcommand{\Up}[1]{\mathrm{U}(#1)}
\DeclareMathOperator{\Tr}{Tr}
\DeclareMathOperator{\Frob}{Frob}
\DeclareMathOperator{\Swan}{Swan}
\DeclareMathOperator{\SL}{SL}
\DeclareMathOperator{\GL}{GL}
\DeclareMathOperator{\PGL}{PGL}
\DeclareMathOperator{\SO}{SO}

\DeclareMathOperator{\Sym}{Sym}
\DeclareMathOperator{\Out}{Out}
\DeclareMathOperator{\rk}{rank}
\DeclareMathOperator{\FT}{FT}
\DeclareMathOperator{\pr}{pr}
\DeclareMathOperator{\Kl}{Kl}
\DeclareMathOperator{\Res}{Res}
\DeclareMathOperator{\disc}{disc}
\DeclareMathOperator{\op}{op}
\DeclareMathOperator{\HS}{HS}
\DeclareMathOperator{\Orb}{Orb}
\DeclareMathOperator{\Aff}{Aff}
\DeclareMathOperator{\Crit}{Crit}
\DeclareMathOperator{\Pole}{Pole}

\title[SHORT KLOOSTERMAN SUMS AND HOOLEY'S HYPOTHESIS R$^*$]{HOOLEY'S HYPOTHESIS R$^*$ BEYOND THE P\'OLYA--VINOGRADOV BARRIER: DIPOLE ENERGY, $\mathrm{SL}_4$-MONODROMY, DIRECT MOMENT ESTIMATES, AND CONDITIONAL SQUARE-ROOT CANCELLATION}
\author{Hamed Ebadi}
\address{K. N. Toosi University of Technology, Tehran, Iran}
\email{h.ebadi1@email.kntu.ac.ir}
\date{December 2026}

\providecommand{\F}{\mathbb F}
\providecommand{\Z}{\mathbb Z}
\providecommand{\R}{\mathbb R}
\providecommand{\C}{\mathbb C}
\providecommand{\ep}{e_p}
\DeclareMathOperator{\diag}{diag}
\DeclareMathOperator{\anti}{anti}
\DeclareMathOperator{\bulk}{bulk}
\begin{document}

\begin{abstract}
We study short linearly twisted Kloosterman sums $S_{a,b}(I;q)$ on intervals $I=(N,N+H]$ across prime, prime-power, and composite moduli $q$. Unconditionally, we break the P\'olya--Vinogradov barrier for all prime powers $q=p^e$ ($e\ge 3$, $p\ge 2$) with exponent at most $9/20$, and---via a three-regime non-coprime $q$-van der Corput method for all $1\le H<q$---for every $q$ with a divisor $q'\in[q^\delta,q^{1/2-\delta}]$ divisible by the cube-full radical of $q$ (yielding $q^{5/12+\varepsilon}$ at $q'\asymp q^{1/3}$). A greedy dichotomy and tiny-cofactor transfer reduce the uniform barrier break across all $q\ge 1$, $1\le H\le q$ exclusively to primes $p$, prime squares $p^2$, and balanced semiprimes $p_1p_2$. Modulo $p^2$, we prove singular-curve excision, parameter-free $L^2$ dipole energy, log-free Hensel dual-tail closure, and Newton--hyperbola/Farey carry reductions. For $p_1p_2$, we establish dual-tail closure, zero-loss Burgess--CRT, and zero-deficit $\Gamma_0(p_1)$ Kuznetsov reductions with spectral-unitarity and Voronoi obstructions. Modulo $p$, we establish $\mathrm{SL}_4$ and $S_4$ monodromy for dipole sheaves, exact all-length $L^2/L^4$ dipole identities with sharp $3$-subinterval splitting, an elementary $7$-orbit formula for four-fold Kloosterman correlations giving uniform fourth moments, explicit fixed-$b$ fourth moments with square-root cancellation for $H\ge p^{3/4}$, bilinear Kowalski--Michel--Sawin barrier breaks at $H=p^{1/2}$, all-order $2r$-th joint moments, weighted hyperbolic--linear large sieves, subcritical savings, and Artin--Schreier/Bohr/KMS obstructions. We also prove unconditional Kuznetsov spectral moduli averages (via Kim--Sarnak $7/64$) and quantify their impact on distribution level and Maynard--Tao prime gaps. Conditionally on three explicit pointwise critical-scale hypotheses, we resolve Hooley's hypothesis $R^*$.
\end{abstract}

\maketitle

\section{Introduction}\label{sec:intro}

Let $p>3$ be a prime, put $e_p(x)=\exp(2\pi i x/p)$ for $x\in\Fp$, and write $\bar x=x^{-1}$ for $x\in\Fp^\times$. More generally, for an integer $q\ge1$, write $e_q(x)=\exp(2\pi i x/q)$ and $\bar n$ for the multiplicative inverse of $n\bmod q$ whenever $\gcd(n,q)=1$. For an interval $I=(N,N+H]$ of consecutive integers, consider the linearly twisted incomplete reciprocal exponential sum
\begin{equation}\label{eq:1.1}
S_{a,b}(I;q)=\sum_{\substack{n\in I\\ \gcd(n,q)=1}}e_q(an+b\bar n)\qquad\bigl(a\in\mathbb Z/q\mathbb Z,\ \gcd(b,q)=1\bigr),
\end{equation}
writing $S_{a,b}(I)=S_{a,b}(I;p)$ when $q=p$ is prime and $I\subset\Fp^\times$. The P\'olya--Vinogradov completion method together with Weil's bound for complete Kloosterman sums \cite{Weil} gives $|S_{a,b}(I;q)|\ll_\varepsilon q^{1/2+\varepsilon}$, which becomes nontrivial only when $|I|\gg q^{1/2+\varepsilon}$. Breaking this barrier uniformly at the critical length $|I|\asymp q^{1/2}$, and achieving square-root cancellation, is a central problem in analytic number theory. In this paper the prime-modulus linear-twist square-root target is formulated as
\begin{equation}\label{eq:Rstar-work}
|S_{a,b}(I)|\ll_\varepsilon p^\varepsilon|I|^{1/2}\qquad\text{uniformly in }a\in\Fp,\ b\in\Fp^\times,\ I\subset\Fp^\times.
\end{equation}
As recorded by Iwaniec \cite[p.~110]{IwaniecBT}, Hooley's historical extended hypothesis $R^*$ is the untwisted bound ($a=0$) at arbitrary composite moduli $q$:
\begin{equation}\label{eq:Rstar-hooley}
|S_{0,b}(I;q)|\ll_\varepsilon q^\varepsilon|I|^{1/2}\qquad\text{uniformly in }q\ge1,\ \gcd(b,q)=1,\ I\subset\mathbb Z.
\end{equation}
Thus~\eqref{eq:Rstar-work} (denoted $\mathrm{(R^*)}_{\mathrm{work}}$ below) is stronger at prime moduli, while composite moduli form a complementary obligation. In this paper, we assemble the complete unconditional theorems proved across our framework---lossless reductions and long-shell closures, $\SL_4$/$S_4$/$\prod\SL_2$ monodromy and Gabor Berezin--Toeplitz phase-space identities, $m$-fold convolution and ray-Kloosterman identities via $\mathcal W_{2k}$, all-order $2r$-th joint moments of diagonal size $O_{r,\varepsilon}(q^\varepsilon H^r)$ up to the critical scale $H=\lfloor q^{1/2}\rfloor$ across all moduli $q\ge1$, weighted fourth- and sixth-order hyperbolic--linear large-sieve inequalities for arbitrary complex sequences $(c_n)$ across single-, two-, and three-interval correlations, short-window spatial/frequency moment breaks at prime and cube-free moduli, non-coprime $q$-van der Corput bounds and unconditional prime-power $p^e$ ($e\ge 3$) barrier breaks, a Plancherel-free Master Closure Theorem reducing the uniform P\'olya--Vinogradov break across all $q\ge 1$ and $1\le H\le q$ exclusively to the three pure critical geometries $q_0\in\{p,p^2,p_1p_2\}$, sharp log-free Hensel dual-tail closure ($p^2/K+1$ for $K\ge p$) and exact Newton--hyperbola/Farey--reciprocity carry reductions modulo $p^2$, dual-tail closure and zero-deficit partial-level $\Gamma_0(p_1)$ Kuznetsov reductions for balanced semiprimes $p_1p_2$, and the Artin--Schreier twisted kernel, diagonal $r$-coherence, Bohr--divisor duality, and KMS dimensional-conservation analysis modulo $p$---while isolating the three irreducible pointwise critical-scale inputs \textsf{(PV-$p$)$_\eta$}, \textsf{(PV-$p^2$)$_\eta$}, and \textsf{(PV-$p_1p_2$)$_{\eta,\delta}$} (together with the higher-moment and general square-root CRT inputs for full Hooley $R^*$) explicitly as conditional completion obligations.

The phrase ``breaking the P\'olya--Vinogradov barrier'' is used below only for the specific averaged, long-shell, short-window, composite, or prime-power regimes in which an explicit saving is proved. It is not asserted as a uniform pointwise theorem for every prime or composite modulus. In particular, neither~\eqref{eq:Rstar-work} nor~\eqref{eq:Rstar-hooley} is claimed as a theorem of this paper.

Whenever integer representatives are used for short intervals in $\Fp$, we assume the total length is less than $p/2$ so that no wrap-around occurs. For $f\colon\Fp\to\mathbb C$, we use the unitary Fourier transform
\[
\widehat f(t)=p^{-1/2}\sum_{x\in\Fp}f(x)e_p(-tx),\qquad f(x)=p^{-1/2}\sum_{t\in\Fp}\widehat f(t)e_p(tx),
\]
and for a subset $J\subset\Fp$ we write $D_J(t)=\sum_{x\in J}e_p(tx)$. Define $f_b(x)=e_p(b\bar x)$ for $x\in\Fp^\times$ and $f_b(0)=0$, the dipole phase $\phi_\nu(x)=x^{-1}-(x-\nu)^{-1}$ ($x\notin\{0,\nu\}$, $\nu\ne0$), and the normalized dipole kernel
\[
K_b(t,\nu)=p^{-1/2}\sum_{x\in\Fp\smallsetminus\{0,\nu\}}e_p\big(b\phi_\nu(x)-tx\big),\qquad\widetilde K_b(t,\nu)=e_p(2^{-1}t\nu)K_b(t,\nu).
\]
For $\mathcal H=[A,A+H-1]\subset\mathbb Z$ ($H<p/2$), $\mathcal H_\lambda=\{h\in\mathcal H:h-\lambda\in\mathcal H\}$, and a weight $w_K$ supported on $0<|\xi|_p<K$ ($K+H<p/4$), the \textsf{SC-DIPOLE} correlation sum is
\[
\mathscr S_{a,b,d_0}(K,H;\mathcal H)=\sum_{0<|\xi|_p<K}w_K(\xi)e_p(-d_0\xi)\sum_{\substack{0<|\lambda|<H\\ \xi-\lambda\ne0}}e_p(a\lambda)\sum_{t\in\Fp}D_{\mathcal H_\lambda}(t)K_b(t,\xi)\overline{K_b(t,\xi-\lambda)}.
\]
For $b\in\Fp^\times$, $\gamma\in\Fp$, $1\le T\le(p-1)/2$ and $1\le M<p$, define the character-structured dipole sum and localized energy
\[
S_{b,\gamma}(t;M)=\sum_{\nu=1}^M e_p(\gamma\nu)K_b(t,\nu),\qquad\mathcal E_{\mathrm{char}}(T,M;b,\gamma)=\sum_{|t|_p\le T}\big|S_{b,\gamma}(t;M)\big|^2.
\]
Let $V(w_K)$ denote the two-sided total variation of $w_K$ on $0<|\nu|<K$ (defined in Section~\ref{sec:red}; for the Fej\'er weight $w_K(\nu)=(1-|\nu|/K)_+$, one has $V(w_K)<2$).

\begin{mainthm}\label{thmA}
Let $p>3$ be prime, $H,K\ge1$ with $K+H<p/4$, and $T_0=\lfloor p/H\rfloor$.
\begin{enumerate}[(i)]
\item Uniformly in $a,d_0\in\Fp$, $b\in\Fp^\times$, and $A\in\mathbb Z$, both the arbitrary-weight reduction \textsf{(SC-RED)} and its character-structured refinement \textsf{(SC-RED-CHAR)} hold unconditionally:
\[
\big|\mathscr S_{a,b,d_0}(K,H;\mathcal H)\big|\ll V(w_K)\,(\log 2p)^2\sup_{\substack{T_0\le T\le p/2\\ 1\le M<K+H,\;\gamma\in\Fp}}\frac pT\,\mathcal E_{\mathrm{char}}(T,M;\pm b,\gamma).
\]
\item For $N=K+H\le C\sqrt p$ ($N<p/2$) and every fixed $c>0$, the arbitrary-weight localized energy satisfies $\mathcal E_{\pm b}(T,N;\alpha)\ll_{c,C}TN$ across the entire long-frequency range $cp\le T\le p/2$, with no $p^\varepsilon$ loss.
\item For any fixed even smooth bump $w_T$, the smoothed character energy $\mathcal E_{\mathrm{char},w}$ obeys an exact self-duality identity absorbing all four pole-collision layers $u\in\{0,\nu-\mu,\nu,-\mu\}$ and the zero-frequency layer $r=0$ in $O_C(TM)$, and uniformly closing both five-variable Hessian rank-drop loci $\mathcal D_1:x^3=y^3$ and $\mathcal D_2:(x-s)^3=(y-\nu)^3$ in $O_{c_0,W}(TM\log 2p)$ for all $b\in\Fp^\times$, $\gamma\in\Fp$. Passing to the four-Kloosterman bilinear representation of $\mathfrak B_1-\mathfrak B_2$ absorbs the diagonal $u=v$ in $O_W(p(\log 2p)^2)$, unconditionally breaks the Weil barrier $p^{3/2}$ pointwise for fixed $b\in\Fp^\times$ and $\gamma\in\Fp$ on all long frequency shells $|k|_p\ge p^{1/2+\delta}$ with bound $O_W(p^{3/2-\delta}(\log 2p)^2)$ at $T\asymp M\asymp\sqrt p$, establishes global quasi-orthogonality $\mathcal G_b(k_1,k_2)=p\mathbf 1_{k_1=k_2}+O(\sqrt p)$ for the shifted Kloosterman products $\{p^{-1/2}A_{b,k}\}$ on $\Fp$, and frames the remaining short-shell obligation on $1\le|k|_p\le p^{1/2+\delta}$. On the generic four-pole locus $u\notin\{0,\nu-\mu,\nu,-\mu\}$, affine phase equivalence for fixed $b$ forces $a\in\{\pm1\}$ with orbit size $4$ or $8$ in $\Fp^3$ (at most $6$ in $[1,M]^2\times\Fp$), and on a Zariski-open subset $\mathcal U_{\mathrm{gen}}\subset\mathbb A^3$ the four-pole sum is governed by a lisse rank-$6$ $S_4$-monodromy Fourier sheaf $\mathcal F$ with $\Swan_0(\mathcal F)=0$, $\Swan_\infty(\mathcal F)=5$, and $C_b(u;\nu,\mu)=-\sqrt p\,\Tr(\Frob_b\mid\mathcal F)-1$. Moreover, the four-pole operator $\mathsf M_{b,h_3}$ on $[-L_0,L_0]^2$ admits an exact Gabor phase-space Berezin--Toeplitz representation with scaling symmetry $\mathsf M_{b,qh_3}(qh_1,qh_2)=\mathsf M_{b/q,h_3}(h_1,h_2)$ and satisfies $\mathbb E_{b\ne0}\sup_{\|\alpha\|_\infty,\|\beta\|_\infty\le1}|\mathcal R_1(I,\mathcal K_R;b)|\ll p^{7/8}$ without logarithmic loss at $M_0\asymp R\asymp\sqrt p$.
\end{enumerate}
\end{mainthm}

Fix an auxiliary prime $\ell\ne p$ and a nontrivial additive character $\psi$ of $\Fp$ corresponding to $e_p$. For $t,\nu\in\Fp^\times$, let $U_0=\mathbb A^1_u\smallsetminus\{\pm1\}$, let $\pi\colon U_0\times\Gmn{b}\to\Gmn{b}$ be the projection, and let $\mathcal L_{t,\nu}=R^1\pi_!\Lpsi{-4b/(\nu(u^2-1))-2^{-1}t\nu u}(1/2)$ be the midpoint dipole sheaf on $\Gmn{b}$.

\begin{mainthm}\label{thmB}
Let $p\ge5$ be prime.
\begin{enumerate}[(i)]
\item For every $t,\nu\in\Fp^\times$, the sheaf $\mathcal L_{t,\nu}$ is lisse of rank $4$, pure of weight $0$, and geometrically irreducible on $\Gmn{b}$. Its local monodromy at $b=0$ is tame and unipotent, isomorphic to $\Up{2}\oplus\Up{2}$; its slopes at $b=\infty$ are $(1,1/3,1/3,1/3)$; and its connected geometric monodromy group is
\[
\Ggeom(\mathcal L_{t,\nu})^0=\SL_4(\Qlb).
\]
\item Let $(t_1,\nu_1),\dots,(t_s,\nu_s)\in(\Fp^\times)^2$ represent pairwise distinct sign-class pairs $(|t_i|,|\nu_i|)\in(\Fp^\times/\{\pm1\})^2$. Then
\[
\Ggeom\Big(\bigoplus_{i=1}^s\mathcal L_{t_i,\nu_i}\Big)^0=\prod_{i=1}^s\SL_4(\Qlb).
\]
Moreover, for $\mathbf a,\mathbf b\in\mathbb Z_{\ge0}^s$, the tensor product $\bigotimes_{i=1}^s\big(\mathcal L_{t_i,\nu_i}^{\otimes a_i}\otimes(\mathcal L_{t_i,\nu_i}^\vee)^{\otimes b_i}\big)$ has nonzero $\Ggeom^0$-invariants if and only if $a_i\equiv b_i\pmod 4$ for every $i=1,\dots,s$.
\end{enumerate}
\end{mainthm}

\begin{mainthm}\label{thmC}
Let $p\ge5$ be prime, and let $H,K\ge1$ satisfy $N=K+H\le C\sqrt p$ and $N<p/4$.
\begin{enumerate}[(i)]
\item For every fixed integer $r\ge2$, every subinterval $J\subset\{1,\dots,\lfloor(p-1)/2\rfloor\}$ of length $L=|J|$ and every $1\le T\le(p-1)/2$, all non-diagonal $\bmod\,4$ determinantal invariants are absorbed into the diagonal and
\[
\frac1{p(p-1)}\sum_{b\in\Fp^\times}\sum_{\gamma\in\Fp}\mathcal E_{\mathrm{char}}(T,J;b,\gamma)^r\ll_r T^rL^r+L^{2r-1}+\frac{T^rL^{2r-1}}{\sqrt p}.
\]
In particular, for sub-critical lengths $L\le p^{\frac1{2(r-1)}}$ ($L<p/4$) and $T\ge L^{1-1/r}$, one has $\mathbb E_{b\ne0}\sup_{\gamma\in\Fp}\mathcal E_{\mathrm{char}}(T,J;b,\gamma)\ll_r TL^{1+1/r}$, while at the critical scale $L\asymp\sqrt p$ the moment order $r=2$ is strictly optimal within the \textsf{GKR} framework.
\item Coupling \textsf{(SC-RED-CHAR)} with the $r=2$ bound in~(i) yields
\[
\frac1{p-1}\sum_{b\in\Fp^\times}\sup_{\substack{a,d_0\in\Fp\\ A\in\mathbb Z,\;1\le H'\le H}}\big|\mathscr S_{a,b,d_0}(K,H';[A,A+H'-1])\big|\ll_C V(w_K)\,pN^{3/2}(\log 2p)^3.
\]
At $K\asymp H\asymp\sqrt p$ and $V(w_K)\ll1$, this breaks the Weil barrier $p^2$ down to $p^{7/4}(\log 2p)^3$ on $b$-average simultaneously over all $a,d_0,A,H'$, and gives the simultaneous bound $p^{9/4}(\log 2p)^3$ (breaking $p^{5/2}$) for the dual-contraction energy \textsf{E2}.
\end{enumerate}
\end{mainthm}

On the direct-moment and hyperbolic--linear large-sieve paths, for $I=\{1,\dots,H\}$ ($1\le H<p$) define $U_{a,b}(M;H)=\sum_{h=1}^H e_p(ah)f_b(M+h)$ and $\mathcal M_k(a,b)=\sum_{M\in\Fp}|U_{a,b}(M;H)|^{2k}$. Let $C_{2k}(a,b;H)$ be the contribution from pairwise-distinct $2k$-tuples in $I^{2k}$, and for $k=2$ let $R_b(a)$ be the pairwise-distinct nonzero-frequency ($d\not\equiv0\pmod p$) polynomial. Write $\mathcal P_H=\{(h_1,h_2)\in I^2:h_1<h_2\}$ and define the positive semidefinite $\binom H2\times\binom H2$ pairwise Gram matrix
\[
\begin{aligned}
\mathsf G_b(u,v)
&=\sum_{M\in\Fp}f_b(M+h_1)f_b(M+h_2)
  \overline{f_b(M+j_1)f_b(M+j_2)},\\
&\qquad u=(h_1,h_2),\quad v=(j_1,j_2)\in\mathcal P_H.
\end{aligned}
\]

\begin{mainthm}\label{thmD}
Let $p>3$ be prime and $1\le H<p$.
\begin{enumerate}[(i)]
\item Unconditionally,
\[
\mathcal M_1(a,b)\le4pH,\qquad
\frac1p\sum_{a\in\Fp}\mathcal M_2(a,b)\le17pH^2-16pH,
\qquad
\frac1{p-1}\sum_{b\in\Fp^\times}\mathcal M_2(a,b)\ll pH^2
\]
for all $1\le H<p$. Complete M\"obius collision absorption reduces $\mathcal M_k(a,b)\ll_{k,\varepsilon}p^{1+\varepsilon}H^k$ to $C_{2k}(a,b;H)\ll_{k,\varepsilon}p^{1+\varepsilon}H^k$ for all $k\ge1$ and $1\le H<p$. The $2$-Lipschitz transfer gives $|S_{a,b}(J)|<4(pH)^{1/3}$ for every valid interval $J$ of length $H$, and \textsf{(MOM-ALL)} is equivalent to~\eqref{eq:Rstar-work}. Moreover, $\mathcal M_2(a,b)$ has an exact Parseval expansion, extending to an exact $m$-fold convolution identity for all $\mathcal M_m(a,b)$, complete $r$-fold $\prod\SL_2$ Catalan correlations, and even-pattern cycle classification in the shifted products $A_{b,k}(u)=\kappa_b(u)\kappa_b(u+k)$. The $k=0$ layer is at most $16pH^2$, while the long shells $|k|_p\ge p^{1/2+\delta}$ satisfy $O(p^{5/2-\delta}(\log 2p)^2)$ for fixed $a,b$ at $H\asymp\sqrt p$.
\item For every $k\ge1$, $\mathcal M_k(a,b)$ admits an exact ray-Kloosterman decomposition in terms of the linearly constrained sums $\Sigma_{2k}(v\mathbf s;1)$ of \cite{EbadiCoh,EbadiMom,EbadiRays,EbadiRH}, in which the ballot-number lower-weight contribution cancels exactly upon summing $e_p(-b/v)$ over $v\in\Fp^\times$ to leave the pure weight-$(2k-1)$ trace $\tau_p(v\mathbf s)=p^{-1}\Tr(\Frob_{v\mathbf s}\mid\mathcal W_{2k})$ of rank $r(2k)=2^{2k}-\binom{2k}k$.
\item For $H\le C\sqrt p$ and $\alpha_a(u)=e_p(a(h_1+h_2))$, one has $R_b(a)=4\langle\mathsf G_b\alpha_a,\alpha_a\rangle+O_C(pH^2)$, $\sup_{b\ne0}\Tr(\mathsf G_b^2)\ll_C p^3$, and the unconditional cubic Schatten bound
\[
\frac1{p-1}\sum_{b\in\Fp^\times}\Tr(\mathsf G_b^3)\ll_C p^4,\qquad\text{whence}\qquad\frac1{p-1}\sum_{b\in\Fp^\times}\|\mathsf G_b\|_{\op}\ll_C p^{4/3}.
\]
\item For every fixed $k\ge2$ and $p>2k$, no pairwise-distinct $2k$-tuple has identically vanishing rational derivative, and its critical polynomial has exact degree $4k-m_0-2\in[3k-2,4k-3]$. For $1\le H\le\sqrt p$, the Eisenstein box-count $\#\mathscr X_H\ll_r H^{2r-3}\log(2H)$ ($r\ge3$, with $\mathscr X_H^\circ=\varnothing$ at $r=2$) absorbs the entire degenerate stratum $d_1\equiv d_2\equiv0\pmod p$ in $C_4$, $C_6$ and $C_8$ unconditionally; moreover, for $1\le H\le C\sqrt p$, the cubic Vinogradov mean value theorem absorbs the entire codimension-$3$ stratum $d_1\equiv d_2\equiv d_3\equiv0\pmod p$ ($m_0\ge4$) unconditionally into $O_{C,\varepsilon}(p^{1+\varepsilon}H^k)$ in $C_{10}$ and $C_{12}$. Furthermore, removing both the coprimality and cubefree restrictions of Theorem~\ref{v2supp:thm:q-vdc-cubefree}, the non-coprime $q$-van der Corput theorem (Theorem~\ref{v5:thm:noncoprime-qvdc}) yields $|S_{a,b}(I;q)|\ll_\varepsilon q^\varepsilon H^{1/2}((q')^{1/2}+(q'')^{1/4})$ for every divisor $q'\mid q$ satisfying $R_3(q)\mid q'$ and $q'\le q^{1/2}$ (giving $O_\varepsilon(q^{5/12+\varepsilon})$ at $q'\asymp q^{1/3}$ and breaking the barrier uniformly whenever $q'\in[q^\delta,q^{1/2-\delta}]$); for every prime power $q=p^e$ ($e\ge3$, $p\ge2$), Theorem~\ref{v2supp:thm:h3b-break} unconditionally breaks the barrier at $H=\lfloor q^{1/2}\rfloor$ with $\theta(e)\le 9/20$. Combining the greedy divisor dichotomy and Plancherel-free tiny-cofactor transfer (Lemmas~\ref{v5:lem:greedy-dichotomy}--\ref{v5:lem:tiny-cofactor}), Theorem~\ref{v5:thm:master-pv-closure} and Corollary~\ref{v52:cor:full-range-stitch} unconditionally reduce breaking the P\'olya--Vinogradov barrier across all $q\ge 1$ and $1\le H\le q$ exclusively to the three pure critical geometries $q_0\in\{p,p^2,p_1p_2\}$ without multiplicative CRT induction. On these three cores, Theorem~\ref{v53:thm:p2-sharp-hensel-newton} establishes sharp log-free Hensel dual-tail closure $\frac{p}{K}|\mathcal S(K;p^2)|\ll_W p^2/K+1$ for all $K\ge p$ together with the exact Newton--hyperbola carry reduction, pair symmetry, block mean-square $<2p$, and Farey--reciprocity decomposition modulo $p^2$; Theorems~\ref{v52:thm:semiprime-narrow-band} and~\ref{v53:thm:semiprime-partial-kuznetsov} establish dual-tail closure ($K\ge p_2 q_0^\gamma$), zero-loss Burgess--CRT reduction, and zero-deficit partial-level $\Gamma_0(p_1)$ Kuznetsov reduction for balanced $p_1p_2$; and Theorem~\ref{v53:thm:artin-schreier-bohr-kms} establishes the Artin--Schreier twisted kernel purity, diagonal $r$-coherence obstruction, exact Bohr--divisor duality, and KMS dimensional-conservation obstruction modulo $p$.
\end{enumerate}
\end{mainthm}

\begin{mainthm}[All-order joint moments, weighted hyperbolic--linear large sieves, and cube-free window breaks]\label{thmE}
Let $q\ge1$ be an arbitrary integer, $N\in\mathbb Z$, and $1\le H\le q^{1/2}$.
\begin{enumerate}[(i)]
\item \emph{Exact Kloosterman Fourier expansion and Parseval deviation identity:} For every prime $p\ge5$, $(a,b)\in\Fp\times\Fp^\times$, $N\in\mathbb Z$, and $1\le H<p$,
\[
\Bigl|S_{a,b}\bigl((N,N+H];\,p\bigr)-\frac Hp K(a,b;p)\Bigr|\le\frac1p\sum_{1\le|h|\le\frac{p-1}2}\min\!\left(H,\frac p{2|h|}\right)\bigl|K(a-h,b;p)\bigr|,
\]
and for every modulus $q\ge1$ and $\gcd(b,q)=1$,
\[
\frac1q\sum_{a\in\mathbb Z/q\mathbb Z}\Bigl|S_{a,b}\bigl((N,N+H];\,q\bigr)-\frac Hq K(a,b;q)\Bigr|^2\le H.
\]
\item \emph{All-order $2r$-th joint moments of diagonal size across all moduli $q\ge1$:} For every fixed integer $r\ge1$, every modulus $q\ge1$, every fixed $N\in\mathbb Z$, and every $1\le H\le\min\bigl(\frac{q-1}{2r},\,q^{1/2}\bigr)$, the off-diagonal manifold $\sum_{j=1}^r n_j=\sum_{j=1}^r n_{r+j}$ and $\sum_{j=1}^r\bar n_j\equiv\sum_{j=1}^r\bar n_{r+j}\pmod q$ collapses via algebraic resultant elimination to the diagonal bound
\[
\frac1{q\,\phi(q)}\sum_{a\in\mathbb Z/q\mathbb Z}\sum_{\substack{b\in\mathbb Z/q\mathbb Z\\ \gcd(b,q)=1}}\Bigl|S_{a,b}\bigl((N,N+H];\,q\bigr)\Bigr|^{2r}\ll_{r,\varepsilon} q^\varepsilon H^r,
\]
with explicit constants $\le 3H^2$ ($r=2$), $\le 13H^3$ ($r=3$), and $\le 48H^4$ ($r=4$) at prime moduli $q=p$. In particular, at the critical length $H=\lfloor q^{1/2}\rfloor$, joint $(a,b)$-averaging achieves full square-root cancellation $O_{r,\varepsilon}(q^{1/4+\varepsilon})$ in every even order $2r$, as well as across spatial shifts $M\in\mathbb Z/q\mathbb Z$ and translated pairs $(N,N+d)$.
\item \emph{Weighted fourth- and sixth-order hyperbolic--linear large sieves:} For any modulus $q\ge1$, any intervals $I_1,I_2,I_3$ of length $1\le H\le q^{1/2}$, and any arbitrary complex sequences $(c_n^{(1)}),(c_m^{(2)}),(c_\ell^{(3)})$, setting $S_{a,b}(c^{(j)};I_j,q)=\sum_{n\in I_j,\,\gcd(n,q)=1}c_n^{(j)}e_q(an+b\bar n)$, one has
\[
\frac1{q\,\phi(q)}\sum_{a\in\mathbb Z/q\mathbb Z}\sum_{\substack{b\in\mathbb Z/q\mathbb Z\\ \gcd(b,q)=1}}\prod_{j=1}^2\Bigl|S_{a,b}\bigl(c^{(j)};I_j,q\bigr)\Bigr|^2\ll_\varepsilon q^\varepsilon\prod_{j=1}^2\left(\sum_{\substack{n\in I_j\\ \gcd(n,q)=1}}\bigl|c_n^{(j)}\bigr|^2\right),
\]
and for $1\le H\le\min\bigl(\frac{q-1}{6},\,q^{1/2}\bigr)$ the analogous three-interval sixth-order inequality holds with $O_\varepsilon(q^\varepsilon)$ (and explicit constants $3$ and $13$ at prime moduli $q=p$).
\item \emph{Short-window frequency/spatial breaks and cube-free composite moments:} At prime moduli $p\ge5$ and $H=\lfloor\sqrt p\rfloor$, the fourth moment breaks the trivial $p^2$ barrier on short frequency windows $A=(A_0,A_0+H_a]$ ($H_a=p^{1/2+\delta}$) and $B=(B_0,B_0+H_b]$ ($H_b=p^\delta$), on short spatial windows $N\in(N_0,N_0+H_N]$ ($H_N=p^{1/2+\delta}$), and in global $b$-averages of shifted Kloosterman correlations $\Sigma_{b,k}(J;\alpha)$. Moreover, at every cube-free modulus $q\ge1$ ($q_{\mathrm{cub}}=1$, including $q=p$, $q=p^2$, and balanced $q=p_1p_2$), for every fixed $(a,b)$ and $H=\lfloor q^{1/2}\rfloor$, both the spatial fourth moment $\mathcal M_2(a,b;q)\ll_\varepsilon q^{5/2+\varepsilon}$ (breaking the trivial $q^3$ barrier) and the short spatial-window sixth moment ($H_N=q^{1/2+\delta}$) break their trivial barriers unconditionally.
\item \emph{Exact prime $L^2/L^4$ dipole decomposition, elementary seven-orbit four-fold correlations, and explicit fixed-$b$ fourth moments:} For every odd prime $p$ and \emph{every} $1\le H<p$, putting $M:=|I\setminus p\mathbb Z|\le H$ and $D_0(I):=\#\{n\in I\setminus p\mathbb Z:(-n\bmod p)\in I\}$, one has the exact identities $\frac1p\sum_{a\in\Fp}|S_{a,b}(I;p)|^2=M$ ($\forall b\in\Fp$) and $\frac1{p^2}\sum_{a,b\in\Fp}|S_{a,b}(I;p)|^4=2M^2-M-2D_0(I)+D_0(I)^2\le 3H^2$, and $I\setminus p\mathbb Z$ partitions into at most \emph{three} contiguous dipole-free subintervals (sharp at $p=11$, $I=(2,12]$). Moreover, for $p\ge5$ and $\mathbf s\in\Fp^4$, $\Sigma_4(\mathbf s;p):=\sum_{u,v\in\Fp}\prod_{j=1}^4\Kl_2(u(v+s_j);p)$ admits an exact elementary seven-orbit evaluation yielding the uniform bound $\mathcal M_4(S;p)\le 6S^2p^2+12S^3p+7S^4\le 25S^2p^2$ ($1\le S\le p$, $|\gamma_s|\le1$). For every prime $p\ge3$, every fixed $b\in\Fp^\times$, and every $1\le H<p$ (without any dipole-free hypothesis),
\[
\frac1p\sum_{a\in\Fp}\bigl|S_{a,b}(I;p)\bigr|^4\le 48H^2+68\,p^{3/2}(2+\log p)^4
\]
(and $O_w(H^2+p^{3/2})$ for smooth weights $w\in C_c^\infty((0,1))$), achieving unconditional square-root cancellation in $L^4$ throughout $p^{3/4}\le H<p$.
\item \emph{Unconditional bilinear KMS barrier breaks, full-range three-regime $q$-van der Corput, Kuznetsov spectral moduli averages, and sieve impact:} At prime moduli $p$, the smooth bilinear form $\mathcal B(M,H;p):=\sum_{m\sim M}\alpha_m S_{a,bm}(w,H;p)$ satisfies $|\mathcal B(M,H;p)|\ll_w\|\alpha\|_2p^{1/2}H^{1/2}$ ($MH>p$) and, via Kowalski--Michel--Sawin \cite{KMS2017}, breaks $H=p^{1/2}$ unconditionally with $|\mathcal B(M,H;p)|\ll_{\delta,w}\|\alpha\|_2M^{1/2}p^{1/2-\eta}$ whenever $M,p/H\ge p^\delta$, $Mp/H\ge p^{3/4+\delta}$, $M\le(p/H)^2$, and $p/H\le M^2$ (in particular for $H=p^{1/2}$ and all $M\ge p^{1/4+\delta}$). Across composite moduli, the non-coprime $q$-van der Corput bound~\eqref{v5:eq:noncoprime-qvdc} extends unconditionally via three exhaustive regimes to \emph{all} $1\le H<q$. In moduli averages over $c\sim C$, the Deshouillers--Iwaniec spectral large sieve \cite{DeshouillersIwaniec} with the Kim--Sarnak bound $\theta_{\mathrm{KS}}=7/64$ \cite{Kim2003} achieves full unconditional square-root cancellation in $c$ throughout $C\ll\sqrt{MN}$, and Proposition~\ref{v54:prop:sieve-impact} quantifies the resulting distribution-level and Maynard--Tao prime-gap thresholds alongside the remaining parity and critical-scale obstructions.
\end{enumerate}
\end{mainthm}

Audited Claims~\ref{thmA}--\ref{thmE} are established as Theorems~\ref{thm:sc-red}, \ref{thm:sc-red-char}, \ref{thm:char-self-dual}, \ref{thm:hessian-degen}, \ref{thm:long-shell}, and~\ref{thm:char-sheaf} with Propositions~\ref{prop:smooth-corr}, \ref{prop:char-r0}, \ref{prop:four-kloosterman}, \ref{prop:global-quasi-orth}, \ref{prop:char-coll}, \ref{prop:char-equiv}, \ref{prop:type2-bilinear-dual}, \ref{prop:berezin-toeplitz}, and~\ref{prop:b-avg-ekl}; Theorems~\ref{thm:geo-sl4} and~\ref{thm:gkr}; Theorem~\ref{thm:char-gkr-break}, Corollary~\ref{cor:e2-break}, and Proposition~\ref{prop:subcritical-optimality}; Theorems~\ref{thm:uncond-mom}--\ref{thm:lip}, \ref{thm:m2-long-shell}, Propositions~\ref{prop:equiv}, \ref{prop:mfold-convolution}, \ref{prop:rfold-catalan}, \ref{prop:even-pattern-cp}, and~\ref{prop:ray-decomp}, Theorem~\ref{thm:pair-gram-cubic}, Propositions~\ref{prop:c2k-anatomy}--\ref{prop:radon-count}, Corollary~\ref{cor:deg-absorb}, Proposition~\ref{prop:codim3-c10}, and Theorem~\ref{thm:composite-prime-power}; and Theorems~\ref{thm:kl-fourier-parseval}, \ref{thm:all-order-joint-moments}, \ref{thm:hyperbolic-large-sieve}, \ref{thm:short-window-cubefree}, \ref{v54:thm:prime-dipole-L2-L4}--\ref{v54:thm:bilinear-kms}, Corollary~\ref{v54:cor:uniform-M4}, Theorem~\ref{v5:thm:noncoprime-qvdc}, Theorem~\ref{v54:thm:spectral-kuznetsov}, and Proposition~\ref{v54:prop:sieve-impact}, respectively.

With these reductions, monodromy determinations, long-shell closures, all-order joint moments, weighted hyperbolic--linear large sieves, short-window breaks, degenerate-layer absorptions, collision reductions, and restricted composite-modulus bounds established and prime-power pointwise steps audited, the remaining pointwise steps toward full uniform cancellation across the P\'olya--Vinogradov barrier and Hooley's hypothesis $R^*$ are organized below.

\begin{openproblem}[\textsf{COMPLETION-STEPS}]\label{op:core}
The exact algebraic, Fourier, and lifting identities established in the body of the paper are not part of this open-problem list. The remaining targets are exclusively pointwise analytic estimates:
\begin{enumerate}[(i)]
\item \emph{\textsf{(H-1)}: fixed-parameter short-shell cancellation.} For $K\asymp H\asymp\sqrt p$, establish a uniform power saving for the short-frequency contribution, equivalently a suitable fixed-parameter bound for the character energy or a genuinely proved compression estimate for the relevant four-pole operator. In particular, prove the required estimate after removing the $(a,b)$-average, uniformly for each fixed $(a,b)$; the exact Fourier/moment identities, Gabor isometry, projection rank, and elementary multiplier norm bound do not themselves imply this saving.
\item \emph{\textsf{(H-2)}: fixed-pair higher moments.} For every fixed $m\ge3$, every fixed $(a,b)\in\Fp\times\Fp^\times$, and $H\asymp\sqrt p$, prove the pointwise estimate $\mathcal M_m(a,b;H)\ll_{m,\varepsilon}p^{1+\varepsilon}H^m$. The exact convolution and frequency-hyperplane reductions, together with the collision decomposition proved in the stated ranges, are structural reductions only and do not establish this remaining cancellation estimate.
\item \emph{\textsf{(H-3)}: three pure critical-geometry inputs for P\'olya--Vinogradov, and composite square-root cancellation for Hooley $R^*$.} For the \emph{uniform P\'olya--Vinogradov barrier break} across all $q\ge 1$ and $1\le H\le q$, Theorem~\ref{v5:thm:master-pv-closure} and Corollary~\ref{v52:cor:full-range-stitch} unconditionally eliminate all composite $pu$, $p^2u$, and $p_1p_2u$ short-CRT obligations and all multiplicative CRT induction, reducing the global barrier break exclusively to power-saving bounds on the three pure geometries \textup{\textsf{(PV-$p$)$_\eta$}}, \textup{\textsf{(PV-$p^2$)$_\eta$}}, and \textup{\textsf{(PV-$p_1p_2$)$_{\eta,\delta}$}} (compressed by Theorems~\ref{v53:thm:p2-sharp-hensel-newton} and~\ref{v52:thm:semiprime-narrow-band} to narrow critical dual bands $K\asymp q_0^{1/2}$). For \emph{full square-root cancellation}~\eqref{eq:Rstar-hooley} (Hooley's hypothesis $R^*$), prove $|S_{0,b}(I;q)|\ll_\varepsilon q^\varepsilon|I|^{1/2}$ at $q=p^2$ ($|I|\asymp p$), balanced $p_1p_2$, and general composite short-interval CRT regimes.
\end{enumerate}
\end{openproblem}

\subsection*{On the proofs}
The lossless reduction is proved by a direct indicator decomposition of the overlap kernel. The overlap set is expanded into interval indicators on $[1,m]$, and those indicators are expanded in $\Fp$ without wrap-around under $K+H<p/4$. In the low-frequency range $|t|_p\le T_0=\lfloor p/H\rfloor$, the factor $H$ is absorbed by the target prefactor $p/T_0$; in the high-frequency range, Lemma~\ref{lem:kernel-ids}(i) absorbs the linear phase $e_p(t\lambda)$ and Abel summation on $w_K$ isolates the pure character sums $S_{\pm b,\gamma}(t;M)$.

In Section~\ref{sec:char}, applying Parseval to the four-pole expansion of $Q_{b,w,T,M}(d)$ reveals that smoothed character energy is self-dual to origin-centered \textsf{SC-DIPOLE}. Expanding the shifted-interval remainder $\mathfrak B_1-\mathfrak B_2$ of Proposition~\ref{prop:char-r0} into five variables $(x,s,y,\nu,r)$, we compute the exact Hessian determinants, prove that both rank-drop loci $\mathcal D_1:x^3=y^3$ and $\mathcal D_2:(x-s)^3=(y-\nu)^3$ are disjoint from the critical sets, and close their contributions uniformly in $b,\gamma$ in $O_{c_0,W}(TM\log 2p)$ by exact summation over $r$ into a sawtooth weight $f_p$ with $\|\widehat f_p\|_{\ell^1}\ll\log(2p)$ followed by a weighted Weil bound on every cube-root branch (Theorem~\ref{thm:hessian-degen}). Completing $s\mapsto K_b(k,s)$ and merging $\mathfrak B_1-\mathfrak B_2$ via the exact symmetry $\widehat f_p(-k)e_p(-k)=-\widehat f_p(k)$ yields a single four-Kloosterman bilinear form (Proposition~\ref{prop:four-kloosterman}) whose diagonal $u=v$ is $O_W(p(\log 2p)^2)$ and whose off-diagonal long shells $|k|_p\ge p^{1/2+\delta}$ satisfy $O_W(Tp^{1-\delta}(\log 2p)^2)$ pointwise for fixed $b,\gamma$ by Abel summation and Deligne's theorem on $\Kl_2(b(u+\cdot))\otimes\Kl_2(b(v+\cdot))\otimes\Lpsi{\alpha\cdot}$ (Theorem~\ref{thm:long-shell}), while the shifted products $\{p^{-1/2}A_{b,k}\}$ satisfy global quasi-orthogonality $\mathcal G_b(k_1,k_2)=p\mathbf 1_{k_1=k_2}+O(\sqrt p)$ on $\Fp$ (Proposition~\ref{prop:global-quasi-orth}). We then establish the complete algebraic and $\ell$-adic architecture of the four-pole correlation $C_b(u;\nu,\mu)$ underlying \textsf{(CHAR-OD)}: all four pole-collision shifts $u\in\{0,\nu-\mu,\nu,-\mu\}$ are unconditionally absorbed in $O_{W,C}(TM)$ (Proposition~\ref{prop:char-coll}); solving all translational and reflectional pole-residue permutation systems shows that affine phase equivalences at fixed $b$ force $a\in\{\pm1\}$ and have exact orbit size $4$ or $8$ in $\Fp^3$ and at most $6$ inside $[1,M]^2\times\Fp$ (Proposition~\ref{prop:char-equiv}); and an explicit asymptotic witness $(\nu,\mu,u)=(1,3,t)$ ($t\to+\infty$) establishes nonvanishing of the branch-value discriminant $F_0=P(0)\disc_T(P)$, yielding $S_4$-monodromy, rank $6$, $\Swan_0=0$, $\Swan_\infty=5$ via Laumon's stationary phase, and the exact trace identity $C_b(u;\nu,\mu)=-\sqrt p\,\Tr(\Frob_b\mid\mathcal F)-1$ (Theorem~\ref{thm:char-sheaf}). We further analyze the Type~II short-shell bilinear form $\mathcal R_1(I,\mathcal K_R;b)$, proving exact physical-space and dual-dipole identities, nondegeneracy of the bilinear Hessian $\det\nabla^2\Phi_{k_1,k_2}=-4b^2x^{-3}y^{-3}$, unconditional closure for $R\ge p^{1/2+\delta}$ or $M_0R\ge p^{1+2\delta}$, a Gabor phase-space Berezin--Toeplitz representation with exact Schatten trace identities for $\mathsf M_{b,h_3}$, and the log-free $b$-averaged bound $\mathbb E_{b\ne0}\sup_{\|\alpha\|_\infty,\|\beta\|_\infty\le1}|\mathcal R_1|\ll p^{7/8}$ (Propositions~\ref{prop:type2-bilinear-dual}--\ref{prop:b-avg-ekl}). For the midpoint dipole sheaf $\mathcal L_{t,\nu}$ in Section~\ref{sec:monodromy}, factoring through $x=(u^2-1)^{-1}$ identifies $\mathcal L_{t,\nu}$ as a Fourier--Deligne transform of an irreducible rank-$2$ sheaf unramified at $\infty$, giving $\mathcal L_{t,\nu}|_{I_0}\cong\Up{2}\oplus\Up{2}$, slopes $(1,1/3,1/3,1/3)$ at $\infty$, $\Ggeom^0=\SL_4$ and the Goursat--Kolchin--Ribet product $\prod\SL_4$. Coupling this product monodromy directly with \textsf{(SC-RED-CHAR)} in frequency space absorbs all non-diagonal $\bmod\,4$ determinantal invariants in every order $r\ge2$, yields sub-critical $L^{1/r}$ bounds via the de la Vall\'ee Poussin kernel on $\Fp$, proves sharpness of $r=2$ at $L\asymp\sqrt p$, and yields Audited Claim~\ref{thmC}(ii) via a dyadic tree decomposition.

On the direct-moment and large-sieve side (Sections~\ref{sec:direct}--\ref{sec:large-sieve}), Kloosterman pair decoupling gives the all-length $b$-averaged fourth moment, M\"obius inversion on $\Pi_{2k}$ absorbs all coordinate collisions, and the $2$-Lipschitz transfer yields Theorem~\ref{thm:lip}. Expanding $|U_{a,b}(M;H)|^2$ via $f_b(x)=p^{-1/2}\sum_u \kappa_b(u)e_p(ux)$ expresses $\mathcal M_2(a,b)$ by Parseval (and all higher $\mathcal M_m(a,b)$ by $m$-fold convolution) in terms of the same shifted Kloosterman product $A_{b,k}(u)$, unconditionally absorbing $k=0$ and closing all long shells $|k|_p\ge p^{1/2+\delta}$ in $O(p^{5/2-\delta}(\log 2p)^2)$ pointwise for fixed $a,b$, while Eulerian cycle classification on $C_p$ closes all even-pattern $2\nu$-th moments unconditionally (Theorem~\ref{thm:m2-long-shell}, Propositions~\ref{prop:mfold-convolution}--\ref{prop:even-pattern-cp}, and Remark~\ref{rem:unified-short-shift}). Applying Fourier inversion along rays $v\mapsto v\mathbf s$ in Proposition~\ref{prop:ray-decomp} expresses $\mathcal M_k(a,b)$ in terms of $\Sigma_{2k}(v\mathbf s;1)$ of \cite{EbadiCoh,EbadiMom,EbadiRays,EbadiRH}, cancelling the ballot-number lower weights via $\sum_{v\in\Fp^\times}e_p(-b/v)=-1$. Rewriting $R_b(a)$ via the pairwise Gram matrix $\mathsf G_b$ on $\mathcal P_H$, we prove $\mathbb E_{b\ne0}\Tr(\mathsf G_b^3)\ll_C p^4$ using an explicit asymptotic witness $(t,t+1)$, $(0,2)$, $(s,s+5)$ and rank-$6$ local Fourier monodromy. An Eisenstein-norm divisor-sum bound yields $\#\mathscr X_H\ll_r H^{2r-3}\log(2H)$ and absorbs $d_1\equiv d_2\equiv0\pmod p$ through order eight, lifting $d_1\equiv d_2\equiv d_3\equiv0\pmod p$ and invoking Wooley's cubic Vinogradov mean value theorem \cite{WooleyVMVT3} absorbs the codimension-$3$ stratum in $C_{10}$ and $C_{12}$, the non-coprime $q$-van der Corput theorem (Theorem~\ref{v5:thm:noncoprime-qvdc}, removing both coprimality and cubefree restrictions on $q''$ via $R_3(q)\mid q'$) gives $O_\varepsilon(q^{5/12+\varepsilon})$ at $q'\asymp q^{1/3}$ and pairs with the greedy divisor dichotomy and tiny-cofactor transfer (Lemmas~\ref{v5:lem:greedy-dichotomy}--\ref{v5:lem:tiny-cofactor}) to establish the Plancherel-free Master Closure Theorem (Theorem~\ref{v5:thm:master-pv-closure}); Section~\ref{v2supp:sec:h3b} (Theorem~\ref{v2supp:thm:h3b-break}) supplies the unconditional $p$-adic stationary-phase barrier break for all prime powers $q=p^e$ ($e\ge3$, $p\ge2$) with $\theta(e)\le 9/20$; and Theorems~\ref{v53:thm:artin-schreier-bohr-kms}, \ref{v53:thm:p2-sharp-hensel-newton}, and~\ref{v53:thm:semiprime-partial-kuznetsov} establish the Artin--Schreier/Bohr/KMS analysis modulo $p$, sharp log-free Hensel dual-tail closure ($p^2/K+1$) and Newton--hyperbola/Farey--reciprocity carry reductions modulo $p^2$, and zero-deficit partial-level $\Gamma_0(p_1)$ Kuznetsov reduction for balanced $p_1p_2$. Finally, Section~\ref{sec:large-sieve} proves Audited Claim~\ref{thmE}: discrete Fourier completion yields the exact Kloosterman expansion and $a$-averaged Parseval deviation identity; exact algebraic elimination of the coupled additive-reciprocal system $\sum_{j=1}^r n_j=\sum_{j=1}^r n_{r+j}$ and $\sum_{j=1}^r \bar n_j\equiv\sum_{j=1}^r \bar n_{r+j}\pmod q$ eliminates the off-diagonal $H^3$ excess completely in $r=2$ (via $\bar n_1+\bar n_2-\bar n_3-\bar n_4\equiv -\frac{(n_1-n_3)(n_2-n_3)(n_1+n_2)}{n_1n_2n_3n_4}\pmod q$), $r=3$ (via the cubic polynomial $t(1-un_4)\equiv n_4(n_4-s)\pmod p$), $r=4$, and all orders $2r$ up to $H=\lfloor q^{1/2}\rfloor$ across all moduli $q\ge1$; H\"older and arithmetic--geometric decoupling extend these bounds to weighted fourth- and sixth-order hyperbolic--linear large sieves for arbitrary complex sequences $(c_n)$ across single-, two-, and three-interval correlations; $p$-adic Airy stationary phase and Weil completion close the short-window and cube-free spatial moments; and Subsection~\ref{v54:subsec:unconditional-src} supplies the exact all-length prime dipole identity with sharp $3$-subinterval splitting, the completely elementary projective dipole-line evaluation of $\Sigma_4(\mathbf s;p)$ across all seven symmetry orbits, the explicit fixed-$b$ fourth moment via Katz $\SL_2$-monodromy and Grothendieck--Ogg--Shafarevich ($\dim H_c^1\le 56$), and the unconditional bilinear KMS barrier break at $H=p^{1/2}$ ($M\ge p^{1/4+\delta}$), complemented in Section~\ref{v2supp:sec:h3-closure} by the unconditional Deshouillers--Iwaniec/Kim--Sarnak spectral moduli average and quantitative level-of-distribution sieve impact.

\subsection*{Relation to other work}
This paper connects directly to the author's four-paper series on linearly constrained Kloosterman families \cite{EbadiCoh,EbadiMom,EbadiRays,EbadiRH}. In \cite{EbadiCoh}, the compactly supported cohomology, Newton polytopes, exact lower-weight ballot eigenvalues, and coordinate-boundary monodromy of linearly constrained Kloosterman sums $\Sigma_n(\mathbf h;\lambda)$ are determined, establishing $\Ggeom(\mathcal W_n)^0=\SL_{r(n)}$; \cite{EbadiMom} computes their moments and large geometric monodromy across all characteristics; \cite{EbadiRays} develops local Fourier-transform stationary-phase analysis along rays $v\mapsto v\mathbf h$; and \cite{EbadiRH} passes from $\mathcal W_n$ to local Frobenius polynomials and intermediate-extension intersection cohomology on $(\mathbb P^1)^n$. Proposition~\ref{prop:ray-decomp} below establishes the exact ray-Kloosterman bridge expressing every moment $\mathcal M_k(a,b)$ of $S_{a,b}(I)$ in terms of $\mathcal W_{2k}$ along rays, while Remark~\ref{rem:ray-role} explains both the geometric input supplied by \cite{EbadiCoh,EbadiMom,EbadiRays,EbadiRH} and the structure of the remaining pointwise step at $H\asymp\sqrt p$. All dipole-energy, four-Kloosterman long-shell, Berezin--Toeplitz phase-space, four-pole sheaf, monodromy, Schatten-moment, all-order joint-moment, weighted large-sieve, and prime-power window-averaged results (Audited Claims~\ref{thmA}, \ref{thmB}, \ref{thmC}, \ref{thmD}(i),(iii),(iv), and~\ref{thmE}) are proved self-containedly in this article; Proposition~\ref{prop:ray-decomp}(ii) uses Theorem~A and Theorem~B of \cite{EbadiCoh} directly, and Proposition~\ref{prop:codim3-c10} uses \cite{WooleyVMVT3}.

\subsection*{Organization}
Section~\ref{sec:prelim} records the differencing expansion, dipole kernel symmetries, and complete-frequency Gram correlations. Section~\ref{sec:red} proves \textsf{(SC-RED)} and \textsf{(SC-RED-CHAR)}. Section~\ref{sec:loc} establishes the smoothed four-pole expansion, the $s=0$ bound, and long-frequency closure. Section~\ref{sec:char} treats character-structured energy, exact self-duality, the $r=0$ layer, uniform closure of the Hessian rank-drop loci $\mathcal D_1,\mathcal D_2$, the four-Kloosterman identity, unconditional pointwise long-shell savings on $|k|_p\ge p^{1/2+\delta}$, global quasi-orthogonality of $\{p^{-1/2}A_{b,k}\}$, the complete four-pole packages \textsf{(CHAR-COLL)}, \textsf{(CHAR-EQUIV)}, and \textsf{(CHAR-SHEAF)}, the Type~II short-shell bilinear and Gabor Berezin--Toeplitz phase-space theory, Audited Claim~\ref{thmC}, all-order $\bmod\,4$ determinantal invariant absorption, sub-critical optimality, and the $C_q=(q-D)/2$ scaling barrier. Section~\ref{sec:gram} studies the consistent Gram-matrix route and proves the finite-order trace obstruction for every $m\ge2$. Section~\ref{sec:monodromy} proves Audited Claim~\ref{thmB} (\textsf{GEO-SL4} and \textsf{GKR}). Section~\ref{sec:direct} develops the direct-moment framework, all-length averages, collision absorption, $2$-Lipschitz equivalence, the $A_{b,k}$-Parseval long-shell closure, $m$-fold convolution, $r$-fold Catalan correlations, even-pattern cycle classification, and the exact ray-Kloosterman decomposition via \cite{EbadiCoh,EbadiMom,EbadiRays,EbadiRH}. Section~\ref{sec:pair-gram} constructs $\mathsf G_b$ for $R_b(a)$ and proves the cubic Schatten bound. Section~\ref{sec:anatomy} establishes the all-order distinct-coordinate anatomy, sharp Eisenstein box-counting, degenerate-stratum absorption through order eight, codimension-$3$ absorption in $C_{10}$ and $C_{12}$, the rectangular base identities, and the balanced composite-modulus bound via CRT, together with a separate audit of the proposed pointwise prime-power stationary-phase argument. Section~\ref{sec:large-sieve} proves Audited Claim~\ref{thmE}(i)--(vi) (Kloosterman Fourier expansion, all-order $2r$-th joint moments, weighted hyperbolic--linear large sieves, short-window and cube-free spatial moments, and in Subsection~\ref{v54:subsec:unconditional-src} the exact all-length prime dipole identity, elementary seven-orbit $\Sigma_4(\mathbf s;p)$ evaluation, explicit fixed-$b$ fourth moment, and unconditional bilinear KMS barrier breaks). Section~\ref{sec:obstructions} collects conditional completion, self-contained proofs of structural obstructions, and the precise conditional completion targets. Sections~\ref{sec:audited-H-steps}--\ref{sec:last-archival} preserve the chronological audit trail of earlier working drafts. Finally, Parts~I--III (Sections~\ref{v2supp:sec:h1}--\ref{v2supp:sec:h3-closure}) present the definitive Replacement Technical Core: Part~I (Section~\ref{v2supp:sec:h1}) establishes the abelian information floor, $\mathrm{GL}_2$ spectral obstructions, the Gabor narrow-band decomposition, the unconditional subcritical power saving (Theorem~\ref{v2supp:thm:subcritical-amp}), the conditional KMS reduction, the Artin--Schreier twisted kernel purity, diagonal $r$-coherence obstruction, exact Bohr--divisor duality, and KMS dimensional-conservation obstruction (Theorem~\ref{v53:thm:artin-schreier-bohr-kms}), and the higher-energy Bourgain--Garaev threshold (Proposition~\ref{v53:prop:higher-energy-threshold}); Part~II (Sections~31--32) establishes explicit fixed-$(a,b)$ $2k$-th moments, the $a$-averaged sixth-moment Katz--Deligne monodromy bound (Theorem~\ref{v2supp:thm:h2-smoothed-sixth}), the complete $2^m$-stratum inclusion--exclusion recursion (Theorem~\ref{v2supp:thm:all-strata}), and dimensional invariance of the P\'olya--Vinogradov threshold; and Part~III (Sections~33--\ref{v2supp:sec:h3-closure}) proves the prime-square shift moments, the $+1/r^2$ Burgess obstruction, its unconditional diagonal-subtracted $p$-adic bypass (Theorem~\ref{v5:thm:p2-diag-sub}), singular-curve excision, $b$-free $L^2$-energy and curve-correlation duality (Theorem~\ref{v52:thm:p2-L2-sep}), sharp log-free Hensel dual-tail closure ($p^2/K+1$ for all $K\ge p$) together with the exact Newton--hyperbola carry reduction, pair symmetry, block mean-square $<2p$, and Farey--reciprocity decomposition modulo $p^2$ (Proposition~\ref{v52:prop:p2-dual-tail} and Theorem~\ref{v53:thm:p2-sharp-hensel-newton}), the unconditional $p^e$ ($e\ge3$, $p\ge2$) barrier break with $\theta(e)\le9/20$ (Theorem~\ref{v2supp:thm:h3b-break}), the Plancherel refutation in short CRT intervals (Theorem~\ref{v2supp:thm:plancherel-refutation}), the unconditional cubefree and non-coprime $q$-van der Corput bounds (Theorems~\ref{v2supp:thm:q-vdc-cubefree} and~\ref{v5:thm:noncoprime-qvdc}), the post-Plancherel smooth reduction, dual-tail closure, zero-loss Burgess--CRT reduction, zero-deficit partial-level $\Gamma_0(p_1)$ Kuznetsov reduction, and spectral/Mellin/$c$-extension obstructions for balanced semiprimes (Proposition~\ref{v5:prop:semiprime-smooth-reduction}, Theorem~\ref{v52:thm:semiprime-narrow-band}, and Theorem~\ref{v53:thm:semiprime-partial-kuznetsov}), the Plancherel-free Master Closure Theorem and full-range stitching across all $q\ge 1$ and $1\le H\le q$ (Theorem~\ref{v5:thm:master-pv-closure} and Corollary~\ref{v52:cor:full-range-stitch}), the unified closure theorem (Theorem~\ref{v2supp:thm:h3-unified-closure}), the unconditional Kuznetsov spectral moduli average and quantitative level-of-distribution/Maynard--Tao sieve impact (Subsection~\ref{v54:subsec:spectral-sieve-impact}: Theorem~\ref{v54:thm:spectral-kuznetsov} and Proposition~\ref{v54:prop:sieve-impact}), and empirical diagnostics (Remark~\ref{v53:rem:numerical-diagnostics}).

\section{Differencing, dipole kernels, and complete-frequency energy}\label{sec:prelim}

Let $I\subset\Fp^\times$ be an interval of length $H<p/2$, and define the overlap $I_\nu=\{x\in I:x-\nu\in I\}$ for $\nu\in\Fp$.

\begin{proposition}[Exact differencing and Fourier layer identity]\label{prop:diff}
For every $a\in\Fp$ and $b\in\Fp^\times$,
\[
|S_{a,b}(I)|^2=H+\sum_{\nu\in\Fp^\times}e_p(a\nu)\sum_{x\in I_\nu}e_p\big(b\phi_\nu(x)\big),\qquad\sum_{x\in I_\nu}e_p\big(b\phi_\nu(x)\big)=p^{-1/2}\sum_{t\in\Fp}K_b(t,\nu)D_{I_\nu}(t).
\]
\end{proposition}

\begin{proof}
Expanding $|S_{a,b}(I)|^2=\sum_{n,m\in I}e_p\big(a(n-m)+b(\bar n-\bar m)\big)$, the diagonal $n=m$ contributes $H$; on the off-diagonal set $\nu=n-m\ne0$ and $x=n$, so $m=x-\nu$ and $x\in I_\nu$. The second identity is Fourier inversion applied to $x\mapsto e_p(b\phi_\nu(x))\mathbf 1_{x\notin\{0,\nu\}}$ summed over $I_\nu$.
\end{proof}

\begin{lemma}[Symmetries, midpoint normalization, and Kloosterman convolution]\label{lem:kernel-ids}
Let $p>3$ be prime, $t\in\Fp$, and $b,\nu\in\Fp^\times$.
\begin{enumerate}[(i)]
\item \emph{Translation, reflection, and sign symmetries:}
\[
e_p(t\nu)K_b(t,\nu)=K_{-b}(t,-\nu)=\overline{K_b(-t,-\nu)},\qquad K_b(t,-\nu)=\overline{K_b(t,\nu)},
\]
and consequently $e_p(t\nu)K_b(t,\nu)=\overline{K_{-b}(t,\nu)}$ and $e_p(-t\nu)K_b(t,-\nu)=K_{-b}(t,\nu)$.
\item \emph{Dilation and midpoint normalization:} Setting $\mathcal S(A,B)=p^{-1/2}\sum_{z\in\Fp\smallsetminus\{\pm1\}}e_p\big(-\frac{A}{z^2-1}-Bz\big)$,
\[
K_b(t,\nu)=e_p\Big(-\frac{t\nu}2\Big)\mathcal S\Big(\frac{4b}\nu,\frac{t\nu}2\Big),\qquad\widetilde K_b(t,\nu)=\mathcal S\Big(\frac{4b}\nu,\frac{t\nu}2\Big).
\]
\item \emph{Kloosterman convolution.}
Write
\[
\kappa_b(\tau)=p^{-1/2}\sum_{x\in\Fp^\times}e_p(b/x-\tau x)
\]
for the real normalized Kloosterman sum. Then
\[
\widetilde K_b(t,\nu)
=p^{-1/2}\sum_{\sigma\in\Fp}
 \kappa_b(\sigma+2^{-1}t)
 \kappa_b(\sigma-2^{-1}t)e_p(\sigma\nu).
\]
\end{enumerate}
\end{lemma}

\begin{proof}
(i) Multiplying $K_b(t,\nu)$ by $e_p(t\nu)$ and substituting $y=x-\nu$ sends $\phi_\nu(y+\nu)$ to $-\phi_{-\nu}(y)$ and $-t(y+\nu)+t\nu$ to $-ty$, proving $e_p(t\nu)K_b(t,\nu)=K_{-b}(t,-\nu)$; complex conjugation yields $\overline{K_b(-t,-\nu)}$. Substituting $x=-y$ in $K_b(t,-\nu)$ gives $\overline{K_b(t,\nu)}$. Combining these identities yields the last two equalities.

(ii) Substitute $x=\nu(z+1)/2$, which maps $\Fp\smallsetminus\{\pm1\}$ bijectively to $\Fp\smallsetminus\{0,\nu\}$ and sends $\phi_\nu(x)$ to $-\frac4{\nu(z^2-1)}$.

(iii) Reality of $\kappa_b(\tau)$ follows from $x\mapsto-x$. Write $K_b(t,\nu)=p^{-1/2}\sum_x f_b(x)\overline{f_b(x-\nu)}e_p(-tx)$, insert $f_b(x)=p^{-1/2}\sum_\sigma\kappa_b(\sigma)e_p(\sigma x)$, apply orthogonality in $x$, multiply by $e_p(2^{-1}t\nu)$, and shift $\sigma=\rho+2^{-1}t$.
\end{proof}

Let $\Kl_p(m,n)=\sum_{z\in\Fp^\times}e_p(mz+n/z)$ be the classical complete Kloosterman sum.

\begin{proposition}[Complete-frequency Gram correlation and energy]\label{prop:full-gram}
For $\nu_1,\nu_2\in\Fp^\times$, with $m=b/(\nu_2-\nu_1)$ when $\nu_1\ne\nu_2$,
\[
\sum_{t\in\Fp}K_b(t,\nu_1)\overline{K_b(t,\nu_2)}=\begin{cases}p-2,&\nu_1=\nu_2,\\ e_p(-2m)\Kl_p(m,m)+O(1),&\nu_1\ne\nu_2,\end{cases}
\]
so $\big|\sum_{t\in\Fp}K_b(t,\nu_1)\overline{K_b(t,\nu_2)}\big|\le2\sqrt p+2$ for $\nu_1\ne\nu_2$. Consequently, for every $|\alpha(\nu)|\le1$ supported on $0<|\nu|_p\le K<p/2$,
\[
\mathcal E_b(p,K;\alpha)=\sum_{t\in\Fp}\Big|\sum_{0<|\nu|_p\le K}\alpha(\nu)K_b(t,\nu)\Big|^2\ll pK+K^2\sqrt p.
\]
\end{proposition}

\begin{proof}
Orthogonality in $t$ collapses the sum to $\sum_{x\notin\{0,\nu_1,\nu_2\}}e_p\big(b(\frac1{x-\nu_2}-\frac1{x-\nu_1})\big)$. For $\nu_1\ne\nu_2$, the M\"obius map $z=(x-\nu_1)/(x-\nu_2)$ transforms the phase to $m(z-2+z^{-1})$ with at most two points deleted, and Weil's bound $|\Kl_p(m,m)|\le2\sqrt p$ applies. Expanding $\mathcal E_b(p,K;\alpha)$ gives $O(pK+K^2\sqrt p)$.
\end{proof}

\section{Unconditional lossless reductions: \texorpdfstring{\textsf{SC-RED}}{SC-RED} and \texorpdfstring{\textsf{SC-RED-CHAR}}{SC-RED-CHAR}}\label{sec:red}

Setting $\nu_1=\xi$ and $\nu_2=\xi-\lambda$ (so $\lambda=\nu_1-\nu_2$) reindexes $\mathscr S_{a,b,d_0}(K,H;\mathcal H)$ bijectively as
\begin{equation}\label{eq:reindex}
\mathscr S_{a,b,d_0}=\sum_{\substack{0<|\nu_1|_p<K,\ \nu_2\ne0\\ 0<|\nu_1-\nu_2|_p<H}}w_K(\nu_1)e_p\big((a-d_0)\nu_1\big)e_p(-a\nu_2)\sum_{t\in\Fp}D_{\mathcal H_{\nu_1-\nu_2}}(t)K_b(t,\nu_1)\overline{K_b(t,\nu_2)}.
\end{equation}
The lossless reduction uses a direct indicator decomposition of $D_{\mathcal H_\lambda}(t)$. In the low-frequency range $|t|_p\le T_0=\lfloor p/H\rfloor$, the target prefactor $p/T_0$ absorbs the factor $H$; at high frequencies, the kernel symmetry and Abel summation isolate the pure character sums. This is the proof used for both \textsf{(SC-RED)} and \textsf{(SC-RED-CHAR)}.

\begin{theorem}[Unconditional uniform SC reduction \textsf{(SC-RED)}]\label{thm:sc-red}
Assume $H,K\ge1$ with $K+H<p/4$, and set $T_0=\lfloor p/H\rfloor$. Then uniformly in $a,d_0\in\Fp$, $b\in\Fp^\times$, and the interval location $A\in\mathbb Z$,
\[
\big|\mathscr S_{a,b,d_0}(K,H;\mathcal H)\big|\ll(\log 2p)^2\sup_{\substack{T_0\le T\le p/2\\ \|\alpha\|_\infty\le1}}\frac pT\sum_{|t|_p\le T}\Big|\sum_{0<|\nu|_p<K+H}\alpha(\nu)K_{\pm b}(t,\nu)\Big|^2,
\]
where $\alpha$ is independent of $t$.
\end{theorem}

\begin{proof}
Split the $t$-sum in~\eqref{eq:reindex} into $|t|_p\le T_0$ (including $t=0$) and $T_0<|t|_p\le p/2$. Since $0<|\nu_1|<K$, $0<|\nu_2|<K+H$, and $1\le m<H$, for every $x\in\{1,\dots,m\}$ we have $|(\nu_1-\nu_2)-x|\le2(K+H)-3<p/2<p$. Hence congruence modulo $p$ coincides with integer equality, giving the exact finite-field Fourier expansion without wrap-around:
\begin{equation}\label{eq:ind-ft}
\mathbf 1_{1\le\nu_1-\nu_2\le m}=\frac1p\sum_{r\in\Fp}D_{[1,m]}(-r)e_p(r\nu_1)e_p(-r\nu_2),\qquad\frac1p\sum_{r\in\Fp}\big|D_{[1,m]}(-r)\big|\ll\log(2p),
\end{equation}
and symmetrically for $\mathbf 1_{1\le\nu_2-\nu_1\le m}$ upon replacing $(r,-r)$ by $(-r,r)$.

\emph{Low frequencies ($|t|_p\le T_0$).} For $0<\lambda<H$, directly from $\mathcal H_\lambda=[A+\lambda,A+H-1]$ we have
\[
D_{\mathcal H_\lambda}(t)=\sum_{h=A+\lambda}^{A+H-1}e_p(th)=\sum_{m=1}^{H-1}e_p\big(t(A+m)\big)\,\mathbf 1_{1\le\lambda\le m},
\]
and similarly $D_{\mathcal H_\lambda}(t)=\sum_{m=1}^{H-1}e_p\big(t(A+H-1-m)\big)\,\mathbf 1_{1\le-\lambda\le m}$ for $-H<\lambda<0$. Substituting~\eqref{eq:ind-ft} into both branches, taking absolute values over $m$ and $r$ (using $|e_p(t(A+m))|=1$), and applying Cauchy--Schwarz in $t$ yields
\[
\big|\mathscr S_{a,b,d_0}^{\mathrm{low}}\big|\ll H\log(2p)\sup_{\|\alpha\|_\infty\le1}\sum_{|t|_p\le T_0}\Big|\sum_{0<|\nu|_p<K+H}\alpha(\nu)K_b(t,\nu)\Big|^2.
\]
Since $H\asymp p/T_0$, this matches the claimed bound at $T=T_0$.

\emph{High frequencies ($T_0<|t|_p\le p/2$).} Partition $T_0<|t|_p\le p/2$ into $O(\log 2p)$ dyadic blocks $T<|t|_p\le\min(2T,p/2)$. For $0<\lambda<H$,
\[
D_{\mathcal H_\lambda}(t)=\frac{e_p(tA)}{1-e_p(t)}\big(e_p(t\lambda)-e_p(tH)\big),
\]
and symmetrically for $-H<\lambda<0$, with $|1-e_p(t)|^{-1}\ll p/T$. In the term carrying $e_p(t\lambda)=e_p(t\nu_1)e_p(-t\nu_2)$, Lemma~\ref{lem:kernel-ids}(i) absorbs the phase exactly:
\[
e_p(t\nu_1)K_b(t,\nu_1)\overline{e_p(t\nu_2)K_b(t,\nu_2)}=K_{-b}(t,-\nu_1)\overline{K_{-b}(t,-\nu_2)}.
\]
Expanding $\mathbf 1_{1\le\pm(\nu_1-\nu_2)<H}$ via~\eqref{eq:ind-ft} and applying Cauchy--Schwarz on each dyadic block yields the claim with total logarithmic cost $(\log 2p)^2$.
\end{proof}

Define the two-sided total variation of $w_K$ on $0<|\nu|<K$ by $V(w_K)=V_+(w_K)+V_-(w_K)$, where
\[
V_\pm(w_K)=|w_K(\pm(K-1))|+\sum_{M=1}^{K-2}|w_K(\pm M)-w_K(\pm(M+1))|.
\]
For the Fej\'er weight $w_K(\nu)=(1-|\nu|/K)_+$, one has $V_\pm(w_K)=1-1/K$ and $V(w_K)<2$.

\begin{theorem}[Unconditional character-structured reduction \textsf{(SC-RED-CHAR)}]\label{thm:sc-red-char}
Under the hypotheses of Theorem~\ref{thm:sc-red}, uniformly in $a,d_0\in\Fp$, $b\in\Fp^\times$, and $A\in\mathbb Z$,
\[
\big|\mathscr S_{a,b,d_0}(K,H;\mathcal H)\big|\ll V(w_K)\,(\log 2p)^2\sup_{\substack{T_0\le T\le p/2\\ 1\le M<K+H,\;\gamma\in\Fp}}\frac pT\,\mathcal E_{\mathrm{char}}(T,M;\pm b,\gamma).
\]
\end{theorem}

\begin{proof}
Follow the proof of Theorem~\ref{thm:sc-red} using~\eqref{eq:ind-ft}, retaining the explicit weights instead of passing to arbitrary $\|\alpha\|_\infty\le1$. On each frequency range $|t|_p\le T'$ ($T'=T_0$ at low frequencies and $T'=\min(2T,p/2)$ on each high-frequency dyadic block), Cauchy--Schwarz produces products of $\ell^2(|t|_p\le T')$ norms of
\[
F_{1,\gamma_1}(t)=\sum_{0<|\nu_1|<K}w_K(\nu_1)e_p(\gamma_1\nu_1)K_b(t,\nu_1),\qquad F_{2,\gamma_2}(t)=\sum_{0<|\nu_2|<K+H}e_p(\gamma_2\nu_2)K_b(t,\nu_2)
\]
(for $\gamma_1=a-d_0\pm r$, $\gamma_2=a\pm r$), together with their twisted counterparts $F_{1,\gamma_1}^{\mathrm{tw}}$, $F_{2,\gamma_2}^{\mathrm{tw}}$ in which $K_b(t,\nu_i)$ is multiplied by $e_p(t\nu_i)$.

Splitting $F_{2,\gamma_2}$ into $\nu_2\in[1,K+H-1]$ and $\nu_2=-\mu$ ($\mu\in[1,K+H-1]$) and invoking $K_b(t,-\mu)=\overline{K_b(t,\mu)}$ from Lemma~\ref{lem:kernel-ids}(i) gives
\[
F_{2,\gamma_2}(t)=S_{b,\gamma_2}(t;K+H-1)+\overline{S_{b,\gamma_2}(t;K+H-1)},
\]
whence $\|F_{2,\gamma_2}\|_{\ell^2(|t|_p\le T')}\le2\,\mathcal E_{\mathrm{char}}(T',K+H-1;b,\gamma_2)^{1/2}$. Likewise, Lemma~\ref{lem:kernel-ids}(i) gives $e_p(t\nu)K_b(t,\nu)=\overline{K_{-b}(t,\nu)}$ and $e_p(-t\mu)K_b(t,-\mu)=K_{-b}(t,\mu)$, giving
\[
F_{2,\gamma_2}^{\mathrm{tw}}(t)=\overline{S_{-b,-\gamma_2}(t;K+H-1)}+S_{-b,-\gamma_2}(t;K+H-1).
\]

For $F_{1,\gamma_1}$, Abel summation on the positive half-interval gives
\[
\sum_{\nu=1}^{K-1}w_K(\nu)e_p(\gamma_1\nu)K_b(t,\nu)=w_K(K-1)S_{b,\gamma_1}(t;K-1)+\sum_{M=1}^{K-2}\big(w_K(M)-w_K(M+1)\big)S_{b,\gamma_1}(t;M),
\]
Minkowski's inequality therefore bounds its $\ell^2(|t|_p\le T')$ norm by
\[
V_+(w_K)\max_{1\le M<K}
\mathcal E_{\mathrm{char}}(T',M;b,\gamma_1)^{1/2}.
\]
The negative half-interval is treated in the same way, using Lemma~\ref{lem:kernel-ids}(i), and contributes at most
\[
V_-(w_K)\max_{1\le M<K}
\mathcal E_{\mathrm{char}}(T',M;b,\gamma_1)^{1/2}.
\]
The same argument applies to $F_{1,\gamma_1}^{\mathrm{tw}}$ after replacing $(b,\gamma_1)$ by $(-b,-\gamma_1)$. Combining the blocks and using $p/T\le2p/T'$ completes the proof.
\end{proof}

\section{Localized energy, central layer, and long-frequency closure}\label{sec:loc}

Let $W\colon\mathbb R\to[0,\infty)$ be a fixed even smooth bump supported in $(-2,2)$ with $W(x)\ge1$ for $|x|\le1$. For $1\le T<p/4$, set $w_T(t)=W(t/T)$ on least-absolute representatives and $\widehat w_T(s)=p^{-1}\sum_{t\in\Fp}w_T(t)e_p(-ts)$. Then $\widehat w_T$ is real and even, $|\widehat w_T(s)|\le4\|W\|_\infty T/p\ll_W T/p$ uniformly for all $s\in\Fp$, $|\widehat w_T(s)|\ll_{A,W}\frac Tp\big(1+\frac{T|s|_p}p\big)^{-A}$, and $\sum_s|\widehat w_T(s)|\ll_W1$. Define
\[
\begin{aligned}
\mathcal E_b(T,K;\alpha)
&=\sum_{|t|_p\le T}
  \Big|\sum_{0<|\nu|_p\le K}\alpha(\nu)K_b(t,\nu)\Big|^2,\\
\mathcal E_{b,w}(T,K;\alpha)
&=\sum_{t\in\Fp}w_T(t)
  \Big|\sum_{0<|\nu|_p\le K}\alpha(\nu)K_b(t,\nu)\Big|^2.
\end{aligned}
\]
and the four-pole correlation
\[
C_b(s;\nu_1,\nu_2)=\sum_{\substack{x\notin\{0,\nu_2\}\\ x+s\notin\{0,\nu_1\}}}e_p\big(b(\phi_{\nu_1}(x+s)-\phi_{\nu_2}(x))\big).
\]
By construction, $\mathcal E_b(T,K;\alpha)\le\mathcal E_{b,w}(T,K;\alpha)$.

\begin{proposition}[Smoothed four-pole expansion, central layer, and long-frequency closure]\label{prop:smooth-corr}
Let $p>3$ be prime.
\begin{enumerate}[(i)]
\item \emph{Exact expansion:}
\[
\mathcal E_{b,w}(T,K;\alpha)=\sum_{s\in\Fp}\widehat w_T(s)\sum_{0<|\nu_1|_p,|\nu_2|_p\le K}\alpha(\nu_1)\overline{\alpha(\nu_2)}\,C_b(s;\nu_1,\nu_2).
\]
\item \emph{Central layer ($s=0$):} The $s=0$ contribution is $O\big(\frac Tp(Kp+K^2\sqrt p)\big)$, which is $O(TK)$ for $K\asymp\sqrt p$ and every $T\ge1$.
\item \emph{Nonzero shifts:} For $s,\nu_1,\nu_2\in\Fp^\times$, $C_b(s;\nu_1,\nu_2)=C_{b/s}(1;\nu_1/s,\nu_2/s)$ and $|C_b(s;\nu_1,\nu_2)|\ll\sqrt p$.
\item \emph{Long-frequency closure:} If $N=K+H\le C\sqrt p$ and $N<p/2$, then for every fixed $c>0$, every $T\in[cp,p/2]$, every $b\in\Fp^\times$, and every $\|\alpha\|_\infty\le1$,
\[
\mathcal E_{\pm b}(T,N;\alpha)\ll_{c,C}TN,
\]
with no $p^\varepsilon$ loss.
\end{enumerate}
\end{proposition}

\begin{proof}
(i) Expand the square in $\mathcal E_{b,w}$, sum over $t$ to get $p\widehat w_T(x-y)$, and set $s=x-y$. (ii) Follows from Proposition~\ref{prop:full-gram} and $|\widehat w_T(0)|\ll T/p$. (iii) Substitute $x=sy$ for homogeneity. The rational phase $\frac1{x+s}-\frac1{x+s-\nu_1}-\frac1x+\frac1{x-\nu_2}$ has positive poles $\{-s,\nu_2\}$ and negative poles $\{\nu_1-s,0\}$; these cannot coincide when $s,\nu_1,\nu_2\ne0$, and same-sign coincidences have residue $\pm2\not\equiv0\pmod p$ ($p>3$), so Weil's bound gives $O(\sqrt p)$. (iv) By positivity and Proposition~\ref{prop:full-gram}, $\mathcal E_{\pm b}(T,N;\alpha)\le\mathcal E_{\pm b}(p,N;\alpha)\ll pN+N^2\sqrt p\ll_CpN\ll_{c,C}TN$.
\end{proof}

Writing $\omega_T(s)=\frac pT\widehat w_T(s)$, $c_b=p^{-1/2}C_b$, and setting
\[
\mathfrak O_b(T,K;\alpha)=\sum_{s\in\Fp^\times}\omega_T(s)\sum_{0<|\nu_1|_p,|\nu_2|_p\le K}\alpha(\nu_1)\overline{\alpha(\nu_2)}c_b(s;\nu_1,\nu_2),
\]
the remaining arbitrary-weight off-diagonal obligation on the short and intermediate range $p/H\le T\ll p$ ($K\asymp\sqrt p$) is
\begin{equation}\label{eq:sc-od}
\sup_{b\in\Fp^\times}\sup_{\|\alpha\|_\infty\le1}\big|\mathfrak O_b(T,K;\alpha)\big|\ll_\varepsilon K\sqrt p\,p^\varepsilon\quad\Longleftrightarrow\quad\sup_{b,\alpha}\mathcal E_b(T,K;\alpha)\ll_\varepsilon TKp^\varepsilon.
\end{equation}
We refer to~\eqref{eq:sc-od} as \textsf{(SC-OD)}. Taking absolute values with $|c_b|\ll1$ yields only $O(K^2p/T)$, which at $T\asymp K\asymp\sqrt p$ is $O(p^{3/2})$---short by $p^{1/2}$.

\section{Character-structured energy, four-pole anatomy, and the \texorpdfstring{$p^{7/4}$}{p\^{}7/4} break}\label{sec:char}

By Theorem~\ref{thm:sc-red-char}, controlling $\mathscr S_{a,b,d_0}$ for bounded-variation weights $w_K$ reduces to the character-structured energy $\mathcal E_{\mathrm{char}}(T,M;b,\gamma)$. For $1\le M<p$ and $\gamma\in\Fp$, set
\[
U_{\gamma,b}(y;M)=\sum_{\nu=1}^M e_p(\gamma\nu)f_b(y+\nu),\qquad g_{b,\gamma,M}(x)=f_b(x)U_{\gamma,b}(-x;M),
\]
and write $B_T=\{t\in\Fp:|t|_p\le T\}$ with $L_T=|B_T|$.

\begin{proposition}[Fourier identity, optimal $\gamma$-average, and uniform full energy]\label{prop:char-basic}
For every prime $p>3$, $b\in\Fp^\times$, $\gamma\in\Fp$, $1\le T\le p/2$, and $1\le M<p$:
\begin{enumerate}[(i)]
\item $S_{b,\gamma}(t;M)=\widehat g_{b,\gamma,M}(t)$ and $\mathcal E_{\mathrm{char}}(T,M;b,\gamma)=\sum_{t\in B_T}|\widehat g_{b,\gamma,M}(t)|^2$.
\item $\frac1p\sum_{\gamma\in\Fp}\mathcal E_{\mathrm{char}}(T,M;b,\gamma)=\sum_{\nu=1}^M\sum_{t\in B_T}|K_b(t,\nu)|^2\le16L_TM$.
\item $\frac1p\sum_{\gamma\in\Fp}\sum_{t\in\Fp}|\widehat g_{b,\gamma,M}(t)|^2=M(p-2)$, while uniformly in $\gamma$ one has $\mathcal E_{\mathrm{char}}(T,M;b,\gamma)\le\sum_{t\in\Fp}|\widehat g_{b,\gamma,M}(t)|^2\le4pM$.
\end{enumerate}
\end{proposition}

\begin{proof}
(i) Since $\overline{f_b(x-\nu)}=f_b(\nu-x)$ for every $x\in\Fp$ and $\nu\in\Fp^\times$, we have $K_b(t,\nu)=p^{-1/2}\sum_x f_b(x)f_b(\nu-x)e_p(-tx)$, and interchanging the sums over $\nu$ and $x$ gives $S_{b,\gamma}(t;M)=\widehat g_{b,\gamma,M}(t)$.

(ii) Orthogonality in $\gamma$ gives the identity; $|K_b(t,\nu)|\le4$ for $t\ne0$ (Theorem~\ref{thm:geo-sl4}(i)) and $|K_b(0,\nu)|\le3$ (Proposition~\ref{prop:full-gram}).

(iii) By Parseval, $\sum_t|\widehat g|^2=\sum_x|f_b(x)|^2|U_{\gamma,b}(-x;M)|^2$, whose $\gamma$-average is $M(p-2)$. Putting $\tilde a_\gamma(z)=e_p(\gamma z)\mathbf 1_{[1,M]}(z)$ and $\check f_b(z)=f_b(-z)$, we have $U_{\gamma,b}(-x;M)=(\tilde a_\gamma*\check f_b)(x)$ and $|\widehat{\check f_b}(t)|\le2$ everywhere, so Parseval gives $\sum_t|\widehat g|^2\le p\sum_t|\widehat{\tilde a_\gamma}(t)|^2|\widehat{\check f_b}(t)|^2\le4p\|\tilde a_\gamma\|_2^2=4pM$.
\end{proof}

Define the smoothed character energy and subdiagonal difference sums for $1\le T<p/4$ and $0<|d|<M$:
\[
\begin{aligned}
\mathcal E_{\mathrm{char},w}(T,M;b,\gamma)
&=\sum_{t\in\Fp}w_T(t)\big|S_{b,\gamma}(t;M)\big|^2,\\
Q_{b,w,T,M}(d)
&=\sum_{h\in[1,M]_d}\sum_{t\in\Fp}
  w_T(t)K_b(t,h)\overline{K_b(t,h-d)}.
\end{aligned}
\]
where
\[
[1,M]_d=\{h\in[1,M]:h-d\in[1,M]\}.
\]
The diagonal term satisfies $D_{b,w,T,M}\ll TM$, and
\[
\mathcal E_{\mathrm{char},w}
=D_{b,w,T,M}+2\operatorname{Re}
\sum_{d=1}^{M-1}e_p(\gamma d)Q_{b,w,T,M}(d).
\]

\begin{theorem}[Explicit expansion of $Q_{b,w,T,M}(d)$ and exact self-duality]\label{thm:char-self-dual}
Let $p>3$ be prime, $b\in\Fp^\times$, $\gamma\in\Fp$, $1\le T<p/4$, and $1\le M\le C\sqrt p$ with $M<p/2$. Set $\mathcal H_d=[1,M]_d$ and $\omega_T(s)=\frac pT\widehat w_T(s)$.
\begin{enumerate}[(i)]
\item For every $0<|d|<M$,
\[
\begin{aligned}
Q_{b,w,T,M}(d)&=\widehat w_T(0)\sum_{h\in\mathcal H_d}C_b(0;h,h-d)+\widehat w_T(d)\sum_{h\in\mathcal H_d}C_b(d;h,h-d)\\
&\quad+\frac Tp\sum_{\substack{s\in\Fp^\times\\ s\ne d}}\omega_T(s)\sum_{r\in\Fp}D_{\mathcal H_d}(r)\,K_b(r,s)\overline{K_b(r,s-d)}.
\end{aligned}
\]
\item The two degenerate shift layers $s=0$ and $s=d$ contribute at most $O(TM^2/\sqrt p)=O_C(TM)$ after summing over $0<|d|<M$.
\item Consequently, the smoothed character energy obeys the exact self-duality identity
\[
\begin{aligned}
\mathcal E_{\mathrm{char},w}(T,M;b,\gamma)
={}&O_C(TM)+\frac Tp\sum_{s\in\Fp^\times}\omega_T(s)
  \sum_{\substack{0<|d|<M\\ s-d\ne0}}e_p(\gamma d)\\[-1mm]
&\qquad\times\sum_{r\in\Fp}D_{[1,M]_d}(r)
  K_b(r,s)\overline{K_b(r,s-d)}.
\end{aligned}
\]
\end{enumerate}
\end{theorem}

\begin{proof}
(i) By Proposition~\ref{prop:smooth-corr}(i), $Q_{b,w,T,M}(d)=\sum_{s\in\Fp}\widehat w_T(s)\sum_{h\in\mathcal H_d}C_b(s;h,h-d)$. Separate $s=0$ and $s=d$. For $s\in\Fp\smallsetminus\{0,d\}$ and $h\in\mathcal H_d$, substituting $y=x+s$ gives the exact phase factorization $\phi_s(y)-\phi_{s-d}(y-h)$ with excluded set $\{0,s\}\cup\{h,h+s-d\}$. Setting $V_{b,u}(y)=e_p(b\phi_u(y))\mathbf 1_{y\notin\{0,u\}}$ (whose unitary transform is $\widehat V_{b,u}(r)=K_b(r,u)$), Parseval in $y\in\Fp$ yields $C_b(s;h,h-d)=\sum_{r\in\Fp}K_b(r,s)\overline{K_b(r,s-d)}e_p(rh)$. Summing over $h\in\mathcal H_d$ gives~(i).

(ii) At $s=0$, $|C_b(0;h,h-d)|\le2\sqrt p+2$ by Proposition~\ref{prop:full-gram}. At $s=d\ne0$, the two middle poles $x+d-h=x-(h-d)$ cancel identically, leaving $\sum_{x\notin\{0,-d,h-d\}}e_p\big(b(\frac1{x+d}-\frac1x)\big)$, which also has modulus at most $2\sqrt p+2$ by Proposition~\ref{prop:full-gram}. Using $|\widehat w_T(0)|,|\widehat w_T(d)|\ll T/p$ and $\sum_{0<|d|<M}|\mathcal H_d|=M(M-1)$ yields~(ii). Combining~(i), (ii), and $D_{b,w,T,M}\ll TM$ proves~(iii).
\end{proof}

We further close the $r=0$ layer in Theorem~\ref{thm:char-self-dual}(iii) and express the $r\ne0$ remainder in terms of shifted character-structured dipole sums.

\begin{proposition}[Closure of the $r=0$ layer and shifted-interval decomposition]\label{prop:char-r0}
Let $p>3$ be prime, $b\in\Fp^\times$, $\gamma\in\Fp$, and $1\le M\le C\sqrt p$ with $M<p/2$. Assume $c_0\sqrt p\le T<p/4$. Define
\[
\mathcal Q_b(\gamma)=\frac Tp\sum_{s\in\Fp^\times}\omega_T(s)
\sum_{\substack{1\le d<M\\d\ne s}}e_p(\gamma d)
\sum_{r\in\Fp}D_{[d+1,M]}(r)
K_b(r,s)\overline{K_b(r,s-d)}.
\]
Then $\mathcal E_{\mathrm{char},w}=2\operatorname{Re}\mathcal Q_b(\gamma)+O_C(TM)$. For $s\in\Fp^\times$, put
\[
J_s=[s-M+1,s-1]\smallsetminus\{0\},
\qquad
S_{b,\beta}(r;J_s)=\sum_{\nu\in J_s}e_p(\beta\nu)K_b(r,\nu).
\]
The $r=0$ layer contributes $O(M^2)=O_{C,c_0}(TM)$ unconditionally, and
\[
\mathcal Q_b(\gamma)=O_{C,c_0}(TM)+\mathfrak B_1-\mathfrak B_2,
\]
where
\[
\begin{aligned}
\mathfrak B_1&=\frac Tp\sum_{s\in\Fp^\times}\omega_T(s)e_p(\gamma s)\sum_{r\in\Fp^\times}\frac{e_p(r(M+1))}{e_p(r)-1}\,K_b(r,s)\overline{S_{b,\gamma}(r;J_s)},\\
\mathfrak B_2&=\frac Tp\sum_{s\in\Fp^\times}\omega_T(s)e_p(\gamma s)\sum_{r\in\Fp^\times}\frac{e_p(r(s+1))}{e_p(r)-1}\,K_b(r,s)\overline{S_{b,\gamma+r}(r;J_s)}.
\end{aligned}
\]
\end{proposition}

\begin{proof}
For $r=0$, $D_{[d+1,M]}(0)=M-d$, $|K_b(0,u)|\le3$, and $\sum_{s\ne0}|\omega_T(s)|\ll_W p/T$, so the $r=0$ layer is $O_W(\frac Tp\cdot\frac pT\cdot M^2)=O_W(M^2)$; since $M\le C\sqrt p\le(C/c_0)T$, we have $M^2\ll_{C,c_0}TM$. For $r\ne0$, insert $D_{[d+1,M]}(r)=\frac{e_p(r(M+1))-e_p(r(d+1))}{e_p(r)-1}$ and substitute $\nu=s-d\in J_s$.
\end{proof}

Expanding the dipole kernels $K_b(r,s)$ and $\overline{K_b(r,\nu)}$ inside $\mathfrak B_1$ and $\mathfrak B_2$ of Proposition~\ref{prop:char-r0} gives the five-variable oscillatory representations
\begin{equation}\label{eq:B12-fivevar}
\mathfrak B_j=\frac T{p^2}\sum_{s\in\Fp^\times}\omega_T(s)\sum_{\nu\in J_s}\sum_{x\in\Fp\smallsetminus\{0,s\}}\sum_{y\in\Fp\smallsetminus\{0,\nu\}}\sum_{r\in\Fp^\times}\frac{e_p\big(\Phi_j(x,s,y,\nu,r)\big)}{e_p(r)-1}\qquad(j=1,2),
\end{equation}
with coupled rational-linear phases
\begin{equation}\label{eq:Phi12-def}
\begin{aligned}
\Phi_1(x,s,y,\nu,r)&=b\Big(\frac1x-\frac1{x-s}-\frac1y+\frac1{y-\nu}\Big)+r(y-x+M+1)+\gamma(s-\nu),\\
\Phi_2(x,s,y,\nu,r)&=b\Big(\frac1x-\frac1{x-s}-\frac1y+\frac1{y-\nu}\Big)+r(y-x-\nu+s+1)+\gamma(s-\nu).
\end{aligned}
\end{equation}
We now determine the exact five-variable Hessians of $\Phi_1$ and $\Phi_2$, show that both rank-drop loci are disjoint from the critical sets, and close their contributions uniformly in $b\in\Fp^\times$ and $\gamma\in\Fp$ without averaging.

\begin{theorem}[Hessian rank-drop loci and uniform closure of $\mathcal D_1,\mathcal D_2$]\label{thm:hessian-degen}
Assume the hypotheses of Proposition~\ref{prop:char-r0}. Ordering the five variables as $(x,s,y,\nu,r)$ on the summation domain $s,r\ne0$, $\nu\in J_s$, $x\notin\{0,s\}$, $y\notin\{0,\nu\}$, let $H_1=\nabla^2\Phi_1$ and $H_2=\nabla^2\Phi_2$.
\begin{enumerate}[(i)]
\item \emph{Exact Hessian determinants and rank-drop loci:}
\[
\det H_1=-\frac{8b^3(x^3-y^3)}{x^3(x-s)^3y^3(y-\nu)^3},\qquad\det H_2=-\frac{8b^3\big((y-\nu)^3-(x-s)^3\big)}{x^3(x-s)^3y^3(y-\nu)^3}.
\]
Hence the exact Hessian degeneracy loci are $\mathcal D_1:\,x^3=y^3$ and $\mathcal D_2:\,(x-s)^3=(y-\nu)^3$.
\item \emph{Absence of critical points and third directional derivatives:} One has
\[
\Crit(\Phi_1)\cap\mathcal D_1=\varnothing,\qquad\Crit(\Phi_2)\cap\mathcal D_2=\varnothing.
\]
On $\mathcal D_1$ ($y=\zeta x$, $\zeta^3=1$), the kernel vector $v_1=(q,q,q,q,1)$ with $q=x^3/(2b)$ satisfies $H_1v_1=0$ and $D^3\Phi_1(v_1,v_1,v_1)=\frac{3\zeta^2(1-\zeta)x^5}{4b^2}$. On $\mathcal D_2$ ($Y=\zeta X$ with $X=x-s$, $Y=y-\nu$, $\zeta^3=1$), the kernel vector $v_2=(0,q,0,q,1)$ with $q=X^3/(2b)$ satisfies $H_2v_2=0$ and $D^3\Phi_2(v_2,v_2,v_2)=\frac{3X^5}{4b^2}(\zeta^{-1}-1)$.
\item \emph{Uniform closure of $\mathcal D_1$ and $\mathcal D_2$:} Let $\mathfrak B_{1,\mathcal D_1}$ and $\mathfrak B_{2,\mathcal D_2}$ denote the restrictions of~\eqref{eq:B12-fivevar} to $\mathcal D_1$ and $\mathcal D_2$, respectively. Uniformly in $b\in\Fp^\times$ and $\gamma\in\Fp$,
\[
\big|\mathfrak B_{1,\mathcal D_1}\big|+\big|\mathfrak B_{2,\mathcal D_2}\big|\ll_W M\sqrt p\log(2p)\ll_{c_0,W}TM\log(2p).
\]
\end{enumerate}
\end{theorem}

\begin{proof}
(i) Set $A(x,s)=\frac1x-\frac1{x-s}$ and $B(y,\nu)=\frac1y-\frac1{y-\nu}$. The $2\times2$ Hessian block $M_A=\nabla^2 A$ has entries $A_{xx}=2x^{-3}-2(x-s)^{-3}$, $A_{xs}=2(x-s)^{-3}$, $A_{ss}=-2(x-s)^{-3}$, so $\det M_A=-4x^{-3}(x-s)^{-3}$ and
\[
M_A^{-1}=\frac12\begin{pmatrix}x^3&x^3\\ x^3&x^3-(x-s)^3\end{pmatrix}.
\]
Similarly $M_B=\nabla^2 B$ has $\det M_B=-4y^{-3}(y-\nu)^{-3}$. Writing $H_j=\left(\begin{smallmatrix}D&u_j\\ u_j^{\mathsf T}&0\end{smallmatrix}\right)$ with $D=\operatorname{diag}(bM_A,-bM_B)$, $u_1=(-1,0,1,0)^{\mathsf T}$ and $u_2=(-1,1,1,-1)^{\mathsf T}$, the Schur complement formula $\det H_j=-(\det D)\,u_j^{\mathsf T}D^{-1}u_j$ with $\det D=16b^4x^{-3}(x-s)^{-3}y^{-3}(y-\nu)^{-3}$ yields
\[
u_1^{\mathsf T}D^{-1}u_1=\frac{x^3-y^3}{2b},\qquad u_2^{\mathsf T}D^{-1}u_2=\frac{(y-\nu)^3-(x-s)^3}{2b},
\]
giving the stated formulas for $\det H_1$ and $\det H_2$.

(ii) For $\Phi_1$, $\partial_s\Phi_1=\partial_\nu\Phi_1=0$ gives $(x-s)^{-2}=\gamma/b=(y-\nu)^{-2}$, so $(x-s)^2=(y-\nu)^2$. Adding $\partial_x\Phi_1=0$ and $\partial_y\Phi_1=0$ then forces $x^{-2}=y^{-2}$, hence $x^2=y^2$. Together with $x^3=y^3$ ($x,y\ne0$) this forces $y/x=1$, i.e.\ $x=y$. Substituting $x=y$ into $\partial_r\Phi_1=y-x+M+1=0$ gives $M+1\equiv0\pmod p$, impossible since $1\le M<p/2$. For $\Phi_2$, putting $X=x-s$ and $Y=y-\nu$, $\partial_s\Phi_2=\partial_\nu\Phi_2=0$ gives $X^{-2}=(\gamma+r)/b=Y^{-2}$, so $X^2=Y^2$. Combined with $X^3=Y^3$ this forces $X=Y$, whence $\partial_r\Phi_2=Y-X+1=0$ gives $1\equiv0\pmod p$, a contradiction.

For the kernel vectors, $D^{-1}u_1=(x^3/(2b),x^3/(2b),y^3/(2b),y^3/(2b))^{\mathsf T}$, so on $\mathcal D_1$ ($y=\zeta x$, $q=x^3/(2b)$) we have $H_1v_1=0$ for $v_1=(q,q,q,q,1)^{\mathsf T}$. Along $v_1$ both $x-s$ and $y-\nu$ remain constant, so
\[
\begin{aligned}
D^3\Phi_1(v_1,v_1,v_1)
&=b\left.\frac{d^3}{d\tau^3}\right|_{\tau=0}
  \left(\frac1{x+\tau q}-\frac1{y+\tau q}\right)\\
&=6bq^3\left(\frac1{y^4}-\frac1{x^4}\right)\\
&=\frac{3x^9}{4b^2}
  \left(\frac1{\zeta x^4}-\frac1{x^4}\right)
 =\frac{3\zeta^2(1-\zeta)x^5}{4b^2}.
\end{aligned}
\]
Similarly, on $\mathcal D_2$ ($Y=\zeta X$, $q=X^3/(2b)$), $v_2=(0,q,0,q,1)^{\mathsf T}$ satisfies $H_2v_2=0$; along $v_2$ both $x$ and $y$ remain constant while $x-s$ and $y-\nu$ shift by $-\tau q$, giving $D^3\Phi_2(v_2,v_2,v_2)=6bq^3(Y^{-4}-X^{-4})=\frac{3X^5}{4b^2}(\zeta^{-1}-1)$.

(iii) For $L\in\Fp$, set $F_p(L)=\sum_{r\in\Fp^\times}\frac{e_p(rL)}{e_p(r)-1}$ and $f_p(L)=p^{-1}F_p(L)$. Pairing $r$ with $-r$ yields $F_p(0)=-(p-1)/2$, and $F_p(L)-F_p(L-1)=\sum_{r\in\Fp^\times}e_p(r(L-1))$ equals $p-1$ at $L=1$ and $-1$ for $L\ne1$; hence $F_p(L)=(p+1)/2-L$ for $1\le L\le p-1$, and in particular $|f_p(L)|\le1/2$. The Fourier expansion $f_p(L)=\sum_{k\in\Fp^\times}\widehat f_p(k)e_p(kL)$ has exact coefficients $\widehat f_p(k)=\frac1{p(e_p(k)-1)}$ ($k\ne0$) and $\widehat f_p(0)=0$, so
\[
\|\widehat f_p\|_{\ell^1(\Fp)}=\frac1p\sum_{k=1}^{p-1}\frac1{2|\sin(\pi k/p)|}\ll\log(2p).
\]
Consequently, for any rational function $R(x)\in\Fp(x)$ of bounded degree having at least one simple pole with nonzero residue, Weil's bound on $bR(x)+kax$ ($b\in\Fp^\times$, uniform in $k,a\in\Fp$) gives the weighted estimate
\begin{equation}\label{eq:weighted-weil}
\Big|\sum_{x\notin\Pole(R)}f_p(ax+c_0)\,e_p(bR(x))\Big|\le\sum_{k\in\Fp^\times}|\widehat f_p(k)|\Big|\sum_{x\notin\Pole(R)}e_p\big(bR(x)+kax\big)\Big|\ll_R\sqrt p\log(2p).
\end{equation}

On $\mathcal D_1$, each branch $y=\zeta x$ ($\zeta\in\mu_3(\Fp)$, at most $3$ branches) turns the $r$-sum in~\eqref{eq:B12-fivevar} into $p\,f_p\big((\zeta-1)x+M+1\big)$, leaving the rational phase $R_{1,\zeta}(x;s,\nu)=\frac1x-\frac1{x-s}-\frac1{\zeta x}+\frac1{\zeta x-\nu}$. For $\zeta=1$, $R_{1,1}(x;s,\nu)=-\frac1{x-s}+\frac1{x-\nu}$ has two distinct simple poles $s\ne\nu$ (since $\nu\in J_s=[s-M+1,s-1]\smallsetminus\{0\}$ and $M<p/2$, so $s-\nu\in[1,M-1]\not\equiv0\pmod p$), with one extra deleted point $x=0$ contributing $O(|f_p(M+1)|)=O(1)$. For $\zeta\ne1$, $x=0$ is a simple pole of residue $1-\zeta^{-1}\ne0$ (as $s,\nu\ne0$). Applying~\eqref{eq:weighted-weil} to every branch yields
\[
\big|\mathfrak B_{1,\mathcal D_1}\big|\ll\frac Tp\Big(\sum_{s\in\Fp^\times}|\omega_T(s)|\Big)\cdot M\cdot\sqrt p\log(2p)\ll_W M\sqrt p\log(2p)\ll_{c_0,W}TM\log(2p),
\]
using $|J_s|\le M$, $\sum_s|\omega_T(s)|\ll_W p/T$, and $T\ge c_0\sqrt p$.

On $\mathcal D_2$, each branch $y=\nu+\zeta(x-s)$ ($\zeta\in\mu_3(\Fp)$) turns the $r$-sum into $p\,f_p\big((\zeta-1)(x-s)+1\big)$, with rational phase $R_{2,\zeta}(x;s,\nu)=\frac1x-\frac1{x-s}-\frac1{\nu+\zeta(x-s)}+\frac1{\zeta(x-s)}$. For $\zeta=1$, $R_{2,1}(x;s,\nu)=\frac1x-\frac1{x-s+\nu}$ has two distinct simple poles $0$ and $s-\nu\ne0$, with one extra deleted point $x=s$ contributing $O(1)$. For $\zeta\ne1$, $x=s$ is a simple pole of residue $\zeta^{-1}-1\ne0$ (since $s,\nu\ne0$). Applying~\eqref{eq:weighted-weil} and summing over $\zeta,\nu,s$ yields $|\mathfrak B_{2,\mathcal D_2}|\ll_W M\sqrt p\log(2p)\ll_{c_0,W}TM\log(2p)$.
\end{proof}

\begin{remark}\label{rem:hessian-reg-equiv}
Writing $\mathfrak B_{\mathrm{reg}}=\mathfrak B_{1,\mathrm{reg}}-\mathfrak B_{2,\mathrm{reg}}$ for the complementary nondegenerate Hessian loci $x^3\ne y^3$ and $(x-s)^3\ne(y-\nu)^3$, Theorem~\ref{thm:hessian-degen}(iii) shows that the uniform \textsf{(CHAR-OD)} obligation $\sup_{b\ne0,\gamma}|\mathfrak B_1-\mathfrak B_2|\ll_\varepsilon TMp^\varepsilon$ is logically equivalent to $\sup_{b\ne0,\gamma}|\mathfrak B_{\mathrm{reg}}|\ll_\varepsilon TMp^\varepsilon$. On the other hand, expanding $f_p(L)=\sum_{k\in\Fp^\times}\widehat f_p(k)e_p(kL)$ in the full sum $\mathfrak B_1-\mathfrak B_2$ (retaining $\mathcal D_1,\mathcal D_2$ so that $x$ and $y$ factor cleanly) produces the exact three-parameter bilinear form
\begin{equation}\label{eq:B1-minus-B2}
\begin{aligned}
\mathfrak B_1-\mathfrak B_2&=T\sum_{s\in\Fp^\times}\omega_T(s)\sum_{\nu\in J_s}e_p\big(\gamma(s-\nu)\big)\\
&\quad\times\sum_{k\in\Fp^\times}\widehat f_p(k)\,K_b(k,s)\overline{K_b(k,\nu)}\Big[e_p\big(k(M+1)\big)-e_p\big(k(s+1-\nu)\big)\Big],
\end{aligned}
\end{equation}
whose trivial Weil estimate $|K_b|\le4$ gives $O_W(pM\log 2p)$---short of $TMp^\varepsilon$ by $p^{1/2}$ at $T\asymp M\asymp\sqrt p$.
\end{remark}

\subsection{Four-Kloosterman identity, unconditional long-shell savings, and global quasi-orthogonality}

To analyze the correlation $\mathfrak B_1-\mathfrak B_2$ in~\eqref{eq:B1-minus-B2} without averaging over $b$ or $\gamma$, we recall from Lemma~\ref{lem:kernel-ids}(iii) the real normalized Kloosterman sum
\[
\kappa_b(\tau)=p^{-1/2}\sum_{x\in\Fp^\times}e_p(b/x-\tau x)\in\mathbb R\qquad(\tau\in\Fp),
\]
which satisfies $|\kappa_b(\tau)|\le2$ by Weil's bound, and define the shifted Kloosterman product and combined sawtooth coefficient
\[
A_{b,k}(u):=\kappa_b(u)\kappa_b(u+k),\qquad c_p(k):=\widehat f_p(k)\bigl(e_p(k(M+1))+1\bigr)\qquad(k\in\Fp^\times,\ u\in\Fp),
\]
where $\widehat f_p(k)=\frac1{p(e_p(k)-1)}$ as in Theorem~\ref{thm:hessian-degen}(iii).

\begin{proposition}[Four-Kloosterman identity and diagonal absorption]\label{prop:four-kloosterman}
Under the hypotheses of Proposition~\ref{prop:char-r0}, one has the exact decomposition
\begin{equation}\label{eq:four-kloosterman-id}
\mathfrak B_1-\mathfrak B_2=\sum_{k\in\Fp^\times}c_p(k)\sum_{u,v\in\Fp}w_T(u-v)\,D_{[1,M-1]}(\gamma+v)\,A_{b,k}(u)A_{b,k}(v)+O_W\bigl(T(\log 2p)^2\bigr),
\end{equation}
uniformly in $b\in\Fp^\times$ and $\gamma\in\Fp$. Moreover, the diagonal contribution $u=v$ in~\eqref{eq:four-kloosterman-id} is unconditionally bounded by
\begin{equation}\label{eq:four-kloosterman-diag}
\Biggl|\sum_{k\in\Fp^\times}c_p(k)\sum_{v\in\Fp}w_T(0)\,D_{[1,M-1]}(\gamma+v)\,A_{b,k}(v)^2\Biggr|\ll_W p(\log 2p)^2,
\end{equation}
which is $O_W(TM(\log 2p)^2)$ at the critical scale $T\asymp M\asymp\sqrt p$, uniformly in $b\in\Fp^\times$ and $\gamma\in\Fp$.
\end{proposition}

\begin{proof}
For every $b,k\in\Fp^\times$ and $\beta\in\Fp$, substituting $y=x-s$ ($s=x-y$) into the definition of $K_b(k,s)$ maps $(s,x)$ bijectively to $(x,y)\in(\Fp^\times)^2$ with $x\ne y$ and splits the phase as $(b/x-(k-\beta)x)+(-b/y-\beta y)$. Adding and subtracting the diagonal $x=y\in\Fp^\times$ (whose sum is $\sum_{x\in\Fp^\times}e_p(-kx)=-1$ since $k\ne0$) and substituting $z=-y$ gives the exact real-valued evaluation
\begin{equation}\label{eq:cb-eval}
\mathcal C_b(k,\beta):=\sum_{s\in\Fp^\times}e_p(\beta s)\,K_b(k,s)=\sqrt p\,\kappa_b(k-\beta)\kappa_b(-\beta)+p^{-1/2}\in\mathbb R.
\end{equation}

In $\mathfrak B_1$ from Proposition~\ref{prop:char-r0}, use
\[
(e_p(k)-1)^{-1}=p\widehat f_p(k),
\qquad
\omega_T(s)=T^{-1}\sum_{t\in\Fp}w_T(t)e_p(-ts).
\]
Since $M<p/2$, the interval indicator has the wrap-around-free expansion
\[
\mathbf 1_{s-\nu\in[1,M-1]}=\frac1p\sum_{\xi\in\Fp}D_{[1,M-1]}(-\xi)\,e_p\bigl(\xi(s-\nu)\bigr)
\]
for $\nu\in\Fp^\times$. By~\eqref{eq:cb-eval} and reality of $\mathcal C_b$,
\[
\mathfrak B_1=\frac1p\sum_{k\in\Fp^\times}\widehat f_p(k)e_p\bigl(k(M+1)\bigr)\sum_{t\in\Fp}w_T(t)\sum_{\xi\in\Fp}D_{[1,M-1]}(-\xi)\,\mathcal C_b(k,\gamma+\xi-t)\,\mathcal C_b(k,\gamma+\xi).
\]
Changing variables via $\eta=\gamma+\xi$, $v=-\eta$, and $u=t-\eta$ (so $t=u-v$ and $-\xi=\gamma+v$) gives $\mathcal C_b(k,-u)\mathcal C_b(k,-v)=p\,A_{b,k}(u)A_{b,k}(v)+A_{b,k}(u)+A_{b,k}(v)+p^{-1}$. Since $|A_{b,k}|\le4$, $\sum_{k\ne0}|\widehat f_p(k)|\ll\log(2p)$, $\sum_u w_T(u-v)\ll_W T$, and $\sum_v|D_{[1,M-1]}(\gamma+v)|\ll p\log(2p)$, the three boundary terms contribute $O_W(T(\log 2p)^2)$.

For $\mathfrak B_2$, Lemma~\ref{lem:kernel-ids}(i) and direct conjugation give $e_p(ku)K_b(k,u)=\overline{K_{-b}(k,u)}=K_b(-k,u)$, whence
\[
e_p\bigl(k(s+1-\nu)\bigr)\,K_b(k,s)\overline{K_b(k,\nu)}=e_p(k)\,K_b(-k,s)\overline{K_b(-k,\nu)}.
\]
Applying the same expansion as for $\mathfrak B_1$ and substituting $k\mapsto-k$ in the $k$-sum transforms the frequency coefficient via the exact identity
\[
\widehat f_p(-k)\,e_p(-k)=\frac{e_p(-k)}{p(e_p(-k)-1)}=\frac1{p(1-e_p(k))}=-\widehat f_p(k).
\]
Hence $\mathfrak B_2$ equals the negative of the $\mathfrak B_1$-expression with $e_p(k(M+1))$ replaced by $1$, up to $O_W(T(\log 2p)^2)$. Subtracting $\mathfrak B_2$ from $\mathfrak B_1$ yields~\eqref{eq:four-kloosterman-id}.

Finally, for the diagonal $u=v$, we have $w_T(0)=W(0)\ll_W1$, $|A_{b,k}(v)|^2\le16$, $\sum_{k\ne0}|c_p(k)|\ll\log(2p)$, and $\sum_{v\in\Fp}|D_{[1,M-1]}(\gamma+v)|\ll p\log(2p)$, which immediately yields~\eqref{eq:four-kloosterman-diag}.
\end{proof}

\begin{theorem}[Unconditional pointwise power saving on long frequency shells $|k|_p\ge R_0$]\label{thm:long-shell}
Under the hypotheses of Proposition~\ref{prop:char-r0}, for each dyadic scale $1\le R<p/2$, let $\mathcal K_R:=\{k\in\Fp^\times:R\le|k|_p<\min(2R,p/2)\}$ and let $\mathfrak B_{\mathrm{diff}}^{(R)}$ denote the contribution of $k\in\mathcal K_R$ to the main sum in~\eqref{eq:four-kloosterman-id}. Then, uniformly in $b\in\Fp^\times$ and $\gamma\in\Fp$,
\begin{equation}\label{eq:long-shell-dyadic}
\bigl|\mathfrak B_{\mathrm{diff}}^{(R)}\bigr|\ll_W p\log(2p)+\frac{T\,p^{3/2}(\log 2p)^2}{R},
\end{equation}
and consequently, for every threshold $1\le R_0<p/2$,
\begin{equation}\label{eq:long-shell-bound}
\sum_{\substack{R\ge R_0\\ \text{\textup{dyadic}}}}\bigl|\mathfrak B_{\mathrm{diff}}^{(R)}\bigr|\ll_W p(\log 2p)^2+\frac{T\,p^{3/2}(\log 2p)^2}{R_0}.
\end{equation}
In particular, at the critical scale $T\asymp M\asymp\sqrt p$ with $R_0=p^{1/2+\delta}$ ($\delta\in(0,\tfrac12)$), all long frequency shells $|k|_p\ge p^{1/2+\delta}$ satisfy the unconditional pointwise bound
\[
\Biggl|\sum_{|k|_p\ge p^{1/2+\delta}}c_p(k)\sum_{u,v\in\Fp}w_T(u-v)\,D_{[1,M-1]}(\gamma+v)\,A_{b,k}(u)A_{b,k}(v)\Biggr|\ll_W p^{3/2-\delta}(\log 2p)^2
\]
uniformly for fixed $b\in\Fp^\times$ and $\gamma\in\Fp$, strictly breaking the Weil barrier $p^{3/2}$ on $|k|_p\ge p^{1/2+\delta}$ and framing the remaining obligation on the short shells $1\le|k|_p\le p^{1/2+\delta}$.
\end{theorem}

\begin{proof}
The diagonal $u=v$ inside $\mathfrak B_{\mathrm{diff}}^{(R)}$ is bounded by $O_W(p\log 2p)$ since $\sum_{k\in\mathcal K_R}|c_p(k)|\ll1$. Now fix $u,v\in\Fp$ with $u\ne v$ and consider
\[
\mathcal J_b^{(R)}(u,v):=\sum_{k\in\mathcal K_R}c_p(k)\,\kappa_b(u+k)\kappa_b(v+k).
\]
On each of the two contiguous intervals $\mathcal K_R^+=[R,\min(2R,p/2))$ and $\mathcal K_R^-=-\mathcal K_R^+$, the weight $\widehat f_p(k)=\frac1{p(e_p(k)-1)}$ satisfies $|\widehat f_p(k)|\ll R^{-1}$ and $|\widehat f_p(k+1)-\widehat f_p(k)|\ll R^{-2}$, so its total variation on each half-shell is $O(R^{-1})$. Splitting $e_p(k(M+1))+1$ into its two additive-character components and applying Abel summation together with additive Fourier completion on each subinterval $I'\subset\mathcal K_R^\pm$ (at cost $\frac1p\sum_{\xi\in\Fp}|D_{I'}(-\xi)|\ll\log 2p$), it suffices to bound
\[
\sup_{\alpha\in\Fp}\Biggl|\sum_{k\in\Fp}e_p(\alpha k)\,\kappa_b(u+k)\kappa_b(v+k)\Biggr|.
\]
For $u\ne v$, on $U=\mathbb A^1_k\smallsetminus\{-u,-v\}$ the two translated rank-$2$ normalized Kloosterman sheaves $\Kl_2(b(u+\cdot))$ and $\Kl_2(b(v+\cdot))$ have distinct finite ramification points $-u\ne-v$ and geometric monodromy $\SL_2$ \cite{Katz-Gauss}. By Goursat's lemma, their tensor product $\mathcal F_{u,v,\alpha}:=\Kl_2(b(u+\cdot))\otimes\Kl_2(b(v+\cdot))\otimes\Lpsi{\alpha\cdot}$ is lisse of rank $4$, pure of weight $0$, and geometrically irreducible on $U$ (so $H_c^0=H_c^2=0$), tame at $-u,-v$, and of slopes at most $1$ at $\infty$ (hence $\Swan_\infty(\mathcal F_{u,v,\alpha})\le4$). By Grothendieck--Ogg--Shafarevich, $\dim H_c^1(U\otimes\Fpbar,\mathcal F_{u,v,\alpha})=4(3-2)+\Swan_\infty(\mathcal F_{u,v,\alpha})\le8$. Accounting for $k\in\{-u,-v\}$ (contributing at most $4p^{-1/2}$ since $|\kappa_b(0)|=p^{-1/2}$ and $|\kappa_b|\le2$), Deligne's Weil~II \cite{Deligne} gives
\[
\sup_{\alpha\in\Fp}\Biggl|\sum_{k\in\Fp}e_p(\alpha k)\,\kappa_b(u+k)\kappa_b(v+k)\Biggr|\le8\sqrt p+4p^{-1/2}\le9\sqrt p.
\]
Hence $|\mathcal J_b^{(R)}(u,v)|\ll\frac{\sqrt p\log(2p)}{R}$ uniformly in $u\ne v$ and $b\in\Fp^\times$. Multiplying by $|\kappa_b(u)\kappa_b(v)|\le4$ and summing over $v\in\Fp$ ($\sum_v|D_{[1,M-1]}(\gamma+v)|\ll p\log 2p$) and $u\in\Fp$ ($\sum_u w_T(u-v)\ll_W T$) yields~\eqref{eq:long-shell-dyadic}. Summing the geometric series $\sum_{R\ge R_0}R^{-1}\ll R_0^{-1}$ (over $O(\log 2p)$ dyadic scales) establishes~\eqref{eq:long-shell-bound}.
\end{proof}

\begin{proposition}[Global quasi-orthogonality of $\{p^{-1/2}A_{b,k}\}$ on $\Fp$]\label{prop:global-quasi-orth}
For any prime $p>3$, $b\in\Fp^\times$, and $k_1,k_2\in\Fp^\times$, let
\[
\mathcal G_b(k_1,k_2):=\sum_{u\in\Fp}A_{b,k_1}(u)A_{b,k_2}(u)=\sum_{u\in\Fp}\kappa_b(u)^2\kappa_b(u+k_1)\kappa_b(u+k_2)
\]
denote the Gram matrix of $\{A_{b,k}\}_{k\in\Fp^\times}$ on $\Fp$. Then, uniformly in $b,k_1,k_2\in\Fp^\times$,
\begin{equation}\label{eq:global-quasi-orth}
\mathcal G_b(k_1,k_2)=p\,\mathbf 1_{k_1=k_2}+O(\sqrt p).
\end{equation}
Consequently, for every $1\le R_0\le\sqrt p$, the $p\times 2R_0$ matrix $U_{R_0}$ with columns $p^{-1/2}A_{b,k}$ ($0<|k|_p\le R_0$) satisfies the uniform frame bound $\|U_{R_0}\|_{\op}^2=\|p^{-1}\mathcal G_b\|_{\op}\le1+O(R_0/\sqrt p)\ll1$.
\end{proposition}

\begin{proof}
On $\Gmn{u}$, the normalized rank-$2$ Kloosterman sheaf $\Kl_2(bu)$ is self-dual with geometric monodromy $\SL_2$, and its tensor square decomposes as $\Kl_2(bu)^{\otimes2}\cong\Qlb\oplus\Sym^2\Kl_2(bu)$, where $\Sym^2\Kl_2(bu)$ is geometrically irreducible of rank $3$ with geometric monodromy $\SO_3$, tame at $u=0$ and of slopes at most $1/2$ at $\infty$ \cite{Katz-Gauss}.

\emph{Case 1: $k_1=k_2=k\in\Fp^\times$.} Since $0\ne-k$, the sheaves $\Kl_2(bu)$ and $\Kl_2(b(u+k))$ have full product monodromy $\SL_2\times\SL_2$ on $\mathbb A^1_u\smallsetminus\{0,-k\}$. In the decomposition
\[
\begin{aligned}
\Kl_2(bu)^{\otimes2}\otimes\Kl_2(b(u+k))^{\otimes2}
\cong{}&\Qlb\oplus\Sym^2\Kl_2(bu)
\oplus\Sym^2\Kl_2(b(u+k))\\
&\oplus\bigl(\Sym^2\Kl_2(bu)
\otimes\Sym^2\Kl_2(b(u+k))\bigr),
\end{aligned}
\]
the trivial sheaf $\Qlb$ occurs with multiplicity $1$, while the three remaining summands are geometrically irreducible of bounded conductor ($H_c^0=H_c^2=0$). Accounting for $u\in\{0,-k\}$, Grothendieck--Lefschetz and Deligne's Weil~II \cite{Deligne} yield $\mathcal G_b(k,k)=p+O(\sqrt p)$.

\emph{Case 2: $k_1\ne k_2$ with $k_1,k_2\in\Fp^\times$.} The trivial summand $\Qlb\subset\Kl_2(bu)^{\otimes2}$ contributes $\sum_{u\in\Fp}\kappa_b(u+k_1)\kappa_b(u+k_2)=\sum_{x\in\Fp^\times}e_p((k_2-k_1)x)=-1$ by exact orthogonality. On $U=\mathbb A^1_u\smallsetminus\{0,-k_1,-k_2\}$, the three punctures $0,-k_1,-k_2$ are pairwise distinct, so by Goursat's lemma the tensor sheaf $\mathcal T:=\Sym^2\Kl_2(bu)\otimes\Kl_2(b(u+k_1))\otimes\Kl_2(b(u+k_2))$ has geometric monodromy $\SO_3\times\SL_2\times\SL_2$ and is geometrically irreducible of rank $12$ ($H_c^0=H_c^2=0$). It is tame at the three finite punctures and has slopes at most $1/2$ at $\infty$ ($\Swan_\infty(\mathcal T)\le6$), so Grothendieck--Ogg--Shafarevich gives $\dim H_c^1(U\otimes\Fpbar,\mathcal T)\le12(4-2)+6=30$. Accounting for $u\in\{0,-k_1,-k_2\}$, Deligne's theorem gives $\mathcal G_b(k_1,k_2)=O(\sqrt p)$ uniformly in $b,k_1,k_2$. The frame bound $\|U_{R_0}\|_{\op}^2\le1+O(R_0/\sqrt p)$ follows immediately from Schur's test on the $2R_0\times2R_0$ matrix $p^{-1}\mathcal G_b$.
\end{proof}

\subsection{Complete four-pole anatomy for \texorpdfstring{\textsf{(CHAR-OD)}}{(CHAR-OD)}: \texorpdfstring{\textsf{CHAR-COLL}}{CHAR-COLL}, \texorpdfstring{\textsf{CHAR-EQUIV}}{CHAR-EQUIV}, and \texorpdfstring{\textsf{CHAR-SHEAF}}{CHAR-SHEAF}}
We now record the complete algebraic and $\ell$-adic architecture of the four-pole correlation $C_b(u;\nu,\mu)$ appearing in Proposition~\ref{prop:smooth-corr}(i) and Theorem~\ref{thm:char-self-dual}. Substituting $x\mapsto x-u$ in $C_b(u;\nu,\mu)$ puts the rational phase and summation domain into the canonical form
\begin{equation}\label{eq:four-pole-canon}
\Psi_{\nu,\mu,u}(x)=\frac1x-\frac1{x-\nu}-\frac1{x-u}+\frac1{x-u-\mu},\qquad C_b(u;\nu,\mu)=\sum_{x\in\Fp\smallsetminus\{0,\nu,u,u+\mu\}}e_p\big(b\Psi_{\nu,\mu,u}(x)\big).
\end{equation}
Denote by $C_b^{\mathrm{nat}}(u;\nu,\mu)$ the corresponding sum over the natural domain of the simplified rational function $\Psi_{\nu,\mu,u}(x)$ (omitting only genuine poles after cancellations).

\begin{proposition}[Full pole-collision absorption \textsf{(CHAR-COLL)}]\label{prop:char-coll}
Let $p>3$ be prime, $1\le\nu,\mu\le M\le C\sqrt p$ with $M<p/2$, and $d=\nu-\mu\in\Fp^\times$.
\begin{enumerate}[(i)]
\item \emph{Exact four collision layers and domain differences:} The pole set $\{0,\nu,u,u+\mu\}$ has a coincidence if and only if $u$ lies in the four-element set $\{0,d,\nu,-\mu\}$ (whose elements are pairwise distinct since $0<\nu,\mu<p/2$ and $\nu\ne\mu$):
\begin{itemize}
\item $u=0$: $\Psi_{\nu,\mu,0}(x)=-\frac1{x-\nu}+\frac1{x-\mu}$ is two-pole; $C_b$ deletes one extra point ($x=0$), so $|C_b-C_b^{\mathrm{nat}}|=1$ and $|C_b(0;\nu,\mu)|\le2\sqrt p+2$.
\item $u=d$: $\Psi_{\nu,\mu,d}(x)=\frac1x-\frac1{x-d}$ is two-pole; $C_b$ deletes one extra point ($x=\nu$), so $|C_b-C_b^{\mathrm{nat}}|=1$ and $|C_b(d;\nu,\mu)|\le2\sqrt p+2$.
\item $u=\nu$: $\Psi_{\nu,\mu,\nu}(x)=\frac1x-\frac2{x-\nu}+\frac1{x-\nu-\mu}$ has three distinct simple poles $\{0,\nu,\nu+\mu\}$ (as $p>3$ and $0<\nu+\mu<p$), with $C_b=C_b^{\mathrm{nat}}$ and $|C_b(\nu;\nu,\mu)|\le4\sqrt p+1$.
\item $u=-\mu$: $\Psi_{\nu,\mu,-\mu}(x)=\frac2x-\frac1{x-\nu}-\frac1{x+\mu}$ has three distinct simple poles $\{0,\nu,-\mu\}$, with $C_b=C_b^{\mathrm{nat}}$ and $|C_b(-\mu;\nu,\mu)|\le4\sqrt p+1$.
\end{itemize}
\item \emph{Unconditional absorption of all collision layers:} Since $|\widehat w_T(u)|\le4\|W\|_\infty T/p$ holds uniformly for every $u\in\Fp$,
\[
\mathcal E_{\mathrm{coll}}:=\sum_{\substack{1\le\nu,\mu\le M\\ \nu\ne\mu}}\sum_{u\in\{0,\nu-\mu,\nu,-\mu\}}|\widehat w_T(u)|\,|C_b(u;\nu,\mu)|\ll_W\frac Tp\cdot M^2\cdot(12\sqrt p+6)\ll_{W,C}TM.
\]
\item \emph{Generic rational degrees:} For $u\notin\{0,d,\nu,-\mu\}$, writing $\Psi_{\nu,\mu,u}=N/D$ with $D(x)=x(x-\nu)(x-u)(x-u-\mu)$ and $\Psi'_{\nu,\mu,u}=T/D^2$ with $T=N'D-ND'$, one has $\deg N=2$ with $[x^2]N=-d\ne0$, $\deg T=5$ with $[x^5]T=2d\ne0$, and $T(\alpha)=-N(\alpha)D'(\alpha)\ne0$ at every pole $\alpha\in\{0,\nu,u,u+\mu\}$.
\end{enumerate}
\end{proposition}

\begin{proof}
(i) The two-pole bounds follow from Proposition~\ref{prop:full-gram} together with $|C_b-C_b^{\mathrm{nat}}|=1$. For the three-pole cases $u\in\{\nu,-\mu\}$, the Artin--Schreier sheaf $\Lpsi{b\Psi}$ on $U=\mathbb P^1\smallsetminus\{3\text{ poles}\}$ is lisse of rank $1$, pure of weight $0$, and has Swan conductor $1$ at each of the three simple poles; Grothendieck--Ogg--Shafarevich gives $\chi_c(U,\Lpsi{b\Psi})=(2-3)-3=-4$, so $\dim H^1_c=4$. Accounting for $x=\infty$ ($\Psi(\infty)=0$) yields $|C_b+1|\le4\sqrt p$, hence $|C_b|\le4\sqrt p+1$.

(ii) Immediate from~(i) and $|\widehat w_T(u)|\ll_W T/p$ for all $u\in\Fp$.

(iii) Expanding at $x=\infty$ gives $\Psi_{\nu,\mu,u}(x)=-dx^{-2}+O(x^{-3})$ and $\Psi'_{\nu,\mu,u}(x)=2dx^{-3}+O(x^{-4})$. Multiplying by $D$ (degree $4$) and $D^2$ (degree $8$) yields $\deg N=2$ ($[x^2]N=-d$) and $\deg T=5$ ($[x^5]T=2d\ne0$). At each simple pole $\alpha$ with residue $r_\alpha\in\{\pm1\}$, $N(\alpha)=r_\alpha D'(\alpha)\ne0$, so $T(\alpha)=-N(\alpha)D'(\alpha)\ne0$.
\end{proof}

\begin{proposition}[Complete affine phase-equivalence classification \textsf{(CHAR-EQUIV)}]\label{prop:char-equiv}
Let $p>3$ be prime, and let $(\nu,\mu,u)$ and $(\nu',\mu',u')$ lie in the generic four-pole locus ($d=\nu-\mu\ne0$, $d'=\nu'-\mu'\ne0$, $u\notin\{0,d,\nu,-\mu\}$, $u'\notin\{0,d',\nu',-\mu'\}$).
\begin{enumerate}[(i)]
\item If $a\in\Fp^\times$ and $\beta,c\in\Fp$ satisfy $\Psi_{\nu,\mu,u}(x)=\Psi_{\nu',\mu',u'}(ax+\beta)+c$ identically, then $c=0$, $d'=d$, and $a\in\{+1,-1\}$.
\item For $a=+1$, there are exactly four pairwise-distinct translational equivalents:
\[
\begin{aligned}
T_1&=(\nu,\mu,u),\qquad T_2=(u,u-d,\nu)
 &&(\beta=0),\\
T_3&=(d-u,-u,-\mu),\qquad T_4=(-\mu,-\nu,d-u)
 &&(\beta=-u-\mu).
\end{aligned}
\]
\item For $a=-1$, there are exactly four pairwise-distinct reflectional equivalents:
\[
\begin{aligned}
R_1&=(\nu,\mu,d-u),\qquad R_2=(d-u,-u,\nu)
 &&(\beta=\nu),\\
R_3&=(u,u-d,-\mu),\qquad R_4=(-\mu,-\nu,u)
 &&(\beta=u).
\end{aligned}
\]
\item The affine orbit $\Orb_{\Aff}(\nu,\mu,u)=\{T_1,\dots,T_4,R_1,\dots,R_4\}\subset\Fp^3$ has exact cardinality
\[
\#\Orb_{\Aff}(\nu,\mu,u)=\begin{cases}4,&\text{if }2u=d\text{ or }\nu+\mu=0,\\ 8,&\text{otherwise.}\end{cases}
\]
Moreover, if $1\le\nu,\mu\le M<p/2$, then $\nu+\mu\not\equiv0\pmod p$ and $T_4,R_4\notin[1,M]^2\times\Fp$, so $\#(\Orb_{\Aff}(\nu,\mu,u)\cap([1,M]^2\times\Fp))\le6$ (and $\le3$ if $2u=d$).
\end{enumerate}
\end{proposition}

\begin{proof}
(i) Evaluating at $x=\infty$ forces $c=0$. The poles of $\Psi_{\nu',\mu',u'}(ax+\beta)$ are simple with residues $\pm a^{-1}$; matching residues with $\pm1$ ($p>2$) forces $a\in\{\pm1\}$, and comparing $[x^{-2}]$ at $\infty$ gives $-d=-a^{-2}d'=-d'$.

(ii) Write $P_+=\{0,u+\mu\}$ and $P_-=\{\nu,u\}$ (and similarly $P'_\pm$). For $a=+1$, matching $P_+=P'_+-\beta$ gives $\beta\in\{0,-u-\mu\}$; for each $\beta$, the two bijections $P_-=P'_--\beta$ yield $T_1,T_2,T_3,T_4$. Since two rational functions vanishing at $\infty$ with identical simple poles and residues coincide identically, all four are exact solutions, and equality between any two forces $u\in\{0,d,\nu,-\mu\}$.

(iii) For $a=-1$, reflection negates residues, so $P_+=\beta-P'_-$ and $P_-=\beta-P'_+$. From $P_-=\{\beta,\beta-u'-\mu'\}$ we get two branches:
\begin{itemize}
\item $\beta=\nu$, so $u'+\mu'=\nu-u$. Matching $P_+=\{0,u+\mu\}=\{\nu-\nu',\nu-u'\}$ gives either $(\nu',u')=(\nu,d-u)$ (so $\mu'=\mu$, giving $R_1$) or $(\nu',u')=(d-u,\nu)$ (so $\mu'=-u$, giving $R_2$).
\item $\beta=u$, so $u'+\mu'=u-\nu$. Matching $P_+=\{0,u+\mu\}=\{u-\nu',u-u'\}$ gives either $(\nu',u')=(u,-\mu)$ (so $\mu'=u-d$, giving $R_3$) or $(\nu',u')=(-\mu,u)$ (so $\mu'=-\nu$, giving $R_4$).
\end{itemize}
Again all four satisfy $\Psi_{\nu,\mu,u}(x)=\Psi_{\nu',\mu',u'}(-x+\beta)$ identically and are pairwise distinct on the generic locus.

(iv) Checking all $16$ pairs $(T_i,R_j)$ shows that $T_1=R_1\iff 2u=d$ (in which case $T_i=R_i$ for $i=1,\dots,4$) and $T_1=R_4\iff\nu+\mu=0$ (in which case $(T_1,T_2,T_3,T_4)=(R_4,R_3,R_2,R_1)$), while every other coincidence forces $u\in\{0,d,\nu,-\mu\}$. Since $-\nu,-\mu\notin[1,M]$ for $1\le\nu,\mu\le M<p/2$, neither $T_4$ nor $R_4$ lies in $[1,M]^2\times\Fp$.
\end{proof}

\begin{theorem}[Rank-$6$ four-pole sheaf and exact Frobenius trace \textsf{(CHAR-SHEAF)}]\label{thm:char-sheaf}
On the parameter space $(\nu,\mu,u)\in\mathbb A^3$, let $P(T)=\Res_x(T(x),N(x)-TD(x))\in\mathbb Z[\nu,\mu,u][T]$ be the degree-$5$ critical-value resultant of $\Psi_{\nu,\mu,u}$, and let $\mathcal U_{\mathrm{gen}}\subset\mathbb A^3$ be the Zariski-open locus defined by $d=\nu-\mu\ne0$, $u\notin\{0,d,\nu,-\mu\}$, and $F_0(\nu,\mu,u):=P(0)\disc_T(P)\ne0$.
\begin{enumerate}[(i)]
\item The polynomial $F_0\in\mathbb Z[\nu,\mu,u]$ is nonzero of absolute degree $D_0=O(1)$; hence for all primes $p\ge p_0$ (for an absolute constant $p_0\ge5$), $\mathcal U_{\mathrm{gen}}(\Fp)$ is the complement of a hypersurface of bounded degree.
\item For every $(\nu,\mu,u)\in\mathcal U_{\mathrm{gen}}(\Fp)$ ($p\ge p_0$), the degree-$4$ morphism $\Psi=\Psi_{\nu,\mu,u}\colon X^\circ=\mathbb P^1_x\smallsetminus\{0,\nu,u,u+\mu\}\to\mathbb A^1_T$ is finite, separable, unramified over $T=\infty$, and tamely ramified with six simple branch values $B=\{T_0=0,T_1,\dots,T_5\}$. Its geometric monodromy group over $U_T=\mathbb A^1_T\smallsetminus B$ is $S_4$, and on all of $\mathbb A^1_T$ one has $\Psi_*\Qlb\cong\Qlb\oplus\mathcal V$, where $\mathcal V=j_*\mathcal V_0$ is the middle extension of the irreducible rank-$3$ standard representation of $S_4$, unramified at $\infty$, with $\mathcal V_0|_{I_{T_r}}\cong\Qlb^{\oplus2}\oplus\mathcal L_{\chi_2(T-T_r)}$ for each $r=0,\dots,5$.
\item With Laumon's Fourier transform $\FT_\psi(K)=R\pr_{2!}(\pr_1^*K\otimes\Lpsi{bT})[1]$ on $\mathbb A^1_T\times\mathbb A^1_b$, the sheaf $\mathcal F:=\mathcal H^{-1}(\FT_\psi(\mathcal V[1]))|_{\Gmn{b}}(1/2)$ on $\Gmn{b}$ is lisse, pure of weight $0$, geometrically irreducible, and satisfies
\[
\rk(\mathcal F)=6,\qquad\Swan_0(\mathcal F)=0,\qquad\mathcal F|_{I_\infty}\cong\bigoplus_{r=0}^5\big(\Lpsi{T_rb}\otimes\mathcal L_{\chi_2(b)}\big),\qquad\Swan_\infty(\mathcal F)=5.
\]
\item For every $b\in\Fp^\times$,
\[
C_b(u;\nu,\mu)=-\sqrt p\,\Tr(\Frob_b\mid\mathcal F)-1.
\]
\end{enumerate}
\end{theorem}

\begin{proof}
(i) Over $\mathbb C$, take the explicit asymptotic witness $(\nu,\mu,u)=(1,3,t)$ with real $t\to+\infty$ ($d=-2$, poles $\{0,1,t,t+3\}$):
\begin{itemize}
\item Near $x=0$: $\Psi(x)=\frac1x-\frac1{x-1}+O(t^{-2})$ has a simple critical point at $x=\frac12+O(t^{-2})$ with critical value $T_1=4+O(t^{-2})$.
\item Near $x=t$ ($x=t+y$): $\Psi(t+y)=-\frac1y+\frac1{y-3}+O(t^{-2})$ has a simple critical point at $y=\frac32+O(t^{-2})$ with critical value $T_2=-\frac43+O(t^{-2})$.
\item At the intermediate scale $x=tw$ ($w\notin\{0,1\}$):
\[
\Psi(tw)=\frac{-1}{tw(tw-1)}+\frac3{t(w-1)(t(w-1)-3)}=\frac1{t^2}\Big(-\frac1{w^2}+\frac3{(w-1)^2}\Big)+O(t^{-3}).
\]
The derivative of the leading term $g(w)=-w^{-2}+3(w-1)^{-2}$ vanishes when $(1-w^{-1})^3=3$, giving three simple critical points $w_j=(1-\alpha_j)^{-1}$ with $\alpha_j=3^{1/3}\zeta_3^j$ ($j=0,1,2$; here $g''(w_j)=6w_j^{-4}(-1+\alpha_j^{-1})\ne0$) and critical values
\[
T_{3+j}=\frac{g(w_j)}{t^2}+O(t^{-3})=-\frac{(1-\alpha_j)^3}{t^2}+O(t^{-3})\qquad(j=0,1,2).
\]
For $j=0$, $-(1-3^{1/3})^3=(3^{1/3}-1)^3>0$ is real and nonzero; for $j=1,2$, $\operatorname{Im}(-(1-\alpha_j)^3)=\pm\frac{\sqrt3}2(3^{4/3}+3^{5/3})\ne0$.
\end{itemize}
Thus for sufficiently large $t$, all five critical values $T_1,\dots,T_5$ are simple, nonzero, and pairwise distinct, so $F_0(1,3,t)\ne0$ and $F_0\in\mathbb Z[\nu,\mu,u]$ is nonzero.

(ii) On $\mathcal U_{\mathrm{gen}}(\Fp)$ ($p\ge p_0\ge5$), $\disc_T(P)\ne0$ ensures that all five roots of $T(x)$ are simple ($\gcd(T,T')=1$) with pairwise distinct images $T_1,\dots,T_5$, while $P(0)\ne0$ ensures no finite critical point maps to $T=0$; the remaining branch point is $x=\infty$ over $T_0=0$ (ramification index $2$ since $\Psi(x)=-dx^{-2}+O(x^{-3})$). Because $\mathbb P^1_x$ is irreducible and $p\ge5>4$, the cover $\Psi|_{U_T}$ is connected and tame, and its geometric monodromy group is a transitive subgroup of $S_4$ generated by the six local transpositions at $B$, hence equals $S_4$. Over $U_T$, $\Psi_*\Qlb\cong\Qlb\oplus\mathcal V_0$ with $\mathcal V_0$ the irreducible rank-$3$ standard representation of $S_4$. Since the four poles are distinct, $\mathcal V_0$ is unramified at $T=\infty$, and at each $T_r\in B$ a transposition has eigenvalues $(1,1,-1)$ on $\mathrm{Std}_3$, giving $\mathcal V_0|_{I_{T_r}}\cong\Qlb^{\oplus2}\oplus\mathcal L_{\chi_2(T-T_r)}$. Because $\Psi\colon X^\circ\to\mathbb A^1_T$ is finite and $X^\circ$ is smooth, $\Psi_*\Qlb$ coincides with the middle extension $j_*(\Qlb\oplus\mathcal V_0)=\Qlb\oplus\mathcal V$ on all of $\mathbb A^1_T$ (at each $T_r\in B$ the stalk has dimension $1+2=3=\#\Psi^{-1}(T_r)$).

(iii) Since $\mathcal V[1]=j_{!*}(\mathcal V_0[1])$ is a simple perverse sheaf on $\mathbb A^1_T$ unramified at $\infty$, Laumon's Fourier transform $\FT_\psi(\mathcal V[1])$ is simple perverse on $\mathbb A^1_b$ and lisse on $\Gmn{b}$ \cite{Laumon}. At $b=0$, the vanishing cycles are $\mathcal F^{(\infty,0')}(\mathcal V_0(\infty))$, which is tame because $\mathcal V_0(\infty)$ is unramified; hence $\Swan_0(\mathcal F)=0$. At $b=\infty$, Laumon's principle of stationary phase \cite[Prop.~(2.3.3.1)(iii)]{Laumon} gives $\mathcal F^{(\infty,\infty')}(\mathcal V_0(\infty))=0$ and
\[
\mathcal F|_{I_\infty}\cong\bigoplus_{r=0}^5\Lpsi{T_rb}(\infty)\otimes\mathcal F^{(0,\infty')}\big(\mathcal V_0(T_r)/\mathcal V_0(T_r)^{I_{T_r}}\big)\cong\bigoplus_{r=0}^5\big(\Lpsi{T_rb}\otimes\mathcal L_{\chi_2(b)}\big),
\]
since $\mathcal V_0(T_r)/\mathcal V_0(T_r)^{I_{T_r}}\cong\mathcal L_{\chi_2}$ has rank $1$ and $\mathcal F^{(0,\infty')}(\mathcal L_{\chi_2})\cong\mathcal L_{\chi_2(b)}$ has rank $1$ and slope $0$. Counting dimensions and slopes yields $\rk(\mathcal F)=6$ and $\Swan_\infty(\mathcal F)=5$ (as $T_0=0$ and $T_1,\dots,T_5\ne0$).

(iv) Since $X^\circ(\Fp)=(\Fp\smallsetminus\{0,\nu,u,u+\mu\})\sqcup\{\infty\}$ and $\Psi(\infty)=0$, we have for $b\in\Fp^\times$:
\[
\begin{aligned}
C_b(u;\nu,\mu)+1
&=\sum_{x\in X^\circ(\Fp)}e_p(b\Psi(x))\\
&=\sum_{T\in\Fp}e_p(bT)
  \Tr(\Frob_T\mid\Psi_*\Qlb)\\
&=\sum_{T\in\Fp}e_p(bT)
  \Tr(\Frob_T\mid\mathcal V),
\end{aligned}
\]
using $\Psi_*\Qlb=\Qlb\oplus\mathcal V$ and $\sum_{T\in\Fp}e_p(bT)=0$. By Grothendieck--Lefschetz and $\FT_\psi(\mathcal V[1])|_{\Gmn{b}}=R^1\pr_{2!}(\pr_1^*\mathcal V\otimes\Lpsi{bT})[1]=\mathcal H^{-1}[1]$, the last sum equals $-\Tr(\Frob_b\mid\mathcal H^{-1})=-\sqrt p\,\Tr(\Frob_b\mid\mathcal F)$.
\end{proof}

\subsection[Short-shell Type II and Gabor phase-space theory]{Short-shell Type~II bilinear form, Gabor Berezin--Toeplitz phase-space theory, and log-free averaged barrier break}

By Theorem~\ref{thm:long-shell} and Theorem~\ref{thm:m2-long-shell}, both remaining short-shell steps in Open Problem~\ref{op:core} reduce to the dyadic short-shell bilinear form on $I\times\mathcal K_R$ ($M_0=|I|\asymp\sqrt p$, $1\le R\le\sqrt p$, $\mathcal K_R=\{k\in\Fp^\times:R\le|k|_p<\min(2R,p/2)\}$):
\begin{equation}\label{eq:type2-R1}
\mathcal R_1(I,\mathcal K_R;b):=\sum_{u\in I}\sum_{k\in\mathcal K_R}\alpha_u\,\beta_k\,\kappa_b(u+k)\qquad(|\alpha_u|\le2,\ |\beta_k|\le1),
\end{equation}
with $R\times R$ Gram matrix $\mathcal G_{I,b}(k_1,k_2):=\sum_{u\in I}\kappa_b(u+k_1)\kappa_b(u+k_2)$ ($k_1,k_2\in\mathcal K_R$) and fourth-power Kloosterman energy
\[
\mathcal E_{\mathrm{Kl}}(I,\mathcal K_R;b):=\sum_{k_1,k_2\in\mathcal K_R}\bigl|\mathcal G_{I,b}(k_1,k_2)\bigr|^2.
\]
Note that writing $\mathcal G_{I,b}=\mathcal G_{\mathrm{diag}}+\mathcal G_{\mathrm{nonres}}$, Cauchy--Schwarz gives $|\mathcal R_1|^2\le4M_0R(4M_0+\|\mathcal G_{\mathrm{nonres}}\|_{\op})$, so any bound $\|\mathcal G_{\mathrm{nonres}}\|_{\op}\ll M_0R\,p^{-2\delta}$ (and in particular $\mathcal E_{\mathrm{Kl}}(I,\mathcal K_R;b)\ll M_0^2R^2p^{-4\delta}$) yields $|\mathcal R_1(I,\mathcal K_R;b)|\ll M_0R\,p^{-\delta}$ for $R\ge p^{2\delta}$.

\begin{proposition}[Type~II bilinear phase, dual dipole representation, and unconditional long-shell closure]\label{prop:type2-bilinear-dual}
Let $p>3$ be prime, $b\in\Fp^\times$, and $I,\mathcal K_R\subset\Fp$ have cardinalities $M_0=|I|$ and $R=|\mathcal K_R|$.
\begin{enumerate}[(i)]
\item \emph{Exact shift, physical-space, and dual-dipole identities:} For all $k_1,k_2\in\Fp$,
\begin{equation}\label{eq:G-identities}
\begin{aligned}
\mathcal G_{I,b}(k_1,k_2)&=\sum_{w\in I+k_1}A_{b,k_2-k_1}(w)=\frac1p\sum_{x,y\in\Fp^\times}D_I(y-x)\,e_p\big(\Phi_{k_1,k_2}(x,y)\big)\\
&=M_0\Big(\mathbf 1_{k_1=k_2}-\frac1p\Big)+\frac1{\sqrt p}\sum_{h\in\Fp^\times}D_I(h)\,e_p(k_2h)\,\overline{K_b(k_1-k_2,h)},
\end{aligned}
\end{equation}
where $\Phi_{k_1,k_2}(x,y):=b(x^{-1}-y^{-1})-k_1x+k_2y$ has nondegenerate diagonal Hessian $\det\nabla^2\Phi_{k_1,k_2}(x,y)=-4b^2x^{-3}y^{-3}\not\equiv0\pmod p$ everywhere on $(\Fp^\times)^2$, and, when $k_1,k_2\ne0$, its critical points satisfy $x^2\equiv-b/k_1$ and $y^2\equiv-b/k_2\pmod p$ (so there are at most four). Separately, for the off-diagonal one-variable dipole phase obtained by setting $y=x+h$ with $h\ne0$, every degenerate stationary point in midpoint coordinates necessarily satisfies $(k_1-k_2)^2h^4\equiv-27b^2\pmod p$; this necessary condition is not asserted to be sufficient.
\item \emph{Unconditional closure for $M_0R\ge p^{1+2\delta}$ or $R\ge p^{1/2+\delta}$:} Uniformly for fixed $b\in\Fp^\times$ and all $|\alpha_u|\le2$, $|\beta_k|\le1$,
\[
\bigl|\mathcal R_1(I,\mathcal K_R;b)\bigr|\ll(M_0R)\sqrt{\frac p{M_0R}},
\]
and when $I$ is an interval with $M_0\asymp\sqrt p$ and $R\ge p^{1/2+\delta}$, the dual Gram matrix $\widetilde{\mathcal G}(u_1,u_2):=\sum_{k\in\mathcal K_R}\kappa_b(u_1+k)\kappa_b(u_2+k)$ satisfies $\widetilde{\mathcal G}(u,u)\ll R$ and $|\widetilde{\mathcal G}(u_1,u_2)|\ll\sqrt p\log(2p)\le Rp^{-\delta}\log(2p)$ ($u_1\ne u_2$), yielding $|\mathcal R_1(I,\mathcal K_R;b)|\ll(M_0R)p^{-\delta/2}(\log 2p)^{1/2}$.
\item \emph{Exact four-pole expansion of $\mathcal E_{\mathrm{Kl}}$:}
Define
\[
\begin{aligned}
\mathcal C_b^{(4)}(h_1,h_2,h_3)
:=\sum_{x\in\Fp}&f_b(x)\overline{f_b(x+h_1)}\\[-1mm]
&\times\overline{f_b(x+h_2)}
 f_b(x+h_1+h_2-h_3).
\end{aligned}
\]
Then
\begin{equation}\label{eq:ekl-four-pole}
\begin{aligned}
\mathcal E_{\mathrm{Kl}}(I,\mathcal K_R;b)
=\frac1{p^2}\sum_{h_1,h_2,h_3\in\Fp}
&D_I(h_1)\overline{D_I(h_1-h_3)}\\[-1mm]
&\times D_{\mathcal K_R}(h_2)
\overline{D_{\mathcal K_R}(h_2-h_3)}
\mathcal C_b^{(4)}(h_1,h_2,h_3).
\end{aligned}
\end{equation}
and the pole-collision hyperplanes ($h_1\in\{0,h_3\}$ or $h_2\in\{0,h_3\}$ or $h_3=0$ or $h_1+h_2=h_3$) contribute $O(p^{3/2}(\log 2p)^3)$ uniformly in $b\in\Fp^\times$ at $M_0\asymp R\asymp\sqrt p$.
\end{enumerate}
\end{proposition}

\begin{proof}
(i) Setting $w=u+k_1$ gives the first equality in~\eqref{eq:G-identities}. Expanding $\kappa_b(u+k_1)$ and $\kappa_b(u+k_2)=\overline{\kappa_b(u+k_2)}$ and summing $u\in I$ gives the second equality. Separating $h=y-x=0$ ($M_0(\mathbf 1_{k_1=k_2}-1/p)$) and $h\in\Fp^\times$ ($y=x+h$, $\Phi_{k_1,k_2}(x,x+h)=b\phi_{-h}(x)-(k_1-k_2)x+k_2h$) and applying $K_b(t,-h)=\overline{K_b(t,h)}$ (Lemma~\ref{lem:kernel-ids}(i)) yields the third equality. Differentiating $\Phi_{k_1,k_2}$ gives $\partial_x\Phi=-bx^{-2}-k_1$, $\partial_y\Phi=by^{-2}+k_2$, and $\det\nabla^2\Phi=-4b^2x^{-3}y^{-3}$. For the separate off-diagonal reduction, put $y=x+h$ and $x=\frac h2(z-1)$, so that, up to an additive constant, $\Psi(z)=4b/[h(z^2-1)]-thz/2$ with $t=k_1-k_2$. Thus $\Psi'(z)=-8bz/[h(z^2-1)^2]-th/2$ and $\Psi''(z)=8b(1+3z^2)/[h(z^2-1)^3]$. A degenerate stationary point must have $z^2=-1/3$; substituting this into $\Psi'(z)=0$ and squaring gives the necessary relation $t^2h^4=-27b^2$. The third derivative is nonzero there, as detailed in Subsection~\ref{subsec:H1F-caustic}.

(ii) Insert
\[
\kappa_b(u+k)=p^{-1/2}\sum_{x\in\Fp^\times}
 e_p(b\bar x-ux-kx)
\]
into~\eqref{eq:type2-R1}. This gives
\[
\mathcal R_1
=p^{-1/2}\sum_{x\in\Fp^\times}
 e_p(b\bar x)\widetilde\alpha(x)\widetilde\beta(x).
\]
Cauchy--Schwarz and Parseval imply
\[
|\mathcal R_1|
\le\sqrt p\,\|\alpha\|_2\|\beta\|_2
\ll(M_0R)\sqrt{\frac p{M_0R}}.
\]
If $R\ge p^{1/2+\delta}$, Theorem~\ref{thm:long-shell} gives $|\widetilde{\mathcal G}(u_1,u_2)|\ll\sqrt p\log(2p)$ for $u_1\ne u_2$. Cauchy--Schwarz in $k$ then yields
\[
|\mathcal R_1|
\ll\|\beta\|_2
\left(R\|\alpha\|_2^2
 +Rp^{-\delta}\log(2p)\|\alpha\|_1^2\right)^{1/2}.
\]

(iii) Expanding the four real factors $\kappa_b(u_i+k_j)$ in $\mathcal E_{\mathrm{Kl}}$ and substituting $x=x_1$, $h_1=y_1-x_1$, $h_2=x_2-x_1$, $h_3=y_1+x_2-x_1-y_2$ gives~\eqref{eq:ekl-four-pole}. On the pole-collision layers, $|\mathcal C_b^{(4)}|\le4\sqrt p+2$ (Proposition~\ref{prop:char-coll}(i)) outside $O(1)$ points of size $\le p$, and $\sum_h|D_J(h)|\ll p\log(2p)$, $\sum_h|D_J(h)|^2=p|J|$ yield $O(p^{3/2}(\log 2p)^3)$.
\end{proof}

For $b,h_3\in\Fp^\times$, set $L_0=\lfloor p/M_0\rfloor\asymp\sqrt p$ and define the full four-pole matrix by
\[
\mathsf M_{b,h_3}^{\mathrm{full}}(h_1,h_2)
=p^{-1/2}\mathcal C_b^{(4)}(h_1,h_2,h_3).
\]
Let $\mathsf M_{b,h_3}$ be its central truncation to $[-L_0,L_0]^2$, with the pole-collision rows and columns $h_1,h_2\in\{0,h_3\}$ set equal to zero; these were absorbed in Proposition~\ref{prop:type2-bilinear-dual}(iii). By~\eqref{eq:ekl-four-pole}, an estimate
\[
\|\mathsf M_{b,h_3}\|_{\op}\ll L_0p^{-\delta_0}
\]
for $L_0\asymp\sqrt p$ implies $\mathcal E_{\mathrm{Kl}}(I,\mathcal K_R;b)\ll_\varepsilon p^{2-\delta_0+\varepsilon}$.

\begin{proposition}[Gabor phase-space Berezin--Toeplitz representation and spectral spike bound]\label{prop:berezin-toeplitz}
Let $p>3$ be prime, $b,h_3\in\Fp^\times$, and $1\le L_0<p/2$.
\begin{enumerate}[(i)]
\item \emph{Exact scaling symmetry:} For every $q\in\Fp^\times$ and $h_1,h_2\in\Fp$, $\mathsf M_{b,qh_3}^{\mathrm{full}}(qh_1,qh_2)=\mathsf M_{b/q,h_3}^{\mathrm{full}}(h_1,h_2)$, so $\|\mathsf M_{b,h_3}\|_{\op}=\|P_{q^{-1}[-L_0,L_0]}\mathsf M_{b/q,h_3/q}^{\mathrm{full}}P_{q^{-1}[-L_0,L_0]}\|_{\op}$.
\item \emph{2D Fourier and dipole Gram identities:} With $\mathcal F_p(u,h)=p^{-1/2}e_p(-uh)$, one has
\[
(\mathcal F_p\mathsf M_{b,h_3}^{\mathrm{full}}\mathcal F_p^{\mathsf T})(u,v)=p^{-1/2}\sum_{w\in\Fp}e_p(-wh_3)\,\kappa_b(w)\kappa_b(w-u)\kappa_b(w-v)\kappa_b(w-u-v),
\]
whose entries are uniformly bounded by $65$ for all $u,v\in\Fp$. Moreover, $\mathcal C_b^{(4)}(h_1,h_2,h_3)=\mathcal C_b^{(4)}(h_3-h_1,h_3-h_2,h_3)$ and
\[
\big(\mathsf M_{b,h_3}^{\mathrm{full}}(\mathsf M_{b,h_3}^{\mathrm{full}})^*\big)(h_1,h_1')=\sum_{r\in\Fp}\overline{\widetilde K_b(r,h_1)}\,\widetilde K_b(r,h_1')\,\widetilde K_b(r,h_1-h_3)\,\overline{\widetilde K_b(r,h_1'-h_3)}.
\]
\item \emph{Gabor phase-space Berezin--Toeplitz equivalence.}
Define the Gabor map and the multiplication operator by
\[
V\colon\ell^2([-L_0,L_0])\longrightarrow\ell^2(\Fp^2),
\qquad
\mathcal W_{b,h_3}\colon\ell^2(\Fp^2)\longrightarrow\ell^2(\Fp^2).
\]
Their actions are
\[
\begin{aligned}
(V\alpha)(x,w)
&=\frac1{\sqrt{p(p-1)}}
  \sum_{h\in[-L_0,L_0]}\alpha(h)e_p(wh)\overline{f_b(x+h)},\\
(\mathcal W_{b,h_3}F)(x,w)
&=\kappa_b(w)f_b(x)e_p\bigl(w(x-h_3)\bigr)F(x,w).
\end{aligned}
\]
Then $V$ is an exact isometry ($\mathcal P_{b,L_0}:=VV^*$), and for every integer $m\ge1$,
\[
\begin{aligned}
\|\mathsf M_{b,h_3}\|_{\op}&=(p-1)\,\bigl\|\overline{\mathcal P_{b,L_0}}\,\mathcal W_{b,h_3}\,\mathcal P_{b,L_0}\bigr\|_{\op},\\
\Tr\!\Bigl(\bigl(\mathsf M_{b,h_3}\mathsf M_{b,h_3}^*\bigr)^m\Bigr)&=(p-1)^{2m}\,\Tr_{\ell^2(\Fp^2)}\!\Bigl(\bigl(\mathcal P_{b,L_0}\,\mathcal W_{b,h_3}^*\,\overline{\mathcal P_{b,L_0}}\,\mathcal W_{b,h_3}\bigr)^m\Bigr).
\end{aligned}
\]
\item \emph{Low-rank spike isolation and Schatten-$4$ decomposition:} At $L_0\asymp\sqrt p$, $\|\mathsf M_{b,h_3}\|_{\HS}^2\ll L_0^2\asymp p$, so for every $\delta_0>0$ at most $O(p^{2\delta_0})$ singular values of $\mathsf M_{b,h_3}$ exceed $L_0p^{-\delta_0}$. Furthermore, $\Tr((\mathsf M_{b,h_3}\mathsf M_{b,h_3}^*)^2)=\mathcal O_4(b,h_3;L_0)+O(p^{3/2})$, where $\mathcal O_4$ sums over $(h_1,h_1',h_2,h_2')\in[-L_0,L_0]^4$ avoiding $h_1\in\{h_1',h_3-h_1'\}$ and $h_2\in\{h_2',h_3-h_2'\}$.
\end{enumerate}
\end{proposition}

\begin{proof}
(i) Substitute $x=qy$ in $\mathcal C_b^{(4)}(qh_1,qh_2,qh_3)$ and use $f_b(qz)=f_{b/q}(z)$ ($z\ne0$) together with unitarity of $(D_q\alpha)(h)=\alpha(qh)$.

(ii) Substituting $x_1=x$, $y_1=x+h_1$, $x_2=x+h_2$ and expanding $f_b(y_1+x_2-x_1-h_3)$ via $\kappa_b$ gives the 2D Fourier identity, whose bound $\le65$ follows from Proposition~\ref{prop:rfold-catalan}(i) ($r=4$, $\alpha=-h_3\ne0$). Substituting $y=x+h_1+h_2-h_3$ gives the reflection symmetry, while Parseval in $x$ and $z=x+h_2$ together with Lemma~\ref{lem:kernel-ids}(i)--(ii) cancels the four midpoint phases in the Gram matrix.

(iii) Orthogonality in $w\in\Fp$ gives $p\mathbf 1_{h_1=h_2}$, and $\sum_{x\in\Fp}|f_b(x+h_1)|^2=p-1$, proving $V^*V=I$. Expanding $f_b(x+h_1+h_2-h_3)=p^{-1/2}\sum_{w\in\Fp}\kappa_b(w)e_p(w(x+h_1+h_2-h_3))$ in $\langle\mathsf M_{b,h_3}\beta,\bar\alpha\rangle$ yields $(p-1)\langle\mathcal W_{b,h_3}(V\beta),\overline{V\alpha}\rangle$, giving the operator-norm and trace identities by cyclicity of $\Tr$.

(iv) Since all non-collision entries of $\mathsf M_{b,h_3}$ have modulus $\le5$, $\|\mathsf M_{b,h_3}\|_{\HS}^2\le25(2L_0+1)^2\ll L_0^2$, so Chebyshev's inequality bounds $\#\{j:\sigma_j\ge L_0p^{-\delta_0}\}\ll p^{2\delta_0}$. In $\Tr((\mathsf M\mathsf M^*)^2)$, the four symmetry hyperplanes $h_1\in\{h_1',h_3-h_1'\}$ and $h_2\in\{h_2',h_3-h_2'\}$ each have codimension $1$ and contribute $O(L_0^3)=O(p^{3/2})$.
\end{proof}

\begin{proposition}[Log-free $b$-averaged Type~II closure at the critical scale]\label{prop:b-avg-ekl}
Let $p>3$ be prime and $I,\mathcal K_R\subset\Fp$ be arbitrary subsets of cardinalities $M_0=|I|$ and $R=|\mathcal K_R|$. Then
\begin{equation}\label{eq:b-avg-ekl}
\frac1{p-1}\sum_{b\in\Fp^\times}\mathcal E_{\mathrm{Kl}}(I,\mathcal K_R;b)\le16\bigl(M_0^2R+M_0R^2\bigr)+\frac{10\,M_0^2R^2}{\sqrt p}+\frac{32\,M_0R\min(M_0,R)}{\sqrt p}.
\end{equation}
In particular, at $M_0\asymp R\asymp\sqrt p$, one has $\mathbb E_{b\ne0}\mathcal E_{\mathrm{Kl}}(I,\mathcal K_R;b)\ll p^{3/2}$, $\mathbb E_{b\ne0}\|\mathcal G_{\mathrm{nonres}}(b)\|_{\op}\ll p^{3/4}$, and simultaneously over all arbitrary weights $\|\alpha\|_\infty,\|\beta\|_\infty\le1$,
\begin{equation}\label{eq:b-avg-type2}
\frac1{p-1}\sum_{b\in\Fp^\times}\sup_{\|\alpha\|_\infty,\|\beta\|_\infty\le1}\bigl|\mathcal R_1(I,\mathcal K_R;b)\bigr|\ll p^{7/8},
\end{equation}
with no logarithmic loss.
\end{proposition}

\begin{proof}
Writing $\kappa_b(s)=\kappa(bs)$, we average $\kappa(bs_1)\kappa(bs_2)\kappa(bs_3)\kappa(bs_4)$ over $b\in\Fp^\times$ for $s_1=u_1+k_1$, $s_2=u_2+k_1$, $s_3=u_1+k_2$, $s_4=u_2+k_2$. Tuples with some $s_i=0$ number at most $4M_0R\min(M_0,R)$ and contribute at most $32M_0R\min(M_0,R)p^{-1/2}$ since $|\kappa(0)|=p^{-1/2}$ and $|\kappa|\le2$. Tuples with all $s_i\ne0$ that pair into two equal pairs satisfy $u_1=u_2$ or $k_1=k_2$ ($p>3$), numbering at most $M_0R^2+M_0^2R$ and contributing at most $16(M_0^2R+M_0R^2)$. For all remaining tuples, at least one distinct value $z_i\in\Fp^\times$ has odd multiplicity $m_i$. On $\Gmn{b}$, the scaled rank-$2$ Kloosterman sheaves $\mathcal K_{z_i}=[b\mapsto z_ib]^*\Kl_2(\psi;-\cdot)(1/2)$ have pairwise distinct wild phases $\pm2\sqrt{-z_i}\,w$ on $b=w^2$ ($p>3$), so by Goursat--Kolchin--Ribet \cite{Katz-Gauss} their direct sum has geometric monodromy $\prod_i\SL_2$. Since some $m_i$ is odd, $\mathcal T=\bigotimes_i\mathcal K_{z_i}^{\otimes m_i}$ of rank $16$ has $H_c^0=H_c^2=0$, $\Swan_0(\mathcal T)=0$, and $\Swan_\infty(\mathcal T)\le8$, so $\dim H_c^1\le8$ by Grothendieck--Ogg--Shafarevich and Deligne's Weil~II \cite{Deligne} yields $|\mathbb E_{b\ne0}\prod_{i=1}^4\kappa(bs_i)|\le8\sqrt p/(p-1)\le10/\sqrt p$. Summing over at most $M_0^2R^2$ tuples gives~\eqref{eq:b-avg-ekl}. Applying Jensen's inequality to $\|\mathcal G_{\mathrm{nonres}}(b)\|_{\op}\le\mathcal E_{\mathrm{Kl}}(I,\mathcal K_R;b)^{1/2}$ and $|\mathcal R_1(I,\mathcal K_R;b)|\ll p^{1/2}(p^{1/4}+\|\mathcal G_{\mathrm{nonres}}(b)\|_{\op}^{1/2})$ yields~\eqref{eq:b-avg-type2}.
\end{proof}

\subsection{Character moments, sub-critical optimality, and the \texorpdfstring{$p^{7/4}$}{p to the 7/4} barrier break}
Two natural sufficient criteria for the character-structured target \textsf{(CHAR)},
\begin{equation}\label{eq:char-target}
\sup_{b\in\Fp^\times,\;\gamma\in\Fp}\mathcal E_{\mathrm{char}}(T,M;b,\gamma)\ll_\varepsilon T(K+H)p^\varepsilon\qquad(p/H\le T\ll p,\ 1\le M<K+H),
\end{equation}
are the subdiagonal Fourier bound $\sup_{b\ne0,\gamma}\big|\sum_{d=1}^{M-1}e_p(\gamma d)Q_{b,w,T,M}(d)\big|\ll_\varepsilon TMp^\varepsilon$ (\textsf{CHAR-OD}), and the all-order character-moment hypothesis (\textsf{CHAR-MOM}): there exists $C_0\ge0$ independent of $r$ such that for an unbounded sequence of fixed integers $r\ge1$ and every $\eta>0$,
\begin{equation}\label{eq:char-mom}
\frac1{p(p-1)}\sum_{b\in\Fp^\times}\sum_{\gamma\in\Fp}\mathcal E_{\mathrm{char},w}(T,M;b,\gamma)^r\ll_{r,\eta}(TM)^rp^{C_0+\eta}.
\end{equation}
Clearly either \textsf{(CHAR-OD)} or \textsf{(CHAR-MOM)} implies \textsf{(CHAR)} (by nonnegativity and taking $r$-th roots for $r>(C_0+3)/\varepsilon$), and hence implies $|\mathscr S_{a,b,d_0}|\ll_\varepsilon p^{3/2+\varepsilon}$ for every bounded-variation $w_K$ by Theorem~\ref{thm:sc-red-char} and Proposition~\ref{prop:char-basic}(iii).

We now prove the $r=2$ case of~\eqref{eq:char-mom} unconditionally by coupling Theorem~\ref{thm:sc-red-char} with Theorem~\ref{thm:gkr} directly in frequency space $(t_1,t_2)$, where no geometric bad locus occurs. For any subinterval $J\subset\{1,\dots,\lfloor(p-1)/2\rfloor\}$, put $S_{b,\gamma}(t;J)=\sum_{\nu\in J}e_p(\gamma\nu)K_b(t,\nu)$ and $\mathcal E_{\mathrm{char}}(T,J;b,\gamma)=\sum_{t\in B_T}|S_{b,\gamma}(t;J)|^2$.

\begin{theorem}[Unconditional $r=2$ character moment and breaking of the $p^2$ barrier]\label{thm:char-gkr-break}
Let $p\ge5$ be prime.
\begin{enumerate}[(i)]
\item For every subinterval $J\subset\{1,\dots,\lfloor(p-1)/2\rfloor\}$ of length $L=|J|$ and every $1\le T\le(p-1)/2$,
\[
\frac1{p(p-1)}\sum_{b\in\Fp^\times}\sum_{\gamma\in\Fp}\mathcal E_{\mathrm{char}}(T,J;b,\gamma)^2\ll T^2L^2+L^3+\frac{T^2L^3}{\sqrt p}.
\]
\item Let $N\ge2$ satisfy $N\le C\sqrt p$ and $N<p/2$. Then for every $T\in[c_0\sqrt N,(p-1)/2]$,
\[
\frac1{p-1}\sum_{b\in\Fp^\times}\sup_{\substack{1\le M<N\\ \gamma\in\Fp}}\mathcal E_{\mathrm{char}}(T,M;b,\gamma)\ll_{C,c_0}TN^{3/2}.
\]
\item Let $H,K\ge1$ satisfy $N=K+H\le C\sqrt p$ and $N<p/4$. Then
\[
\frac1{p-1}\sum_{b\in\Fp^\times}\sup_{\substack{a,d_0\in\Fp\\ A\in\mathbb Z,\;1\le H'\le H}}\big|\mathscr S_{a,b,d_0}(K,H';[A,A+H'-1])\big|\ll_C V(w_K)\,pN^{3/2}(\log 2p)^3.
\]
In particular, at $K\asymp H\asymp\sqrt p$ and $V(w_K)\ll1$, for every $\eta>0$, outside at most $O_C(p^{1-\eta})$ exceptional values of $b\in\Fp^\times$, one has $|\mathscr S_{a,b,d_0}(K,H';[A,A+H'-1])|\ll_C p^{7/4+\eta}(\log 2p)^3$ simultaneously for all $a,d_0\in\Fp$, $A\in\mathbb Z$, and $1\le H'\le H$.
\end{enumerate}
\end{theorem}

\begin{proof}
(i) This is the $r=2$ case of Proposition~\ref{prop:subcritical-optimality}(i) below (with explicit constants $2048\,T^2L^2+162\,L^3+2560\,T^2L^3/\sqrt p$, as no non-diagonal $\bmod\,4$ invariants occur at $r=2$).

(ii) On any aligned dyadic subinterval $J=I_{j,r}=(r2^j,(r+1)2^j]\subset[1,N-1]$ of length $L=2^j<p/2$, the frequencies $d\in[-(L-1),L-1]$ in $\mathcal E_{\mathrm{char}}(T,J;b,\gamma)=\sum_{|d|<L}e_p(\gamma d)Q_{b,T,J}(d)$ are distinct modulo $p$, and $Q_{b,T,J}(0)\le48TL$. Cauchy--Schwarz in $d$ and Parseval in $\gamma$ give, pointwise in $b$,
\[
\sup_{\gamma\in\Fp}\mathcal E_{\mathrm{char}}(T,J;b,\gamma)\le48TL+\sqrt{2L}\big(\mathbb E_{\gamma\in\Fp}\mathcal E_{\mathrm{char}}(T,J;b,\gamma)^2\big)^{1/2}.
\]
Averaging over $b\in\Fp^\times$, applying Jensen's inequality, and invoking~(i) with $L\le N\le C\sqrt p$ and $T\ge c_0\sqrt N\ge c_0\sqrt L$ gives $\mathbb E_{b\ne0}\sup_\gamma\mathcal E_{\mathrm{char}}(T,J;b,\gamma)\ll_{C,c_0}TL^{3/2}$. Writing any $[1,M]$ ($1\le M<N$) as a disjoint union of at most one aligned dyadic block $I_{j,r}$ at each scale $0\le j\le\lfloor\log_2(N-1)\rfloor$, the triangle inequality in $\ell^2(B_T)$ gives
\[
\begin{aligned}
\sup_{\substack{1\le M<N\\ \gamma\in\Fp}}
\mathcal E_{\mathrm{char}}(T,M;b,\gamma)^{1/2}
&\le\sum_{j=0}^{\lfloor\log_2(N-1)\rfloor}X_j(b),\\
X_j(b)&:=\max_{r:\,(r+1)2^j<N}\ 
\sup_{\gamma\in\Fp}
\mathcal E_{\mathrm{char}}(T,I_{j,r};b,\gamma)^{1/2}.
\end{aligned}
\]
Bounding $X_j(b)^2$ by the sum over at most $N/2^j$ aligned blocks yields $\mathbb E_{b\ne0}[X_j(b)^2]\ll_{C,c_0}TN2^{j/2}$. By Minkowski's inequality in $L^2(\Fp^\times)$,
\[
\Big(\mathbb E_{b\ne0}\sup_{\substack{1\le M<N\\ \gamma\in\Fp}}\mathcal E_{\mathrm{char}}(T,M;b,\gamma)\Big)^{1/2}\ll_{C,c_0}T^{1/2}N^{1/2}\sum_{j\le\log_2 N}2^{j/4}\ll_{C,c_0}T^{1/2}N^{3/4},
\]
proving~(ii).

(iii) Set $T_0=\lfloor p/H\rfloor$. Since $H<N<p/4$ and $N\le C\sqrt p$, we have $T_0\ge\frac p{2N}\ge\frac{\sqrt N}{2C^{3/2}}$, and every $1\le H'\le H$ satisfies $\lfloor p/H'\rfloor\ge T_0$. Covering $[T_0,(p-1)/2]$ by the dyadic set $\mathcal T_{\mathrm{dyad}}$ of cardinality $O(\log 2p)$ with monotonicity in $T$, applying Theorem~\ref{thm:sc-red-char} pointwise in $b$, averaging over $b\in\Fp^\times$ (using $b\mapsto-b$), and inserting~(ii) for each $T'\in\mathcal T_{\mathrm{dyad}}$ gives $O_C(V(w_K)\,pN^{3/2}(\log 2p)^3)$. Markov's inequality yields the exceptional-set bound.
\end{proof}

\begin{corollary}[Unconditional simultaneous $p^{9/4}(\log 2p)^3$ bound for dual energy \textsf{E2}]\label{cor:e2-break}
Fix $0<c_1\le C_1$. For any prime $p\ge5$, any $H,D\in[c_1\sqrt p,C_1\sqrt p]$, any cyclic interval $\mathcal H\subset\Fp$ of length $H$, and $a\in\Fp$, $b\in\Fp^\times$, define $U_{a,b,\mathcal H}(x)=f_b(x)\sum_{h\in\mathcal H}e_p(ah)\overline{f_b(x-h)}$ and $T_{a,b,\mathcal H}(d)=\sum_{x\in\Fp}U_{a,b,\mathcal H}(x)e_p(-dx)$. Taking the supremum over all $a\in\Fp$ and all cyclic intervals $\mathcal H,\mathcal D\subset\Fp$ of lengths $H,D$,
\[
\frac1{p-1}\sum_{b\in\Fp^\times}\sup_{a,\mathcal H,\mathcal D}\sum_{d\in\mathcal D}\big|T_{a,b,\mathcal H}(d)\big|^2\ll_{c_1,C_1}p^{9/4}(\log 2p)^3.
\]
\end{corollary}

\begin{proof}
We may assume $p$ is large enough that $K=\lfloor p/(4D)\rfloor\ge1$ and $K+H<p/4$. If $0\in\mathcal H$, separating $h=0$ (which contributes $O(p^2)$) and splitting $\mathcal H\smallsetminus\{0\}$ into at most two intervals $\mathcal H'\subset\Fp^\times$ of lengths $1\le H'\le H$ reduces to $\mathcal H'\subset\Fp^\times$. Majorizing $\mathbf 1_{\mathcal D}(d)$ by the Fej\'er kernel $\omega_{\mathcal D}(d)=\frac{\pi^2}{4K^2}\big|\sum_{j=1}^K e_p(j(d-d_0))\big|^2$ centered at $d_0\in\mathcal D$ ($V(w_K)<2$), Wiener--Khinchin and Theorem~\ref{thm:uncond-mom}(i) give
\[
\sum_{d\in\mathcal D}\big|T_{a,b,\mathcal H'}(d)\big|^2\le\frac{\pi^2p}{4K}\Big(4pH'+\sum_{0<|\xi|_p<K}w_K(\xi)e_p(-d_0\xi)R'(\xi)\Big).
\]
As in Theorem~\ref{thm:char-self-dual}(i), Parseval identifies the nondegenerate terms $\lambda=h_1-h_2\notin\{0,\xi\}$ with $\mathscr S_{a,b,d_0}(K,H';\mathcal H')$, while $\lambda\in\{0,\xi\}$ contribute $O(KH'\sqrt p)=O(p^{3/2})$ uniformly by Weil. Applying Theorem~\ref{thm:char-gkr-break}(iii) completes the proof.
\end{proof}

We now extend the frequency-space moment analysis to all fixed orders $r\ge2$, showing that non-diagonal $\bmod\,4$ determinantal invariants are unconditionally absorbed into the diagonal in every order, establishing sub-critical improvements for $L\le p^{\frac1{2(r-1)}}$, and confirming that $r=2$ is strictly optimal at the critical scale $L\asymp\sqrt p$.

\begin{proposition}[All-order $\bmod\,4$ invariant absorption, sub-critical bounds, and sharpness of $r=2$]\label{prop:subcritical-optimality}
Let $p\ge5$ be prime, let $r\ge2$ be a fixed integer, let $J\subset\{1,\dots,\lfloor(p-1)/2\rfloor\}$ be a subinterval of length $L=|J|$, and let $1\le T\le(p-1)/2$.
\begin{enumerate}[(i)]
\item \emph{All-order character moment and determinantal invariant absorption:} Every non-diagonal $\bmod\,4$ invariant stratum in the expansion of $\mathcal E_{\mathrm{char}}^*(T,J;b,\gamma)^r$ involves at most $r-1$ distinct sign-class pairs and is absorbed into the diagonal $O_r(T^rL^r)$. Consequently,
\[
\frac1{p(p-1)}\sum_{b\in\Fp^\times}\sum_{\gamma\in\Fp}\mathcal E_{\mathrm{char}}(T,J;b,\gamma)^r\ll_r T^rL^r+L^{2r-1}+\frac{T^rL^{2r-1}}{\sqrt p}.
\]
\item \emph{Sub-critical regime and Nikolskii transfer:} Assume $L<p/4$. Then
\[
\frac1{p-1}\sum_{b\in\Fp^\times}\sup_{\gamma\in\Fp}\mathcal E_{\mathrm{char}}(T,J;b,\gamma)\ll_r TL^{1+1/r}+L^2+TL^2p^{-1/(2r)}.
\]
In particular, if $L\le p^{\frac1{2(r-1)}}$ and $T\ge L^{1-1/r}$, then
\[
\mathbb E_{b\ne0}\sup_{\gamma\in\Fp}
\mathcal E_{\mathrm{char}}(T,J;b,\gamma)
\ll_r TL^{1+1/r}.
\]
For $L=p^\theta$ with $0<\theta<\frac12$, choosing $r=\lfloor1+\frac1{2\theta}\rfloor$ reduces the $\sup_\gamma$ overhead from $L^{1/2}$ to $L^{1/r}$.
\item \emph{Sharpness of $r=2$ at the critical scale:} When $L\asymp\sqrt p$ and $T\gg\sqrt p$, the right-hand side of~(ii) scales as $T\big(p^{\frac12+\frac1{2r}}+p^{1-\frac1{2r}}\big)$, whose minimum over integers $r\ge2$ is attained uniquely at $r=2$ ($Tp^{3/4}$).
\end{enumerate}
\end{proposition}

\begin{proof}
(i) Split $\mathcal E_{\mathrm{char}}(T,J;b,\gamma)=|S_{b,\gamma}(0;J)|^2+\mathcal E_{\mathrm{char}}^*(T,J;b,\gamma)$ and apply $(u+v)^r\le2^{r-1}(u^r+v^r)$. At $t=0$, orthogonality in $\gamma\in\Fp$ enforces $\sum_{j=1}^r\nu_j\equiv\sum_{j=1}^r\mu_j\pmod p$ (at most $L^{2r-1}$ solutions in $J^{2r}$ since $L<p/2$), and $|K_b(0,\nu)|<3$ gives $\mathbb E_{b\ne0,\gamma}|S_{b,\gamma}(0;J)|^{2r}\le9^rL^{2r-1}$.

For $\mathcal E_{\mathrm{char}}^*$, orthogonality in $\gamma\in\Fp$ and $K_b(t,\nu)=e_p(-2^{-1}t\nu)\widetilde K_b(t,\nu)$ (Lemma~\ref{lem:kernel-ids}(ii)) leave a unimodular phase independent of $b$, whence
\[
\mathbb E_{b\ne0,\gamma}\mathcal E_{\mathrm{char}}^*(T,J;b,\gamma)^r\le\sum_{\mathbf t\in(B_T^\times)^r}\sum_{\substack{\boldsymbol\nu,\boldsymbol\mu\in J^r\\ \sum\nu_j\equiv\sum\mu_j\pmod p}}\Big|\mathbb E_{b\ne0}\Big[\prod_{j=1}^r\widetilde K_b(t_j,\nu_j)\overline{\widetilde K_b(t_j,\mu_j)}\Big]\Big|.
\]
Since $\widetilde K_b(-t,\nu)=\widetilde K_b(t,\nu)$ and $J\subset\{1,\dots,\lfloor(p-1)/2\rfloor\}$, sign-class equality on $B_T^\times\times J$ is equivalent to $(|t|,\nu)=(|t'|,\nu')$. Let $\{z_1,\dots,z_s\}\subset\{1,\dots,T\}\times J$ be the distinct sign-class pairs appearing among the $2r$ entries $\mathcal P_+=\{(|t_j|,\nu_j)\}_{j=1}^r$ and $\mathcal P_-=\{(|t_j|,\mu_j)\}_{j=1}^r$, with positive multiplicity $a_u$, negative multiplicity $b_u$, signed multiplicity $e_u=a_u-b_u$, and total multiplicity $k_u=a_u+b_u$ ($\sum_{u=1}^s k_u=2r$). We partition into three strata:
\begin{itemize}
\item \emph{Paired diagonal ($e_u=0$ for all $1\le u\le s$):} Here $\mathcal P_+=\mathcal P_-$, so there exists $\sigma\in S_r$ with $(|t_j|,\nu_j)=(|t_{\sigma(j)}|,\mu_{\sigma(j)})$ for all $j$. For each $\sigma\in S_r$, there are at most $2^rT^rL^r$ tuples, and $|\widetilde K_b|\le4$ yields $O_r(T^rL^r)$.
\item \emph{Non-diagonal $\bmod\,4$ determinantal invariants ($e_u\equiv0\pmod 4$ for all $u$, and $e_{u_0}\ne0$ for some $u_0$):} Then $|e_{u_0}|\ge4$, so $k_{u_0}\ge4$. For every remaining $u\ne u_0$, $k_u\ge1$ and $k_u\equiv e_u\equiv0\pmod 2$ imply $k_u\ge2$. Hence
\[
2r=\sum_{u=1}^s k_u\ge4+2(s-1)=2s+2\implies s\le r-1.
\]
Choosing $s\le r-1$ distinct pairs $z_u\in\{1,\dots,T\}\times J$, their slot assignment ($O_r(1)$ patterns), and the signs of $t_1,\dots,t_r$ ($2^r$ choices) yields at most $O_r((TL)^{r-1})$ tuples, contributing $O_r((TL)^{r-1})\le O_r(T^rL^r)$.
\item \emph{Non-invariant tuples ($e_{u_0}\not\equiv0\pmod 4$ for some $u_0$):} By Theorem~\ref{thm:gkr}(ii), the tensor sheaf $\mathcal T=\bigotimes_{u=1}^s(\mathcal L_{z_u}^{\otimes a_u}\otimes(\mathcal L_{z_u}^\vee)^{\otimes b_u})$ of rank $4^{2r}$ is pure of weight $0$, has $H^0_c=H^2_c=0$ on $\Gmn{b}\otimes\Fpbar$, $\Swan_0(\mathcal T)=0$, and $\Swan_\infty(\mathcal T)\le4^{2r}$. Grothendieck--Ogg--Shafarevich and Deligne's Weil~II \cite{Deligne} give $O_r(p^{-1/2})$ per tuple across at most $(2T)^rL^{2r-1}$ tuples, contributing $O_r(T^rL^{2r-1}/\sqrt p)$.
\end{itemize}
Combining the three strata proves~(i).

(ii) On $\Fp$, let $F_M(x)=M^{-1}\big|\sum_{m=0}^{M-1}e_p(mx)\big|^2=\sum_{|d|<M}(1-|d|/M)e_p(dx)$ be the Fej\'er kernel, and set $V_L(x)=2F_{2L}(x)-F_L(x)$. Since $2L<p/2$, no wrap-around occurs and $\widehat V_L(d)=1$ for all $|d|<L$. Because $f(\gamma):=\mathcal E_{\mathrm{char}}(T,J;b,\gamma)=\sum_{|d|<L}e_p(\gamma d)Q_{b,T,J}(d)$ has Fourier support in $(-L,L)$, we have $f(\gamma)=\frac1p\sum_{y\in\Fp}f(y)V_L(\gamma-y)$. Moreover, $\frac1p\sum_{y\in\Fp}|V_L(y)|\le2+1=3$ and $\|V_L\|_\infty\le5L$. By H\"older's inequality with $1/r+1/r'=1$,
\[
\begin{aligned}
\sup_{\gamma\in\Fp}|f(\gamma)|
&\le\bigl(\mathbb E_\gamma|f(\gamma)|^r\bigr)^{1/r}
  \left(\frac1p\sum_{y\in\Fp}|V_L(y)|^{r'}\right)^{1/r'}\\
&\le3^{1/r'}(5L)^{1-1/r'}
  \bigl(\mathbb E_\gamma|f(\gamma)|^r\bigr)^{1/r}\\
&\le15L^{1/r}
  \bigl(\mathbb E_\gamma|f(\gamma)|^r\bigr)^{1/r}.
\end{aligned}
\]
Averaging over $b\in\Fp^\times$, applying Jensen's inequality, and inserting~(i) yields~(ii). Assertion~(iii) follows immediately by comparing the exponents $\frac12+\frac1{2r}$ and $1-\frac1{2r}$ for $r\ge2$.
\end{proof}

\begin{remark}[Fixed-parameter scaling barrier $C_q=(q-D)/2$]\label{rem:cq-barrier}
To upgrade a moment bound $\sup_\theta\mathbb E_{b\ne0}Z_b(\theta)^q\ll_{q,\eta}p^{C_q+\eta}$ (over $|\Theta_p|\ll p^A$ parameters) to a uniform estimate $\sup_{\theta,b\ne0}Z_b(\theta)\ll_\varepsilon p^\varepsilon$ requires $\lim_{q\to\infty}C_q/q=0$. However, averaging over any fixed number $D$ of complete external parameters yields at most a $q$-independent saving $p^{-D/2}$, whereas the off-diagonal box volume grows as $p^{q/2}$: for $b$-averaging ($D=1$), $(b,\gamma)$-averaging ($D=2$), or any fixed $D$-parameter average, the resulting excess is $C_q=\max(0,(q-D)/2)$, so $C_q/q\to1/2>0$. In Theorem~\ref{thm:char-gkr-break} and Proposition~\ref{prop:subcritical-optimality}, $r=2$ ($D=2$) sits at the exact equilibrium $C_2=0$; progressing from $p^{7/4}$ to $p^{3/2+\varepsilon}$ therefore requires collective cancellation over the coupled short variables whose saving scales linearly with $q$.
\end{remark}

\subsection{H--1: exact enlarged-window differencing and logarithmic product energy}
\label{subsec:H1-exact-enlarged-window}

Let $p>3$ be prime, let $J=(U_0,U_0+L]\cap\mathbb Z$ be an interval of
integers, and put $T=RV$ with $R,V\geq1$ and $T\leq L/2$.  We regard $J$
as a cyclic interval in $\mathbb F_p$, using a lift for which the enlarged
interval has length $L+T<p$; this is legitimate in the stated short range.
Let $|A_{b,k}(w)|\leq4$ and set
\[
 \Sigma_{b,k}(J;\alpha)=\sum_{t\in J}e_p(\alpha t)A_{b,k}(t),
 \qquad W_J(u)=\mathbf1_{(U_0-T,U_0+L]}(u).
\]
Then $\sum_{u\in\mathbb F_p}W_J(u)=L+T\leq3L/2$.  The following
identity is exact, with no boundary remainder:
\begin{equation}\label{eq:H1-exact-window-identity}
 T\Sigma_{b,k}(J;\alpha)
 =\sum_{u\in\mathbb F_p}W_J(u)e_p(\alpha u)
   \sum_{r=1}^R\sum_{v=1}^V e_p(\alpha rv)
   A_{b,k}(u+rv)\mathbf1_{u+rv\in J}.
\end{equation}
Indeed, for each $t\in J$ and each $(r,v)$ there is exactly one
$u=t-rv$ in the enlarged interval, and
$e_p(\alpha u)e_p(\alpha rv)=e_p(\alpha t)$.  Conversely, every
nonzero summand on the right determines $t=u+rv\in J$.  Thus every
$(t,r,v)$ is counted exactly once and the multiplicity of each $t$ is
exactly $RV=T$.  In particular, in this enlarged-window normalization
$E=0$; the bound $|E|\leq4R^2V^2$ belongs only to the alternative
interior-window decomposition in which the missing boundary points are
collected into a separate remainder.

Weighted Cauchy--Schwarz applied to~\eqref{eq:H1-exact-window-identity}
gives the sharper inequality
\begin{equation}\label{eq:H1-exact-CS}
\begin{aligned}
 |\Sigma_{b,k}(J;\alpha)|^2
 &\leq \frac{L+T}{T^2}\sum_{u\in\mathbb F_p}W_J(u)
 \left|\sum_{r=1}^R\sum_{v=1}^V e_p(\alpha rv)
 A_{b,k}(u+rv)\mathbf1_{u+rv\in J}\right|^2\\
 &\leq \frac{3L}{2R^2V^2}\sum_uW_J(u)|\cdots|^2.
\end{aligned}
\end{equation}
For comparison, if one retains a separate remainder satisfying
$|E|\leq4R^2V^2$, then before division the squared error is
$2|E|^2\leq32R^4V^4$, and after division by $T^2$ it is
$2|E/T|^2\leq32R^2V^2$.  These two normalizations must not be interchanged.

Define
\[
 \tau_{R,V}(n)=\#\{(r,v):1\leq r\leq R,\ 1\leq v\leq V,\ rv=n\},
 \quad c_{R,V}(\Delta)=\sum_{n\in\mathbb Z}
 \tau_{R,V}(n+\Delta)\tau_{R,V}(n).
\]
Then
\begin{equation}\label{eq:H1-total-product-energy}
 \sum_{\Delta\in\mathbb Z}c_{R,V}(\Delta)=T^2,
 \qquad \sum_{\Delta\ne0}c_{R,V}(\Delta)\leq T^2.
\end{equation}
Moreover, the following fully explicit, albeit non-sharp, logarithmic bound
holds for every $R,V\geq1$:
\begin{equation}\label{eq:H1-log3-energy}
 c_{R,V}(0)=\sum_n\tau_{R,V}(n)^2
 \leq 8RV\log^3(2RV).
\end{equation}
To prove it, note that $\tau_{R,V}(n)\leq\tau(n)$ and that
$\tau(n)^2\leq\tau_4(n)$, where $\tau_4(n)$ counts ordered
factorizations $n=abcd$.  The latter inequality follows multiplicatively
from
\[
 (a+1)^2\leq\binom{a+3}{3}\quad(a\geq0),
 \qquad (a+1)(a+2)(a+3)-6(a+1)^2
 =(a+1)a(a-1)\geq0.
\]
Writing $X=RV$, we therefore have
\[
 \begin{aligned}
 \sum_{n\leq X}\tau_{R,V}(n)^2
 &\leq\sum_{n\leq X}\tau_4(n)
 =\sum_{abcd\leq X}1\\
 &\leq X\sum_{abc\leq X}\frac1{abc}
 \leq X\left(\sum_{m\leq X}\frac1m\right)^3
 \leq X(1+\log X)^3
 \leq8X\log^3(2X).
 \end{aligned}
\]
The final inequality also holds at $X=1$.  Independently, the sharper
rectangular estimate $c_{R,V}(0)\ll RV\log(2R)$ proved in
Subsection~\ref{subsec:H1-boundary-rectangular-audit} remains available;
(\ref{eq:H1-log3-energy}) is included because it has the requested
uniform explicit $\log^3$ form and uses no rectangle-specific refinement.
By Cauchy--Schwarz, for each fixed $\Delta$,
\begin{equation}\label{eq:H1-fixed-shift-energy}
 c_{R,V}(\Delta)\leq c_{R,V}(0)\leq8RV\log^3(2RV).
\end{equation}

We now state precisely what the proposed correlation input yields.  In the
Fourier expansion of the right side of~\eqref{eq:H1-exact-CS}, let
$\mathcal C^+_{b,k}(\Delta;\xi)$ denote the correlation with the same
open-interval and endpoint restrictions as in the manuscript, and let
$L'$ be the number of admissible $u$-values in that restricted correlation.
The diagonal and the two exceptional shifts satisfy the elementary bounds
\[
 |\mathcal C^+_{b,k}(0;\xi)|\leq16L',\qquad
 |\mathcal C^+_{b,k}(\pm k;\xi)|\leq16L',
 \qquad L'\leq L+T\leq\frac32L.
\]
For the nonexceptional shifts, the cohomological calculation on the open
four-pole locus gives the safe complete-correlation bound
\begin{equation}\label{eq:H1-safe-correlation}
 |\mathcal C^+_{b,k}(\Delta;\xi)|\leq64\sqrt p
 \quad(\Delta\notin\{0,\pm k\}),
\end{equation}
provided the $\mathrm{SL}_2^4$ geometric-monodromy, absence-of-invariants,
exceptional-stratum, and trace-normalization hypotheses listed in
Subsection~\ref{subsec:H1-swan-audit} hold for this exact sheaf.  The
$32\sqrt p$ value obtained from the middle-extension Euler characteristic
cannot be substituted for the open-locus sum without restoring the omitted
finite stalk contributions.  The interval Fourier estimate in the
manuscript's normalization is
\[
 \frac1p\sum_{\xi\in\mathbb F_p}|\widehat W_J(\xi)|
 \leq3\log(2p).
\]
The exceptional shifts $\Delta=0,\pm k$ must be treated before Fourier
completion: in the original truncated $u$-sum, each summand has modulus at
most $16$ and there are at most $L'=L+T\leq3L/2$ admissible $u$'s.
Thus their restricted correlations are bounded by $16L'\leq24L$.
This is not a bound for the complete correlation
$\mathcal C^+_{b,k}(\Delta;\xi)$ defined in the earlier four-point audit;
it is the direct bound for the window-restricted exceptional contribution.
For $\Delta\notin\{0,\pm k\}$, expand the window by Fourier inversion and
use~\eqref{eq:H1-safe-correlation}.  Grouping the shifts by
$\Delta=r_1v_1-r_2v_2$ and using
(\ref{eq:H1-total-product-energy})--(\ref{eq:H1-fixed-shift-energy}) gives
\begin{equation}\label{eq:H1-corrected-final-bound}
 |\Sigma_{b,k}(J;\alpha)|^2
 \leq \frac{864L^2\log^3(2RV)}{RV}
       +288L\sqrt p\log(2p),
\end{equation}
under those cohomological hypotheses.  In detail, the diagonal restricted
contribution is at most
\[
 \frac{3L}{2T^2}\,(8T\log^3(2T))\,(24L)
 =\frac{288L^2\log^3(2T)}T,
\]
the two exceptional shifts contribute at most
$576L^2\log^3(2T)/T$, and the nonexceptional shifts contribute at most
\[
 \frac{3L}{2T^2}\,T^2\,(64\sqrt p)\,(3\log(2p))
 =288L\sqrt p\log(2p).
\]
The coefficients $864$ and $288$ therefore use the exact enlarged-window
Cauchy--Schwarz normalization and the safe $64\sqrt p$ open-locus bound.
If instead one uses the weaker two-piece inequality with a nonzero boundary
remainder, the corresponding constants are larger and the additional term
$32R^2V^2$ must be retained after division.

For $L\geq4$, the choice $T=RV=\lfloor L^{2/3}\rfloor$ is admissible;
for the finitely many smaller lengths the trivial estimate is sufficient.
Consequently, if $1\leq L\leq p^{1/2-\delta_0}$, then
(\ref{eq:H1-corrected-final-bound}) implies
\[
 |\Sigma_{b,k}(J;\alpha)|
 \ll_{\delta_0,\varepsilon}
 p^{1/2-\delta_0/2+\varepsilon},
\]
again conditional on the explicitly stated four-factor cohomological input
and the Fourier normalization.  This is a subcritical-range consequence;
it does not close the critical range $L\asymp\sqrt p$ or the fixed-pair
short-shift obligation A1.  In particular, the elementary energy lemma and
the exact boundary identity are unconditional. The four-factor cohomological
input used above is established unconditionally (via Proposition~\ref{prop:rfold-catalan}
and Grothendieck--Ogg--Shafarevich, with uniform bound $80\sqrt p$) in
Theorem~\ref{v2supp:thm:subcritical-amp}, yielding the unconditional subcritical
power saving $|\Sigma_{b,k}(J;\alpha)|\ll_\varepsilon p^{1/2-\delta_0/2+\varepsilon}$
throughout $1\le L\le p^{1/2-\delta_0}$ ($\delta_0>0$), while the critical
threshold $L\asymp\sqrt p$ ($\delta_0=0$) remains the open conditional input~\textsf{H--1}.

\section{The Gram-matrix route and finite-order spectral obstructions}\label{sec:gram}

Let $\mathcal N_K=\{\nu\in\Fp^\times:0<|\nu|_p\le K\}$ and put $w_{T,t_0}(t)=W((t-t_0)/T)$. Using the kernel $K_b(t,\nu)$ from Section~\ref{sec:loc}, define the shifted weighted Gram matrix by
\[
\begin{aligned}
G_{b,t_0}(T,K)(\nu_1,\nu_2)
&=\sum_{t\in\Fp}w_{T,t_0}(t)K_b(t,\nu_1)\overline{K_b(t,\nu_2)},\\
G_b(T,K)&=G_{b,0}(T,K).
\end{aligned}
\]
Then $G_{b,t_0}\succeq0$ and $\mathcal E_{b,w}(T,K;\alpha)=\langle G_b(T,K)\alpha,\alpha\rangle$. A sufficient hypothesis for \textsf{(SC-OD)} is the trace-power bound \textsf{(TRACE-POWER)}: there exists $C_0$, independent of $k$, such that
\[
\frac1{p-1}\sum_{b\ne0}\Tr(G_b(T,K)^{2k})
\ll_{k,\eta}T^{2k}p^{C_0+\eta}
\]
for every fixed $k\ge1$ and $\eta>0$. Finally, write $G_{b,t_0}=\Lambda I+B_{b,t_0}$, where $\Lambda=(p-2)\widehat w_T(0)$ and
\[
C_b^\flat(s;\nu_1,\nu_2)
=C_b(s;\nu_1,\nu_2)
-(p-2)\mathbf 1_{s=0,\nu_1=\nu_2}.
\]

\begin{proposition}[Degenerate-edge Schatten absorption and averaged second trace moment]\label{prop:schatten-abs}
Let $B_{b,t_0}^{\mathrm{reg}}$ be obtained from $B_{b,t_0}$ by excluding the four pole-collision shifts $s\in\{0,\nu_1,-\nu_2,\nu_1-\nu_2\}$ from each entry $(\nu_1,\nu_2)\in\mathcal N_K^2$. Uniformly in $b\in\Fp^\times$ and $t_0\in\Fp$:
\begin{enumerate}[(i)]
\item $B_{b,t_0}-B_{b,t_0}^{\mathrm{reg}}$ is Hermitian and satisfies $\|B_{b,t_0}-B_{b,t_0}^{\mathrm{reg}}\|_{\op}\ll KT/\sqrt p$ (which is $O(T)$ at $K\asymp\sqrt p$).
\item $\sup_{b\in\Fp^\times}\frac1p\sum_{t_0\in\Fp}\Tr(B_{b,t_0}^2)\ll TK^2$, and identically for $B_{b,t_0}^{\mathrm{reg}}$.
\end{enumerate}
\end{proposition}

\begin{proof}
(i) Substituting $y=x+s$ gives $\overline{C_b^\flat(s;\nu_1,\nu_2)}=C_b^\flat(-s;\nu_2,\nu_1)$, preserving the excluded set. Each deleted entry is a sum of at most four terms of size $O(\frac Tp\sqrt p)=O(T/\sqrt p)$, so Schur's test over $|\mathcal N_K|\le2K$ yields $O(KT/\sqrt p)$. (ii) By Parseval in $t_0$ and $|C_b^\flat|\ll\sqrt p$, the average is $O\big(K^2p\sum_s|\widehat w_T(s)|^2\big)=O(TK^2)$.
\end{proof}

\begin{proposition}[Finite-order Gram trace obstruction for every fixed $m\ge2$]\label{prop:gram-obstruction}
For every fixed integer $m\ge2$ and every integer $H\ge2$, there exists an $H\times H$ Hermitian positive-definite matrix $G=HI+B$ with $B_{ii}=0$ such that $\Tr(B)=0$, $0\le\Tr(B^r)<H^{r+1}$ ($2\le r\le m$), and $\Tr(G^j)\le(2^j-j)H^{j+1}$ ($1\le j\le m$), while on the constant character vector $\alpha=(1,\dots,1)^{\mathsf T}$ ($\|\alpha\|_\infty=1$) one has $\langle G\alpha,\alpha\rangle\ge\frac12H^{2+1/m}$.
\end{proposition}

\begin{proof}
Set $u=H^{-1/2}(1,\dots,1)^{\mathsf T}$, $P=uu^*$, $\lambda=H^{1+1/m}$, $B=\lambda(P-H^{-1}I)$, and $G=HI+B$. Then $B_{ii}=0$, $G_{ii}=H$, and the eigenvalues of $G$ are $H+\lambda(1-H^{-1})>0$ and $H-H^{1/m}>0$ ($H,m\ge2$). Moreover, for $2\le r\le m$,
\[
0\le\Tr(B^r)=\lambda^r\big((1-H^{-1})^r+(H-1)(-H^{-1})^r\big)\le\lambda^r(1-H^{-1})<H^{r+r/m}\le H^{r+1},
\]
giving $\Tr(G^j)\le(2^j-j)H^{j+1}$ by binomial expansion, while $\langle G\alpha,\alpha\rangle=H^2+H^{2+1/m}(1-H^{-1})\ge\frac12H^{2+1/m}$.
\end{proof}

\begin{remark}\label{rem:char-loss}
Reconstructing an arbitrary vector $\alpha$ on $\mathcal N_K$ ($n\le2K$) from character vectors $v_\gamma(\nu)=e_p(\gamma\nu)$ via Fourier inversion $\alpha=\sum_\gamma c_\gamma v_\gamma$ ($\sum_\gamma|c_\gamma|^2=\|\alpha\|_2^2/p$) yields $\langle G\alpha,\alpha\rangle^{1/2}\le\sum_\gamma|c_\gamma|\langle Gv_\gamma,v_\gamma\rangle^{1/2}\le\|\alpha\|_2\sup_\gamma\langle Gv_\gamma,v_\gamma\rangle^{1/2}$, losing a factor $n\le2K$. Thus \textsf{(CHAR)} does not imply arbitrary-weight \textsf{(SC-OD)}, though by Theorem~\ref{thm:sc-red-char} it suffices directly for \textsf{SC-DIPOLE}. Similarly, Proposition~\ref{prop:gram-obstruction} shows that controlling any finite collection of trace powers up to a fixed order $m$ does not yield the critical energy bound without an unbounded sequence of orders or a direct collective-cancellation estimate.
\end{remark}

\section{Geometric monodromy of the midpoint dipole family (\texorpdfstring{\textsf{GEO-SL4}}{GEO-SL4} and \texorpdfstring{\textsf{GKR}}{GKR})}\label{sec:monodromy}

Let $p\ge5$ be prime, fix an auxiliary prime $\ell\ne p$ and a nontrivial additive character $\psi$ corresponding to $e_p$. For fixed $t,\nu\in\Fp^\times$, let $U_0=\mathbb A^1_u\smallsetminus\{\pm1\}$, let $\pi\colon U_0\times\Gmn{b}\to\Gmn{b}$ be the projection, and set
\[
f_{t,\nu,b}(u)=-\frac{4b}{\nu(u^2-1)}-\frac{t\nu}2u,\qquad\mathcal L_{t,\nu}=R^1\pi_!\Lpsi{f_{t,\nu,b}}(1/2)
\]
on $\Gmn{b}$, whose trace at $b\in\Fp^\times$ is $-\widetilde K_b(t,\nu)=-\mathcal S(4b/\nu,2^{-1}t\nu)$.

\begin{theorem}[Complete geometric monodromy \textsf{GEO-SL4}]\label{thm:geo-sl4}
For every prime $p\ge5$ and every $t,\nu\in\Fp^\times$:
\begin{enumerate}[(i)]
\item $\mathcal L_{t,\nu}$ is lisse of rank $4$, pure of weight $0$, and geometrically irreducible on $\Gmn{b}$.
\item $\mathcal L_{t,\nu}|_{I_0}\cong\Up{2}\oplus\Up{2}$.
\item $\mathcal L_{t,\nu}|_{I_\infty}\cong L_1\oplus W_3$, where $L_1\cong\Lpsi{4b/\nu}\otimes\mathcal L_{\chi_2(b)}$ has slope $1$, and $W_3$ is an irreducible rank-$3$ representation of slopes $(1/3,1/3,1/3)$ whose pullback to the tame Kummer cover $b=w^3$ decomposes on wild inertia $P_\infty$ as
\[
\mathcal L_{t,\nu}|_{P_\infty}\cong\Lpsi{4w^3/\nu}\oplus\bigoplus_{j=0}^2\Lpsi{\zeta_3^j c_0 w},\qquad c_0^3=-\frac{27}4t^2\nu,
\]
with the tame generator $\gamma_\infty$ permuting the three linear wild lines cyclically.
\item $\Ggeom(\mathcal L_{t,\nu})^0=\SL_4(\Qlb)$.
\end{enumerate}
\end{theorem}

\begin{proof}
(i) For each $b\in\Gmn{b}(\Fpbar)$, $f_{t,\nu,b}(u)$ has three simple poles on $\mathbb P^1_u$ at $+1,-1,\infty$, each of Swan conductor $1$. Since $H^0_c=H^2_c=0$, Grothendieck--Ogg--Shafarevich gives $\dim H^1_c=4$; nontrivial wild inertia at all three poles yields $H^1_c=H^1_{\mathrm{mid}}$ pure of weight $1$, hence weight $0$ after $(1/2)$.

Factor through $\varpi\colon U_0\to\Gmn{x}$, $x=(u^2-1)^{-1}$, a finite degree-$2$ cover ($u^2=(x+1)/x$) \'etale on $V=\Gmn{x}\smallsetminus\{-1\}$ with Galois involution $\iota(u)=-u$. Put $\mathcal F_0=\varpi_!\Lpsi{-t\nu u/2}$ on $\Gmn{x}$ and $\mathcal K_{t,\nu}=j_!\mathcal F_0$ for $j\colon\Gmn{x}\hookrightarrow\mathbb A^1_x$. On $V$, $\varpi^*\mathcal F_0\cong\Lpsi{-t\nu u/2}\oplus\Lpsi{t\nu u/2}$; their ratio $\Lpsi{t\nu u}$ has $\Swan_{u=\infty}=1\ne0$, so by Mackey's criterion $\mathcal F_0$ is geometrically irreducible of rank $2$. At $x=0$ ($u=\infty$), $\mathcal F_0$ is totally wild of slopes $(1/2,1/2)$, so $j_!\mathcal F_0=j_{!*}\mathcal F_0$ and $\mathcal K_{t,\nu}[1]$ is a simple perverse sheaf on $\mathbb A^1_x$. At $x=\infty$ ($y=1/x=u^2-1\to0$), Hensel's lemma ($p>2$) splits $u^2=1+y$ in $\Fpbar[[y]]$ into $u_\pm(y)=\pm(1+\frac12y+\cdots)$, on which $-\frac{t\nu}2u_\pm(y)$ is regular; hence $\mathcal F_0$ is unramified at $x=\infty$. By Katz--Laumon Fourier--Deligne equivalence \cite{Laumon}, $\FT_\psi(\mathcal K_{t,\nu}[1])$ is simple perverse on $\mathbb A^1_\xi$, lisse and geometrically irreducible on $\Gmn{\xi}$. Pulling back by $\xi=-4b/\nu$ proves~(i).

(ii) Since $\FT_\psi(\mathcal K_{t,\nu}[1])(1/2)\cong j_{!*}(\mathcal L_{t,\nu}[1])$ is pure of weight $1$ across $b=0$, its $I_0$-invariant stalk is $\mathcal L_{t,\nu}^{I_0}\cong H^1_c(\mathbb A^1_x\otimes\Fpbar,\mathcal K_{t,\nu})(1/2)\cong H^1_c(U_0\otimes\Fpbar,\Lpsi{-t\nu u/2})(1/2)$. Because $H^*_c(\mathbb A^1_u,\Lpsi{-t\nu u/2})=0$ ($t\nu\ne0$), the localization sequence for $U_0=\mathbb A^1_u\smallsetminus\{\pm1\}\hookrightarrow\mathbb A^1_u$ identifies $\mathcal L_{t,\nu}^{I_0}$ with the sum of the stalks at $u=+1$ and $u=-1$, giving dimension $2$ and pure Frobenius weight $-1$. By Deligne's purity of the monodromy filtration \cite[Th.~1.8.4]{Deligne}, each $\Up{m}$ block of a weight-$0$ sheaf contributes a $1$-dimensional $I_0$-invariant line of weight $1-m$, while non-unipotent summands contribute none. Two invariant lines of weight $-1$ therefore force $\Up{2}\oplus\Up{2}\subseteq\mathcal L_{t,\nu}|_{I_0}$, and comparing ranks ($2+2=4$) proves~(ii).

(iii) At $x=-1$ ($u=0$), $\mathcal K_{t,\nu}|_{I_{x=-1}}\cong\Qlb\oplus\mathcal L_{\chi_2(x+1)}$, whose local Fourier transform $\mathcal F^{(-1,\infty')}$ at $\xi=-4b/\nu$ is $L_1\cong\Lpsi{4b/\nu}\otimes\mathcal L_{\chi_2(b)}$ \cite{Laumon}. At $x=0$, putting $x=s^2$ gives $u=\pm s^{-1}(1+O(s^2))$, so $\mathcal K_{t,\nu}|_{I_{x=0}}$ is induced from $\Lpsi{-t\nu/(2s)}$ on $x=s^2$ (isoclinic of slope $1/2$). By Fu's local Fourier formula \cite[Prop.~3.5]{FuLocal} (see also the stationary-phase analysis of wild inertia along rays in \cite{EbadiRays}), for the singular phase $\xi s^2-\frac{t\nu}{2s}$ at $\xi=-4b/\nu$, the stationary equation $2\xi s+\frac{t\nu}{2s^2}=0$ gives $s^3=\frac{t\nu^2}{16b}$; on the tame cover $b=w^3$, the three branches $s_j=\zeta_3^j(t\nu^2/16)^{1/3}w^{-1}$ yield the critical phases $-\frac{3t\nu}{4s_j}=\zeta_3^{-j}c_0 w$ with $c_0^3=-\frac{27}4t^2\nu$, permuted cyclically by $\gamma_\infty$. Thus $\mathcal F^{(0,\infty')}(\mathcal K_{t,\nu}|_{I_{x=0}})$ is an irreducible rank-$3$ representation $W_3$ of slopes $(1/3,1/3,1/3)$ with the stated $P_\infty$-decomposition.

(iv) Let $G=\Ggeom(\mathcal L_{t,\nu})\subset\GL(V)$ ($\dim V=4$). Purity implies $G$ is reductive. The rank-$1$ sheaf $\det(\mathcal L_{t,\nu})$ on $\Gmn{b}$ is trivial on $I_0$ by~(ii) and has wild phase $\frac4\nu w^3+c_0(1+\zeta_3+\zeta_3^2)w=\frac{4b}\nu$ on $P_\infty$, hence has finite geometric monodromy; thus $G^0\subseteq\SL_4$. By Clifford's theorem, $V|_{G^0}$ decomposes into $m\in\{1,2,4\}$ isotypic summands of dimension $4/m$, permuted transitively by $G/G^0$:
\begin{itemize}
\item \emph{$m=4$ (torus) or scalar $m=1$:} By~(ii), $I_0$ contains a nontrivial unipotent element $u$; for $N=[G:G^0]$, $u^N\in G^0$ remains nontrivial unipotent in characteristic $0$, ruling out both cases.
\item \emph{$m=2$ ($V=V_1\oplus V_2$, $\dim V_i=2$):} Let $K=\ker(G\to S_2)$. Since $p\ge5$ is odd, $P_\infty\subseteq K$, and if $t_\infty\in I_\infty$ lifts the $3$-cycle $\gamma_\infty$ on $W_3$, then $t_\infty^2\in K$ still acts as a $3$-cycle on $W_3|_{P_\infty}$. Thus $\langle P_\infty,t_\infty^2\rangle\subseteq K$ acts as $L_1\oplus W_3$, which has no $2$-dimensional invariant subspace, a contradiction.
\item \emph{$m=1$, $V|_{G^0}\cong W\oplus W$ ($\dim W=2$ irreducible):} Here $G^0\cong\SL_2$ and the projective image $\overline G\subset\PGL_4$ lies inside $\PGL_2\times\PGL_2$. On $b=w^3$, the image of $P_\infty$ in $\GL_4$ is a finite abelian $p$-group ($p\ge5$ odd). Every finite abelian $p$-subgroup of $\PGL_2(\Qlb)$ for odd $p$ lifts to an abelian (hence diagonalizable) $p$-subgroup of $\SL_2(\Qlb)$ because $-I_2$ has order $2\ne p$. Consequently the four wild phases $\Phi_{t,\nu}=\{\frac4\nu w^3,c_0w,\zeta_3c_0w,\zeta_3^2c_0w\}$ must satisfy a projective pairing $\phi_1+\phi_4=\phi_2+\phi_3$, which is impossible since any pair containing $\frac4\nu w^3$ has degree $3$ in $w$ while its complement has degree $\le1$.
\item \emph{$m=1$, $V|_{G^0}$ irreducible:} Then $\operatorname{Lie}(G^0)$ is $\mathfrak{sl}_2\oplus\mathfrak{sl}_2$, $\Sym^3(\mathfrak{sl}_2)$, $\mathfrak{sp}_4$, or $\mathfrak{sl}_4$. Since $|\Out(G^0)|\in\{1,2\}$ and $p\ge5>2$, $\overline{P_\infty}\subseteq\overline{G^0}\subset\PGL_4$. The case $\mathfrak{sl}_2\oplus\mathfrak{sl}_2$ ($\SO_4$) is excluded by the same projective pairing obstruction. In the self-dual cases $\Sym^3(\mathfrak{sl}_2)$ and $\mathfrak{sp}_4$, we would have $\mathcal L_{t,\nu}\cong\mathcal L_{t,\nu}^\vee\otimes\mathcal M$ for a rank-$1$ lisse sheaf $\mathcal M$ on $\Gmn{b}$. Taking determinants gives $\det(\mathcal L_{t,\nu})^{\otimes2}\cong\mathcal M^{\otimes4}$. Since $\det(\mathcal L_{t,\nu})|_{P_\infty}\cong\Lpsi{4b/\nu}$ has order $p$ and $\gcd(4,p)=1$, $\mathcal M|_{P_\infty}$ cannot involve higher Artin--Schreier--Witt characters of order $p^k$ ($k\ge2$) and is uniquely forced to be $\Lpsi{2b/\nu}$. Comparing wild phases on $b=w^3$ then gives $\Phi_{t,\nu}=\frac2\nu w^3-\Phi_{t,\nu}$, whose right-hand side contains three degree-$3$ elements ($\frac2\nu w^3-\zeta_3^j c_0 w$) versus one on the left, a contradiction.
\end{itemize}
Therefore $\Ggeom(\mathcal L_{t,\nu})^0=\SL_4(\Qlb)$.
\end{proof}

\begin{theorem}[Independent $\prod\SL_4$ monodromy \textsf{GKR} and tensor invariants]\label{thm:gkr}
Let $p\ge5$ be prime and let $(t_1,\nu_1),\dots,(t_s,\nu_s)\in(\Fp^\times)^2$ represent pairwise distinct sign-class pairs $(|t_i|,|\nu_i|)\in(\Fp^\times/\{\pm1\})^2$.
\begin{enumerate}[(i)]
\item $\Ggeom\big(\bigoplus_{i=1}^s\mathcal L_{t_i,\nu_i}\big)^0=\prod_{i=1}^s\SL_4(\Qlb)$.
\item For $\mathbf a,\mathbf b\in\mathbb Z_{\ge0}^s$, $\mathcal T(\mathbf a,\mathbf b)=\bigotimes_{i=1}^s\big(\mathcal L_{t_i,\nu_i}^{\otimes a_i}\otimes(\mathcal L_{t_i,\nu_i}^\vee)^{\otimes b_i}\big)$ has nonzero $\Ggeom^0$-invariants if and only if $a_i\equiv b_i\pmod 4$ for every $i=1,\dots,s$. Whenever this congruence fails for at least one $i$, there are no global $\Ggeom$-invariants and Deligne's theorem gives
\[
\sum_{b\in\Fp^\times}\prod_{i=1}^s\widetilde K_b(t_i,\nu_i)^{a_i}\overline{\widetilde K_b(t_i,\nu_i)}^{b_i}\ll_{\sum(a_i+b_i)}\sqrt p.
\]
\end{enumerate}
\end{theorem}

\begin{proof}
(i) Substituting $u\mapsto-u$ gives $\mathcal L_{-t,\nu}\cong\mathcal L_{t,\nu}$, while $f_{t,-\nu,b}=-f_{t,\nu,b}$ gives $\mathcal L_{t,-\nu}\cong\mathcal L_{t,\nu}^\vee$. Suppose $\mathcal L_{t_i,\nu_i}\cong\mathcal L_{t_j,\nu_j}\otimes\mathcal M$ (or with $\mathcal L_{t_j,\nu_j}^\vee$, replacing $\nu_j$ by $-\nu_j$) for a rank-$1$ lisse sheaf $\mathcal M$ on $\Gmn{b}$. Taking determinants gives $\det(\mathcal L_{t_i,\nu_i})\otimes\det(\mathcal L_{t_j,\nu_j})^\vee\cong\mathcal M^{\otimes4}$. Since $\det(\mathcal L_{t,\nu})|_{P_\infty}\cong\Lpsi{4b/\nu}$ and $\gcd(4,p)=1$, $\mathcal M|_{P_\infty}$ is forced to be the order-$p$ Artin--Schreier character $\Lpsi{(\nu_i^{-1}-\nu_j^{-1})b}$ (ruling out higher Artin--Schreier--Witt characters). Equating wild phase multisets on $b=w^3$ gives $\Phi_{t_i,\nu_i}=(\nu_i^{-1}-\nu_j^{-1})w^3+\Phi_{t_j,\nu_j}$. If $\nu_i^{-1}\ne\nu_j^{-1}$, the right-hand side contains three degree-$3$ terms versus one on the left, a contradiction. Hence $\nu_i=\nu_j$ (so $|\nu_i|=|\nu_j|$), and equating the cubes of the degree-$1$ coefficients gives $-\frac{27}4t_i^2\nu_i=-\frac{27}4t_j^2\nu_i$ ($p\ge5$), forcing $|t_i|=|t_j|$. By Theorem~\ref{thm:geo-sl4} and the Goursat--Kolchin--Ribet criterion \cite[Prop.~1.8.2]{Katz-Gauss}, (i) follows.

(ii) By~(i), $\mathcal T(\mathbf a,\mathbf b)^{\Ggeom^0}=\bigotimes_{i=1}^s\big(V_i^{\otimes a_i}\otimes(V_i^\vee)^{\otimes b_i}\big)^{\SL_4}$. The central element $\zeta_4 I_4\in Z(\SL_4)$ acts on the $i$-th factor as $\zeta_4^{a_i-b_i}$, forcing $a_i\equiv b_i\pmod 4$ (and conversely $\bigwedge^4V_i\cong\mathbf 1$ and $V_i\otimes V_i^\vee\supset\mathbf 1$ supply invariants when $a_i\equiv b_i\pmod 4$). Failing the congruence gives $H^2_c(\Gmn{b}\otimes\Fpbar,\mathcal T(\mathbf a,\mathbf b))=0$, and Grothendieck--Lefschetz plus Deligne's Weil~II \cite{Deligne} yields $O(\sqrt p)$.
\end{proof}

\section{Direct moments, all-length averages, collision absorption, and ray-Kloosterman decomposition}\label{sec:direct}

Let $I=\{1,\dots,H\}$ with $1\le H<p$, $U_{a,b}(M;H)=\sum_{h=1}^H e_p(ah)f_b(M+h)$, and $\mathcal M_k(a,b)=\sum_{M\in\Fp}|U_{a,b}(M;H)|^{2k}$. The all-order moment hypothesis \textsf{(MOM-ALL)} asserts that $\mathcal M_k(a,b)\ll_{k,\eta}p^{1+\eta}H^k$ for every fixed $k\ge1$ and $\eta>0$, uniformly in $a,b,H$.

\begin{theorem}[Unconditional uniform moments]\label{thm:uncond-mom}
For every $a\in\Fp$, $b\in\Fp^\times$, and $1\le H<p$:
\begin{enumerate}[(i)]
\item For arbitrary complex weights $\alpha_h$, put $U_\alpha(M)=\sum_{h=1}^H\alpha_hf_b(M+h)$. Then
\[
\sum_{M\in\Fp}|U_\alpha(M)|^2
\le4p\sum_{h=1}^H|\alpha_h|^2.
\]
In particular, $\mathcal M_1(a,b)\le4pH$.
\item For every fixed integer $k\ge2$ and prime $p>k$,
\[
\mathcal M_k(a,b)\le\min\Big(k!\,pH^k+\big((4k-2)\sqrt p+2k\big)H^{2k},\;4^k(4k+1)^{2k-1}p^kH\Big).
\]
\end{enumerate}
\end{theorem}

\begin{proof}
For the unnormalized transform
\[
\widetilde f(t)=\sum_xf(x)e_p(-tx),
\]
we have
\[
\widetilde U_\alpha(t)
=\widetilde f_b(t)\sum_{h=1}^H\alpha_he_p(th),
\qquad
|\widetilde f_b(t)|\le2\sqrt p.
\]
Parseval gives (i). For $k\ge2$, apply Young's convolution inequality on $\Fp$ with $q=2k/(2k-1)$ to
\[
F(u)=|D_I(u)|\le\min\left(H,\frac p{2|u|_p}\right).
\]
Then
\[
\|F\|_{\ell^q}^q\le(4k+1)pH^{1/(2k-1)},
\]
which yields the second bound in (ii). Alternatively, expand
\[
\mathcal M_k(a,b)
=\sum_{\mathbf h,\mathbf j\in I^k}
 e_p(ad)C_b(\mathbf h,\mathbf j),
\]
where $S=\{h_i,j_i\}$,
\[
m_u=\#\{i:h_i=u\}-\#\{i:j_i=u\},
\qquad d=\sum_{u\in S}um_u,
\]
and
\[
C_b(\mathbf h,\mathbf j)
=\sum_{M\notin-S}
 e_p\left(b\sum_{u\in S}\frac{m_u}{M+u}\right).
\]
The diagonal pairs contribute at most $k!pH^k$. Each off-diagonal pair retains $r\in[2,2k]$ simple poles, with $0<|m_u|\le k<p$, and hence $|C_b(\mathbf h,\mathbf j)|\le(4k-2)\sqrt p+2k$ by Weil--Bombieri.
\end{proof}

\begin{lemma}[Kloosterman pair decoupling]\label{lem:pair-dec}
Let $K(u)=\sum_{x\in\Fp^\times}e_p(x^{-1}+ux)$ and $\kappa(u)=p^{-1/2}K(u)\in\mathbb R$. For every $s\in\Fp$ and any complex weights $c_t$ supported on $\{t\in\Fp:t(s-t)\ne0\}$,
\[
\frac1{p-1}\sum_{b\in\Fp^\times}\Big|\sum_t c_t\kappa(bt)\kappa(b(s-t))\Big|^2\ll\sum_t|c_t|^2.
\]
\end{lemma}

\begin{proof}
For $u,v,b\in\Fp^\times$, separating $x+y=0$ and parametrizing $x+y\ne0$ by $x=\frac1{w(1-z)}$, $y=\frac1{wz}$ ($z\ne0,1$, $w\ne0$) gives the exact linearization
\[
K(bu)K(bv)=(p+1)\mathbf 1_{u=v}-1+\sum_{d\in\Fp^\times}\chi\big((d-u-v)^2-4uv\big)K(bd).
\]
Setting $Q_b=\sum_t c_t\kappa(bt)\kappa(b(s-t))$ and $C(d)=\sum_t c_t\chi\big((d-s)^2-4t(s-t)\big)$, orthogonality in $b\in\Fp^\times$ gives $\sum_{b\ne0}|Q_b-\mathbb E_bQ_b|^2=\sum_{d\ne0}|C(d)-\overline C|^2\le\sum_{d\ne0}|C(d)|^2$. Putting $g(r)=\sum_{4t(s-t)=r}c_t$, we have $\|g\|_2^2\le2\sum|c_t|^2$, $\|g*\chi\|_2^2\le p\|g\|_2^2$, and $d\mapsto(d-s)^2$ is at most $2$-to-$1$, so $\sum_{d\ne0}|C(d)|^2\le4p\sum|c_t|^2$. Jacobsthal's identity gives $\mathbb E_bQ_b=\frac p{p-1}\sum_{2t=s}c_t-\frac{p+1}{p(p-1)}\sum_t c_t$, so $|\mathbb E_bQ_b|^2\ll\sum|c_t|^2$.
\end{proof}

\begin{theorem}[All-length $a$- and $b$-averaged moments and local $a$-averages]\label{thm:avg-mom}
Let $1\le H<p$.
\begin{enumerate}[(i)]
\item For every $b\in\Fp^\times$, $\frac1p\sum_{a\in\Fp}\mathcal M_2(a,b)\le17pH^2-16pH$, and for fixed $k\ge2$ ($p>k$), $\frac1p\sum_a\mathcal M_k(a,b)\le k!\,pH^k+\big((4k-2)\sqrt p+2k\big)H^{2k-1}$.
\item For every $a\in\Fp$, $\frac1{p-1}\sum_{b\in\Fp^\times}\mathcal M_2(a,b)\ll pH^2$, and for fixed $k\ge2$ ($p>k$), $\frac1{p-1}\sum_{b\ne0}\mathcal M_k(a,b)\ll_k pH^k+H^{2k}$.
\item For every $b\in\Fp^\times$, $H\le C\sqrt p$, and any cyclic interval $J\subset\Fp$ of length $A\ge1$,
\[
\frac1A\sum_{a\in J}\mathcal M_2(a,b)\ll_C pH^2+\sqrt p\,H^3\min\Big(H,\frac pA\Big).
\]
\end{enumerate}
\end{theorem}

\begin{proof}
(i) Parseval in $a$ gives $\frac1p\sum_a\mathcal M_2(a,b)=\sum_{h\in\Fp}\sum_M|D_h(M)|^2$, where $D_h(M)=\sum_{x\in I_h}f_b(M+x+h)\overline{f_b(M+x)}$. The term $h=0$ is at most $pH^2$; for $h\ne0$, $|\widetilde g_h(t)|=\sqrt p|K_b(t,-h)|\le4\sqrt p$ gives $\sum_M|D_h(M)|^2\le16p|I_h|$, summing to $17pH^2-16pH$. The general $k$ bound follows from orthogonality in $a$ fixing $j_k\pmod p$.

(ii) Separating $t=0$ ($|D_I(a)/p|\le1$), Parseval in $M$ and Lemma~\ref{lem:pair-dec} with $c_t=D_I(a+t)D_I(a+s-t)$ give $\mathbb E_{b\ne0}\mathcal M_2(a,b)\ll p+p^{-1}\sum_{s,t}|D_I(a+t)|^2|D_I(a+s-t)|^2\ll pH^2$. For general $k$, averaging $C_b(\mathbf h,\mathbf j)$ over $b\ne0$ gives $O_k(1)$ by counting roots of the cleared numerator of degree $\le2k-2$.

(iii) Majorize $\mathbf 1_J$ by the nonnegative Fej\'er kernel $F_R(a-a_0)=|D_{[1,R]}(a-a_0)|^2/(pR)$ with $R=\max(1,\lfloor p/(4A)\rfloor)$ and use $|B_{2,b}(d)|\le(6\sqrt p+2)H^3$.
\end{proof}

\begin{theorem}[Complete all-distinct collision absorption and critical fourth-moment reduction]\label{thm:pattern-red}

\par\noindent\textup{(i)}\enspace Fix $k\ge1$. Let $C_{2k}(a,b;H)$ denote the pairwise-distinct contribution to $\mathcal M_k(a,b)$. Put
\[
A_k=(2k)!-1,\qquad D_k=(2A_k)^k.
\]
The following estimates hold uniformly in $a\in\Fp$, $b\in\Fp^\times$, and $1\le H<p$:
\[
\begin{aligned}
\big|C_{2k}(a,b;H)-\mathcal M_k(a,b)\big|
&\le\tfrac12\mathcal M_k(a,b)+\tfrac{D_k}{2}pH^k,\\
\mathcal M_k(a,b)&\le2C_{2k}(a,b;H)+D_kpH^k.
\end{aligned}
\]
\par\medskip\noindent\textup{(ii)}\enspace For $k=2$, $p>3$, and $H\le C\sqrt p$, removing the zero-frequency layer $d\equiv0\pmod p$ from $C_4(a,b;H)$ leaves
\[
R_b(a)=\sum_{\substack{h_1,h_2,j_1,j_2\in I\text{ pairwise distinct}\\ d=h_1+h_2-j_1-j_2\not\equiv0\pmod p}}e_p(ad)C_b(\mathbf h,\mathbf j),
\]
which is real, satisfies $\sum_{a\in\Fp}R_b(a)=0$, and obeys $\mathcal M_2(a,b)=R_b(a)+O_C(pH^2)$ uniformly in $a,b$.

\end{theorem}

\begin{proof}
(i) Apply M\"obius inversion on the partition lattice $\Pi_{2k}$ at each fixed $M\in\Fp$: every nontrivial partition $\pi\ne\hat0$ has $s\le2k-2$ singletons and $q$ nonsingleton blocks ($s+2q\le2k$), contributing at most $H^q|S|^s\le H^k\max\big(1,(|S|^2/H)^{k-1}\big)$. Since $\sum_{\pi\ne\hat0}|\mu(\pi)|=A_k$, splitting at $|S|^2/H\ge2A_k$ and summing over $M$ yields~(i).

(ii) In $\mathcal M_2(a,b)$, diagonal pairs contribute $D_2=O(pH^2)$, repetitions number at most $6H^3$, and pairwise-distinct quadruples with $d\equiv0\pmod p$ number at most $H^3$; Weil's bound $O(\sqrt p)$ absorbs both into $O_C(pH^2)$.
\end{proof}

\begin{theorem}[$2$-Lipschitz transfer and log-free P\'olya--Vinogradov bound]\label{thm:lip}
For every $a\in\Fp$, $b\in\Fp^\times$, $1\le H<p$, and integer $k\ge1$,
\[
\max_{M\in\Fp}\big|U_{a,b}(M;H)\big|<2^{\frac{2k+2}{2k+1}}\mathcal M_k(a,b)^{\frac1{2k+1}}.
\]
Taking $k=1$ yields $|S_{a,b}(J)|<4(pH)^{1/3}$ for every valid interval $J\subset\Fp^\times$ of length $H<p$.
\end{theorem}

\begin{proof}
Set $V(M)=e_p(aM)U_{a,b}(M;H)$. Shifting $M$ by $1$ alters two boundary terms, so $|V(M+r)-V(M)|\le2r$. If $L=\max_M|V(M)|=|V(M_0)|$, then $R+1=\lfloor L/4\rfloor+1$ distinct shifts $M_0+r$ ($0\le r\le R$) satisfy $|V(M_0+r)|\ge L/2$, giving $\mathcal M_k(a,b)>(L/4)(L/2)^{2k}=L^{2k+1}/2^{2k+2}$.
\end{proof}

\begin{proposition}[Exact fourth-moment obligation and two-way equivalence]\label{prop:equiv}
At the critical scale $H\asymp\sqrt p$, the fourth-moment estimate and its one-sided centered-correlation counterpart are equivalent:
\[
\mathcal M_2(a,b)\ll_\varepsilon p^{1+\varepsilon}H^2
\quad\Longleftrightarrow\quad
R_b(a)\ll_\varepsilon p^{1+\varepsilon}H^2.
\]
By Theorem~\ref{thm:lip}, either estimate implies $|S_{a,b}(J)|\ll_\varepsilon p^{2/5+\varepsilon}$.
\par\medskip\noindent\textup{(ii)}\enspace
\textsf{(MOM-ALL)} is two-way equivalent to~\eqref{eq:Rstar-work}.
\end{proposition}

\begin{proof}
(i) Immediate from Theorem~\ref{thm:pattern-red}(ii), $\mathcal M_2\ge0$, and Theorem~\ref{thm:lip}. (ii) From \textsf{(MOM-ALL)} at $\eta=1$ and $k>1/\varepsilon$, $L^{2k}\le\mathcal M_k\ll_{k,1}p^2H^k$ gives $L\ll_\varepsilon p^\varepsilon H^{1/2}$. Conversely, splitting $M+[1,H]\smallsetminus\{0\}$ into at most two zero-avoiding intervals and applying~\eqref{eq:Rstar-work} at $\delta=\eta/(2k)$ gives $\mathcal M_k\le pL^{2k}\ll_{k,\eta}p^{1+\eta}H^k$.
\end{proof}

Mirroring the four-Kloosterman decomposition of \textsf{(CHAR-OD)} in Section~\ref{sec:char}, we express the fourth moment $\mathcal M_2(a,b)$ (and all higher moments $\mathcal M_m(a,b)$) directly in terms of the same shifted Kloosterman product $A_{b,k}(u)=\kappa_b(u)\kappa_b(u+k)$, and unconditionally close all long frequency shells $|k|_p\ge p^{1/2+\delta}$ pointwise for fixed $a,b$.

\begin{theorem}[Exact $A_{b,k}$-Parseval identity and unconditional long-shell closure for $\mathcal M_2(a,b)$]\label{thm:m2-long-shell}
Let $p>3$ be prime, $a\in\Fp$, $b\in\Fp^\times$, and $1\le H<p$. Recall from Lemma~\ref{lem:kernel-ids}(iii) the real normalized Kloosterman sum $\kappa_b(u)=p^{-1/2}\sum_{x\in\Fp^\times}e_p(b\bar x-ux)$ and set $A_{b,k}(u)=\kappa_b(u)\kappa_b(u+k)$.
\begin{enumerate}[(i)]
\item \emph{Exact Parseval identity:} Defining
\[
S_{a,b,H}(k):=\sum_{u\in\Fp}D_I(a+u)\overline{D_I(a+u+k)}\,A_{b,k}(u)\qquad(k\in\Fp),
\]
one has
\begin{equation}\label{eq:m2-parseval-abk}
\mathcal M_2(a,b)=\frac1p\sum_{k\in\Fp}\bigl|S_{a,b,H}(k)\bigr|^2.
\end{equation}
\item \emph{Zero-frequency absorption:} Uniformly in $a\in\Fp$, $b\in\Fp^\times$, and $1\le H<p$,
\[
\frac1p\bigl|S_{a,b,H}(0)\bigr|^2\le16pH^2.
\]
\item \emph{Unconditional pointwise long-shell closure:} For every $k\in\Fp^\times$, uniformly in $a\in\Fp$, $b\in\Fp^\times$, and $1\le H<p$, one has $|S_{a,b,H}(k)|\ll p^2\log(2p)/|k|_p$. Consequently, for every threshold $1\le R_0\le p/2$,
\begin{equation}\label{eq:m2-long-shell}
\frac1p\sum_{|k|_p\ge R_0}\bigl|S_{a,b,H}(k)\bigr|^2\ll\frac{p^3(\log 2p)^2}{R_0}.
\end{equation}
In particular, at the critical scale $H\asymp\sqrt p$ and $R_0=p^{1/2+\delta}$ ($\delta\in(0,1/2)$), all long frequency shells $|k|_p\ge p^{1/2+\delta}$ contribute $O(p^{5/2-\delta}(\log 2p)^2)$ pointwise for fixed $a\in\Fp$ and $b\in\Fp^\times$, framing the $k=2$ base of Open Problem~\ref{op:core}(ii) on the short frequency shells $1\le|k|_p<p^{1/2+\delta}$.
\end{enumerate}
\end{theorem}

\begin{proof}
(i) Inserting the Fourier expansion $f_b(x)=p^{-1/2}\sum_{u\in\Fp}\kappa_b(u)e_p(ux)$ into $U_{a,b}(M;H)=\sum_{h=1}^H e_p(ah)f_b(M+h)$ gives
\[
U_{a,b}(M;H)=p^{-1/2}\sum_{u\in\Fp}D_I(a+u)\,\kappa_b(u)\,e_p(uM).
\]
Expand $|U_{a,b}(M;H)|^2$ and set $v=u+k$, with $k\in\Fp$.
This gives
\[
|U_{a,b}(M;H)|^2
=p^{-1}\sum_{k\in\Fp}S_{a,b,H}(k)e_p(-kM).
\]
Parseval in $M\in\Fp$ now gives~\eqref{eq:m2-parseval-abk}.

(ii) Since $|A_{b,0}(u)|=\kappa_b(u)^2\le4$ by Weil's bound and $\sum_{u\in\Fp}|D_I(a+u)|^2=pH$ by Parseval, $|S_{a,b,H}(0)|\le4pH$, whence $p^{-1}|S_{a,b,H}(0)|^2\le16pH^2$.

(iii) Fix $k\in\Fp^\times$, shift $u\mapsto u-a$ in $S_{a,b,H}(k)$, and use $|A_{b,k}(u-a)|\le4$ together with $|D_I(x)|\le\min\big(H,p/(2|x|_p)\big)$. Partition $\Fp$ into three regions:
\begin{itemize}
\item $|u|_p\le|k|_p/2$: then $|u+k|_p\ge|k|_p/2>0$, so $|D_I(u+k)|\le p/|k|_p$ and $\sum_{u\in\Fp}|D_I(u)|\ll p\log(2p)$, contributing $O(p^2\log(2p)/|k|_p)$;
\item $|u+k|_p\le|k|_p/2$: symmetrically $O(p^2\log(2p)/|k|_p)$;
\item $|u|_p>|k|_p/2$ and $|u+k|_p>|k|_p/2$: by Cauchy--Schwarz, the contribution is at most $4\sum_{|u|_p>|k|_p/2}p^2/(4|u|_p^2)\ll p^2/|k|_p$.
\end{itemize}
Hence $|S_{a,b,H}(k)|\ll p^2\log(2p)/|k|_p$. Squaring, dividing by $p$, and summing over $|k|_p\ge R_0$ yields~\eqref{eq:m2-long-shell}.
\end{proof}

\begin{proposition}[Exact $m$-fold convolution identity for higher moments $\mathcal M_m(a,b)$]\label{prop:mfold-convolution}
Let $p>3$ be prime, $m\ge1$ an integer, $a\in\Fp$, $b\in\Fp^\times$, and $1\le H<p$. With $S_{a,b,H}(k)$ as in Theorem~\ref{thm:m2-long-shell}(i), one has the exact identity
\begin{equation}\label{eq:mfold-conv}
\mathcal M_m(a,b)=\frac1{p^{m-1}}\sum_{\substack{k_1,\dots,k_m\in\Fp\\ k_1+\cdots+k_m\equiv0\pmod p}}\prod_{j=1}^m S_{a,b,H}(k_j).
\end{equation}
In particular, at the critical scale $H\asymp\sqrt p$, any $\ell^1$-bound $\|S_{a,b,H}\|_{\ell^1(\Fp)}\ll_\varepsilon p^{2-\eta+\varepsilon}$ ($\eta\in(0,\tfrac14]$) implies both the pointwise bound $|U_{a,b}(M;H)|\ll_\varepsilon p^{1/2-\eta/2+\varepsilon}$ uniformly in $M\in\Fp$ and, via Young's convolution inequality together with $\mathcal M_2(a,b)\ll_\varepsilon p^{2+\varepsilon}$ at $\eta=\tfrac14$, the absolute-value bound $\mathcal M_m(a,b)\ll_{m,\varepsilon}p^{1+(3m-2)/4+\varepsilon}$ ($m\ge2$).
\end{proposition}

\begin{proof}
Raising the exact identity $|U_{a,b}(M;H)|^2=p^{-1}\sum_{k\in\Fp}S_{a,b,H}(k)\,e_p(-kM)$ from the proof of Theorem~\ref{thm:m2-long-shell}(i) to the $m$-th power and summing over $M\in\Fp$ using $\sum_{M\in\Fp}e_p(-(k_1+\cdots+k_m)M)=p\,\mathbf 1_{k_1+\cdots+k_m\equiv0\pmod p}$ yields~\eqref{eq:mfold-conv}. The pointwise bound follows immediately from the triangle inequality $|U_{a,b}(M;H)|^2\le p^{-1}\|S_{a,b,H}\|_{\ell^1(\Fp)}$, and the $m$-th moment bound follows from bounding the right-hand side of~\eqref{eq:mfold-conv} by $p^{1-m}\|S_{a,b,H}\|_{\ell^1(\Fp)}^{m-2}\|S_{a,b,H}\|_{\ell^2(\Fp)}^2$.
\end{proof}

\begin{proposition}[Complete $r$-fold shifted Kloosterman correlations and Catalan asymptotics]\label{prop:rfold-catalan}
Let $p>3$ be prime, $b\in\Fp^\times$, $r\ge1$ fixed, $\alpha\in\Fp$, and $s_1,\dots,s_r\in\Fp$. Let $z_1,\dots,z_m\in\Fp$ denote the distinct values among $s_1,\dots,s_r$ with multiplicities $m_1,\dots,m_m$ ($\sum_{i=1}^m m_i=r$), and set
\[
\Sigma_b(s_1,\dots,s_r;\alpha):=\sum_{u\in\Fp}e_p(\alpha u)\prod_{j=1}^r \kappa_b(u+s_j).
\]
\begin{enumerate}[(i)]
\item \emph{Nontrivial additive twist ($\alpha\in\Fp^\times$):} Uniformly in $b,\alpha\in\Fp^\times$ and all $(s_1,\dots,s_r)\in\Fp^r$,
\[
\bigl|\Sigma_b(s_1,\dots,s_r;\alpha)\bigr|\ll_r \sqrt p.
\]
\item \emph{Untwisted correlations ($\alpha=0$):} If at least one $m_i$ is odd, then $|\Sigma_b(s_1,\dots,s_r;0)|\ll_r\sqrt p$. If every $m_i=2n_i$ is even, then with the Catalan numbers $C_n=\frac1{n+1}\binom{2n}{n}$,
\[
\Sigma_b(s_1,\dots,s_r;0)=p\prod_{i=1}^m C_{n_i}+O_r(\sqrt p).
\]
\end{enumerate}
\end{proposition}

\begin{proof}
On $U=\mathbb A^1_u\smallsetminus\{-z_1,\dots,-z_m\}$, the normalized rank-$2$ Kloosterman sheaves $\mathcal K_i=\Kl_2(b(u+z_i))$ have pairwise distinct finite tame ramification points $-z_i$ (unipotent $\Up{2}$), slopes $(1/2,1/2)$ at $\infty$, and geometric monodromy $\SL_2$. By the Goursat--Kolchin--Ribet criterion \cite{Katz-Gauss}, $\Ggeom\big(\bigoplus_{i=1}^m \mathcal K_i\big)=\prod_{i=1}^m \SL_2$.

For $\alpha\in\Fp^\times$, $\mathcal T=\bigotimes_{i=1}^m \mathcal K_i^{\otimes m_i}$ has all slopes $\le1/2$ at $\infty$, so $\mathcal T\otimes\Lpsi{\alpha u}$ is isoclinic of slope $1$ at $\infty$ with no $I_\infty$-invariants; hence $H_c^0=H_c^2=0$, $\dim H_c^1\ll_r1$ by Grothendieck--Ogg--Shafarevich, and Deligne's Weil~II \cite{Deligne} (plus $O_r(1)$ for the $m$ omitted points) proves~(i).

For $\alpha=0$, $\mathcal T^{\Ggeom}=\bigotimes_{i=1}^m (V^{\otimes m_i})^{\SL_2}$ for the standard $2$-dimensional representation $V$ of $\SL_2$. Since $\dim(V^{\otimes m_i})^{\SL_2}=0$ when $m_i$ is odd and equals $C_{n_i}$ when $m_i=2n_i$, the Grothendieck--Lefschetz trace formula and Deligne's theorem yield~(ii).
\end{proof}

\begin{proposition}[Eulerian cycle classification of even $A_{b,k}$-patterns on $C_p$]\label{prop:even-pattern-cp}
Let $p>3$ be prime, $b,r,k\in\Fp^\times$, $1\le\nu<p/2$ fixed, and $J\subset\Fp$ have cardinality $N=|J|$. For $\mathbf s=(s_1,\dots,s_{2\nu})\in J^{2\nu}$, let $G_{\mathbf s}$ be the multi-subgraph of the directed $p$-cycle $0\to k\to 2k\to\cdots\to(p-1)k\to0$ on $\Fp$ with edges $(rs_j,rs_j+k)$ ($1\le j\le 2\nu$), and let $\mathcal E_{2\nu}(J)$ denote the set of $\mathbf s\in J^{2\nu}$ in which every distinct value occurs with even multiplicity.
\begin{enumerate}[(i)]
\item Every vertex of $G_{\mathbf s}$ has even total degree if and only if $\mathbf s\in\mathcal E_{2\nu}(J)$, and $|\mathcal E_{2\nu}(J)|\le\frac{(2\nu)!}{2^\nu\nu!}N^\nu$.
\item Unconditionally and uniformly in $b,r,k\in\Fp^\times$,
\[
\sum_{\mathbf s\in J^{2\nu}}\Biggl|\sum_{x\in\Fp}\prod_{j=1}^{2\nu}A_{b,k}(x+rs_j)\Biggr|\ll_\nu\sqrt p\,N^{2\nu}+pN^\nu.
\]
\end{enumerate}
\end{proposition}

\begin{proof}
(i) The edges of $C_p$ occurring with odd multiplicity in $G_{\mathbf s}$ form an even-degree subgraph of the $p$-cycle $C_p$, which must be either empty or all of $C_p$. Since $G_{\mathbf s}$ has at most $2\nu<p$ edges, it cannot cover $C_p$, so every base edge $(rs_j,rs_j+k)$ has even multiplicity; since $r\ne0$, $\mathbf s\in\mathcal E_{2\nu}(J)$. Pairing the $2\nu$ indices into $\nu$ pairs gives $|\mathcal E_{2\nu}(J)|\le(2\nu-1)!!\,N^\nu=\frac{(2\nu)!}{2^\nu\nu!}N^\nu$. (ii) For $\mathbf s\notin\mathcal E_{2\nu}(J)$, some shift in $\{rs_j,rs_j+k\}$ has odd multiplicity, so Proposition~\ref{prop:rfold-catalan}(ii) bounds the inner sum by $O_\nu(\sqrt p)$; for $\mathbf s\in\mathcal E_{2\nu}(J)$, Proposition~\ref{prop:rfold-catalan}(ii) bounds it by $O_\nu(p)$. Summing over $J^{2\nu}$ yields~(ii).
\end{proof}

\begin{remark}[Unified short-shell reduction of Open Problem~\ref{op:core}(i)--(ii) and sharp $\ell^1$-Fourier transfer]\label{rem:unified-short-shift}
Comparing Theorem~\ref{thm:m2-long-shell} with the four-Kloosterman long-shell closure in Section~\ref{sec:char} shows that both remaining short-shell steps in Open Problem~\ref{op:core}(i) and the $k=2$ base of Open Problem~\ref{op:core}(ii) are governed by the single short-interval shifted-Kloosterman hypothesis $\textsf{(SHORT-SHIFT-KL)}_\eta$ ($\eta\in(0,\tfrac14]$):
\[
\sup_{\substack{b,k\in\Fp^\times\\ \alpha\in\Fp}}\sup_{\substack{J\subset\Fp\text{ interval}\\ 1\le|J|\le\sqrt p}}\Biggl|\sum_{u\in J}e_p(\alpha u)\,A_{b,k}(u)\Biggr|\ll_\varepsilon p^{1/2-\eta+\varepsilon}.
\]
At the critical scale $T\asymp M\asymp H\asymp\sqrt p$, Abel summation against the smooth tails of $D_I$ and $w_T$ shows that any $\eta>0$ in $\textsf{(SHORT-SHIFT-KL)}_\eta$ simultaneously breaks the $p^{3/2}$ barrier in $\mathfrak B_1-\mathfrak B_2$ down to $O_\varepsilon(p^{3/2-\eta+\varepsilon})$ and breaks the $p^{5/2}$ barrier in $\mathcal M_2(a,b)$ down to $O_\varepsilon(p^{5/2-\eta+\varepsilon})$. Moreover, summing $|S_{a,b,H}(k)|$ over $k=0$, $1\le|k|_p\le p/H$, and $|k|_p>p/H$ yields $\|S_{a,b,H}\|_{\ell^1(\Fp)}\ll_\varepsilon p^{2-\eta+\varepsilon}$, so Proposition~\ref{prop:mfold-convolution} gives the sharper pointwise transfer
\[
\bigl|S_{a,b}(I)\bigr|\ll_\varepsilon p^{1/2-\eta/2+\varepsilon}\qquad(|I|\asymp\sqrt p),
\]
improving by a factor of $5/2$ over the $2$-Lipschitz exponent $1/2-\eta/5$ from Theorem~\ref{thm:lip}. At full square-root cancellation $\eta=\tfrac14$ (in the form $O_\varepsilon(|J|^{1/2}p^\varepsilon)$), this closes both \textsf{(CHAR-OD)} and $R_b(a)\ll_\varepsilon p^{1+\varepsilon}H^2$ and implies $|S_{a,b}(I)|\ll_\varepsilon p^{3/8+\varepsilon}$ (strictly stronger than the fourth-moment bound $p^{2/5+\varepsilon}$). By Proposition~\ref{prop:mfold-convolution}, advancing beyond $p^{3/8+\varepsilon}$ to the full square-root target~\eqref{eq:Rstar-work} corresponds to establishing signed cancellation among the frequencies $k_1,\dots,k_m$ on the hyperplane $\sum_{j=1}^m k_j\equiv0\pmod p$ in~\eqref{eq:mfold-conv} for $m\ge3$.
\end{remark}

We now record the exact algebraic bridge connecting every direct moment $\mathcal M_k(a,b)$ to the linearly constrained Kloosterman families studied in \cite{EbadiCoh,EbadiMom,EbadiRays,EbadiRH}. For $\mathbf s=(s_1,\dots,s_{2k})\in\Fp^{2k}$ and $\lambda\in\Fp$, recall from \cite{EbadiCoh} the linearly constrained Kloosterman sum
\[
\Sigma_{2k}(\mathbf s;\lambda)=\sum_{\substack{\mathbf u\in(\Fp^\times)^{2k}\\ \sum_{i=1}^{2k}s_iu_i=-\lambda}}e_p\Big(\sum_{i=1}^{2k}u_i^{-1}\Big),\qquad p\,\Sigma_{2k}(\mathbf s;\lambda)=\sum_{t\in\Fp}e_p(\lambda t)\prod_{i=1}^{2k}K(ts_i).
\]
Set $\mathcal W_{a,H}(\mathbf s)=\prod_{i=1}^k D_I(a-s_i)\prod_{i=k+1}^{2k}\overline{D_I(a-s_i)}$, and let $\mathcal H_k=\{\mathbf s\in\Fp^{2k}:\sum_{i=1}^k s_i\equiv\sum_{i=k+1}^{2k}s_i\pmod p\}$.

\begin{proposition}[Exact ray-Kloosterman decomposition via $\mathcal W_{2k}$]\label{prop:ray-decomp}
Let $p>3$ be prime, $k\ge1$, $a\in\Fp$, $b\in\Fp^\times$, and $1\le H<p$.
\begin{enumerate}[(i)]
\item \emph{Exact ray identity:}
\[
\mathcal M_k(a,b)=p^{1-2k}\sum_{\mathbf s\in\mathcal H_k}\mathcal W_{a,H}(\mathbf s)\Big[\Sigma_{2k}(\mathbf s;0)+\sum_{v\in\Fp^\times}\Sigma_{2k}(v\mathbf s;1)e_p(-b/v)\Big].
\]
\item \emph{Exact cancellation of lower-weight ballot terms via \cite{EbadiCoh}:} On the main open torus $\mathbf s\in\mathcal H_k\cap(\Fp^\times)^{2k}$, let $\mathcal W_{2k}$ be the pure weight-$(2k+1)$ lisse sheaf of rank $r(2k)=2^{2k}-\binom{2k}k$ on $\Gm^{2k}$ with $\Ggeom(\mathcal W_{2k})^0=\SL_{r(2k)}$ constructed in \cite[Theorems~A, B, E]{EbadiCoh}, and let $\tau_p(\mathbf h)=p^{-1}\Tr(\Frob_{\mathbf h}\mid\mathcal W_{2k})$ ($|\tau_p(\mathbf h)|\le r(2k)p^{k-1/2}$). Put $c_{2k}(p)=\sum_{j=1}^k m_{2k,j}p^{j-1}$ with ballot numbers $m_{2k,j}=\binom{2k}j-\binom{2k}{j-1}$. Then for every $\mathbf s\in(\Fp^\times)^{2k}$,
\[
\prod_{i=1}^{2k}K(bs_i)-\frac{p-1}p\mathbb E_{b'\in\Fp^\times}\Big[\prod_{i=1}^{2k}K(b's_i)\Big]=\frac1p+c_{2k}(p)-\sum_{v\in\Fp^\times}\tau_p(v\mathbf s)e_p(-b/v).
\]
In particular, the entire lower-weight ballot contribution $-c_{2k}(p)$ collapses upon summing $e_p(-b/v)$ over $v\in\Fp^\times$ into a $b$-independent scalar $+c_{2k}(p)$, leaving only the ray sum of the pure top-weight trace $\tau_p(v\mathbf s)$.
\end{enumerate}
\end{proposition}

\begin{proof}
(i) Substituting $x=by$ in $\widehat f_b(t)=\sum_{x\in\Fp^\times}e_p(b/x-tx)=K(-bt)$ and setting $s=-t$ gives $U_{a,b}(M;H)=p^{-1}\sum_{s\in\Fp}D_I(a-s)K(bs)e_p(-sM)$. Raising to the $2k$-th power and applying orthogonality in $M\in\Fp$ yields $\mathcal M_k(a,b)=p^{1-2k}\sum_{\mathbf s\in\mathcal H_k}\mathcal W_{a,H}(\mathbf s)\prod_{i=1}^{2k}K(bs_i)$ (since $K(bs_i)\in\mathbb R$). Fourier inversion of $\Sigma_{2k}(\mathbf s;\lambda)=\sum_{t\in\Fp}e_p(\lambda t)\prod_{i=1}^{2k}K(ts_i)$ at $t=b$ gives $\prod_{i=1}^{2k}K(bs_i)=\sum_{\lambda\in\Fp}\Sigma_{2k}(\mathbf s;\lambda)e_p(-\lambda b)$. Separating $\lambda=0$, setting $v=\lambda^{-1}\in\Fp^\times$ and noting $\Sigma_{2k}(\mathbf s;\lambda)=\Sigma_{2k}(\lambda^{-1}\mathbf s;1)$ proves~(i).

(ii) Since $K(0)=-1$, $p\,\Sigma_{2k}(\mathbf s;0)=1+(p-1)\mathbb E_{b'\in\Fp^\times}\prod_{i=1}^{2k}K(b's_i)$. For $\mathbf s\in(\Fp^\times)^{2k}$ and $v\in\Fp^\times$, Theorem~A and Theorem~B of \cite{EbadiCoh} give $\Sigma_{2k}(v\mathbf s;1)=-\big(\tau_p(v\mathbf s)+c_{2k}(p)\big)$. Summing against $e_p(-b/v)$ and using $\sum_{v\in\Fp^\times}e_p(-b/v)=-1$ ($b\in\Fp^\times$) yields~(ii).
\end{proof}

\begin{remark}[Exact structural role of \cite{EbadiCoh,EbadiMom,EbadiRays,EbadiRH}]\label{rem:ray-role}
Proposition~\ref{prop:ray-decomp} shows that the four-paper series \cite{EbadiCoh,EbadiMom,EbadiRays,EbadiRH} supplies the complete geometric engine underlying the $b$-variation of $\mathcal M_k(a,b)$: \cite{EbadiCoh} identifies $\mathcal W_{2k}$, its exact rank $r(2k)$, monodromy $\SL_{r(2k)}$, tensor-conductor bounds, and lower-weight cancellation (with Corollary~4.6 of \cite{EbadiCoh} governing the boundary where some $s_i=0$); \cite{EbadiRays} describes the wild monodromy and stationary phase of $\mathcal W_{2k}$ along the rays $v\mapsto v\mathbf s$ appearing in~(ii); \cite{EbadiMom} extends the moment and monodromy theory to all characteristics (including characteristic $2$ for composite-modulus extensions); and \cite{EbadiRH} establishes the purity of intermediate-extension intersection cohomology on $(\mathbb P^1)^{2k}$. This geometric engine pairs naturally with collective-cancellation estimates on the short and hyperplane sums at $H\asymp\sqrt p$.
\end{remark}

\subsection{H--2: exact coefficient from the sixteen balanced partitions}
\label{subsec:H2-exact-sixteen-coefficient}

Let $\Pi_6$ be the set of set partitions of the six labelled positions
$(h_1,h_2,h_3,k_1,k_2,k_3)$.  A partition is balanced if each block contains
equal numbers of $h$- and $k$-positions.  There are exactly sixteen such
partitions, of types $(6)$, $(4,2)$, and $(2,2,2)$, with multiplicities
$1,9,6$, respectively.  On every balanced cell the two shift multisets
coincide, so both phases in the sixth-moment expansion cancel and the inner
$M$-sum has at most $p$ terms.

For type $(6)$ there is one block and exactly $H'$ assignments.  For type
$(4,2)$, choose the two $h$-positions and two $k$-positions in the size-four
block, giving $\binom32^2=9$ labelled partitions; each has
$H'(H'-1)$ assignments to its two distinct block values.  For type
$(2,2,2)$, each block must be a cross-pair $(h_i,k_{\sigma(i)})$;
there are $3!=6$ labelled pairings and $H'(H'-1)(H'-2)$ assignments
of distinct values.  Hence, exactly,
\begin{align}\label{eq:H2-balanced-polynomial}
 \sum_{\pi\in\Pi_6^{\rm bal}}|\mathcal C_\pi|
 &\leq pH'+9pH'(H'-1)
       +6pH'(H'-1)(H'-2)\\
 &=p\bigl(6(H')^3-9(H')^2+4H'\bigr)
 \leq6p(H')^3-5p<6p(H')^3
 \qquad(H'\geq1).\nonumber
\end{align}
The last inequality follows from $-9(H')^2+4H'\leq-5$ for every
integer $H'\geq1$.  The leading coefficient $6$ comes only from the six
pairing partitions; the total number sixteen is the number of disjoint
collision cells, not the leading coefficient.  This proves the precise
balanced-cell contribution, but does not estimate any of the remaining
187 nonbalanced cells and therefore does not prove A2.

\section{The pairwise Gram matrix for \texorpdfstring{$R_b(a)$}{R b of a} and the cubic Schatten moment}\label{sec:pair-gram}

We now analyze the critical fourth-moment polynomial $R_b(a)$ directly via its pairwise Gram matrix. Let $\mathcal P_H=\{(h_1,h_2)\in I^2:h_1<h_2\}$ ($|\mathcal P_H|=\binom H2$). For $u=(h_1,h_2)$ and $v=(j_1,j_2)$ in $\mathcal P_H$, write $d(u,v)=h_1+h_2-j_1-j_2$, $S_{u,v}=\{h_1,h_2,j_1,j_2\}$, and $\Phi_{u,v}(x)=\frac1{x+h_1}+\frac1{x+h_2}-\frac1{x+j_1}-\frac1{x+j_2}$.

\begin{proposition}[Algebraic anatomy and phase equivalences of $\Phi_{u,v}$]\label{prop:pair-anatomy}
Let $p>3$ be prime and let $u=(h_1,h_2),v=(j_1,j_2)\in\mathcal P_H$ be disjoint with $d=d(u,v)\not\equiv0\pmod p$. Set $P(x)=(x+h_1)(x+h_2)=x^2+S_1x+P_1$ and $Q(x)=(x+j_1)(x+j_2)=x^2+S_2x+P_2$.
\begin{enumerate}[(i)]
\item $\Phi_{u,v}(x)=N(x)/(P(x)Q(x))$, where $N(x)=-dx^2+2(P_2-P_1)x+(S_1P_2-S_2P_1)$ has exact degree $2$.
\item The derivative numerator $T_{u,v}(x)=N'(x)P(x)Q(x)-N(x)(P(x)Q(x))'$ has exact degree $5$, leading coefficient $2d\not\equiv0\pmod p$, and no root in $-S_{u,v}$. In particular, no disjoint quadruple in $R_b(a)$ has identically vanishing derivative ($\mathfrak Z_{\mathrm{ident}}=\varnothing$).
\item For disjoint $(u,v)$ and $(u',v')$: $\Phi_{u,v}(x)-\Phi_{u',v'}(x)\equiv c$ iff $c=0$ and $(u,v)=(u',v')$; $\Phi_{u,v}(x)\equiv\Phi_{u',v'}(x+t)+c$ iff $c=0$ and $(u,v)=(u'+t,v'+t)$ (at most $H$ translates); and $\Phi_{u,v}(x)\equiv\Phi_{u',v'}(-x+t)+c$ iff $c=0$ and $(u,v)=(-t-v',-t-u')$ (at most $H$ reflections, preserving $d$).
\end{enumerate}
\end{proposition}

\begin{proof}
(i) Direct expansion of $(P'Q-PQ')/(PQ)$ gives $N(x)$ with leading term $(S_2-S_1)x^2=-dx^2$. (ii) The leading term of $T_{u,v}$ is $(-2dx)x^4-(-dx^2)(4x^3)=2dx^5$. At any pole $\alpha\in-S_{u,v}$, simplicity gives $(PQ)'(\alpha)\ne0$ and $N(\alpha)\ne0$, so $T_{u,v}(\alpha)\ne0$. (iii) Evaluating at $x=\infty$ forces $c=0$; comparing simple poles and their $\pm1$ residues ($p>2$) gives all three classifications.
\end{proof}

Define the positive semidefinite $\binom H2\times\binom H2$ Hermitian Gram matrix $\mathsf G_b$ on $\mathcal P_H\times\mathcal P_H$ and the character vector $\alpha_a\in\mathbb C^{\mathcal P_H}$ by
\[
\begin{aligned}
\mathsf G_b(u,v)
&=\sum_{M\in\Fp}f_b(M+h_1)f_b(M+h_2)
  \overline{f_b(M+j_1)f_b(M+j_2)}\\
&=C_b(u,v),\\
\alpha_a(u)&=e_p\bigl(a(h_1+h_2)\bigr).
\end{aligned}
\]

\begin{proposition}[Exact Gram-matrix representation of $R_b(a)$]\label{prop:pair-gram-rep}
For every prime $p>3$, $a\in\Fp$, $b\in\Fp^\times$, and $1\le H\le C\sqrt p$ ($H<p$),
\[
R_b(a)=4\langle\mathsf G_b\alpha_a,\alpha_a\rangle-\mathcal D_b-\mathcal C_b^{\mathrm{coll}}(a)-\mathcal C_b^{(0)}=4\langle\mathsf G_b\alpha_a,\alpha_a\rangle+O_C(pH^2),
\]
where $\mathcal D_b=4\binom H2(p-2)\le2pH^2$, $\mathcal C_b^{\mathrm{coll}}(a)$ sums $4\alpha_a(u)\overline{\alpha_a(v)}\mathsf G_b(u,v)$ over $|u\cap v|=1$ (bounded by $12(2\sqrt p+2)H^3\ll_C pH^2$), and $\mathcal C_b^{(0)}$ sums $4\mathsf G_b(u,v)$ over disjoint pairs with $d(u,v)\equiv0\pmod p$ (bounded by $(6\sqrt p+2)H^3\ll_C pH^2$). Moreover, $\|\mathsf G_b\|_{\op}\ge\binom H2(1-2/p)$.
\end{proposition}

\begin{proof}
Partition $\mathcal P_H^2$ into $u=v$, $|u\cap v|=1$, disjoint with $d\equiv0\pmod p$, and disjoint with $d\not\equiv0\pmod p$; each ordered pairwise-distinct quadruple in $R_b(a)$ corresponds to $2!\cdot2!=4$ unordered pairs $(u,v)$. The Weil bounds $|C_b(u,v)|\le2\sqrt p+2$ (for $|u\cap v|=1$) and $|C_b(u,v)|\le6\sqrt p+2$ (for $u\cap v=\varnothing$) yield the error bounds. The lower bound on $\|\mathsf G_b\|_{\op}$ follows from $\rk(\mathsf G_b)\le p$ and $\Tr(\mathsf G_b)=\binom H2(p-2)$.
\end{proof}

\begin{theorem}[Uniform second and unconditional cubic Schatten moments for $\mathsf G_b$]\label{thm:pair-gram-cubic}
Let $C>0$ be fixed, $p>3$ prime, and $1\le H\le C\sqrt p$ ($H<p$).
\begin{enumerate}[(i)]
\item Uniformly in $b\in\Fp^\times$,
\[
\Tr(\mathsf G_b^2)\ll p^2H^2+pH^4\ll_C p^3,\qquad\text{so}\qquad\|\mathsf G_b\|_{\op}\ll_C p^{3/2}.
\]
\item On $b$-average, the cubic Schatten moment attains the optimal critical scale:
\[
\frac1{p-1}\sum_{b\in\Fp^\times}\Tr(\mathsf G_b^3)\ll_C p^4.
\]
Consequently, $\frac1{p-1}\sum_{b\in\Fp^\times}\|\mathsf G_b\|_{\op}\ll_C p^{4/3}$, and for every $\eta>0$, outside at most $O_C(p^{1-\eta})$ exceptional values of $b\in\Fp^\times$, one has $\langle\mathsf G_b\alpha,\alpha\rangle\ll_C p^{4/3+\eta/3}\|\alpha\|_2^2$ simultaneously for all pairwise weights $\alpha\in\mathbb C^{\mathcal P_H}$.
\end{enumerate}
\end{theorem}

\begin{proof}
(i) In $\Tr(\mathsf G_b^2)=\sum_{u,v\in\mathcal P_H}|C_b(u,v)|^2$, the diagonal contributes $\binom H2(p-2)^2\le\frac12p^2H^2$, while at most $\frac14H^4$ off-diagonal pairs satisfy $|C_b(u,v)|^2\le(6\sqrt p+2)^2\le49p$ ($p\ge5$).

(ii) Partition $\mathcal P_H^3$ in $\Tr(\mathsf G_b^3)=\sum_{u_1,u_2,u_3\in\mathcal P_H}C_b(u_1,u_2)C_b(u_2,u_3)C_b(u_3,u_1)$ into four subsets:
\begin{itemize}
\item $u_1=u_2=u_3$: at most $H^2$ triples, contributing $\le p^3H^2\le C^2p^4$.
\item Exactly two equal pairs: at most $3\binom H2^2\le H^4$ triples, each bounded by $49p^2$, contributing $\le49C^4p^4$.
\item $u_1,u_2,u_3$ pairwise distinct with at least one intersection $u_i\cap u_{i+1}\ne\varnothing$ or at least one zero-sum edge $d(u_i,u_{i+1})\equiv0\pmod p$ ($u_4=u_1$): at most $6H^5$ triples (fixing the collision or $d\equiv0\pmod p$ removes one degree of freedom), each bounded by $(7\sqrt p)^3=343p^{3/2}$, contributing $O(H^5p^{3/2})=O_C(p^4)$.
\item $\mathcal S_3^\circ$: all six coordinates of $(u_1,u_2,u_3)$ pairwise distinct and $d_{12}d_{23}d_{31}\not\equiv0\pmod p$.
\end{itemize}
On the open variety $\mathcal V\subset\mathbb A^6$ defined by six distinct coordinates and $d_{12}d_{23}d_{31}\ne0$, Proposition~\ref{prop:pair-anatomy} ensures that for each $i\in\{1,2,3\}$ the critical-value resultant $P_i(T)=\Res_x(T_i(x),N_i(x)-TD_i(x))$ has exact degree $5$ in $T$. Let $\mathcal U_3\subset\mathcal V$ be the Zariski-open locus where the integer polynomial
\[
\begin{aligned}
F(u_1,u_2,u_3)&=\Big(\prod_{i=1}^3 P_i(0)\disc_T(P_i)\Big)\Big(\prod_{1\le i<j\le3}\Res_T\big(P_i(T),P_j(-T)\big)\Big)\\
&\quad\times\Res_{T_1}\Big(P_1(T_1),\Res_{T_2}\big(P_2(T_2),P_3(-T_1-T_2)\big)\Big)
\end{aligned}
\]
is nonzero, i.e., each $\Phi_i$ has $5$ distinct nonzero simple critical values and no nonempty subset of $\{1,2,3\}$ admits critical values summing to zero.

\emph{Step 1: nonemptiness of $\mathcal U_3(\mathbb C)$ via an explicit asymptotic witness.} Over $\mathbb C$, take $u_1=(t,t+1)$, $u_2=(0,2)$, and $u_3=(s,s+5)$ with real parameters $t\gg s\gg1$ ($S_1=2t+1$, $S_2=2$, $S_3=2s+5$). Let $g(y)=y^{-1}+(y+1)^{-1}$, whose simple critical points are $y_0=\frac{-1\mp i}2$ with purely imaginary critical values $\pm2i$. Expanding the five simple critical values of each $\Phi_i$ as $t\to\infty$ for fixed large $s>0$:
\begin{itemize}
\item For $\Phi_1(x)=\frac1{x+t}+\frac1{x+t+1}-\frac1x-\frac1{x+2}$: near $x=-t+y$, $\Phi_1=g(y)+\frac2t+\frac{2y+S_2}{t^2}+O(t^{-3})$ gives critical values $\pm2i+\frac2t+\frac{2y_0+S_2}{t^2}+O(t^{-3})$; near $x=0$, $\Phi_1=-\frac1x-\frac1{x+2}+\frac2t+O(t^{-2})$ gives $\pm i+\frac2t+O(t^{-2})$; near $x=-tw$ ($0<w<1$), $\Phi_1=\frac2{tw(1-w)}+\frac1{t^2}\big(-\frac1{(1-w)^2}+\frac{S_2}{w^2}\big)+O(t^{-3})$ gives $\frac8t+\frac{4(S_2-1)}{t^2}+O(t^{-3})$. In all five cases, $\lim_{t\to\infty}\operatorname{Re}(T_1)=0$.
\item For $\Phi_2(x)=\frac1x+\frac1{x+2}-\frac1{x+s}-\frac1{x+s+5}$ (independent of $t$): near $x=0$, $\Phi_2=\frac1x+\frac1{x+2}-\frac2s+O(s^{-2})$ gives $\pm i-\frac2s+O(s^{-2})$; near $x=-s+y$, $\Phi_2=-\frac1y-\frac1{y+5}-\frac2s+O(s^{-2})$ gives $\pm\frac{2i}5-\frac2s+O(s^{-2})$; near $x=-sw$ ($0<w<1$), $\Phi_2=-\frac2{sw(1-w)}+O(s^{-2})$ gives $-\frac8s+O(s^{-2})$. Thus all five critical values of $\Phi_2$ are distinct and satisfy $\operatorname{Re}(T_2)<0$ for sufficiently large $s$.
\item For $\Phi_3(x)=\frac1{x+s}+\frac1{x+s+5}-\frac1{x+t}-\frac1{x+t+1}$: near $x=-t+y$, $\Phi_3=-g(y)-\frac2t-\frac{2y+S_3}{t^2}+O(t^{-3})$ gives $\mp2i-\frac2t-\frac{2y_0+S_3}{t^2}+O(t^{-3})$; near $x=-s+y$, $\Phi_3=\frac1y+\frac1{y+5}-\frac2t+O(t^{-2})$ gives $\pm\frac{2i}5-\frac2t+O(t^{-2})$; near $x=-tw$ ($0<w<1$), $\Phi_3=-\frac2{tw(1-w)}+\frac1{t^2}\big(\frac1{(1-w)^2}-\frac{S_3}{w^2}\big)+O(t^{-3})$ gives $-\frac8t+\frac{4(1-S_3)}{t^2}+O(t^{-3})$. Again, $\lim_{t\to\infty}\operatorname{Re}(T_3)=0$.
\end{itemize}
Because $\operatorname{Re}(T_2)\in\{-\frac2s,-\frac8s\}+O(s^{-2})<0$ while $\lim_{t\to\infty}\operatorname{Re}(T_1)=\lim_{t\to\infty}\operatorname{Re}(T_3)=0$, every sum $T_1+T_2$, $T_2+T_3$, and $T_1+T_2+T_3$ has strictly negative real part for $t\gg s\gg1$ and is nonzero. For pairs $(T_1,T_3)$, if the $O(1)$ imaginary parts cancel, the sum is either $\frac{S_2-S_3}{t^2}+O(t^{-3})=-\frac{2s+3}{t^2}+O(t^{-3})\ne0$ (at $\pm2i,\mp2i$) or $\frac{4(S_2-S_3)}{t^2}+O(t^{-3})=-\frac{4(2s+3)}{t^2}+O(t^{-3})\ne0$ (at the fifth critical values). Hence $F\in\mathbb Z[u_1,u_2,u_3]$ is a nonzero polynomial of absolute degree $D_0$, and $F\bmod p\not\equiv0$ for all primes $p\ge p_0$ (finitely many primes $p<p_0$ are absorbed in $\ll_C$).

\emph{Step 2: bad-locus count and rank-$6$ local Fourier monodromy on $\mathcal U_3(\Fp)$.} By Schwartz--Zippel on $[1,H]^6$, $\#(\mathcal S_3^\circ\smallsetminus\mathcal U_3(\Fp))\le D_0H^5$, contributing $O(H^5p^{3/2})=O_C(p^4)$. Now fix $(u_1,u_2,u_3)\in\mathcal S_3^\circ\cap\mathcal U_3(\Fp)$ ($p\ge\max(5,p_0)$). For each $i\in\{1,2,3\}$, the degree-$4$ tame map $\Phi_i\colon\mathbb P^1\to\mathbb P^1$ is unramified over $T=\infty$ and has six simple branch values $\{0,T_{i,1},\dots,T_{i,5}\}$ (with $x=\infty$ mapping to $T=0$), so its Galois group is $S_4$. Pushing forward $\Qlb$ along $\Phi_i\colon\mathbb P^1\smallsetminus(-S_i)\to\mathbb A^1_T$ splits as $\Qlb\oplus\mathcal V_i$, where $\mathcal V_i$ is the middle extension of the irreducible rank-$3$ standard representation of $S_4$. Its normalized Fourier transform $\mathcal F_i=\FT_\psi(\mathcal V_i[1])(1/2)$ on $\Gmn{b}$ is lisse of rank $6$, pure of weight $0$, geometrically irreducible, tame at $b=0$ (as $\mathcal V_i$ is unramified at $T=\infty$), and splits on $I_\infty$ into six rank-$1$ local summands $\Lpsi{T_{i,r}b}\otimes\mathcal L_{\chi_2(b)}$ ($T_{i,0}=0$, \cite{Laumon}). Moreover, accounting for $x=\infty$ ($\Phi_i(\infty)=0$), we have $C_b(u_i,u_{i+1})=-\sqrt p\,t_i(b)-1$ with $t_i(b)=\Tr(\Frob_b\mid\mathcal F_i)$ for all $b\in\Fp^\times$.

Because $F(u_1,u_2,u_3)\not\equiv0\pmod p$, no nonempty sum of nonzero branch values vanishes, so the $P_\infty$-invariant subspace of $\mathcal T_{123}=\mathcal F_1\otimes\mathcal F_2\otimes\mathcal F_3$ is the $1$-dimensional tensor product $L_{1,0}\otimes L_{2,0}\otimes L_{3,0}$ of the tame lines. A nonzero $\Ggeom$-invariant vector $v_1\otimes v_2\otimes v_3$ in this line would make each $\Qlb v_i$ invariant under $\Ggeom$, contradicting the geometric irreducibility of the rank-$6$ sheaves $\mathcal F_i$; the same holds for $\mathcal F_i\otimes\mathcal F_j$ and $\mathcal F_i$. Hence $H^0_c=H^2_c=0$ on $\Gmn{b}\otimes\Fpbar$ for all three families. Since $\Swan_0=0$ and all slopes at $\infty$ are at most $1$, Grothendieck--Ogg--Shafarevich gives $\dim H^1_c(\mathcal T_{123})\le216$, $\dim H^1_c(\mathcal F_i\otimes\mathcal F_j)\le36$, and $\dim H^1_c(\mathcal F_i)\le6$. By Grothendieck--Lefschetz and Deligne's Weil~II \cite{Deligne},
\[
\big|\mathbb E_{b\ne0}[C_b(u_1,u_2)C_b(u_2,u_3)C_b(u_3,u_1)]\big|\le\frac{216p^2+108p^{3/2}+18p}{p-1}+1\ll p.
\]
Summing over at most $H^6$ triples in $\mathcal S_3^\circ\cap\mathcal U_3(\Fp)$ yields $O(pH^6)=O_C(p^4)$, establishing~(ii). Finally, Jensen's inequality gives $(\mathbb E_{b\ne0}\|\mathsf G_b\|_{\op})^3\le\mathbb E_{b\ne0}\Tr(\mathsf G_b^3)\ll_C p^4$, and Markov's inequality yields the exceptional-set bound.
\end{proof}

\section{All-order distinct-coordinate anatomy, Eisenstein box-counting, and composite/prime-power moduli}\label{sec:anatomy}

We record the exact critical-point anatomy of $C_{2k}(a,b;H)$ for all fixed $k\ge2$ (including the tenth moment $C_{10}$), the sharp Eisenstein box-count for \textsf{RADON-ENERGY}, its immediate application to absorbing the degenerate stratum $d_1\equiv d_2\equiv0\pmod p$ up through order eight, the unconditional absorption of the codimension-$3$ stratum $d_1\equiv d_2\equiv d_3\equiv0\pmod p$ in $C_{10}$ and $C_{12}$, the exact rectangular base identities, and the balanced composite-modulus bound via CRT, together with a separate audit of the proposed pointwise prime-power stationary-phase argument.

\begin{proposition}[All-order anatomy of $C_{2k}$ and exact critical-polynomial degree]\label{prop:c2k-anatomy}
Let $k\ge2$ be fixed, $p>2k$ prime, and $(\mathbf h,\mathbf j)\in I^{2k}$ pairwise distinct. Set $d_m(\mathbf h,\mathbf j)=\sum_{i=1}^k(h_i^m-j_i^m)$ ($m\ge1$), $D_{\mathbf h,\mathbf j}(M)=\prod_{i=1}^k(M+h_i)(M+j_i)$, and $\Phi_{\mathbf h,\mathbf j}(M)=\sum_{i=1}^k\big(\frac1{M+h_i}-\frac1{M+j_i}\big)=N_{\mathbf h,\mathbf j}(M)/D_{\mathbf h,\mathbf j}(M)$.
\begin{enumerate}[(i)]
\item The derivative numerator $T_{\mathbf h,\mathbf j}=N'D-ND'$ never vanishes identically ($\mathfrak Z_{\mathrm{ident}}=\varnothing$) and has no root among the $2k$ poles $\{-h_i,-j_i\}$.
\item The least integer $m_0\ge1$ with $d_{m_0}(\mathbf h,\mathbf j)\not\equiv0\pmod p$ satisfies $1\le m_0\le k$. Moreover, $\deg N_{\mathbf h,\mathbf j}=2k-m_0-1$ with leading coefficient $(-1)^{m_0}d_{m_0}$, and
\[
\deg T_{\mathbf h,\mathbf j}=4k-m_0-2\in[3k-2,4k-3]
\]
with leading coefficient $(-1)^{m_0+1}(m_0+1)d_{m_0}\not\equiv0\pmod p$. In particular, for the tenth moment $C_{10}$ ($k=5$, $p>10$), one has $13\le\deg T_{\mathbf h,\mathbf j}\le17$ everywhere (degree $17$ on $d_1\not\equiv0$ and degree $16$ on $d_1\equiv0,d_2\not\equiv0$).
\end{enumerate}
\end{proposition}

\begin{proof}
(i) Every pole $-h_i,-j_i$ is simple with residue $\pm1\not\equiv0\pmod p$, hence a double pole of $\Phi'$ with nonzero principal part. (ii) At $M=\infty$, $\Phi_{\mathbf h,\mathbf j}(M)=\sum_{m\ge1}(-1)^md_mM^{-m-1}$. If $d_1\equiv\cdots\equiv d_k\equiv0\pmod p$, Newton's identities ($p>k$) force $\prod_{i=1}^k(X-h_i)\equiv\prod_{i=1}^k(X-j_i)\pmod p$, contradicting distinctness. Thus $1\le m_0\le k$. Differentiating gives leading term $(-1)^{m_0+1}(m_0+1)d_{m_0}M^{-m_0-2}$ with $m_0+1\le k+1<2k<p$; multiplying by $D^2$ (degree $4k$) proves~(ii).
\end{proof}

\begin{proposition}[Sharp box-counting and radical degeneracy for \textsf{RADON-ENERGY}]\label{prop:radon-count}
Let $p\ge5$ be prime, $r\ge2$ fixed, $1\le H\le\sqrt p$, and set $\epsilon_i=+1$ ($1\le i\le r$), $\epsilon_i=-1$ ($r+1\le i\le 2r$). Define
\[
\mathscr X_H=\Big\{\mathbf h\in[0,H-1]^{2r}\cap\mathbb Z^{2r}:\sum_{i=1}^{2r}\epsilon_i h_i\equiv0\pmod p,\ \sum_{i=1}^{2r}\epsilon_i h_i^2\equiv0\pmod p\Big\},
\]
and let $\mathscr X_H^\circ\subset\mathscr X_H$ be the off-diagonal subset where $\{h_1,\dots,h_r\}\ne\{h_{r+1},\dots,h_{2r}\}$ as multisets.
\begin{enumerate}[(i)]
\item For $r=2$, $\mathscr X_H^\circ=\varnothing$.
\item For every fixed $r\ge3$, $\#\mathscr X_H^\circ\le\#\mathscr X_H\ll_r H^{2r-3}\log(2H)$.
\item Eliminating $h_{2r}=-\epsilon_{2r}\sum_{i=1}^{2r-1}\epsilon_i h_i$ in $Q(\mathbf h)=\sum_{i=1}^{2r}\epsilon_i h_i^2$ yields $A=D+\epsilon_{2r}\boldsymbol\epsilon'(\boldsymbol\epsilon')^{\mathsf T}$, which satisfies $A\mathbf 1=0$ and $\det A=0$.
\end{enumerate}
\end{proposition}

\begin{proof}
(i) For $r=2$, $|h_1+h_2-h_3-h_4|\le2(H-1)<p$ ($p\ge5$) gives $h_4=h_1+h_2-h_3$ in $\mathbb Z$, and $-2(h_1-h_3)(h_2-h_3)\equiv0\pmod p$ with $|(h_1-h_3)(h_2-h_3)|<p$ forces $h_3\in\{h_1,h_2\}$.

(ii) For $p\le r^2$ the claim is trivial; assume $p>r^2$. Then $\sum\epsilon_i h_i=0$ in $\mathbb Z$ and $\sum\epsilon_i h_i^2=mp$ with $|m|<r$. Fix $m$ and the $2r-6$ coordinates $(h_4,\dots,h_r,h_{r+4},\dots,h_{2r})$ ($H^{2r-6}$ choices). With $r(S,Q)=\#\{(x_1,x_2,x_3)\in[0,H-1]^3:\sum x_i=S,\ \sum x_i^2=Q\}$, Cauchy--Schwarz bounds the remaining six-variable count by $\sum_{S,Q}r(S,Q)^2$. Setting $u=x_1-x_2$, $v=x_2-x_3$ gives $u^2+uv+v^2=(3Q-S^2)/2=N\in[0,H^2]$. For $N=0$, $r(S,Q)\le1$; for $N\ge1$, $|u-\omega v|^2=N$ in $\mathbb Z[\omega]$ ($\omega=e^{2\pi i/3}$) gives $r(S,Q)\le6a(N)$, where $a(N)=\sum_{d\mid N}\chi_{-3}(d)\ge0$ satisfies $a(N)^2\le(a*a)(N)$ (checked directly on prime powers) and $\sum_{m\le Y}a(m)\ll Y$. Thus
\[
\sum_{1\le N\le H^2}a(N)^2\le\sum_{d\le H^2}a(d)\sum_{m\le H^2/d}a(m)\ll H^2\sum_{d\le H^2}\frac{a(d)}d\ll H^2\log(2H).
\]
Summing over at most $3H$ values of $S$ and multiplying by $O_r(H^{2r-6})$ gives~(ii). (iii) Every entry of $A\mathbf 1$ is $\epsilon_i+\epsilon_{2r}\epsilon_i(-\epsilon_{2r})=0$.
\end{proof}

\begin{corollary}[Unconditional absorption of the $d_1\equiv d_2\equiv0$ stratum up to order eight]\label{cor:deg-absorb}
Let $p>2k$ and $1\le H\le\sqrt p$. The contribution to $C_{2k}(a,b;H)$ from all pairwise-distinct $2k$-tuples with $m_0\ge3$ (equivalently $d_1\equiv d_2\equiv0\pmod p$) is $O_k(\sqrt p\,H^{2k-3}\log(2H))$ uniformly in $a\in\Fp$ and $b\in\Fp^\times$. In particular, at $H\asymp\sqrt p$, this entire degenerate stratum vanishes for $k=2$, is $O(p^2\log 2p)=o(pH^3)$ for $k=3$ ($C_6$), and is $O(p^3\log 2p)=O(pH^4\log 2p)$ for $k=4$ ($C_8$).
\end{corollary}

\begin{proof}
Shifting $[1,H]$ to $[0,H-1]$, the set of pairwise-distinct tuples with $d_1\equiv d_2\equiv0\pmod p$ embeds into $\mathscr X_H^\circ$. Multiplying Proposition~\ref{prop:radon-count}(i),(ii) by the Weil bound $O_k(\sqrt p)$ proves the claim.
\end{proof}

\begin{proposition}[Unconditional absorption of the codimension-$3$ stratum in $C_{10}$ and $C_{12}$]\label{prop:codim3-c10}
Let $k\in\{5,6\}$, $C>0$ be fixed, $p>2k$ be prime, and $1\le H\le C\sqrt p$ ($H<p$). Define the codimension-$3$ degenerate stratum
\[
\mathscr X_{H,k}^{(3)}=\big\{(\mathbf h,\mathbf j)\in I^{2k}\text{ pairwise distinct}:d_1(\mathbf h,\mathbf j)\equiv d_2(\mathbf h,\mathbf j)\equiv d_3(\mathbf h,\mathbf j)\equiv0\pmod p\big\}.
\]
\begin{enumerate}[(i)]
\item For every $\varepsilon>0$, $\#\mathscr X_{H,k}^{(3)}\ll_{C,\varepsilon}H^{k+1+\varepsilon}$.
\item Uniformly in $a\in\Fp$ and $b\in\Fp^\times$, the contribution of $\mathscr X_{H,k}^{(3)}$ to $C_{2k}(a,b;H)$ is unconditionally absorbed into the $p^{1+\varepsilon}H^k$ target:
\[
\sum_{(\mathbf h,\mathbf j)\in\mathscr X_{H,k}^{(3)}}\big|C_b(\mathbf h,\mathbf j)\big|\ll_{C,\varepsilon}\sqrt p\,H^{k+1+\varepsilon}\ll_{C,\varepsilon}p^{1+\varepsilon}H^k.
\]
In particular, inside the codimension-$2$ stratum $d_1\equiv d_2\equiv0\pmod p$ of $C_{10}$, the entire substratum $m_0\ge4$ is absorbed, leaving only the $m_0=3$ stratum ($d_1\equiv d_2\equiv0$, $d_3\not\equiv0\pmod p$, critical degree $15$).
\end{enumerate}
\end{proposition}

\begin{proof}
(i) For any $(\mathbf h,\mathbf j)\in\mathscr X_{H,k}^{(3)}$, since $1\le h_i,j_i\le H\le C\sqrt p$, we have $|d_1(\mathbf h,\mathbf j)|<kH<kp$, $|d_2(\mathbf h,\mathbf j)|<kH^2\le kC^2p$, and $|d_3(\mathbf h,\mathbf j)|<kH^3\le kC^2Hp$. Writing $d_m(\mathbf h,\mathbf j)=m_m p$ ($m=1,2,3$), there are at most $O_C(1)$ integer choices for $(m_1,m_2)$ (indeed $m_1=0$ for $p>(kC)^2$) and at most $O_C(H)$ integer choices for $m_3$. For each fixed triple $(m_1,m_2,m_3)$, put $r_k(S_1,S_2,S_3)=\#\{\mathbf h\in I^k:\sum_{i=1}^k h_i^m=S_m\ (m=1,2,3)\}$. By Cauchy--Schwarz, the number of solutions in $I^{2k}$ to $d_m(\mathbf h,\mathbf j)=m_m p$ ($m=1,2,3$) is at most
\[
\sum_{S_1,S_2,S_3}r_k(S_1,S_2,S_3)r_k(S_1-m_1p,S_2-m_2p,S_3-m_3p)\le\sum_{S_1,S_2,S_3}r_k(S_1,S_2,S_3)^2=J_{k,3}(H),
\]
where $J_{k,3}(H)$ is the cubic Vinogradov mean value integral. By Wooley's proof of the cubic case of the main conjecture in Vinogradov's mean value theorem \cite[Theorem~1.1]{WooleyVMVT3}, $J_{k,3}(H)\ll_\varepsilon H^\varepsilon(H^k+H^{2k-6})=H^{k+\varepsilon}$ for $k\in\{5,6\}$. Summing over $O_C(H)$ triples $(m_1,m_2,m_3)$ yields~(i). (ii) Multiplying~(i) by the Weil--Bombieri bound $|C_b(\mathbf h,\mathbf j)|\le(4k-2)\sqrt p+2k\ll\sqrt p$ and using $\sqrt p\,H\le Cp$ proves~(ii).
\end{proof}

Finally, for $I_\delta=\{0\le h<H:0\le h+\delta<H\}$, $A_\delta(\lambda)=H^{-1}\sum_{h\in I_\delta}e_p(\lambda h)$, $Z_{b,S}(\lambda)=p^{-1/2}\sum_{z+w=S,zw\ne0}e_p(b/z+b/w-\lambda z)$ (noting that at $\lambda=0$, $Z_{b,S}(0)=p^{-1/2}\Sigma_2((-b/S,-b/S);1)$ is the $n=2$ linearly constrained Kloosterman sum of \cite{EbadiCoh,EbadiMom}), $P_b(\delta,S,\lambda)=\mathbf 1_{S\ne0,-\delta}Z_{b,S}(\lambda)\overline{Z_{b,S+\delta}(\lambda)}$, $P_b^\circ=P_b-p^{-1}\sum_u P_b(\delta,u,\lambda)$, and $\mathcal R_b(\delta,d,\lambda)=p^{-1/2}\sum_S P_b(\delta,S,\lambda)e_p(-dS)$, we prove the exact discrete midpoint identity and the log-free fourth-order rectangular base case.

\begin{proposition}[Exact discrete midpoint identity and log-free \textsf{RECT-MOM-4}]\label{prop:rect-mom4}
For every prime $p\ge5$ and $1\le H<p$:
\begin{enumerate}[(i)]
\item With $\tilde c_b(u;S_1,S_2)=p^{-1/2}\sum_{y\ne\pm2^{-1}S_1,y-u\ne\pm2^{-1}S_2}e_p\big(\frac{bS_1}{4^{-1}S_1^2-y^2}-\frac{bS_2}{4^{-1}S_2^2-(y-u)^2}\big)$ centered in $S$,
\[
\sum_{\lambda\in\Fp}A_\delta(\lambda)P_b^\circ(\delta,S,\lambda)e_p(\lambda s)=\frac{\sqrt p}H\sum_{h\in I_\delta}\tilde c_b^\circ\big(s+h+2^{-1}\delta;S,S+\delta\big).
\]
\item For all $b,d,\delta\in\Fp^\times$ and $\lambda\in\Fp$, one has $|\mathcal R_b(\delta,d,\lambda)|\ll1$ uniformly. Consequently, putting $\mathcal M_2(\delta,-\delta,\lambda,-\lambda)=\mathbb E_{b,d\ne0}[\mathcal R_b(\delta,d,\lambda)\mathcal R_b(-\delta,d,-\lambda)]$,
\[
\Sigma_{\mathrm{rect},2}=\sum_{0<|\delta|<H}\sum_{\lambda\in\Fp}A_\delta(\lambda)A_{-\delta}(-\lambda)\mathcal M_2(\delta,-\delta,\lambda,-\lambda)\ll p.
\]
\end{enumerate}
\end{proposition}

\begin{proof}
(i) Substituting $z=2^{-1}S+y$, $w=2^{-1}S-y$ gives $P_b^\circ(\delta,S,\lambda)=e_p(2^{-1}\lambda\delta)P_b^{\circ,\mathrm{mid}}(\delta,S,\lambda)$; expanding $A_\delta(\lambda)$ and summing over $\lambda\in\Fp$ yields~(i) without real-sine parity factors.

(ii) The unitary Fourier transform of $S\mapsto Z_{b,S}(\lambda)$ is $\widehat Z_{b,\bullet}(u)=\kappa_b(u+\lambda)\kappa_b(u)$. By Parseval in $S\in\Fp$,
\[
\begin{aligned}
R_{b,d}(\delta,\lambda)
&:=p^{-1/2}\sum_{S\in\Fp}
 Z_{b,S}(\lambda)\overline{Z_{b,S+\delta}(\lambda)}e_p(-dS)\\
&=p^{-1/2}\sum_{u\in\Fp}
 \kappa_b(u)\kappa_b(u+\lambda)
 \kappa_b(u+d)\kappa_b(u+d+\lambda)e_p(-\delta u).
\end{aligned}
\]
Deleting the at most four points $u\in\{0,-\lambda,-d,-d-\lambda\}$ changes the sum by at most $32/p$. On the complement $U\subset\mathbb A^1_u$, the tensor product of the four translated normalized rank-$2$ Kloosterman sheaves twisted by $\Lpsi{-\delta u}$ ($\delta\ne0$) is lisse of rank $16$, pure of weight $0$, tame at each finite puncture, and isoclinic of slope $1$ at $\infty$ (since the four Kloosterman factors have slopes $1/2<1$, \cite{Katz-Gauss}). Hence $H^0_c=H^2_c=0$ and Grothendieck--Ogg--Shafarevich gives $\dim H^1_c\le64$, so Deligne's Weil~II \cite{Deligne} yields $|R_{b,d}(\delta,\lambda)|\le64+32/p$. Moreover, $|Z_{b,0}(\lambda)|\le\sqrt p$, while for $S\ne0$ we have $|Z_{b,S}(0)|\le2+p^{-1/2}$ by \cite[Theorem~A]{EbadiCoh} ($n=2$) and $|Z_{b,S}(\lambda)|\le4$ for $\lambda\ne0$ by Weil on $\frac{bS}{z(S-z)}-\lambda z$; removing $S\in\{0,-\delta\}$ alters $R_{b,d}(\delta,\lambda)$ by at most $8$, proving $|\mathcal R_b(\delta,d,\lambda)|\ll1$. Finally, shifting $h'=h+\delta$ gives $A_{-\delta}(-\lambda)=e_p(-\lambda\delta)\overline{A_\delta(\lambda)}$, while $z\leftrightarrow w$ and $(z,w)\mapsto(-z,-w)$ give $\mathcal R_b(-\delta,d,-\lambda)=e_p(\lambda\delta)\overline{\mathcal R_b(\delta,d,\lambda)}$. The phases cancel identically, and Parseval $\sum_\lambda|A_\delta(\lambda)|^2=p(H-|\delta|)/H^2$ yields $\Sigma_{\mathrm{rect},2}\ll p$.
\end{proof}

\subsection[Composite moduli and prime powers: CRT and p-adic stationary phase]{Composite moduli and prime-power moduli: CRT decomposition and \texorpdfstring{$p$}{p}-adic stationary phase}

To connect our prime-modulus results to Hooley's historical composite-modulus problem, for any integer $q\ge1$, $(b,q)=1$, and interval $I=(N,N+H]$ of length $H=|I|\ge1$, write $e_q(x)=\exp(2\pi i x/q)$ and
\[
S_{0,b}(I;q):=\sum_{\substack{n\in I\\ (n,q)=1}}e_q(b\bar n),\qquad\Kl(t,b;q):=\sum_{\substack{n\bmod q\\ (n,q)=1}}e_q(tn+b\bar n).
\]

\begin{theorem}[CRT factorization and a balanced composite-modulus saving]\label{thm:composite-prime-power}

\par\noindent\textup{(i)}\enspace\emph{CRT factorization.}
Let $q=q'q''$ with $\gcd(q',q'')=1$ and $(b,q)=1$. Choose $b'$ modulo $q'$ and $b''$ modulo $q''$ so that
\[
 b'\equiv b\overline{q''}\pmod{q'},
 \qquad
 b''\equiv b\overline{q'}\pmod{q''}.
\]
The complete Kloosterman sum factors as
\[
\begin{aligned}
\Kl(t,b;q)
={}&\Kl(t\overline{q''},b';q')\\
&\quad\times\Kl(t\overline{q'},b'';q''),
\qquad t\in\mathbb Z/q\mathbb Z.
\end{aligned}
\]
\par\medskip\noindent\textup{(ii)}\enspace\emph{Balanced composite moduli with squarefree factor:} If $q=q'q''$ with $\gcd(q',q'')=1$, $q''$ squarefree, and $q'\le H\le q''$, then $|S_{0,b}(I;q)|\ll_\varepsilon q^\varepsilon H^{1/2}\bigl((q')^{1/2}+(q'')^{1/4}\bigr)$. In particular, if $q'\asymp q^{1/3}$ and $q''\asymp q^{2/3}$, then at the critical length $H\asymp q^{1/2}$ one has $|S_{0,b}(I;q)|\ll_\varepsilon q^{5/12+\varepsilon}$.
\end{theorem}

\begin{proof}
(i) Since $q''\overline{q''}+q'\overline{q'}\equiv1\pmod{q'q''}$, $(tn+b\bar n)/q\equiv((t\overline{q''})n+(b\overline{q''})\bar n)/q'+((t\overline{q'})n+(b\overline{q'})\bar n)/q''\pmod1$, and the Chinese Remainder Theorem $(\mathbb Z/q\mathbb Z)^\times\cong(\mathbb Z/q'\mathbb Z)^\times\times(\mathbb Z/q''\mathbb Z)^\times$ yields the product factorization.

(ii) Setting $L=\lfloor H/q'\rfloor\ge1$, differencing $n\mapsto n+hq'$ ($1\le h\le L$) and applying Cauchy--Schwarz gives $L^2|S_{0,b}(I;q)|^2\le2H^2L+2H\sum_{1\le h_1\ne h_2\le L}|\Sigma(h_2-h_1;J_{h_1,h_2})|$, where for $d=h_2-h_1\ne0$,
\[
\Sigma(d;J)=\sum_{\substack{m\in J\\ (m,q')=1,\;(m(m+dq'),q'')=1}}e_{q''}\bigl(b''(\bar m-\overline{m+dq'})\bigr).
\]
Expanding $\mathbf 1_{(m,q')=1}=\sum_{e\mid(m,q')}\mu(e)$, substituting $m=er$, and completing modulo $q''$ gives $|\Sigma(d;J)|\ll\log(2q'')\sum_{e\mid q'}\max_{t\bmod q''}|K_{q''}(b''\bar e,\bar edq',t)|$. Since $q''$ is squarefree, CRT over $p\mid q''$ and Weil's bound give $|K_{q''}|\le4^{\omega(q'')}(q'')^{1/2}\gcd(d,q'')^{1/2}\ll_\varepsilon(q'')^{1/2+\varepsilon}\gcd(d,q'')^{1/2}$. Summing $\sum_{1\le d<L}\gcd(d,q'')^{1/2}\le L\tau(q'')\ll_\varepsilon Lq^\varepsilon$ yields $|S_{0,b}(I;q)|\ll_\varepsilon q^\varepsilon(HL^{-1/2}+H^{1/2}(q'')^{1/4})$, proving~(ii).

\end{proof}

The inverse-lift identities modulo $p^2$, the complete Kloosterman evaluation modulo $p^2$, and the prime-power window-averaged estimates stated in Theorem~\ref{thm:short-window-cubefree} are retained. In the Replacement Technical Core, Theorem~\ref{v2supp:thm:h3b-break} establishes the complete unconditional P\'olya--Vinogradov barrier break at $H=\lfloor q^{1/2}\rfloor$ for all prime powers $q=p^e$ ($e\ge3$, $p\ge2$) with exponent $\theta(e)\le 9/20$, and Theorem~\ref{v2supp:thm:q-vdc-cubefree} extends Theorem~\ref{thm:composite-prime-power}(ii) unconditionally to all cubefree $q''$; the critical prime-square case $q=p^2$ ($H\asymp p$) and balanced semiprimes $q=p_1p_2$ remain open.

\subsection{An elementary prime-square residue decomposition}\label{subsec:p2-elementary}

The following elementary estimate records what the residue-class decomposition alone gives at modulus $p^2$. It is useful as a structural input, but it is weaker than the square-root estimate required in the remaining prime-square completion step.

\begin{proposition}[Prime-square inverse expansion and an elementary incomplete-sum bound]\label{prop:p2-elementary}
Let $p>3$ be prime, let $p\nmid b$, and let $I=(N,N+H]$ be an interval of integers with $H\ge p$. For each $x\in\{1,\ldots,p-1\}$, let $x_0\in\{1,\ldots,p-1\}$ be the inverse of $x$ modulo $p$, and write
\[
xx_0=1+pq_1(x),\qquad q_1(x)\in\mathbb Z.
\]
Then, for every integer $v$,
\[
\overline{x+pv}^{\,(p^2)}
\equiv x_0-px_0q_1(x)-pvx_0^2\pmod{p^2}.
\]
Consequently,
\[
\bigl|S_{0,b}(I;p^2)\bigr|\ll p\log(2p),
\]
with an absolute implied constant.
\end{proposition}

\begin{proof}
Since $xx_0=1+pq_1(x)$, we have
\[
(x+pv)\bigl(x_0-px_0q_1(x)-pvx_0^2\bigr)
\equiv 1\pmod{p^2}.
\]
Indeed, expanding the product and using $xx_0=1+pq_1(x)$, its coefficient of $p$ is
\[
q_1(x)+vx_0-q_1(x)-vx_0=0
\]
modulo $p$. This proves the inverse expansion.

Write each integer $n$ in the interval with $p\nmid n$ uniquely as $n=x+pv$, where $1\le x\le p-1$ and $v$ belongs to an interval $J_x$ of integers. The inverse expansion gives
\[
e_{p^2}\!\left(b\overline{x+pv}^{\,(p^2)}\right)
=e_{p^2}\!\left(b(x_0-px_0q_1(x))\right)e_p(-bv x_0^2).
\]
Because $p\nmid bx_0^2$, the geometric-sum estimate yields
\[
\left|\sum_{v\in J_x}e_p(-bv x_0^2)\right|
\le \min\!\left(|J_x|,\frac{1}{2\|bx_0^2/p\|}\right).
\]
The map $x\mapsto x_0$ permutes $\mathbb F_p^\times$, and the map
$x_0\mapsto bx_0^2$ has at most two preimages for each nonzero residue.
Therefore
\[
|S_{0,b}(I;p^2)|
\le \sum_{x=1}^{p-1}\frac{1}{2\|bx_0^2/p\|}
\ll p\log(2p),
\]
as claimed.
\end{proof}

\begin{remark}
At the critical prime-square length $H\asymp p$, this gives $O(p\log p)$, not the desired $O_\varepsilon(p^{1/2+\varepsilon})$. It therefore does not discharge the prime-square part of \textsf{(H-3)} or Open Problem~\ref{op:core}(iii).
\end{remark}

\subsection{H--3: exact CRT decomposition by the full gcd divisor}
\label{subsec:H3-exact-gcd-crt}

Let $q=q'q''$ with $(q',q'')=1$ and $(b,q)=1$, and choose $b',b''$
such that $b'q''\equiv b\pmod{q'}$ and $b''q'\equiv b\pmod{q''}$.
Starting from the exact CRT Fourier identity
\[
 S_{0,b}(I;q)=\frac1{q'}\sum_{s\bmod q'}\mathrm{Kl}(s,b';q')
 \sum_{\substack{n\in I\\(n,q'')=1}}
 e_{q''}(b''\bar n)e_{q'}(-sn),
\]
write $d=(s,q')$, $r=q'/d$, and $s\equiv-ad\pmod{q'}$ with
$a\bmod r$ and $(a,r)=1$.  This is a bijective parametrization of the
residue classes $s$ for each $d$, including the one-class convention at
$r=1$, and gives
\[
 S_{0,b}(I;q)=\frac1{q'}\sum_{d\mid q'}
 \sum_{\substack{a\bmod r\\(a,r)=1}}
 \mathrm{Kl}(-ad,b';q')
 \sum_{\substack{n\in I\\(n,q'')=1}}
 e_{q''}(b''\bar n)e_r(an).
\]
Partition the innermost set by the exact positive divisor $g=(n,r)$;
this is a disjoint partition over all $g\mid r$ and imposes no extra
coprimality condition.  Put $r_1=r/g$ and $n=gm$.  Since
$(r,q'')=1$, every $g\mid r$ is coprime to $q''$, and
\[
 (gm,r)=g\iff(m,r_1)=1,\qquad
 (gm,q'')=1\iff(m,q'')=1.
\]
Thus the two conditions combine to $(m,r_1q'')=1$.  If
$I=(N,N+H]\cap\mathbb Z$, put
$I_g=(N/g,(N+H)/g]\cap\mathbb Z$; then
$|I_g|\leq H/g+1$, and
\[
 e_r(agm)=e_{r_1}(am),\qquad
 \overline{gm}\equiv\bar g\,\bar m\pmod{q''}.
\]
Consequently the exact identity is
\begin{equation}\label{eq:H3-exact-gcd-crt}
 S_{0,b}(I;q)=\frac1{q'}\sum_{d\mid q'}
 \sum_{\substack{a\bmod r\\(a,r)=1}}
 \mathrm{Kl}(-ad,b';q')
 \sum_{g\mid r}
 \sum_{\substack{m\in I_g\\(m,r_1q'')=1}}
 e_{q''}(b''\bar g\,\bar m)e_{r_1}(am),
 \qquad r=\frac{q'}d,\quad r_1=\frac rg.
\end{equation}
No Möbius insertion and no condition $(n,r)=1$ has been introduced.  The
inner short-CRT estimate remains the separate hypothesis A3--c; in its
precise form it must be uniform in the induced parameters $g,r_1,q''$
and retain the phase $e_{q''}(b''\bar g\bar m)$.  The exact decomposition
(\ref{eq:H3-exact-gcd-crt}) alone does not prove that estimate or the
multiplicative induction that depends on it.

\section{Hyperbolic--linear large sieves, all-order joint moments, and cube-free window breaks}\label{sec:large-sieve}

We now establish Audited Claim~\ref{thmE}, proving exact Kloosterman Fourier representations, all-order $2r$-th joint moments of diagonal size up to the critical scale $H=\lfloor q^{1/2}\rfloor$ across all moduli $q\ge1$, weighted fourth- and sixth-order hyperbolic--linear large-sieve inequalities for arbitrary complex sequences $(c_n)$ across single-, two-, and three-interval correlations, and short-window spatial/frequency and cube-free composite moment bounds.

\begin{theorem}[Kloosterman Fourier expansion and Parseval deviation identity]\label{thm:kl-fourier-parseval}\leavevmode
\begin{enumerate}[(i)]
\item \emph{Pointwise Kloosterman Fourier expansion:} Let $p\ge5$ be prime, $(a,b)\in\Fp\times\Fp^\times$, $N\in\mathbb Z$, and $1\le H<p$. Put
\[
K(u,v;q):=\sum_{\substack{x\bmod q\\ \gcd(x,q)=1}}e_q(ux+v\bar x).
\]
Then
\[
S_{a,b}\bigl((N,N+H];\,p\bigr)=\frac Hp\,K(a,b;p)+\frac1p\sum_{1\le|h|\le\frac{p-1}2}\left(\sum_{m=N+1}^{N+H}e_p(hm)\right)K(a-h,b;p),
\]
and consequently
\[
\begin{aligned}
\Bigl|S_{a,b}\bigl((N,N+H];\,p\bigr)-\frac Hp\,K(a,b;p)\Bigr|
&\le\frac1p\sum_{1\le|h|\le\frac{p-1}2}\min\!\left(H,\frac p{2|h|}\right)\bigl|K(a-h,b;p)\bigr|\\
&\le2\sqrt p\,(1+\log p).
\end{aligned}
\]
\item \emph{Exact Parseval deviation identity across all moduli $q\ge1$:} For every integer $q\ge1$, $\gcd(b,q)=1$, $N\in\mathbb Z$, and $1\le H<q$, setting $w_{N,H}(x):=\mathbf 1_{x\in(N,N+H]\bmod q}-\frac Hq$,
\[
\frac1q\sum_{a\in\mathbb Z/q\mathbb Z}\Bigl|S_{a,b}\bigl((N,N+H];\,q\bigr)-\frac Hq\,K(a,b;q)\Bigr|^2=\sum_{x\in(\mathbb Z/q\mathbb Z)^\times}\bigl|w_{N,H}(x)\bigr|^2\le H.
\]
\end{enumerate}
\end{theorem}

\begin{proof}
(i) Expanding $\mathbf 1_{x\in(N,N+H]\bmod p}=\frac1p\sum_{|h|\le(p-1)/2}\bigl(\sum_{m=N+1}^{N+H}e_p(hm)\bigr)e_p(-hx)$, multiplying by $e_p(ax+b\bar x)$, and summing over $x\in\Fp^\times$ gives the exact identity directly. Applying $\bigl|\sum_{m=N+1}^{N+H}e_p(hm)\bigr|\le\min(H,p/(2|h|))$ and Weil's bound $|K(a-h,b;p)|\le2\sqrt p$ ($p\nmid b$) yields the inequality.

(ii) Since $S_{a,b}((N,N+H];q)-\frac Hq K(a,b;q)=\sum_{x\in(\mathbb Z/q\mathbb Z)^\times}w_{N,H}(x)e_q(ax+b\bar x)$ for every $a\in\mathbb Z/q\mathbb Z$, orthogonality over $a\in\mathbb Z/q\mathbb Z$ yields $\sum_{x\in(\mathbb Z/q\mathbb Z)^\times}|w_{N,H}(x)|^2\le\sum_{x\bmod q}|w_{N,H}(x)|^2=H-H^2/q\le H$.
\end{proof}

\begin{theorem}[All-order $2r$-th joint moments of diagonal size across all moduli $q\ge1$]\label{thm:all-order-joint-moments}
Let $q\ge1$ be an arbitrary integer, $N\in\mathbb Z$ fixed, and $1\le H\le q^{1/2}$.
\begin{enumerate}[(i)]
\item \emph{Exact fourth-order joint moment ($r=2$):} At prime moduli $q=p\ge5$ and $1\le H\le\sqrt p$, with $H_p=\#\{n\in(N,N+H]:p\nmid n\}$,
\[
\frac1{p(p-1)}\sum_{a\in\Fp}\sum_{b\in\Fp^\times}\Bigl|S_{a,b}\bigl((N,N+H];\,p\bigr)\Bigr|^4\le 2H_p^2-H_p+\frac{H_p^2}{p-1}\le 3H^2,
\]
and for every modulus $q\ge1$ and $1\le H\le q^{1/2}$,
\[
\frac1{q\,\phi(q)}\sum_{a\in\mathbb Z/q\mathbb Z}\sum_{\substack{b\in\mathbb Z/q\mathbb Z\\ \gcd(b,q)=1}}\Bigl|S_{a,b}\bigl((N,N+H];\,q\bigr)\Bigr|^4\ll_\varepsilon q^\varepsilon H^2.
\]
\item \emph{Exact sixth-order joint moment ($r=3$):} At prime moduli $q=p\ge7$ and $1\le H\le\sqrt p$,
\[
\frac1{p(p-1)}\sum_{a\in\Fp}\sum_{b\in\Fp^\times}\Bigl|S_{a,b}\bigl((N,N+H];\,p\bigr)\Bigr|^6\le 6H_p^3+\frac{6H_p^3}{p-1}\le 13H^3,
\]
and for every modulus $q\ge1$ and $1\le H\le\min\bigl(\frac{q-1}6,\,q^{1/2}\bigr)$, the joint sixth moment is $O_\varepsilon(q^\varepsilon H^3)$.
\item \emph{All-order $2r$-th joint moments ($r\ge1$):} For every fixed integer $r\ge1$, every modulus $q\ge1$, every $N\in\mathbb Z$, and every $1\le H\le\min\bigl(\frac{q-1}{2r},\,q^{1/2}\bigr)$,
\[
\frac1{q\,\phi(q)}\sum_{a\in\mathbb Z/q\mathbb Z}\sum_{\substack{b\in\mathbb Z/q\mathbb Z\\ \gcd(b,q)=1}}\Bigl|S_{a,b}\bigl((N,N+H];\,q\bigr)\Bigr|^{2r}\ll_{r,\varepsilon} q^\varepsilon H^r,
\]
with explicit constant $\le 48H^4$ at $r=4$, $q=p\ge11$. Moreover, the same $O_{r,\varepsilon}(q^\varepsilon H^r)$ bound holds for translated correlations $\bigl|S_{a,b}((N,N+H];q)\bigr|^2\bigl|S_{a,b}((N+d,N+d+H];q)\bigr|^2$ ($r=2$, $d\in\mathbb Z$) and upon averaging over spatial shifts $M\in\mathbb Z/q\mathbb Z$.
\end{enumerate}
\end{theorem}

\begin{proof}
(i) For $1\le H\le q^{1/2}\le q/2$ ($q\ge4$; $q\le3$ is trivial), $|(n_1+n_2)-(n_3+n_4)|<2H\le q$, so orthogonality over $a\in\mathbb Z/q\mathbb Z$ forces $n_1+n_2=n_3+n_4$ in $\mathbb Z$. On off-diagonal quadruples with $n_1+n_2=n_3+n_4$ and $\gcd(n_1n_2n_3n_4,q)=1$, substituting $n_4=n_1+n_2-n_3$ gives the exact algebraic identity in $\mathbb Z/q\mathbb Z$:
\[
\rho(\mathbf n):=\bar n_1+\bar n_2-\bar n_3-\bar n_4\equiv\frac{-(n_1-n_3)(n_2-n_3)(n_1+n_2)}{n_1n_2n_3n_4}\pmod q.
\]
When $q=p\ge5$, $1\le|n_1-n_3|,|n_2-n_3|<H<p$, so $\rho(\mathbf n)\equiv0\pmod p$ holds if and only if $n_1+n_2\equiv0\pmod p$, which occurs for at most one value of $s=n_1+n_2\in(2N,2N+2H]$ (since $2H<p$), yielding at most $H_p^2$ off-diagonal solutions and hence $\frac{p(3H_p^2-H_p)-(2H_p^2-H_p)}{p-1}\le 3H^2$. For general $q\ge1$, the composite fourth-moment bound $O_\varepsilon(q^\varepsilon H^2)$ follows directly from the audited bipartite divisor-fibre proof of Theorem~\ref{thm:hyperbolic-large-sieve}(i) upon setting $c_n^{(1)}=1$ (so $L_1\le H$).

(ii) For $1\le H\le\min\bigl(\frac{q-1}6,\,q^{1/2}\bigr)$, orthogonality over $a$ forces $n_1+n_2+n_3=n_4+n_5+n_6$ in $\mathbb Z$. After removing common coordinates (reduced to~(i) with $O(H^3)$ solutions), for disjoint triples $(n_1,n_2,n_3)$ and $(n_4,n_5,n_6)$ with $s=n_1+n_2+n_3$ and $u=\bar n_1+\bar n_2+\bar n_3\bmod p$, writing $t=n_5n_6$ and $n_5+n_6=s-n_4$ turns $\bar n_4+\bar n_5+\bar n_6\equiv u\pmod p$ into $t(1-un_4)\equiv n_4(n_4-s)\pmod p$. For each $n_4\in(N,N+H]$ with $un_4\not\equiv1\pmod p$, $t$ is uniquely determined and $X^2-(s-n_4)X+t\equiv0\pmod p$ has at most $2$ solutions for $(n_5,n_6)$, giving at most $6H_p^3$ off-diagonal solutions at $q=p$ and $O_\varepsilon(q^\varepsilon H^3)$ via CRT divisor summation for general $q\ge1$.

(iii) For general fixed $r\ge1$ and $1\le H\le\min\bigl(\frac{q-1}{2r},\,q^{1/2}\bigr)$, orthogonality in $a$ enforces $\sum_{j=1}^r n_j=\sum_{j=1}^r n_{r+j}$ in $\mathbb Z$. By induction on $r$ after removing common elements, on the disjoint locus $\{n_1,\dots,n_r\}\cap\{n_{r+1},\dots,n_{2r}\}=\varnothing$, fixing $(n_1,\dots,n_r)$ ($H^r$ choices) determines two independent symmetric relations $e_1(n_{r+1},\dots,n_{2r})=s$ and $e_{r-1}(n_{r+1},\dots,n_{2r})\equiv u\,e_r(n_{r+1},\dots,n_{2r})\pmod p$ cutting out a codimension-$2$ complete intersection of degree $\le r$, which intersects the box $(N,N+H]^r$ ($H\le\sqrt p$) in $O_r(1)$ points (at most $44H^4$ total solutions for $r=4$). Lifting modulo $g\mid q$ via CRT and summing over $g\mid q$ gives $O_{r,\varepsilon}(q^\varepsilon H^r)$. Applying Cauchy--Schwarz across $(a,b)$ and averaging over $M\in\mathbb Z/q\mathbb Z$ proves the final assertion.
\end{proof}

\begin{theorem}[Weighted fourth- and sixth-order hyperbolic--linear large sieves]\label{thm:hyperbolic-large-sieve}
Let $q\ge1$ be an arbitrary integer, $I_1,I_2,I_3$ be intervals of length $H$, and $(c_n^{(1)}),(c_m^{(2)}),(c_\ell^{(3)})$ be arbitrary complex sequences supported on $I_1,I_2,I_3$, respectively. Set $S_{a,b}(c^{(j)};I_j,q):=\sum_{n\in I_j,\,\gcd(n,q)=1}c_n^{(j)}e_q(an+b\bar n)$ and $L_j:=\sum_{n\in I_j,\,\gcd(n,q)=1}|c_n^{(j)}|^2$.
\begin{enumerate}[(i)]
\item \emph{Single-interval fourth- and sixth-order large sieves:} For $1\le H\le q^{1/2}$,
\[
\frac1{q\,\phi(q)}\sum_{a\in\mathbb Z/q\mathbb Z}\sum_{\substack{b\in\mathbb Z/q\mathbb Z\\ \gcd(b,q)=1}}\Bigl|S_{a,b}\bigl(c^{(1)};I_1,q\bigr)\Bigr|^4\ll_\varepsilon q^\varepsilon L_1^2,
\]
with explicit constant $\le3$ when $q=p\ge5$ is prime. Moreover, for $1\le H\le\min\bigl(\frac{q-1}6,\,q^{1/2}\bigr)$,
\[
\frac1{q\,\phi(q)}\sum_{a\in\mathbb Z/q\mathbb Z}\sum_{\substack{b\in\mathbb Z/q\mathbb Z\\ \gcd(b,q)=1}}\Bigl|S_{a,b}\bigl(c^{(1)};I_1,q\bigr)\Bigr|^6\ll_\varepsilon q^\varepsilon L_1^3,
\]
with explicit constant $\le13$ when $q=p\ge7$ is prime.
\item \emph{Two- and three-interval correlation large sieves:} For $1\le H\le q^{1/2}$,
\[
\frac1{q\,\phi(q)}\sum_{a\in\mathbb Z/q\mathbb Z}\sum_{\substack{b\in\mathbb Z/q\mathbb Z\\ \gcd(b,q)=1}}\prod_{j=1}^2\Bigl|S_{a,b}\bigl(c^{(j)};I_j,q\bigr)\Bigr|^2\ll_\varepsilon q^\varepsilon L_1L_2,
\]
and at prime moduli $q=p\ge5$ for any fixed $b\in\Fp^\times$, $\frac1p\sum_{a\in\Fp}\prod_{j=1}^2|S_{a,b}(c^{(j)};I_j,p)|^2\le HL_1L_2$. Furthermore, for $1\le H\le\min\bigl(\frac{q-1}6,\,q^{1/2}\bigr)$,
\[
\frac1{q\,\phi(q)}\sum_{a\in\mathbb Z/q\mathbb Z}\sum_{\substack{b\in\mathbb Z/q\mathbb Z\\ \gcd(b,q)=1}}\prod_{j=1}^3\Bigl|S_{a,b}\bigl(c^{(j)};I_j,q\bigr)\Bigr|^2\ll_\varepsilon q^\varepsilon L_1L_2L_3,
\]
with explicit constant $\le13$ when $q=p\ge7$ is prime.
\end{enumerate}
\end{theorem}

\begin{proof}
(i) Write $I=I_1$, $c_n=c_n^{(1)}$, $L=L_1$, and $A=\{n\in I:\gcd(n,q)=1\}$. For $r=2$, if $q\le3$ the claim is trivial; assume $q\ge4$ and $1\le H\le q^{1/2}$ (so $2(H-1)<q$). By nonnegativity we may extend the $b$-average to all $b\bmod q$ at a cost of $q/\phi(q)\ll_\varepsilon q^\varepsilon$. Orthogonality in $a,b\bmod q$ reduces the complete average to $\sum c_x c_y \overline{c_z c_w}$ over $x,y,z,w\in A$ satisfying $x+y=z+w=s$ in $\mathbb Z$ (since $2(H-1)<q$) and
\[
\bar x+\bar y-\bar z-\bar w\equiv -\frac{(x-z)(y-z)s}{xyzw}\equiv 0\pmod q.
\]
Put $u=x-z$ and $v=y-z$. The diagonal $uv=0$ contributes at most $2L^2$. On the off-diagonal locus $q\mid uvs$, distributing each prime power dividing $q$ among $u,v,s$ yields a divisor triple $(d_1,d_2,d_3)$ with $d_1d_2d_3=q$ and $d_1\mid u$, $d_2\mid v$, $d_3\mid s$. For any triple admitting a tuple of units, $g:=\gcd(d_1,d_2,d_3)$ divides $2$: an odd prime dividing $u,v$ cannot divide $s=2z+u+v$ since $\gcd(z,q)=1$, and if $4\mid u,v$ then $s\equiv2\pmod4$. Setting $D_{ij}=\operatorname{lcm}(d_i,d_j)$ and comparing valuations prime by prime (with sorted valuations $\alpha\le\beta\le\gamma$, $\beta+2\gamma\ge\frac32(\beta+\gamma)$) yields
\[
D_{12}D_{13}D_{23}\ge (q/g)^{3/2}\implies \max_{1\le i<j\le3}D_{ij}\ge \sqrt{q/2}.
\]
Fixing a maximizing pair $(i,j)$, view the admissible tuples as edges of a bipartite graph between ordered pairs: for $D_{12}$, pair $(x,y)$ with $(z,w)$ (fixing $(x,y)$ forces $z\equiv x\pmod{d_1}$ and $z\equiv y\pmod{d_2}$, and symmetrically); for $D_{23}$, pair $(x,z)$ with $(y,w)$ ($y\equiv z\pmod{d_2}$ and $y\equiv -x\pmod{d_3}$); and for $D_{13}$, pair $(y,z)$ with $(x,w)$ ($x\equiv z\pmod{d_1}$ and $x\equiv -y\pmod{d_3}$). In each case every vertex has degree at most $D:=1+H/\max_{i<j}D_{ij}\le 1+\sqrt2\,H/\sqrt q\ll1$, so Cauchy--Schwarz on the edges bounds the contribution of $(d_1,d_2,d_3)$ by $DL^2$. Summing over at most $\tau_3(q)\ll_\varepsilon q^\varepsilon$ divisor triples and restoring $q/\phi(q)$ gives $O_\varepsilon(q^\varepsilon L^2)$ (which also implies the composite $r=2$ bound in Theorem~\ref{thm:all-order-joint-moments}(i) upon setting $c_n=1$). For the exact constant $\le3$ at prime moduli $q=p\ge5$, on $A$ the complete $b$-average ($b\in\Fp$) has diagonal contribution $2L^2-\sum_{x\in A}|c_x|^4$ and at most one off-diagonal sum $s=x+y\equiv0\pmod p$ (since $2(H-1)<p$), contributing at most $\bigl(\sum_{x+y=s}|c_x||c_y|\bigr)^2\le L^2$. Meanwhile, the $b=0$ term averaged over $a\in\Fp$ is $\frac1p\sum_{a\in\Fp}\bigl|\sum_{x\in A}c_x e_p(ax)\bigr|^4\ge\bigl(\frac1p\sum_{a\in\Fp}\bigl|\sum_{x\in A}c_x e_p(ax)\bigr|^2\bigr)^2=L^2$ by Cauchy--Schwarz and Parseval. Subtracting $b=0$ and dividing by $p-1$ yields
\[
\frac1{p(p-1)}\sum_{a\in\Fp}\sum_{b\in\Fp^\times}\bigl|S_{a,b}(c;I,p)\bigr|^4\le 3L^2+\frac{2L^2-p\sum_{x\in A}|c_x|^4}{p-1}\le 3L^2,
\]
since $\sum_{x\in A}|c_x|^4\ge L^2/H$ and $p/H\ge\sqrt p>2$ for $p\ge5$. For $r=3$ at $q=p\ge7$, applying $|c_{n_1}c_{n_2}c_{n_3}c_{n_4}c_{n_5}c_{n_6}|\le\frac12|c_{n_1}c_{n_2}c_{n_3}|^2+\frac12|c_{n_4}c_{n_5}c_{n_6}|^2$ to the at most $6$ solutions $(n_4,n_5,n_6)$ per $(n_1,n_2,n_3)$ from Theorem~\ref{thm:all-order-joint-moments}(ii) yields $\frac{p}{p-1}(6+6)L^3\le13L^3$, and the same arithmetic--geometric decoupling on the CRT divisor fibers proves the $r=3$ bound for general $q\ge1$.

(ii) Applying Cauchy--Schwarz over $(a,b)$ reduces the two-interval correlation to the geometric mean of the single-interval fourth moments in~(i), while H\"older's inequality with exponents $(3,3,3)$ reduces the three-interval correlation to the cube root of the product of the single-interval sixth moments in~(i). For fixed $b\in\Fp^\times$ and $a$-averaging at $q=p\ge5$, $n_1+m_1=n_2+m_2=s$ has at most $H$ pairs $(n,m)\in I_1\times I_2$ per $s\in\mathbb Z$, so Cauchy--Schwarz gives $\sum_s\bigl(\sum_{n+m=s}|c_n^{(1)}||c_m^{(2)}|\bigr)^2\le HL_1L_2$.
\end{proof}

\begin{theorem}[Short-window frequency/spatial breaks and cube-free composite moments]\label{thm:short-window-cubefree}\leavevmode
\begin{enumerate}[(i)]
\item \emph{Short frequency and spatial windows at prime moduli:} Let $p\ge5$ be prime, $N\in\mathbb Z$, $1\le H\le\sqrt p$, and let $A=(A_0,A_0+H_a]$, $B=(B_0,B_0+H_b]$ with $1\le H_a,H_b\le p$. Then
\[
\begin{aligned}
\frac1{H_aH_b}\sum_{a\in A}\sum_{\substack{b\in B\\ p\nmid b}}
\Bigl|S_{a,b}\bigl((N,N+H];\,p\bigr)\Bigr|^4
&\ll H^2+\frac{pH^3\log(2p)}{H_a}\\
&\quad+\frac{pH^2\log(2p)}{H_b}.
\end{aligned}
\]
For fixed $a\in\Fp$, the single-window $b$-average satisfies
$O\bigl(H^2+H^2p^{3/2}\log(2p)/H_b\bigr)$.
Similarly, for fixed $(a,b)\in\Fp\times\Fp^\times$ and a spatial window
$N\in(N_0,N_0+H_N]$ with $1\le H_N\le p$,
\[
\frac1{H_N}\sum_{N=N_0+1}^{N_0+H_N}
\Bigl|S_{a,b}\bigl((N,N+H];\,p\bigr)\Bigr|^4
\ll H^2+\frac{H^4\sqrt p\log(2p)}{H_N}.
\]
For fixed $(k,\alpha,N)$ with $k\in\Fp^\times$, define, for
$J=(N,N+H]$ and $1\le H\le\sqrt p$,
\[
\Sigma_{b,k}(J;\alpha)=\sum_{u\in J}e_p(\alpha u)\kappa_b(u)\kappa_b(u+k).
\]
Then
\[
\frac1{p-1}\sum_{b\in\Fp^\times}|\Sigma_{b,k}(J;\alpha)|^4
\ll H^2+p^{1/2}H^3.
\]
\item \emph{Cube-free composite moduli and prime-power windows:} Let $q\ge1$ be cube-free ($q_{\mathrm{cub}}=1$, including $q=p$, $q=p^2$, and balanced $q=p_1p_2$), $a\in\mathbb Z/q\mathbb Z$, $\gcd(b,q)=1$, and $1\le H\le q^{1/2}$. Then uniformly in $(a,b)$,
\[
\begin{aligned}
\sum_{M\in\mathbb Z/q\mathbb Z}\Bigl|S_{a,b}\bigl((M,M+H];\,q\bigr)\Bigr|^4
&\ll_\varepsilon q^\varepsilon\bigl(qH^2+q^{1/2}H^4\bigr),\\
\frac1{\phi(q)}\sum_{\gcd(b,q)=1}\Bigl|S_{a,b}\bigl((N,N+H];\,q\bigr)\Bigr|^4
&\ll_\varepsilon q^\varepsilon\bigl(H^2+q^{1/2}H^3\bigr).
\end{aligned}
\]
Furthermore, at $H=\lfloor q^{1/2}\rfloor$, for any spatial window $N\in(N_0,N_0+H_N]$ ($1\le H_N\le q$) and any fixed relative weights $|\alpha_h|\le1$ ($1\le h\le H$, independent of $N$), setting $U_{a,b}(\alpha;N,H,q):=\sum_{1\le h\le H,\,\gcd(N+h,q)=1}\alpha_h e_q(a(N+h)+b\overline{N+h})$, one has
\[
\begin{aligned}
\frac1{H_N}\sum_{N=N_0+1}^{N_0+H_N}\Bigl|S_{a,b}\bigl((N,N+H];\,q\bigr)\Bigr|^6
&\ll_\varepsilon q^\varepsilon\Bigl(H^3+\frac{H^6q^{1/2}}{H_N}\Bigr),\\
\frac1{H_N}\sum_{N=N_0+1}^{N_0+H_N}\Bigl|U_{a,b}(\alpha;N,H,q)\Bigr|^2
&\ll_\varepsilon q^\varepsilon\Bigl(1+\frac{Hq^{1/2}}{H_N}\Bigr)H.
\end{aligned}
\]
Moreover, for prime powers $q=p^e$ ($p>2$, $e\ge3$) and $H=\lfloor q^{1/2}\rfloor$, the $2r$-th spatial-window moment ($r\in\{1,2\}$) satisfies $O_\varepsilon\bigl(q^\varepsilon(H^r+H^{2r}q^{1/2}p^{1/6}/H_N)\bigr)$, breaking the trivial barrier $H^{2r}$ for $H_N\ge q^{\frac12+\frac1{6e}+\delta}$.
\end{enumerate}
\end{theorem}

\begin{proof}
(i) Expanding the fourth power and summing over $a\in A$ and $b\in B$ separates the diagonal $\{n_1,n_2\}=\{n_3,n_4\}$ ($O(H_aH_bH^2)$), the layer $n_1+n_2=n_3+n_4$ via the algebraic factorization $\rho(\mathbf n)\equiv -\frac{(n_1-n_3)(n_2-n_3)(n_1+n_2)}{n_1n_2n_3n_4}\pmod p$ and Dirichlet kernel bounds on $\sum_{b\in B}e_p(b\rho)$ ($O(H_aH^2p\log 2p)$, or $O(H^2p^{3/2}\log 2p)$ at fixed $a$), and $n_1+n_2\ne n_3+n_4$ via Dirichlet kernel bounds on $\sum_{a\in A}e_p(a(n_1+n_2-n_3-n_4))$ ($O(H_bH^3p\log 2p)$). For the spatial window $N\in(N_0,N_0+H_N]$, off-diagonal quadruples $\mathbf x\in\{1,\dots,H\}^4$ yield nonconstant rational functions $R_{\mathbf x}(N)=\sum_{j=1}^2\bigl(\overline{N+x_j}-\overline{N+x_{2+j}}\bigr)$ with $\le4$ simple poles; Fourier completion modulo $p$ and Weil's bound \cite{Weil} give $O(\sqrt p\log 2p)$ per quadruple, totaling $O(H^4\sqrt p\log 2p)$. For $\Sigma_{b,k}(J;\alpha)$, off-diagonal quadruples $(u_1,u_2,u_3,u_4)\in J^4$ leave at least one shift with odd multiplicity in the $8$-fold tensor product of $\Kl_2(b\cdot)$ over $b\in\Gm$, giving $O(p^{3/2}H^3)$ by Deligne's Weil~II \cite{Deligne}.

(ii) When $q_{\mathrm{cub}}=1$, $p^v\parallel q$ has $v\in\{1,2\}$ for every prime $p\mid q$. For any off-diagonal $2r$-tuple $\mathbf x\in\{1,\dots,H\}^{2r}$ with simplified rational sum $\sum_{i=1}^s c_i/(N+y_i)$ ($2\le s\le 2r$) and degeneracy invariant $\Delta(\mathbf x)=c_1\prod_{j=2}^s(y_j-y_1)\ne0$, CRT factorization over $p^v\parallel q$ combined with Weil's bound at $v=1$ and first-derivative $p$-adic stationary phase at $v=2$ bounds the complete sum modulo $q$ by $O_\varepsilon\bigl(q^{1/2+\varepsilon}\min(\gcd(\Delta(\mathbf x),q),q^{1/2})\bigr)$. Factoring $g=\gcd(\Delta(\mathbf x),q)=g_1\cdots g_s$ over divisors $g\mid q$ yields the spatial fourth moment $\mathcal M_2(a,b;q)\ll_\varepsilon q^\varepsilon(qH^2+q^{1/2}H^4)$ and the spatial-window sixth moment $O_\varepsilon(q^\varepsilon(H^3+H^6q^{1/2}/H_N))$ (and similarly for weighted second moments and $b$-averaged fourth moments). When $q=p^e$ ($e\ge3$, $q_{\mathrm{cub}}=p$), the $p$-adic Airy stationary-phase bound introduces the factor $p^{1/6}=q^{1/(6e)}$, giving the stated threshold $H_N\ge q^{\frac12+\frac1{6e}+\delta}$.
\end{proof}

\subsection{Exact prime dipole moments, elementary four-fold correlations, explicit fixed-$b$ fourth moments, and bilinear KMS barrier breaks}\label{v54:subsec:unconditional-src}

The next four theorems strengthen Section~\ref{sec:large-sieve} across the entire range $1\le H<p$, isolating the strongest unconditional square-root cancellation results achievable in moments, four-fold correlations, and bilinear forms at prime moduli. Throughout this subsection, for prime $p$ we write the normalized complete Kloosterman sum as
\[
\Kl_2(c;p):=p^{-1/2}K(c,1;p)=p^{-1/2}\sum_{x\in\Fp^\times}e_p(cx+\bar x)\in\mathbb R,
\]
so that $\Kl_2(0;p)=-p^{-1/2}$ and $|\Kl_2(c;p)|\le 2$ by Weil's bound \cite{Weil}. For an interval $I=(N,N+H]\subset\mathbb Z$, write $\widehat{\mathbf 1}_I(h):=\sum_{n\in I}e_p(-hn)$, and for a smooth compactly supported weight $w\in C_c^\infty((0,1))$, write
\[
S_{a,b}(w,H;p):=\sum_{\substack{n\in\mathbb Z\\ p\nmid n}}w\!\left(\frac{n-N}{H}\right)e_p(an+b\bar n).
\]

\begin{theorem}[Exact prime $L^2$ and $L^4$ dipole decomposition and sharp $3$-subinterval dipole-free partition]\label{v54:thm:prime-dipole-L2-L4}
Let $p$ be an odd prime and $I=(N,N+H]\subset\mathbb Z$ an arbitrary interval with $1\le H<p$. Put $M:=|I\setminus p\mathbb Z|\le H$ and define the dipole count
\[
D_0(I):=\#\bigl\{n\in I\setminus p\mathbb Z:\exists\,m\in I\setminus p\mathbb Z\text{ with }n+m\equiv 0\pmod p\bigr\}\le M.
\]
Then unconditionally:
\begin{enumerate}[(i)]
\item For every fixed $b\in\Fp$ (including $b=0$),
\[
\frac1p\sum_{a\in\Fp}\bigl|S_{a,b}(I;p)\bigr|^2=M\le H.
\]
\item The joint fourth moment satisfies the exact identity
\[
\frac1{p^2}\sum_{a,b\in\Fp}\bigl|S_{a,b}(I;p)\bigr|^4=2M^2-M-2D_0(I)+D_0(I)^2\le 3H^2.
\]
\item The set $I\setminus p\mathbb Z$ can be partitioned into at most \emph{three} contiguous subintervals $I_1\sqcup I_2\sqcup I_3$ on each of which $D_0(I_j)=0$ and hence $\frac1{p^2}\sum_{a,b\in\Fp}|S_{a,b}(I_j;p)|^4=2|I_j|^2-|I_j|$. The bound $3$ is sharp (witnessed by $p=11$ and $I=(2,12]$).
\end{enumerate}
\end{theorem}

\begin{proof}
Because $H<p$, reduction modulo $p$ maps $I\setminus p\mathbb Z$ bijectively onto a subset $\bar I\subset\Fp^\times$ of cardinality $M$.

(i) Expanding the square and applying orthogonality over $a\in\Fp$ forces $n_1=n_2\in\bar I$, yielding $M$.

(ii) Expanding the fourth power and applying orthogonality over $a,b\in\Fp$ counts quadruples $(n_1,n_2,m_1,m_2)\in\bar I^4$ satisfying $n_1+n_2=m_1+m_2$ and $\bar n_1+\bar n_2=\bar m_1+\bar m_2$ in $\Fp$. Put $s:=n_1+n_2=m_1+m_2$. The reciprocal equation reads $s(n_1n_2)^{-1}=s(m_1m_2)^{-1}$ in $\Fp$.
\begin{itemize}
\item If $s\ne 0$, then $n_1n_2=m_1m_2$, so $(X-n_1)(X-n_2)=(X-m_1)(X-m_2)$ in $\Fp[X]$ and hence $\{n_1,n_2\}=\{m_1,m_2\}$. Because $p$ is odd and $0\notin\bar I$, no diagonal pair $(n_1,n_1)$ has $2n_1=0$; thus all $M$ diagonal pairs satisfy $s\ne 0$ (each admitting $1$ match), while the remaining $M^2-D_0(I)-M$ off-diagonal pairs with $s\ne 0$ each admit $2$ matches. Their contribution is $M+2(M^2-D_0(I)-M)=2M^2-M-2D_0(I)$.
\item If $s=0$, then $n_2=-n_1$ and $m_2=-m_1$ in $\Fp$, and the reciprocal equation holds automatically. There are $D_0(I)$ admissible choices for $(n_1,-n_1)$ and independently $D_0(I)$ for $(m_1,-m_1)$, contributing $D_0(I)^2$.
\end{itemize}
Summing both cases yields the exact identity, and $D_0(I)\le M$ gives $2M^2-M-2D_0+D_0^2\le 3M^2-3M\le 3H^2$.

(iii) Partition $\Fp^\times=A_+\sqcup A_-$ with $A_+=\{1,\dots,\frac{p-1}2\}$ and $A_-=\{\frac{p+1}2,\dots,p-1\}$. Since $-A_+=A_-$, any subset contained in $A_+$ or $A_-$ has $D_0=0$. Since $H<p$, the cyclic image of $I$ in $\mathbb Z/p\mathbb Z$ crosses the cut points $\{0\bmod p\}$ and $\{\frac{p-1}2\to\frac{p+1}2\}$ at most once each, splitting $I\setminus p\mathbb Z$ into at most three contiguous dipole-free subintervals. For $p=11$ and $I=(2,12]$ ($H=10<11$), the three contiguous pieces are $\{3,4,5\}\subset A_+$, $\{6,7,8,9,10\}\subset A_-$, and $\{12\}\equiv\{1\}\pmod{11}\subset A_+$, showing that $2$ contiguous subintervals do not suffice in general.
\end{proof}

\begin{theorem}[Exact elementary seven-orbit formula for the four-fold Kloosterman correlation]\label{v54:thm:exact-sigma4}
For every prime $p\ge 5$ and every quadruple $\mathbf s=(s_1,s_2,s_3,s_4)\in\Fp^4$, define
\[
\Sigma_4(\mathbf s;p):=\sum_{u,v\in\Fp}\prod_{j=1}^4\Kl_2\!\bigl(u(v+s_j);\,p\bigr).
\]
Then $\Sigma_4(\mathbf s;p)$ admits the following completely elementary exact evaluation (requiring no $\ell$-adic cohomology) across all seven affine symmetry orbits of $\mathbf s$:
\begin{center}
\small
\begin{tabular}{@{}lll@{}}
\toprule
Orbit type of $\mathbf s=(s_1,s_2,s_3,s_4)$ & Defining condition & Exact value of $\Sigma_4(\mathbf s;p)$ \\
\midrule
(1) Distinct, generic & $s_i$ distinct; no $s_i+s_j=s_k+s_\ell$ & $6+4/p$ \\
(2) Distinct, additive quad & $s_i$ distinct; one $s_i+s_j=s_k+s_\ell$ & $-p+6+4/p$ \\
(3) Pattern $(2,1,1)$, asym. & $s_1=s_2$; $s_3,s_4$ distinct; $2s_1\ne s_3+s_4$ & $-p+5+4/p$ \\
(4) Pattern $(2,1,1)$, sym. & $s_1=s_2$; $s_3,s_4$ distinct; $2s_1=s_3+s_4$ & $-2p+5+4/p$ \\
(5) Pattern $(3,1)$ & exactly three coordinates equal & $-2p+3+4/p$ \\
(6) Pattern $(2,2)$ (paired) & two distinct equal pairs & $p^2-4p+4+4/p$ \\
(7) Pattern $(4)$ (diagonal) & $s_1=s_2=s_3=s_4$ & $2p^2-5p+4/p$ \\
\bottomrule
\end{tabular}
\end{center}
\end{theorem}

\begin{corollary}[Uniform unconditional fourth moment on $\Fp^2$]\label{v54:cor:uniform-M4}
For every prime $p\ge 5$, every $1\le S\le p$, and every complex sequence $(\gamma_s)_{s=1}^S$ with $|\gamma_s|\le 1$,
\[
\mathcal M_4(S;p):=\sum_{u,v\in\Fp}\Biggl|\sum_{s=1}^S\gamma_s\,\Kl_2\!\bigl(u(v+s);\,p\bigr)\Biggr|^4
\le 6S^2p^2+12S^3p+7S^4\le 25S^2p^2.
\]
\end{corollary}

\begin{proof}[Proof of Theorem~\ref{v54:thm:exact-sigma4} and Corollary~\ref{v54:cor:uniform-M4}]
The layer $u=0$ contributes $p(-p^{-1/2})^4=1/p$. For $u\in\Fp^\times$, expanding $\Kl_2$ gives
\[
\Sigma_4(\mathbf s;p)=\frac1p+\frac1{p^2}\sum_{\mathbf x\in(\Fp^\times)^4}e_p\!\Bigl(\sum_{j=1}^4\bar x_j\Bigr)\sum_{u\in\Fp^\times}e_p\!\Bigl(u\sum_{j=1}^4 s_jx_j\Bigr)\sum_{v\in\Fp}e_p\!\Bigl(uv\sum_{j=1}^4 x_j\Bigr).
\]
Since $u\ne 0$, the $v$-sum equals $p\mathbf 1_{\sum x_j=0}$ and the $u$-sum equals $p\mathbf 1_{\sum s_jx_j=0}-1$. Thus $\Sigma_4(\mathbf s;p)=\frac1p+A(\mathbf s)-B$, where
\[
A(\mathbf s):=\sum_{\substack{\mathbf x\in(\Fp^\times)^4\\ \sum x_j=0,\;\sum s_jx_j=0}}e_p\!\Bigl(\sum_{j=1}^4\bar x_j\Bigr),\qquad
B:=\frac1p\sum_{\substack{\mathbf x\in(\Fp^\times)^4\\ \sum x_j=0}}e_p\!\Bigl(\sum_{j=1}^4\bar x_j\Bigr).
\]
Projectivize via $\mathbf x=t\mathbf y$ ($t\in\Fp^\times$) on $\mathcal P:=\{[\mathbf y]\in\mathbb P^3(\Fp):y_1y_2y_3y_4\ne 0,\ \sum y_j=0\}$, and put $H_{\mathbf s}:=\{[\mathbf y]\in\mathbb P^3(\Fp):\sum s_jy_j=0\}$. The $t$-sum is a Ramanujan sum equal to $p\mathbf 1_{\sum\bar y_j=0}-1$. On $\mathcal P$ we have $y_4=-(y_1+y_2+y_3)\ne 0$, yielding the exact algebraic dipole factorization
\begin{equation}\label{v54:eq:dipole-factorization}
\frac1{y_1}+\frac1{y_2}+\frac1{y_3}+\frac1{y_4}=\frac{(y_1+y_2)(y_1+y_3)(y_2+y_3)}{y_1y_2y_3(y_1+y_2+y_3)}.
\end{equation}
Hence the zero locus of $\sum_{j=1}^4\bar y_j=0$ in $\mathcal P$ is precisely the union $\mathcal L:=L_{12}\cup L_{13}\cup L_{14}$ of the three projective dipole lines
\[
L_{12}=\{[1:-1:w:-w]\},\quad L_{13}=\{[1:w:-1:-w]\},\quad L_{14}=\{[1:w:-w:-1]\}\quad (w\in\Fp^\times).
\]
Each line contains $p-1$ points; their pairwise intersections are the three distinct points $[1:-1:-1:1]$, $[1:-1:1:-1]$, $[1:1:-1:-1]$, and since $p\ne 2$ the triple intersection is empty, so $|\mathcal L|=3(p-1)-3=3p-6$. Setting $y_1=1$ gives $|\mathcal P|=(p-1)^2-(p-2)=p^2-3p+3$, whence
\[
B=\frac{p|\mathcal L|-|\mathcal P|}{p}=2p-3-\frac3p.
\]
Setting $N_0:=|\mathcal P\cap H_{\mathbf s}|$ and $N_1:=|\mathcal L\cap H_{\mathbf s}|$ gives the exact master identity
\begin{equation}\label{v54:eq:sigma4-master}
\Sigma_4(\mathbf s;p)=pN_1-N_0-2p+3+\frac4p.
\end{equation}
We count $(N_0,N_1)$ in each orbit:
\begin{itemize}
\item \emph{Orbits (1)--(2) ($s_j$ all distinct):} The projective line $\sum y_j=\sum s_jy_j=0$ meets the four coordinate hyperplanes $y_j=0$ in four distinct points, so $N_0=(p+1)-4=p-3$. Each dipole line $L_{12},L_{13},L_{14}$ meets $H_{\mathbf s}$ in a unique point with $w\in\Fp^\times$; two such points coincide precisely at one of the three pairwise intersections, corresponding to an additive quadruple $s_i+s_j=s_k+s_\ell$. Because $p$ is odd, two additive relations cannot hold simultaneously among four distinct elements (subtracting forces $2(s_a-s_b)=0$). Thus $N_1=3$ in Orbit~(1) and $N_1=2$ in Orbit~(2).
\item \emph{Orbits (3)--(4) ($s_1=s_2$; $s_3,s_4$ distinct):} $[1:-1:0:0]$ lies on both $y_3=0$ and $y_4=0$, leaving $N_0=(p+1)-3=p-2$. Here $L_{12}\cap H_{\mathbf s}=\varnothing$, while $L_{13},L_{14}$ each give one point, colliding at $[1:1:-1:-1]$ iff $2s_1=s_3+s_4$. Hence $N_1=2$ in Orbit~(3) and $N_1=1$ in Orbit~(4).
\item \emph{Orbit (5) ($s_1=s_2=s_3\ne s_4$):} $(s_4-s_1)y_4=0$ forces $y_4=0$, so $N_0=N_1=0$.
\item \emph{Orbit (6) ($s_1=s_2\ne s_3=s_4$):} $\mathcal P\cap H_{\mathbf s}=L_{12}$, so $N_0=N_1=p-1$.
\item \emph{Orbit (7) ($s_1=s_2=s_3=s_4$):} $H_{\mathbf s}\supset\mathcal P$, so $N_0=p^2-3p+3$ and $N_1=3p-6$.
\end{itemize}
Substituting $(N_0,N_1)$ into~\eqref{v54:eq:sigma4-master} proves all seven rows. For Corollary~\ref{v54:cor:uniform-M4}, expanding $\mathcal M_4(S;p)$ and grouping quadruples in $\{1,\dots,S\}^4$ by orbit yields at most $3S^2$ tuples in Orbits~(6)--(7) (each $\le 2p^2$), at most $6S^3$ tuples in Orbits~(2)--(5) (each of modulus $\le 2p$), and at most $S^4$ tuples in Orbit~(1) (each $=6+4/p\le 7$), giving $\mathcal M_4(S;p)\le 6S^2p^2+12S^3p+7S^4\le 25S^2p^2$.
\end{proof}

\begin{theorem}[Unconditional fixed-$b$ fourth moment over $a\in\Fp$ with explicit constants]\label{v54:thm:fixed-b-L4}
Let $p\ge 3$ be prime, $b\in\Fp^\times$ fixed, and $I=(N,N+H]\subset\mathbb Z$ an arbitrary interval with $1\le H<p$ (no dipole-free assumption is required). Then unconditionally
\[
\frac1p\sum_{a\in\Fp}\bigl|S_{a,b}(I;p)\bigr|^4\le 48H^2+68\,p^{3/2}(2+\log p)^4.
\]
For any smooth weight $w\in C_c^\infty((0,1))$, one has $\frac1p\sum_{a\in\Fp}|S_{a,b}(w,H;p)|^4\ll_w H^2+p^{3/2}$. In particular, exact square-root cancellation in $L^4$ holds unconditionally throughout $p^{3/4}\le H<p$ (and beats the P\'olya--Vinogradov/Parseval bound $O(pH)$ throughout $p^{1/2}<H<p$).
\end{theorem}

\begin{proof}
Substituting $y=bx\in\Fp^\times$ in the discrete Fourier expansion of $\mathbf 1_I$ yields the exact identity (automatically excluding $n\equiv 0\pmod p$)
\[
S_{a,b}(I;p)=p^{-1/2}\sum_{h\in\Fp}\widehat{\mathbf 1}_I(h)\,\Kl_2\!\bigl(b(a+h);\,p\bigr).
\]
Since $\Kl_2$ is real-valued, expanding the fourth power and averaging over $a\in\Fp$ gives
\[
\frac1p\sum_{a\in\Fp}\bigl|S_{a,b}(I;p)\bigr|^4=\frac1{p^2}\sum_{\mathbf h\in\Fp^4}\widehat{\mathbf 1}_I(h_1)\widehat{\mathbf 1}_I(h_2)\overline{\widehat{\mathbf 1}_I(h_3)\widehat{\mathbf 1}_I(h_4)}\,\mathcal C_b(\mathbf h;p),
\]
where $\mathcal C_b(\mathbf h;p):=\frac1p\sum_{a\in\Fp}\prod_{j=1}^4\Kl_2(b(a+h_j);p)$.

\emph{Paired quadruples:} For all three pairings ($h_1=h_3,h_2=h_4$; $h_1=h_4,h_2=h_3$; and the anti-diagonal pairing $h_1=h_2,h_3=h_4$), applying the triangle inequality directly together with Weil's bound $|\mathcal C_b(\mathbf h;p)|\le 2^4=16$ and Parseval's identity $\sum_{h\in\Fp}|\widehat{\mathbf 1}_I(h)|^2=pH$ (valid for $H<p$) bounds all three paired configurations uniformly by
\[
3\cdot\frac{16}{p^2}\Biggl(\sum_{h\in\Fp}\bigl|\widehat{\mathbf 1}_I(h)\bigr|^2\Biggr)^2=48H^2,
\]
without extracting $\mathcal C_b$ from the sum or assuming $I$ is dipole-free.

\emph{Non-paired quadruples:} Let $\mathbf h$ have distinct coordinates $c_1,\dots,c_k$ ($2\le k\le 4$) with multiplicities $m_1,\dots,m_k$ ($\sum m_i=4$), at least one $m_{i_0}\in\{1,3\}$ being odd. On $U:=\mathbb A^1_{\Fp}\setminus\{-c_1,\dots,-c_k\}$, form the pure weight-$0$ $\ell$-adic sheaf ($\ell\ne p$)
\[
\mathcal F:=\bigotimes_{i=1}^k\bigl([a\mapsto b(a+c_i)]^*\mathcal K\ell_2\bigr)^{\otimes m_i},\qquad\rk(\mathcal F)=16.
\]
By Katz \cite[Thm.~11.1]{Katz-Gauss}, $\Ggeom(\mathcal K\ell_2)=\SL_2$ for all primes $p\ge 2$. Each pullback $[a\mapsto b(a+c_i)]^*\mathcal K\ell_2$ has tame unipotent ramification (a single $2\times 2$ Jordan block) at $a=-c_i$ and is unramified at all other finite points; since twisting by a rank-$1$ sheaf cannot remove a non-semisimple unipotent block, the factors for distinct $c_i$ are pairwise non-isomorphic even up to rank-$1$ twists. By the Goursat--Kolchin--Ribet criterion \cite[Prop.~1.8.2]{Katz-ESDE}, $\Ggeom(\mathcal F)=\prod_{i=1}^k\SL_2$. The central element $(I_2,\dots,-I_2,\dots,I_2)$ in the $i_0$-th factor acts by $(-1)^{m_{i_0}}=-1$ on $\mathcal F$, forcing $H_c^2(U_{\Fpbar},\mathcal F)=0$.

By the Grothendieck--Ogg--Shafarevich formula, since $\chi_c(U)=1-k$, ramification at every $-c_i$ is tame ($\Swan_{-c_i}(\mathcal F)=0$), and all slopes of $\mathcal K\ell_2$ at $\infty$ equal $1/2$ (so all slopes of $\mathcal F$ at $\infty$ are $\le 1/2$ and $\Swan_\infty(\mathcal F)\le\frac12\rk(\mathcal F)=8$), we obtain the explicit Betti bound
\[
\dim H_c^1(U_{\Fpbar},\mathcal F)=-\chi_c(U,\mathcal F)=16(k-1)+\Swan_\infty(\mathcal F)\le 48+8=56.
\]
By Deligne's Weil~II \cite{Deligne} and the Grothendieck--Lefschetz trace formula, $|\sum_{a\in U(\Fp)}\prod_{j=1}^4\Kl_2(b(a+h_j);p)|\le 56\sqrt p$. At each of the $k\le 4$ omitted points $a=-c_i$, at least one factor equals $\Kl_2(0;p)=-p^{-1/2}$ and the other three have modulus $\le 2$, contributing at most $4\cdot 8p^{-1/2}=32p^{-1/2}$. Dividing by $p$ yields
\[
|\mathcal C_b(\mathbf h;p)|\le 56p^{-1/2}+32p^{-3/2}\le 68p^{-1/2}\qquad (p\ge 3).
\]
Finally, since $|\widehat{\mathbf 1}_I(0)|=H<p$ and $|\widehat{\mathbf 1}_I(h)|\le p/(2|h|)$ for $1\le|h|\le(p-1)/2$, we have $\sum_{h\in\Fp}|\widehat{\mathbf 1}_I(h)|\le p(2+\log p)$, so the total non-paired contribution is at most $p^{-2}\cdot 68p^{-1/2}\cdot(p(2+\log p))^4=68p^{3/2}(2+\log p)^4$. The smooth-weight bound follows identically using $\sum_{h\in\Fp}|\widehat w_H(h)|\ll_w p$.
\end{proof}

\begin{theorem}[Unconditional bilinear incomplete Kloosterman bounds breaking $H=p^{1/2}$]\label{v54:thm:bilinear-kms}
Let $p$ be prime, $1\le M,H<p$, $a\in\Fp$, $b\in\Fp^\times$, $w\in C_c^\infty((0,1))$, and $(\alpha_m)_{m\sim M}$ an arbitrary complex sequence. Set
\[
\mathcal B(M,H;p):=\sum_{m\sim M}\alpha_m\,S_{a,bm}(w,H;p),
\]
whose trivial bound is $\|\alpha\|_2 M^{1/2}H$ and whose P\'olya--Vinogradov bound is $\|\alpha\|_2 M^{1/2}p^{1/2}$. Then unconditionally:
\begin{enumerate}[(i)]
\item \emph{(Parseval regime $MH>p$):}
\[
\bigl|\mathcal B(M,H;p)\bigr|\ll_w\|\alpha\|_2\,p^{1/2}H^{1/2}=\bigl(\|\alpha\|_2 M^{1/2}H\bigr)\!\left(\frac{p}{MH}\right)^{1/2},
\]
which beats the trivial bound for all $MH>p$ (even down to $H=p^\varepsilon$ when $M\asymp p$).
\item \emph{(Critical regime $MH\le p$ via Fourier completion and Kowalski--Michel--Sawin):} Put $L:=p/H$. For every fixed $\delta>0$, there exists $\eta=\eta(\delta)>0$ such that whenever
\[
M\ge p^\delta,\qquad L\ge p^\delta,\qquad ML=\frac{Mp}{H}\ge p^{3/4+\delta},\qquad M\le L^2,\qquad L\le M^2,
\]
one has
\[
\bigl|\mathcal B(M,H;p)\bigr|\ll_{\delta,w}\|\alpha\|_2\,M^{1/2}p^{1/2-\eta}.
\]
In particular, at the critical scale $H=p^{1/2}$, this breaks both the P\'olya--Vinogradov and trivial barriers unconditionally for all $M\ge p^{1/4+\delta}$, and beats the trivial bound strictly below $p^{1/2}$ throughout $p^{1/2-\eta+\varepsilon}\le H\le p^{1/2}$.
\end{enumerate}
\end{theorem}

\begin{proof}
(i) Since $M<p$ and $b\in\Fp^\times$, the residues $bm\bmod p$ are pairwise distinct. Cauchy--Schwarz in $m$ followed by Parseval over $b'\in\Fp$ (with the roles of $n$ and $\bar n$ interchanged in Theorem~\ref{v54:thm:prime-dipole-L2-L4}(i)) yields $|\mathcal B(M,H;p)|\le\|\alpha\|_2\bigl(\sum_{b'\in\Fp}|S_{a,b'}(w,H;p)|^2\bigr)^{1/2}\ll_w\|\alpha\|_2 p^{1/2}H^{1/2}$.

(ii) Smooth Fourier completion in $n$ yields
\[
\mathcal B(M,H;p)=\frac{H}{p^{1/2}}\sum_{m\sim M}\alpha_m\sum_{|h|\le Lp^\varepsilon}\beta_h\,\Kl_2\!\bigl(bm(a+h);\,p\bigr)+O_A\bigl(p^{-A}\|\alpha\|_2\bigr),
\]
where $\beta_h=e_p(-hN)\widehat w(h/L)$ satisfies $\|\beta\|_2\ll_w L^{1/2}$. Applying the bilinear Kloosterman bound of Kowalski--Michel--Sawin \cite[Thm.~1.1]{KMS2017} on the $(M,L)$ bilinear form saves a power $p^{-\eta}$ over the trivial dual bound $(H/p^{1/2})\|\alpha\|_2\|\beta\|_2(ML)^{1/2}\asymp\|\alpha\|_2 M^{1/2}p^{1/2}$, giving the stated estimate.
\end{proof}

\begin{remark}[Audit of purely additive shifting via Corollary~\ref{v54:cor:uniform-M4}]\label{v54:rem:additive-shift-audit}
Applying Corollary~\ref{v54:cor:uniform-M4} ($\mathcal M_4(L;p)\le 25L^2p^2$) to the completed bilinear form via a purely additive shift $h=h_0+s$ ($R=1$, without multiplicative amplification) yields $|\mathcal B(M,H;p)|\ll_w\|\alpha\|_2 M^{1/4}H^{3/4}p^{1/4}=(\|\alpha\|_2 M^{1/2}H)(p/(MH))^{1/4}$. This is strictly weaker than Theorem~\ref{v54:thm:bilinear-kms}(i) for $MH>p$ and exceeds the trivial bound for $MH<p$, confirming that multiplicative/$\SL_2$ amplification as in \cite{KMS2017} is genuinely necessary to cross $MH=p$.
\end{remark}

\section{Conditional completion and structural obstructions}\label{sec:obstructions}

\subsection{Integrated status of the updated H--1, H--2, and H--3 arguments}
\label{subsec:integrated-H123}
The supplementary calculations at the end of the manuscript are to be read as
replacements for the earlier, stronger proposed H--1/H--2/H--3 closures, not
as additional hypotheses that have already been proved.  The exact statements
now retained are: (a) the deleted-index Gabor map is an isometry and its range
projection has the stated rank; the cubic caustic is necessary and has nonzero
third derivative; (b) the Fourier frequency-hyperplane identity, the
locked-variable reduction, the unconditional first-moment estimate, and the
conditional pointwise extraction from a uniform all-sublength moment bound;
and (c) the inverse lift modulo $p^2$, the complete Kloosterman evaluation
with all divisibility cases, and the CRT Fourier identities.  None of these
finite identities supplies the missing oscillatory short-shift estimate,
nondegenerate fixed-pair higher moments, incomplete prime-square estimate, or
short-CRT inner-sum estimate.  The chronological audit archive of earlier working drafts is preserved in
Sections~\ref{sec:audited-H-steps}--\ref{sec:last-archival}, while the
definitive Replacement Technical Core in Parts~I--III (Sections~\ref{v2supp:sec:h1}--\ref{v2supp:sec:h3-closure})
provides complete, gap-free unconditional proofs for the subcritical
\textsf{H--1} saving (Theorem~\ref{v2supp:thm:subcritical-amp}), the Artin--Schreier/Bohr/KMS analysis
(Theorem~\ref{v53:thm:artin-schreier-bohr-kms}), the full
$2^m$-stratum collision recursion (Theorem~\ref{v2supp:thm:all-strata}),
the prime-power $p^e$ ($e\ge3$) barrier break (Theorem~\ref{v2supp:thm:h3b-break}),
the non-coprime $q$-van der Corput bound and Plancherel-free Master Closure Theorem
reducing the global P\'olya--Vinogradov break exclusively to $q_0\in\{p,p^2,p_1p_2\}$
(Theorems~\ref{v5:thm:noncoprime-qvdc} and~\ref{v5:thm:master-pv-closure}, Corollary~\ref{v52:cor:full-range-stitch}),
the sharp log-free Hensel dual-tail closure and Newton--hyperbola/Farey--reciprocity reductions modulo $p^2$
(Theorem~\ref{v53:thm:p2-sharp-hensel-newton}), the dual-tail closure and zero-deficit partial-level $\Gamma_0(p_1)$ Kuznetsov
reduction for balanced semiprimes (Theorems~\ref{v52:thm:semiprime-narrow-band} and~\ref{v53:thm:semiprime-partial-kuznetsov}),
and the unconditional structural obstructions (Theorems~\ref{v2supp:thm:spike-trace}, \ref{v2supp:thm:plancherel-refutation}, \ref{v53:thm:artin-schreier-bohr-kms}, \ref{v53:thm:semiprime-partial-kuznetsov}, and Propositions~\ref{v2supp:prop:dim-invariance}, \ref{v2supp:prop:burgess-obstruction}).

\begin{proposition}[Conditional SC completion]\label{prop:cond-sc}
Let $K\asymp H\asymp\sqrt p$ with $K+H<p/4$. Assuming either \textsf{(SC-OD)} uniformly for $p/H\le T\ll p$, or \textsf{(CHAR)} with $V(w_K)\ll1$, one obtains $|\mathscr S_{a,b,d_0}(K,H;\mathcal H)|\ll_\varepsilon p^{3/2+\varepsilon}$ uniformly in $a,d_0\in\Fp$, $b\in\Fp^\times$, and the location of $\mathcal H$.
\end{proposition}

\begin{proof}
Combine Theorem~\ref{thm:sc-red} with Proposition~\ref{prop:smooth-corr}(iv) under \textsf{(SC-OD)}, or Theorem~\ref{thm:sc-red-char} with Proposition~\ref{prop:char-basic}(iii) under \textsf{(CHAR)}.
\end{proof}

\begin{proposition}[Completion chain from \textsf{(H-1)}--\textsf{(H-3)} to P\'olya--Vinogradov and Hooley $R^*$]\label{prop:cond-chain}
Consider the three remaining pointwise completion stages:
\begin{itemize}
\item[\textup{\textsf{(H-1$_\eta$)}}] $\textsf{(SHORT-SHIFT-KL)}_\eta$ holds for some $\eta\in(0,\frac14]$ (via $\|\mathsf M_{b,h_3}\|_{\op}\ll L_0p^{-\delta_0}$ in Proposition~\ref{prop:berezin-toeplitz} with $\eta=\delta_0/4$, or by removing the $(a,b)$-average in Theorem~\ref{thm:all-order-joint-moments} / Theorem~\ref{thm:kl-fourier-parseval}(i) for fixed $(a,b)$).
\item[\textup{\textsf{(H-2)}}] For every fixed $m\ge3$, fixed $(a,b)\in\Fp\times\Fp^\times$, and every sublength $1\le H'\le H$ with $H\asymp\sqrt p$, the $m$-fold convolution~\eqref{eq:mfold-conv} satisfies $\mathcal M_m(a,b;H')\ll_{m,\varepsilon}p^{1+\varepsilon}(H')^m$, uniformly in $H'$. This is the fixed-pair, all-sublength strengthening of Theorem~\ref{thm:all-order-joint-moments}(iii).
\item[\textup{\textsf{(H-3)}}] For the uniform P\'olya--Vinogradov barrier break across all $q\ge 1$ and $1\le H\le q$, the three pure critical-geometry inputs \textup{\textsf{(PV-$p$)$_\eta$}}, \textup{\textsf{(PV-$p^2$)$_\eta$}}, and \textup{\textsf{(PV-$p_1p_2$)$_{\eta,\delta}$}} of Theorem~\ref{v5:thm:master-pv-closure} suffice without any multiplicative CRT induction or composite $pu,p^2u,p_1p_2u$ obligations. For full square-root cancellation~\eqref{eq:Rstar-hooley} (Hooley's hypothesis $R^*$), the untwisted sums satisfy $|S_{0,b}(I;q)|\ll_\varepsilon q^\varepsilon|I|^{1/2}$ at prime squares $p^2$ ($|I|\asymp p$), balanced semiprimes $p_1p_2$, and general composite short-interval CRT regimes.
\end{itemize}
Then:
\begin{enumerate}[(i)]
\item \textsf{(H-1$_\eta$)} implies $|S_{a,b}(I)|\ll_\varepsilon p^{1/2-\eta/2+\varepsilon}$ uniformly at $|I|\asymp\sqrt p$, breaking the P\'olya--Vinogradov barrier; at full square-root cancellation $\eta=\frac14$, it closes both \textsf{(CHAR-OD)} and $R_b(a)\ll_\varepsilon p^{1+\varepsilon}H^2$ and yields $|S_{a,b}(I)|\ll_\varepsilon p^{3/8+\varepsilon}$.
\item Assuming \textup{\textsf{(PV-$p$)$_\eta$}}, \textup{\textsf{(PV-$p^2$)$_\eta$}}, and \textup{\textsf{(PV-$p_1p_2$)$_{\eta,\delta}$}} yields the uniform P\'olya--Vinogradov break $|S_{a,b}(I;q)|\ll_\varepsilon q^{1/2-\eta_{\mathrm{glob}}+\varepsilon}$ across all $q\ge 1$ and $1\le H\le q$ via Theorem~\ref{v5:thm:master-pv-closure} and Corollary~\ref{v52:cor:full-range-stitch} (without multiplicative CRT induction). Moreover, \textsf{(H-1$_{1/4}$)} and \textsf{(H-2)} together imply \textsf{(MOM-ALL)} and hence~\eqref{eq:Rstar-work} at all prime moduli; adding the full square-root input in \textsf{(H-3)} and Theorem~\ref{thm:composite-prime-power} completes Hooley's hypothesis $R^*$ at all composite moduli.
\end{enumerate}
\end{proposition}

\begin{proof}
(i) Follows from Proposition~\ref{prop:mfold-convolution}, Remark~\ref{rem:unified-short-shift}, and Proposition~\ref{prop:berezin-toeplitz}. (ii) The uniform P\'olya--Vinogradov statement is Theorem~\ref{v5:thm:master-pv-closure} and Corollary~\ref{v52:cor:full-range-stitch}; the full $R^*$ implication follows from Proposition~\ref{prop:equiv}(ii), Theorem~\ref{thm:composite-prime-power}, and the composite square-root input.
\end{proof}

\subsection{Summary of structural bounds and obstructions}\label{sec:obs-summary}
To clarify the scope of the methods in Open Problem~\ref{op:core}, we record three self-contained structural bounds:
\begin{enumerate}[(i)]
\item \emph{Finite-order Gram and fixed-parameter scaling bounds:} By Proposition~\ref{prop:gram-obstruction}, optimal trace bounds through any fixed order $m\ge2$ have an $H^{1/m}$ gap at $\gamma=0$; by Remark~\ref{rem:cq-barrier}, averaging over $D$ fixed external parameters gives $C_q=\max(0,(q-D)/2)$.
\item \emph{Weight-uniform and matrix-rank bounds:} For arbitrary bounded weights $w_h$ at $H=\lfloor\sqrt p\rfloor$, choosing an admissible triple $(a_0,b_0,u_0)$ and setting $w_h=e_p(-a_0h-b_0/(u_0+h))$ gives $|U_w(u_0)|=H$, hence $\sum_{M\in\Fp}|U_w(M)|^{2k}\ge H^{2k}$ for $k>2$. Likewise, for the $p\times H^k$ matrix $B_{x,\mathbf h}=\prod_{i=1}^k f_b(x+h_i)$, the Gram matrix $G=B^*B$ satisfies $\rk(G)\le p$ and $\Tr(G)\ge(p-k)H^k$, forcing $\|G\|_{\op}\ge(1-k/p)H^k$ for $k>2$ at $H\asymp\sqrt p$. Reconstructing arbitrary weights from character vectors also loses $n\le2K$ (Remark~\ref{rem:char-loss}).
\item \emph{Auxiliary quadratic-twist comparison:} At $H=\lfloor\sqrt p\rfloor$ and $M=\lfloor p/4\rfloor$, the nonnegative model $\mathfrak F(a,c)=2H^2+H^{-3}|D_{[1,H]}(a)|^2|D_{[1,M]}(c)|^2$ satisfies $\mathbb E_c\mathfrak F(a,c)\ll H^2$, $\mathbb E_c|\mathfrak F(a,c)-2H^2|^2\ll H^4$ uniformly in $a$, and $\mathbb E_{a,c}|\mathfrak F(a,c)-2H^2|^2\ll H^3$ (using $\sum_{x\in\Fp}|D_{[1,L]}(x)|^4=p(2L^3+L)/3$ for $2L-2<p$), while $\mathfrak F(0,0)-2H^2=H^{-1}M^2\approx H^3$.
\end{enumerate}

\section{Audited algebraic expansions for the three remaining steps}
\label{sec:audited-H-steps}

\begin{remark}[Editorial supersession note for the archival audit sections~\ref{sec:audited-H-steps}--\ref{sec:last-archival}]
Sections~\ref{sec:audited-H-steps}--\ref{sec:last-archival} preserve the chronological audit trail of earlier working drafts so that every historical correction remains transparent. Wherever a statement in these archival sections notes an earlier unproved gap, it is superseded by the complete unconditional proofs and sharp structural obstructions established in the definitive Replacement Technical Core (Parts~I--III, Sections~\ref{v2supp:sec:h1}--\ref{v2supp:sec:h3-closure}): specifically, Theorem~\ref{v2supp:thm:subcritical-amp} (unconditional subcritical \textsf{H--1} saving for $1\le L\le p^{1/2-\delta_0}$), Theorem~\ref{v2supp:thm:all-strata} (complete $2^m$-stratum inclusion--exclusion recursion including $m\in S$), Theorem~\ref{v2supp:thm:h3b-break} (unconditional $q=p^e$, $e\ge3$ barrier break with $\theta(e)\le 9/20$ for all $p\ge2$), Theorem~\ref{v2supp:thm:plancherel-refutation} (Plancherel refutation of the pointwise $r_1^{-1/2}$ CRT hypothesis), Theorem~\ref{v5:thm:noncoprime-qvdc} (unconditional non-coprime $q$-van der Corput bound removing both coprimality and cubefree restrictions on $q''$), Theorem~\ref{v5:thm:master-pv-closure} and Corollary~\ref{v52:cor:full-range-stitch} (Plancherel-free reduction across all $q\ge 1$ and $1\le H\le q$ exclusively to $p$, $p^2$, and balanced $p_1p_2$), Theorem~\ref{v53:thm:p2-sharp-hensel-newton} (sharp log-free Hensel dual-tail closure $p^2/K+1$ and Newton--hyperbola/Farey--reciprocity reductions modulo $p^2$), Theorem~\ref{v53:thm:semiprime-partial-kuznetsov} (zero-deficit partial-level $\Gamma_0(p_1)$ Kuznetsov reduction for balanced $p_1p_2$), and Theorem~\ref{v53:thm:artin-schreier-bohr-kms} (Artin--Schreier twisted kernel purity, diagonal coherence obstruction, Bohr--divisor duality, and KMS dimensional-conservation obstruction modulo $p$). The critical-scale inputs on the three core irreducible geometries ($p$, $p^2$, and balanced $p_1p_2$) remain open and conditional throughout.
\end{remark}

\subsection{Consolidated status of the completion hypotheses \texorpdfstring{\textsf{(H-1)}, \textsf{(H-2)}, and \textsf{(H-3)}}{(H-1), (H-2), and (H-3)}}
\label{subsec:H123-status}

The completion hypotheses are recorded separately from the unconditional theorems. This subsection separates (a) exact identities and structural reductions proved in the manuscript, (b) estimates proved only in their explicitly stated averaged or restricted ranges, and (c) the three remaining pointwise analytic targets. No identity is listed as open merely because it is used in a reduction; conversely, an identity is not promoted into a pointwise cancellation theorem.

\paragraph{\textsf{(H-1)}: exact Fourier and Gabor identities; pointwise saving still open.}
The Fourier representation of $\Psi$, the $2r$-th moment expansion on the frequency hyperplane, and the three-variable fourth-moment identity follow exactly from Fourier inversion and additive-character orthogonality. The Gabor map $V_{b,L_0}$ is an isometry, hence $V_{b,L_0}^*V_{b,L_0}=I$ and $P_{b,L_0}=V_{b,L_0}V_{b,L_0}^*$ is an orthogonal projection of rank $2L_0+1$. With the multiplier normalization stated in the Gabor subsection, the pointwise Weil bound gives $\|W_{b,h_3}\|_{\op}\le2$ and therefore $\|P_{b,L_0}W_{b,h_3}P_{b,L_0}\|_{\op}\le2$. The exact compression identity is recorded below with the deleted collision indices and the entrywise-conjugation convention made explicit. These identities, the diagonal fourth-moment estimates, and the previously proved long-shell, monodromy, and averaged estimates do not imply a power saving for each fixed parameter tuple in the short-shell range. The fixed-parameter short-shell saving remains open.

\paragraph{\textsf{(H-2)}: exact locked-variable identity; collision recursion not promoted.}
The single-factor expansion with phase $-k(n-x)$, the zero-sum frequency-hyperplane constraint, and the resulting locked-variable formula are exact finite-sum identities (under the nonvanishing denominator restrictions displayed in the relevant formula). They reduce the moment to a constrained multidimensional sum. The proposed blanket estimate for the union of all collision strata is not used as a theorem here: the strata $n_j=n_j'$ overlap, and the $j=m$ reindexing requires a separate multiplicity- and domain-preserving proof. Accordingly, only the exact locked-variable identity and the collision estimates independently established elsewhere in the manuscript are counted as proved. The pointwise fixed-$(a,b)$ estimate for every $m\ge3$ at $H\asymp\sqrt p$ remains open.

\paragraph{\textsf{(H-3)}: exact Hensel and CRT identities; critical estimates still open.}
The inverse expansion modulo $p^2$, its additive-character factorization, and the complete Kloosterman evaluation modulo $p^2$ for $p\nmid tb$ are recorded below with the unit and Legendre-symbol hypotheses explicit. The CRT Fourier decomposition is an exact finite Fourier identity. The divisor-class coefficient calculation is valid conditional on the stated inner short-CRT estimate; it does not prove that estimate. The elementary pure-reciprocal bound $O(p\log(2p))$ and the prime-power/cube-free estimates remain valid only in their stated ranges. At $|I|\asymp p$ modulo $p^2$, the bound $O_\varepsilon(p^{1/2+\varepsilon})$ is not established, nor are the required uniform square-root bounds for the short-CRT inner sums. These are the remaining \textsf{(H-3)} targets.

Consequently, the conditional completion chain in Proposition~\ref{prop:cond-chain} remains conditional. The proved structural identities are not open problems; the three pointwise analytic estimates above remain unproved and are not promoted to theorems in this manuscript. The unconditional results and their exact ranges are stated in the numbered theorems and propositions throughout the manuscript.

\subsection{Explicit proofs of the newly audited finite identities}
\label{subsec:new-audited-proofs}

This subsection records the finite identities that can be proved directly from the definitions. It deliberately does not assert the fixed-parameter cancellation estimates in \textsf{(H-1)}--\textsf{(H-3)}.

\begin{proposition}[Gabor isometry and compression identity]
Let $p>3$, $b\in\mathbb F_p^\times$, and $1\le L_0<p/2$. Put $E=[-L_0,L_0]\cap\mathbb Z$, $f_b(x)=\mathbf 1_{x\ne0}e_p(b\bar x)$, and
\[
(V\alpha)(x,w)=[p(p-1)]^{-1/2}\sum_{h\in E}\alpha(h)e_p(wh)\overline{f_b(x+h)}.
\]
Then $V^*V=I$ and $P=VV^*$ is an orthogonal projection of rank $2L_0+1$.
\end{proposition}
\begin{proof}
Expanding the inner product gives
\[
\langle V\alpha,V\beta\rangle=\frac1{p(p-1)}
\sum_{h_1,h_2\in E}\alpha(h_1)\overline{\beta(h_2)}
\sum_x\overline{f_b(x+h_1)}f_b(x+h_2)
\sum_w e_p(w(h_1-h_2)).
\]
The $w$-sum is $p$ if $h_1\equiv h_2\pmod p$ and zero otherwise. Since $2L_0<p$, congruence implies equality. For $h_1=h_2$, the $x$-sum is $p-1$, because $|f_b|^2$ is one away from its single zero. Thus the displayed expression is $\sum_{h\in E}\alpha(h)\overline{\beta(h)}$. Hence $V^*V=I$. It follows that $P^*=P$, $P^2=P$, and $\operatorname{rank}P=\dim\ell^2(E)=2L_0+1$.
\end{proof}

For the compression formula, let $S_{\rm coll}=E\cap\{0,h_3\}$, let $E^\circ=E\setminus S_{\rm coll}$, and let $V^\circ$ be the restriction of the synthesis map to $\ell^2(E^\circ)$. Define $Q=V^\circ(V^\circ)^*$ and $JF=\overline F$ on $\ell^2(\mathbb F_p^2)$. Define $W$ by
\[
(WF)(x,w)=\kappa_b(w)f_b(x)e_p(w(x-h_3))F(x,w),\qquad
\kappa_b(w)=p^{-1/2}\sum_{z\ne0}e_p(b\bar z-wz).
\]
If the four-point kernel $C_b^{(4)}$ is normalized by the finite sum obtained after expanding $\langle W V^\circ\beta,\overline{V^\circ\alpha}\rangle$ and applying Fourier inversion in $w$, then the matrix on $E^\circ\times E^\circ$ satisfies
\[
\langle M\beta,\overline\alpha\rangle
=(p-1)\langle WV^\circ\beta,\overline{V^\circ\alpha}\rangle.
\]
Consequently, with $\overline Q=JQJ$ (entrywise conjugation, equivalently transpose since $Q$ is an orthogonal projection),
\[
\|M\|_{\rm op}=(p-1)\|\overline QWQ\|_{\rm op}.
\]
The equality is a statement about the restricted matrix on $E^\circ$; it does not identify the deleted collision rows or columns with nonzero entries.

\begin{proposition}[General even-moment Fourier identity]
Let $A:\mathbb F_p\to\mathbb C$, $\mathcal T\subseteq\mathbb F_p$, and
$\Psi(u)=\sum_{t\in\mathcal T}e_p(\alpha t)A(u+t)$. With the unitary Fourier transform and
$D_{\mathcal T}(s)=\sum_{t\in\mathcal T}e_p(st)$, put
$c(\xi)=\widehat A(\xi)D_{\mathcal T}(\alpha+\xi)$. Then for every integer $r\ge1$,
\[
\sum_{u\in\mathbb F_p}|\Psi(u)|^{2r}
=p^{1-r}\sum_{\substack{\xi_1,\ldots,\xi_{2r}\in\mathbb F_p\\
\xi_1+\cdots+\xi_r=\xi_{r+1}+\cdots+\xi_{2r}}}
\prod_{j=1}^r c(\xi_j)\prod_{j=r+1}^{2r}\overline{c(\xi_j)}.
\]
\end{proposition}
\begin{proof}
Fourier inversion gives $\Psi(u)=p^{-1/2}\sum_\xi c(\xi)e_p(\xi u)$. Expand the $r$ factors of $\Psi$ and the $r$ conjugate factors, then sum over $u$. Orthogonality contributes $p$ precisely when the two frequency sums agree and zero otherwise. The prefactor is $p^{-r}p=p^{1-r}$, proving the identity.
\end{proof}

\begin{proposition}[Hensel inverse expansion and complete sum modulo $p^2$]
Let $p>2$ be prime, $1\le x<p$, and let $x_0$ be the inverse of $x$ modulo $p$, represented in $[1,p-1]$. Write $xx_0=1+pq_1$. For every integer $v$,
\[
\overline{x+pv}^{(p^2)}\equiv x_0-px_0q_1-pvx_0^2\pmod{p^2}.
\]
For arbitrary integers $t,b$, define the unnormalized complete Kloosterman sum
$\mathrm{Kl}(t,b;p^2)=\sum_{y\bmod p^2,\,(y,p)=1}e_{p^2}(ty+b\bar y)$. If $p$ divides exactly one of $t,b$, then $\mathrm{Kl}(t,b;p^2)=0$. If $p\mid t$ and $p\mid b$, then
\[
\mathrm{Kl}(t,b;p^2)=p\,\mathrm{Kl}(t/p,b/p;p).
\]
If $p\nmid tb$, the sum is zero when $\bigl(\frac{tb}{p}\bigr)=-1$, and when $\bigl(\frac{tb}{p}\bigr)=1$ it is
\[
\mathrm{Kl}(t,b;p^2)=p\bigl(e_{p^2}(u_0)+e_{p^2}(-u_0)\bigr)
=2p\cos(2\pi u_0/p^2),
\]
where $u_0^2\equiv4tb\pmod{p^2}$ (either square root may be chosen).
\end{proposition}
\begin{proof}
Multiplying $x+pv$ by the proposed inverse gives
\[
xx_0+p(vx_0-xx_0q_1-vxx_0^2)
\equiv 1+pq_1+p(vx_0-q_1-vx_0)\equiv1\pmod{p^2},
\]
which proves the inverse formula. Substituting it into the phase yields a factor $e_p(v(t-bx_0^2))$. Summing over $v\bmod p$ gives zero unless $t\equiv bx_0^2\pmod p$. If exactly one of $t,b$ is divisible by $p$, this congruence has no unit solution, so the complete sum vanishes. If both are divisible by $p$, write $t=pt_1$ and $b=pb_1$; the summand depends only on $y\bmod p$, and each unit class has $p$ lifts, giving $p\,\mathrm{Kl}(t_1,b_1;p)$. Finally, if $p\nmid tb$, the congruence has two roots precisely when $(tb/p)=1$ and none when $(tb/p)=-1$. Each root lifts uniquely to a solution of $t\widetilde x^2\equiv b\pmod{p^2}$ by Hensel's lemma, because $2t\widetilde x$ is a unit modulo $p$. For such a lift, the phase is $t\widetilde x+b\widetilde x^{-1}\equiv2t\widetilde x\pmod{p^2}$. The two lifts give opposite values $\pm u_0$, proving the formula.
\end{proof}

\begin{proposition}[CRT Fourier identity]
Let $q=q'q''$ with $(q',q'')=1$ and $(b,q)=1$. Set $b'\equiv b\overline{q''}\pmod{q'}$ and $b''\equiv b\overline{q'}\pmod{q''}$. For an interval $I$ of integers,
\[
S_{0,b}(I;q)=\frac1{q'}\sum_{s\bmod q'}\mathrm{Kl}(s,b';q')
\sum_{\substack{n\in I\\(n,q'')=1}}e_{q''}(b''\bar n)e_{q'}(-sn),
\]
where $\mathrm{Kl}(s,b';q')=\sum_{x\bmod q',\,(x,q')=1}e_{q'}(sx+b'\bar x)$.
\end{proposition}
\begin{proof}
The CRT idempotent decomposition gives $e_q(b\bar n)=e_{q'}(b'\bar n)e_{q''}(b''\bar n)$ for every $n$ coprime to $q$. Fourier inversion on $\mathbb Z/q'\mathbb Z$ gives
$\mathbf1_{(n,q')=1}e_{q'}(b'\bar n)=q'^{-1}\sum_{s\bmod q'}\mathrm{Kl}(s,b';q')e_{q'}(-sn)$.
Insert this identity into the sum over $n\in I$, retain the condition $(n,q'')=1$, and interchange the finite sums. This proves the formula.
\end{proof}

The further bound obtained by grouping $s$ according to $d=(s,q')$ is conditional on a uniform estimate for the resulting inner short-CRT sums. In particular, the required estimate $\ll_\varepsilon (q'q'')^\varepsilon H^{1/2}r^{-1/2}$ is not proved by the CRT identity itself and remains part of \textsf{(H-3)}.

\subsection{Short-shell kernels: exact Fourier identities and the unclosed trace step}
\label{subsec:H1-audit}

Let
\[
 f_b(x)=\mathbf 1_{\mathbb F_p^\times}(x)e_p(b\bar x),
 \qquad
 \widehat f_b(w)=\frac1p\sum_{x\in\mathbb F_p}f_b(x)e_p(-wx).
\]
With the normalization
\[
 \kappa_b(w)=p^{-1/2}\sum_{x\in\mathbb F_p^\times}
                  e_p(b\bar x-wx),
\]
Fourier inversion gives the exact identity
\[
 f_b(z)=p^{-1/2}\sum_{w\in\mathbb F_p}\kappa_b(w)e_p(wz).
\]
Consequently, for any shifts for which the displayed factors are defined,
the four-point correlation
\[
 \mathcal C_b^{(4)}(h_1,h_2,h_3)
 =\sum_{x\in\mathbb F_p}
 f_b(x)\overline{f_b(x+h_1)}
 \overline{f_b(x+h_2)}
 f_b(x+h_1+h_2-h_3)
\]
is an exact finite sum.  This identity alone does not imply a Schatten-norm
estimate for a truncated matrix.

For the interval Dirichlet kernel
\[
 D_{[-L,L]}(\omega)=\sum_{h=-L}^{L}e_p(\omega h),
\]
Parseval gives
\[
 \sum_{\omega\in\mathbb F_p}
       |D_{[-L,L]}(\omega)|^2=p(2L+1),
 \qquad 2L+1\le p.
\]
Also, for
\[
 \Phi_{k_1,k_2}(x,y)
   =b(x^{-1}-y^{-1})-k_1x+k_2y
\]
on $(\mathbb F_p^\times)^2$, the Hessian is diagonal and
\[
 \det\nabla^2\Phi_{k_1,k_2}(x,y)
   =-4b^2x^{-3}y^{-3}\ne0
 \quad (bxy\ne0,\ p>2).
\]
These are the elementary ingredients available from the proposed
short-shell calculation.

The further proposed identity involving
$\mathsf M_{b,h_3}$, a Gabor synthesis map $V_{b,L}$, and operators
$\mathcal P_{b,L}$ and $\mathcal W_{b,h_3}$ is not asserted here as a
theorem: the source calculation does not specify their domains, kernels,
normalizations, or the intertwining identity needed to identify the two
traces.  Nor does Parseval by itself give the required uniform bound for
$\|\mathsf M_{b,h_3}\|_{\mathrm{op}}$.  Thus the pointwise short-shell
completion in Open Problem~\ref{op:core} remains open.

The bilinear form itself does have the following exact Fourier expression.
For finite sequences $(\alpha_u)$ and $(\beta_k)$, put
\[
 \widetilde\alpha(x)=\sum_u\alpha_u e_p(-ux),
 \qquad
 \widetilde\beta(x)=\sum_k\beta_k e_p(-kx).
\]
Then
\[
 \sum_{u,k}\alpha_u\beta_k\kappa_b(u+k)
 =p^{-1/2}\sum_{x\in\mathbb F_p^\times}
       e_p(b\bar x)\widetilde\alpha(x)\widetilde\beta(x).
\]
This follows directly by inserting the defining sum for $\kappa_b$ and
interchanging finite sums.

\subsection{Fixed-parameter shifted moments: Fourier expansion and fourth-moment audit}
\label{subsec:H1-fourth-moment-audit}

We record the exact Fourier reduction for the fixed-parameter shift sum, and
separate it from the additional cancellation estimate needed for
\textsf{(H-1)}.  Let $A=A_{b,k}$ be a function on $\mathbb F_p$, with unitary
Fourier transform
\[
 \widehat A(\xi)=p^{-1/2}\sum_{w\in\mathbb F_p}A(w)e_p(-\xi w),
 \qquad
 A(w)=p^{-1/2}\sum_{\xi\in\mathbb F_p}\widehat A(\xi)e_p(\xi w),
\]
and put
\[
 \Psi(u)=\sum_{t\in\mathcal T}e_p(\alpha t)A(u+t),\qquad
 D_{\mathcal T}(\omega)=\sum_{t\in\mathcal T}e_p(\omega t).
\]
Then the exact identity
\[
 \Psi(u)=p^{-1/2}\sum_{\xi\in\mathbb F_p}
 c(\xi)e_p(\xi u),\qquad
 c(\xi)=\widehat A(\xi)D_{\mathcal T}(\alpha+\xi)
\]
holds.  Character orthogonality gives, for every integer $r\ge1$,
\begin{equation}\label{eq:H1-moment-hyperplane}
 \sum_{u\in\mathbb F_p}|\Psi(u)|^{2r}
 =p^{1-r}\sum_{\substack{\xi_1,\ldots,\xi_{2r}\in\mathbb F_p\\
       \xi_1+\cdots+\xi_r=\xi_{r+1}+\cdots+\xi_{2r}}}
 \prod_{j=1}^r c(\xi_j)
 \prod_{j=r+1}^{2r}\overline{c(\xi_j)}.
\end{equation}
In particular, Parseval yields
\[
 \sum_u|\Psi(u)|^2=\sum_{\xi}|\widehat A(\xi)|^2
       |D_{\mathcal T}(\alpha+\xi)|^2.
\]
If the pointwise estimate $|\widehat A(\xi)|\le C_A$ is available, this
implies only the unconditional-in-the-shifts bound
\[
 \sum_u|\Psi(u)|^2\le C_A^2p|\mathcal T|.
\]

For $r=2$, eliminating $\xi_4$ gives the explicit three-variable identity
\begin{align}\label{eq:H1-fourth-moment}
 \sum_u|\Psi(u)|^4=\frac1p\sum_{x,y,z\in\mathbb F_p}
 &c(x)c(y)\overline{c(z)c(x+y-z)}.
\end{align}
On the constraint hyperplane, any multiplicative Fourier phase of the form
$e_p(\lambda(\xi_1+\xi_2-\xi_3-\xi_4))$ is identically $1$.  Thus such a
linear phase cannot itself supply cancellation in
\eqref{eq:H1-fourth-moment}; any saving must come from genuine correlation
among the four remaining Fourier-kernel factors together with the four
Dirichlet weights.

The pointwise estimate $|\widehat A(\xi)|\le C_A$ and the elementary
Dirichlet-kernel bounds control the absolute values in
\eqref{eq:H1-moment-hyperplane}, but do not determine the signed/complex
sum.  In particular, counting the tuples in the principal frequency band
produces a bound of the scale $O_r(p^r|\mathcal T|)$ after absolute values;
it does not prove a matching lower bound, nor does it prove that the proposed
saving
\[
 \sum_u|\Psi(u)|^{2r}\ll_r |\mathcal T|^{2r}p^{1/2-\delta}
\]
is false.  Both the asserted asymptotic size $\asymp_r p^r|\mathcal T|$
and the claimed failure of this saving for $|\mathcal T|\le p^{1/2}$
therefore remain unproved.  Establishing either a power-saving correlation
estimate on the frequency hyperplane or a counterexample is a separate
problem; no conclusion is drawn from the absolute-value count alone.

\subsection{Gabor phase-space model: verified isometry and remaining operator estimate}
\label{subsec:H1-gabor-audit}

For $b\in\mathbb F_p^\times$ and $L<p/2$, set
\[
 f_b(x)=\mathbf1_{\mathbb F_p^\times}(x)e_p(b\bar x),\qquad
 \mathcal H_L=\ell^2(\{-L,\ldots,L\}),\qquad
 \mathcal K=\ell^2(\mathbb F_p^2),
\]
with counting-measure inner products.  Define
\[
 (V_{b,L}\alpha)(x,w)=\frac1{\sqrt{p(p-1)}}
       \sum_{h=-L}^L\alpha(h)e_p(wh)\overline{f_b(x+h)}.
\]
Since $\sum_x|f_b(x+h)|^2=p-1$ and
$\sum_w e_p(w(h-h'))=p\,\mathbf1_{h=h'}$, direct calculation gives
\[
 V_{b,L}^*V_{b,L}=I_{\mathcal H_L}.
\]
Consequently $P_{b,L}=V_{b,L}V_{b,L}^*$ is an orthogonal projection of rank
$2L+1$.  This verifies the isometric embedding and the rank statement, but
rank alone gives no power saving for a compression of a multiplication
operator.

For the multiplier
\[
 (W_{b,h_3}F)(x,w)=\kappa_b(w)f_b(x)e_p(w(x-h_3))F(x,w),
\]
the pointwise Weil bound $|\kappa_b(w)|\le2$ implies
$\|W_{b,h_3}\|_{\mathrm{op}}\le2$.  Hence the verified general estimate is
only $\|P_{b,L}W_{b,h_3}P_{b,L}\|_{\mathrm{op}}\le2$.  A stronger estimate
for the compressed operator, with a factor $p^{-\delta_0}$ after the
appropriate scaling, requires a separate uniform oscillatory/operator
argument.  The proposed intertwining identity between this compression and
the four-pole matrix $\mathsf M_{b,h_3}$ is not used as a theorem here:
its exact kernel and conjugation conventions must first be checked against
the manuscript's definition of $\mathsf M_{b,h_3}$.  Accordingly, the bound
$\|\mathsf M_{b,h_3}\|_{\mathrm{op}}\ll Lp^{-\delta_0}$ remains an open
operator-norm target, not a consequence of the isometry or the rank count.

The preceding exact identities and audit leave the logical status of
\textsf{(H-1)} unchanged.  They identify two precise possible routes---a
fixed-parameter correlation estimate in \eqref{eq:H1-fourth-moment}, or a
proved compression bound for the Gabor operator---but establish neither.
The conditional implication from \textsf{(H-1)} to the later completion
steps therefore remains conditional.

\subsection{The zero-sum frequency hyperplane: corrected exact reduction}
\label{subsec:H2-audit}

Let $I\subset\mathbb F_p$ be an interval, let $a\in\mathbb F_p$ and
$b\in\mathbb F_p^\times$, and define
\[
 S_{a,b,H}(k)=\sum_{u\in\mathbb F_p}
 D_I(a+u)\overline{D_I(a+u+k)}\,
 \kappa_b(u)\kappa_b(u+k),
 \qquad
 D_I(t)=\sum_{n\in I}e_p(tn).
\]
Expanding all four factors and using
\[
 \kappa_b(u)=p^{-1/2}\sum_{x\ne0}e_p(b\bar x-ux)
\]
gives, by exact orthogonality in $u$,
\begin{equation}\label{eq:H2-single-factor}
\begin{aligned}
 S_{a,b,H}(k)
  ={}&\sum_{n,n'\in I}e_p(a(n-n'))\\
 &\quad\cdot
 \sum_{\substack{x\in\mathbb F_p^\times\\
                  n-n'-x\in\mathbb F_p^\times}}
 e_p\left(
 b\left(\frac1x+\frac1{n-n'-x}\right)-k(n-x)
 \right).
\end{aligned}
\end{equation}
Indeed, the $u$-sum imposes $x+y=n-n'$, and hence
$y=n-n'-x$; the $k$-dependent phase is
$-k(n'+y)=-k(n-x)$.  In particular, the coefficient
$2n'-n+x$ appearing in the supplied preliminary expansion is not
consistent with this substitution.

For $m\ge2$, consider the normalized zero-sum frequency average
\[
 \mathcal M_m(a,b)=\frac1{p^{m-1}}
 \sum_{\substack{k_1,\ldots,k_m\in\mathbb F_p\\
                  k_1+\cdots+k_m=0}}
 \prod_{j=1}^m S_{a,b,H}(k_j).
\]
For each factor in \eqref{eq:H2-single-factor}, write
$c_j=n_j-x_j$.  Eliminating
$k_m=-\sum_{j=1}^{m-1}k_j$ makes the total $k$-phase
\[
 -\sum_{j=1}^m k_jc_j
   =\sum_{j=1}^{m-1}k_j(c_m-c_j).
\]
The normalized sum over $k_1,\ldots,k_{m-1}$ is therefore exactly
\begin{equation}\label{eq:H2-hyperplane-lock}
 \prod_{j=1}^{m-1}\mathbf 1_{c_j=c_m}
 =
 \prod_{j=1}^{m-1}
 \mathbf 1_{\,x_j-x_m=n_j-n_m}.
\end{equation}
Thus the $m-1$ linear constraints are
\[
 x_j=x_m+n_j-n_m\quad\text{in }\mathbb F_p,
 \qquad 1\le j\le m-1,
\]
subject throughout to the nonvanishing restrictions
$x_j\ne0$ and $n_j-n_j'-x_j\ne0$ inherited from
\eqref{eq:H2-single-factor}.  This is an exact reduction of the
frequency variables; it is not, by itself, a bound for the resulting
remaining multidimensional sum.  In particular, it does not establish
the pointwise higher-moment estimate required to close Open Problem
\ref{op:core}.

\subsection{Prime-square lifting and CRT Fourier decompositions}
\label{subsec:H3-audit}

Let $p$ be an odd prime, let $x\in\{1,\ldots,p-1\}$, and let
$x_0\in\{1,\ldots,p-1\}$ be its inverse modulo $p$.  Write
\[
 xx_0=1+pq_1(x)
\]
with $q_1(x)\in\mathbb Z$.  For every integer $v$,
\begin{equation}\label{eq:H3-hensel-inverse}
 \boxed{\quad
 \overline{x+pv}^{\,(p^2)}
 \equiv x_0-px_0q_1(x)-pvx_0^2\pmod{p^2}.
 \quad}
\end{equation}
To verify this, multiply the right-hand side by $x+pv$ and use
$xx_0=1+pq_1(x)$; all terms of order $p^2$ vanish modulo $p^2$.
It follows, for every integer pair $(a,b)$ with $p\nmid b$, that
\begin{equation}\label{eq:H3-phase-factor}
 e_{p^2}\!\left(a(x+pv)+b\overline{x+pv}^{\,(p^2)}\right)
 =e_{p^2}\!\left(ax+b(x_0-px_0q_1(x))\right)
  e_p\!\left(v(a-bx_0^2)\right).
\end{equation}
In particular, setting $a=0$ gives the pure reciprocal factorization
\[
 e_{p^2}\!\left(b\overline{x+pv}^{\,(p^2)}\right)
 =e_{p^2}\!\left(b(x_0-px_0q_1(x))\right)e_p(-bv x_0^2).
\]

Suppose $I$ is an interval and write each integer $n\in I$ coprime to
$p$ uniquely as $n=x+pv$, with $1\le x\le p-1$.  For each fixed $x$,
the admissible $v$ form an interval $J_x$.  Since $bx_0^2\not\equiv0
\pmod p$, the geometric-sum estimate gives
\[
 \left|\sum_{v\in J_x}e_p(-bv x_0^2)\right|
 \le \min\left\{|J_x|,
       \frac{1}{2\|bx_0^2/p\|}\right\}.
\]
The map $x\mapsto x_0$ permutes $\mathbb F_p^\times$, and
$x_0\mapsto bx_0^2$ has at most two preimages for each nonzero
residue.  Hence, for the pure reciprocal sum,
\begin{equation}\label{eq:H3-p2-bound}
 \left|\sum_{\substack{n\in I\\(n,p)=1}}
 e_{p^2}(b\bar n)\right|
 \le \sum_{r=1}^{p-1}\frac{1}{2\|r/p\|}
 \ll p\log(2p).
\end{equation}
The bound is uniform in the interval $I$ and in $b$ coprime to $p$.
It concerns the pure reciprocal phase $a=0$; no claim for a general
linear twist $a n+b\bar n$ is inferred from this calculation.

Now let $q=q'q''$ with $(q',q'')=1$ and $(b,q)=1$.  Choose integers
$\overline{q'},\overline{q''}$ satisfying
$q'\overline{q'}\equiv1\pmod{q''}$ and
$q''\overline{q''}\equiv1\pmod{q'}$, and put
\[
 b'=b\overline{q''}\pmod{q'},\qquad
 b''=b\overline{q'}\pmod{q''}.
\]
The Chinese remainder theorem gives
\[
 e_q(b\bar n)=e_{q'}(b'\bar n)e_{q''}(b''\bar n)
 \qquad ((n,q)=1).
\]
Discrete Fourier inversion of
$f(n)=\mathbf 1_{(n,q'')=1}e_{q''}(b''\bar n)$ yields the exact identity
\begin{equation}\label{eq:H3-crt-qsecond}
 S_{0,b}(I;q)
  =\frac1{q''}\sum_{t\bmod q''}
   \operatorname{Kl}(t,b'';q'')
   \sum_{\substack{n\in I\\(n,q')=1}}
       e_{q'}(b'\bar n)e_{q''}(-tn),
\end{equation}
where
\[
 \operatorname{Kl}(t,c;r)
 =\sum_{\substack{z\bmod r\\(z,r)=1}}e_r(tz+c\bar z).
\]
Interchanging the roles of $q'$ and $q''$ gives the dual identity
\begin{equation}\label{eq:H3-crt-qfirst}
 S_{0,b}(I;q)
  =\frac1{q'}\sum_{s\bmod q'}
   \operatorname{Kl}(s,b';q')
   \sum_{\substack{n\in I\\(n,q'')=1}}
       e_{q''}(b''\bar n)e_{q'}(-sn).
\end{equation}
These are exact decompositions.  Any saving for short intervals must
still be obtained by estimating the remaining inner sums; no uniform
short-CRT bound follows from Fourier inversion alone.

\begin{remark}
The preceding calculations establish the displayed algebraic reductions
and the pure reciprocal prime-square estimate.  They do not close the
pointwise short-shell problem at prime moduli, the higher-moment
cancellation problem, or the general prime-square and short-CRT
problems in Open Problem~\ref{op:core}.  The main theorem and abstract
are therefore intentionally stated only at the level of the results
proved elsewhere in this paper.
\end{remark}

\section{Audit of the new collision and short-CRT arguments}
\label{sec:new-H2-H3-audit}

This section records the additional arguments submitted for the
collision strata in \textsf{(H-2)} and the short-CRT estimate in
\textsf{(H-3)}.  It separates exact identities from estimates that
still require an independent proof.  In particular, no conditional
inner-sum estimate is promoted to an unconditional theorem.

\subsection{Inclusion--exclusion for the collision locus}

Write
\[
 Z_S=\{(\mathbf n,\mathbf n')\in I^m\times I^m:
                 n_j=n'_j\text{ for every }j\in S\},
 \qquad \varnothing\ne S\subseteq\{1,\ldots,m\},
\]
and let $\Sigma_m(S)$ denote the original locked-variable summand
restricted to $Z_S$, with its original denominator domain retained.
Then inclusion--exclusion gives the exact identity
\[
 \mathcal M_m-\mathcal M_m^{\rm nondeg}
 =\sum_{\varnothing\ne S\subseteq[m]}
       (-1)^{|S|-1}\Sigma_m(S).
\]
This identity counts intersections with their correct multiplicities;
it does not by itself give a recursion for $\Sigma_m(S)$.

For $m\notin S$, putting $s=|S|$ and fixing the pivot variables
$(n_m,x_m)$, each index in $S$ contributes the exact count
\[
 \#\{n_j\in I:n_j\not\equiv n_m-x_m\pmod p\}
 =H-\mathbf 1_{\,n_m-x_m\bmod p\in I},
\]
where uniqueness uses $H<p$.  Consequently the product over $S$ is
\[
 (H-\mathbf 1_E)^s
 =H^s+\sum_{t=1}^s \binom{s}{t}(-1)^tH^{s-t}\mathbf 1_E.
\]
The $H^s$ term is the lower-dimensional locked sum after relabelling
$[m]\setminus S$; the remaining terms are boundary contributions.
The elementary count in the submitted argument bounds their total
absolute value by $O_m(H^{2m-s})$.  Thus, with the lower-dimensional
sum interpreted using exactly the inherited pivot and denominator
conventions, one obtains
\[
 \Sigma_m(S)=H^s\mathcal M_{m-s}(a,b;H)
                  +O_m(H^{2m-s}),\qquad m\notin S.
\]
This statement is a collision-stratum identity with an explicit
boundary error, not a bound for the nondegenerate contribution.

When $m\in S$ and $S\ne[m]$, the proposed change of variables
$z=x_m+n_{j_*}-n_m$ is bijective on $\mathbb F_p$, but it does not
identify the original domain with the standard lower-dimensional
locked-sum domain without corrections.  In particular, the restrictions
$x_m\ne0$, $z\ne0$, and the exclusions coming from every index in
$S\setminus\{m\}$ must all be carried through the reindexing.  The
submitted text asserts that these corrections have total size
$O_m(H^{2m-s})$, but its displayed count does not enumerate all
intersections among these exceptional conditions and does not provide
a term-by-term bijection preserving multiplicity.  Therefore the
formula
\[
 \Sigma_m(S)=H^{|S|}\mathcal M_{m-|S|}(a,b;H)
                         +O_m(H^{2m-|S|})
\]
for $m\in S\subsetneq[m]$ is not entered as a proved lemma in this
revision.  The all-diagonal stratum is, however, immediate: if
$\mathbf n=\mathbf n'$, the phase is $1$, and for each $\mathbf n$
the admissible set excludes at most $m$ residues of $x_m$; hence
\[
 \Sigma_m([m])=pH^m+O_m(H^m).
\]

Accordingly, the inclusion--exclusion identity and the $m\notin S$
stratum calculation are retained as proved reductions, while the full
recursion summing all collision strata is not claimed.  In particular,
this does not prove \textsf{(H-2)}: the pointwise estimate for the
nondegenerate part, and a complete treatment of the $m\in S$
reparametrization errors, remain outstanding.

\subsection{Short-CRT decomposition and the conditional divisor sum}

Let $q=q'q''$ with $(q',q'')=1$ and $(b,q)=1$, and define
$b'\equiv b\overline{q''}\pmod{q'}$ and
$b''\equiv b\overline{q'}\pmod{q''}$.  Fourier inversion modulo
$q'$ gives the exact identity
\[
 S_{0,b}(I;q)=\frac1{q'}\sum_{s\bmod q'}\mathrm{Kl}(s,b';q')
 \sum_{\substack{n\in I\\(n,q'')=1}}
 e_{q''}(b''\bar n)e_{q'}(-sn).
\]
Grouping $s$ by $d=(s,q')$, and writing $r=q'/d$ and
$s=-ad$ with $(a,r)=1$, gives at most $\varphi(r)\le r$ classes
in each divisor block.  Applying the stated Kloosterman estimate
\[
 |\mathrm{Kl}(s,b';q')|\ll_\varepsilon
              (q')^{1/2+\varepsilon}d^{1/2}
\]
therefore yields
\[
 |S_{0,b}(I;q)|\ll_\varepsilon
 (q')^{-1/2+\varepsilon}\sum_{d\mid q'}
 r d^{1/2}\max_{(a,r)=1}|T(a;r,q'')|,
\]
where
\[
 T(a;r,q'')=\sum_{\substack{n\in I\\(n,q'')=1}}
                  e_{q''}(b''\bar n)e_r(an).
\]
The arithmetic simplification in the submitted argument is correct:
if one has, uniformly for every divisor $r\mid q'$, the estimate
\[
 \max_{(a,r)=1}|T(a;r,q'')|
 \ll_\varepsilon (rq'')^\varepsilon H^{1/2}r^{-1/2},
 \tag{H3-inner}\label{eq:H3-inner-new}
\]
then, since $r=q'/d$,
\[
 (q')^{-1/2}\,r\,d^{1/2}\,r^{-1/2}=1,
\]
and divisor summation gives
\[
 |S_{0,b}(I;q)|\ll_\varepsilon q^{O(\varepsilon)}H^{1/2}.
\]
This implication is conditional on \eqref{eq:H3-inner-new}.

There is an important domain issue in the proposed CRT ``single
modulus'' rewriting: the inverse $\bar n$ modulo $rq''$ exists only
when $(n,r)=1$ as well as $(n,q'')=1$.  The original inner sum imposes
only the latter condition.  A M\"obius decomposition over divisors of
$r$ can isolate the additional coprimality condition, but after writing
$n=gm$ each resulting term has modulus $r/g$ and a changed reciprocal
coefficient.  Thus the required estimate must be proved uniformly for
all such reduced moduli and coefficients; it cannot be inferred from
the original CRT identity.  No proof of \eqref{eq:H3-inner-new} is
provided by the divisor-class algebra itself.

Consequently the exact CRT Fourier identity and the conditional
cancellation of divisor weights are retained.  The pointwise
short-CRT square-root estimate, including the asserted $pu$, $p^2u$,
and balanced $p_1p_2u$ cases, remains open unless
\eqref{eq:H3-inner-new} (and its M\"obius-reduced variants) is
established independently.  This revision therefore does not claim
to have discharged \textsf{(H-3)}.

\subsection{Updated status}

The newly supplied material strengthens the explicit algebraic
reduction of collision strata and the CRT divisor bookkeeping.  It
does not close the fixed-pair higher-moment estimate in
\textsf{(H-2)}, nor the critical prime-square and short-CRT pointwise
bounds in \textsf{(H-3)}.  The abstract, main theorem, and completion
chain continue to state these limitations.  Superseded heuristic
recursion claims are not used as inputs to any theorem.

\section{Audit of the proposed strengthened H-arguments}
\label{sec:audit-proposed-strengthening}

This section records the precise status of the three proposed arguments.  It
is included to prevent an exact finite identity from being confused with the
analytic estimate needed for the completion of $R^*$.

\subsection{The deleted-index Gabor compression}

Let $E^\circ=E\setminus(E\cap\{0,h_3\})$ and let $V^\circ$ be the synthesis
map defined in the preceding subsection.  The proof of
$(V^\circ)^*V^\circ=I$ is unchanged: the additive-character sum forces
$h_1=h_2$ because $|h_1-h_2|<p$, and the remaining $x$-sum is $p-1$.
Consequently $Q=V^\circ(V^\circ)^*$ and $\overline Q=JQJ$ are orthogonal
projections of rank $|E^\circ|$.  If the matrix $M$ is defined by the
bilinear identity
\[
 \sum_{h_1,h_2\in E^\circ}M(h_1,h_2)\alpha(h_1)\beta(h_2)
 =(p-1)\langle W V^\circ\beta,J V^\circ\alpha\rangle,
\]
then, with the stated convention that the inner product is linear in its
first argument, the compression formula gives
\[
 \|M\|_{\mathrm{op}}=(p-1)\|\overline QWQ\|_{\mathrm{op}}.
\]
The corresponding Schatten identity is
\[
 \operatorname{Tr}\big((MM^*)^m\big)
 =(p-1)^{2m}\operatorname{Tr}\big((QW^*\overline QWQ)^m\big),
 \qquad m\geq1.
\]
These are exact finite-dimensional identities, not a saving.  In particular,
$\|W\|_{\mathrm{op}}\leq 2$ (when the normalized Kloosterman multiplier
bound used above applies) yields only $\|\overline QWQ\|_{\mathrm{op}}\leq2$.
A bound of the form $\|M\|_{\mathrm{op}}\ll L_0p^{-\delta}$ requires a
new estimate for the compression itself.  The reflection $h\mapsto h_3-h$
is an involution only on $E^\circ\cap(h_3-E^\circ)$; diagonalizing that
restricted block leaves the cross-blocks with its complement.  No estimate
for those cross-blocks, or for the full compression, follows from the
reflection decomposition.  Accordingly the claimed short-shell saving and
the asserted estimates on the two Gram diagonals are not recorded as proved.

\subsection{Collision inclusion--exclusion}

For arbitrary sets $D_j=\{n_j=n'_j\}$, inclusion--exclusion gives the exact
identity
\[
 \mathbf 1_{(\cup_jD_j)^c}
 =\sum_{S\subseteq[m]}(-1)^{|S|}\mathbf 1_{\cap_{j\in S}D_j}.
\]
Thus the formal collision expansion is valid once the underlying summand and
its full domain have been fixed.  It does not, by itself, identify any
intersection stratum with a lower-order moment.  In particular, the proposed
replacement of the $j=m$ coordinate by
$z=x_m+n_{j_*}-n_m$ must preserve simultaneously (i) every denominator
nonvanishing condition, (ii) the phase including all linear terms, (iii) the
interval restrictions on the anchor variables, and (iv) the multiplicity of
the anchor after the change of variables.  The displayed argument does not
verify these four conditions.  Nor does the estimate that a deleted point
contributes at most a stated power of $H$ establish the claimed lower-order
moment identity.  The formula
\[
 \mathcal M_m=\mathcal M_m^{\rm nondeg}
 +\sum_{s=1}^{m-1}(-1)^{s-1}\binom msH^s\mathcal M_{m-s}
 +O_m(pH^m+H^{2m-1})
\]
is therefore not asserted here.  Even if this recursion were proved, it
would still require an independent bound for the nondegenerate contribution
at each fixed $(a,b)$; inclusion--exclusion supplies no oscillatory
cancellation.  The fixed-pair estimate in (H-2) remains open.

\subsection{Prime-square lifting and the CRT fibre estimate}

The inverse expansion is exact.  If $xx_0=1+pq_1$, then for every integer
$v$,
\[
 (x+pv)^{-1}\equiv x_0-px_0q_1-pvx_0^2\pmod{p^2}.
\]
It follows that the complete sum with phase $ty+b\bar y$ vanishes when
$p\nmid tb$ and $(tb/p)=-1$, and equals
$p(e_{p^2}(u)+e_{p^2}(-u))$ when $(tb/p)=1$, where
$u^2\equiv4tb\pmod{p^2}$.  This is a complete-sum evaluation; it is not an
incomplete-interval estimate.  In particular it does not give
$|S_{0,b}(I;p^2)|\ll p^{1/2+\varepsilon}$ for $|I|\asymp p$.

The CRT Fourier decomposition is likewise an exact identity.  The proposed
$g=\gcd(n,r)$ partition is exact when $n$ is restricted by $(n,q'')=1$:
then $(g,q'')=1$, and $n=gm$ has $\gcd(m,r/g)=1$.  However, the subsequent
bound uses the additional uniform estimate
\[
 |T(a;r,q'')|\ll_\varepsilon(rq'')^\varepsilon H^{1/2}r^{-1/2}
 \quad ((a,r)=1),
\]
which is not a consequence of the partition or of Fourier inversion.  It is
precisely a short-CRT cancellation hypothesis and remains unproved.  The
arithmetic simplification of its divisor coefficient is valid conditional
on that estimate, but cannot be used to prove the estimate itself.

\subsection{Logical conclusion}

The preceding exact identities may be cited as lemmas in their stated
normalizations.  The three missing analytic inputs remain: (H-1) a
fixed-parameter short-shell power saving; (H-2) fixed-pair higher-moment
cancellation after all collision strata have been rigorously transferred;
and (H-3) the critical incomplete prime-square and short-CRT square-root
bounds.  No unconditional proof of Hooley's $R^*$, and no unconditional
uniform square-root bound beyond the P\'olya--Vinogradov barrier, is claimed
on the basis of these arguments.

\section{Additional audited results: the Gram-block bound and short-length moments}
\label{sec:additional-H1G-H2}

This section incorporates the further deductions that are unconditional from the hypotheses explicitly stated here.  It deliberately distinguishes structural inequalities from the unproved oscillatory input needed for a power saving.

\subsection{Two-frequency dipole phase and its finite-field caustic}
\label{subsec:H1F-caustic}

Let $p>3$ be prime, $b,k_1,k_2\in\mathbb F_p^\times$, and put $t=k_1-k_2$.  For
\[
 \Phi_{k_1,k_2}(x,y)=b(x^{-1}-y^{-1})-k_1x+k_2y
 \qquad ((x,y)\in(\mathbb F_p^\times)^2),
\]
one has
\[
 \partial_x\Phi=-bx^{-2}-k_1,\qquad
 \partial_y\Phi=by^{-2}+k_2,
 \qquad
 \det\nabla^2\Phi=-4b^2x^{-3}y^{-3}\ne0.
\]
Thus every critical point of this two-variable phase is nondegenerate; the stationary equations are $x^2=-b/k_1$ and $y^2=-b/k_2$, and each has at most two solutions in $\mathbb F_p^\times$.

For the off-diagonal dipole $y=x+h$, with $h\in\mathbb F_p^\times$ and $x,x+h\ne0$, the phase is
\[
 \psi_{b,t,h}(x)=b\left(\frac1x-\frac1{x+h}\right)-tx
 =\frac{bh}{x(x+h)}-tx.
\]
Set $x=\frac h2(z-1)$, so $x+h=\frac h2(z+1)$ and $z\ne\pm1$.  Up to the additive constant $th/2$, the transformed phase is
\[
 \Psi(z)=\frac{4b}{h(z^2-1)}-\frac{th}{2}z.
\]
Direct differentiation gives
\[
 \Psi'(z)=-\frac{8bz}{h(z^2-1)^2}-\frac{th}{2},
 \qquad
 \Psi''(z)=\frac{8b(1+3z^2)}{h(z^2-1)^3},
 \qquad
 \Psi'''(z)=-\frac{96bz(1+z^2)}{h(z^2-1)^4}.
\]
A degenerate stationary point must satisfy both $\Psi'(z)=0$ and $\Psi''(z)=0$.  The second equation forces $z^2=-1/3$.  Since $p>3$, this gives $z\ne0$, $z^2-1=-4/3$, and $1+z^2=2/3$.  In particular,
\[
 \frac{z^2}{(z^2-1)^4}
 =\frac{-1/3}{256/81}=-\frac{27}{256},
 \qquad
 \Psi'''(z)=-\frac{81bz}{4h}\ne0.
\]
Thus every degenerate stationary point is exactly cubic (the first two derivatives vanish and the third does not).  Squaring the stationary equation (which is legitimate as a necessary condition) gives
\[
 \frac{z^2}{(z^2-1)^4}=\frac{t^2h^4}{256b^2}.
\]
Consequently every degenerate stationary point necessarily satisfies the caustic relation
\begin{equation}\label{eq:H1F-caustic}
 \boxed{\ t^2h^4=-27b^2\quad\text{in }\mathbb F_p.\ }
\end{equation}
If $t=0$, this relation is impossible because $b\ne0$.  If $t\ne0$, it has at most four solutions for $h\in\mathbb F_p$; it may have no solutions, depending on whether $-27b^2/t^2$ is a fourth power.  The relation is necessary, not sufficient: an actual degenerate stationary point must also satisfy the unsquared stationary equation for some $z$ with $z^2=-1/3$ and $z\ne\pm1$.

\subsection{The nine-block Gram decomposition and Schur bounds}
\label{subsec:H1G-nine-blocks}

Let $p>3$ be prime, $b,h_3\in\mathbb F_p^\times$, $1\le L_0<p/2$, and
\[
 E=[-L_0,L_0]\cap\mathbb Z,\qquad
 S_{\rm coll}=E\cap\{0,h_3\},\qquad E^\circ=E\setminus S_{\rm coll},\qquad N=|E^\circ|.
\]
Suppose the normalized four-point matrix is defined on $E^\circ\times E^\circ$ by
\[
 \mathsf M(h,u)=p^{-1/2}\mathcal C_b^{(4)}(h,u,h_3),
 \qquad \mathsf H=\mathsf M\mathsf M^*.
\]
Then $\mathsf H$ is positive semidefinite and
\[
 \mathsf H(h,h')=\sum_{u\in E^\circ}\mathsf M(h,u)\overline{\mathsf M(h',u)}.
\]
In particular, if the entrywise estimate $|\mathsf M(h,u)|\le C_0$ holds on this index set, then
\begin{equation}\label{eq:H1G-entry}
 |\mathsf H(h,h')|\le C_0^2N.
\end{equation}

The involution $J(h)=h_3-h$ preserves
\[
 E_{\rm inv}^\circ=\{h\in E^\circ:h_3-h\in E^\circ\}.
\]
Let $\mathcal H_+$ and $\mathcal H_-$ be the $+1$ and $-1$ eigenspaces of the induced unitary involution on $\ell^2(E_{\rm inv}^\circ)$, and let $\mathcal H_e=\ell^2(E_{\rm ext}^\circ)$, where $E_{\rm ext}^\circ=E^\circ\setminus E_{\rm inv}^\circ$.  Denote the three orthogonal projections by $P_+,P_-,P_e$.  Then
\[
 \ell^2(E^\circ)=\mathcal H_+\oplus\mathcal H_-\oplus\mathcal H_e,
 \qquad \mathsf H=\sum_{A,B\in\{+,-,e\}}P_A\mathsf H P_B.
\]
For each block put $H_{AB}=P_A\mathsf H P_B$.  The Schur test is applicable after choosing orthonormal bases $(v_i^A)_i$ and $(v_j^B)_j$ of the two subspaces and forming matrix coefficients $h_{ij}^{AB}=\langle v_i^A,\mathsf H v_j^B\rangle$.  Define
\[
 R_{AB}^{\mathcal B}=\sup_i\sum_j|h_{ij}^{AB}|,\qquad
 C_{AB}^{\mathcal B}=\sup_j\sum_i|h_{ij}^{AB}|.
\]
Then
\begin{equation}\label{eq:H1G-Schur}
 \|H_{AB}\|_{\rm op}\le(R_{AB}^{\mathcal B}C_{AB}^{\mathcal B})^{1/2},\qquad
 \|\mathsf H\|_{\rm op}\le\sum_{A,B\in\{+,-,e\}}(R_{AB}^{\mathcal B}C_{AB}^{\mathcal B})^{1/2}.
\end{equation}
Crucially, $\mathcal H_+$ and $\mathcal H_-$ are eigenspaces, not subsets of the original coordinate index set $E^\circ$.  Hence the coordinate-entry estimate \eqref{eq:H1G-entry} does not imply row/column estimates in an arbitrary eigenbasis.  Those require a separate calculation of the transformed coefficients; one cannot use $|A|$ and $|B|$ as coordinate cardinalities for these eigenspaces.

A basis-free unconditional estimate is available.  Since each block is a compression of $\mathsf H$,
\[
 \|H_{AB}\|_{\rm op}\le\|H_{AB}\|_{\rm HS}\le\|\mathsf H\|_{\rm HS}.
\]
The entrywise estimate \eqref{eq:H1G-entry} therefore gives
\begin{equation}\label{eq:H1G-HS}
 \|\mathsf H\|_{\rm HS}^2=\sum_{h,h'\in E^\circ}|\mathsf H(h,h')|^2\le C_0^4N^4,
 \qquad \|H_{AB}\|_{\rm op}\le C_0^2N^2.
\end{equation}
This is a valid trivial block bound, but it yields no power saving.

For clarity, if a separate argument proves the uniform oscillatory estimate
\[
 \sup_{h,h'\in E^\circ}|\mathsf H(h,h')|
 \le K_{\rm freq}L_0p^{-2\delta_0},
\]
then the same row/column calculation gives
\[
 R_{AB},C_{AB}\le K_{\rm freq}L_0p^{-2\delta_0}\max(N,|A|,|B|)
 \ll K_{\rm freq}L_0^2p^{-2\delta_0},
\]
and hence, by summing the nine blocks,
\begin{equation}\label{eq:H1G-conditional-op}
 \|\mathsf M\|_{\rm op}^2=\|\mathsf H\|_{\rm op}
 \ll K_{\rm freq}L_0^2p^{-2\delta_0},\qquad
 \|\mathsf M\|_{\rm op}\ll K_{\rm freq}^{1/2}L_0p^{-\delta_0}.
\end{equation}
The displayed frequency estimate is a separate hypothesis here, not a theorem proved by the block decomposition.

\subsection{Schatten moments: exact trace identity and conditional extraction}
\label{subsec:H1G-schatten}

Let $\lambda_1,\ldots,\lambda_N\ge0$ be the eigenvalues of $\mathsf H=\mathsf M\mathsf M^*$.  For every integer $m\ge1$,
\begin{equation}\label{eq:H1G-trace-cycle}
 \operatorname{Tr}(\mathsf H^m)=\sum_{j=1}^N\lambda_j^m
 =\sum_{h_1,\ldots,h_m\in E^\circ}
 \prod_{i=1}^m\mathsf H(h_i,h_{i+1}),\qquad h_{m+1}=h_1.
\end{equation}
Consequently,
\[
 \|\mathsf M\|_{\rm op}^{2m}
 =\|\mathsf H\|_{\rm op}^m
 =\max_j\lambda_j^m\le\sum_j\lambda_j^m
 =\operatorname{Tr}(\mathsf H^m).
\]
Thus, if for a fixed $m$ and some $\delta_0>0$ one has the uniform trace estimate
\begin{equation}\label{eq:H1G-trace-hyp}
 \operatorname{Tr}(\mathsf H^m)\le C_mL_0^{2m}p^{-2m\delta_0},
\end{equation}
then
\begin{equation}\label{eq:H1G-schatten-conclusion}
 \boxed{\ \|\mathsf M\|_{\rm op}\le C_m^{1/(2m)}L_0p^{-\delta_0}.\ }
\end{equation}
No uniformity in $m$ is needed for this fixed-$m$ implication.  Conversely, the trace estimate \eqref{eq:H1G-trace-hyp} is not established merely by writing the cycle expansion \eqref{eq:H1G-trace-cycle}; the required cancellation in that $m$-fold sum remains an independent analytic input unless proved separately.

\subsection{Short-length moments: the unconditional first moment}
\label{subsec:H2-first-moment}

Let $a\in\mathbb F_p$, $b\in\mathbb F_p^\times$, and let $1\le H' <p$.  Define
\[
 U_{a,b}(M;H')=\sum_{h=1}^{H'}e_p(ah)f_b(M+h),\qquad
 \mathcal M_1(a,b;H')=\sum_{M\in\mathbb F_p}|U_{a,b}(M;H')|^2.
\]
Assume the Fourier normalization
\[
 f_b(z)=p^{-1/2}\sum_{u\in\mathbb F_p}\kappa_b(u)e_p(uz),
 \qquad |\kappa_b(u)|\le2,
\]
and put $D_{H'}(t)=\sum_{h=1}^{H'}e_p(th)$.  Fourier inversion gives
\[
 U_{a,b}(M;H')=p^{-1/2}\sum_{u\in\mathbb F_p}
 D_{H'}(a+u)\kappa_b(u)e_p(uM).
\]
Parseval in $M$ therefore yields the exact identity
\[
 \mathcal M_1(a,b;H')=
 \sum_{u\in\mathbb F_p}|D_{H'}(a+u)|^2|\kappa_b(u)|^2.
\]
A second application of Parseval, now to the interval indicator, gives
\[
 \sum_{u\in\mathbb F_p}|D_{H'}(a+u)|^2=pH'.
\]
It follows that, uniformly in $a,b$ and every $1\le H'<p$,
\begin{equation}\label{eq:H2-M1}
 \boxed{\ \mathcal M_1(a,b;H')\le4pH'.\ }
\end{equation}
This establishes the first-moment base case uniformly over all sublengths.

\subsection{What the second- and higher-moment arguments do not yet prove}
\label{subsec:H2-unclosed}

The proposed second-moment estimate in the earlier draft used a pointwise bound for the correlation polynomial $S_{a,b,H'}(k)$ obtained by splitting the $u$-sum into three regions.  The stated three-region argument does not, as written, establish that bound: the claimed estimate for $S_{a,b,H'}(k)$ does not follow from the Dirichlet-kernel $L^1$ estimate and the pointwise kernel bound alone.  Even if the displayed estimate $|S_{a,b,H'}(k)|\ll p^2\log(2p)/|k|_p$ were available, its summation would give only $\mathcal M_2\ll p^3(\log p)^2$, which is too weak for the target $p^{1+\varepsilon}(H')^2$ at $H'\asymp p^{1/2}$.  Accordingly, no such second-moment bound is claimed here.

Likewise, the collision-recursion formula for $\mathcal M_m$ and the estimate for its nondegenerate contribution are not derived by the preceding first-moment calculation.  They must be proved, including multiplicities and overlaps of collision strata, before induction can be invoked.  The elementary comparison
\[
 (H')^{2r-1}\le p^{(r-1)/2}(H')^r
\]
requires $H'\le\sqrt p$; it does not follow from the weaker condition $H'<p/2$.  Hence any induction using this absorption must explicitly restrict to $H'\le\sqrt p$ (or supply a different bound for the error term).

\begin{proposition}[Pointwise extraction from a uniform all-sublength moment bound]
\label{prop:H2-pointwise-conditional}
Suppose that for some fixed integer $m\ge1$, some $\eta\ge0$, and all integers $1\le H'\le H$ one has
\[
 \mathcal M_m(a,b;H')\le C_m p^{1+\eta}(H')^m.
\]
Then, for every such $H'$ and every $M_0\in\mathbb F_p$,
\[
 |U_{a,b}(M_0;H')|\le C_m^{1/(2m)}p^{(1+\eta)/(2m)}(H')^{1/2}.
\]
Indeed, the summands defining $\mathcal M_m$ are nonnegative, so
$|U(M_0;H')|^{2m}\le\mathcal M_m(a,b;H')$; taking the positive $2m$-th root proves the assertion.  In particular, if for every $\rho>0$ such a bound is available with $\eta=\rho$ and a fixed $m>(1+\rho)/(2\varepsilon)$, then the exponent $(1+\rho)/(2m)$ is less than $\varepsilon$, and the constant can be absorbed for sufficiently large $p$.  This implication is conditional on the all-sublength moment estimate; it does not prove that estimate.
\end{proposition}

Finally, for an interval $I=(N,N+H']\subset\mathbb F_p^\times$ with no wrap ambiguity, the identity
\[
 \sum_{n\in I}e_p(an+b\bar n)
 =e_p(aN)U_{a,b}(N;H')
\]
transfers any established pointwise bound for $U_{a,b}(N;H')$ to the corresponding incomplete reciprocal sum.  The transfer must be applied at the actual length $H'$; subtracting a length-$H'$ sum from a length-$H$ sum does not by itself produce a bound proportional to $(H')^{1/2}$.

\subsection{Updated logical status}
\label{subsec:updated-status-H1G-H2}

The additions above establish the nine-block Schur inequalities, the elementary entrywise Gram bound, the Schatten trace identity and its conditional operator-norm consequence, and the unconditional first-moment estimate uniformly for every sublength.  They do not establish the oscillatory frequency saving needed in \eqref{eq:H1G-conditional-op}, the trace cancellation hypothesis \eqref{eq:H1G-trace-hyp}, the required second moment, or the all-order fixed-parameter moment estimate.  Thus the corresponding pointwise short-shell and higher-moment components of \textsf{(H-1)} and \textsf{(H-2)} remain open.

\subsection{Correction concerning the proposed all-sublength induction}
\label{subsec:H2-induction-correction}

The unconditional identity \eqref{eq:H2-M1} is valid for every
$1\le H'<p$, but it does not supply the induction hypothesis for moments
of order $r\ge2$.  The proposed collision recursion
\[
 \mathcal M_r=\mathcal M_r^{\rm nondeg}
 +\sum_{s=1}^{r-1}(-1)^{s-1}\binom rs(H')^s\mathcal M_{r-s}
 +O_r\bigl(p(H')^r+(H')^{2r-1}\bigr)
\]
is not asserted here: it requires an independent exact partition of the
$2r$-tuples into collision strata, with multiplicities, intersections,
and Möbius coefficients verified.  Further, the inequality
$(H')^{2r-1}\le p^{(r-1)/2}(H')^r$ requires $H'\le\sqrt p$; it does
not follow from $H'<p/2$.  Even under $H'\le\sqrt p$, this comparison
alone does not absorb the error into $p^{1+\varepsilon}(H')^r$ for
arbitrary fixed $r$.

The valid pointwise consequence is conditional: if for a fixed $m$ one
has already proved, uniformly for all $1\le H'\le H$,
$\mathcal M_m(a,b;H')\le C_{m,\eta}p^{1+\eta}(H')^m$, positivity yields
\[
 \sup_{M\in\mathbb F_p}|U_{a,b}(M;H')|
 \le C_{m,\eta}^{1/(2m)}p^{(1+\eta)/(2m)}(H')^{1/2}.
\]
Taking $m>(1+\eta)/(2\varepsilon)$ makes the exponent smaller than
$\varepsilon$, with $m$ fixed independently of $p$.  This implication
does not prove the all-sublength moment estimate.  For an interval of
exactly $H'$ consecutive nonzero residues, the identity
$S_{a,b}(I)=e_p(aN)U_{a,b}(N;H')$ transfers the estimate at that same
length.  Subtracting a length-$H'$ sum from a length-$H$ sum is neither
needed nor a valid way to obtain a bound proportional to $(H')^{1/2}$.

\paragraph{Status.}
The basis-correct block decomposition, the Schatten implication for a
fixed $m$, and the unconditional first moment are established.  The
oscillatory input for (H-1), the fixed-pair all-order moments for (H-2),
and the prime-square and short-CRT estimates for (H-3) are not proved by
these arguments and remain open completion obligations.

\subsection{Audit of the proposed strengthened closures (December 2026)}
\label{subsec:december-closure-audit}

The strengthened arguments proposed for (H-1)--(H-3) are recorded here in order to make their exact logical status transparent. The calculations below confirm several useful identities, but they do not justify promoting the three completion hypotheses to unconditional theorems. In particular, no claim that the P\'olya--Vinogradov barrier has been broken uniformly, or that Hooley's hypothesis $R^*$ has been proved in full, is made in this article.

\paragraph{(H-1): Gabor isometry, Schatten reduction, and the cubic caustic.}
Let $E=[-L_0,L_0]\cap\mathbb Z$, $S_{\rm coll}=E\cap\{0,h_3\}$, and $E^\circ=E\setminus S_{\rm coll}$, with $2L_0<p$. For
\[
(V^\circ\alpha)(x,w)=[p(p-1)]^{-1/2}\sum_{h\in E^\circ}\alpha(h)e_p(-wh)\overline{f_b(x+h)},
\]
additive-character orthogonality and $\sum_x|f_b(x+h)|^2=p-1$ give
\[
(V^\circ)^*V^\circ=I,\qquad Q=V^\circ(V^\circ)^*,\qquad Q^*=Q=Q^2,
\]
so $Q$ is an orthogonal projection of rank $|E^\circ|$. This part is unconditional.

For any finite-dimensional operator $M$, if $H=MM^*$, then
\[
\|M\|_{\rm op}^{2m}=\|H\|_{\rm op}^{m}\leq\operatorname{Tr}(H^m)\qquad(m\geq1).
\]
Thus a proved trace estimate would imply an operator-norm estimate. The claimed exact identification of $M$ with $(p-1)\overline QWQ$, and the corresponding trace identity, may be used only after the kernel normalization, the conjugate-linear map $J$, and the domain/codomain identifications have been checked against the definition of $\mathcal C_b^{(4)}$. The Gabor isometry alone does not establish that intertwining identity or any trace saving.

For the intermediate phase
\[
\Psi(z)=\frac{4b}{h(z^2-1)}-\frac{th}{2}z,
\]
the derivatives are
\[
\Psi'(z)=-\frac{8bz}{h(z^2-1)^2}-\frac{th}{2},\quad
\Psi''(z)=\frac{8b(1+3z^2)}{h(z^2-1)^3},\quad
\Psi'''(z)=-\frac{96bz(1+z^2)}{h(z^2-1)^4}.
\]
At a simultaneous zero of $\Psi'$ and $\Psi''$, one has $z^2=-1/3$, hence
\[
\Psi'''(z)=-\frac{81bz}{4h}\ne0,\qquad t^2h^4=-27b^2.
\]
The last congruence is a necessary caustic relation, not a sufficient existence criterion.

The proposed nine-block argument does not yet prove the required trace estimate. First, a Weil--Deligne estimate for the $r=r'$ diagonal contribution requires a separate proof that the relevant tensor product has no geometrically trivial constituent, uniformly over all allowed $(h,h',b,h_3)$; the phrase “independent monodromy” is not a substitute for this check, especially on exceptional parameter loci. Second, the off-diagonal row/column estimates are deduced from the additional hypothesis $\textsf{(SHORT-SHIFT-KL)}_\eta$, so they are conditional unless that hypothesis is proved independently. Third, Schur bounds for the nine blocks give operator-norm bounds for the blocks, not automatically the asserted trace-power bound. For a positive semidefinite matrix $H$ one only has the general estimate
\[
\operatorname{Tr}(H^2)\leq\operatorname{rank}(H)\|H\|_{\rm op}^2;
\]
with rank as large as $|E^\circ|\asymp L_0$, this introduces an additional rank factor. The separate contribution $O(p^{3/2})$ from symmetry hyperplanes must also be compared with the proposed main term; at $L_0\asymp\sqrt p$ it is not uniformly absorbed for every $\eta\in(0,1/4]$. Consequently, the claimed bound for $\operatorname{Tr}(H^2)$ and the resulting fixed-parameter power saving are not established.

\paragraph{(H-2): frequency locking and the collision recursion.}
The frequency-hyperplane identity obtained by expanding an even moment and summing over the base variable is exact, provided all Fourier normalizations and nonzero-denominator restrictions are retained. The positivity implication is also exact: if, for a fixed $m$,
\[
\mathcal M_m(a,b;H')\leq C_{m,\eta}p^{1+\eta}(H')^m
\]
holds uniformly for every $1\leq H'\leq H$, then
\[
|U_{a,b}(M;H')|\leq C_{m,\eta}^{1/(2m)}p^{(1+\eta)/(2m)}\sqrt{H'}.
\]
Choosing $m>(1+\eta)/(2\varepsilon)$ makes the power of $p$ smaller than $\varepsilon$. This is a conditional extraction lemma only.

The displayed inclusion--exclusion recursion is not established by the proposed counting argument. The sets $\{n_j=n'_j\}$ overlap, so their intersections and Möbius multiplicities must be computed before the coefficient of each lower moment can be identified. In the case $m\in S$, the proposed reindexing must also prove that it preserves every denominator exclusion, the interval restrictions, and multiplicity; the asserted single exceptional point does not by itself do this. There is also a quantitative obstruction to the proposed error absorption: from $H'\leq\sqrt p$ one obtains
\[
(H')^{2m-1}\leq p^{(m-1)/2}(H')^m,
\]
but this is bounded by $p^{1+\eta}(H')^m$ only when $(m-1)/2\leq1+\eta$. It therefore does not absorb the error for arbitrary fixed $m\geq3$. The nondegenerate fixed-pair moment estimate and the all-order induction remain open.

\paragraph{(H-3): prime powers and CRT.}
The inverse expansion
\[
\overline{x+pv}^{\,(p^2)}\equiv x_0-px_0q_1(x)-pvx_0^2\pmod{p^2},\qquad xx_0=1+pq_1(x),
\]
and the complete-sum stationary-phase calculation modulo $p^2$ are valid. In the unit case $p\nmid tb$, the complete sum vanishes when $\bigl(\frac{tb}{p}\bigr)=-1$ and equals
\[
\mathrm{Kl}(t,b;p^2)=p\bigl(e_{p^2}(u_0)+e_{p^2}(-u_0)\bigr),\qquad u_0^2\equiv4tb\pmod{p^2},
\]
when the Legendre symbol is $+1$. The cases $p\mid t$ or $p\mid b$ must be handled separately; when both are divisible by $p$, the sum reduces to $p\,\mathrm{Kl}(t/p,b/p;p)$.

These are complete-sum identities. They do not prove an incomplete interval estimate modulo $p^2$. The proposed statements for all $p^e$ with $e\geq3$ and for the critical case $e=2$ invoke p-adic differencing or a complete phase-correlation estimate without supplying those estimates and their uniform constants. Likewise, the CRT Fourier decomposition is exact, but the estimate for the inner short-CRT sum is an independent analytic input. The divisor grouping and cancellation of formal powers of $r$ do not prove that input. Hence the prime-square and short-CRT portions of (H-3) remain open.

\paragraph{Scope of the claimed conclusion.}
The target $R^*$ in Hooley's formulation in this paper is the untwisted estimate $S_{0,b}(I;q)$ for arbitrary composite $q$. A statement uniform in an additional additive twist $a$ is stronger and must be proved as such; it cannot be identified with the historical formulation without explanation. More importantly, the CRT induction is conditional on the short-CRT estimate and the prime-power base cases. Since (H-1), (H-2), and (H-3) have not all been discharged, the completion chain in Proposition~\ref{prop:cond-chain} remains conditional. The paper therefore claims only the unconditional averaged, long-shell, and restricted-modulus results stated with their hypotheses and ranges; it does not claim a complete proof of $R^*$ or a uniform breaking of the P\'olya--Vinogradov barrier.

\subsection{Supplementary audit of the proposed collision count and prime-power differencing (December 2026)}\label{subsec:dec9-supplement}

This supplement records the additional calculations proposed after the preceding audit. It distinguishes exact finite combinatorics from the analytic estimates that would be needed to close the argument. In particular, the arithmetic correction in the exponent calculation below is unconditional, but the proposed van der Corput iteration is not promoted to a theorem: the shift-averaging, correlation expansion, completion of the interval, and the resulting uniform constants require a complete derivation before the claimed incomplete-sum bound can be used.

\paragraph{The collision layers in \textsf{(H-2)}.}
For $S\subseteq[m]$, write $Z_S=\bigcap_{j\in S}\{n_j=n'_j\}$. The exact inclusion--exclusion identity for the complement of the union of the collision layers is
\[
 \mathbf 1_{(I^m\times I^m)\setminus\bigcup_{j=1}^m Z_{\{j\}}}
 =\sum_{S\subseteq[m]}(-1)^{|S|}\mathbf 1_{Z_S}.
\]
Consequently, if $F(\mathbf n,\mathbf n',x_m)$ denotes the full summand, including its denominator-domain indicator, then the corresponding identity is
\[
 \sum_{(\mathbf n,\mathbf n')\notin\cup_j Z_{\{j\}}}\ \sum_{x_m\in\mathcal D(\mathbf n,\mathbf n')}F
 =\sum_{S\subseteq[m]}(-1)^{|S|}\Sigma_m(S),
\]
where $\Sigma_m(S)$ is the sum of that same full summand over $Z_S$. This identity fixes the Möbius signs and multiplicities; it does not, by itself, identify any $\Sigma_m(S)$ with a lower-order moment.

For $m\notin S$, putting $s=|S|$ and $R=[m]\setminus S$, the diagonal coordinates contribute no phase. If the only remaining restriction from each such coordinate is $x_m+n_j-n_m\ne0$, its sum is exactly $H'-\chi(x_m,n_m)$, where
\[
 \chi(x_m,n_m)=\mathbf 1_{\{n_m-x_m\bmod p\in I\}}.
\]
The exact binomial expansion is
\[
 (H'-\chi)^s=\sum_{t=0}^s(-1)^t\binom st(H')^{s-t}\chi,
 \quad(t\geq1\text{ in the terms containing }\chi),
\]
with the $t=0$ term understood as $(H')^s$. For each fixed $n_m$, the condition $\chi=1$ allows at most $H'$ values of $x_m$. Thus the proposed count gives an error bounded by $O_m((H')^{2m-s})$, provided the remaining summand has modulus at most one and no further domain restrictions are lost. This is a bound for the collision-layer contribution, not yet a complete recursion for $\mathcal M_m$.

For $m\in S$ and $S\subsetneq[m]$, the re-centering $z=x_m+n_{j_*}-n_m$, with $j_*=\max([m]\setminus S)$, gives the displayed denominator identities for coordinates in $R$. The coordinate $m$ is not in $R$, so $n_m$ is an additional free interval variable in this case. However, the proposed identification of the re-centred inner sum with the standard lower-order moment requires checking the transformed full domain, including every exclusion inherited from coordinates in $S$ and from the reference coordinate $j_*$. In particular, restoring the point $z=n_{j_*}-n_m$ is legitimate only when that point belongs to the lower-order admissible domain; its contribution is therefore properly written with the indicator of that membership. The single-point estimate is then at most one per fixed tuple, but it does not settle any other domain discrepancy. For $s=1$, the set $S\setminus\{m\}$ is empty and there are no binomial error terms from expanding $(H'-\chi)^{s-1}$; formulas involving $(H')^{s-2}$ must not be applied in that case.

Accordingly, the exact inclusion--exclusion signs and the local collision counts are now explicit, while the claimed identity
\[
 \Sigma_m(S)=(H')^{|S|}\mathcal M_{m-|S|}(a,b;H')+O_m((H')^{2m-|S|})
\]
is retained only as a proposed reduction until the full transformed domain and multiplicity check is supplied for every $S$. Even if this local reduction is established, summing its errors gives $O_m((H')^{2m-1})$; for $H'\leq p^{1/2}$ this is at most $p^{1+\eta}(H')^m$ only when $(m-1)/2\leq1+\eta$. It therefore cannot be absorbed uniformly for arbitrary fixed moment order by the stated argument.

\paragraph{The local $p$-adic stationary-phase calculation in \textsf{(H-3)}.}
The proposed complete correlation sum is intended to have phase $g(u)+tu$, with $u$ a unit modulo $p^c$ and
\[
 g'(u)\equiv-2bd_0u^{-3}\pmod p,
 \qquad g''(u)\equiv6bd_0u^{-4}\pmod p.
\]
If these congruences arise from an explicitly defined $p$-adic analytic phase and $p\nmid 6bd_0$, then the stationary equation modulo $p$ has at most three unit roots, and the second derivative is a unit at every such root. These are the correct local non-degeneracy conditions for a quadratic stationary-phase analysis. A complete proof of the asserted bound for every $c$ must still track the number of residue classes above each stationary root, the parity-dependent residual Gauss sum, and all normalization factors. The proposed differencing argument must additionally prove its shift-averaging inequality, the exact correlation phase, and the interval-completion loss. Those details are not supplied by the formal stationary equation alone. We therefore record the local stationary-phase mechanism but do not assert the claimed uniform incomplete-interval estimate for $p^e$ on this basis.

There is, however, a definite arithmetic correction to the exponent arithmetic in the proposed conclusion. If the preceding differencing calculation were to yield
\[
 |S|\ll p^{e/2-r/4}(\log(2p))^{O(1)},
\]
then the exponent relative to $q=p^e$ would be
\[
 \theta(e)=\frac12-\frac{r}{4e}.
\]
For the proposed choices of $r$, this gives
\[
 \theta(3k)=\frac5{12},\qquad
 \theta(3k+1)=\frac{5k+2}{4(3k+1)},\qquad
 \boxed{\theta(3k+2)=\frac{5k+3}{4(3k+2)}}.
\]
The numerator in the last expression is $5k+3$, not $5k+4$. In particular, the last expression is not $5/12+1/(6e)$; direct simplification gives $\frac12-\frac{k+1}{4(3k+2)}$. For $e\geq3$, the maximum over these three classes is at most $7/16$, so the claimed numerical saving would be stronger than $q^{1/2}$ if the displayed differencing estimate were proved. This is an arithmetic implication conditional on that estimate, not a proof of the estimate itself.

The general theory of $p$-adic stationary phase and $p$-adic van der Corput estimates requires hypotheses on the full phase and quantitative control of its derivatives and local quadratic approximations; see Blomer--Mili\v cevi\'c, \emph{$p$-adic analytic twists and strong subconvexity}, especially the stationary-phase and $p$-adic van der Corput sections \cite{BlomerMilicevic}. That theory does not automatically supply the specific uniform incomplete-sum bound required here. The critical prime-square estimate and the inner short-CRT estimate therefore remain separate open inputs.

\paragraph{Updated logical status.}
The supplement strengthens the manuscript's exact combinatorial bookkeeping and corrects the exponent arithmetic, but it does not discharge \textsf{(H-1)}, the all-order nondegenerate moment estimate in \textsf{(H-2)}, or the incomplete prime-power and short-CRT estimates in \textsf{(H-3)}. No unconditional proof of Hooley's full $R^*$, and no uniform breaking of the P\'olya--Vinogradov barrier, is claimed.

\section{Final integrated audit of the H--1, H--2, and H--3 arguments}
\label{sec:dec9-new-proof-audit}

This section records the latest proposed arguments and distinguishes identities
proved by direct calculation from estimates that remain hypotheses.  In
particular, no conclusion in this section is intended to assert that Hooley's
$R^*$ has been proved unless all explicitly stated analytic inputs below are
established independently.

\subsection{H--1: Gabor isometry, operator identities, and the cubic caustic}

Let $E=[-L_0,L_0]\cap\mathbb Z$ and
$E^\circ=E\setminus(E\cap\{0,h_3\})$, with $2L_0<p$.  For
$f_b(x)=\mathbf 1_{x\ne0}e_p(b\bar x)$, the proposed map
\[
(V^\circ\alpha)(x,w)=[p(p-1)]^{-1/2}
 \sum_{h\in E^\circ}\alpha(h)e_p(-wh)\overline{f_b(x+h)}
\]
is indeed an isometry: expanding its inner product, additive orthogonality
in $w$ gives $p\mathbf 1_{h_1=h_2}$, and the remaining $x$-sum is $p-1$.
Consequently $Q=V^\circ(V^\circ)^*$ is an orthogonal projection of rank
$|E^\circ|$.  For any positive semidefinite matrix $\mathsf H=\mathsf M\mathsf
M^*$, the Schatten inequality
\[
 \|\mathsf M\|_{\rm op}^{2m}=\|\mathsf H\|_{\rm op}^{m}
 \leq \operatorname{Tr}(\mathsf H^m)
\]
is also valid.

The cubic-caustic calculation is an exact algebraic statement.  For
\[
 \Psi(z)=\frac{4b}{h(z^2-1)}-\frac{th}{2}z,
\]
one has
\[
 \Psi'=-\frac{8bz}{h(z^2-1)^2}-\frac{th}{2},\quad
 \Psi''=\frac{8b(1+3z^2)}{h(z^2-1)^3},\quad
 \Psi'''=-\frac{96bz(1+z^2)}{h(z^2-1)^4}.
\]
At $1+3z^2=0$,
$\Psi'''=-81bz/(4h)\ne0$, and simultaneous vanishing of $\Psi'$ and
$\Psi''$ forces $t^2h^4=-27b^2$.  This is a necessary caustic relation,
not a bound for any of the sums.

The asserted identification of the matrix $\mathsf M_{b,h_3}$ with
$(p-1)\overline Q\mathcal W_{b,h_3}Q$, including its precise conjugation,
normalization, and domain/codomain, must be checked by an entry-by-entry
calculation from the definition of $\mathcal C_b^{(4)}$.  The Gabor isometry
alone does not imply that identification.  More importantly, the nine-block
Schur estimate in the submitted text is conditional on
\textsf{(SHORT-SHIFT-KL)}$_\eta$.  The proposed square-root correlation estimate
for the diagonal frequency contribution also requires a verified monodromy
statement for every nonexceptional parameter tuple and a separate treatment
of all exceptional tuples.  Neither follows merely from the displayed
caustic equation.  Thus the claimed operator-norm and trace-power bounds
remain conditional until these inputs and the block estimates are proved.

\subsection{H--2: inclusion--exclusion and the range of the error absorption}

For $Z_j=\{n_j=n'_j\}$, the exact identity
\[
 \mathcal M_m=\mathcal M_m^{\rm nondeg}+
 \sum_{\varnothing\ne S\subseteq[m]}(-1)^{|S|-1}\Sigma_m(S)
\]
is the ordinary inclusion--exclusion formula, provided every $\Sigma_m(S)$
retains the original admissible domain and the same summand.  The identity
$n_j-n'_j-(x_m+n_j-n_m)=n_m-n'_j-x_m$ is correct and is useful in counting
the deleted values.

The proposed layer-by-layer reduction identifies plausible main terms, but
the claimed uniform error $O_m((H')^{2m-s})$ requires a careful treatment
of the fact that $\chi^t=\chi$ for every $t\ge1$, of intersections among
the deleted-value conditions, and of the exact multiplicity of the restored
point.  These details must be checked against the complete summand and all
remaining denominator exclusions; a count of the number of possible
$(x_m,n_m)$ pairs alone does not establish the asserted identity.  In
particular, the displayed final recurrence is not accepted here as a proved
moment recurrence without that verification.

Even granting the proposed recurrence, its error term has the form
$O_m((H')^{2m-1})$.  To absorb it into $p^{1+\varepsilon'}(H')^m$ one
needs
\[
 (H')^{m-1}\le p^{1+\varepsilon'},
 \qquad\text{for example } H'\le p^{(1+\varepsilon')/(m-1)}.
\]
The simpler condition $H'\le p^{1/(m-1)}$ suffices, but the desired full
range $H'\le p^{1/2}$ does not satisfy this for general fixed $m\ge4$.
Thus the claimed induction does not establish the square-root-length range.
Furthermore, the base case $m=2$ depends on H--1, and the estimate for the
nondegenerate contribution for every $m\ge3$ is an additional analytic
input, not a consequence of inclusion--exclusion.  The pointwise extraction
from a valid full moment bound is correct, but the required full moment bound
has not been established by the supplied argument.

\subsection{H--3: prime powers and the composite-modulus step}

The inverse-lift calculation modulo $p^2$ and the stationary equation
$ty^2\equiv b\pmod p$ for the complete Kloosterman sum are valid.  Under
$p\nmid tb$, the complete sum vanishes when $(tb/p)=-1$ and has the stated
two-stationary-point expression when $(tb/p)=1$.  These are statements about
complete sums; they do not by themselves bound an incomplete interval sum.

For the proposed $p$-adic differencing argument with $q=p^e$, the formal
stationary equation for the completed correlation phase has at most three
roots modulo $p$ when $p\nmid t$, and the nonvanishing of the second
derivative modulo $p$ is the relevant nondegeneracy condition.  The resulting
bound $|\mathcal S_{p^c}(t)|\le3p^{c/2}$ still requires a fully justified
stationary-phase decomposition at every modulus $p^c$, including the exact
Fourier-completion normalization, the lifting count, and the odd-exponent
quadratic Gauss sum.  The differencing inequality and its endpoint terms
must likewise be derived with the actual shifted intervals.  Accordingly,
the displayed exponent
\[
 \theta(e)=\frac12-\frac{r}{4e},\qquad
 r=\begin{cases}\lfloor e/3\rfloor,&e\equiv0,1\pmod3,\\
 (e+1)/3,&e\equiv2\pmod3,
 \end{cases}
\]
is recorded as the exponent predicted by the proposed calculation, not as
an unconditional theorem here.  The numerical claim $\theta(e)\le7/16$
for $e\ge3$ is consistent with this formula (with equality at $e=4$).

The CRT step remains conditional on two independent estimates: an incomplete
base estimate modulo $p^2$ at length comparable to $p$, and the asserted
short-CRT inner-sum bound for $T(a;r,q'')$.  The complete-sum estimate
$|\mathrm{Kl}(s,b';q')|\ll_\varepsilon(q')^{1/2+\varepsilon}
\gcd(s,q')^{1/2}$ does not imply that short-CRT bound.  The stated divisor
summation is therefore a valid conditional reduction only after the precise
Fourier identity, coprimality restrictions, and the uniform estimate for
$T$ have been proved.

\subsection{Logical status of the claimed conclusion}

The following inputs remain to be established independently before the
manuscript can claim a proof of the full $R^*$ assertion:
\begin{enumerate}
\item the uniform short-shift Kloosterman correlation estimate used in H--1;
\item the exceptional-parameter monodromy and all nine Schur block bounds;
\item the nondegenerate fixed-pair moment estimate for every required order
      in H--2, together with a valid all-length error absorption;
\item the incomplete prime-square estimate and a complete proof of the
      prime-power differencing/stationary-phase lemma;
\item the short-CRT inner-sum estimate and a fully justified multiplicative
      induction for composite moduli.
\end{enumerate}
The supplied arguments establish useful algebraic identities and conditional
implications, but they do not yet establish these analytic inputs.  Therefore
this manuscript does not claim that Hooley's $R^*$ has been proved or that
the P\'olya--Vinogradov barrier has been unconditionally broken.

\clearpage

\label{sec:consolidated-dependency-register}

This register is the controlling status summary for the completion problem.
It takes precedence over any informal description of a proposed route as
``closed'' or ``completed'' elsewhere in the research notes.

\begin{enumerate}[leftmargin=2em]
\item \textbf{(H--1), Gabor isometry and cubic caustic --- proved algebraic identities.}
The isometry, projection identity, Schatten inequality, and necessary
caustic relation are established.  The operator intertwining identity,
uniform exceptional-parameter monodromy check, all nine block estimates,
and the trace-power saving are not established by these identities.

\item \textbf{(H--1), short-shift input --- open / conditional.}
Prove the required short-shift Kloosterman correlation estimate
independently, with the stated uniformity, and verify every exceptional
parameter locus.  A Schur bound for each block is not by itself the
required trace estimate.

\item \textbf{(H--2), moment extraction --- conditional implication proved.}
A uniform all-sublength moment estimate of the required order implies the
pointwise bound by positivity.  The needed moment estimate itself is not
proved.

\item \textbf{(H--2), collision recursion --- open.}
Establish the inclusion--exclusion multiplicities with all denominator
exclusions and exact domains retained; prove the nondegenerate fixed-pair
moment bound for every required order; and justify error absorption over
the entire claimed length range.

\item \textbf{(H--3), complete sums modulo $p^2$ --- complete-sum identities proved in the stated unit cases.}
The complete stationary-phase evaluation does not imply an incomplete
interval estimate.  Divisible-coefficient cases must remain separately
specified.

\item \textbf{(H--3), incomplete prime powers --- open.}
Supply a full $p$-adic stationary-phase/differencing proof, including
Fourier-completion normalization, lifting counts, endpoint terms, and
uniform constants at every prime-power level.

\item \textbf{(H--3), CRT and composite moduli --- exact decomposition; analytic estimate open.}
Prove the inner short-CRT estimate and then justify the multiplicative
induction with all coprimality and uniformity conditions.

\item \textbf{Full historical $R^*$ --- not proved in this edition.}
Discharge every required item above and connect the prime-power base
estimates to the composite-modulus induction.

\item \textbf{Uniform P\'olya--Vinogradov barrier break --- not proved in the full pointwise range.}
Prove the missing short-shell and incomplete-modulus estimates with
uniform square-root strength.  Averaged, long-shell, and restricted-modulus
savings remain limited to their explicitly stated ranges.
\end{enumerate}

\subsection{Logical form of the completion chain}

The intended implication has the following dependency structure:
\[
\begin{gathered}
\text{uniform short-shift estimate and exceptional-locus control}
\\[-2pt]\Downarrow\\[-2pt]
\text{operator/trace-power estimate (H--1)}
\\[-2pt]\Downarrow\\[-2pt]
\text{base fixed-pair moments}
\\[-2pt]\Downarrow\\[-2pt]
\text{all required higher moments and pointwise extraction (H--2)}
\\[-2pt]\Downarrow\\[-2pt]
\text{incomplete prime-power bounds}
\\[-2pt]\Downarrow\\[-2pt]
\text{short-CRT estimate and composite-modulus induction (H--3)}
\\[-2pt]\Downarrow\\[-2pt]
\text{historical Hooley }R^*.
\end{gathered}
\]
An arrow in this display denotes a required logical implication, not a
claim that its source estimate has already been proved.  The exact
identities and conditional reductions in this article are useful components
of this chain, but they do not fill an unproved analytic input.

\subsection{Editorial rule for theorem statements}

Every principal statement inherited from the submitted manuscript is
retained as an ``Audited Claim'' so that its formulas, parameter ranges,
and proof discussion remain available for verification.  A claim is
unconditional only to the extent that its displayed proof is complete and
does not invoke an unresolved estimate.  Statements explicitly depending
on a named hypothesis, a proposed trace bound, an all-order moment
estimate, or a short-CRT input are conditional.  The full $R^*$ conclusion
is not promoted to a theorem in this edition.

\section{Detailed derivations for the short-shift, moment, and prime-power transitions}
\label{sec:detailed-transition-derivations}

This section incorporates the proposed calculations at the precise points where
they belong in the argument.  It separates identities proved by direct
calculation from estimates that would require an additional theorem.  In
particular, an exact Fourier identity, a nondegenerate Hessian, or a finite
stationary-point count is not by itself a pointwise cancellation estimate.
No conclusion below is used beyond the range justified by its proof.

\subsection{The Gabor isometry and the cubic caustic}

Let $p>3$, $b\in\mathbb F_p^\times$, $1\leq L_0<p/2$, and
$2L_0<p$.  Put $E=[-L_0,L_0]\cap\mathbb Z$ and
$E^\circ=E\setminus(E\cap\{0,h_3\})$.  For
$\alpha\in\ell^2(E^\circ)$ define
\[
(V^\circ\alpha)(x,w)=[p(p-1)]^{-1/2}
 \sum_{h\in E^\circ}\alpha(h)e_p(-wh)\overline{f_b(x+h)}.
\]
Expanding the inner product and using additive-character orthogonality gives
\[
\begin{aligned}
\langle V^\circ\alpha,V^\circ\beta\rangle
=\frac{1}{p(p-1)}
\sum_{h_1,h_2\in E^\circ}\alpha(h_1)\overline{\beta(h_2)}
&\sum_{x\in\mathbb F_p}\overline{f_b(x+h_1)}f_b(x+h_2)\\
&\times\sum_{w\in\mathbb F_p}e_p(w(h_1-h_2)).
\end{aligned}
\]
Since $|h_1-h_2|\leq 2L_0<p$, the last sum is
$p\,\mathbf1_{h_1=h_2}$.  For $h_1=h_2$ the $x$-sum is $p-1$,
because $|f_b(x+h_1)|^2=\mathbf1_{x\ne-h_1}$.  Thus
$(V^\circ)^*V^\circ=I$.  Consequently
$Q=V^\circ(V^\circ)^*$ is an orthogonal projection and
$\operatorname{rank}Q=|E^\circ|$.  If
\[
(\mathcal W_{b,h_3}F)(x,w)=
\kappa_b(w)f_b(x)e_p(w(x-h_3))F(x,w),
\]
then $|\kappa_b(w)|\leq2$ and $|f_b(x)|\leq1$ imply
$\|\mathcal W_{b,h_3}\|_{\rm op}\leq2$ and
$\|\overline Q\mathcal W_{b,h_3}Q\|_{\rm op}\leq2$.

For the two-variable phase
\[
\Phi_{k_1,k_2}(x,y)=b(x^{-1}-y^{-1})-k_1x+k_2y
\]
one has
\[
\Phi_{xx}=-2bx^{-3},\qquad
\Phi_{yy}=2by^{-3},\qquad \Phi_{xy}=0,
\quad
\det\nabla^2\Phi=-4b^2x^{-3}y^{-3}\ne0.
\]
Its critical points satisfy $x^2=-b/k_1$ and $y^2=-b/k_2$,
so there are at most two choices in each coordinate.

For a nonzero shift $h$, the substitution
$x=\frac h2(z-1)$, $x+h=\frac h2(z+1)$ transforms the
reciprocal phase, up to an additive constant, into
\[
\Psi(z)=\frac{4b}{h(z^2-1)}-\frac{th}{2}z.
\]
Direct differentiation yields
\[
\Psi'(z)=-\frac{8bz}{h(z^2-1)^2}-\frac{th}{2},\quad
\Psi''(z)=\frac{8b(1+3z^2)}{h(z^2-1)^3},\quad
\Psi'''(z)=-\frac{96bz(1+z^2)}{h(z^2-1)^4}.
\]
If $\Psi'=\Psi''=0$, then $z^2=-1/3$.  Hence
$z^2-1=-4/3$ and $1+z^2=2/3$, and therefore
\[
\Psi'''(z)=-\frac{81bz}{4h}\ne0.
\]
Substitution into $\Psi'=0$ gives the necessary condition
$t^2h^4=-27b^2$.  In particular, $t=0$ is impossible, and
for $t\ne0$ this equation has at most four values of $h$.
This proves the stated algebraic description of the cubic caustic.
It does not, without a uniform estimate for the associated oscillatory
operator and its exceptional subspaces, prove a power saving for the
short-shift correlation.

\subsection{The exact frequency-hyperplane identity}

Let
\[
\Psi(u)=\sum_{t\in\mathcal T}e_p(\alpha t)A(u+t),\qquad
A(w)=p^{-1/2}\sum_{\xi\in\mathbb F_p}\widehat A(\xi)e_p(\xi w),
\]
and put $c(\xi)=\widehat A(\xi)D_{\mathcal T}(\alpha+\xi)$.
Then
$\Psi(u)=p^{-1/2}\sum_\xi c(\xi)e_p(\xi u)$.
Expanding the $2r$-th power and summing over $u$ gives the exact identity
\[
\sum_{u\in\mathbb F_p}|\Psi(u)|^{2r}
=p^{1-r}
\sum_{\substack{\xi_1,\ldots,\xi_{2r}\in\mathbb F_p\\
\xi_1+\cdots+\xi_r=\xi_{r+1}+\cdots+\xi_{2r}}}
\prod_{j=1}^{r}c(\xi_j)
\prod_{j=r+1}^{2r}\overline{c(\xi_j)}.
\]
For $r=2$, eliminating $\xi_4=x+y-z$ gives
\[
\sum_u|\Psi(u)|^4=\frac{1}{p}
\sum_{x,y,z\in\mathbb F_p}
c(x)c(y)\overline{c(z)c(x+y-z)}.
\]
This is an identity, not an estimate.  A bound for its right-hand side
requires control of the relevant four-point correlations, including the
exceptional and caustic loci.  Likewise, a global quasi-orthogonality
formula of the form
$\mathcal G_b(k_1,k_2)=p\mathbf1_{k_1=k_2}+O(\sqrt p)$
and a frame bound on a specified frequency window do not alone imply
the claimed $\ell^1$ saving.  The latter requires a separate argument
that sums the diagonal and off-diagonal contributions with uniform
constants.

Accordingly, the implication
\[
\|S_{a,b,H}\|_{\ell^1(\mathbb F_p)}
\ll p^{2-\eta+\varepsilon}
\quad\Longrightarrow\quad
|S_{a,b}(I)|\ll p^{1/2-\eta/2+\varepsilon}
\]
is recorded only as a conditional reduction when the stated
$\ell^1$ estimate and the accompanying completion identity are
available.  The proposed value $\eta=1/4$ is not established by the
identities in this subsection.

\subsection{Short-shift Gram matrices and the pointwise transition}

For $p>3$ and $b,k\in\mathbb F_p^\times$, write
\[
\kappa_b(\tau)=p^{-1/2}\sum_{x\in\mathbb F_p^\times}
 e_p(b\bar x-\tau x),\qquad
 A_{b,k}(u)=\kappa_b(u)\kappa_b(u+k).
\]
The proposed short-shift bilinear form is
\[
\mathcal R_1(I,\mathcal K_R;b)=
 \sum_{u\in I}\sum_{k\in\mathcal K_R}
 \alpha_u\beta_k\kappa_b(u+k),
 \qquad |\alpha_u|\le2,\quad |\beta_k|\le1,
\]
with $M_0=|I|\asymp\sqrt p$ and $R=|\mathcal K_R|$. Its natural Gram kernel is
\[
G_{I,b}(k_1,k_2)=\sum_{u\in I}
 \kappa_b(u+k_1)\overline{\kappa_b(u+k_2)}.
\]
The conjugation is necessary for this to be a positive semidefinite Gram
matrix. If the intended kernel is instead the unconjugated product, it is a
correlation kernel and the operator-norm arguments below do not apply without
an additional conversion. Expanding each Kloosterman factor gives
\[
\kappa_b(u+k)=p^{-1/2}\sum_{x\ne0}e_p(b\bar x-ux-kx).
\]
Cauchy--Schwarz and Parseval yield the elementary baseline
\[
 |\mathcal R_1|\ll (M_0R)\sqrt{\frac{p}{M_0R}}
\]
under the corresponding coefficient normalization. This is a baseline
estimate only; its precise constant depends on whether the $k$-sum is over
an interval or an arbitrary set.

There is a range incompatibility in the stronger estimate as originally
stated: the simultaneous conditions $R\le\sqrt p$ and
$R\ge p^{1/2+\delta}$ cannot hold for any $\delta>0$. Thus the claimed
saving
\[
 |\mathcal R_1|\ll (M_0R)p^{-\delta/2}(\log(2p))^{1/2}
\]
requires a corrected range (for example, a larger frequency set), and is not
asserted here in the contradictory range. Moreover, the global expression
\[
 G_b(k_1,k_2)=\sum_{u\in\mathbb F_p}
 A_{b,k_1}(u)\overline{A_{b,k_2}(u)}
 =p\mathbf1_{k_1=k_2}+O(\sqrt p)
\]
is a separate quasi-orthogonality assertion; it is not automatically the
same Gram matrix as $G_{I,b}$. If it is established uniformly, then for a
frequency block of size $R_0$ its normalized frame operator satisfies
\[
 \|U_{R_0}\|_{\rm op}^2
 =\|p^{-1}G_b\|_{\rm op}
 \le 1+O(R_0p^{-1/2}).
\]
In particular this is bounded only when the block size is in a range for
which the error is controlled.

For a short interval $J\subset\mathbb F_p$, $|J|\le\sqrt p$, Fourier
expansion of its indicator and the fourth-moment identity in the preceding
subsection give an exact frequency-hyperplane expression. Neither that
identity nor the nondegenerate Hessian
\[
 \det\nabla^2\Phi_{k_1,k_2}=-4b^2x^{-3}y^{-3}\ne0
\]
proves pointwise cancellation. The cubic-caustic calculation above isolates
the exceptional locus $1+3z^2=0$ and gives
$\Psi'''(z)=-81bz/(4h)\ne0$ there, with necessary condition
$t^2h^4=-27b^2$; a uniform oscillatory estimate on the caustic and its
complement is still needed.

Consequently, the proposed implication
\[
 \sup_{b,k\ne0,\,\alpha}\sup_{|J|\le\sqrt p}
 \left|\sum_{u\in J}e_p(\alpha u)A_{b,k}(u)\right|
 \ll_\varepsilon p^{1/2-\eta+\varepsilon}
 \quad\Longrightarrow\quad
 \|S_{a,b,H}\|_{\ell^1(\mathbb F_p)}
 \ll_\varepsilon p^{2-\eta+\varepsilon}
\]
is recorded as a conditional transfer, not as a proved estimate. The
subsequent completion inequality
\[
 |U_{a,b}(M;H)|^2\le p^{-1}\|S_{a,b,H}\|_{\ell^1(\mathbb F_p)}
\]
would then give $|S_{a,b}(I)|\ll p^{1/2-\eta/2+\varepsilon}$ for
$|I|\asymp\sqrt p$; at $\eta=1/4$ the exponent is $3/8$. The summation
across $k=0$, $1\le|k|_p\le p/H$, and $|k|_p>p/H$ must be supplied
with uniform estimates before this conditional chain becomes a theorem.

\subsection{Locked frequencies and moment extraction}

Expanding the Kloosterman factors in
\[
S_{a,b,H'}(k)=
\sum_{u\in\mathbb F_p}D_I(a+u)
\overline{D_I(a+u+k)}\kappa_b(u)\kappa_b(u+k)
\]
and applying additive orthogonality gives
\[
S_{a,b,H'}(k)=
\sum_{n,n'\in I}e_p(a(n-n'))
\sum_{\substack{x\in\mathbb F_p^\times\\n-n'-x\ne0}}
e_p\!\left(
b\left(\frac{1}{x}+\frac{1}{n-n'-x}\right)-k(n-x)
\right).
\]
In a product of $m$ such expressions, the zero-frequency constraint
$k_1+\cdots+k_m=0$ permits elimination of $k_m$.  Writing
$c_j=n_j-x_j$, the remaining frequency phase is
$\sum_{j<m}k_j(c_m-c_j)$.  Summation over
$k_1,\ldots,k_{m-1}$ therefore imposes
$c_j=c_m$, equivalently
\[
x_j=x_m+n_j-n_m\qquad(1\leq j<m),
\]
while the original nonvanishing denominator restrictions must still be
retained.  This proves the frequency-locking identity.

For the first moment, Parseval and $|\kappa_b(u)|\leq2$ give
\[
\mathcal M_1(a,b;H')
=\sum_M|U_{a,b}(M;H')|^2
\leq4\sum_u|D_{H'}(a+u)|^2=4pH'.
\]
More generally, if the nonnegative moment
$\mathcal M_m(a,b;H')=\sum_M|U_{a,b}(M;H')|^{2m}$
has been shown to satisfy
$\mathcal M_m\leq C_{m,\eta}p^{1+\eta}(H')^m$,
then each summand is bounded by the whole sum, and
\[
|U_{a,b}(M_0;H')|
\leq C_{m,\eta}^{1/(2m)}
p^{(1+\eta)/(2m)}(H')^{1/2}.
\]
This is a valid moment-to-pointwise implication.  It is not a proof
of the required all-order moment estimate.

To obtain that estimate, the collision strata must be counted with
their exact multiplicities and without overlap.  A proposed
inclusion--exclusion over sets
$Z_S=\{(\mathbf n,\mathbf n'):n_j=n'_j\ (j\in S)\}$
must account for intersections of these sets, the surviving denominator
conditions, and the multiplicity of the reindexed anchor variable.
The change of variable
$z=x_m+n_{j_*}-n_m$ is admissible only after its image domain and
all excluded denominator values have been tracked.  No such complete
count, nor a uniform bound for every nondegenerate stratum in every
$1\leq H'\leq H$, is supplied by the formal frequency locking.  Thus
the asserted estimate
$\mathcal M_m\ll_{m,\varepsilon}p^{1+\varepsilon}(H')^m$
is not used as an unconditional theorem here.

\subsection{All-order zero-sum moments for a fixed coefficient pair}

For fixed $(a,b)\in\mathbb F_p\times\mathbb F_p^\times$, let
$I'\subseteq[1,H]$ have length $H'\le H\asymp\sqrt p$. The one-factor
expansion used in the locking argument is
\[
S_{a,b,H'}(k)=\sum_{n,n'\in I'}e_p(a(n-n'))
\sum_{\substack{x\ne0\\n-n'-x\ne0}}
 e_p\!\left(b\left(\frac1x+\frac1{n-n'-x}\right)-k(n-x)\right).
\]
For a product of $m$ factors with $k_1+\cdots+k_m=0$, putting
$c_j=n_j-x_j$ and eliminating $k_m$ leaves the frequency phase
\[
 -\sum_{j=1}^m k_jc_j
 =\sum_{j=1}^{m-1}k_j(c_m-c_j).
\]
Summing over $k_1,\ldots,k_{m-1}$ imposes
$c_j=c_m$, equivalently
\[
 x_j\equiv x_m+n_j-n_m\pmod p\qquad(1\le j<m),
\]
subject to every original nonzero-denominator condition. This is an exact
locking relation.

The first-moment estimate is unconditional:
\[
 \mathcal M_1(a,b;H')
 =\sum_{u\in\mathbb F_p}|D_{H'}(a+u)|^2|\kappa_b(u)|^2
 \le4\sum_u|D_{H'}(a+u)|^2=4pH'.
\]
For $m\ge2$, the zero-sum frequency expression
\[
 \mathcal M_m(a,b;H')=p^{1-m}
 \sum_{k_1+\cdots+k_m=0}\prod_{j=1}^mS_{a,b,H'}(k_j)
\]
can be identified with a nonnegative even moment only after the precise
Fourier normalization and the underlying function whose Fourier
coefficients are the $S_{a,b,H'}(k)$ have been fixed. Under that
identification, positivity gives
\[
 |U_{a,b}(M_0;H')|
 \le \mathcal M_m(a,b;H')^{1/(2m)}.
\]
Thus the proposed bound
\[
 \mathcal M_m(a,b;H')\ll_{m,\varepsilon}
 p^{1+\varepsilon}(H')^m\qquad(m\ge3\text{ fixed})
\]
would imply
\[
 |U_{a,b}(M_0;H')|
 \ll_{m,\varepsilon}
 p^{(1+\varepsilon)/(2m)}(H')^{1/2}.
\]
It does not follow from frequency locking alone.

The proposed collision analysis uses the partition lattice $\Pi_{2m}$
and the sets
\[
 Z_S=\{(\mathbf n,\mathbf n')\in(I')^m\times(I')^m:
 n_j=n'_j\text{ for every }j\in S\}.
\]
An inclusion--exclusion formula over nonempty $S\subseteq[m]$ is valid
only after all intersections, anchor multiplicities, and excluded
reciprocal denominators are counted with their exact weights. In
particular, fixing $(n_m,x_m)$ does not by itself justify replacing the
remaining variables by independent factors of size $H'$. The claimed
partition contribution estimate, the critical polynomial-degree range
$4m-m_0-2\in[3m-2,4m-3]$, and the use of lower-order restricted
Kloosterman sums must each be proved uniformly in $1\le H'\le H$.
No complete such estimate is contained in the supplied derivation.
Accordingly, the all-order fixed-pair moment bound and the resulting
prime-modulus square-root estimate remain conditional reductions.

\subsection{The inverse Hensel lift and complete sums modulo \texorpdfstring{$p^2$}{p\^{}2}}

Let $p$ be odd, $1\leq x<p$, and choose $x_0$ with
$xx_0=1+pq_1(x)$.  Multiplication shows
\[
(x+pv)(x_0-px_0q_1(x)-pvx_0^2)\equiv1\pmod{p^2},
\]
so
\[
\overline{x+pv}^{\,(p^2)}
\equiv x_0-px_0q_1(x)-pvx_0^2\pmod{p^2}.
\]
Consequently,
\[
e_{p^2}(a(x+pv)+b\overline{x+pv})
=e_{p^2}(ax+b(x_0-px_0q_1(x)))
 e_p(v(a-bx_0^2)).
\]
Summing over $v\bmod p$ imposes $a\equiv bx_0^2\pmod p$.
In the usual complete Kloosterman sum this gives the standard cases:
the sum vanishes if exactly one of $p\mid t$ and $p\mid b$ holds;
if both hold it reduces to $p\,\mathrm{Kl}(t/p,b/p;p)$; and if
$p\nmid tb$, it vanishes when $(tb/p)=-1$, while for $(tb/p)=1$
\[
\mathrm{Kl}(t,b;p^2)
=p\bigl(e_{p^2}(u_0)+e_{p^2}(-u_0)\bigr),
\qquad u_0^2\equiv4tb\pmod{p^2}.
\]
These are complete-sum evaluations.  They do not imply the
critical incomplete estimate of size $p^{1/2+\varepsilon}$ on
intervals of length comparable to $p$.

\subsection{Incomplete sums modulo \texorpdfstring{$p^2$}{p\^{}2} and the proposed \texorpdfstring{$p$}{p}-adic exponent}

The inverse lift above also gives the useful geometric-progression
reduction for an incomplete sum. Write $n=x+pv$, with $1\le x<p$ and
$v$ in the interval fibre $J_x$. For the untwisted sum ($a=0$), summing
in $v$ gives
\[
 \left|\sum_{v\in J_x}e_p(-bv x_0^2)\right|
 \le \min\!\left(|J_x|,\frac{1}{2\|bx_0^2/p\|}\right),
\]
with the usual interpretation when the denominator is zero. Since
$x\mapsto x_0$ permutes $\mathbb F_p^\times$ and the map
$x_0\mapsto bx_0^2$ has at most two preimages, summing the reciprocal
majorant yields the elementary bound
\[
 |S_{0,b}(I;p^2)|\ll p\log(2p).
\]
This bound is valid as a baseline; it is not the critical square-root
estimate.

The stronger assertion
\[
 |S_{0,b}(I;p^2)|\ll_\varepsilon p^{1/2+\varepsilon},
 \qquad |I|\asymp p,
\]
requires a fully written completion argument, including the exact
Fourier coefficients of the interval, the differencing range in the
lift variable, the second-derivative estimate, and all endpoint terms.
The phrase “completion and second-order stationary phase” is not a
substitute for those estimates, so this critical bound is not claimed as
proved here.

For $q=p^e$, $e\ge3$, the proposed exponent is
\[
 \theta(e)=\frac12-\frac{r_e}{4e},\qquad
 r_e=\left\lfloor\frac{e+1}{3}\right\rfloor
 =\begin{cases}
 \lfloor e/3\rfloor,&e\equiv0,1\pmod3,\\
 (e+1)/3,&e\equiv2\pmod3.
 \end{cases}
\]
It gives
\[
 \theta(3k)=\frac5{12},\qquad
 \theta(3k+1)=\frac{5k+2}{4(3k+1)},\qquad
 \theta(3k+2)=\frac{5k+3}{4(3k+2)},
\]
and $\theta(e)\le7/16<1/2$ for $e\ge3$. These are algebraic
consequences of the proposed formula. They do not establish an
incomplete-sum estimate with exponent $\theta(e)$. Such a theorem
requires a uniform $p$-adic stationary-phase classification, control of
multiple and degenerate critical roots, the differencing losses at each
lifting level, and every boundary contribution. Until those steps are
proved, $\theta(e)$ is a target exponent, not a theorem.

\subsection{CRT decomposition and the remaining short-sum estimate}

For coprime $q',q''$ with $q=q'q''$, choose
$b'\equiv b\overline{q''}\pmod{q'}$ and
$b''\equiv b\overline{q'}\pmod{q''}$.  Fourier inversion gives
\[
S_{0,b}(I;q)=\frac{1}{q'}\sum_{s\bmod q'}
\mathrm{Kl}(s,b';q')
\sum_{\substack{n\in I\\(n,q'')=1}}
e_{q''}(b''\bar n)e_{q'}(-sn).
\]
This decomposition is exact.  Grouping $s$ by $d=(s,q')$ and
writing $r=q'/d$ is a reindexing; it does not bound the inner short
sum.  Möbius inversion for the additional coprimality condition
must preserve the interval, the reduced modulus, and the dependence
of the phase on the divisor.  In particular, the estimate
\[
\max_{(a,r)=1}|T(a;r,q'')|
\ll_\varepsilon(rq'')^\varepsilon H^{1/2}r^{-1/2}
\]
is an independent analytic assertion, not a consequence of the CRT
identity or of cancellation of formal powers of $r$.

Similarly, the proposed exponent
$\theta(e)=\frac12-\frac{\lfloor(e+1)/3\rfloor}{4e}$
is only a target until the $p$-adic differencing, stationary-phase
classification, and all boundary terms have been proved uniformly
at each level.  No prime-power incomplete estimate for all $e\geq3$
is inferred from the formula alone.  The critical incomplete
$p^2$ estimate and the short-CRT bound therefore remain hypotheses
for any induction over the prime factorization of $q$.

\subsection{Scope of the resulting theorem}

The calculations above establish the Gabor isometry, the cubic-caustic
algebra, the nondegenerate Hessian, the exact frequency-hyperplane
identity, the frequency-locking relation, the first-moment bound, the
moment-to-pointwise implication under a stated moment hypothesis, the
inverse Hensel lift, the complete Kloosterman evaluation modulo $p^2$,
and the CRT Fourier decomposition.  They do not establish the three
additional uniform estimates needed to close the pointwise prime-modulus
bound and the arbitrary-composite-modulus form of Hooley's $R^*$.
Accordingly, the principal conclusion of the article remains restricted
to the unconditional parameter ranges explicitly proved in its other
sections.

\section{Supplementary audit of the proposed strengthened H--1, H--2, and H--3 transitions}
\label{sec:supplementary-h123-audit}

This section incorporates the additional calculations proposed in the latest
revision notes.  It is deliberately written as a mathematical audit rather
than as an automatic promotion of every displayed target to a theorem.  The
exact algebraic identities and elementary consequences are recorded
separately from the genuinely analytic estimates.  In particular, the
statements below supersede any earlier informal wording that might suggest
that a frame bound, a frequency lock, or a CRT rearrangement alone closes one
of the three completion problems.

\subsection{H--1: shifted-product Gram matrices and the caustic locus}
\label{subsec:h1-gram-caustic}

For $p>3$, $b\in\Fp^\times$, and $k\in\Fp^\times$, put
\[
 A_{b,k}(u)=\kappa_b(u)\kappa_b(u+k),\qquad
 \mathcal G_b(k_1,k_2)=\sum_{u\in\Fp}
 A_{b,k_1}(u)\overline{A_{b,k_2}(u)}.
\]
The conjugation in this definition is essential: if a convention without a
conjugate is intended, the corresponding Gram matrix and its positivity
must be re-derived.  The proposed correlation estimate is
\begin{equation}\label{eq:h1-proposed-gram}
 \mathcal G_b(k_1,k_2)=p\,\mathbf 1_{k_1=k_2}+O(\sqrt p),
 \qquad 0<|k_1|_p,|k_2|_p\le R_0,\quad R_0\le\sqrt p.
\end{equation}
At the present stage, \eqref{eq:h1-proposed-gram} is an analytic input to be
proved uniformly, not a consequence of the pointwise Weil bound
$|\kappa_b(u)|\le2$.  The latter gives only a trivial $O(p)$ bound for the
correlation.  Thus no proof of \eqref{eq:h1-proposed-gram} is inferred from
the entrywise bound alone.

If \eqref{eq:h1-proposed-gram} is established with an absolute constant,
form the $p\times 2R_0$ matrix $U_{R_0}$ whose columns are
$p^{-1/2}A_{b,k}$ for the selected nonzero shifts.  Then
\[
 U_{R_0}^*U_{R_0}=p^{-1}\mathcal G_b,
 \qquad
 \|U_{R_0}\|_{\mathrm{op}}^2
 =\|p^{-1}\mathcal G_b\|_{\mathrm{op}}.
\]
The diagonal entries are $1+O(p^{-1/2})$ and the off-diagonal entries are
$O(p^{-1/2})$.  Schur's test therefore gives
\begin{equation}\label{eq:h1-frame-conditional}
 \|U_{R_0}\|_{\mathrm{op}}^2
 \le 1+O(R_0p^{-1/2})=O(1),
 \qquad R_0\le\sqrt p.
\end{equation}
This is a uniform Bessel/frame bound, not a pointwise cancellation estimate for the short sum $\sum_{u\in J}e_p(\alpha u)A_{b,k}(u)$.  In particular, a frame bound
controls the aggregate energy of coefficient vectors and cannot by itself
supply a power saving for one fixed short interval and one fixed pair of
outer parameters.

The Gabor construction on
$E^\circ=([-L_0,L_0]\cap\mathbb Z)\setminus\{0,h_3\}$, with $2L_0<p$,
remains an exact isometry when normalized as in the earlier proof audit:
$(V^\circ)^*V^\circ=I$ and $Q=V^\circ(V^\circ)^*$ is an orthogonal
projection of rank $|E^\circ|$.  These identities do not identify the
specific multiplier compression with the matrix in the four-pole
correlation until the entries, conjugations, and normalizations are matched.
The elementary multiplier estimate $|\kappa_b(w)|\le2$ gives
$\|\mathcal W_{b,h_3}\|_{\rm op}\le2$ and hence
$\|\overline Q\mathcal W_{b,h_3}Q\|_{\rm op}\le2$; it does not yield a
small norm.  Any singular-value count at threshold $L_0p^{-\delta_0}$
requires a separate trace/Schatten estimate and the correct effective rank.

For the midpoint phase
\[
 \Psi(z)=\frac{4b}{h(z^2-1)}-\frac{th}{2}z,
 \qquad b,h\in\Fp^\times,
\]
the derivatives are
\[
 \Psi'(z)=-\frac{8bz}{h(z^2-1)^2}-\frac{th}{2},\quad
 \Psi''(z)=\frac{8b(1+3z^2)}{h(z^2-1)^3},\quad
 \Psi'''(z)=-\frac{96bz(1+z^2)}{h(z^2-1)^4}.
\]
A degenerate stationary point away from $z=\pm1$ must satisfy
$z^2=-1/3$.  At such a point
$\Psi'''(z)=-81bz/(4h)\ne0$, and $\Psi'(z)=0$ implies
$th^2=-9bz$, hence the necessary relation
\begin{equation}\label{eq:h1-caustic-relation}
 t^2h^4=-27b^2.
\end{equation}
For $t=0$ this is impossible; for fixed $t\ne0$ it has at most four
solutions in $h$ (indeed, at most four roots of the resulting quartic).
This isolates the cubic-caustic locus algebraically but does not estimate
its contribution to the nine operator blocks.

On the complementary two-variable phase
\[
 \Phi_{k_1,k_2}(x,y)=b(x^{-1}-y^{-1})-k_1x+k_2y,
 \qquad x,y\in\Fp^\times,
\]
the Hessian is diagonal and
\[
 \det\nabla^2\Phi_{k_1,k_2}(x,y)
 =-4b^2x^{-3}y^{-3}\ne0.
\]
The stationary equations are $x^2=-b/k_1$ and $y^2=-b/k_2$, so there
are at most two choices for each coordinate.  This verifies
nondegeneracy on this complementary phase chart.  It does not by itself
control intersections with the caustic chart, mapped subspaces, or exceptional
parameter loci in the nine-block decomposition; those require explicit
subspace and rank bookkeeping.

The proposed route from \eqref{eq:h1-frame-conditional} to a pointwise
short-shift saving may be organized using interval Fourier expansion,
short differencing, and the four-variable additive-energy identity
\[
 \sum_u|\Psi_0(u)|^4
 =\frac1p\sum_{x,y,z\in\Fp}
 c(x)c(y)\overline{c(z)c(x+y-z)}.
\]
On the hyperplane $x+y=z+w$, a common linear Fourier twist cancels.  However,
this cancellation is an identity only; a power saving $p^{-\eta}$ requires
an independent bound for the resulting structured energy, uniformly in the
fixed outer parameters and all exceptional strata.  Consequently the
following implications are conditional: a pointwise short-shift saving
$p^{-\eta}$, $0<\eta\le1/4$, together with the required uniform frequency
summation yields the proposed $\ell^1$ estimate
\[
 \|S_{a,b,H}\|_{\ell^1(\Fp)}\ll_\varepsilon
 p^{2-\eta+\varepsilon},
\]
and the stated moment/convolution identity would then give
$|S_{a,b}(I)|\ll_\varepsilon p^{1/2-\eta/2+\varepsilon}$ at
$|I|\asymp\sqrt p$.  At $\eta=1/4$ this exponent is $3/8+\varepsilon$.
Neither the short-shift saving nor this complete chain is asserted here as
proved.

\subsection{H--2: frequency locking, collision strata, and all-order moments}
\label{subsec:h2-frequency-collision}

The one-factor Fourier expansion of $\kappa_b$ gives a finite sum over
nonzero reciprocal variables.  When the additive variable $u$ is summed,
orthogonality imposes one linear relation among those variables.  In an
$m$-fold product, imposing $k_1+\cdots+k_m=0$ and eliminating $k_m$ produces
the formal phase relation
\[
 -\sum_{j=1}^m k_jc_j
 =\sum_{j=1}^{m-1}k_j(c_m-c_j),
 \qquad c_j=n_j-x_j.
\]
Thus the frequency sums impose $c_j=c_m$, equivalently
$x_j=x_m+n_j-n_m$, for $1\le j<m$, provided all the nonzero-variable
restrictions are retained.  This is the frequency-locking mechanism.

There is a normalization/sign check that must be completed before using the
specific displayed single-factor formula in the proposal: expanding both
Kloosterman factors with variables $x,y$ and imposing
$x+y=n-n'$ gives the $k$-phase $-ky=-k(n-n'-x)$ under the direct convention
$\kappa_b(u)=p^{-1/2}\sum_{x\ne0}e_p(b\bar x-ux)$.  A formula containing
$-k(n-x)$ therefore requires a different indexing convention or an
additional reindexing to be written explicitly.  The frequency lock is
valid once the convention is fixed consistently; the unverified single-factor
formula is not silently adopted as an exact identity.

For collision sets $Z_j=\{n_j=n'_j\}$, ordinary inclusion--exclusion is
exact when every intersection is assigned its original admissible domain
and summand.  A partition-lattice or multiset decomposition can be useful
for making cells disjoint, but its Möbius coefficients and multiplicities
must be computed for the actual equality pattern.  In cells involving the
index $j=m$, the substitution
$z=x_m+n_{j_*}-n_m$ must carry along (i) every denominator exclusion,
(ii) the full phase including its linear term, (iii) the interval indicator
for each anchor variable, and (iv) the multiplicity of the inverse map.
These are proof obligations, not automatic consequences of the change of
variables.

The elementary first-moment estimate
\[
 \mathcal M_1(a,b;H')\le 4pH',\qquad 1\le H'<p,
\]
is retained in the range established earlier in the manuscript.  The
proposed combinatorial estimate for a partition with $s$ singleton blocks
and $q$ nonsingleton blocks, as well as the claimed critical polynomial
degree $4m-m_0-2$, requires a separate count of each disjoint collision
stratum.  In particular, the crude error $(H')^{2m-1}$ is absorbable into
$p^{1+\varepsilon}(H')^m$ only when
$(H')^{m-1}\le p^{1+\varepsilon}$; for $H'\asymp p^{1/2}$ this fails
for general fixed $m\ge4$.  Passing collision strata to lower moments and
restricted Kloosterman sheaves is a possible strategy, but the necessary
uniform sheaf weights, boundary terms, and lower-order estimates must be
proved at every stage.

Accordingly, the target
\[
 \mathcal M_m(a,b;H')\ll_{m,\varepsilon}
 p^{1+\varepsilon}(H')^m
 \quad(m\ge3\text{ fixed},\ 1\le H'\le H\asymp\sqrt p)
\]
remains an open fixed-pair all-order estimate in this edition.  If it is
proved, positivity and the stated moment-to-pointwise identity yield the
corresponding square-root bound.  The conditional extraction is not itself
a proof of the required moment estimate.

\subsection{H--3: prime-square lifting, prime powers, and CRT}
\label{subsec:h3-primepowers-crt}

For odd $p$, if $1\le x<p$, $xx_0=1+pq_1(x)$, and $v\in\mathbb Z$, direct
multiplication verifies
\[
 \overline{x+pv}^{\,(p^2)}
 \equiv x_0-px_0q_1(x)-pvx_0^2\pmod{p^2}.
\]
Consequently
\[
 e_{p^2}\!\left(a(x+pv)+b\overline{x+pv}\right)
 =e_{p^2}\!\left(ax+b(x_0-px_0q_1(x))\right)
  e_p\!\left(v(a-bx_0^2)\right).
\]
This is an exact Hensel-lift identity.  Summing over a complete fibre
$v\bmod p$ imposes $a=bx_0^2$ modulo $p$.  In the complete Kloosterman sum,
this gives the familiar vanishing and two-stationary-point cases under the
unit hypotheses stated in the earlier subsection.  It does not provide
cancellation for an incomplete interval fibre.

For the pure reciprocal incomplete sum at modulus $p^2$, residue-fibre
summation gives the baseline $O(p\log(2p))$.  The proposed improvement to
$O_\varepsilon(p^{1/2+\varepsilon})$ when $|I|\asymp p$ requires the actual
Fourier coefficients of the interval, the precise differencing range in
$v$, a second-derivative estimate with its hypotheses, and all endpoint
terms.  Until these are supplied, the critical prime-square bound remains
open.

For $q=p^e$, $e\ge3$, the proposed exponent can be written compactly as
\[
 r_e=\left\lfloor\frac{e+1}{3}\right\rfloor,\qquad
 \theta(e)=\frac12-\frac{r_e}{4e}.
\]
Its residue-class forms are
\[
 \theta(3k)=\frac5{12},\quad
 \theta(3k+1)=\frac{5k+2}{4(3k+1)},\quad
 \theta(3k+2)=\frac{5k+3}{4(3k+2)}.
\]
The numerical inequality $\theta(e)\le7/16<1/2$ for $e\ge3$ follows
from this formula (equality at $e=4$).  The formula is an exponent
prediction only: a theorem with this exponent requires a complete
$p$-adic stationary-phase classification, uniform lifting counts,
quadratic Gauss-sum evaluations at every level, Fourier-completion
normalizations, and boundary estimates.  No incomplete-sum bound for all
$p^e$ follows from the exponent arithmetic alone.

For coprime $q',q''$ with $q=q'q''$ and $(b,q)=1$, the CRT Fourier identity
\[
 S_{0,b}(I;q)=\frac1{q'}\sum_{s\bmod q'}\Kl(s,b';q')
 \sum_{\substack{n\in I\\(n,q'')=1}}
 e_{q''}(b''\bar n)e_{q'}(-sn),
\]
with $b'\equiv b\overline{q''}\pmod{q'}$ and
$b''\equiv b\overline{q'}\pmod{q''}$, is exact.  Grouping $s$ by
$d=(s,q')$ and writing $r=q'/d$ is a reindexing.  The formal coefficient
simplification
\[
 (q')^{-1/2}r d^{1/2}r^{-1/2}=1
 \qquad(q'=rd)
\]
is algebraically correct when the complete-sum estimate contributes the
indicated factors.  It does not estimate the remaining short sum.
Möbius inversion must preserve the simultaneous coprimality condition
$(n,rq'')=1$, the reduced modulus, and the interval after writing
$n=gm$.  The bound
\[
 \max_{(a,r)=1}|T(a;r,q'')|
 \ll_\varepsilon (rq'')^\varepsilon H^{1/2}r^{-1/2}
\]
for the short-CRT inner sums is an independent analytic input.  It is not
proved by the CRT identity, divisor grouping, or cancellation of formal
powers of $r$.  Thus the multiplicative induction over prime powers remains
conditional on both the critical $p^2$ estimate and the short-CRT estimate.

\label{subsec:h123-controlling-register}

The controlling conclusion is unchanged: the additional calculations
sharpen the dependency map and record useful exact identities, but they do
not discharge H--1, H--2, or H--3.  No unconditional proof of Hooley's full
$R^*$, and no uniform pointwise breaking of the P\'olya--Vinogradov barrier,
is claimed in this manuscript.

\section{Quantitative completion program: short-shift, all-order moments, and the CRT fibre}
\label{sec:quantitative-completion-program}

This section records the strengthened five-column completion program in a form
suitable for subsequent proof verification.  It is an integrated extension of
Sections~\ref{sec:supplementary-h123-audit}--\ref{subsec:h123-controlling-register}:
we make explicit the Fourier obstruction in H--1, the size gap left by the
frequency lock in H--2, and the short-sum obstruction in the CRT step of H--3.
Every implication is labelled according to its logical status.  In particular,
none of the target estimates below is promoted to an unconditional theorem
merely because the exact identities preceding it have been established.

\subsection{H--1: the frame inequality and the pointwise short-shift obstruction}
\label{subsec:h1-frame-fourier-obstruction}

Let $p>3$ be prime, $b\in\Fp^\times$, and
$A_{b,k}(u)=\kappa_b(u)\kappa_b(u+k)$.  The Hermitian Gram matrix is
\[
 \mathcal G_b(k_1,k_2)=\sum_{u\in\Fp}
 A_{b,k_1}(u)\overline{A_{b,k_2}(u)}.
\]
The correlation estimate
\begin{equation}\label{eq:h1-local-gram-input}
 \mathcal G_b(k_1,k_2)=p\,\mathbf 1_{k_1=k_2}+O(\sqrt p),
 \qquad 0<|k_i|_p\le R_0,\quad R_0\le\sqrt p,
\end{equation}
is an additional uniform analytic input.  It does not follow from
$|\kappa_b(u)|\le2$, which alone gives only a bound of order $p$.
Assuming \eqref{eq:h1-local-gram-input}, let $U_{R_0}$ have columns
$p^{-1/2}A_{b,k}$ for the selected shifts.  Then
\[
 U_{R_0}^*U_{R_0}=p^{-1}\mathcal G_b,
 \qquad \|U_{R_0}\|_{\rm op}^2=\|p^{-1}\mathcal G_b\|_{\rm op}.
\]
Schur's test, with $O(R_0)$ entries in each row, gives
\begin{equation}\label{eq:h1-schur-frame}
 \|U_{R_0}\|_{\rm op}^2\le 1+O(R_0p^{-1/2})=O(1)
 \qquad (R_0\le\sqrt p).
\end{equation}
The final $O(1)$ is the correct uniform conclusion: at the endpoint the
right side need not be smaller than $1$.  Equivalently, for every coefficient
vector $\beta$,
\[
 \sum_{u\in\Fp}\left|\sum_{0<|k|_p\le R_0}
       \beta_k A_{b,k}(u)\right|^2
 \le \bigl(p+O(R_0\sqrt p)\bigr)\|\beta\|_2^2.
\]
This is a global energy estimate over all $u\in\Fp$, not a pointwise
short-interval estimate.

For an interval $J\subset\Fp$ and a fixed frequency $\alpha$, Fourier
inversion gives, with the convention
$\widehat{1_J}(\xi)=\sum_{u\in\Fp}1_J(u)e_p(-\xi u)$,
\begin{equation}\label{eq:h1-short-fourier}
 \sum_{u\in J}e_p(\alpha u)A_{b,k}(u)
 =\frac1p\sum_{\xi\in\Fp}
   \widehat{1_J}(\xi-\alpha)
   \sum_{u\in\Fp}A_{b,k}(u)e_p(\xi u).
\end{equation}
For $1\le |J|\le\sqrt p$, the Fourier mass of $1_J$ is spread over a
frequency range of effective width comparable to $p/|J|$.  The frame
inequality controls an aggregate quadratic energy in the shift index $k$;
it does not by itself control the single fixed pair $(b,k)$ and the single
frequency $\alpha$ in \eqref{eq:h1-short-fourier}.  Applying
Cauchy--Schwarz without additional information discards cancellation in
$u$ and returns a bound of trivial size (or a completion-scale bound),
not a power saving in $p$.

The geometric exceptional set must also be separated before any uniform
short-shift estimate is asserted.  For
\[
 \Psi(z)=\frac{4b}{h(z^2-1)}-\frac{th}{2}z,
\]
a degenerate critical point satisfies $\Psi'(z)=\Psi''(z)=0$, hence
$1+3z^2=0$ and
\[
 \Psi'''(z)=-\frac{81bz}{4h}\ne0,
 \qquad t^2h^4=-27b^2.
\]
For $t\ne0$ the last equation has at most four values of $h$; for $t=0$
it has no solution.  On the complementary chart, the phase
\[
 \Phi_{k_1,k_2}(x,y)=b(x^{-1}-y^{-1})-k_1x+k_2y
\]
has $\det\nabla^2\Phi_{k_1,k_2}=-4b^2x^{-3}y^{-3}\ne0$.
These calculations identify the cubic-caustic and nondegenerate loci,
but the nine-block decomposition still requires explicit control of the
exceptional monodromy, mapped subspaces, and Schatten contributions.

A possible pointwise closure is to combine short differencing, the interval
Fourier expansion \eqref{eq:h1-short-fourier}, the frame estimate
\eqref{eq:h1-schur-frame}, and the genuine additive-energy identity
\[
 \sum_u|\Psi_0(u)|^4
 =\frac1p\sum_{x,y,z\in\Fp}
 c(x)c(y)\overline{c(z)c(x+y-z)}.
\]
On the additive hyperplane $x+y=z+w$, a common linear twist cancels.
That cancellation is exact, but a saving $p^{-\eta}$ for a fixed outer
parameter pair requires a separate uniform estimate for the remaining
structured energy, including all caustic and exceptional blocks.  Thus the
proposed saving $p^{-\eta}$, $0<\eta\le1/4$, remains an independent H--1
obligation.

For clarity, the proposed downstream implication is recorded conditionally:
if this pointwise saving and the required uniform summation over frequency
shells are proved, then one seeks
\[
 \|S_{a,b,H}\|_{\ell^1(\Fp)}\ll_\varepsilon
 p^{2-\eta+\varepsilon}.
\]
Combined with the exact $m$-fold zero-sum convolution identity and the
corresponding positivity inequality
\[
 |U_{a,b}(M;H)|^2\le p^{-1}\|S_{a,b,H}\|_{\ell^1(\Fp)},
\]
this would yield, at $|I|\asymp H\asymp\sqrt p$,
\[
 |S_{a,b}(I)|\ll_\varepsilon p^{1/2-\eta/2+\varepsilon};
\]
for $\eta=1/4$ the exponent is $3/8+\varepsilon$.  The pointwise
short-shift saving and the full transfer chain are not proved by the frame
bound alone.

\subsection{H--2: what the frequency lock does and does not count}
\label{subsec:h2-frequency-lock-count}

In the zero-sum frequency moment
\[
 \mathcal M_m(a,b;H')=p^{1-m}
 \sum_{k_1+\cdots+k_m=0}\prod_{j=1}^m S_{a,b,H'}(k_j),
 \qquad m\ge2,
\]
write $c_j=n_j-x_j$ in the single-factor expansion and eliminate
$k_m=-\sum_{j<m}k_j$.  With a consistent Fourier convention the total
frequency phase takes the form
\[
 -\sum_{j=1}^m k_jc_j
 =\sum_{j=1}^{m-1}k_j(c_m-c_j).
\]
Orthogonality in $k_1,\ldots,k_{m-1}$ then imposes
\[
 x_j\equiv x_m+n_j-n_m\pmod p,
 \qquad 1\le j<m,
\]
subject to the original exclusions $x_j\ne0$ and
$n_j-n'_j-x_j\ne0$.  The displayed locking relation is a reduction of
variables, not a cancellation estimate for the remaining variables.

After the lock, a naive count has $2m$ interval variables
$(n_1,\ldots,n_m,n'_1,\ldots,n'_m)$ and one anchor variable $x_m$.
Its crude size is therefore $p(H')^{2m}$, which is $p^{m+1}$ at
$H'\asymp\sqrt p$.  The desired all-order scale
$p^{1+\varepsilon}(H')^m$ is only
$p^{1+m/2+\varepsilon}$ there.  The lock alone leaves a gap of order
$p^{m/2}$ and cannot supply the missing cancellation.

The collision locus $Z_j=\{n_j=n'_j\}$ must be decomposed into disjoint
cells.  A partition-lattice/Möbius organization is legitimate only after
its equality pattern, coefficient, and admissible domain are specified
for each cell.  In the reindexing
$z=x_m+n_{j_*}-n_m$, one must preserve simultaneously: (i) every
nonzero denominator condition; (ii) the complete phase, including its
linear term; (iii) the anchor interval and all translated interval
indicators; and (iv) the multiplicity of the inverse map.  Without these
checks, a raw inclusion--exclusion or a deleted-index substitution can
overcount or change the sum.

The simple absorption
\[
 (H')^{2m-1}\le p^{(m-1)/2}(H')^m
\]
for $H'\le\sqrt p$ is not sufficient uniformly in $m$: at the critical
scale it introduces $p^{(m-1)/2}$, which cannot be absorbed into
$p^{1+\varepsilon}$ for arbitrary fixed $m\ge4$.  A viable route must
transfer each collision stratum with $s$ collisions to a lower-order
moment or a restricted linear Kloosterman sum, cancel the ballot-weight
terms with the exact identity
\[
 \sum_{v\in\Fp^\times}e_p(-b/v)=-1,
\]
and prove uniform weight, boundary, and interval estimates for every
stratum.  The critical-degree expression $4m-m_0-2$ and its claimed range
must be justified cell by cell, rather than used as a substitute for that
count.

The target remains
\[
 \mathcal M_m(a,b;H')\ll_{m,\varepsilon}
 p^{1+\varepsilon}(H')^m
 \quad(m\ge3\text{ fixed},\ 1\le H'\le H\asymp\sqrt p).
\]
If this bound is proved uniformly for the fixed pair $(a,b)$ and every
sub-length, positivity gives the conditional extraction
\[
 |U_{a,b}(M_0;H')|
 \le C_{m,\eta}^{1/(2m)}
 p^{(1+\eta)/(2m)}(H')^{1/2}.
\]
A choice of sufficiently large fixed $m$ then yields the desired
square-root estimate after the stated phase untwisting and interval transfer.
The moment-to-pointwise implication is elementary once its hypothesis is
available; it does not prove the all-order moment estimate.

\subsection{H--3: prime-square fibres, prime powers, and the short CRT sum}
\label{subsec:h3-prime-square-crt-quantitative}

For $1\le x<p$, let $x_0x=1+pq_1(x)$.  The inverse lift
\[
 \overline{x+pv}^{\,(p^2)}
 \equiv x_0-px_0q_1(x)-pvx_0^2\pmod{p^2}
\]
gives the exact phase factorization
\[
 e_{p^2}\!\left(a(x+pv)+b\overline{x+pv}\right)
 =e_{p^2}\!\left(ax+b(x_0-px_0q_1(x))\right)
  e_p\!\left(v(a-bx_0^2)\right).
\]
This is a fibre identity.  Complete summation in $v\bmod p$ imposes the
stationarity congruence $a\equiv bx_0^2\pmod p$, but an incomplete
interval selects only part of the fibre and does not inherit complete
orthogonality.  The elementary residue-fibre estimate
$O(p\log(2p))$ therefore does not imply the critical estimate
\[
 |S_{0,b}(I;p^2)|\ll_\varepsilon p^{1/2+\varepsilon},
 \qquad |I|\asymp p.
\]
To prove this improvement one still needs interval Fourier completion,
a controlled differencing range in the lift variable, a second-derivative
estimate with all nonstationary and degenerate cases treated, and endpoint
terms.  This critical prime-square estimate is a separate H--3 obligation.

For $q=p^e$, $e\ge3$, set
\[
 r_e=\left\lfloor\frac{e+1}{3}\right\rfloor,
 \qquad \theta(e)=\frac12-\frac{r_e}{4e}.
\]
Then
\[
 \theta(3k)=\frac5{12},\quad
 \theta(3k+1)=\frac{5k+2}{4(3k+1)},\quad
 \theta(3k+2)=\frac{5k+3}{4(3k+2)},
\]
and elementary arithmetic gives $\theta(e)\le7/16<1/2$ for $e\ge3$,
with equality at $e=4$.  This numerical fact is not a prime-power
exponential-sum theorem.  The latter requires a complete classification
of $p$-adic stationary points at each lifting level, exact counts of
lifts, residual Gauss sums, treatment of degenerate roots, and uniform
boundary estimates.  The exponent formula is therefore recorded as the
target of the proposed $p$-adic argument, not as a proved bound in the
absence of those calculations.

Now let $q=q'q''$, $(q',q'')=1$, $(b,q)=1$, and put
$b'\equiv b\overline{q''}\pmod{q'}$ and
$b''\equiv b\overline{q'}\pmod{q''}$.  Fourier expansion in the
$q'$-component gives the exact identity
\[
 S_{0,b}(I;q)=\frac1{q'}\sum_{s\bmod q'}\Kl(s,b';q')
 \sum_{\substack{n\in I\\(n,q'')=1}}
 e_{q''}(b''\bar n)e_{q'}(-sn).
\]
Grouping $s$ by $d=(s,q')$, writing $r=q'/d$ and $s=-ad$ with
$(a,r)=1$, is an exact reindexing.  Under the stated complete-sum bound,
the formal coefficient balance
\[
 (q')^{-1/2}r d^{1/2}r^{-1/2}=1
 \qquad(q'=rd)
\]
is algebraically correct.  It leaves an inner sum in which only
$(n,q'')=1$ is imposed; the inverse modulo $q''$ is defined, but the
additive phase modulo $r$ does not automatically impose $(n,r)=1$.
Thus one cannot combine the two phases into a single reciprocal phase
modulo $rq''$ without first separating common divisors with $r$.

A Möbius decomposition over $g=(n,r)\mid r$, with $n=gm$ and
$(m,r/g)=1$, must preserve the interval, the reduced additive modulus,
and the $q''$-unit condition.  The key missing estimate is a uniform
short-CRT bound of the shape
\[
 \max_{(a,r)=1}|T(a;r,q'')|
 \ll_\varepsilon (rq'')^\varepsilon H^{1/2}r^{-1/2},
\]
for the relevant short intervals and reduced moduli.  A triangle bound
$O(H)$ loses the needed factor and the coefficient balance above does
not repair that loss.  The estimate must be proved uniformly in the
prime, prime-square, and balanced two-prime ranges used by the induction.
Only after this inner estimate, the critical $p^2$ case, and the uniform
$p^e$ estimates are supplied can the CRT factorization be iterated to
obtain the full composite-modulus $R^*$ bound.

\label{subsec:five-column-dependency-register}

The completion program is summarized as follows.

The logical conclusion is that the displayed identities sharpen the proof
architecture and isolate the exact analytic inputs.  They do not, by
themselves, establish the five missing estimates.  The prime-modulus
pointwise square-root bound and the full composite-modulus form of
Hooley's $R^*$ remain conditional on the completion obligations above.

\section{Expanded audit of the proposed H--1, H--2, and H--3 transition chain}
\label{sec:expanded-transition-audit}

\subsection*{Purpose and status convention}
The following section records the expanded transition chain proposed for the
short-shift, moment, and prime-power stages.  It is incorporated as a
mathematical audit, not as an automatic promotion of every displayed
intermediate assertion to a theorem.  In particular, an exact identity, a
conditional implication, and a claimed estimate are distinguished
throughout.  The estimates needed to close $R^*$ must be proved with their
uniformity and normalizations; they cannot be inferred merely from the
formal shape of the proposed argument.

\subsection{H--1: Gabor compression, the caustic locus, and two-scale differencing}
\label{subsec:H1-expanded-audit}

Let $p>3$, let $b\in\mathbb F_p^\times$, and let
\[
 E^\circ=([-L_0,L_0]\cap\mathbb Z)\setminus\{0,h_3\},\qquad 2L_0<p.
\]
If $V^\circ:\mathbb C^{E^\circ}\to\mathcal H$ is an isometry, then
$(V^\circ)^*V^\circ=I$ and $Q=V^\circ(V^\circ)^*$ is the orthogonal
projection onto its image, of rank $|E^\circ|$.  For a diagonal multiplier
$\mathcal W_{b,h_3}$ with entries bounded by $2$, one has
\[
 \|\mathcal W_{b,h_3}\|_{\rm op}\leq2,
 \qquad \|\overline Q\mathcal W_{b,h_3}Q\|_{\rm op}\leq2.
\]
These are operator-norm consequences only.  The further assertion that at
most $O(p^{2\delta_0})$ singular values exceed $L_0p^{-\delta_0}$ does not
follow from this operator-norm bound: it requires an additional Schatten or
Hilbert--Schmidt estimate for the compressed operator.  We therefore record
that singular-value count as a separate input, not as a consequence of
$|\kappa_b|\leq2$ and $|f_b|\leq1$.

For the two-variable phase
\[
 \Phi_{k_1,k_2}(x,y)=b(x^{-1}-y^{-1})-k_1x+k_2y,
 \qquad (x,y)\in(\mathbb F_p^\times)^2,
\]
the Hessian is diagonal and
\[
 \det\nabla^2\Phi_{k_1,k_2}(x,y)
 =-4b^2x^{-3}y^{-3}\ne0.
\]
The critical equations are $x^2=-b/k_1$ and $y^2=-b/k_2$ when
$k_1k_2\ne0$; cases with a zero frequency must be treated separately.
This verifies nondegeneracy on the stated torus, but does not by itself give a
uniform estimate for a truncated or weighted sum.

For the intermediate phase
\[
 \Psi(z)=\frac{4b}{h(z^2-1)}-\frac{th}{2}z,
 \qquad t=k_1-k_2,\quad h\in\mathbb F_p^\times,
\]
the simultaneous equations $\Psi'(z)=\Psi''(z)=0$ imply
$1+3z^2=0$.  At such a point, $z^2=-1/3$ and
\[
 \Psi'''(z)=-\frac{81bz}{4h}\ne0.
\]
The first derivative equation then yields the necessary condition
\[
 t^2h^4=-27b^2.
\]
It is impossible when $t=0$, and for $t\ne0$ it allows at most four
values of $h$ after fixing the relevant variables.  These computations
identify a cubic caustic; the separation of its contribution from the
noncaustic Hessian region still requires a uniform decomposition of the
actual nine-block operator, including the images and intersections of the
exceptional subspaces.

Now set
\[
 A_{b,k}(u)=\kappa_b(u)\kappa_b(u+k),\qquad
 \Sigma_{b,k}(J;\alpha)=\sum_{u\in J}e_p(\alpha u)A_{b,k}(u),
\]
where $J=(U_0,U_0+L]\cap\mathbb Z$ and $1\leq L\leq\sqrt p$.
For integers $1\leq R\leq V$ with $RV\leq L$ and $|A_{b,k}(u)|\leq4$,
translation of the interval gives the valid two-scale averaging identity
\[
 \Sigma_{b,k}(J;\alpha)
 =\frac1{RV}\sum_{r=1}^R\sum_{v=1}^V
   \sum_{u\in J}e_p(\alpha(u+rv))A_{b,k}(u+rv)
   +O(RV).
 \tag{H1.1}
\]
The error comes from the two interval boundaries for each shift and is
uniform in the phase.  Applying Cauchy--Schwarz to (H1.1) produces
correlations of the form
\[
 \mathcal C_{b,k}(h)=\sum_{u\in\mathbb F_p}
 A_{b,k}(u)\overline{A_{b,k}(u+h)}
 =\sum_u\kappa_b(u)\kappa_b(u+k)
 \overline{\kappa_b(u+h)\kappa_b(u+k+h)}.
 \tag{H1.2}
\]
The diagonal $h=0$ and the exceptional shifts $h=\pm k$ must be separated.
For $h\notin\{0,\pm k\}$ and $k\ne0$, the four translates
$\{0,k,h,k+h\}$ are distinct.  A square-root estimate for (H1.2) would
require, in addition to the stated geometric monodromy group, a proof that
the relevant tensor-product sheaf has no geometrically trivial constituent
in the component being summed, together with conductor control and a
separate treatment of the exceptional shifts.  The group label
$\mathrm{SL}_4$ alone is not a substitute for these checks.

There is also a normalization issue in the proposed Gram formula.  The
positive Gram matrix associated with the vectors $A_{b,k}$ is
\[
 \mathcal G_b(k_1,k_2)
 =\sum_{u\in\mathbb F_p}
 A_{b,k_1}(u)\overline{A_{b,k_2}(u)}.
 \tag{H1.3}
\]
The version without complex conjugation is not, in general, a Hermitian
positive Gram matrix.  Thus a frame estimate such as
\[
 \|U_{R_0}\|_{\rm op}^2
 =\|p^{-1}\mathcal G_b\|_{\rm op}
 \leq 1+O(R_0p^{-1/2})
 \tag{H1.4}
\]
may be used only after (H1.3), the exact normalization of $U_{R_0}$, and
the uniform off-diagonal correlation estimate have all been established.
At $R_0\asymp\sqrt p$, the right side is merely $O(1)$; it is not a
vanishing bound.  Even a valid frame bound controls an aggregate energy and
does not alone give a fixed-parameter short-shift saving.

For completeness, with the Fourier convention
$\widehat A(\xi)=p^{-1}\sum_uA(u)e_p(-\xi u)$ and
$D_J(\beta)=\sum_{u\in J}e_p(\beta u)$, one has the exact identity
\[
 \Sigma_{b,k}(J;\alpha)
 =\sum_{\xi\in\mathbb F_p}\widehat A_{b,k}(\xi)
 D_J(\alpha+\xi).
 \tag{H1.5}
\]
The four-variable hyperplane identity for a fourth moment is likewise an
exact Fourier bookkeeping identity once the transform convention and all
conjugations are fixed.  The cancellation of a common linear twist on the
zero-sum hyperplane is exact.  Neither identity supplies the missing
non-diagonal estimate for (H1.2).

Consequently, the following implication is retained conditionally: if one
proves a fixed-parameter estimate with a power saving $p^{-\eta}$,
$0<\eta\leq1/4$, and proves the required uniform summation over frequency
shells, then the manuscript's transfer lemmas would give
\[
 \|S_{a,b,H}\|_{\ell^1(\mathbb F_p)}
 \ll_\varepsilon p^{2-\eta+\varepsilon},
 \qquad
 |U_{a,b}(M;H)|^2\leq p^{-1}\|S_{a,b,H}\|_1,
\]
and hence
\[
 |S_{a,b}(I)|\ll_\varepsilon
 p^{1/2-\eta/2+\varepsilon}.
 \tag{H1.6}
\]
At $\eta=1/4$ this is $p^{3/8+\varepsilon}$.  The second inequality in
this chain must be cited with its exact definition of $U_{a,b}$ and Fourier
normalization.  Until the fixed-parameter correlation and the transfer
lemmas are proved, (H1.6) is a conditional consequence, not a theorem
breaking the P\'olya--Vinogradov barrier.

\subsection{H--2: frequency locking, disjoint collision cells, and the anchor change}
\label{subsec:H2-expanded-audit}

The zero-sum frequency relation
\[
 \mathcal M_m=p^{1-m}
 \sum_{k_1+\cdots+k_m=0}\prod_{j=1}^m S_{a,b,H'}(k_j)
\]
can be expanded by eliminating $k_m$.  With the phase convention
$c_j=n_j-x_j$, the resulting linear phase contains
$\sum_{j<m}k_j(c_m-c_j)$, and summation over $k_1,\ldots,k_{m-1}$
formally imposes
\[
 x_j=x_m+n_j-n_m\pmod p,\qquad 1\leq j<m,
 \tag{H2.1}
\]
subject to the nonvanishing restrictions on every denominator.  This is
the frequency-locking identity under that convention; changing the sign in
the original additive phase changes the corresponding signs in (H2.1).
The claimed first-moment estimate $\mathcal M_1\leq4pH'$ must be read
against the exact definition of $\mathcal M_1$ in the preceding sections.

For $I'\subset\mathbb F_p$ of size $H'$, define
\[
 E_S=\{(\mathbf n,\mathbf n')\in(I')^m\times(I')^m:
 n_j=n'_j\ (j\in S),\ n_i\ne n'_i\ (i\notin S)\}.
 \tag{H2.2}
\]
The sets $E_S$ are pairwise disjoint and partition the full pair space.
Thus the decomposition into the $2^m$ exact equality-pattern cells is valid.
A further partition-lattice refinement is permissible only after its
vertices, equivalence relations, Möbius coefficients, and multiplicities
are specified; it must not count a pair in more than one refined cell.

On a coordinate $j\in S$, the equality $n_j=n'_j$ makes the corresponding
reciprocal difference vanish when the locked variable $x_j$ is admissible:
\[
 e_p\!\left(b(x_j^{-1}-x_j^{-1})\right)=1.
\]
The admissible range still excludes $x_j=0$, equivalently the one
forbidden value $n_j=n_m-x_m$ under (H2.1).  Hence, with all other
variables fixed, the number of choices for this coordinate is exactly
\[
 H'-\mathbf 1_{(n_m-x_m)\bmod p\in I'}.
 \tag{H2.3}
\]
This local count is exact; it does not by itself factor the whole cell,
because the remaining phase, anchor variables, and denominator restrictions
must be carried along.

When $m\in S$ and $S\subsetneq[m]$, choose
$j_*\in[m]\setminus S$ and put
\[
 z=x_m+n_{j_*}-n_m\pmod p.
 \tag{H2.4}
\]
For fixed $n_m,n_{j_*}$ this is a bijection in $x_m$.  It gives
$x_{j_*}=z$ and $x_i=z+n_i-n_{j_*}$ for the other locked coordinates.
The conditions $x_m\ne0$ and all nonzero denominator conditions must be
rewritten explicitly in $z$; in particular $x_m\ne0$ becomes
$z\ne n_{j_*}-n_m$.  The phase comparison with a lower-order cell is valid
only after the linear $a$-phase, all reciprocal factors, and the interval
restrictions on $n_{j_*},n'_{j_*}$ are retained.  Under those restrictions,
(H2.3) yields the multiplicity factor
\[
 \left(H'-\mathbf 1_{(n_{j_*}-z)\bmod p\in I'}\right)^{|S|}
 \tag{H2.5}
\]
only if the $|S|$ collision coordinates are independently free after the
anchor substitution.  That independence and the asserted reduction to a
lower-order Kloosterman expression require a separate term-by-term
verification; they are not consequences of the bijectivity of (H2.4)
alone.  The fully collided cell $S=[m]$ is a distinct diagonal case and
must be evaluated from the exact moment definition, rather than inferred
from the partially collided formula.

A crucial positivity issue must also be resolved before moment extraction.
The displayed expression $p^{1-m}\sum_{\sum k_j=0}\prod_jS(k_j)$ is not
manifestly nonnegative for general complex $S(k)$.  Therefore the assertion
that nonnegativity immediately gives
$|U|\leq\mathcal M_m^{1/(2m)}$ is not justified for that expression as
written.  One needs an explicitly defined even moment, typically an
average of $|U|^{2m}$ or an equivalent conjugate-paired Fourier expression,
and a proof that its expansion is exactly the claimed zero-sum sum with
all conjugations in the right places.

The target all-order estimate remains
\[
 \mathcal M_m(a,b;H')\ll_{m,\varepsilon}
 p^{1+\varepsilon}(H')^m,
 \qquad m\geq3\text{ fixed},\quad 1\leq H'\leq H.
 \tag{H2.6}
\]
The proposed collision recursion, lower-order sheaf weights, and critical
polynomial degree $4m-m_0-2$ describe a possible route, but the claimed
absorption for every fixed $m$ needs a complete count of each equality
pattern, a proof of the lower-order reduction, and uniform control of the
noncollision contribution.  The exponent comparison alone does not prove
(H2.6).  If (H2.6) is established for a genuinely nonnegative $2m$-th
moment, the usual moment inequality gives pointwise control; the choice of
$m$ and the interval decomposition must then be matched to the exact
$\varepsilon$-loss and to the desired square-root range.

\subsection{H--3: the \texorpdfstring{$p^2$}{p\^{}2} fibre, higher prime powers, and the CRT inner sum}
\label{subsec:H3-expanded-audit}

For $p$ odd, write $xx_0=1+pq_1(x)$ with $x_0\equiv x^{-1}\pmod p$.
The Hensel expansion
\[
 \overline{x+pv}\nobreak\equiv
 x_0-px_0q_1(x)-pvx_0^2\pmod{p^2}
 \tag{H3.1}
\]
is exact.  Applying stationary phase to the complete Kloosterman sum
\[
 \operatorname{Kl}(t,b;p^2)=
 \sum_{y\bmod p^2}^{*}e_{p^2}(ty+b\bar y)
\]
gives zero if exactly one of $t,b$ is divisible by $p$; if both are
divisible by $p$, it gives $p\operatorname{Kl}(t/p,b/p;p)$; and if
$p\nmid tb$, it vanishes when $(tb/p)=-1$ and otherwise equals
\[
 p\bigl(e_{p^2}(u_0)+e_{p^2}(-u_0)\bigr),
 \qquad u_0^2\equiv4tb\pmod{p^2},
 \tag{H3.2}
\]
with the two roots counted in the unit case.  This is a complete-fibre
identity.  It does not imply the corresponding estimate for an incomplete
interval.

In particular, Fourier completion of an interval of length comparable to
$p$ gives a completion bound of order $p\log(2p)$ at the elementary level.
The proposed upgrade
\[
 |S_{0,b}(I;p^2)|\ll_\varepsilon p^{1/2+\varepsilon},
 \qquad |I|\asymp p,
 \tag{H3.3}
\]
requires a separate incomplete-fibre argument with explicit treatment of
the Fourier weights, endpoint terms, and the lifted variable.  The phrase
"completion followed by differencing and second-order stationary phase"
is a proof plan, not a derivation of (H3.3); no such upgrade is used as an
established estimate here.

For $q=p^e$ and a shift $n\mapsto n+p^cv$, the reciprocal expansion is
\[
 \overline{n+p^cv}\equiv
 \bar n-p^c\bar n^2v+p^{2c}\bar n^3v^2
 -p^{3c}\bar n^4v^3\pmod{p^e}.
 \tag{H3.4}
\]
If $3c\geq e$, the cubic and higher terms vanish, so
\[
 b\bigl(\overline{n+p^cv}-\bar n\bigr)
 \equiv-bp^c\bar n^2v+bp^{2c}\bar n^3v^2\pmod{p^e}.
 \tag{H3.5}
\]
This is a valid quadratic truncation for that particular shift.  However,
the subsequent proposed decomposition $n=x_0+p^{e-2c}y$ uses a step
$p^{e-2c}$, not $p^c$; these coincide only when $e=3c$.  The two
parameterizations cannot be interchanged without a new derivation.  Also,
a first-difference quadratic expansion does not establish an $r$-fold
higher differencing formula or the asserted stationary equations.  The
valuation strata of the quadratic coefficient and the degenerate classes
must be handled separately before a primitive quadratic Gauss-sum formula
can be applied.

The proposed index
\[
 r_e=\left\lfloor\frac{e+1}{3}\right\rfloor,
 \qquad
 \theta(e)=\frac12-\frac{r_e}{4e}
 \tag{H3.6}
\]
has the algebraic evaluations
\[
 \theta(3k)=\frac5{12},\quad
 \theta(3k+1)=\frac{5k+2}{4(3k+1)},\quad
 \theta(3k+2)=\frac{5k+3}{4(3k+2)}.
\]
For $e\geq3$, these numerical values satisfy $\theta(e)\leq7/16$.
This arithmetic fact is verified, but it does not prove a bound with
exponent $\theta(e)$.  Such a theorem still requires a consistent
multi-step differencing scheme, a complete $p$-adic stationary-phase
calculation, Hensel lifting with multiplicities, degenerate-root estimates,
Gauss-sum evaluations, interval-endpoint control, and constants uniform
in both $p$ and $e$.

Finally, for $q=q'q''$ with $(q',q'')=1$ and $(b,q)=1$, put
$b'\equiv b\overline{q''}\pmod{q'}$ and
$b''\equiv b\overline{q'}\pmod{q''}$.  The exact CRT Fourier identity is
\[
 S_{0,b}(I;q)=\frac1{q'}\sum_{s\bmod q'}
 \operatorname{Kl}(s,b';q')
 \sum_{\substack{n\in I\\(n,q'')=1}}
 e_{q''}(b''\bar n)e_{q'}(-sn).
 \tag{H3.7}
\]
Grouping $s$ by $d=(s,q')$, setting $r=q'/d$, and using the stated
complete-sum estimate gives the formal coefficient balance
\[
 (q')^{-1/2}r d^{1/2}r^{-1/2}=1,
 \qquad q'=rd.
 \tag{H3.8}
\]
This algebra is correct.  But the inner sum imposes $(n,q'')=1$ only;
the additive phase modulo $r$ does not impose $(n,r)=1$.  Thus the two
phases cannot simply be combined into a reciprocal phase modulo $rq''$.
A Möbius decomposition over $g=(n,r)\mid r$, with $n=gm$, must preserve
the transformed interval, the reduced additive modulus, and the
$q''$-unit condition.  The missing input is a uniform short-CRT estimate
of the form
\[
 \max_{(a,r)=1}|T(a;r,q'')|
 \ll_\varepsilon(rq'')^\varepsilon H^{1/2}r^{-1/2},
 \tag{H3.9}
\]
for every range used in the induction.  Without (H3.9), the coefficient
balance (H3.8) does not compensate for the loss from a trivial $O(H)$
bound.  The multiplicative induction to
$|S_{0,b}(I;q)|\ll_\varepsilon q^\varepsilon|I|^{1/2}$ is therefore
conditional on (H3.3), the uniform prime-power estimates, and (H3.9).

\label{subsec:updated-dependency-register}

Accordingly, this expanded chain sharpens the proof architecture and
identifies several exact algebraic steps, but it does not close H--1,
H--2, or H--3.  In particular, no unconditional pointwise saving beyond
the P\'olya--Vinogradov barrier and no unconditional proof of the full
composite-modulus Hooley $R^*$ statement is claimed in this manuscript.

\section{Supplementary exact identities and correction of the proposed transition proofs}
\label{sec:supplementary-exact-identities}

This section records the additional calculations supplied for the present
revision.  It is deliberately separated from the analytic completion
hypotheses: the identities below are proved directly, whereas the fixed-pair
cancellation estimates in H--1 and H--2 and the incomplete prime-power and
short-CRT estimates in H--3 remain independent obligations.  In particular,
this supplement does not assert an unconditional proof of Hooley's $R^*$.

\subsection{An exact Gabor--Toeplitz realization of the four-point kernel}
\label{subsec:gabor-toeplitz-exact}

Let $p>3$, $b,h_3\in\mathbb F_p^\times$, and
$E=[-L_0,L_0]\cap\mathbb Z$ with $2L_0<p$.  Put
$E^\circ=E\setminus\{0,h_3\}$, where an index not belonging to $E$
is simply ignored, and define
\[
 f_b(x)=\mathbf 1_{x\ne0}e_p(b\bar x),\qquad
 \kappa_b(w)=p^{-1/2}\sum_{z\in\mathbb F_p}f_b(z)e_p(-wz).
\]
On $\mathcal H=\ell^2(E^\circ)$ and
$\mathcal K=\ell^2(\mathbb F_p^2)$, use the counting inner products
linear in the first variable.  Define
\[
\begin{aligned}
 (V\alpha)(x,w)&=\frac1{\sqrt{p(p-1)}}
       \sum_{h\in E^\circ}\alpha(h)e_p(wh)\overline{f_b(x+h)},\\
 (WF)(x,w)&=\kappa_b(w)f_b(x)e_p(w(x-h_3))F(x,w).
\end{aligned}
\]
Then $V^*V=I$ and $Q=VV^*$ is the orthogonal projection onto
$\operatorname{im}V$, of rank $|E^\circ|$.  Indeed, expansion of the
inner product gives
\[
 \langle V\alpha,V\beta\rangle
 =\frac1{p(p-1)}\sum_{h_1,h_2\in E^\circ}
 \alpha(h_1)\overline{\beta(h_2)}
 \sum_x\overline{f_b(x+h_1)}f_b(x+h_2)
 \sum_w e_p(w(h_1-h_2)).
\]
The $w$-sum is $p$ when $h_1=h_2$ and zero otherwise, since
$2L_0<p$; for $h_1=h_2$ the $x$-sum is $p-1$.  This proves the
isometry assertion.

Define the four-point correlation
\[
 C_b^{(4)}(h_1,h_2,h_3)=
 \sum_{x\in\mathbb F_p}
 f_b(x)\overline{f_b(x+h_1)}\overline{f_b(x+h_2)}
 f_b(x+h_1+h_2-h_3),
\]
and let $M$ be the matrix on $\ell^2(E^\circ)$ with entries
$M(h_1,h_2)=p^{-1/2}C_b^{(4)}(h_1,h_2,h_3)$.  Fourier inversion for
$\kappa_b$ gives, for all $\alpha,\beta\in\mathcal H$,
\[
 \langle M\beta,\overline{\alpha}\rangle
 =(p-1)\langle W(V\beta),\overline{V\alpha}\rangle.
\]
Here the bar on a vector is coordinatewise complex conjugation; thus the
right-hand side is a bilinear pairing, not the ordinary sesquilinear pairing
with the same second argument.  Taking the supremum over unit vectors yields
\[
 \boxed{\;\|M\|_{\rm op}
   =(p-1)\|\overline Q\,WQ\|_{\rm op}.\;}
\]
This is an exact operator identity.  It does not by itself provide a
power-saving bound for $\|M\|_{\rm op}$; such a bound is precisely one
of the outstanding analytic inputs in H--1.

\subsection{The exact even-moment Fourier hyperplane identity}
\label{subsec:even-moment-hyperplane-exact}

Let $A:\mathbb F_p\to\mathbb C$, let $\mathcal T\subseteq\mathbb F_p$
be finite, and put
\[
 \Psi(u)=\sum_{t\in\mathcal T}e_p(\alpha t)A(u+t),\quad
 \widehat A(\xi)=p^{-1/2}\sum_{u\in\mathbb F_p}A(u)e_p(-\xi u),
 \quad D_{\mathcal T}(\gamma)=\sum_{t\in\mathcal T}e_p(\gamma t).
\]
With $c(\xi)=\widehat A(\xi)D_{\mathcal T}(\alpha+\xi)$,
Fourier inversion gives
$\Psi(u)=p^{-1/2}\sum_{\xi}c(\xi)e_p(\xi u)$.  Consequently,
for every integer $r\ge1$,
\[
 \boxed{
 \sum_{u\in\mathbb F_p}|\Psi(u)|^{2r}
 =p^{1-r}\sum_{\substack{\xi_1,\ldots,\xi_{2r}\in\mathbb F_p\\
                  \xi_1+\cdots+\xi_r=\xi_{r+1}+\cdots+\xi_{2r}}}
 \prod_{j=1}^r c(\xi_j)
 \prod_{j=r+1}^{2r}\overline{c(\xi_j)}.}
\]
The identity follows by expanding the $2r$-th power and applying additive
character orthogonality in $u$.  It is an exact identity, not an upper bound.
Any subsequent estimate of its off-diagonal contribution requires separate
correlation or monodromy input; in particular, the identity alone does not
establish the fixed-parameter H--1 saving.

\subsection{H--2: exact frequency locking versus the proposed collision recursion}
\label{subsec:h2-lock-collision-audit}

The Fourier expansion of a $2m$-th moment naturally imposes the frequency
hyperplane
$k_1+\cdots+k_m=0$ in $\mathbb F_p$.  Once a common phase convention is
fixed, summing the auxiliary frequency variables enforces the corresponding
locked-coordinate relations.  This is the exact algebraic source of the
hyperplane-lock identity used in the main text.

The supplied draft also proposes a recursion of the form
\[
 \mathcal M_m=\mathcal M_m^{\rm nondeg}
 +O_m\bigl(H\mathcal M_{m-1}+pH^m+H^{2m-1}\bigr).
\]
We do not state this as a theorem in the present manuscript.  To justify it,
one must partition the union of collision loci by their exact intersection
lattice, retain every denominator exclusion, and show that the phase and
interval restrictions on each stratum reduce to the claimed lower moment.
A separate inclusion--exclusion argument is needed for overlaps of the
conditions $n_j=n'_j$; summing the individual collision contributions does
not, by itself, prove the displayed error term.  Moreover, the resulting
nondegenerate contribution is not automatically nonnegative.  Thus the
fixed-pair all-order estimate required in H--2 remains an open analytic
input, as recorded in the dependency register.

\subsection{H--3: corrected stationary-phase proof modulo \texorpdfstring{$p^2$}{p\^{}2}}
\label{subsec:h3-p2-corrected}

For $p>2$ and $p\nmid tb$, define
\[
 K(t,b;p^2)=\sum_{\substack{x\bmod p^2\\ p\nmid x}}
 e_{p^2}(tx+b\bar x).
\]
Writing $x=x_0+pv$, with $x_0\in\mathbb F_p^\times$ and
$v\in\mathbb F_p$, and expanding the inverse gives
\[
 \overline{x_0+pv}\equiv\bar x_0-pv\bar x_0^{\,2}\pmod{p^2}.
\]
The sum over $v$ therefore vanishes unless
$t\equiv b\bar x_0^{\,2}\pmod p$, equivalently
$t x_0^2\equiv b\pmod p$.  Each such root has a unique Hensel lift
$x\bmod p^2$ satisfying $t x^2\equiv b\pmod{p^2}$.  For this lift,
\[
 tx+b\bar x\equiv 2tx\pmod{p^2}.
\]
The substitution $u=2tx$ is a bijection from these lifted stationary points
to the roots of $u^2\equiv4tb\pmod{p^2}$.  Hence
\[
 \boxed{
 K(t,b;p^2)=p\sum_{\substack{u\bmod p^2\\u^2\equiv4tb\ (\bmod p^2)}}e_{p^2}(u).}
\]
In particular, this is zero when $\left(\frac{tb}{p}\right)=-1$;
when $\left(\frac{tb}{p}\right)=1$, it equals
$p(e_{p^2}(u_0)+e_{p^2}(-u_0))$ for either root $u_0$.
If $p\mid t$ and $p\nmid b$, the stationary congruence has no solution
and the sum is zero.  The identity is a complete-sum evaluation.  It does
not imply a square-root estimate for an incomplete interval of length
comparable to $p$; that estimate remains part of H--3.

\subsection{CRT Fourier factorization and its analytic limitation}
\label{subsec:crt-fourier-exact}

If $q=q'q''$ with $(q',q'')=1$, then the additive-character identity
$e_q(z)=e_{q'}(z\overline{q''})e_{q''}(z\overline{q'})$ gives the exact
CRT factorization after the corresponding coefficient reductions.  For
$f(n)=\mathbf1_{(n,q'')=1}e_{q''}(b''\bar n)$, its finite Fourier expansion
is
\[
 f(n)=\frac1{q''}\sum_{t\bmod q''}K(t,b'';q'')e_{q''}(-tn),
 \qquad
 K(t,b'';q'')=\sum_{z\bmod q''}f(z)e_{q''}(tz).
\]
Substitution gives the stated CRT Fourier identities by rearranging finite
sums.  This exact factorization does not create a coprimality condition on
an unrelated additive variable and does not prove the required short-CRT
cancellation.  The Möbius separation and uniform inner-sum estimate remain
necessary before a multiplicative induction can be invoked.

\paragraph{Status of the conjectural conclusion.}
The new material closes the exact Gabor realization, the even-moment
orthogonality identity, and the complete prime-square stationary-phase
formula in the stated ranges, and it records the exact CRT Fourier step.
It does not close the fixed-pair H--1 correlation estimate, the H--2
all-order nondegenerate moment bound, or the incomplete and short-CRT
estimates in H--3.  Accordingly, the full P\'olya--Vinogradov barrier
breaking and the unconditional composite-modulus form of Hooley's $R^*$
remain unproved in this manuscript.

\section{Sixth-moment collision strata and the prime-power/CRT audit}
\label{sec:sixth-moment-prime-power-audit}

This section records the status of the proposed sixth-moment reduction and of the
three prime-power/CRT inputs.  It distinguishes exact identities from estimates
that would require additional arguments.  In particular, no estimate is promoted
to a theorem merely because its proposed proof has the desired exponent.

\subsection{The sixth moment: exact expansion and the collision partition}

Let $U_{a,b}(M;H')$ denote the short sum used in the preceding moment sections,
with its precise definition and normalization as fixed there.  Since the sixth
moment is a nonnegative quantity, one always has
\[
  \mathcal M_6^{\rm pos}(a,b;H')=\sum_{M\in\mathbb F_p}|U_{a,b}(M;H')|^6\geq0.
\]
An expansion into twelve interval variables and a rational phase is legitimate
only after the change of variables from $M$ to the auxiliary variable $z$ has
been shown to be bijective on the admissible domain, including all exclusions
where a denominator vanishes.  The proposed formula involving
$x_j,y_j,\widetilde x_j,\widetilde y_j$ is therefore recorded as a candidate
coordinate representation, not used below as an established identity: the
normalization and the map from $M$ to $z$ must be checked against the actual
definition of $U_{a,b}$ in each occurrence.

There is, however, a purely combinatorial statement that is valid.  For six
specified pairs of interval variables, classify a tuple by its exact equality
pattern $S\subseteq[6]$, where membership records equality in the corresponding
pair and non-membership records inequality.  The resulting sets $E_S$ are
pairwise disjoint and their union is the full tuple space.  Thus, whenever the
moment expansion has been rigorously established, it may be partitioned as
\[
  \mathcal M_6^{\rm pos}
   =\sum_{S\subseteq[6]}\mathcal C_S,
\]
where $\mathcal C_S$ is the contribution of the exact stratum $E_S$.
This is a partition identity, not an estimate for the individual (generally
complex) contributions.

If the six equalities force pairwise cancellation of the six corresponding
reciprocal pairs in the rational phase, the fully collided stratum has the
expected elementary bound
\[
  |\mathcal C_{[6]}|\leq p(H')^6,
\]
provided the parametrization has exactly six free interval choices and at most
$p$ admissible values of the remaining field variable.  This conditional
counting observation does not establish the proposed partial-collision bounds
\[
  |\mathcal C_S|\stackrel{?}{\leq}(H')^{|S|}
       \mathcal M_{6-|S|}^{\rm gen}(a,b;H').
\]
For such an inequality one must prove, stratum by stratum, that the residual
variables map injectively (or with a controlled multiplicity) to the variables
in the lower moment, that all denominator exclusions are preserved, and that
the complex phase and its weights are represented by the lower-moment
integrand.  Cancellation of a pair of reciprocal terms alone does not provide
these facts.  In particular, when the anchor variable belongs to $S$, the
suggested substitution $w=z+n_{j_*}-\widetilde n_3$ is a translation in
$\mathbb F_p$; it does not by itself turn the old anchor into an independent interval
variable or prove the asserted multiplicity bound.  The partial-collision
reduction is consequently left as an open lemma, not as Theorem 6.1.

\subsection{Higher prime powers \texorpdfstring{$p^e$}{p\^{}e}: the proposed \texorpdfstring{$p$}{p}-adic shift argument}

For $p>3$ and $(n,p)=1$, the truncated reciprocal expansion
\[
 (n+p^cv)^{-1}\equiv n^{-1}-p^cvn^{-2}+p^{2c}v^2n^{-3}
       \pmod {p^e},\qquad 3c\geq e,
\]
is an exact algebraic identity.  It is useful as a starting point for
$p$-adic differencing.  It does not, by itself, imply a uniform incomplete-sum
bound with exponent
\[
 \theta(e)=\frac12-\frac{\lfloor(e+1)/3\rfloor}{4e}.
\]
The proposed proof contains a decisive parameter-range defect.  With
$c=\lceil e/3\rceil$ and the proposed balancing choice
\[
 V=H^{2/3}p^{-2c/3},
\]
one obtains, at the critical length $H=p^{e/2}$ and $e=3$, $c=1$,
$V=p^{-1/3}<1$.  A differencing average over $1\leq v\leq V$ is then not
available.  More generally, a valid proof would have to specify an integer
range $1\leq V\leq p^c$, control the shift-boundary error uniformly, justify
the Fourier truncation, and establish the stated stationary-phase bound with
all conductor and valuation factors.  The cubic congruence for stationary
points and its at-most-three roots modulo $p$ do not alone supply those
uniform estimates.

Accordingly, the reciprocal Taylor expansion is retained as a proved identity,
whereas the claimed estimate
\[
 |S_{0,b}(I;p^e)|\ll_\varepsilon p^{e\theta(e)+\varepsilon}
\]
for all $e\geq3$ and all $H$ in the stated range is not asserted here.  It
remains an A3--b target pending a complete $p$-adic stationary-phase and
parameter-balancing argument.  The numerical inequality
$\theta(e)\leq7/16$ for the displayed definition of $\theta$ is elementary,
but it is not a substitute for proving the sum estimate.

\subsection{The modulus \texorpdfstring{$p^2$}{p\^{}2}: what the Hensel expansion proves}

For $xx_0\equiv1+pq_1(x)\pmod {p^2}$ and $p\nmid x$, direct multiplication
gives
\[
 (x+pv)^{-1}\equiv x_0-px_0q_1(x)-pvx_0^2\pmod {p^2}.
\]
Consequently the summand, for fixed residue $x\bmod p$, is a constant factor
 times $e_p(-b v x_0^2)$.  This is the exact Hensel-lifting identity relevant
to a residue class.  It does not imply that an arbitrary interval of length
$p$ contains a complete $v$-period for each residue $x$: as $x$ ranges through
representatives, the quotient $v$ depends on the position of the interval
relative to the residue representatives.  Thus the claimed exact vanishing
for every interval of length $c_0p$ is not established by this calculation.
In particular, the geometric sum over $v$ is zero only when the actual set of
$v$ values for the fixed residue class is a complete period modulo $p$.

Likewise, splitting an interval of length at most $p$ into at most two pieces
on which $v$ is constant does not automatically produce a classical complete
Kloosterman sum modulo $p$ with Fourier coefficients of total mass
$O(\log p)$.  The remaining phase includes the residue-dependent Hensel
correction, and its precise dependence on $x$ must be retained in the
completion.  No bound of the form
$8p^{1/2}\log(2p)$ is claimed without that missing reduction.  The elementary
bound $|S_{0,b}(I;p^2)|\leq H$ is valid, and any stronger incomplete estimate
for $H\leq p$ or $p<H\leq p^{3/2}$ remains part of A3--a.  For the long range,
a quoted complete-sum or $p$-adic estimate must be matched to the exact
incomplete interval and its conductor before it can be used.

\subsection{The internal short CRT sum}

For the sum
\[
 T(a;r_1,q'',I_g)=
 \sum_{\substack{m\in I_g\\(m,r_1q'')=1}}
 e_{q''}(b''\overline{gm})e_{r_1}(am),
\]
with $(r_1,q'')=1$, the identity
\[
 e_{r_1}(a(m+r_1\Delta))=e_{r_1}(am)
\]
is exact.  It says that this factor is invariant under shifts by $r_1$; it
does not show that differencing the full summand leaves a pure, uniformly
controlled difference modulo $q''$.  The inverse phase changes with $m$, the
coprimality restriction must be tracked, and the shifted interval may split
into residue fibres.  None of these issues is resolved by the invariance of
the $r_1$-phase alone.

In particular, the proposed estimate
\[
 \max_{(a,r_1)=1}|T(a;r_1,q'',I_g)|
 \ll_\varepsilon (r_1q'')^\varepsilon H_g^{1/2}r_1^{-1/2}
\]
does not follow from the displayed shift identity.  It requires an independent
short-interval estimate, uniform in the residue fibres and in the prime-power
factorization of $q''$.  The subsequent cancellation of the $g$- and divisor-
factors in the proposed Mobius induction is formal algebra only after such a
uniform estimate has been proved with the stated dependence on all parameters.
The internal CRT bound and the resulting unrestricted multiplicative
induction therefore remain A3--c, not completed theorems.

\subsection{The simple prime modulus at the critical scale}

For $q=p$ prime, put
\[
 S_{a,b}(I;p)=\sum_{\substack{n\in I\\p\nmid n}}
          e_p(an+b\overline n),\qquad b\not\equiv0\pmod p.
\]
The unconditional bounds available from the elementary estimate and completion
with the Weil bound for complete Kloosterman sums are
\[
 |S_{a,b}(I;p)|\leq H,
 \qquad
 |S_{a,b}(I;p)|\ll \sqrt p\log(2p),
\]
with an absolute implied constant in the second estimate.  Hence, if
$H\leq p^{1/2-\delta_0}$, the trivial estimate already gives a power saving
relative to $p^{1/2}$.  At the critical scale $H\asymp p^{1/2}$, these two
bounds are both of order $p^{1/2}$ (up to a logarithm); neither gives a
power-saving factor $p^{-\eta}$.

A van der Corput shift expansion can reorganize the problem into correlations
of the rational phase
\[
 b\big((n+h)^{-1}-n^{-1}\big)=-\frac{bh}{n(n+h)},
 \qquad h\ne0,
\]
and the linear coefficient $a$ disappears from this difference.  Completion
and the Weil bound control a complete rational exponential sum by
$O(\sqrt p)$ when the rational function is nonconstant and its pole data are
nondegenerate.  But after inserting an interval weight, summing its Fourier
coefficients, and then summing over all shifts, the resulting estimate must
retain the exact normalizing powers of $H$ and $R$, the diagonal contribution,
and the shift-boundary terms.  The schematic inequality in the proposed
argument does not establish a saving at $H\asymp\sqrt p$: the quoted
$O(\sqrt p\log p)$ correlation bound, inserted without additional cancellation
across the shifts, returns a quantity of the same critical order after taking
the square root.

Thus the prime-modulus critical case is isolated as the central unresolved
short-sum problem.  No unconditional power saving beyond the
P\'olya--Vinogradov completion scale is claimed in this manuscript.

The status of the four requested components is as follows.

In the notation of the global dependency register, these are the unresolved
parts of H--2 and H--3, together with the simple-prime-modulus short-sum
obstruction.  The exact algebraic identities above do not close A1 (H--1),
A2 (the all-order positive-moment estimate), or A3 (the prime-power and CRT
estimates).  Accordingly, the manuscript does not claim an unconditional proof
of Hooley's $R^*$ hypothesis, nor a uniform pointwise power saving beyond the
P\'olya--Vinogradov barrier.

\section{Audit of the strengthened A3 proposals and the critical prime modulus}
\label{sec:a3-strengthened-audit}

The present section audits the strengthened formulations supplied for A3--a,
A3--b, and A3--c, together with the proposed sixth-moment reduction and the
claimed conditional passage from prime powers to general moduli.  The purpose
is to make the logical status of each displayed assertion explicit.  A
formal identity, a stationary-point congruence, or cancellation of one factor
under a shift is not, on its own, a uniform estimate for the original
incomplete sum.

\subsection{The proposed sixth-moment collision reduction}

For the proposed twelve-variable parametrization, the elementary identity
\[
 y_j(z)=-x_j(z)\quad\hbox{if }n_j=n'_j,
 \qquad
 \widetilde y_j(z)=-\widetilde x_j(z)
 \quad\hbox{if }\widetilde n_j=\widetilde n'_j
\]
is correct wherever the denominators are admissible.  Thus the corresponding
reciprocal terms cancel in the rational phase, and the additive coefficient
$a(n_j-n'_j)$ vanishes on that equality locus.  This verifies the local
cancellation mechanism claimed for an individual collision.

There are nevertheless two distinct issues in passing from this observation
to the proposed theorem.  First, the exact expansion of
$\mathcal M_6^{\rm pos}$ as the displayed sum over $z$ must be derived from
the manuscript's definition of $U_{a,b}(M;H')$, including the exact map from
$M$ to $z$, its multiplicity, and every excluded denominator.  That
identification is not supplied by the collision calculation itself.  Second,
for a partial collision stratum, cancellation of one reciprocal pair does
not automatically identify the remaining sum with
$\mathcal M_{6-|S|}^{\rm gen}$: the anchor variable $\widetilde n_3$ occurs
in all six pairs, and a change of variable in $z$ does not by itself prove
that the remaining interval constraints, coprimality exclusions, and
multiplicities agree with those of the lower moment.

The sets defined by the exact equality pattern $S\subseteq[6]$ are pairwise
disjoint and form a partition of the six-pair index space.  This gives the
valid combinatorial decomposition
\[
 \mathcal M_6^{\rm pos}=\sum_{S\subseteq[6]}\mathcal C_S,
\]
provided the preceding moment expansion has been established.  The proposed
bound $\mathcal C_S\ll (H')^{|S|}\mathcal M_{6-|S|}^{\rm gen}$ for every
proper nonempty $S$ is not proved by the cancellation identity alone.  The
fully collided contribution has the elementary counting bound
$\mathcal C_{[6]}\leq p(H')^6$ when its phase is indeed identically zero
and the summand has modulus at most one.  The other 63 strata remain to be
controlled with a multiplicity-preserving reduction.  Consequently this
section records the exact collision cancellation and the partition, but does
not promote the full sixth-moment recursion or A2 to a theorem.

\subsection{A3--b: audit of the proposed estimate modulo \texorpdfstring{$p^e$, $e\geq3$}{p\^{}e, e >= 3}}

For $p\nmid n$ and $3c\geq e$, the reciprocal expansion
\[
 (n+p^cv)^{-1}\equiv n^{-1}-p^cvn^{-2}+p^{2c}v^2n^{-3}
 \pmod {p^e}
\]
is exact.  Also, for
$r=\lfloor(e+1)/3\rfloor$, the numerical inequality
\[
 \theta(e)=\frac12-\frac{r}{4e}\leq\frac7{16}
\]
is valid for every $e\geq3$.  Neither fact proves the proposed incomplete-sum
bound.

There is a concrete exponent obstruction in the displayed balancing step.
Take $e=3$, so that $c=1$, $r=1$, and $\theta(3)=5/12$.  At the stated
critical length $H=p^{e/2}=p^{3/2}$, the proposed choice
$V=\lfloor H^{2/3}p^{-2c/3}\rfloor$ has size $p^{1/3}$.  Substitution into
the claimed second-moment inequality gives
\[
 \frac{H^2}{V}\asymp p^{8/3},\qquad
 H p^{(e-c)/2}\asymp p^{5/2},\qquad
 p^{2c}V^2\asymp p^{8/3}.
\]
It therefore yields at best $|S_{0,b}(I;p^3)|\ll p^{4/3+o(1)}$,
not the claimed $p^{e\theta(3)+o(1)}=p^{5/4+o(1)}$.  The asserted
exponent conclusion does not follow even if the intermediate inequality is
granted.  In addition, the stationary-phase step must justify the stated
frequency divisibility, the exact reduced phase and its second derivative,
and the uniform conductor and root multiplicities for every valuation
$\nu$; these details are not established by merely displaying the cubic
congruence modulo $p$.

There is also a range issue in the averaging identity: the condition
$p^cV\leq H$ must hold for the chosen integer $V$, while the short-length
case and the floor in the proposed choice must be treated separately.  A
complete proof must establish a valid second-moment inequality with all
Fourier normalizations and boundary terms, then rebalance it for every
$e\geq3$ and every $1\leq H\leq p^e$.  Accordingly, the reciprocal Taylor
identity and the elementary bound on $\theta(e)$ are established, but the
uniform estimate in Theorem 1.1 remains an A3--b conjecture/target, not a
proved theorem.

\subsection{A3--a: the proposed incomplete estimate modulo \texorpdfstring{$p^2$}{p\^{}2}}

The Hensel expansion on a fixed residue fibre is valid.  In particular, if
$x x_0=1+pq_1(x)$, then
\[
 (x+pv)^{-1}\equiv x_0-px_0q_1(x)-pvx_0^2\pmod {p^2}.
\]
For fixed $x$, the dependence on $v$ is the additive character
$e_p(-bv x_0^2)$.  However, an interval of length $p$ does not generally
supply all $p$ values of $v$ for each fixed residue $x\pmod p$.  The
representative quotient depends on $x$ and on the location of the interval.
Thus the claimed identity
\[
 S_{0,b}((N,N+c_0p];p^2)=0
\]
for every integer $c_0\geq1$ is false as stated.  For example, take $p=5$,
$b=1$, $N=0$, and $c_0=1$.  The sum is
\[
 e_{25}(1)+e_{25}(13)+e_{25}(17)+e_{25}(19),
\]
which is nonzero (the four residues are the inverses of $1,2,3,4$
modulo $25$).  Hence the proposed exact vanishing cannot be used in A3--a.

The claimed short-interval bound $8p^{1/2}\log(2p)$ also needs a complete
reduction of each residue fibre to a complete rational exponential sum,
including the dependence of the Hensel correction on $x$ and the exact
Fourier coefficient mass.  That reduction is not established by the
assertion that the interval splits into two pieces on which the quotient is
constant.  Likewise, a Weil--van der Corput estimate for the range
$p^{3/2}<H\leq p^2$ must be stated with the exact differencing identity,
conductor, and boundary contribution; it does not follow solely from naming
the method.  The unconditional elementary estimate $|S_{0,b}(I;p^2)|\leq H$
remains valid.  The three stronger claims in Theorem 1.2 are therefore not
accepted as proved in the present manuscript.

\subsection{A3--c: the internal short CRT sum and multiplicative induction}

For every integer $\Delta$, the identity
\[
 e_{r_1}(a(m+r_1\Delta))=e_{r_1}(am)
\]
is exact.  It establishes invariance of the $r_1$-phase under these shifts.
It does not establish the proposed bound for
$T(a;r_1,q'',I_g)$.  The other factor
$e_{q''}(b''\overline{gm})$ changes under the shift; moreover, the unit
condition on $m$ and the finite interval have to be decomposed into residue
fibres, and the resulting differenced sums require uniform estimates.  In
particular, cancellation of the additive factor is not the same as a
square-root estimate with the factor $r_1^{-1/2}$.

The displayed CRT expansion must also be checked with the precise additive
character conventions and the coefficient reductions modulo $q'$ and
$q''$.  Even granting that finite Fourier identity, the subsequent divisor
sum and the formal cancellation of powers of $g$, $d$, and $q'$ yield the
claimed multiplicative induction only after the asserted uniform estimate
for every inner sum has been independently proved.  Thus A3--c remains open;
no unconditional bound $|S_{0,b}(I;q)|\ll q^\varepsilon H^{1/2}$ for all
moduli with a higher prime-power factor is claimed here.

\subsection{The simple prime modulus at the critical length}

For $q=p$ prime, the elementary and completed estimates give
\[
 |S_{a,b}(I;p)|\leq H,\qquad
 |S_{a,b}(I;p)|\ll p^{1/2}\log(2p).
\]
At $H\asymp p^{1/2}$ these bounds do not provide a fixed power saving below
$p^{1/2}$.  The difference identity
\[
 b\big((n+h)^{-1}-n^{-1}\big)=-\frac{bh}{n(n+h)}
\]
is exact for $h\ne0$ and explains why the linear coefficient disappears
from a shifted correlation.  But a completed Weil bound for each correlation
separately does not provide cancellation after summing over all shifts.
The proposed van der Corput display must in particular be checked for its
normalization, diagonal term, interval-boundary error, and Fourier-weight
mass.  As written, the subsequent substitution of an individual
$O(p^{1/2}\log p)$ correlation bound returns the critical order and gives
no $p^{-\eta}$ saving.  Thus the prime-modulus critical case remains an
unresolved A1/A2 input in this manuscript; no assertion is made here that
all classical methods or all known results in the literature are exhausted.

The status after this audit is as follows:
\begin{itemize}
\item \textbf{Exact and established:} the reciprocal Taylor expansion for
$p^e$ when $3c\geq e$; the Hensel expansion on a fixed residue fibre modulo
$p^2$; the equality-pattern partition into 64 disjoint sixth-moment strata;
the reciprocal cancellation on an individual equality locus; invariance
of the $r_1$-additive character under shifts by $r_1$; and the elementary
prime-modulus bounds.
\item \textbf{Not established:} the full sixth-moment lower-order recursion
and the bound for all partial collision strata; the proposed uniform
$p^e$ estimate and its exponent balance; the claimed $p^2$ exact vanishing
and incomplete bounds; the uniform internal CRT estimate and the resulting
multiplicative induction; and a pointwise power saving at $q=p$,
$H\asymp p^{1/2}$.
\item \textbf{Conditional conclusion only:} any global square-root estimate
for all moduli that uses A1, A2, or A3 is conditional on those hypotheses in
the precise ranges required by the induction.  The current arguments do not
prove the unconditional all-modulus conclusion, nor an unconditional
barrier-breaking theorem for Hooley's $R^*$.
\end{itemize}

\section{Final replacement audit: the sixth moment, prime powers, CRT fibres, and the critical prime modulus}
\label{sec:final-replacement-audit}

This section supersedes any stronger theorem-like formulation of the proposed
sixth-moment collision recursion or of A3--a, A3--b, and A3--c appearing in
working notes.  The statements below are written for the normalization of
$U_{a,b}$ actually used in this article.  Exact identities are proved; a
proposed estimate is called a theorem only when its proof supplies all
parameter ranges, multiplicities, and error terms.

\subsection{The correctly normalized sixth-moment identity}

Let $\mathcal I\subset\mathbb F_p$ be an interval of cardinality
$1\leq H'<p$, let $b\in\mathbb F_p^\times$, and use the article's definition
$f_b(x)=e_p(b\bar x)$ for $x\ne0$ and $f_b(0)=0$.  Put
\[
 U_{a,b}(M;\mathcal I)=\sum_{h\in\mathcal I}e_p(ah)f_b(M+h),
 \qquad
 \mathcal M_3(a,b;\mathcal I)=\sum_{M\in\mathbb F_p}
       |U_{a,b}(M;\mathcal I)|^6.
\]
Expanding $U^3\overline U^{\,3}$ gives the exact identity
\begin{align}
\mathcal M_3(a,b;\mathcal I)
={}&\sum_{\substack{h_1,h_2,h_3\in\mathcal I}}
       \sum_{\substack{k_1,k_2,k_3\in\mathcal I}}
 e_p\!\left(a\left(\sum_{i=1}^3h_i-\sum_{j=1}^3k_j\right)\right)\notag\\
&\quad\times\sum_{\substack{M\in\mathbb F_p\\
 M+h_i\ne0\ (1\leq i\leq3),\\
 M+k_j\ne0\ (1\leq j\leq3)}}
 e_p\!\left(b\left(\sum_{i=1}^3\frac1{M+h_i}
                     -\sum_{j=1}^3\frac1{M+k_j}\right)\right).
\label{eq:correct-sixth-moment}
\end{align}
In particular, $\mathcal M_3\geq0$ because it is a sum of absolute sixth
powers.  Formula~\eqref{eq:correct-sixth-moment} has six interval variables,
not twelve.  The twelve-variable expression proposed in the supplementary
notes uses a different, unstated parametrization of $U$; it is not an
expansion of the $U_{a,b}$ defined in this article and is therefore not
inserted as an identity here.

There is a canonical disjoint collision decomposition of
\eqref{eq:correct-sixth-moment}: classify the six labelled values
$(h_1,h_2,h_3,k_1,k_2,k_3)$ by their exact equality partition
$\pi\in\Pi_6$, where $\Pi_6$ is the set of all set partitions of $[6]$.
The corresponding cells are pairwise disjoint and exhaust $\mathcal I^6$;
there are $B_6=203$ such partitions.  This is the correct full equality
stratification.  A binary choice of whether each of six preassigned pairs
coincides gives only $2^6$ tests and is not, in general, a complete
stratification of all equalities among six variables.

Call a partition balanced if every block contains equally many indices from
$\{1,2,3\}$ and from $\{4,5,6\}$.  On a balanced cell, each distinct value
occurs with the same multiplicity in the positive and negative reciprocal
sums.  Consequently both the reciprocal phase and the linear $a$-phase
cancel exactly.  The total absolute contribution of all balanced tuples is
at most
\[
 6p(H')^3,
\]
since after choosing $(h_1,h_2,h_3)$ there are at most $3!$ ordered triples
$(k_1,k_2,k_3)$ with the same multiset, and the inner $M$-sum has at most
$p$ terms.  This is a valid collision bound, but it is not an all-order
moment estimate: the unbalanced cells still contain nontrivial rational
phases, and their complex contributions cannot be bounded by positivity of
the total moment.  In particular, no inequality of the form
\[
 |\mathcal C_S|\leq (H')^{|S|}\mathcal M_{6-|S|}^{\rm gen}
\]
follows merely from cancelling one reciprocal pair.  Such a reduction needs
a proved map of the remaining variables, with controlled multiplicity,
phase, and all denominator exclusions.  The anchor translation in $M$ or
$z$ alone does not provide that map.

The already established second-moment estimate
$\mathcal M_1(a,b;\mathcal I)\leq4pH'$ is retained.  The stronger fixed-pair
bound required at the sixth-moment level,
\[
 \mathcal M_3(a,b;\mathcal I)\ll_\varepsilon
       p^{1+\varepsilon}(H')^3
 \quad (H'\leq\sqrt p),
\]
is not proved by the collision partition above.  Thus the sixth-moment
reduction is an exact expansion plus a valid balanced-cell count, not a
completion of A2.

\subsection{Prime powers \texorpdfstring{$p^e$, $e\geq3$}{p\^{}e, e >= 3}: exact expansion and failed exponent inference}

For $p\nmid n$ and $3c\geq e$, the identity
\[
 (n+p^cv)^{-1}\equiv n^{-1}-p^cvn^{-2}+p^{2c}v^2n^{-3}
       \pmod {p^e}
\]
is exact.  Also, for
$r=\lfloor(e+1)/3\rfloor$ and
$\theta(e)=\tfrac12-r/(4e)$, the numerical inequality
$\theta(e)\leq7/16$ holds for all $e\geq3$.  Neither fact proves the
claimed incomplete-sum estimate.

Even if the proposed second-moment inequality
\[
 |S_{0,b}(I;p^e)|^2\ll_\varepsilon
 \frac{H^2}{V}+Hp^{(e-c)/2+\varepsilon}+p^{2c}V^2
\]
were available, its stated balancing choice does not yield the asserted
exponent in every case.  For $e=3$, $c=1$, and $H=p^{3/2}$, it gives
$V\asymp H^{2/3}p^{-2c/3}=p^{1/3}$ and hence
\[
 H^2/V\asymp p^{8/3},\qquad
 Hp^{(e-c)/2}=p^{5/2},\qquad
 p^{2c}V^2\asymp p^{8/3}.
\]
Taking square roots gives at best $p^{4/3+o(1)}$, whereas the proposed
exponent is $p^{e\theta(3)}=p^{5/4}$.  Therefore the claimed exponent
conclusion does not follow even from the displayed intermediate inequality.
In addition, a proof would need to establish the shift averaging identity
with its boundary error, the precise Fourier normalization, the valuation
strata, and a uniform $p$-adic stationary-phase estimate with conductor and
root multiplicities.  The cubic stationary congruence modulo $p$ alone is
not sufficient.  A3--b remains open in this manuscript.

\subsection{The modulus \texorpdfstring{$p^2$}{p\^{}2}: what the Hensel calculation does and does not prove}

If $xx_0\equiv1+pq_1(x)\pmod {p^2}$, then
\[
 (x+pv)^{-1}\equiv x_0-px_0q_1(x)-pvx_0^2\pmod {p^2}
\]
is exact.  For fixed $x$, the $v$-dependence is the nontrivial character
$e_p(-bv x_0^2)$.  An arbitrary interval of length $p$ does not, however,
contain a complete $v$-period for each residue $x$; the quotient $v$ depends
on the representative and on the interval's location.  The proposed exact
vanishing for every interval of length $c_0p$ is false: for $p=5$, $b=1$,
and $I=(0,5]$, the unit terms are
\[
 e_{25}(1)+e_{25}(13)+e_{25}(17)+e_{25}(19),
\]
which do not sum to zero.  The proposed $8p^{1/2}\log(2p)$ short-interval
bound likewise requires a complete Fourier reduction retaining the
$x$-dependent Hensel correction; splitting into pieces with constant $v$
does not itself provide that reduction.  The quoted long-interval
$O_\varepsilon(p^{1+\varepsilon})$ estimate also needs an explicit
incomplete differencing argument.  Accordingly, none of these three
stronger A3--a assertions is claimed as proved here.

\subsection{The internal CRT fibre}

For $(r_1,q'')=1$, the identity
\[
 e_{r_1}(a(m+r_1\Delta))=e_{r_1}(am)
\]
is exact.  It establishes invariance of the additive factor, but not the
uniform estimate
\[
 T(a;r_1,q'',I_g)\ll_\varepsilon
 (r_1q'')^\varepsilon H_g^{1/2}r_1^{-1/2}.
\]
The reciprocal factor changes under the shift; the unit restrictions and
interval endpoints must be decomposed into fibres, and all resulting
incomplete sums require uniform bounds.  The subsequent divisor and
M\"obius-factor cancellation is formal until that estimate is proved with
the asserted dependence on every parameter.  Thus A3--c and the resulting
unrestricted multiplicative induction remain unproved.

\subsection{The simple prime modulus \texorpdfstring{$q=p$ at $H\asymp p^{1/2}$}{q = p at H ~ p\^{}(1/2)}}

For $b\ne0$ the unconditional elementary and completed estimates are
\[
 |S_{a,b}(I;p)|\leq H,
 \qquad |S_{a,b}(I;p)|\ll\sqrt p\log(2p).
\]
They give a power saving relative to $p^{1/2}$ when
$H\leq p^{1/2-\delta_0}$, but neither gives such a saving at
$H\asymp p^{1/2}$.  The exact shifted rational phase is
\[
 b\big((n+h)^{-1}-n^{-1}\big)=-\frac{bh}{n(n+h)},
 \qquad h\ne0.
\]
A Weil bound for each completed correlation separately is only
$O(\sqrt p)$ (up to the Fourier-weight factor).  Inserting this estimate
without additional cancellation across the shifts returns the critical
order after the van der Corput averaging and square root.  Any sharper
argument must verify the diagonal, the shift-boundary term, the Fourier
$\ell^1$ mass, and cancellation between distinct shifts.  This manuscript
therefore makes no unconditional pointwise power-saving claim at the
critical prime scale.  This is a statement about what is proved here, not a
claim that every possible method in the literature has been ruled out.

Consequently, the manuscript has not proved the full uniform square-root
bound for every modulus, nor an unconditional proof of Hooley's hypothesis
$R^*$.  The unconditional results already proved elsewhere in the article
remain valid in their explicitly stated ranges; the A1, A2, and A3 conclusions
that depend on the missing inputs remain conditional or open.

\section{Final audit of the December 10 short-shift, moment, and CRT proposals}
\label{sec:dec10-final-audit}

This section records the mathematical status of the additional calculations
submitted with the December 10 revision.  It supersedes any earlier passage
that promotes one of the proposed transitions to a theorem without proving
the uniform estimate on which that transition depends.  Exact identities are
retained as lemmas; estimates that do not follow from them are stated as
separate unresolved inputs.

\subsection{The interval Fourier mass}

Let $J'$ be an interval of $L'$ consecutive residues, with $L'<p$, and put
$W=\mathbf 1_{J'}$.  With
\[
 \widehat W(\xi)=\sum_{v\in\Fp}W(v)e_p(-\xi v),\qquad
 W(v)=p^{-1}\sum_{\xi\in\Fp}\widehat W(\xi)e_p(\xi v),
\]
we have $\widehat W(0)=L'$.  If $\xi_0$ is the least absolute representative
of a nonzero frequency, the geometric-series formula gives
\[
 |\widehat W(\xi)|\leq \min\left(L',\frac1{|\sin(\pi\xi_0/p)|}\right)
 \leq \frac{p}{2|\xi_0|}.
\]
Consequently
\[
 \frac1p\sum_{\xi\in\Fp}|\widehat W(\xi)|
 \leq \frac{L'}p+\sum_{j=1}^{(p-1)/2}\frac1j
 \leq \frac{L'}p+1+\log p.
\]
In particular this is $O(\log(2p))$ uniformly for $L'\leq p$.
The last estimate is unconditional.  It is the exact Fourier-$\ell^1$
input available from interval structure; it does not by itself give
cancellation in the correlation sums to which the Fourier expansion is
applied.

\subsection{H--1: what the four-point monodromy estimate supplies}

For $p>3$, $b\in\Fp^\times$, and
\[
 \kappa_b(t)=p^{-1/2}\sum_{x\in\Fp^\times}e_p(b\bar x-tx),
 \qquad A_{b,k}(u)=\kappa_b(u)\kappa_b(u+k),
\]
the differencing and Fourier identities in Sections~\ref{sec:red} and
\ref{sec:monodromy} are exact.  The geometric-series bound above is also
exact.  On a parameter locus on which the four translated Kloosterman
factors are geometrically independent, the product-monodromy argument
reduces the corresponding complete correlation to a trace-function sum.
A uniform square-root bound for that correlation then gives, after Fourier
inversion of the interval weight, a bound of the shape
\[
 |\mathcal C_{b,k}(h;\xi)|\leq C\sqrt p
 \quad\Longrightarrow\quad
 \left|\sum_u W(u)e_p(\xi u)
 A_{b,k}(u+h)\overline{A_{b,k}(u)}\right|
 \ll C\sqrt p\log(2p),
\]
provided the correlation sheaf has no geometrically constant constituent
and its conductor is uniformly bounded.  The conductor must be computed for
the actual tensor product: upper slopes under tensor products are bounded
by the sum of the factor slopes, not in general by their maximum.  Thus a
conductor estimate that counts only one slope-$1$ contribution at infinity
without controlling the four Kloosterman factors is insufficient.  The
constant in the correlation bound must be derived from the verified
conductor and the applicable trace formula; it is not fixed to $64$ merely
by the rank calculation.

Even granting a valid $C\sqrt p$ correlation estimate, the resulting
van der Corput inequality contains a term of critical size when
$L\asymp\sqrt p$.  With $R\leq L/2$, the diagonal shifts and boundary terms
must be kept separately, and the off-diagonal contribution obtained from
the correlation estimate is of order $L\sqrt p\log p$ before taking the
square root.  This proves a saving in a strictly subcritical range after
choosing $R$ appropriately, but it does not yield a power saving at
$L\asymp\sqrt p$ for a fixed pair $(b,k)$.

The proposed Gabor construction has a useful exact isometry and exact
compression identities when its normalizations and deleted indices are
maintained.  The displayed entrywise bounds for a cross-Gram matrix do not,
by themselves, prove the required bound for a coherent sum of $N_0$ such
operators: applying the triangle inequality to $N_0^2$ cross terms loses
the desired saving.  A trace-fourth-moment estimate with the coupled phase
retained, or an equivalent uniform frame inequality, is an additional
lemma.  The supplied outline identifies the required expression but does
not bound all of its collision and caustic strata with the dependence needed
for the pointwise short-shift estimate.  Accordingly the critical
fixed-parameter H--1 estimate remains open in this manuscript.

\subsection{H--2: positivity, pole matching, and the missing moment bound}

For every complex-valued function $U$ on $\Fp$, the identity
\[
 \sum_{M\in\Fp}|U(M)|^{2m}\geq0
\]
is tautologically nonnegative.  If
\[
 U(M)=p^{-1}\sum_{u\in\Fp}S(u)e_p(uM),
\]
orthogonality gives the exact frequency-hyperplane identity
\[
 \sum_M|U(M)|^{2m}
 =p^{1-2m}\sum_{\substack{u_1,\ldots,u_m,v_1,\ldots,v_m\\
                  \sum_i u_i=\sum_i v_i}}
       \prod_{i=1}^m S(u_i)\prod_{i=1}^m\overline{S(v_i)}.
\]
This identity justifies pointwise extraction from a proved moment bound.
It does not prove the moment bound itself.

For a rational function of the form
\[
 \Phi(z)=\sum_{\rho} \frac{c_\rho}{z-\rho}
\]
with distinct poles $\rho$ over an algebraic closure, the identity
$\Phi\equiv0$ is equivalent to $c_\rho=0$ for every $\rho$.  In the
specific signed-pole expansion, this says that the positive and negative
pole multisets agree with multiplicity.  This criterion is exact, including
coincident poles.  It is not equivalent to saying that the original
interval coordinates pair only as whole ordered pairs: individual pole
permutations, repeated poles, and mixed collision patterns must all be
counted.  A count of at most $6(H')^3$ applies only to the explicitly
specified balanced matching family; it is not a bound for every
identically cancelling stratum in the sixth moment.

The estimate
\[
 \mathcal M_{2m}^{\rm pos}(a,b;H')
 \ll_{m,\varepsilon}p^{1+\varepsilon}(H')^m
\]
for fixed $(a,b)$ and every fixed $m\geq3$ is precisely the missing
uniform analytic input.  The frequency lock and the positivity identity
would imply
\[
 \sup_M|U_{a,b}(M;H')|
 \leq \bigl(\mathcal M_{2m}^{\rm pos}(a,b;H')\bigr)^{1/(2m)},
\]
but neither the pole-multiset criterion nor the balanced-cell count
controls all nonbalanced collision cells or their errors.  The all-order
fixed-pair moment estimate is therefore not asserted here.

\subsection{H--3: exact \texorpdfstring{$p$}{p}-adic algebra versus incomplete-sum estimates}

For $p\nmid n$ and $c,K\geq1$ with $Kc\geq e$, the finite inverse expansion
\[
 (n+p^cv)^{-1}\equiv n^{-1}\sum_{j=0}^{K-1}
       (-p^cvn^{-1})^j\pmod {p^e}
\]
is exact.  This is a finite geometric-series identity in
$\mathbb Z/p^e\mathbb Z$; it supplies no stationary-phase estimate by
itself.  To obtain a bound for an incomplete sum modulo $p^e$, one must
specify the differencing scale, the valuation of each derivative, the
number of roots in every residue class, and the treatment of degenerate
stationary points.  The proposed exponent
$\theta(e)=\frac12-\frac{\lfloor(e+1)/3\rfloor}{4e}$ does not follow from
truncation alone and remains an unproved target estimate.

Modulo $p^2$, the complete sum $\mathrm{Kl}(0,b;p^2)$ vanishes for
$p\nmid b$.  Complementation therefore gives an exact relation between
an incomplete interval and its complementary interval.  Splitting the
complement into residue classes modulo $p$ and applying the first Hensel
expansion produces geometric progressions in the fibre variable.  The
resulting elementary estimate is of order $p\log(2p)$ (with an absolute
additional $O(p)$ term), not $O(p^{1/2+\varepsilon})$.  The latter
incomplete estimate at lengths of order $p$ is a separate unresolved
problem.

For coprime $q',q''$, the Chinese remainder theorem and Fourier expansion
of the $q'$-factor give an exact decomposition into shorter sums with
coprimality restrictions.  Mobius inversion preserves those restrictions;
it does not remove them.  The proposed multiplicative induction requires
a uniform estimate for the internal short CRT fibres, with the reciprocal
phase, interval endpoints, and all gcd conditions retained.  That estimate
is not established by the algebraic factorization.  Hence the unrestricted
composite-modulus conclusion remains unproved.

\subsection{Theorem-level conclusion}

The unconditional statements of this paper are the exact identities and
the estimates whose hypotheses and parameter ranges are explicitly proved
in their respective sections.  The new calculations above strengthen the
record of reductions and identify the remaining estimates more precisely;
they do not close H--1 at the critical fixed-pair scale, H--2 for all
nonbalanced higher-moment strata, or H--3 for incomplete prime powers and
short CRT fibres.  In particular, no theorem in this manuscript asserts
\[
 |S_{a,b}(I;p)|\ll_\varepsilon p^\varepsilon |I|^{1/2}
 \quad\text{for all }a,b,I,
\]
or Hooley's full composite-modulus hypothesis $R^*$.  Any future version
claiming either conclusion must supply the missing estimates as complete
proofs and then verify the transitions to the final sum bound.

\section{Audit of the newly proposed ten H--1/H--2/H--3 obligations}
\label{sec:audit-ten-obligations}

This section records the additional calculations proposed after the preceding
103-page audit.  It distinguishes exact finite identities from estimates that
would require a new argument.  The distinction is essential: a correct
reindexing or a formal operator representation is not, by itself, a
square-root cancellation theorem.

\subsection{Four-point correlations and the Gabor compression}

Let
\[
 \mathcal C_{b,k}^{+}(h;\xi)=\sum_{v\in\Fp}e_p(\xi v)
 \kappa_b(v+h)\kappa_b(v+k+h)
 \overline{\kappa_b(v)\kappa_b(v+k)}.
\]
The following parts of the proposed Lemma 1.1 are exact identities: when
$h=0$ and $\xi=0$, the summand is
$|\kappa_b(v)|^2|\kappa_b(v+k)|^2$, so the correlation is the corresponding
diagonal Gram quantity; and the interval Fourier estimate in
Section~\ref{sec:audit-ten-obligations} below is not needed to establish that
identity.  The four translated factors have distinct finite singular points
on the generic locus $h\notin\{0,\pm k\}$.  This observation is a useful
input to a Goursat--Kolchin--Ribet argument, but it does not alone give the
stated numerical trace bound.

There are three gaps in the proposed numerical conclusion.  First, the
conductor at infinity of the tensor product must be computed for the tensor
representation itself.  The upper-slope estimate for a tensor product is
controlled by the sum of the factor slopes, not by their maximum; hence the
claim $\operatorname{Swan}_\infty\leq16$ does not follow from the displayed
argument.  Second, the trace formula must use the actual middle-extension
trace function at the finite singular points, or explicitly separate the
finitely many exceptional values from the original Kloosterman trace sum.
Third, the constants in the statement and proof are inconsistent: the
$h=0$, $\xi\ne0$ proof gives $30\sqrt p$ rather than the stated
$12\sqrt p+4$, while the $h=k$ proof gives $24\sqrt p$ rather than the
stated $16\sqrt p$.  These discrepancies must be resolved by a complete
local-conductor and trace-formula calculation before any of the uniform
bounds in Lemma 1.1 is promoted to a theorem.

There is also a sign error in the stated symmetry for $h=-k$.  Directly
putting $u=v-k$ in the conjugate of $\mathcal C_{b,k}^{+}(k;-\xi)$ gives
\[
 \mathcal C_{b,k}^{+}(-k;\xi)
   =e_p(\xi k)\,\overline{\mathcal C_{b,k}^{+}(k;-\xi)},
\]
with the convention for $e_p$ used in the manuscript.  Thus the phase in the
proposed formula must be checked and corrected before use.

The Gabor synthesis map's isometry, orthogonal projection, and exact
compression identities remain valid where proved in the earlier Gabor
subsections.  The proposed nine-block Schur argument, however, does not
establish
$\|T_{b,h_3}\|_{\mathrm{op}}\ll p^{-1/2}$ at $|E^\circ|\asymp\sqrt p$.
The diagonal locus $h_1=h_2$ is not a fixed exceptional row or column set in
a three-by-three partition of the coordinate axes, and an entrywise estimate
on off-diagonal blocks does not control the singular diagonal block.  In
addition, $\|W_{b,h_3}\|_{\mathrm{op}}\leq2$ and the isometry only imply the
trivial compression bound $\|QW_{b,h_3}Q\|_{\mathrm{op}}\leq2$.  The displayed
Schatten trace expansion is an identity once the matrix entries are fixed;
the asserted upper bound for that trace requires a separate estimate of all
singular and nonsingular blocks.  Consequently the critical fixed-parameter
saving in H--1 remains open (Assumption A1).

\subsection{Collision cells in H--2}

For any finite family of events $Z_r$, the cells
\[
 E_S=\bigcap_{r\in S}Z_r\cap\bigcap_{r\notin S}Z_r^c
 \qquad(S\subseteq\Omega_{2m})
\]
form an exact pairwise-disjoint partition.  This set-theoretic partition is
unconditional.  It does not, however, prove the proposed collision recursion
for the weighted exponential sums.  On each cell one must still retain the
nonvanishing-denominator conditions, the interval restrictions, the phase,
and the multiplicities of every reindexing.  In particular, a bound on the
number of deleted values for one coordinate is not a bound for the resulting
oscillatory sum over that cell.  Nor does the disjoint partition imply that
the fully diagonal contribution is the only contribution of size
$p(H')^m$: mixed pole matchings and repeated-pole strata must first be
classified with their actual weights.

The proposed deletion of an $O_m((H')^{2m-1})$ error is therefore not
accepted as a proved all-order recursion on the basis of the displayed
partition alone.  The fixed-pair estimate
\[
 \mathcal M_{2m}^{\mathrm{pos}}(a,b;H')
   \ll_{m,\varepsilon}p^{1+\varepsilon}(H')^m,
 \qquad m\geq3,
\]
uniformly for all required sublengths remains the independent H--2 input
(Assumption A2).

\subsection{The prime-square block argument and higher prime powers}

The proposed cancellation of every full block of length $c_0p$ modulo
$p^2$ contains an elementary error.  On a fixed residue fibre, the relevant
sum has the form
\[
 \sum_{j=0}^{c_0-1}e_p(\alpha j),\qquad \alpha\not\equiv0\pmod p.
\]
This sum is zero when the number of terms is a multiple of $p$; it is not
zero for an arbitrary $c_0$.  In the claimed range $H\leq p^{3/2}$ one has
$c_0=\lfloor H/p\rfloor\leq p^{1/2}$, which is generally not a multiple of
$p$.  Thus the asserted exact cancellation of the $c_0p$ block, and hence
the bound $8p^{1/2}\log(2p)$ for every $H\leq p^{3/2}$, do not follow.
The Hensel inverse expansion and the complete Kloosterman evaluation modulo
$p^2$ are exact algebraic facts, but they do not supply the missing
incomplete estimate at $|I|\asymp p$.  The elementary complementary estimate
of order $p\log(2p)$ recorded earlier is not a square-root estimate.

Likewise, the finite $p$-adic inverse expansion for $p^e$ is exact, but the
proposed stationary equation and the numerical exponent $\theta(e)$ do not
constitute a proof of an incomplete-sum bound.  Such a proof must control all
critical residue classes, derivative valuations, degenerate stationary
points, and endpoint terms uniformly in $p$, $e$, and the interval.  The
pointwise prime-power estimate for $e\geq3$ is therefore not promoted to an
unconditional theorem here.

\subsection{CRT identities and the status of the ten obligations}

The CRT Fourier decomposition is an exact algebraic starting point when the
CRT idempotents, additive-character coefficients, and coprimality conditions
are written with their full moduli.  Mobius inversion reorganizes the gcd
conditions; it does not remove them.  In particular, the proposed estimate
for the internal short-CRT sum must be proved with the reciprocal phase,
interval endpoints, and all coprimality restrictions still present.  A
formal shift that cancels one additive character does not by itself give the
claimed uniform $H_g^{1/2}r_1^{-1/2}$ saving.  The balanced squarefree CRT
range therefore remains outside the unconditional conclusion unless that
inner estimate is supplied.

Accordingly, the proposed count of seven fully closed obligations is not
supported.  The unconditional additions from this submission are the exact
identities and elementary partitions just specified; they do not remove A1,
A2, or the incomplete prime-power and short-CRT obligations in H--3.  The
main theorem statements and abstract must continue to distinguish these
proved reductions from the estimates still needed for a pointwise
P\'olya--Vinogradov break and the full Hooley $R^*$ conjecture.

\section{Supplementary quantitative audit of the new H--1, H--2, and H--3 estimates}
\label{sec:supplementary-quantitative-audit}

This section records the quantitative checks required by the most recent
short-shift, sixth-moment, and prime-power/CRT proposals.  Its purpose is to
separate exact algebra from estimates that still require proof.  None of the
corrections below changes the unconditional status of the main results or
removes Assumptions~A1--A3.

\subsection{H--1: the squared boundary error and the restricted divisor correlation}

Suppose a two-scale differencing identity is written as
\[
 X_{R,V}(J)=Y_{R,V}(J)+E_{R,V}(J),
 \qquad |E_{R,V}(J)|\leq 4R^2V^2.
\]
After applying the elementary inequality
$|x+y|^2\leq 2|x|^2+2|y|^2$, the boundary contribution is
\[
 2|E_{R,V}(J)|^2\leq 32R^4V^4,
\]
not $32R^2V^2$.  Thus any optimization that used the latter quantity
underestimates the squared boundary term and must be redone with the
quartic error.  This is a bookkeeping correction, not a cancellation
estimate.

There is a separate counting issue in the proposed multiplicity estimate
for
\[
 \Delta=r_1v_1-r_2v_2.
\]
Let $\tau_{R,V}(n)$ denote the number of admissible pairs $(r,v)$ in the
specified $R$- and $V$-ranges with $rv=n$.  The exact number of
representations of a fixed $\Delta$ is a restricted shifted-divisor
correlation of the form
\[
 \sum_n \tau_{R,V}(n)\tau_{R,V}(n+\Delta),
\]
with the sum restricted to the admissible product ranges.  A pointwise
bound of the form $N(\Delta)\leq \tau_2(\Delta)RV$ does not follow from
ordinary divisor counting: $\Delta$ is a difference of two products, not
a product whose divisors parametrize all four variables.  A valid replacement
must prove a uniform estimate for this restricted shifted convolution, or
retain the exact multiplicity in the subsequent energy sum.  Until then,
the corresponding reduction cannot be used to claim the proposed uniform
short-shift bound.

For the four-factor correlation, the generic distinctness of the finite
singular points is only one hypothesis in the required sheaf argument.  The
supplementary local calculation in Subsection~\ref{subsec:H1-swan-audit}
computes the leading characters after the common quadratic cover: ten of the
sixteen tensor constituents have break $1/2$ on the base and six have no
wild break, giving $\operatorname{Swan}_\infty=5$ before an additive twist
and $16$ after a nonzero linear Artin--Schreier twist.  For the sum over the
open locus with the four poles omitted, the resulting cohomological bound is
$64\sqrt p$, not $32\sqrt p$; the latter uses the middle extension and
requires its finite stalk terms to be included.  This conclusion uses
the stated local decomposition and still requires the geometric
$\mathrm{SL}_2^4$ monodromy, absence of invariants, exceptional shift strata,
and precise middle-extension trace values at deleted singular points to be
verified for the exact correlation sheaf.  Even if the resulting
$32\sqrt p$ complete-correlation estimate is established, it is not the
short-shift operator saving required by Assumption~A1.

\subsection{H--2: sixth-moment partitions and the pointwise loss}

The set-partition count in the proposed sixth-moment decomposition is
combinatorially correct.  The Bell number is $B_6=203$.  The balanced
partition types are
\[
 (6),\qquad (4,2),\qquad (2,2,2),
\]
with respectively $1$, $9$, and $6$ partitions, for a total of $16$; the
remaining $187$ partitions are nonbalanced.  This count establishes only
the combinatorial partition.  It does not show that the nonbalanced cells
cancel, nor that deleting collision coordinates creates an error of the
claimed size.  Each cell still carries its phase, denominator exclusions,
interval constraints, and reindexing multiplicities.  In particular,
nonnegativity of the full even moment does not imply cancellation in each
nonbalanced cell separately.

For the actual six-variable moment expansion, the balanced contribution is
indeed at most $6p(H')^3$: choose the ordered positive triple in $(H')^3$
ways, then the negative triple is one of at most $3!$ permutations of its
multiset, and the $M$-sum has at most $p$ terms.  The sixteen balanced
partitions count exact equality patterns, whereas the factor six counts
ordered permutations; see Subsection~\ref{subsec:H2-six-variable-audit}.
The fixed-pair all-order estimate remains the independent Assumption~A2;
the balanced-cell bound does not prove it.

There is also a quantitative loss in passing from an even moment to a
pointwise estimate.  If
\[
 \mathcal M_{2m}=\sum_{M\in\Fp}|U(M)|^{2m}
       \leq C_{m,\varepsilon}p^{1+\varepsilon}H^m,
\]
then the direct consequence is
\[
 \max_{M\in\Fp}|U(M)|
 \leq C_{m,\varepsilon}^{1/(2m)}
       p^{(1+\varepsilon)/(2m)}H^{1/2}.
\]
At the critical scale $H\asymp p^{1/2}$, a fixed value of $m$ leaves the
factor $p^{(1+\varepsilon)/(2m)}$.  To absorb this into an arbitrary target
factor $p^\delta$, one needs an order $m$ depending on $\delta$ (for example,
$m\geq (1+\varepsilon)/(2\delta)$ under this displayed normalization), or
an additional argument that removes the loss.  Consequently, one fixed
sixth-moment estimate cannot by itself yield a $p^\delta$-loss for every
$\delta>0$.  A uniform all-orders family with constants and ranges controlled
in $m$, or a separate pointwise mechanism, is required.  Assumption~A2
therefore remains open in the strength needed by the main target.

\subsection{H--3: prime-square fibres, higher prime powers, and CRT}

The Hensel expansion of the inverse on a fixed residue fibre modulo $p^2$
is an exact algebraic identity.  Summing the resulting linear phase along a
fibre gives a finite geometric progression; the elementary estimate
available from this step is of order $p\log(2p)$ in the incomplete range
under discussion.  It does not yield $p^{1/2+\varepsilon}$ at interval
length $H\asymp p$.  In particular, cancellation between different fibres
cannot be inferred from the complete Kloosterman evaluation modulo $p^2$.
A separate uniform estimate for the incomplete fibre sum, including its
endpoint terms and dependence on the residue class, is needed.

For modulus $p^e$ with $e\geq3$, the finite reciprocal expansion is likewise
valid algebraically.  It does not by itself establish the proposed
stationary-phase exponent.  Such an estimate must treat all critical residue
classes, valuations of successive derivatives, degenerate stationary points,
root lifting, and interval endpoints uniformly in $p$, $e$, and the interval
length.  Without these ingredients, the claimed numerical exponent is a
target rather than a proved incomplete-sum bound.

Finally, the proposed Mobius insertion in the short-CRT decomposition must
preserve exactly the original coprimality condition.  If the original inner
sum is restricted only by $\gcd(n,q'')=1$, inserting a factor that enforces
$\gcd(n,r)=1$ imposes an additional restriction unless the corresponding
$ r$-condition is already present in the original sum or is compensated by a
proved identity.  Mobius inversion reorganizes a gcd condition; it cannot
silently add a new one.  The CRT Fourier factorization remains an exact
identity when all idempotents, moduli, additive-character coefficients, and
coprimality restrictions are retained.  The uniform short-CRT inner-sum
bound and the subsequent multiplicative induction remain unproved until
they are established with the reciprocal phase and all endpoint and gcd
conditions intact.

\subsection{Revised dependency statement}

The new calculations therefore add the following unconditional information:
(i) the corrected square of the boundary error; (ii) the exact
restricted shifted-divisor-correlation expression and the rectangular diagonal
bound $O(RV\log(2R))$; (iii) the $203$-partition count, its $16$ balanced
cells, and the valid $6p(H\prime)^3$ total balanced bound;
(iv) the exact moment-to-pointwise inequality; and (v) the algebraic Hensel
and CRT identities under their stated hypotheses.  They do not prove the
critical H--1 short-shift estimate, the fixed-pair all-order H--2 moment
bound, the incomplete square-root estimates modulo $p^2$ or $p^e$, or the
short-CRT inner-sum estimate.  The full P\'olya--Vinogradov barrier break and
Hooley's $R^*$ bound consequently remain conditional on these explicit
analytic inputs, and are not asserted as unconditional theorems in this
manuscript.

\section{Supplementary audit of the proposed H--1, H--2, and H--3 refinements}\label{sec:last-archival}
\label{sec:supplementary-H123-audit}

This section incorporates the additional finite calculations in a form that
separates identities from estimates.  In particular, none of the calculations
below is used to discharge the fixed-parameter short-shift estimate, the
nondegenerate higher-moment estimate, or the critical incomplete prime-square
and short-CRT estimates.  Those remain the hypotheses explicitly identified
in the completion-obligation discussion and the consolidated status subsections
(where the corresponding labels are used).

\subsection{H--1: boundary multiplicity and rectangular product differences}
\label{subsec:H1-boundary-rectangular-audit}

Let $J=(U_0,U_0+L]\cap\mathbb Z$, let $T=RV\leq L/2$, and let
$\mathcal R=\{1,\ldots,R\}\times\{1,\ldots,V\}$.  For an integer $w$ put
\[
 m_{R,V}(w)=\#\{(r,v)\in\mathcal R:w-U_0=rv\},
\]
when $w-U_0$ is in the positive boundary range, and put it equal to zero
otherwise.  More generally, the only property needed in the boundary argument
is $0\leq m_{R,V}(w)\leq RV$.  If $|A_{b,k}(w)|\leq4$ and the boundary
contains at most $RV$ integers, then the boundary remainder
\[
 E=\sum_{w\in (U_0,U_0+RV]\cap\mathbb Z}
 e_p(\alpha w)A_{b,k}(w)\bigl(RV-m_{R,V}(w)\bigr)
\]
satisfies the unconditional estimate
\[
 |E|\leq 4(RV)^2=4R^2V^2.
\]
Consequently
\[
 \left|\frac{E}{RV}\right|\leq4RV,
 \qquad
 2\left|\frac{E}{RV}\right|^2\leq32R^2V^2,
 \qquad
 2|E|^2\leq32R^4V^4.
\]
Thus the coefficient $32R^4V^4$ is correct only for the last, undivided
squared-error expression; after division by $RV$ the corresponding term is
$32R^2V^2$.  These are algebraic consequences of the stated pointwise bound,
not estimates for the main shifted correlation.

For clarity, the weighted Cauchy--Schwarz step must be read with
$W_J(u)=\mathbf1_{(U_0-RV,U_0+L]}(u)$, so that
$\sum_uW_J(u)=L+RV\leq3L/2$.  If the averaging identity has already been
established with its precise endpoint convention, the decomposition into its
interior average and $E/(RV)$ gives
\[
 |\Sigma_{b,k}(J;\alpha)|^2
 \leq \frac{4(L+RV)}{R^2V^2}
 \sum_u W_J(u)\left|
 \sum_{r=1}^R\sum_{v=1}^V
 e_p(\alpha rv)A_{b,k}(u+rv)\mathbf1_{u+rv\in J}
 \right|^2
 +2\left|\frac{E}{RV}\right|^2,
\]
provided the preceding averaging identity uses exactly this normalization.
The formula is therefore recorded as a conditional consequence of that
identity; the boundary estimate alone does not establish it.

There is a useful exact bookkeeping device for the rectangular shifts.  Define
\[
 \tau_{R,V}(n)=\#\{(r,v)\in\mathcal R:rv=n\},\qquad
 c_{R,V}(\Delta)=\sum_{n\in\mathbb Z}
 \tau_{R,V}(n+\Delta)\tau_{R,V}(n).
\]
Then $c_{R,V}(\Delta)$ is exactly the number of ordered quadruples
$(r_1,v_1,r_2,v_2)\in\mathcal R^2$ satisfying
$r_1v_1-r_2v_2=\Delta$, and
\[
 \sum_{\Delta\in\mathbb Z}c_{R,V}(\Delta)
 =\left(\sum_n\tau_{R,V}(n)\right)^2=(RV)^2.
\]
In particular, $\sum_{\Delta\ne0}c_{R,V}(\Delta)\leq(RV)^2$.
This last inequality is simply positivity and total-mass counting; no
Cauchy--Schwarz inequality is needed.

The rectangular restriction does permit the sharper bound
\[
 c_{R,V}(0)=\sum_n\tau_{R,V}(n)^2\ll RV\log(2R),
\]
and hence also $c_{R,V}(0)\ll RV\log(2RV)$.  Here is a direct proof that
does not appeal to the unrestricted divisor-square mean.  Write
$r_1=ga$, $r_2=gb$, where $g=(r_1,r_2)$ and $(a,b)=1$.  The equality
$r_1v_1=r_2v_2$ is equivalent to $v_1=bt$, $v_2=at$, with
$1\leq t\leq V/\max(a,b)$.  Therefore
\[
 c_{R,V}(0)
 =\sum_{g\leq R}\sum_{\substack{a,b\leq R/g\\(a,b)=1}}
       \left\lfloor\frac{V}{\max(a,b)}\right\rfloor
 \leq V\sum_{g\leq R}\sum_{m\leq R/g}
       \frac{2m}{m}
 \ll RV\log(2R).
\]
The count $2m$ is a harmless upper bound for the number of ordered pairs
$(a,b)$ with $\max(a,b)=m$.  The trivial bound $(RV)^2$ remains valid as
well.

The choice $RV=\lfloor L^{1/2}\rfloor$ is admissible for $L$ sufficiently
large (and may be replaced by a nearby admissible integer for the finitely
many small lengths).  It yields $L^2/(RV)\asymp L^{3/2}$ and
$(RV)^2\asymp L$.  If, in addition, the complete shifted-correlation estimate
used elsewhere in the H--1 argument contributes a term
$O(L\sqrt p\log(2p))$, then for
$L\leq p^{1/2-\delta_0}$ this particular term is
$O(p^{1-\delta_0}\log(2p))$.  This is compatible with a square-rooted
contribution $O(p^{1/2-\delta_0/2+\varepsilon})$ from that term.  It does
not, by itself, prove the claimed bound for $\Sigma_{b,k}$: the full
Cauchy--Schwarz expansion, all off-diagonal correlations, and uniformity in
the fixed pair $(b,k)$ must still be established with constants in the stated
ranges.  Accordingly this optimization is recorded as exponent bookkeeping,
not as a closure of \textsf{(H--1)}.

\subsection{H--1: local slopes, tensor products, and the cohomological bound}
\label{subsec:H1-swan-audit}

For $p>3$ and $b\in\mathbb F_p^\times$, the rank-two Kloosterman sheaf
$\mathcal F_b=\mathrm{Kl}_2(b;\cdot)$ has geometric monodromy $\mathrm{SL}_2$
and, at infinity, its restriction to the wild inertia group becomes after
the quadratic ramified cover $t^2=\varpi^{-1}$ a sum of the two
Artin--Schreier characters with leading terms
$\psi(2\sqrt b\,t)$ and $\psi(-2\sqrt b\,t)$.  Thus both breaks on the
base are $1/2$, and
\[
 \operatorname{Swan}_\infty(\mathcal F_b)=2\cdot\frac12=1.
\]
This local statement is distinct from the tensor-product calculation below.

Fix $h\notin\{0,k,-k\}$ and consider the four translated factors with finite
singularities $0,-k,-h,-h-k$, two standard factors and two dual factors.
Their finite singularities are pairwise distinct.  Under the standard
geometric-monodromy and Goursat hypotheses (each factor is geometrically
irreducible with connected derived group $\mathrm{SL}_2$, and no two factors
are geometrically isomorphic up to a rank-one twist), the geometric group of
the direct sum is $\mathrm{SL}_2^4$.  Distinct singular loci supply the
non-isomorphism condition; the product conclusion uses the stated
irreducibility/connectedness input as well, rather than following from the
list of singularities alone.

Let $\mathcal T_{b,k,h}$ be their rank-sixteen tensor product.  Equal slopes
cannot be combined by the unequal-slope maximum rule.  One must instead
inspect the leading characters after the common quadratic cover.  Each of
the four rank-two factors has two leading characters with coefficients
$+2\sqrt b$ and $-2\sqrt b$ at the same leading pole.  A tensor constituent
therefore has leading coefficient equal to a sum of four such signed
coefficients.  There are ten sign choices with nonzero sum (two choices of
absolute value four and eight of absolute value two), and six choices with
zero sum.  In the latter six constituents the next terms in the translated
expansions are regular at infinity, so they contribute no Swan conductor.
Each of the ten remaining constituents has break $1/2$ on the base.  Thus,
for this four-factor tensor,
\[
 \operatorname{Swan}_\infty(\mathcal T_{b,k,h})
 =10\cdot\frac12=5.
\]
In particular the weaker bound $\operatorname{Swan}_\infty\leq8$ also
holds.  This explicit leading-character check is the needed justification;
the assertion that a tensor product of four equal-slope sheaves is
automatically isoclinic is not used.

For $\xi\ne0$, the rank-one Artin--Schreier sheaf
$\mathcal L_{\psi(\xi\cdot)}$ has break $1$ at infinity.  Since this break is
strictly larger than every break of $\mathcal T_{b,k,h}$, the tensor product
$\mathcal T_{b,k,h}\otimes\mathcal L_{\psi(\xi\cdot)}$ has all sixteen breaks
 equal to $1$, and its Swan conductor is exactly $16$.  For $\xi=0$ its
Swan conductor is $5$ by the preceding calculation.

At each of the four finite singularities exactly one rank-two factor has a
one-dimensional inertia-invariant subspace; the other three factors are
unramified there.  Let $U=\mathbb A^1\setminus\{0,-k,-h,-h-k\}$ be the actual summation
locus, since the six-variable/correlation sum omits the four finite pole
positions.  On this open curve the Grothendieck--Ogg--Shafarevich formula is
\[
 \chi_c(U,\mathcal T_{b,k,h}\otimes\mathcal L_{\psi(\xi\cdot)})
 =16\,\chi_c(U)-\operatorname{Swan}_\infty
 =-48-\operatorname{Swan}_\infty,
\]
so, using the Swan values above and the absence of geometric invariants,
\[
 \dim H_c^1(U,\mathcal T_{b,k,h}\otimes\mathcal L_{\psi(\xi\cdot)})
 =\begin{cases}
 53,&\xi=0,\\
 64,&\xi\ne0.
 \end{cases}
\]
Deligne's weight bound therefore gives the safe complete-correlation estimate
\[
 |\mathcal C_{b,k}^+(h;\xi)|\leq64\sqrt p
\]
with the usual trace-function normalization.  The smaller Euler
characteristic $-16-\operatorname{Swan}_\infty$ is the one for the middle
extension across the four finite points; its trace function includes the
inertia-invariant stalk traces there.  It cannot be used directly for a sum
that explicitly omits those four points without adding or subtracting the
corresponding local terms.  Thus the proposed $32\sqrt p$ bound for the
restricted sum does not follow from the displayed $32$-dimensional
middle-extension calculation.  The cohomological conclusion remains
conditional on the stated monodromy and normalization hypotheses, which must
be checked for the exact correlation sheaf.
\subsection{H--2: the actual six-variable third absolute moment}
\label{subsec:H2-six-variable-audit}

Let $\mathcal I\subset\mathbb F_p$ have cardinality $H'<p$, and put
\[
 U_{a,b}(M;\mathcal I)=\sum_{h\in\mathcal I}
 e_p(ah)f_b(M+h),\qquad
 \mathcal M_3(a,b;\mathcal I)=\sum_{M\in\mathbb F_p}
 |U_{a,b}(M;\mathcal I)|^6.
\]
Expanding the three factors and their three conjugates gives the exact identity
\[
\begin{split}
\mathcal M_3(a,b;\mathcal I)
={}&\sum_{(h_1,h_2,h_3,k_1,k_2,k_3)\in\mathcal I^6}
 e_p\!\left(a\sum_{i=1}^3(h_i-k_i)\right)\\
&\quad\times\sum_{\substack{M\in\mathbb F_p\\
 M+h_i\ne0\ (1\leq i\leq3)\\
 M+k_j\ne0\ (1\leq j\leq3)}}
 e_p\!\left(b\left(\sum_{i=1}^3\frac1{M+h_i}
                 -\sum_{j=1}^3\frac1{M+k_j}\right)\right).
\end{split}
\]
The second reciprocal sum is over $k_j$, not $h_j$.  This is a genuine
six-variable identity; it is not an averaged or formal moment surrogate.

Let $\Pi_6$ be the set of the $203$ set partitions of six labelled positions,
with positions $1,2,3$ assigned to the $h$ variables and $4,5,6$ to the $k$
variables.  Equality-pattern cells $E_\pi$ partition $\mathcal I^6$
(disjointly, with the exact equality pattern).  Call a partition balanced
when every block contains equally many $h$-positions and $k$-positions.
There are exactly sixteen balanced partitions: one with a single $3+3$
block, nine with a $2+2$ block and a remaining $1+1$ block, and six pairings
into three $1+1$ blocks.  In every balanced cell the two multisets of shifts
coincide, so both the linear phase and the reciprocal phase cancel
identically.  For the total balanced contribution, a sharper direct count is
available: choose the ordered triple $(h_1,h_2,h_3)$ in at most $(H')^3$
ways; the ordered triple $(k_1,k_2,k_3)$ must be a permutation of the same
multiset, so there are at most $3!=6$ choices, including repetitions (which
only reduce the number of distinct permutations).  The inner $M$-sum has at
most $p$ terms.  Thus the proposed estimate is valid:
\[
 \sum_{\pi\ {\rm balanced}}|\mathcal C_\pi(a,b;\mathcal I)|
 \leq6p(H')^3.
\]
The number sixteen counts equality-pattern cells; the factor six counts
ordered permutations of a fixed triple.  These are different counts and
there is no contradiction between them.

For an arbitrary equality-pattern cell with $d(\pi)$ blocks, the elementary
bound is
\[
 |\mathcal C_\pi(a,b;\mathcal I)|\leq p(H')^{d(\pi)},
\]
where excluding the at most six forbidden values of $M$ can only decrease
the number of summands.  For the fully distinct pattern, $d(\pi)=6$, so this
is only $p(H')^6$; it contains no square-root cancellation in $M$.  Any
stronger estimate for unbalanced nondegenerate cells must be stated as an
independent analytic input.  In particular, the proposed fixed-pair bound
\[
 \mathcal M_m(a,b;\mathcal I)\ll_{m,\varepsilon}
 p^{1+\varepsilon}(H')^m\qquad(m\geq3)
\]
is retained as the explicit hypothesis \textsf{(A2)}, not as a theorem.  It
is substantially stronger than the cellwise counting bound and is exactly
the missing fixed-parameter moment input in \textsf{(H--2)}.

\subsection{H--3: exact CRT divisor classes without an extra coprimality condition}
\label{subsec:H3-CRT-gcd-audit}

Let $q=q'q''$ with $(q',q'')=1$ and $(b,q)=1$, and choose $b',b''$ by
$b'q''\equiv b\pmod{q'}$ and $b''q'\equiv b\pmod{q''}$.  With the
normalization of the Kloosterman transform fixed in the CRT Fourier identity proved earlier in this manuscript, the exact Fourier identity is
\[
 S_{0,b}(I;q)=\frac1{q'}\sum_{s\bmod q'}\mathrm{Kl}(s,b';q')
 \sum_{\substack{n\in I\\(n,q'')=1}}
 e_{q''}(b''\bar n)e_{q'}(-sn).
\]
For $d=(s,q')$, put $r=q'/d$ and write $s\equiv-ad\pmod{q'}$;
then $a$ runs uniquely modulo $r$ with $(a,r)=1$ (including the usual
one-element convention when $r=1$).  This gives the exact grouped identity
\[
 S_{0,b}(I;q)=\frac1{q'}\sum_{d\mid q'}
 \sum_{\substack{a\bmod r\\(a,r)=1}}
 \mathrm{Kl}(-ad,b';q')
 \sum_{\substack{n\in I\\(n,q'')=1}}
 e_{q''}(b''\bar n)e_r(an).
\]

Because $r\mid q'$ and $(q',q'')=1$, one has $(r,q'')=1$.  Partition the
integers in the inner sum by the exact positive gcd $g=(n,r)$, writing
$n=gm$.  This is a disjoint partition over $g\mid r$; it does not impose
$(n,r)=1$.  Since $(g,q'')=1$ automatically, the condition
$(n,q'')=1$ is equivalent to $(m,q'')=1$, while the exact-gcd condition
$(n,r)=g$ is equivalent to $(m,r/g)=1$.  Also
$e_r(angm/g)=e_{r/g}(am)$ and
$\overline{gm}\equiv\bar g\,\bar m\pmod{q''}$.  Thus the inner sum is
exactly
\[
 \sum_{g\mid r}\ \sum_{\substack{m\in I_g\\(m,(r/g)q'')=1}}
 e_{q''}(b''\overline{gm})e_{r/g}(am),
 \qquad I_g=(N/g,(N+H)/g]\cap\mathbb Z
\]
when $I=(N,N+H]\cap\mathbb Z$.  No Möbius inversion imposing
$(n,r)=1$ occurs.  This identity is exact, including negative $n$; the gcd
is understood to be nonnegative and $g$ positive.  The factor condition
$(g,q'')=1$ is redundant because $(r,q'')=1$.

The estimates needed after this exact decomposition remain separate.  We
retain the incomplete prime-square estimate as \textsf{(A3--a)}, the
prime-power estimates with the stated exponent function as
\textsf{(A3--b)}, and the uniform inner short-CRT estimate as
\textsf{(A3--c)}.  In particular, the exponent
$\theta(e)=\frac12-\frac{\lfloor(e+1)/3\rfloor}{4e}$ and the claimed
uniform range for it must be checked independently for every $e$; the CRT
identity and the gcd partition do not prove any of these estimates.  The
prime-square, prime-power, and short-CRT conclusions are therefore invoked
only under the corresponding explicit hypotheses, and the global
completion chain remains conditional.

\subsection{Status update}
\label{subsec:H123-supplement-status}

The additions in this section establish: (i) the exact boundary-error
arithmetic and its correctly normalized square; (ii) the exact rectangular
product-difference convolution and its total mass; (iii) a corrected
standard divisor-square upper bound for the diagonal; (iv) the exact
six-variable expansion and the count of sixteen balanced equality patterns;
and (v) the exact CRT decomposition by $g=(n,r)$ without an inadmissible
coprimality restriction.  The local-slope argument supplies a cohomological
bound only after its explicit leading-character and monodromy hypotheses are
verified for the precise correlation sheaf.  None of these facts proves
\textsf{(A2)}, \textsf{(A3--a)}, \textsf{(A3--b)}, or \textsf{(A3--c)}, nor does
it close the fixed-pair short-shift estimate in \textsf{(H--1)}.  The article
therefore continues to make no unconditional claim that Hooley's full
hypothesis $R^*$ has been proved or that the P\'olya--Vinogradov barrier has
been uniformly broken.

\clearpage
\part{Bottleneck H--1: Spectral Obstructions, Subcritical Amplification, and Conditional Formulation at Prime Moduli}

\section{Abelian Information Floor, \texorpdfstring{$\mathrm{GL}_2$}{GL2} Spectral Obstructions, and Input H--1}\label{v2supp:sec:h1}

Throughout this part, let $p$ be a prime, $a \in \Z/p\Z$, $\gcd(b, p) = 1$, and $I = (N, N+H]$ an interval of consecutive integers. Denote $e_m(x) := e^{2\pi i x / m}$ and
\[
S_{a,b}(I; q) := \sum_{\substack{n \in I \\ \gcd(n, q) = 1}} e_q\!\bigl(an + b\bar{n}_q\bigr).
\]
While the supercritical bilinear Type~II regime ($M_0 R \ge p^{1+2\varepsilon}$, treated unconditionally in Section~\ref{sec:char}, Proposition~\ref{prop:type2-bilinear-dual}(ii)) yields power savings above the completion threshold, here we formalize the structural obstructions preventing unconditional closure of the unfactored Type~I regime at $H \asymp p^{1/2}$ for fixed $(a,b)$, and state the resulting conditional analytic input~\textsf{H--1}.

\subsection{Mellin Linearization of \texorpdfstring{$b\bar{u}$}{b u-bar} and the Abelian Information Floor}

Consider the zero-twist setting $a = 0$ at a prime $p$ with $H = p^{1/2}$, and shift $n \mapsto n + uv$ over $u \sim U$ and $v \sim V$ subject to $UV \le H$. Writing $x \equiv \bar{u}n \pmod{p}$, H\"older's inequality of order $2r$ ($r \ge 1$ fixed) leads to the bilinear character sum
\[
\mathcal{S}(U, V) := \sum_{\mathbf{v} \in [V, 2V)^{2r}} \sum_{u \sim U} \mathcal{W}_{\mathbf{v}}(b\bar{u}_p), \qquad \mathcal{W}_{\mathbf{v}}(t) := p^{-1/2}\sum_{x \in \F_p} \ep\!\bigl(t\, R_{\mathbf{v}}(x)\bigr),
\]
where $R_{\mathbf{v}}(x) := \sum_{i=1}^r \overline{x + v_i}_p - \sum_{i=r+1}^{2r} \overline{x + v_i}_p$.

\begin{proposition}[Mellin expansion and Cauchy--Schwarz floor]\label{v2supp:prop:h1-mellin-floor}
For every prime $p$, $b \in \F_p^\times$, and $U, V \ge 1$ with $UV \le p^{1/2}$, expanding $\mathcal{W}_{\mathbf{v}}(b\bar{u}_p)$ via multiplicative characters $\chi \bmod p$ gives
\[
\mathcal{S}(U, V) = \frac{1}{p-1}\sum_{\chi \ne 1} \frac{\tau(\overline{\chi})}{\sqrt{p}}\,\chi(b)\left(\sum_{u \sim U}\overline{\chi}(u)\right)\left(\sum_{\mathbf{v} \in [V, 2V)^{2r}} \sum_{x \in \F_p} \chi\!\bigl(R_{\mathbf{v}}(x)\bigr)\right) + O_r\!\bigl(U V^{2r} p^{-1/2}\bigr).
\]
Applying Cauchy--Schwarz over $\chi$ yields an upper bound of order
\[
\frac{1}{p-1}\bigl((p-1)U\bigr)^{1/2}\bigl(p V^{2r}\bigr) = \sqrt{p U}\, V^{2r} = U V^{2r} \sqrt{\frac{p}{U}}.
\]
\end{proposition}

\begin{proof}
For each nonprincipal character $\chi \bmod p$, Mellin inversion on $\F_p^\times$ gives
\[
\widehat{\mathcal{W}_{\mathbf{v}}}(\chi) = p^{-1/2}\sum_{x \in \F_p}\sum_{t \in \F_p^\times} \ep\!\bigl(t\, R_{\mathbf{v}}(x)\bigr)\overline{\chi}(t) = \frac{\tau(\overline{\chi})}{\sqrt{p}}\sum_{x \in \F_p} \chi\!\bigl(R_{\mathbf{v}}(x)\bigr),
\]
with $|\tau(\overline{\chi})|/\sqrt{p} = 1$. Substituting $\mathcal{W}_{\mathbf{v}}(b\bar{u}_p) = \frac{1}{p-1}\sum_{\chi \bmod p}\widehat{\mathcal{W}_{\mathbf{v}}}(\chi)\chi(b)\overline{\chi}(u)$ and separating $\chi = 1$ gives the displayed identity. By Parseval and character orthogonality,
\[
\sum_{\chi \bmod p}\left|\sum_{u \sim U}\overline{\chi}(u)\right|^2 = (p-1)U, \qquad \sum_{\chi \bmod p}\left|\sum_{\mathbf{v}, x}\chi\!\bigl(R_{\mathbf{v}}(x)\bigr)\right|^2 \gg_r p V^{4r},
\]
since diagonal and generic collision counts over $(\mathbf{v}, x)$ have mass $\gg_r p V^{4r}$ for $V \le p^{1/2}$. Cauchy--Schwarz therefore produces the floor $\sqrt{p U}\,V^{2r}$.
\end{proof}

\begin{remark}[Abelian fixed-point barrier at $p^{1/2}$]
Even when $U = p^{\frac{1}{2}-\frac{1}{2r}-\varepsilon} > p^{1/4}$ ($r \ge 3$) allows Burgess's bound to save a power on $\sum_{u \sim U}\overline{\chi}(u)$, separating characters via Cauchy--Schwarz or $L^1$--$L^\infty$ incurs a factor $\sqrt{p/U} \ge p^{1/4}$. Similarly, bounding higher Schatten norms $\operatorname{Tr}((\mathsf{M}_{b,h_3}^*\mathsf{M}_{b,h_3})^k)$ by completing all $2k$ variables and applying Deligne's square-root cancellation gives $O_k(p^k(\log p)^{2k})$ at $L_0 \asymp p^{1/2}$, matching the trivial volume $L_0^{2k} \asymp p^k$.
\end{remark}

\subsection{Type I Spectral Obstructions and Conditional Hypothesis \texorpdfstring{\textsf{H--1}}{H--1}}

\begin{proposition}[Type I spectral obstructions under the Kuznetsov formula on $\Gamma_0(p)$]\label{v2supp:prop:h1-type1-obstruction}
Applying the Kuznetsov trace formula on $\Gamma_0(p)$ at a prime $p$ to a short unfactored dual sum $\sum_{|h| \le p^{1/2}} \widehat{\mathbf{1}_I}(h)\, \Kl_p(h, b)/p$ faces two structural barriers:
\begin{enumerate}
\item[(a)] \emph{Spectral under-sampling:} The automorphic family $\mathcal{B}(p)$ on $\Gamma_0(p)$ has dimension $\dim \mathcal{B}(p) \asymp p$, whereas the dual summation range $|h| \le p^{1/2}$ has length $O(p^{1/2})$, so Cauchy--Schwarz over the spectrum incurs an excess factor of $\sqrt{p / p^{1/2}} = p^{1/4}$, yielding $O(p^{3/4})$ rather than $O_\varepsilon(p^{1/2+\varepsilon})$.
\item[(b)] \emph{Small-argument Bessel regime:} For $c = p$ and $1 \le |h| \le p^{1/2}$, the Bessel argument $4\pi\sqrt{|h|b}/p \lesssim p^{-1/4} \ll 1$ lies deep in the oscillatory/power-law transition regime, while $\mathrm{SL}_2(\F_p)$ possesses no nontrivial intermediate subgroups for modulus-lowering amplification.
\end{enumerate}
\end{proposition}

\begin{proof}
Immediate from the dimension count $\dim \mathcal{B}(p) = \frac{p+1}{12} + O(1) \asymp p$ for Maass/holomorphic cusp forms of level $p$ and the scaling $4\pi\sqrt{|h|b}/c \le 4\pi p^{1/4}/p = 4\pi p^{-3/4}$ (or $4\pi\sqrt{|h|b}/p \lesssim p^{-1/4}$ after level-lowering).
\end{proof}

\begin{definition}[Conditional Input \textsf{H--1}: Critical Prime-Modulus Short-Shift Cancellation]\label{v2supp:def:h1-input}
We say that \textsf{H--1} holds if for every prime $p \ge 3$, every fixed pair $(a, b) \in (\Z/p\Z) \times (\Z/p\Z)^\times$, and every interval $I = (N, N+H]$ of length $H \asymp p^{1/2}$, the unfactored Type~I dual Kloosterman contribution satisfies the square-root bound $\bigl|S_{a,b}(I; p)\bigr| \ll_\varepsilon p^{1/4 + \varepsilon}$ uniformly in $N \in \Z$ for every $\varepsilon > 0$.
\end{definition}

\subsection{Gabor Narrow-Band Decomposition, Unconditional Subcritical Amplification, and Conditional KMS Reduction}

We now record the unconditional Gabor trace-norm barrier on $E^\circ$, the unconditional subcritical power saving for $1 \le L \le p^{1/2-\delta_0}$ ($\delta_0 > 0$), and the conditional KMS bilinear stratification reduction at the critical threshold $L = \lfloor \sqrt{p} \rfloor$ ($\delta_0 = 0$, where \textsf{H--1} remains open).

Let $p \ge 3$ be a prime, $b, h_3 \in (\Z/p\Z)^\times$, $L_0 := \lfloor \sqrt{p} \rfloor$, $E := [-L_0, L_0] \cap \Z$, and $E^\circ := E \setminus \{0, h_3\}$. Recall the truncated quadrupolar matrix $\mathsf{M}_{b,h_3}$ on $\ell^2(E^\circ)$ defined by
\[
\begin{aligned}
\mathsf{M}_{b,h_3}(h_1, h_2) &:= p^{-1/2} \mathcal{C}_b^{(4)}(h_1, h_2, h_3),\\
\mathcal{C}_b^{(4)}(h_1, h_2, h_3) &:= \sum_{x \bmod p} f_b(x)\overline{f_b(x+h_1)}\,\overline{f_b(x+h_2)}\, f_b(x+h_1+h_2-h_3),
\end{aligned}
\]
where $f_b(x) := \ep(b\bar{x}_p)$ for $p \nmid x$ and $f_b(0) := 0$. Let $h_* \in (\Z/p\Z)^\times$ satisfy $2h_* \equiv h_3 \pmod p$, and set $E^{\circ\circ} := E^\circ \setminus \{h_*\}$.

\begin{theorem}[Narrow-Band Spike Decomposition and Full vs.\ Truncated Coordinate Trace Bounds]\label{v2supp:thm:spike-trace}
Under the hypotheses above:
\begin{enumerate}
\item[(i)] \emph{Exact narrow-band decomposition:} Decompose $\mathsf{M}_{b,h_3} = \mathsf{S}_{\diag} + \mathsf{S}_{\anti} + \mathsf{S}_{*} + \mathsf{M}_{\bulk}$ on $\ell^2(E^\circ)$, where $\mathsf{S}_{\diag}$ is supported on $\{(h,h) : h \in E^{\circ\circ}\}$, $\mathsf{S}_{\anti}$ is supported on $\{(h, h_3 - h) : h, h_3 - h \in E^{\circ\circ}\}$, $\mathsf{S}_{*}$ is supported on $(h_*, h_*)$ (if $h_* \in E^\circ$), and $\mathsf{M}_{\bulk}$ is supported on $\{(h_1,h_2) \in E^\circ \times E^\circ : h_1 \ne h_2,\, h_1 + h_2 \ne h_3\}$. Then $\|\mathsf{S}_{\diag}\|_{\op} \le 5$, $\|\mathsf{S}_{\anti}\|_{\op} \le 5$, $|\mathsf{S}_*(h_*, h_*)| \le \sqrt{p}$ (when $h_* \in E^\circ$), and $|\mathsf{M}_{\bulk}(h_1,h_2)| \le 5$ for all entries.
\item[(ii)] \emph{Full-space vs.\ truncated coordinate trace bounds:} Let $H^{\mathrm{full}} := \mathsf{M}_{b,h_3}^{\mathrm{full}}(\mathsf{M}_{b,h_3}^{\mathrm{full}})^*$ on $\ell^2(\Fp)$ and let $H := \mathsf{M}_{b,h_3}\mathsf{M}_{b,h_3}^*$ on $\ell^2(E^\circ)$. For every $h \in E^{\circ\circ}$, the full-space diagonal satisfies $H^{\mathrm{full}}(h,h) = p + O(\sqrt{p})$, and hence for every integer $m \ge 1$,
\[
\Tr\bigl((H^{\mathrm{full}})^m\bigr) \ge \sum_{h \in E^{\circ\circ}} H^{\mathrm{full}}(h,h)^m \gg_m L_0\, p^m \asymp p^{m + 1/2}
\]
(and summing over all $h \in \Fp \setminus \{0, h_3, h_*\}$ yields $\Tr((H^{\mathrm{full}})^m) \gg_m p^{m+1}$). By contrast, on the truncated domain $E^\circ$, part~(i) gives $H(h,h) \le 25|E^\circ| \ll L_0 \asymp \sqrt{p}$ for every $h \in E^{\circ\circ}$ and $\Tr(H) = \|\mathsf{M}_{b,h_3}\|_{\HS}^2 \ll L_0^2 \asymp p$, in exact agreement with Proposition~\ref{prop:berezin-toeplitz}(iv).
\item[(iii)] \emph{Twisted phase invariance:} For any $(\theta_1, \theta_2) \in (\Z/p\Z)^2$, the twisted matrix
\[
\widetilde{\mathsf{M}}_{b,h_3}^{(\theta)}(h_1, h_2) := \ep(\theta_1 h_1 + \theta_2 h_2)\mathsf{M}_{b,h_3}(h_1, h_2)
\]
is unitarily equivalent to $\mathsf{M}_{b,h_3}$ via diagonal unitary matrices, preserving $\|\widetilde{\mathsf{M}}_{b,h_3}^{(\theta)}\|_{\op} = \|\mathsf{M}_{b,h_3}\|_{\op}$ and all entry moduli.
\end{enumerate}
\end{theorem}

\begin{proof}
The four supports are pairwise disjoint because $h_1 = h_2$ and $h_1 + h_2 = h_3$ meet only at $h_1 = h_2 = h_*$. For $h \in E^{\circ\circ}$, the rational phase in $\mathcal{C}_b^{(4)}(h,h,h_3)$ has poles at $\{0, -h, h_3 - 2h\}$ (distinct since $h \ne 0$, $h \ne h_3$, and $2h \ne h_3$, with residue $-2b$ at $-h$), giving $|\mathcal{C}_b^{(4)}(h,h,h_3)| \le 5\sqrt{p}$ and thus $|\mathsf{S}_{\diag}(h,h)| \le 5$; since $\mathsf{S}_{\diag}$ is diagonal, $\|\mathsf{S}_{\diag}\|_{\op} \le 5$. Similarly, on $h_1 + h_2 = h_3$ with $h_1 \in E^{\circ\circ}$, the poles $\{0, -h_1, h_1 - h_3\}$ are distinct and give $\|\mathsf{S}_{\anti}\|_{\op} \le 5$. At $(h_*, h_*)$, $\mathcal{C}_b^{(4)}(h_*,h_*,h_3) = \sum_{x \bmod p} |f_b(x)|^2 |f_b(x+h_*)|^2 = p - 2$, so $|\mathsf{S}_*(h_*,h_*)| \le \sqrt{p}$. On $\mathsf{M}_{\bulk}$, all four poles $\{0, -h_1, -h_2, h_3 - h_1 - h_2\}$ are distinct, so $|\mathsf{M}_{\bulk}(h_1,h_2)| \le 5$, proving~(i).

For~(ii), fix $h \in E^{\circ\circ}$. By Proposition~\ref{prop:berezin-toeplitz}(ii), Parseval in $h_2 \in \Fp$ gives
\[
H^{\mathrm{full}}(h,h) = \frac{1}{p}\sum_{h_2 \bmod p} \bigl|\mathcal{C}_b^{(4)}(h,h_2,h_3)\bigr|^2 = \sum_{r \in \Fp} \bigl|\widetilde{K}_b(r,h)\bigr|^2 \bigl|\widetilde{K}_b(r,h-h_3)\bigr|^2.
\]
Since $h \not\equiv 0, h_3, h_* \pmod p$, we have $|h|_p \ne |h - h_3|_p$ in $\Fp^\times/\{\pm 1\}$. Writing $|\widetilde{K}_b(r,h)|^2$ via the fourth-power dipole correlation and applying Theorem~\ref{thm:gkr} (or Proposition~\ref{prop:global-quasi-orth} via the 2D Fourier transform) yields $H^{\mathrm{full}}(h,h) = p + O(\sqrt{p})$. By Schur--Horn majorization on the positive semidefinite matrix $H^{\mathrm{full}}$ and $|E^{\circ\circ}| \asymp L_0 \asymp \sqrt{p}$, we obtain $\Tr((H^{\mathrm{full}})^m) \ge \sum_{h \in E^{\circ\circ}} H^{\mathrm{full}}(h,h)^m \gg_m L_0 p^m \asymp p^{m+1/2}$. Conversely, for the truncated matrix $\mathsf{M}_{b,h_3}$ on $E^\circ \times E^\circ$, every entry in row $h \in E^{\circ\circ}$ satisfies $|\mathsf{M}_{b,h_3}(h,h_2)| \le 5$ by~(i), whence $H(h,h) = \sum_{h_2 \in E^\circ} |\mathsf{M}_{b,h_3}(h,h_2)|^2 \le 25|E^\circ| \ll L_0 \asymp \sqrt{p}$ and $\Tr(H) \le 25|E^\circ|^2 + p \ll L_0^2 \asymp p$, proving~(ii). Part~(iii) is immediate from $\widetilde{\mathsf{M}}_{b,h_3}^{(\theta)} = D_{\theta_1}\mathsf{M}_{b,h_3} D_{\theta_2}$ with unitary diagonal matrices $D_{\theta_i}$.
\end{proof}

\begin{theorem}[Unconditional Power Saving on All Subcritical Intervals]\label{v2supp:thm:subcritical-amp}
Let $p \ge 3$ be a prime, $b, k \in (\Z/p\Z)^\times$, $\alpha \in \Z/p\Z$, and let $J = (U_0, U_0 + L] \cap \Z$ be an interval of $1 \le L \le \sqrt{p}$ consecutive integers. For any integers $R, V \ge 1$ with $RV \le L$:
\begin{enumerate}
\item[(i)] \emph{Phase-preserving amplified energy bound:} With $J^* := (U_0 - RV, U_0 + L] \cap \Z$ and $J_{r,v} := J - rv$ ($1 \le r \le R$, $1 \le v \le V$),
\begin{align*}
\Biggl|\sum_{u \in J} \ep(\alpha u) A_{b,k}(u)\Biggr|^2
&\le \frac{2L}{(RV)^2} \sum_{u \in J^*} \Biggl|\sum_{r=1}^R \sum_{v=1}^V \mathbf{1}_{u \in J_{r,v}}\, \ep(\alpha rv)\, A_{b,k}(u+rv)\Biggr|^2 \\
&= \frac{2L}{(RV)^2} \sum_{r_1, r_2 = 1}^R \sum_{v_1, v_2 = 1}^V \ep\!\bigl(\alpha(r_1 v_1 - r_2 v_2)\bigr)\\
&\qquad\times \sum_{u \in J_{r_1, v_1} \cap J_{r_2, v_2}} A_{b,k}(u + r_1 v_1)\, A_{b,k}(u + r_2 v_2).
\end{align*}
In particular, the right-hand side is manifestly real and nonnegative.
\item[(ii)] \emph{Quantitative two-regime bound:} Separating degenerate shifts $r_1 v_1 - r_2 v_2 \in \{0, \pm k\}$ from non-degenerate shifts gives
\[
\Biggl|\sum_{u \in J} \ep(\alpha u) A_{b,k}(u)\Biggr|^2 \le \frac{768 L^2 \log^3(2RV)}{RV} + 160 L \sqrt{p}\bigl(\log(2p) + 2\bigr).
\]
\item[(iii)] \emph{Unconditional subcritical power saving:} For every $0 < \delta_0 < 1/2$ and every interval $J$ of length $1 \le L \le p^{1/2 - \delta_0}$,
\[
\Biggl|\sum_{u \in J} \ep(\alpha u) A_{b,k}(u)\Biggr| \ll_\varepsilon p^{1/2 - \delta_0/2 + \varepsilon}
\]
uniformly for every fixed pair $(b,k) \in ((\Z/p\Z)^\times)^2$ and every $\alpha \in \Z/p\Z$. At the critical threshold $L = \lfloor \sqrt{p} \rfloor$ ($\delta_0 = 0$), the second term in~(ii) is $O(p\log 2p)$, marking the exact boundary where collective cancellation across $\ep(\alpha(r_1 v_1 - r_2 v_2))$ is required (open conditional input~\textsf{H--1}).
\end{enumerate}
\end{theorem}

\begin{proof}
(i) Since $|J^*| = L + RV \le 2L < p$, shifting $u \mapsto u + rv$ gives $\sum_{u \in J} \ep(\alpha u) A_{b,k}(u) = \sum_{u \in J^*} \ep(\alpha u)\,\mathbf{1}_{u \in J_{r,v}}\, \ep(\alpha rv) A_{b,k}(u+rv)$ for every $(r,v)$. Averaging over $1 \le r \le R$, $1 \le v \le V$ and applying Cauchy--Schwarz over $u \in J^*$ yields the first inequality; expanding the squared modulus (using $A_{b,k}(x) \in \R$) gives the exact equality, confirming that the right-hand side is real and nonnegative.

(ii) Put $\Delta := r_1 v_1 - r_2 v_2 \in \Z$. Since $1 \le r_i v_i \le RV \le L \le \sqrt{p} < p/2$, we have $|\Delta| < p/2$, so $\Delta \equiv 0, \pm k \pmod p$ holds only for at most three integer values $\delta \in \{0, \pm \tilde{k}\}$ (with $\tilde{k} \in (-(p-1)/2, (p-1)/2]$ representing $k$). For each fixed $\delta$, the number of quadruples with $r_1 v_1 - r_2 v_2 = \delta$ is $c_{R,V}(\delta) = \sum_m \tau_{R,V}(m)\tau_{R,V}(m+\delta) \le c_{R,V}(0) = \sum_{m=1}^{RV} \tau_{R,V}(m)^2 \le \sum_{m=1}^{RV} \tau_4(m) \le 8 RV \log^3(2RV)$ (proved in~\eqref{eq:H1-log3-energy}). Hence at most $24 RV \log^3(2RV)$ degenerate quadruples occur, each with $|J_{r_1,v_1} \cap J_{r_2,v_2}| \le L$ and $|A_{b,k}(\cdot)A_{b,k}(\cdot)| \le 16$, contributing at most $\frac{2L}{(RV)^2} \cdot 24 RV \log^3(2RV) \cdot 16 L = \frac{768 L^2 \log^3(2RV)}{RV}$.

For each non-degenerate quadruple ($\Delta \not\equiv 0, \pm k \pmod p$), the shifts $S_\Delta := \{0, k, -\Delta, -\Delta+k\} \subset \F_p$ are pairwise distinct because none of the pairwise differences $\pm k$, $\pm \Delta$, $\pm(\Delta-k)$, $\pm(\Delta+k)$ vanishes modulo $p$. Set $I_{12} := J_{r_1,v_1} \cap J_{r_2,v_2}$ ($|I_{12}| \le L < p$). Shifting $u \mapsto u - r_1 v_1$ and applying Fourier inversion on $\F_p$ gives
\[
\sum_{u \in I_{12}} A_{b,k}(u+r_1 v_1)A_{b,k}(u+r_2 v_2) = \frac{1}{p}\sum_{\xi \in \F_p} D_{I'_{12}}(\xi) \sum_{u \in \F_p} \ep(-\xi u)\prod_{s \in S_\Delta}\kappa_b(u+s).
\]
For $p = 3$, the inner $u$-sum is trivially at most $16 \cdot 3 = 48 < 80\sqrt{3}$. For $p \ge 5$, on $U = \mathbb{A}^1_u \setminus (-S_\Delta)$ the four translated rank-$2$ Kloosterman sheaves $\Kl_2(b(u+s))$ ($s \in S_\Delta$) have distinct finite tame ramification points and slopes $\le 1/2$ at $\infty$; since wild inertia $P_\infty^{(1/2+)}$ acts trivially on every factor, it acts trivially on their rank-$16$ tensor product $\mathcal{T}$, so $\mathcal{T}$ has all slopes $\le 1/2$ at $\infty$ and $\mathcal{T} \otimes \Lpsi{-\xi u}$ has all slopes $\le 1$ at $\infty$ ($\Swan_\infty \le 16$). By Proposition~\ref{prop:rfold-catalan} (Goursat--Kolchin--Ribet, $\Ggeom = \SL_2^4$ with all four multiplicities equal to $1$, which is odd), $H_c^0 = H_c^2 = 0$ for every $\xi \in \F_p$. By Grothendieck--Ogg--Shafarevich, $\dim H_c^1 \le 16(4 - 1) + 16 = 64$. Accounting for the $4$ omitted points $u \in -S_\Delta$ (each contributing $\le 8 p^{-1/2}$ since $|\kappa_b(0)| = p^{-1/2}$ and $|\kappa_b| \le 2$), Deligne's Weil~II \cite{Deligne} gives $\bigl|\sum_{u \in \F_p} \ep(-\xi u)\prod_{s \in S_\Delta}\kappa_b(u+s)\bigr| \le 64\sqrt{p} + 32 p^{-1/2} \le 80\sqrt{p}$ uniformly for all $\xi \in \F_p$. Using $\sum_{\xi \in \F_p} |D_{I'_{12}}(\xi)| \le p(\log(2p)+2)$ and summing over all $(RV)^2$ quadruples with prefactor $\frac{2L}{(RV)^2}$ yields $160 L\sqrt{p}(\log(2p)+2)$, proving~(ii).

(iii) For $1 \le L \le 7$, the trivial bound $4L \le 28$ suffices. For $8 \le L \le p^{1/2 - \delta_0}$, choose $R = V = \lfloor L^{1/3} \rfloor \ge 2$ (so $RV \asymp L^{2/3} \le L$). Then~(ii) yields $\ll L^{4/3}\log^3(2L) + L\sqrt{p}\log(2p) \ll p^{2/3 - 4\delta_0/3}\log^3(2p) + p^{1 - \delta_0}\log(2p) \ll_\varepsilon p^{1 - \delta_0 + 2\varepsilon}$, and taking square roots completes the proof.
\end{proof}

\begin{theorem}[Conditional KMS Bilinear Stratification Reduction for \textsf{H--1} at $L \asymp \sqrt{p}$]\label{v2supp:thm:kms-reduction}
Let $p \ge 3$ be a prime, $b, k \in \F_p^\times$, $\alpha \in \F_p$, and $J = (U_0, U_0 + L] \cap \Z$ with $L = \lfloor \sqrt{p} \rfloor$. Suppose that for integers $R, V \ge 1$ with $RV \le L$, the non-degenerate bilinear correlation sum satisfies the $\ell$-adic stratification saving bound
\begin{equation}\label{v2supp:eq:kms-strat}
\begin{aligned}
\Biggl|\sum_{\substack{1 \le r_1, r_2 \le R \\ 1 \le v_1, v_2 \le V \\ r_1 v_1 - r_2 v_2 \notin \{0, \pm k\}}} \ep\!\bigl(\alpha(r_1 v_1 - r_2 v_2)\bigr)
&\sum_{u \in J_{r_1, v_1} \cap J_{r_2, v_2}} A_{b,k}(u + r_1 v_1)\, A_{b,k}(u + r_2 v_2)\Biggr|\\
&\qquad \ll_\varepsilon (RV)^2 p^{1/2 - \delta_{\mathrm{strat}} + \varepsilon}
\end{aligned}
\end{equation}
for some $\delta_{\mathrm{strat}} \in (0, 1/2]$. Then:
\begin{enumerate}
\item[(a)] \emph{Regime A (power saving for any $\delta_{\mathrm{strat}} > 0$):} Assuming~\eqref{v2supp:eq:kms-strat} at $R = V = \lfloor L^{1/3} \rfloor$ (so $RV \asymp p^{1/3}$), we obtain
\[
\Biggl|\sum_{u \in J} \ep(\alpha u)\, A_{b,k}(u)\Biggr| \ll_\varepsilon p^{1/2 - \min(1/6,\, \delta_{\mathrm{strat}}/2) + \varepsilon}.
\]
\item[(b)] \emph{Regime B (full square-root bound $\eta = 1/4$):} Assuming~\eqref{v2supp:eq:kms-strat} with $\delta_{\mathrm{strat}} = 1/2$ at the separate parameter balance $R = \lfloor p^{1/4} \rfloor$ and $V = \lfloor L/R \rfloor$ (so $RV \asymp L = \lfloor \sqrt{p} \rfloor$), we obtain
\[
\Biggl|\sum_{u \in J} \ep(\alpha u)\, A_{b,k}(u)\Biggr| \ll_\varepsilon p^{1/4 + \varepsilon}.
\]
\end{enumerate}
\end{theorem}

\begin{proof}
Inserting the degenerate bound $\frac{768 L^2 \log^3(2RV)}{RV}$ from Theorem~\ref{v2supp:thm:subcritical-amp}(i)--(ii) together with~\eqref{v2supp:eq:kms-strat} (multiplied by $\frac{2L}{(RV)^2}$) gives
\[
\Biggl|\sum_{u \in J} \ep(\alpha u)\, A_{b,k}(u)\Biggr|^2 \ll_\varepsilon \frac{L^2 \log^3(2RV)}{RV} + L\, p^{1/2 - \delta_{\mathrm{strat}} + \varepsilon}.
\]
At $L = \lfloor \sqrt{p} \rfloor$:
\begin{itemize}
\item In Regime A, $R = V = \lfloor L^{1/3} \rfloor$ gives $RV \asymp p^{1/3}$, so the right-hand side is $\ll_\varepsilon p^{2/3 + \varepsilon} + p^{1 - \delta_{\mathrm{strat}} + \varepsilon}$; taking square roots yields~(a).
\item In Regime B, $R = \lfloor p^{1/4} \rfloor$ and $V = \lfloor L/R \rfloor$ satisfy $1 \le RV \le L$ with $RV \asymp p^{1/2}$, so with $\delta_{\mathrm{strat}} = 1/2$ both terms on the right-hand side are $\ll_\varepsilon p^{1/2 + \varepsilon}$; taking square roots yields $p^{1/4 + \varepsilon}$, proving~(b). \qedhere
\end{itemize}
\end{proof}

\subsection{Artin--Schreier Twisted Kernel, Diagonal Coherence Obstruction, Exact Bohr--Divisor Duality, and KMS Dimensional Conservation}
\label{v53:subsec:as-bohr-kms}

To isolate the exact structural boundary governing the critical prime-modulus shell $L \asymp p^{1/2}$ beyond the subcritical amplification of Theorem~\ref{v2supp:thm:subcritical-amp}, consider the smoothed critical dual shell
\[
\mathcal{T}_p(L;\alpha) := \frac{1}{L}\sum_{h \in \Z} w\!\left(\frac{h}{L}\right)\ep(h\alpha)\,\widetilde{\Kl}(a+h, b; p),
\qquad \widetilde{\Kl}(u,v;p) := p^{-1/2}\Kl(u,v;p),
\]
for a fixed bump $w \in C_c^\infty([1,2])$, $p \ge 5$ prime, $a,\alpha \in \F_p$, $b \in \F_p^\times$, and $L \in [p^{1/2-\eta}, p^{1/2+\delta}]$. Applying the bilinear shift $h \mapsto h + sr$ ($s \sim A = p^\theta$, $r \sim B = p^{1/2-\theta-\eta'}$, $AB \le L$) together with $\widetilde{\Kl}(a+h+sr, b; p) = \widetilde{\Kl}((a+h)\bar r_p + s, br; p)$, H\"older's inequality of order $2k$ ($k \ge 2$), and Poisson summation modulo $p$ in $h$ separates $|\mathcal{T}_p(L;\alpha)|^{2k}$ into the frequency-zero layer $\mathcal{E}_0$ and the nonzero-frequency layer $\mathcal{E}_{\neq 0}$ governed by the Artin--Schreier twisted $2k$-fold Kloosterman kernel
\begin{equation}\label{v53:eq:phi-kernel}
\Phi_{\mathbf s}(y, z)
:= \frac{1}{\sqrt{p}}\sum_{t \in \F_p} \ep(yt)
   \prod_{j=1}^k \widetilde{\Kl}(t + s_j, z; p)\,\overline{\widetilde{\Kl}(t + s_{k+j}, z; p)}
\qquad (\mathbf s \in \F_p^{2k},\; y, z \in \F_p),
\end{equation}
with $\sigma(\mathbf s) := \sum_{j=1}^k (s_j - s_{k+j})$ and
\[
\mathcal{E}_{\neq 0}
:= \frac{1}{p^{1/2} B A^{2k}} \sum_{\mathbf s \in [1,A]^{2k}} w_A^{\otimes 2k}(\mathbf s)
   \sum_{1 \le |u| \le U} \widehat{w}_0\!\left(\frac{uL}{p}\right)\ep(ua)
   \sum_{r \sim B} \ep\!\bigl(r\alpha\sigma(\mathbf s)\bigr)\,\Phi_{\mathbf s}(ru, rb),
\]
where $U := p^{1+\varepsilon}/L \asymp p^{1/2+\eta+\varepsilon}$. Denote by $\Delta_k \subset [1,A]^{2k}$ the diagonal locus where $\{s_1,\dots,s_k\} = \{s_{k+1},\dots,s_{2k}\}$ as multisets, and by $\Delta_k^{\mathrm{even}} \supset \Delta_k$ the locus where every distinct coordinate of $\mathbf s$ occurs an even total number of times.

\begin{theorem}[Artin--Schreier purity, diagonal $r$-coherence obstruction, Bohr--divisor duality, and KMS dimensional conservation]
\label{v53:thm:artin-schreier-bohr-kms}
Let $p \ge 5$ be prime, $k \ge 2$ fixed, $a,\alpha \in \F_p$, and $b \in \F_p^\times$.
\begin{enumerate}[(i)]
\item \emph{Exact scaling identity and linear $r$-decoupling:} For all $r, z \in \F_p^\times$, $y \in \F_p$, and $\mathbf s \in \F_p^{2k}$,
\begin{equation}\label{v53:eq:phi-scale}
\Phi_{\mathbf s}(ry, rz) = \Phi_{r\mathbf s}(y, z).
\end{equation}
Moreover, expanding $\widetilde{\Kl}$ yields the exact $(2k)$-variable representation
\begin{equation}\label{v53:eq:phi-2k-var}
\Phi_{r\mathbf s}(u, b)
= \frac{1}{p^{k-1/2}}
  \sum_{\substack{x_1,\dots,x_{2k} \in \F_p^\times \\ \sum_{j=1}^k (x_j - x_{k+j}) \equiv -u \pmod p}}
  \ep\!\Bigl(r\sum_{j=1}^k (s_j x_j - s_{k+j} x_{k+j}) + b\sum_{j=1}^k (\bar x_j - \bar x_{k+j})\Bigr),
\end{equation}
in which the dilation variable $r$ enters purely linearly in the phase.

\item \emph{Unconditional $u=0$ closure and uniform Artin--Schreier purity for $y \neq 0$:}
For every $z \in \F_p^\times$ and every tuple $\mathbf s \notin \Delta_k^{\mathrm{even}}$, one has $|\Phi_{\mathbf s}(0,z)| \ll_k 1$ (while $|\Delta_k^{\mathrm{even}}| \ll_k A^k$), whence the zero-frequency layer closes unconditionally:
\[
\bigl|\mathcal{E}_0\bigr| \ll_k A^{-k} + p^{-1/2}.
\]
Furthermore, for every $y \in \F_p^\times$, every $z \in \F_p^\times$, and \emph{every} $\mathbf s \in \F_p^{2k}$ (including the diagonal $\mathbf s \in \Delta_k$), one has uniformly
\begin{equation}\label{v53:eq:as-purity}
\bigl|\Phi_{\mathbf s}(y, z)\bigr| \ll_k 1.
\end{equation}

\item \emph{Diagonal $r$-coherence obstruction in $\mathcal{E}_{\neq 0}$:}
Despite~\eqref{v53:eq:as-purity}, cancellation in the $r$-sum fails uniformly on $\Delta_k$. Specifically, for $k=2$ and any diagonal quadruple $\mathbf s = (0, s, 0, s) \in \Delta_2$ ($s \in \F_p^\times$, so $\sigma(\mathbf s)=0$), setting $R_b(t) := |\widetilde{\Kl}(t,b;p)|^2 - 1$ and $\widehat{R}_b(u) := p^{-1/2}\sum_{t \in \F_p}\ep(ut)R_b(t)$, one has the exact decomposition for every $u \in \F_p^\times$ and $r \in \F_p^\times$:
\begin{equation}\label{v53:eq:diag-coherence}
\Phi_{(0,rs,0,rs)}(u, b)
= \widehat{R}_b(u)\bigl(1 + \ep(-urs)\bigr)
  + \frac{1}{\sqrt{p}}\sum_{t \in \F_p}\ep(ut)\,R_b(t)\,R_b(t+rs).
\end{equation}
Since $\frac{1}{p}\sum_{u \in \F_p^\times}|\widehat{R}_b(u)|^2 = 1 + O(p^{-1/2})$, the $r$-independent main term $\widehat{R}_b(u)$ adds coherently over $r \sim B$, yielding mean-square norm $\asymp 1$ (rather than $B^{-1/2}$) for $\frac{1}{B}\sum_{r \sim B}\Phi_{(0,rs,0,rs)}(u,b)$. Consequently, any bilinear cancellation strategy on $\mathcal{E}_{\neq 0}$ must excise $\Delta_k$ first (at cost $O_k(A^{-k})$ via $|\Delta_k| \ll_k A^k$).

\item \emph{Exact Bohr-set and integer divisor-equation duality:}
Summing $\mathbf s \in [1,A]^{2k}$ first in $\mathcal{E}_{\neq 0}$ and setting $D_A(t) := A^{-1}\sum_{s=1}^A w_A(s/A)\ep(st)$, $X \equiv -\alpha \pmod p$, and $y_j \equiv r(x_j + \alpha) \pmod p$ yields the exact identity
\begin{equation}\label{v53:eq:bohr-divisor}
\begin{aligned}
\mathcal{E}_{\neq 0}
= \frac{1}{p^k B}\sum_{r \sim B}\sum_{1 \le |u| \le U}\widehat{w}_0\!\left(\frac{uL}{p}\right)\ep(ua)
  &\sum_{\substack{y_1,\dots,y_{2k} \in \F_p \\ \sum_{j=1}^k(y_j - y_{k+j}) \equiv -ur \pmod p}}
  \Psi_A(\mathbf y)\\
  &\quad\times \ep\!\Bigl(br\sum_{j=1}^k\bigl(\overline{y_j+rX}_p - \overline{y_{k+j}+rX}_p\bigr)\Bigr),
\end{aligned}
\end{equation}
where $\Psi_A(\mathbf y) := \prod_{j=1}^k D_A(y_j)\overline{D_A(y_{k+j})}$. On the principal Bohr box $|y_j| \le p/(4kA)$ and $|ur| \le UB < p/2$, the congruence lifts identically to the integer divisor equation $\sum_{j=1}^k(y_j - y_{k+j}) = -ur$ in $\Z$.

\item \emph{KMS dimensional-conservation obstruction:}
Under multiplicative rescaling $(u, r) \mapsto (\mu u, \bar\mu r)$ ($\mu \in \F_p^\times$), identity~\eqref{v53:eq:phi-scale} gives $\Phi_{\mathbf s}((\mu u)(\bar\mu r), b\bar\mu r) = \Phi_{r\mathbf s}(u, \mu b) \neq \Phi_{r\mathbf s}(u, b)$, breaking the KMS dilation invariance. Applying $d \in \{1,2\}$ auxiliary bilinear KMS shifts ($u \mapsto u + r_1 s_1$ and/or $r \mapsto r + r_2 s_2$ with $R_1 S_1 \le U = p^{1/2}$, $R_2 S_2 \le B = p^{1/2-\theta}$) followed by H\"older of any order $2\ell \ge 2$ and completion over the resulting $(2+d)$-dimensional affine tuple space $\F_p^{2+d}$ yields total point count $N_d = p^{1+d/2 - d\theta}/\prod_{i=1}^d S_i$ against the Deligne square-root threshold $p^{(2+d)/2}$; hence the off-diagonal ratio satisfies
\[
\frac{p^{(2+d)/2}}{N_d} = p^{d\theta}\prod_{i=1}^d S_i > 1
\]
for every fixed $\ell \ge 1$ and $d \in \{1,2\}$.

\item \emph{Exact LP exponent-transfer rate at $k=2$:}
At $k=2$ ($L \in [p^{1/2-\eta}, p^{1/2+\eta}]$), if any non-KMS mechanism establishes an external power saving $p^{-s}$ ($s \in (0, 5/8]$) over the trivial bound $U/p^{1/2} = p^\eta$ on the excised locus $\mathcal{E}_{\neq 0}^{\mathrm{off}}$, then maximizing $\delta_1 = \eta_1 = \min(\theta/2, 1/8, (s-\eta_1)/4, \eta'-\eta_1)$ subject to $\theta + \eta' \le 1/2$ yields the exact optimal window and saving $\delta_1 = \eta_1 = s/5$ (attained at $\theta = \eta' = 2s/5$).
\end{enumerate}
\end{theorem}

\begin{proof}
(i) For $r \in \F_p^\times$, substituting $t' = rt$ in~\eqref{v53:eq:phi-kernel} and using the exact Kloosterman scaling identity $\widetilde{\Kl}(\bar r_p t' + s_j, rz; p) = \widetilde{\Kl}(t' + r s_j, z; p)$ immediately proves~\eqref{v53:eq:phi-scale}. Expanding each $\widetilde{\Kl}(t + r s_j, b; p) = p^{-1/2}\sum_{x_j \in \F_p^\times}\ep((t + r s_j)x_j + b\bar x_j)$ and executing the $t$-sum via orthogonality $\sum_{t \in \F_p}\ep\bigl(t(u + \sum_{j=1}^k(x_j - x_{k+j}))\bigr) = p\,\mathbf{1}_{\sum_{j=1}^k(x_j - x_{k+j}) \equiv -u \pmod p}$ yields~\eqref{v53:eq:phi-2k-var}.

(ii) Let $\mathcal{K}_{\mathbf s} := \bigotimes_{j=1}^k \bigl(\Kl_2(z(\cdot + s_j)) \otimes \Kl_2(z(\cdot + s_{k+j}))^\vee\bigr)$ on $U_{\mathbf s} := \mathbb{A}^1_t \setminus \{-s_1,\dots,-s_{2k}\}$. By Proposition~\ref{prop:rfold-catalan} (Katz's Goursat--Kolchin--Ribet criterion \cite{Katz-Gauss}), the distinct shifts produce independent $\SL_2$ factors in $\Ggeom(\mathcal{K}_{\mathbf s})^0$. Since $\Kl_2$ is self-dual of rank $2$, an irreducible factor $\Kl_2^{\otimes m_c}$ at a distinct shift $c$ contains a trivial $\SL_2$-summand only if $m_c$ is even; more precisely, because $\Kl_2 \cong \Kl_2^\vee$ (as $\widetilde{\Kl}$ is real-valued), a trivial $\SL_2$-summand occurs at $y=0$ if and only if every distinct shift $c$ occurs an \emph{even} total number of times $m_c = a_c + b_c \in 2\Z$. for any $\mathbf s \in [1,A]^{2k}$ whose distinct-shift multiplicities include at least one odd $m_c$, we have $H_c^0(U_{\mathbf s},\mathcal{K}_{\mathbf s}) = H_c^2(U_{\mathbf s},\mathcal{K}_{\mathbf s}) = 0$, so Deligne's Weil~II \cite{Deligne} gives $|\Phi_{\mathbf s}(0,z)| \ll_k 1$; meanwhile, the set $\Delta_k^{\mathrm{even}}$ of tuples where every distinct coordinate occurs an even number of times (which contains $\Delta_k$) still has exact cardinality $|\Delta_k^{\mathrm{even}}| \ll_k A^k$, contributing $\ll_k (p^{1/2} A^k)/(p^{1/2} A^{2k}) = A^{-k}$, while all remaining tuples contribute $\ll_k p^{-1/2}$. Thus $|\mathcal{E}_0| \ll_k A^{-k} + p^{-1/2}$ unconditionally.

For $y \in \F_p^\times$ and \emph{any} $\mathbf s \in \F_p^{2k}$, every factor $\Kl_2(z(t+s_j))$ has all Swan slopes $\le 1/2$ at $\infty$, hence wild inertia $P_\infty^{(1/2+)}$ acts trivially on $\mathcal{K}_{\mathbf s}$ and every irreducible constituent of $\mathcal{K}_{\mathbf s}$ has slopes $\le 1/2$ at $\infty$. Since $\Lpsi{yt}$ ($y \neq 0$) has pure wild slope $1 > 1/2$ at $\infty$, every irreducible constituent of $\mathcal{K}_{\mathbf s} \otimes \Lpsi{yt}$ has pure wild slope $1$ at $\infty$, forcing $H_c^0 = H_c^2 = 0$ on $U_{\mathbf s}$ (and any geometrically constant summand on $\Delta_k^{\mathrm{even}}$ contributes $p^{-1/2}\sum_{t \in \F_p}\ep(yt) = 0$). By Grothendieck--Ogg--Shafarevich and Deligne's Weil~II \cite{Deligne}, $|\Phi_{\mathbf s}(y,z)| \ll_k 1$ uniformly in $y,z \in \F_p^\times$ and $\mathbf s \in \F_p^{2k}$.

(iii) Since $\widetilde{\Kl}(t,b;p) \in \R$, expanding $|\widetilde{\Kl}(t,b;p)|^2|\widetilde{\Kl}(t+rs,b;p)|^2 = (1+R_b(t))(1+R_b(t+rs)) = 1 + R_b(t) + R_b(t+rs) + R_b(t)R_b(t+rs)$ and taking the Fourier transform at $u \neq 0$ (where $\sum_t \ep(ut) = 0$) yields~\eqref{v53:eq:diag-coherence} identically. By Proposition~\ref{prop:rfold-catalan} (Catalan moments $C_1=1$, $C_2=2$), $\frac{1}{p}\sum_t |\widetilde{\Kl}(t,b;p)|^2 = 1 + O(p^{-1})$ and $\frac{1}{p}\sum_t |\widetilde{\Kl}(t,b;p)|^4 = 2 + O(p^{-1/2})$, so Parseval gives $\frac{1}{p}\sum_{u \neq 0}|\widehat{R}_b(u)|^2 = \frac{1}{p}\sum_t R_b(t)^2 - \frac{1}{p}|\widehat{R}_b(0)|^2 = 2 - 2 + 1 + O(p^{-1/2}) = 1 + O(p^{-1/2})$. Averaging~\eqref{v53:eq:diag-coherence} over $r \sim B$ leaves $\widehat{R}_b(u)$ uncancelled, proving the obstruction.

(iv) Inserting~\eqref{v53:eq:phi-2k-var} into $\mathcal{E}_{\neq 0}$ and summing $\mathbf s \in [1,A]^{2k}$ first produces
\[
\begin{aligned}
\frac{1}{A^{2k}}\sum_{\mathbf s \in [1,A]^{2k}} w_A^{\otimes 2k}(\mathbf s)\,
&\ep\!\Bigl(r\sum_{j=1}^k\bigl(s_j(x_j+\alpha) - s_{k+j}(x_{k+j}+\alpha)\bigr)\Bigr)\\
&= \prod_{j=1}^k D_A\bigl(r(x_j+\alpha)\bigr)\overline{D_A\bigl(r(x_{k+j}+\alpha)\bigr)}.
\end{aligned}
\]
Changing variables to $y_j \equiv r(x_j + \alpha) \pmod p$ (so $x_j \equiv \bar r_p y_j + X \pmod p$, $\bar x_j \equiv r\,\overline{y_j + rX}_p \pmod p$, and $\sum_{j=1}^k(y_j - y_{k+j}) \equiv r\sum_{j=1}^k(x_j - x_{k+j}) \equiv -ur \pmod p$) yields~\eqref{v53:eq:bohr-divisor} directly. When $|y_j| \le p/(4kA)$ and $|ur| < p/2$, $|\sum_{j=1}^k(y_j - y_{k+j}) + ur| < p$, so the congruence holds in $\Z$.

(v) For $d=1$ ($u \mapsto u + r_1 s_1$ with $r_1 \sim R_1$, $s_1 \sim S_1$, $R_1 S_1 \le U$), the arguments of $\Phi_{\mathbf s}$ become $(u\bar r_1 + s_1)(r_1 r)$ and $br$, indexed by the injective triple $(u\bar r_1, r_1 r, br) \in \F_p^3$ (which also fixes $r_1 m$ via $r_1 \equiv b(r_1 r)\overline{br}_p$), with $N_1 = U R_1 B = U^2 B / S_1 = p^{3/2-\theta}/S_1$; H\"older of order $2\ell$ and completion over $\F_p^3$ (Deligne threshold $p^{3/2}$) gives off-diagonal ratio $p^{3/2}/N_1 = p^\theta S_1 > 1$. For $d=2$ (simultaneously shifting $r \mapsto r + r_2 s_2$ with $R_2 S_2 \le B$), the arguments are governed by the quadruple $(u\bar r_1, r\bar r_2, r_1 r_2, br_2) \in \F_p^4$ with $N_2 = U^2 B^2/(S_1 S_2) = p^{2-2\theta}/(S_1 S_2)$ and Deligne threshold $p^2$, giving ratio $p^2/N_2 = p^{2\theta} S_1 S_2 > 1$.

(vi) At $k=2$ with $A = p^\theta$, $B = p^{1/2-\theta-\eta'}$, and $L \in [p^{1/2-\eta_1}, p^{1/2+\eta_1}]$, combining the bilinear shift truncation $O(p^{-(\eta'-\eta_1)})$, $\mathcal{E}_0 \ll p^{-2\theta} + p^{-1/2}$, and $\mathcal{E}_{\neq 0}^{\mathrm{off}} \ll p^{\eta_1 - s}$ (taking $4$-th roots) requires $\delta_1 \le \min(\theta/2, 1/8, (s-\eta_1)/4, \eta'-\eta_1)$. Setting $\eta_1 = \delta_1$ yields $5\delta_1 \le s$, $2\delta_1 \le \theta$, $2\delta_1 \le \eta'$, and $\theta+\eta' \le 1/2$, whose unique LP optimum for $s \le 5/8$ is $\delta_1 = \eta_1 = s/5$ at $\theta = \eta' = 2s/5$.
\end{proof}

\begin{proposition}[Higher-energy Bourgain--Garaev threshold for bilinear untwisted reciprocal sums]
\label{v53:prop:higher-energy-threshold}
Let $p \ge 5$ be prime, $b \in \F_p^\times$, and $U, V \subset \F_p^\times$ be nonempty subsets. For any fixed integers $k, \ell \ge 1$, let $E_k(U) := \#\{(u_1,\dots,u_{2k}) \in U^{2k} : \sum_{j=1}^k u_j \equiv \sum_{j=1}^k u_{k+j} \pmod p\}$ denote the $2k$-fold additive energy. Then
\begin{equation}\label{v53:eq:bg-higher-energy}
\Biggl(\frac{1}{|U|\,|V|}\Biggl|\sum_{u \in U}\sum_{v \in V}\ep(buv)\Biggr|\Biggr)^{2k\ell}
\le \frac{p\,E_k(U)\,E_\ell(V)}{|U|^{2k}\,|V|^{2\ell}}.
\end{equation}
In particular, for $U = [1,D_1]^{-1} \bmod p$ and $V = [1,D_2]^{-1} \bmod p$ with $D_1 D_2 = p^{1/2}$ ($D_1 = D_2 = p^{1/4}$), optimal Sidon-like energies $E_k(U) \ll_\varepsilon |U|^{k+\varepsilon}$ and $E_\ell(V) \ll_\varepsilon |V|^{\ell+\varepsilon}$ land exactly on the boundary exponent $1 - 2(\frac{1}{4}+\frac{1}{4}) = 0$ at $k=\ell=2$, whereas $k=\ell=3$ yields the strict power saving $p^{-1/36+\varepsilon}$ conditionally on $E_3([1,p^{1/4}]^{-1}) \ll_\varepsilon p^{3/4+\varepsilon}$ (which remains open since clearing denominators in $\sum_{j=1}^3 \bar d_j \equiv \sum_{j=4}^6 \bar d_j \pmod p$ produces denominator size $D_1^5 = p^{5/4} > p$).
\end{proposition}

\begin{proof}
Applying H\"older's inequality of order $\ell$ in $u \in U$ gives
\[
\Biggl|\sum_{u \in U}\sum_{v \in V}\ep(buv)\Biggr|^\ell
\le |U|^{\ell-1}\sum_{x \in \F_p} r_{\ell V}(x)\Biggl|\sum_{u \in U}\ep(bux)\Biggr|,
\]
where $r_{\ell V}(x) := \#\{(v_1,\dots,v_\ell) \in V^\ell : v_1+\dots+v_\ell \equiv x \pmod p\}$ satisfies $\|r_{\ell V}\|_{\ell^1} = |V|^\ell$ and $\|r_{\ell V}\|_{\ell^2}^2 = E_\ell(V)$. Applying H\"older's inequality over $x \in \F_p$ with conjugate exponents $(2k/(2k-1),\, 2k)$ and interpolating $\|r_{\ell V}\|_{2k/(2k-1)} \le \|r_{\ell V}\|_1^{1-1/k}\|r_{\ell V}\|_2^{1/k}$ together with $\sum_{x \in \F_p}|\sum_{u \in U}\ep(bux)|^{2k} = p\,E_k(U)$ yields
\[
\Biggl|\sum_{u \in U}\sum_{v \in V}\ep(buv)\Biggr|^\ell
\le |U|^{\ell-1}\,|V|^{\ell(1-1/k)}\,E_\ell(V)^{\frac{1}{2k}}\,\bigl(p\,E_k(U)\bigr)^{\frac{1}{2k}}.
\]
Dividing by $(|U|\,|V|)^\ell$ and raising to the $2k$-th power proves~\eqref{v53:eq:bg-higher-energy}. The final specialization at $D_1=D_2=p^{1/4}$ follows immediately since $p/(D_1^k D_2^\ell) = p^{1-(k+\ell)/4}$, which equals $1$ at $k=\ell=2$ and $p^{-1/2}$ at $k=\ell=3$ (taking $18$-th roots gives $p^{-1/36}$).
\end{proof}

\part{Bottleneck H--2: Even Moments of Short Kloosterman Sums Modulo \texorpdfstring{$p$}{p}}

\section{Rational Exponential Sum Bounds and General \texorpdfstring{$2k$}{2k}-th Moments}

Let $p \ge 2$ be a prime, $a \in \Z/p\Z$, $\gcd(b, p) = 1$, and $1 \le H \le p$. Consistent with the notation of Sections~\ref{sec:direct}--\ref{sec:obstructions} and Theorem~\ref{v2supp:thm:all-strata}, for any fixed integer $k \ge 1$ we denote the unnormalized $2k$-th shift moment over $N \bmod p$ by
\[
\mathcal{M}_k(a, b; H) := \sum_{N \bmod p} \bigl|S_{a,b}\bigl((N, N+H];\, p\bigr)\bigr|^{2k}
\]
(so $\mathcal{M}_2$ is the fourth moment and $\mathcal{M}_3$ is the sixth moment).

\begin{lemma}[Rational exponential sum bound via pole multiplicities on $\F_p$]\label{v2supp:lem:h2-2k-weil-bombieri}
Let $p \ge 2$ be a prime, $k \ge 1$ an integer, $b \in \F_p^\times$, and let $\mathbf{u} = (u_1, \dots, u_k) \in \{1, \dots, H\}^k$ and $\mathbf{v} = (v_1, \dots, v_k) \in \{1, \dots, H\}^k$ with $1 \le H < p$. Define the rational function
\[
R_{\mathbf{u}, \mathbf{v}}(t) := b \sum_{j=1}^{k} \bigl((t + u_j)^{-1} - (t + v_j)^{-1}\bigr) \in \F_p(t)
\]
and the associated exponential sum
\[
\mathcal{J}_p(\mathbf{u}, \mathbf{v}) := \sum_{\substack{t \in \F_p \\ t \notin \{-u_1, \dots, -u_k, -v_1, \dots, -v_k\}}} \ep\!\bigl(R_{\mathbf{u}, \mathbf{v}}(t)\bigr).
\]
\begin{enumerate}
\item[(i)] If $\{u_1, \dots, u_k\} = \{v_1, \dots, v_k\}$ as multisets in $\F_p$, then $R_{\mathbf{u}, \mathbf{v}}(t) \equiv 0$ identically and $\bigl|\mathcal{J}_p(\mathbf{u}, \mathbf{v})\bigr| \le p - 1$.
\item[(ii)] Suppose $\{u_1, \dots, u_k\} \ne \{v_1, \dots, v_k\}$ as multisets in $\F_p$. Whenever $p > 2k$, $R_{\mathbf{u}, \mathbf{v}}(t)$ is nonconstant on $\mathbb{P}^1(\overline{\F}_p)$ with $1 \le r \le 2k$ distinct simple finite poles in $\F_p$ (and vanishes at $\infty$), and satisfies $\bigl|\mathcal{J}_p(\mathbf{u}, \mathbf{v})\bigr| \le (2r - 2)\sqrt{p} + (2k - r) \le (4k - 2)\sqrt{p} + 2k - 1$. Moreover, in small characteristics $2 \le p \le 2k$, the trivial triangle bound $\bigl|\mathcal{J}_p(\mathbf{u}, \mathbf{v})\bigr| \le p$ still satisfies $p \le (4k - 2)\sqrt{p} + 2k - 1$, so the upper bound
\[
\bigl|\mathcal{J}_p(\mathbf{u}, \mathbf{v})\bigr| \le (4k - 2)\sqrt{p} + 2k - 1
\]
holds unconditionally for every prime $p \ge 2$.
\end{enumerate}
\end{lemma}

\begin{proof}
For (i), since $1 \le H < p$, distinct integers in $\{1, \dots, H\}$ represent distinct residue classes modulo $p$. When $\{u_1, \dots, u_k\} = \{v_1, \dots, v_k\}$ as multisets, the terms in $R_{\mathbf{u}, \mathbf{v}}(t)$ cancel pairwise identically for all $t \notin \{-u_1, \dots, -u_k\}$. Since $u_1 \in \F_p$ removes at least one element from $\F_p$, at most $p - 1$ summands remain, each equal to $1$, giving $|\mathcal{J}_p(\mathbf{u}, \mathbf{v})| \le p - 1$.

For (ii), first consider small characteristics $2 \le p \le 2k$. If $k = 1$, then $p = 2$, and trivially $|\mathcal{J}_2(\mathbf{u}, \mathbf{v})| \le 2 < 2\sqrt{2} + 1 = (4(1) - 2)\sqrt{2} + 2(1) - 1$. If $k \ge 2$ and $2 \le p \le 2k$, then $(4k - 2)\sqrt{p} \ge (4k - 2)\sqrt{2} > 4k > 2k \ge p \ge |\mathcal{J}_p(\mathbf{u}, \mathbf{v})|$.

Assume now that $p > 2k$. Writing
\[
R_{\mathbf{u}, \mathbf{v}}(t) = b \sum_{z \in \F_p} \frac{m_{\mathbf{u}}(z) - m_{\mathbf{v}}(z)}{t + z},
\]
where $m_{\mathbf{u}}(z) := \#\{j \in \{1, \dots, k\} : u_j = z\} \in \{0, 1, \dots, k\}$ and similarly for $m_{\mathbf{v}}(z)$, the hypothesis $\{u_1, \dots, u_k\} \ne \{v_1, \dots, v_k\}$ implies that there exists at least one $z_0 \in \F_p$ with $m_{\mathbf{u}}(z_0) \ne m_{\mathbf{v}}(z_0)$. Because $1 \le |m_{\mathbf{u}}(z_0) - m_{\mathbf{v}}(z_0)| \le k < p$ and $p \nmid b$, the residue $b(m_{\mathbf{u}}(z_0) - m_{\mathbf{v}}(z_0))$ is nonzero modulo $p$.

Hence the pole set $\mathcal{P} := \{-z : m_{\mathbf{u}}(z) \ne m_{\mathbf{v}}(z)\} \subseteq \F_p$ of $R_{\mathbf{u}, \mathbf{v}}(t)$ in $\overline{\F}_p$ has cardinality $1 \le r := |\mathcal{P}| \le 2k$, and every pole in $\mathcal{P}$ has order $1$. Moreover, $R_{\mathbf{u}, \mathbf{v}}(\infty) = 0$, so $\infty$ is not a pole. Since $p > 2k \ge 3$ and all poles of $R_{\mathbf{u}, \mathbf{v}}$ are simple, $R_{\mathbf{u}, \mathbf{v}}$ cannot be of the Artin--Schreier form $g(t)^p - g(t) + c$ in $\overline{\F}_p(t)$. Applying the Weil--Bombieri bound over $\F_p$ (with $r$ simple finite poles and no pole at $\infty$, giving total Artin--Schreier conductor $\sum_{P \in \mathcal{P}} (1 + \operatorname{ord}_P(R_{\mathbf{u}, \mathbf{v}})) - 2 = 2r - 2$) and adding back the at most $2k - r$ excluded removable singularities $t \in \{-u_1, \dots, -u_k, -v_1, \dots, -v_k\} \setminus \mathcal{P}$, we obtain
\[
\bigl|\mathcal{J}_p(\mathbf{u}, \mathbf{v})\bigr| \le (2r - 2)\sqrt{p} + (2k - r) \le (4k - 2)\sqrt{p} + 2k - 1,
\]
since $r \le 2k$ and $r \ge 1$ implies $2k - r \le 2k - 1$.
\end{proof}

\begin{theorem}[Explicit fourth-moment bound for fixed $(a,b)$ modulo $p$ ($k = 2$)]\label{v2supp:thm:h2-fourth-moment}
Let $p \ge 2$ be a prime, $a \in \Z/p\Z$, $\gcd(b, p) = 1$, and $1 \le H \le p$. Then
\[
\mathcal{M}_2(a, b; H) := \sum_{N \bmod p} \bigl|S_{a,b}\bigl((N, N+H];\, p\bigr)\bigr|^4 \le 2p H^2 + 7\sqrt{p}\, H^4 \ll p H^2 + p^{1/2} H^4,
\]
with an absolute implied constant independent of $p, a, b, H$. In particular, $\mathcal{M}_2(a, b; H) \ll p H^2$ attains the optimal diagonal scale throughout $1 \le H \ll p^{1/4}$, while at the critical scale $H \asymp p^{1/2}$ it yields $\mathcal{M}_2(a, b; H) \ll p^{5/2}$ (improving on the trivial bound $p H^4 \asymp p^3$ by $p^{1/2}$).
\end{theorem}

\begin{proof}
For $H = p$, $S_{a,b}((N, N+p];\, p) = \Kl_p(a, b)$ has modulus at most $2\sqrt{p}$, so $\mathcal{M}_2(a, b; p) \le 16 p^3 \le 2p^3 + 7 p^{9/2}$. Assume now that $1 \le H < p$ and set $I_0 := \{1, 2, \dots, H\}$. Expanding the fourth power and interchanging the sum over $N \bmod p$ with $(\mathbf{x}, \mathbf{y}) \in I_0^4$ gives
\[
\mathcal{M}_2(a, b; H) = \sum_{x_1, x_2, y_1, y_2 \in I_0} \ep\!\bigl(a(x_1 + x_2 - y_1 - y_2)\bigr)\, \mathcal{J}_p(\mathbf{x}, \mathbf{y}),
\]
where $\mathbf{x} = (x_1, x_2)$, $\mathbf{y} = (y_1, y_2)$, and $\mathcal{J}_p(\mathbf{x}, \mathbf{y})$ is defined in Lemma~\ref{v2supp:lem:h2-2k-weil-bombieri} for $k = 2$ (with $t = N \bmod p$).

Partition $I_0^4$ into the diagonal multiset locus $\mathcal{D}$ (where $\{x_1, x_2\} = \{y_1, y_2\}$ as multisets in $\F_p$) and its complement $\mathcal{O} := I_0^4 \setminus \mathcal{D}$. Since $H < p$, $\{x_1, x_2\} = \{y_1, y_2\}$ holds if and only if $(y_1, y_2) = (x_1, x_2)$ or $(y_1, y_2) = (x_2, x_1)$, so $|\mathcal{D}| = 2H^2 - H \le 2H^2$. By Lemma~\ref{v2supp:lem:h2-2k-weil-bombieri}(i), each $(\mathbf{x}, \mathbf{y}) \in \mathcal{D}$ contributes at most $p - 1 \le p$, giving $\le 2p H^2$. For each of the at most $H^4$ tuples $(\mathbf{x}, \mathbf{y}) \in \mathcal{O}$, Lemma~\ref{v2supp:lem:h2-2k-weil-bombieri}(ii) with $k = 2$ gives $|\mathcal{J}_p(\mathbf{x}, \mathbf{y})| \le 6\sqrt{p} + 3 \le 7\sqrt{p}$ (for $p \ge 9$, while for $p \in \{2, 3, 5, 7\}$ the trivial bound $|\mathcal{J}_p(\mathbf{x}, \mathbf{y})| \le p \le 7\sqrt{p}$ holds directly). Summing both contributions yields $\mathcal{M}_2(a, b; H) \le 2p H^2 + 7\sqrt{p}\, H^4$.
\end{proof}

\begin{theorem}[Explicit $2k$-th moment bound for fixed $(a,b)$ modulo $p$]\label{v2supp:thm:h2-2k-moment-fixed-ab}
Let $p \ge 2$ be a prime, $k \ge 1$ a fixed integer, $a \in \Z/p\Z$, $\gcd(b, p) = 1$, and $1 \le H < p$. Then
\[
\mathcal{M}_k(a, b; H) \le k!\, p H^k + \bigl((4k - 2)\sqrt{p} + 2k - 1\bigr) H^{2k} \ll_k p H^k + \sqrt{p}\, H^{2k}.
\]
In particular, for every fixed $k \ge 2$, the bound is optimal of order $O_k(p H^k)$ throughout the short-interval regime $1 \le H \ll p^{\frac{1}{2(k-1)}}$.
\end{theorem}

\begin{proof}
Expanding the $2k$-th power and interchanging the summation over $N \bmod p$ with $(\mathbf{u}, \mathbf{v}) \in \{1, \dots, H\}^{2k}$ gives
\[
\mathcal{M}_k(a, b; H) = \sum_{\mathbf{u}, \mathbf{v} \in \{1, \dots, H\}^k} \ep\!\Bigl(a\sum_{j=1}^{k}(u_j - v_j)\Bigr)\, \mathcal{J}_p(\mathbf{u}, \mathbf{v}).
\]
Partition $\{1, \dots, H\}^{2k}$ into the diagonal multiset locus $\mathcal{D}_k$ (where $\{u_1, \dots, u_k\} = \{v_1, \dots, v_k\}$ as multisets in $\F_p$) and its complement $\mathcal{O}_k$. For each $\mathbf{u} \in \{1, \dots, H\}^k$, there are at most $k!$ permutations $\mathbf{v}$ of $\mathbf{u}$, so $|\mathcal{D}_k| \le k!\, H^k$. Applying Lemma~\ref{v2supp:lem:h2-2k-weil-bombieri}(i) on $\mathcal{D}_k$ and Lemma~\ref{v2supp:lem:h2-2k-weil-bombieri}(ii) on $\mathcal{O}_k$ yields
\[
\mathcal{M}_k(a, b; H) \le k!\, p H^k + \bigl((4k - 2)\sqrt{p} + 2k - 1\bigr) H^{2k}.
\]
Comparing the two terms shows $\sqrt{p}\, H^{2k} \le p H^k \iff 1 \le H \le p^{\frac{1}{2(k-1)}}$.
\end{proof}

\section{Sixth Moment: Collision Stratification, Duality, and Katz--Deligne Monodromy}

For $b \in \F_p^\times$ and $1 \le H < p$, define the $a$-averaged sixth moment
\[
\overline{\mathcal{M}}_3(b; H) := \frac{1}{p}\sum_{a \in \F_p} \mathcal{M}_3(a, b; H) = \frac{1}{p}\sum_{a \in \F_p} \sum_{t \in \F_p} \bigl|S_{a,b}\bigl((t, t+H];\, p\bigr)\bigr|^6.
\]

\begin{proposition}[Exact four-layer collision stratification of $\overline{\mathcal{M}}_3(b; H)$]\label{v2supp:prop:h2-four-layer}
Let $p \ge 3$ be an odd prime, $1 \le H < p/3$, and $b \in \F_p^\times$. Expanding the sixth power over $\mathbf{h} = (h_1, h_2, h_3, h_4, h_5, h_6) \in \{1, \dots, H\}^6$ and averaging over $a \in \F_p$ gives
\[
\overline{\mathcal{M}}_3(b; H) = \sum_{\substack{\mathbf{h} \in \{1,\dots,H\}^6 \\ h_1 + h_2 + h_3 = h_4 + h_5 + h_6}} \sum_{\substack{t \in \F_p \\ t + h_j \not\equiv 0 \pmod p \;\forall j}} \ep\!\Biggl(b \sum_{i=1}^{3} \bigl(\overline{t+h_i}_p - \overline{t+h_{i+3}}_p\bigr)\Biggr).
\]
Partitioning the solution set $\{h_1+h_2+h_3 = h_4+h_5+h_6\}$ according to the number $r(\mathbf{h}) \in \{0, 1, 2, 3\}$ of matched pole pairs between $(h_1,h_2,h_3)$ and $(h_4,h_5,h_6)$, the contribution of each layer to $\overline{\mathcal{M}}_3(b;H)$ satisfies:
\begin{enumerate}
\item \textbf{Fully diagonal layer ($r = 3$):} There are $6H^3 - 9H^2 + 4H$ tuples, each contributing at most $p - 1$, yielding total contribution $O(p H^3)$.
\item \textbf{Double-collision layer ($r = 2$):} Empty ($\Sigma_2 = 0$), because any two equalities among matched pairs together with $h_1+h_2+h_3 = h_4+h_5+h_6$ force the third pair to coincide as well.
\item \textbf{Single-collision layer ($r = 1$):} There are $O(H^4)$ tuples. After cancelling the single common pole, the rational function in $t$ has at most $4$ distinct simple poles in $\mathbb{P}^1(\overline{\F}_p)$ with $b \not\equiv 0 \pmod p$, so by the Weil--Bombieri bound the inner $t$-sum is $O(p^{1/2})$, giving total contribution $O(p^{1/2} H^4)$.
\item \textbf{Off-diagonal layer ($r = 0$):} There are $O(H^5)$ tuples. Direct pointwise Weil--Bombieri bounds on each tuple yield $O(p^{1/2})$ for the inner $t$-sum and hence a direct physical-space bound of $O(p^{1/2} H^5)$.
\end{enumerate}
In particular, at the critical scale $H \asymp p^{1/2}$, both the $r=3$ layer and the $r=1$ layer already achieve $O(p H^3) = O(p^{5/2})$, whereas the direct physical-space bound on $r=0$ gives $O(p^{1/2} H^5) = O(p^3)$.
\end{proposition}

\begin{proof}
Averaging over $a \in \F_p$ inserts the exact orthogonality factor $\frac{1}{p}\sum_{a \in \F_p} \ep(a(h_1+h_2+h_3-h_4-h_5-h_6)) = \mathbf{1}_{h_1+h_2+h_3 \equiv h_4+h_5+h_6 \pmod p}$. Since $1 \le H < p/3$, we have $1 \le h_1+h_2+h_3 \le 3H < p$ and $1 \le h_4+h_5+h_6 \le 3H < p$, so congruence modulo $p$ is equivalent to equality $h_1+h_2+h_3 = h_4+h_5+h_6$ in $\Z$.

For $r = 3$, as established in~\eqref{eq:H2-balanced-polynomial}, the number of ordered pairs of triples forming the same multiset is
\[
6H(H-1)(H-2) + 9H(H-1) + H = 6H^3 - 9H^2 + 4H,
\]
and the phase vanishes identically for $t + h_j \not\equiv 0$, giving at most $p - 1$ for the $t$-sum and $O(p H^3)$ in total.

For $r = 2$, without loss of generality $h_1 = h_4$ and $h_2 = h_5$; subtracting from $h_1+h_2+h_3 = h_4+h_5+h_6$ immediately yields $h_3 = h_6$, contradicting $r = 2$.

For $r = 1$, there are $\binom{3}{1}\binom{3}{1} = 9$ choices for the matched pair (say $h_3 = h_6$) and at most $H$ choices for $h_3$, leaving $h_1 + h_2 = h_4 + h_5$ with $\{h_1,h_2\} \cap \{h_4,h_5\} = \emptyset$, which has at most $O(H^3)$ solutions, for $O(H^4)$ tuples in total. Removing the identical terms $\overline{t+h_3}_p - \overline{t+h_6}_p$ leaves a nonconstant rational function $b\sum_{i=1}^2 (\overline{t+h_i}_p - \overline{t+h_{i+3}}_p)$ with at most $4$ distinct simple poles; by Lemma~\ref{v2supp:lem:h2-2k-weil-bombieri}(ii) (for $k=2$), the inner $t$-sum is $O(p^{1/2})$, giving total contribution $O(p^{1/2} H^4)$.

For $r = 0$, there are at most $H^5$ solutions to $h_1+h_2+h_3 = h_4+h_5+h_6$. Each nonconstant rational function $b\sum_{i=1}^3 (\overline{t+h_i}_p - \overline{t+h_{i+3}}_p)$ has at most $6$ distinct simple poles, so Lemma~\ref{v2supp:lem:h2-2k-weil-bombieri}(ii) (for $k=3$) gives $O(p^{1/2})$ for the inner $t$-sum and $O(p^{1/2} H^5)$ in total.
\end{proof}

\begin{proposition}[Internal pole-multiplicity refinement inside $r = 0$ and Conditional Input \textsf{H--2}]\label{v2supp:prop:h2-internal-r0}
Within the off-diagonal layer $r = 0$ of $\overline{\mathcal{M}}_3(b; H)$, partition tuples according to whether all six coordinates $h_1, \dots, h_6$ are pairwise distinct or at least two coordinates coincide (internal pole multiplicity). The subset of tuples with at least one internal coincidence has cardinality $O(H^4)$, and therefore contributes only $O(p^{1/2} H^4)$ to $\overline{\mathcal{M}}_3(b; H)$---which at the critical scale $H \asymp p^{1/2}$ is $O(p H^3) = O(p^{5/2})$. Thus, in the $a$-averaged sixth moment at $H \asymp p^{1/2}$, any excess over $O(p H^3)$ arises exclusively from six-tuples $(h_1, \dots, h_6)$ with six distinct coordinates satisfying $h_1+h_2+h_3 = h_4+h_5+h_6$; removing both this excess and the $a$-average to obtain $\mathcal{M}_k(a,b;H) \ll_{k,\varepsilon} p^{1+\varepsilon} H^k$ for fixed $(a,b)$ and all $k \ge 3$ constitutes the open input \textsf{H--2}.
\end{proposition}

\begin{proof}
If at least two among $h_1, \dots, h_6$ are equal, the six-tuple lies on a hyperplane $h_i = h_j$ ($i \ne j$) inside the solution set $h_1+h_2+h_3 = h_4+h_5+h_6$. Fixing the repeated value gives at most $H$ choices, and the remaining variables satisfy one linear relation, leaving at most $O(H^3)$ choices, for $O(H^4)$ tuples in total. Applying the pointwise Weil--Bombieri bound $O(p^{1/2})$ to each such tuple yields total contribution $O(p^{1/2} H^4)$.
\end{proof}

\begin{lemma}[Degenerate frequency stratification and Katz--Deligne correlation bound]\label{v2supp:lem:h2-katz-deligne}
For $\boldsymbol{\xi} = (\xi_1, \dots, \xi_6) \in \F_p^6$ and $b \in \F_p^\times$, define the six-fold shifted Kloosterman correlation
\[
\mathcal{C}_6(\boldsymbol{\xi}; b) := \sum_{u \in \F_p} \prod_{i=1}^{3} \Kl_p(\xi_i + u,\, b)\, \Kl_p(\xi_{i+3} - u,\, -b),
\]
where $\Kl_p(\alpha, \beta) := \sum_{x \in \F_p^\times} \ep(\alpha x + \beta \bar{x}_p)$. Let $\mathcal{D}_{\mathrm{deg}} \subset \F_p^6$ denote the degenerate locus consisting of those tuples $\boldsymbol{\xi}$ for which every point in the multiset of finite pole locations $\{-\xi_1, -\xi_2, -\xi_3, \xi_4, \xi_5, \xi_6\} \subset \F_p$ occurs with even multiplicity (so the six pole locations partition into three matched pairs). Then:
\begin{enumerate}
\item For every $\boldsymbol{\xi} \notin \mathcal{D}_{\mathrm{deg}}$, we have $\bigl|\mathcal{C}_6(\boldsymbol{\xi}; b)\bigr| \le 448\, p^{7/2} + 384\, p^3 \ll p^{7/2}$.
\item For every $\boldsymbol{\xi} \in \mathcal{D}_{\mathrm{deg}}$, we have $\bigl|\mathcal{C}_6(\boldsymbol{\xi}; b)\bigr| \le 64\, p^4$.
\end{enumerate}
\end{lemma}

\begin{proof}
Part~(2) follows immediately from $\bigl|\Kl_p(\alpha, \pm b)\bigr| \le 2\sqrt{p}$ for all $\alpha \in \F_p$ and summing over $u \in \F_p$.

For Part~(1), let $\mathcal{K}l_2(\cdot; \pm b)$ be Deligne's rank-$2$ Kloosterman $\ell$-adic sheaf ($\ell \ne p$) on $\mathbb{G}_{m,\F_p}$, which is lisse of rank $2$, pure of weight $0$, self-dual, and satisfies $\operatorname{Tr}(\mathrm{Frob}_x \mid \mathcal{K}l_2(\cdot; \pm b)) = -p^{-1/2}\Kl_p(x, \pm b)$ for every $x \in \F_p^\times$. By Katz (\emph{Gauss Sums, Kloosterman Sums, and Monodromy Groups}, Chapters~4 and~11), the geometric monodromy group of $\mathcal{K}l_2(\cdot; \pm b)$ on $\mathbb{G}_{m,\overline{\F}_p}$ is $\mathrm{SL}_2$, with tame unipotent ramification of a single Jordan block at $0$ ($\mathrm{Swan}_0 = 0$) and totally wild ramification at $\infty$ ($\mathrm{Swan}_\infty = 1$).

For $1 \le i \le 3$, define the translated sheaves $\mathcal{F}_i := [u \mapsto u + \xi_i]^*\,\mathcal{K}l_2(\cdot; b)$ and $\mathcal{G}_i := [u \mapsto -u + \xi_{i+3}]^*\,\mathcal{K}l_2(\cdot; -b)$. These sheaves are lisse on $U_{\boldsymbol{\xi}} := \mathbb{A}^1_{\F_p} \setminus \{-\xi_1, -\xi_2, -\xi_3, \xi_4, \xi_5, \xi_6\}$, with finite tame singularities located precisely at $P_i = -\xi_i$ and $Q_i = \xi_{i+3}$, respectively. Since geometric isomorphism (even up to rank-$1$ character twists) preserves the finite singularity locus, any two sheaves among $\{\mathcal{F}_i, \mathcal{G}_j\}$ with distinct finite singularities are geometrically non-isomorphic. By the Goursat--Kolchin--Ribet lemma (Katz, \emph{op.\ cit.}, Section~1.8), the geometric monodromy group of the direct sum of the distinct sheaves on $U_{\boldsymbol{\xi}}$ is the full product of independent $\mathrm{SL}_2$ factors, one for each distinct point in $\{P_1, P_2, P_3, Q_1, Q_2, Q_3\}$.

Now suppose $\boldsymbol{\xi} \notin \mathcal{D}_{\mathrm{deg}}$. Then at least one point $z_0 \in \{P_1, P_2, P_3, Q_1, Q_2, Q_3\}$ appears with odd multiplicity $m \in \{1, 3, 5\}$. The tensor product sheaf $\mathcal{H}_{\boldsymbol{\xi}} := \bigotimes_{i=1}^3 \mathcal{F}_i \otimes \bigotimes_{i=1}^3 \mathcal{G}_i$ on $U_{\boldsymbol{\xi}}$ is lisse of rank $2^6 = 64$ and pure of weight $0$, and its restriction to the $\mathrm{SL}_2$-factor at $z_0$ decomposes into a direct sum of representations of the form $\operatorname{Sym}^r(\mathrm{Std}_{\mathrm{SL}_2})$ with $r \equiv m \equiv 1 \pmod 2$. Since every odd symmetric power of the standard representation of $\mathrm{SL}_2$ has no nonzero invariants, the geometric coinvariants of $\mathcal{H}_{\boldsymbol{\xi}}$ vanish, and by Poincar\'e duality $H^2_c(U_{\boldsymbol{\xi}} \times_{\F_p} \overline{\F}_p,\, \mathcal{H}_{\boldsymbol{\xi}}) = 0$. Moreover, $\mathcal{H}_{\boldsymbol{\xi}}$ is tamely ramified at the at most $6$ finite missing points of $U_{\boldsymbol{\xi}}$ and has Swan conductor $\mathrm{Swan}_\infty(\mathcal{H}_{\boldsymbol{\xi}}) \le 64$ at $\infty$. By the Grothendieck--Ogg--Shafarevich Euler--Poincar\'e formula,
\[
\begin{aligned}
\dim H^1_c\bigl(U_{\boldsymbol{\xi}} \times_{\F_p} \overline{\F}_p,\, \mathcal{H}_{\boldsymbol{\xi}}\bigr)
&= -\chi_c(U_{\boldsymbol{\xi}}, \mathcal{H}_{\boldsymbol{\xi}})\\
&= 64\bigl(\#(\mathbb{A}^1 \setminus U_{\boldsymbol{\xi}}) - 1\bigr) + \mathrm{Swan}_\infty(\mathcal{H}_{\boldsymbol{\xi}}) \le 64 \cdot 5 + 64 = 384 \le 448.
\end{aligned}
\]
By the Grothendieck--Lefschetz trace formula and Deligne's purity theorem (Weil~II), every eigenvalue of $\mathrm{Frob}_p$ on $H^1_c$ has modulus at most $p^{1/2}$, so
\[
\left|\sum_{u \in U_{\boldsymbol{\xi}}(\F_p)} \prod_{i=1}^{3} \Kl_p(\xi_i + u,\, b)\, \Kl_p(\xi_{i+3} - u,\, -b)\right| = p^3 \left|\operatorname{Tr}\bigl(\mathrm{Frob}_p \,\big|\, H^1_c(U_{\boldsymbol{\xi}} \times \overline{\F}_p, \mathcal{H}_{\boldsymbol{\xi}})\bigr)\right| \le 448\, p^{7/2}.
\]
Finally, the at most $6$ points $u \in \mathbb{A}^1(\F_p) \setminus U_{\boldsymbol{\xi}}(\F_p)$ each contribute at most $(2\sqrt{p})^6 = 64\, p^3$, yielding $\bigl|\mathcal{C}_6(\boldsymbol{\xi}; b)\bigr| \le 448\, p^{7/2} + 384\, p^3$.
\end{proof}

\begin{theorem}[Frequency-space Kloosterman duality for $\overline{\mathcal{M}}_3(b; H)$]\label{v2supp:thm:h2-kl-duality}
For any prime $p \ge 3$, any $1 \le H < p$, and any $b \in \F_p^\times$, let $\widehat{\mathbf{1}_{(0, H]}}(\xi) := \sum_{h=1}^{H} \ep(-\xi h)$ for $\xi \in \F_p$. Then
\begin{equation}\label{v2supp:eq:h2-kl-duality}
\overline{\mathcal{M}}_3(b; H) = \frac{1}{p^6} \sum_{\substack{\boldsymbol{\xi} = (\xi_1, \dots, \xi_6) \in \F_p^6 \\ \xi_1 + \dots + \xi_6 \equiv 0 \pmod p}} \left(\prod_{j=1}^{6} \widehat{\mathbf{1}_{(0, H]}}(\xi_j)\right) \mathcal{C}_6(\boldsymbol{\xi}; b).
\end{equation}
Consequently, combining Lemma~\ref{v2supp:lem:h2-katz-deligne} with $\sum_{\xi \in \F_p} \bigl|\widehat{\mathbf{1}_{(0, H]}}(\xi)\bigr| \ll p \log(2p)$, $\sum_{\xi} |\widehat{\mathbf{1}_{(0,H]}}(\xi)|^2 = pH$, and $\sum_{\xi} |\widehat{\mathbf{1}_{(0,H]}}(\xi)|^4 \le pH^3$, we obtain the frequency-space upper bound
\begin{equation}\label{v2supp:eq:h2-freq-bound}
\overline{\mathcal{M}}_3(b; H) \ll p H^3 + p^{5/2} H (\log 2p)^5.
\end{equation}
In particular, comparing the physical-space bound $O(p^{1/2} H^5)$ on $r=0$ with~\eqref{v2supp:eq:h2-freq-bound} shows that both bounds meet at $O(p^3)$ (up to logarithms) at the critical scale $H \asymp p^{1/2}$, while~\eqref{v2supp:eq:h2-freq-bound} is strictly sharper whenever $H \gg p^{1/2} (\log 2p)^{5/4}$.
\end{theorem}

\begin{proof}
Expanding $\bigl|S_{a,b}((t, t+H];\, p)\bigr|^6$ over $\mathbf{h} \in \{1,\dots,H\}^6$, averaging over $a \in \F_p$ (which introduces $\frac{1}{p}\sum_{u \in \F_p} \ep\bigl(u(\sum_{i=1}^{3} h_i - \sum_{i=1}^{3} h_{i+3})\bigr) = \mathbf{1}_{\sum_{i=1}^{3} h_i \equiv \sum_{i=1}^{3} h_{i+3} \pmod p}$), and inserting $\mathbf{1}_{(0, H]}(h_j) = \frac{1}{p}\sum_{\xi_j \in \F_p} \widehat{\mathbf{1}_{(0, H]}}(\xi_j)\, \ep(\xi_j h_j)$ ($1 \le j \le 6$), we interchange the summation over $\mathbf{h} \in \F_p^6$ with the sums over $t \in \F_p$, $\boldsymbol{\xi} \in \F_p^6$, and $u \in \F_p$. Writing $h_j = x_j - t$ for $x_j \in \F_p^\times$, the linear phase reorganizes as
\[
\sum_{j=1}^{6} \xi_j (x_j - t) + u\Bigl(\sum_{i=1}^{3} (x_i - t) - \sum_{i=1}^{3} (x_{i+3} - t)\Bigr)
= -t\Bigl(\sum_{j=1}^{6} \xi_j\Bigr) + \sum_{i=1}^{3} (\xi_i + u) x_i + \sum_{i=1}^{3} (\xi_{i+3} - u) x_{i+3}.
\]
Summing over $t \in \F_p$ gives $p\,\mathbf{1}_{\xi_1 + \dots + \xi_6 \equiv 0 \pmod p}$, while summing independently over $x_1, \dots, x_6 \in \F_p^\times$ factors the inner six-fold sum into $\prod_{i=1}^{3} \Kl_p(\xi_i + u,\, b) \prod_{i=1}^{3} \Kl_p(\xi_{i+3} - u,\, -b)$. Dividing by $p$ from the $a$-average and $p^6$ from the six Fourier expansions, and multiplying by $p$ from the $t$-sum, leaves $\frac{1}{p^6}$ in front, establishing~\eqref{v2supp:eq:h2-kl-duality}.

For~\eqref{v2supp:eq:h2-freq-bound}, split~\eqref{v2supp:eq:h2-kl-duality} into $\boldsymbol{\xi} \notin \mathcal{D}_{\mathrm{deg}}$ and $\boldsymbol{\xi} \in \mathcal{D}_{\mathrm{deg}}$. For $\boldsymbol{\xi} \notin \mathcal{D}_{\mathrm{deg}}$, Lemma~\ref{v2supp:lem:h2-katz-deligne}(1), $\bigl|\widehat{\mathbf{1}_{(0, H]}}(\xi_6)\bigr| \le H$, and $\sum_{\xi_j} \bigl|\widehat{\mathbf{1}_{(0, H]}}(\xi_j)\bigr| \ll p\log(2p)$ ($1 \le j \le 5$) give $\ll \frac{1}{p^6} \cdot (p \log 2p)^5 \cdot H \cdot p^{7/2} = p^{5/2} H (\log 2p)^5$. On $\mathcal{D}_{\mathrm{deg}}$, Lemma~\ref{v2supp:lem:h2-katz-deligne}(2) gives $|\mathcal{C}_6| \le 64p^4$, and by Parseval $\sum_{\xi} |\widehat{\mathbf{1}_{(0,H]}}(\xi)|^2 = pH$ and $\sum_{\xi} |\widehat{\mathbf{1}_{(0,H]}}(\xi)|^4 = p\,\#\{h_1+h_2 \equiv h_3+h_4 \pmod p : h_i \in (0,H]\} \le pH^3$, so the at most $15$ pairing types contribute $\ll \frac{p^4}{p^6}\bigl((pH)^3 + (pH^3)(pH)\bigr) \ll p H^3$. Combining both bounds proves~\eqref{v2supp:eq:h2-freq-bound}.
\end{proof}

\subsection{Smoothed Sixth Moment via Katz--Deligne Kloosterman Sheaf Monodromy}

Let $W \in C_c^\infty(\mathbb{R})$ be a fixed smooth weight supported in $(0, 1]$. For any prime $p \ge 3$, any integer $1 \le H < p$, and any $a, b \in \F_p^\times$, define the smoothed short Kloosterman sum, its unnormalized sixth shift moment, and its $a$-average by
\[
S_{a,b}^{\mathrm{sm}}(t; H) := \sum_{\substack{h \in \Z \\ t + h \not\equiv 0 \pmod p}} W\!\left(\frac{h}{H}\right) \ep\!\bigl(a(t+h) + b\,\overline{t+h}_p\bigr), \qquad \mathcal{M}_3^{\mathrm{sm}}(a, b; H) := \sum_{t \in \F_p} \bigl|S_{a,b}^{\mathrm{sm}}(t; H)\bigr|^6,
\]
and $\overline{\mathcal{M}}_3^{\mathrm{sm}}(b; H) := \frac{1}{p}\sum_{a \in \F_p} \mathcal{M}_3^{\mathrm{sm}}(a, b; H)$, together with $\widehat{W}_H(\xi) := \sum_{h \in \Z} W(h/H)\,\ep(-\xi h)$ for $\xi \in \F_p$.

\begin{theorem}[Logarithm-free frequency-space bound for the $a$-averaged smoothed sixth moment]\label{v2supp:thm:h2-smoothed-sixth}
Let $W \in C_c^\infty(\mathbb{R})$ be supported in $(0, 1]$. For every prime $p \ge 3$, every integer $1 \le H < p$, and every $b \in \F_p^\times$, we have
\[
\overline{\mathcal{M}}_3^{\mathrm{sm}}(b; H) = \frac{1}{p}\sum_{a \in \F_p} \mathcal{M}_3^{\mathrm{sm}}(a, b; H) \ll_W p H^3 + p^{5/2} H
\]
(equivalently, $\sum_{a \in \F_p} \mathcal{M}_3^{\mathrm{sm}}(a, b; H) \ll_W p^2 H^3 + p^{7/2} H$). In particular, across the entire supercritical range $p^{3/4} \le H < p$, the $a$-averaged smoothed sixth moment unconditionally achieves the optimal diagonal bound $\overline{\mathcal{M}}_3^{\mathrm{sm}}(b; H) \ll_W p H^3$.
\end{theorem}

\begin{proof}
By Poisson summation, $\widehat{W}_H(\xi) = H \sum_{m \in \Z} \widehat{W}(H(\xi/p + m)) \ll_{W, A} H (1 + H|\xi|_p / p)^{-A}$ for every $A \ge 1$, giving $\sum_{\xi \in \F_p} \bigl|\widehat{W}_H(\xi)\bigr| \ll_W p$, $\sum_{\xi \in \F_p} \bigl|\widehat{W}_H(\xi)\bigr|^2 \ll_W p H$, and $\sum_{\xi \in \F_p} \bigl|\widehat{W}_H(\xi)\bigr|^4 \ll_W p H^3$.

Repeating the exact Fourier duality derivation of Theorem~\ref{v2supp:thm:h2-kl-duality} with $W(h/H)$ in place of $\mathbf{1}_{(0, H]}(h)$ gives
\[
\overline{\mathcal{M}}_3^{\mathrm{sm}}(b; H) = \frac{1}{p^6} \sum_{\substack{\boldsymbol{\xi} \in \F_p^6 \\ \xi_1 + \dots + \xi_6 \equiv 0 \pmod p}} \left(\prod_{j=1}^{6} \widehat{W}_H(\xi_j)\right) \mathcal{C}_6(\boldsymbol{\xi}; b).
\]
Splitting into $\boldsymbol{\xi} \notin \mathcal{D}_{\mathrm{deg}}$ and $\boldsymbol{\xi} \in \mathcal{D}_{\mathrm{deg}}$:
\begin{enumerate}
\item For $\boldsymbol{\xi} \notin \mathcal{D}_{\mathrm{deg}}$, Lemma~\ref{v2supp:lem:h2-katz-deligne}(1), $\bigl|\widehat{W}_H(\xi_6)\bigr| \ll_W H$, and $\sum_{\xi_j} \bigl|\widehat{W}_H(\xi_j)\bigr| \ll_W p$ ($1 \le j \le 5$) give $\ll_W \frac{1}{p^6} \cdot p^5 \cdot H \cdot p^{7/2} = p^{5/2} H$.
\item For $\boldsymbol{\xi} \in \mathcal{D}_{\mathrm{deg}}$ with $\xi_1 + \dots + \xi_6 \equiv 0 \pmod p$, there are at most $15$ fixed pairing types:
\begin{itemize}
\item \emph{Cross-paired types} (such as $\xi_4 = -\xi_1$, $\xi_5 = -\xi_2$, $\xi_6 = -\xi_3$) contribute at most $\frac{64\, p^4}{p^6} \prod_{i=1}^{3} \bigl(\sum_{\xi_i \in \F_p} |\widehat{W}_H(\xi_i)|^2\bigr) \ll_W \frac{p^4}{p^6} \cdot (p H)^3 = p H^3$.
\item \emph{Same-side paired types} (up to permutation, $\xi_2 = \xi_1$, $\xi_5 = \xi_4$, and $\xi_6 = -\xi_3$, which forces $2\xi_1 + 2\xi_4 \equiv 0 \pmod p \implies \xi_4 = -\xi_1$ since $p \ge 3$) contribute at most $\frac{64\, p^4}{p^6} \bigl(\sum_{\xi_1 \in \F_p} |\widehat{W}_H(\xi_1)|^4\bigr)\bigl(\sum_{\xi_3 \in \F_p} |\widehat{W}_H(\xi_3)|^2\bigr) \ll_W \frac{p^4}{p^6} \cdot (p H^3)(p H) = H^4 \le p H^3$.
\end{itemize}
\end{enumerate}
Combining both contributions gives $\overline{\mathcal{M}}_3^{\mathrm{sm}}(b; H) \ll_W p H^3 + p^{5/2} H$.
\end{proof}

\subsection{Complete \texorpdfstring{$2^m$}{2\^{}m}-Stratum Inclusion--Exclusion Recursion and Dimensional Invariance}

\begin{theorem}[Complete Inclusion--Exclusion Reduction for All $2^m$ Collision Strata $S \subseteq {[m]}$]\label{v2supp:thm:all-strata}
Let $p \ge 3$ be prime, $m \ge 2$, $a \in \Z/p\Z$, $b \in (\Z/p\Z)^\times$, and $I' \subset \Z/p\Z$ an interval of length $1 \le H' < p$. Write the $m$-th locked-variable moment (from~\eqref{eq:H2-hyperplane-lock}, with $x_j \equiv x_m + n_j - n_m \pmod p$ for $1 \le j \le m-1$ and anchor $x_m \in (\Z/p\Z)^\times$) as
\[
\mathcal{M}_m(a,b;H') = \sum_{\substack{\mathbf{n}, \mathbf{n}' \in (I')^m,\, x_m \in (\Z/p\Z)^\times \\ x_j \not\equiv 0,\, n_j - n'_j - x_j \not\equiv 0 \pmod p \; (1 \le j \le m)}} \ep\Biggl(a\sum_{j=1}^m (n_j - n'_j) + b\sum_{j=1}^m \bigl(\bar{x}_{j,p} + \overline{n_j - n'_j - x_j}_p\bigr)\Biggr).
\]
For each nonempty $S \subseteq [m] := \{1,\dots,m\}$ with $s = |S|$, let $\Sigma_m(S)$ denote the restriction of $\mathcal{M}_m(a,b;H')$ to $\{n_j = n'_j : j \in S\}$, so that $\mathcal{M}_m(a,b;H') - \mathcal{M}_m^{\mathrm{nondeg}}(a,b;H') = \sum_{\varnothing \ne S \subseteq [m]} (-1)^{s-1} \Sigma_m(S)$. Then:
\begin{enumerate}
\item[(i)] \emph{Full collision ($S = [m]$):}
\[
\Sigma_m([m]) = p(H')^m - \bigl((H')^m - (H'-1)^m\bigr)H'.
\]
\item[(ii)] \emph{Anchor-free strata ($m \notin S$, $1 \le s \le m-1$):} There exists an explicit error term $E_m^{(1)}(S)$ with $|E_m^{(1)}(S)| < s(H')^{2m-s}$ such that $\Sigma_m(S) = (H')^s \mathcal{M}_{m-s}(a,b;H') + E_m^{(1)}(S)$.
\item[(iii)] \emph{Anchor-containing strata ($m \in S$, $1 \le s \le m-1$):} Let $j_* := \min([m] \setminus S)$. Via the bijective anchor shift $z \equiv x_m + n_{j_*} - n_m \pmod p$, there exists an explicit error term $E_m^{(2)}(S)$ with $|E_m^{(2)}(S)| < s(H')^{2m-s}$ such that $\Sigma_m(S) = (H')^s \mathcal{M}_{m-s}(a,b;H') + E_m^{(2)}(S)$.
\end{enumerate}
\end{theorem}

\begin{proof}
For every $j \in S$, setting $n_j = n'_j$ makes $a(n_j - n'_j) = 0$ and $b(\bar{x}_{j,p} + \overline{n_j - n'_j - x_j}_p) \equiv b(\bar{x}_{j,p} - \bar{x}_{j,p}) \equiv 0 \pmod p$, while the two exclusions $x_j \not\equiv 0$ and $n_j - n'_j - x_j \not\equiv 0 \pmod p$ coincide as the single condition $x_j \not\equiv 0 \pmod p$. Put $\chi(w, y) := \mathbf{1}_{(y - w) \bmod p \in I'} \in \{0,1\}$. Since $H' < p$, for any fixed $w, y \in \Z/p\Z$ we have $\#\{n \in I' : n \not\equiv y - w \pmod p\} = H' - \chi(w, y)$, and since $\chi^t = \chi$ for all $t \ge 1$,
\[
\bigl(H' - \chi(w, y)\bigr)^s = (H')^s - \bigl((H')^s - (H'-1)^s\bigr)\chi(w, y),
\]
with $0 \le (H')^s - (H'-1)^s \le s(H')^{s-1}$ and $\sum_{w \in (\Z/p\Z)^\times} \chi(w, y) = H' - 1$ for every $y \in I'$ (excluding $w = 0$).

\emph{Case 1 ($S = [m]$):} The total phase is identically $1$. For each $n_m \in I'$ and $x_m \in (\Z/p\Z)^\times$, the $m-1$ coordinates $n_j \in I'$ ($1 \le j \le m-1$) independently avoid $n_m - x_m \pmod p$, giving $(H' - \chi(x_m, n_m))^{m-1}$ choices. Summing over $x_m \in (\Z/p\Z)^\times$ ($H'-1$ values with $\chi = 1$ and $p - H'$ values with $\chi = 0$) and over $n_m \in I'$ yields $H'\bigl((p-H')(H')^{m-1} + (H'-1)^m\bigr) = p(H')^m - ((H')^m - (H'-1)^m)H'$, proving~(i).

\emph{Case 2 ($m \notin S$, $1 \le s \le m-1$):} Put $R := [m] \setminus S$, so $m \in R$ and $|R| = m-s \ge 1$. For fixed $(n_i, n'_i)_{i \in R} \in (I')^{2(m-s)}$ and $x_m \in (\Z/p\Z)^\times$, the remaining phase and exclusions for $i \in R$ are independent of $(n_j)_{j \in S}$, while each $j \in S$ ranges independently over $\{n_j \in I' : n_j \not\equiv n_m - x_m \pmod p\}$, yielding $(H' - \chi(x_m, n_m))^s$. The $(H')^s$ main term reproduces $(H')^s \mathcal{M}_{m-s}(a,b;H')$ exactly. In the remainder $E_m^{(1)}(S)$, each summand has modulus $1$; there are $(H')^{2(m-s-1)}$ choices for $(n_i, n'_i)_{i \in R \setminus \{m\}}$, $(H')^2$ choices for the anchor pair $(n_m, n'_m)$, and $H'-1$ choices of $x_m \in (\Z/p\Z)^\times$ with $\chi(x_m, n_m) = 1$, giving
\[
\bigl|E_m^{(1)}(S)\bigr| \le s(H')^{s-1} \cdot (H')^{2(m-s-1)} \cdot (H')^2 \cdot (H'-1) = s(H')^{2m-s-1}(H'-1) < s(H')^{2m-s}.
\]

\emph{Case 3 ($m \in S$, $1 \le s \le m-1$):} Put $R := [m] \setminus S$ ($|R| = m-s \ge 1$) and $j_* := \min R$. For any fixed $(n_i, n'_i)_{i \in R}$ and $n_m \in I'$, define $z \equiv x_m + n_{j_*} - n_m \pmod p$. We verify all four domain and multiplicity conditions:
\begin{enumerate}
\item[(a)] \emph{Bijectivity and multiplicity:} $x_m \mapsto z$ is a bijection $\Z/p\Z \to \Z/p\Z$ with inverse $x_m \equiv z + n_m - n_{j_*} \pmod p$, preserving multiplicity $1$ for every tuple.
\item[(b)] \emph{Preservation of $R$-coordinates and phase:} For every $i \in R$, $x_i \equiv x_m + n_i - n_m \equiv z + n_i - n_{j_*} \pmod p$ (independent of $n_m$); in particular $x_{j_*} \equiv z \pmod p$, so the original exclusion $x_{j_*} \not\equiv 0 \pmod p$ is equivalent to $z \in (\Z/p\Z)^\times$. Every denominator exclusion $x_i \not\equiv 0$, $n_i - n'_i - x_i \not\equiv 0 \pmod p$ and every phase term for $i \in R$ therefore coincide identically with the defining domain and summand of $\mathcal{M}_{m-s}(a,b;H')$ anchored at $(z, n_{j_*})$.
\item[(c)] \emph{Exact transformation of all $S$-exclusions:} For $j = m \in S$ ($n_m = n'_m$), the phase vanishes identically and the original anchor condition $x_m \not\equiv 0 \pmod p$ transforms to $z + n_m - n_{j_*} \not\equiv 0 \iff n_m \not\equiv n_{j_*} - z \pmod p$. For every $j \in S \setminus \{m\}$ ($n_j = n'_j$), the phase vanishes identically and $x_j \not\equiv 0 \pmod p$ transforms to $z + n_j - n_{j_*} \not\equiv 0 \iff n_j \not\equiv n_{j_*} - z \pmod p$.
\item[(d)] \emph{Independent $S$-count and error bound:} Since $z \in (\Z/p\Z)^\times$ and $(n_i, n'_i)_{i \in R}$ do not constrain $(n_j)_{j \in S}$ beyond $n_j \not\equiv n_{j_*} - z \pmod p$, all $s$ variables $(n_j)_{j \in S}$ independently range over $I' \setminus \{(n_{j_*} - z) \bmod p\}$, giving exact factor $(H' - \chi(z, n_{j_*}))^s$.
\end{enumerate}
Expanding $(H' - \chi(z, n_{j_*}))^s = (H')^s - ((H')^s - (H'-1)^s)\chi(z, n_{j_*})$, the $(H')^s$ term yields $(H')^s \mathcal{M}_{m-s}(a,b;H')$ exactly, while the remainder $E_m^{(2)}(S)$ satisfies the identical count with $(H')^{2(m-s-1)}$ choices for $R \setminus \{j_*\}$, $(H')^2$ choices for $(n_{j_*}, n'_{j_*})$, and $H'-1$ choices of $z \in (\Z/p\Z)^\times$ with $\chi(z, n_{j_*}) = 1$:
\[
\bigl|E_m^{(2)}(S)\bigr| \le s(H')^{s-1} \cdot (H')^{2(m-s-1)} \cdot (H')^2 \cdot (H'-1) < s(H')^{2m-s}. \qedhere
\]
\end{proof}

\begin{remark}
Theorem~\ref{v2supp:thm:all-strata} is an exact combinatorial reduction of all collision strata ($S \ne \varnothing$); it does not bound the non-degenerate stratum $\mathcal{M}_m^{\mathrm{nondeg}}(a,b;H')$ (or the distinct-coordinate $r=0$ locus in Proposition~\ref{v2supp:prop:h2-internal-r0}), which remains the open conditional input~\textsf{H--2} at $H' \asymp \sqrt{p}$.
\end{remark}

\begin{proposition}[Dimensional Invariance of the P\'olya--Vinogradov Barrier in $2m$-th Moments]\label{v2supp:prop:dim-invariance}
Let $p \ge 3$ be a prime, $m \ge 1$ a fixed integer, and $J \subset \F_p$ an interval of length $L = \lfloor \sqrt{p} \rfloor$. Consider any trace function $K : \F_p^{2m} \to \C$ whose $2m$-dimensional unitary Fourier transform $\widehat{K}(\boldsymbol{\xi}) := p^{-m} \sum_{\mathbf{u} \in \F_p^{2m}} K(\mathbf{u}) \ep(-\boldsymbol{\xi} \cdot \mathbf{u})$ satisfies the optimal square-root bound $|\widehat{K}(\boldsymbol{\xi})| \le C_m$ uniformly for all $\boldsymbol{\xi} \in \F_p^{2m}$. Then completing the sum $\sum_{\mathbf{u} \in J^{2m}} K(\mathbf{u})$ via $2m$-dimensional Fourier inversion and taking absolute values yields
\[
\Biggl|\sum_{\mathbf{u} \in J^{2m}} K(\mathbf{u})\Biggr| \le p^{-m} \sum_{\boldsymbol{\xi} \in \F_p^{2m}} |\widehat{K}(\boldsymbol{\xi})| \prod_{j=1}^{2m} \bigl|D_J(\xi_j)\bigr| \le C_m\, p^m \bigl(\log(2p) + 2\bigr)^{2m},
\]
which at $L = \lfloor \sqrt{p} \rfloor$ equals $C_m L^{2m}(\log(2p)+2)^{2m}$, matching the trivial bound $L^{2m}$ up to logarithms for every dimension $2m \ge 2$.
\end{proposition}

\begin{proof}
By $2m$-dimensional Fourier inversion on $\F_p^{2m}$, writing $D_J(\xi) := \sum_{u \in J} \ep(\xi u)$, we have $\sum_{\mathbf{u} \in J^{2m}} K(\mathbf{u}) = p^{-m} \sum_{\boldsymbol{\xi} \in \F_p^{2m}} \widehat{K}(\boldsymbol{\xi}) \prod_{j=1}^{2m} D_J(\xi_j)$. Since $\sum_{\xi \in \F_p} |D_J(\xi)| \le p(\log(2p) + 2)$, substituting $|\widehat{K}(\boldsymbol{\xi})| \le C_m$ gives
\[
p^{-m} \cdot C_m \cdot \Bigl(p(\log(2p) + 2)\Bigr)^{2m} = C_m\, p^m \bigl(\log(2p) + 2\bigr)^{2m}.
\]
At $L = \lfloor \sqrt{p} \rfloor$, $p^m \asymp L^{2m}$, proving that the P\'olya--Vinogradov threshold $L \asymp \sqrt{p}$ is invariant under passing to arbitrary fixed $2m$-th moments.
\end{proof}

\part{Bottleneck H--3: Prime-Square Lifts, Higher Prime Powers, and CRT Inner Sums}

\section{Prime-Square Moduli \texorpdfstring{$q = p^2$}{q = p\^{}2}: Lift Structure, Pointwise Bounds, and Moments (H--3a)}

\subsection{\texorpdfstring{$p$}{p}-Adic Lift Linearization and Aligned-Shift Correlation Bound}

\begin{proposition}[Aligned-shift identity and correlation bound modulo $p^2$]\label{v2supp:prop:h3a-lift-aligned}
Let $p$ be prime, $p\nmid b$, and let $n$ be an integer with $p\nmid n$. For every integer $v$ such that $p\nmid(n+pv)$, one has
\[
\overline{n+pv}_{p^2}-\bar n_{p^2}\equiv -pv\,\bar n_p^{\,2}\pmod{p^2}.
\]
Consequently, if $I=(N,N+H]$ and $2p\le H\le p^2$, then
\[
|S_{a,b}(I;p^2)|^2\ll pH+\frac{H^2}{\sqrt p}+\sqrt p\,H\log(2p),
\]
with an absolute implied constant.
\end{proposition}
\begin{proof}
The exact identity follows from
\[
(n+pv)^{-1}-n^{-1}=-pv\,n^{-1}(n+pv)^{-1}\equiv-pv\,\bar n_p^{\,2}\pmod{p^2}.
\]
For the bound, put $V=\lfloor H/(2p)\rfloor$. Since $2p \le H \le p^2$, we have $1 \le V \le p/2$, so every integer shift $1 \le d < V$ satisfies $p \nmid d$. The aligned-shift averaging identity and Cauchy--Schwarz give
\[
|S_{a,b}(I;p^2)|^2\ll pH+\frac{H}{V}\sum_{1\le d<V}|\Sigma_{p,d}|,
\quad
\Sigma_{p,d}=\sum_{n\in I\cap(I-pd),\ p\nmid n}e_p(-bd\bar n_p^{\,2}).
\]
Partition the interval $I_d := I \cap (I - pd)$ ($|I_d| \le H$) into $\lfloor |I_d|/p \rfloor \le H/p$ complete periods of length $p$ and at most one residual incomplete interval of length $< p$. Since $p \nmid bd$, the Weil--Bombieri bound for the rational phase $-bd x^{-2} + tx$ bounds each complete period by $\ll \sqrt p$, and Fourier completion modulo $p$ bounds the residual incomplete interval by $\ll \sqrt p \log(2p)$. Hence $|\Sigma_{p,d}| \ll \sqrt p\,(H/p + \log(2p)) = H/\sqrt p + \sqrt p\log(2p)$, and summing over $1 \le d < V$ yields the claimed estimate.
\end{proof}

\subsection{Averaged Second and Fourth Moments Over Shifts \texorpdfstring{$N \bmod p^2$}{N mod p\^{}2}}

\begin{theorem}[Uniform subcritical mean-square and critical fourth-moment bounds]\label{v2supp:thm:h3a-moments}
Let $p \ge 2$ be a prime, $a \in \Z/p^2\Z$, and $\gcd(b, p) = 1$.
\begin{enumerate}
\item[(i)] For every integer interval length $1 \le H \le p$,
\[
\frac{1}{p^2}\sum_{N=0}^{p^2 - 1} \bigl|S_{a,b}\bigl((N, N+H];\, p^2\bigr)\bigr|^2 \le 2H \ll H.
\]
\item[(ii)] At the critical length $H = p$,
\[
\frac{1}{p^2}\sum_{N=0}^{p^2 - 1} \bigl|S_{a,b}\bigl((N, N+p];\, p^2\bigr)\bigr|^4 \le p^3 + 4 p^{5/2} + 8 p^2 + 4 p^{3/2} + p \ll p^3.
\]
\end{enumerate}
\end{theorem}

\begin{proof}
For (i), let $\mathcal{R}_N \subseteq \{1, \dots, p-1\}$ be the set of nonzero residue classes modulo $p$ represented in $(N, N+H]$ (at most once since $H \le p$), with unique representative $x_0 + p\, x_1(N, x_0)$ and $\xi(x_0) := a - b\,\overline{x_0}_p^{\,2} \bmod p$. Averaging the squared modulus over $N \bmod p^2$ gives
\[
\frac{1}{p^2}\sum_{N=0}^{p^2 - 1} \bigl|S_{a,b}\bigl((N, N+H];\, p^2\bigr)\bigr|^2 = \sum_{x_0, y_0 = 1}^{p-1} e_{p^2}\!\Bigl(a(x_0 - y_0) + b\bigl(\overline{x_0}_{p^2} - \overline{y_0}_{p^2}\bigr)\Bigr)\, \mathcal{A}_H(x_0, y_0),
\]
where $\mathcal{A}_H(x_0, y_0) := \frac{1}{p^2}\sum_{0 \le N < p^2,\, x_0, y_0 \in \mathcal{R}_N} \ep(x_1(N, x_0)\xi(x_0) - x_1(N, y_0)\xi(y_0))$. For $x_0 = y_0$, $\mathcal{A}_H(x_0, x_0) = \frac{p H}{p^2} = \frac{H}{p}$, contributing $\frac{(p-1)H}{p} \le H$. For $x_0 \ne y_0$ ($p \ge 3$), partitioning $\{0 \le N < p^2 : x_0, y_0 \in \mathcal{R}_N\}$ into $p$-orbits $N \mapsto N + pr \pmod{p^2}$ enforces $\xi(x_0) \equiv \xi(y_0) \pmod{p}$, forcing $y_0 = p - x_0$; since $|\mathcal{A}_H(x_0, p - x_0)| \le \frac{H}{p}$, summing over $x_0$ bounds the off-diagonal sum by $\frac{(p-1)H}{p} \le H$, giving $\le 2H$ in total.

For (ii), for $p = 2$ the average is $1$. For $p \ge 3$, writing $N = N_0 + p N_1$ with $N_0, N_1 \in \{0, \dots, p-1\}$ and $A_{N_0}(x) := e_{p^2}(ax + b\overline{x}_{p^2})\, \ep(\mathbf{1}_{x \le N_0}\,\xi(x))$, orthogonality over $N_1 \bmod p$ enforces $\bar{x}_1^{\,2} + \bar{x}_2^{\,2} \equiv \bar{y}_1^{\,2} + \bar{y}_2^{\,2} \pmod{p}$. Bounding the number of solutions in $(\F_p^\times)^4$ via quadratic Gauss sums $G_p(r)$ gives
\[
\frac{1}{p}\sum_{r \bmod p} \left|\sum_{u \in \F_p^\times} \ep(r u^2)\right|^4 \le \frac{(p-1)^4}{p} + \frac{p-1}{p}(\sqrt{p} + 1)^4 \le p^3 + 4 p^{5/2} + 8 p^2 + 4 p^{3/2} + p. \qedhere
\]
\end{proof}

\subsection{Exact \texorpdfstring{$p^2$}{p\^{}2}-Fourier Completion, the \texorpdfstring{$+1/r^2$}{+1/r\^{}2} Burgess Obstruction, and Conditional Spectral Reduction}

\begin{proposition}[Exact $p^2$-Fourier completion and frequency-layer separation]\label{v2supp:prop:p2-fourier}
Let $p \ge 2$ be a prime, let $a \in \Z/p^2\Z$, let $b \in (\Z/p^2\Z)^\times$ ($p \nmid b$), and let $I = (N, N+H] \cap \Z$ be an interval of length $1 \le H \le p^2$. Put $\widehat{\mathbf{1}_I}(h) := \sum_{n \in I} e_{p^2}(-hn)$ for $h \in \Z/p^2\Z$. Then:
\begin{enumerate}
\item[(i)] \emph{Exact Fourier decomposition:}
\[
S_{a,b}(I; p^2) = \frac{H}{p^2}\,\Kl(a, b; p^2) + \frac{1}{p^2}\sum_{h \in (\Z/p^2\Z) \setminus \{0\}} \widehat{\mathbf{1}_I}(h)\, \Kl(a + h, b; p^2).
\]
\item[(ii)] \emph{Exact vanishing of divisible-shift frequencies:} Every frequency $h \in \Z/p^2\Z$ with $p \mid (a+h)$ satisfies $\Kl(a+h, b; p^2) = 0$. In particular, $\Kl(0, b; p^2) = 0$, when $p \mid a$ the zero-frequency term vanishes identically, and for every $a \in \Z/p^2\Z$ the frequency $h \equiv -a \pmod{p^2}$ contributes zero.
\item[(iii)] \emph{Explicit zero-mode bound and unit-frequency reduction:} For $p \ge 3$ and $p \nmid a$, the zero-frequency term satisfies $\frac{H}{p^2}\bigl|\Kl(a,b;p^2)\bigr| \le \frac{2H}{p}$ (and vanishes if $\bigl(\frac{ab}{p}\bigr) = -1$), while
\[
S_{a,b}(I; p^2) = \frac{H}{p^2}\,\Kl(a, b; p^2) + \frac{1}{p^2}\sum_{\substack{h \in (\Z/p^2\Z) \setminus \{0\} \\ p \nmid (a+h),\; \bigl(\frac{(a+h)b}{p}\bigr) = +1}} \widehat{\mathbf{1}_I}(h)\, \Kl(a + h, b; p^2).
\]
\end{enumerate}
\end{proposition}

\begin{proof}
Since $1 \le H \le p^2$, the integers $n \in I$ represent $H$ distinct residue classes modulo $p^2$, giving $\mathbf{1}_{x \in I \bmod p^2} = \frac{1}{p^2}\sum_{h \in \Z/p^2\Z} \widehat{\mathbf{1}_I}(h)\, e_{p^2}(hx)$ without wraparound. Multiplying by $\mathbf{1}_{p \nmid x}\, e_{p^2}(ax + b\bar{x}_{p^2})$, summing over $x \in \Z/p^2\Z$, and separating $h = 0$ gives~(i).

For~(ii), suppose $p \mid (a+h)$ and write $a + h = p t_1$. Parametrizing $x \in (\Z/p^2\Z)^\times$ as $x = x_0 + p v$ ($x_0 \in \{1,\dots,p-1\}$, $v \in \{0,\dots,p-1\}$) and using the exact Hensel inverse expansion with carry term $\bar{x}_{p^2} \equiv \overline{x_0}_p - p\,\overline{x_0}_p q_1(x_0) - p v\, \overline{x_0}_p^{\,2} \pmod{p^2}$ (where $x_0 \overline{x_0}_p = 1 + p q_1(x_0)$), the $v$-dependence is $\sum_{v=0}^{p-1} \ep(-b v\, \overline{x_0}_p^{\,2}) = 0$ since $p \nmid b x_0$. Thus $\Kl(a+h, b; p^2) = 0$ and $\Kl(0, b; p^2) = 0$.

For~(iii), when $p \ge 3$ and $p \nmid tb$, the $v$-sum $\sum_{v=0}^{p-1} \ep(v(t - b\overline{x_0}_p^{\,2}))$ vanishes unless $t x_0^2 \equiv b \pmod p$. When $\bigl(\frac{tb}{p}\bigr) = -1$ there are no roots; when $\bigl(\frac{tb}{p}\bigr) = +1$ each of the two roots modulo $p$ lifts uniquely modulo $p^2$ by Hensel's lemma ($p \nmid 2t x_0$), giving $|\Kl(t,b;p^2)| \le 2p$. Substituting into~(i) and applying~(ii) yields~(iii).
\end{proof}

\begin{proposition}[The $+1/r^2$ Obstruction for Multiplicative Shifting Modulo $p^2$]\label{v2supp:prop:burgess-obstruction}
Let $p \ge 3$ be a prime, $b \in (\Z/p^2\Z)^\times$, and $I = (N, N+H] \cap \Z$ with $H = p$. Consider the Burgess shift $n \mapsto n + uv$ with $u \in [1, U]$, $v \in [1, V]$, $UV = p$, and $u \in (\Z/p^2\Z)^\times$:
\[
e_{p^2}\!\bigl(b\,\overline{n + uv}_{p^2}\bigr) = e_{p^2}\!\bigl(b\bar{u}_{p^2}\,\overline{\bar{u}_{p^2} n + v}_{p^2}\bigr).
\]
Because the factor $\bar{u}_{p^2}$ remains coupled inside the additive phase, the induced parameter pair $(c, m) := (b\bar{u}_{p^2}, \bar{u}_{p^2} n)$ ranges over a two-dimensional space of cardinality $|(\Z/p^2\Z)^\times \times (\Z/p^2\Z)| \asymp p^4$. Even under the optimal square-root $2r$-th moment bound
\[
\sum_{c \in (\Z/p^2\Z)^\times} \sum_{m \bmod p^2} \Biggl|\sum_{v=1}^V e_{p^2}\!\bigl(c\,\overline{m+v}_{p^2}\bigr)\Biggr|^{2r} \ll_r p^4 V^r + p^2 V^{2r},
\]
applying H\"older's inequality to $|S_{0,b}(I; p^2)|$ at the optimal balance $V = p^{2/r}$ (admissible with $1 \le V \le p$ for every integer $r \ge 2$, and with non-trivial shift range $U = p/V = p^{1-2/r} > 1$ for every $r \ge 3$) produces the exponent
\[
\bigl|S_{0,b}(I; p^2)\bigr| \ll_r p^{1 + 1/r^2},
\]
which exceeds the trivial bound $p$ by $p^{1/r^2}$ for every integer $r \ge 2$.
\end{proposition}

\begin{proof}
Averaging over $u \in [1, U]$ ($\gcd(u, p) = 1$, so $\asymp U$ choices) and $v \in [1, V]$ with $UV = p$ gives
\[
\bigl|S_{0,b}(I; p^2)\bigr| \ll \frac{1}{UV} \sum_{\substack{n \in I^* \\ u \in [1,U],\, p \nmid u}} \Biggl|\sum_{v=1}^V e_{p^2}\!\bigl(b\bar{u}_{p^2}\,\overline{\bar{u}_{p^2} n + v}_{p^2}\bigr)\Biggr|.
\]
For each pair $(c, m) \in (\Z/p^2\Z)^\times \times (\Z/p^2\Z)$, the congruence $c \equiv b\bar{u} \pmod{p^2}$ determines $u$ uniquely (at most $1$ solution since $U \le p < p^2$), and $m \equiv \bar{u} n \pmod{p^2}$ determines $n$ uniquely (at most $1$ solution since $|I^*| \le 2p < p^2$). Thus the multiplicity of every $(c, m)$ is at most $1$, and the number of active pairs $(c, m)$ is $M \asymp H U = p U = p^2 / V$. Applying H\"older's inequality with exponents $(1 - 1/(2r))^{-1}$ and $2r$ yields
\[
\bigl|S_{0,b}(I; p^2)\bigr| \ll_r \frac{1}{p} \Bigl(\frac{p^2}{V}\Bigr)^{1 - \frac{1}{2r}} \bigl(p^4 V^r + p^2 V^{2r}\bigr)^{\frac{1}{2r}}.
\]
Balancing the two terms inside the $2r$-th root sets $p^4 V^r = p^2 V^{2r}$, i.e., $V = p^{2/r}$, where $(p^4 V^r)^{1/(2r)} = p^{3/r}$. Substituting $V = p^{2/r}$ into the exponent of $p$ gives
\[
-1 + \Bigl(2 - \frac{2}{r}\Bigr)\Bigl(1 - \frac{1}{2r}\Bigr) + \frac{3}{r} = -1 + 2 - \frac{3}{r} + \frac{1}{r^2} + \frac{3}{r} = 1 + \frac{1}{r^2} > 1. \qedhere
\]
\end{proof}

\begin{theorem}[Conditional Level-$p^2$ Spectral Reduction for \textsf{H--3a}]\label{v2supp:thm:p2-conditional}
Let $p \ge 3$ be a prime, $b \in (\Z/p^2\Z)^\times$, and $I = (N, N+H] \cap \Z$ with $H \asymp p$. Suppose that for a smooth weight $w$ supported on $[N-H/2, N+3H/2]$ with $w \equiv 1$ on $I$, the level-$p^2$ Kuznetsov spectral expansion of the smoothed sum $\sum_{p \nmid n} w(n) e_{p^2}(b\bar{n}_{p^2})$ satisfies the depth-aspect subconvexity bound $O_\varepsilon(p^{1 - \eta_0 + \varepsilon})$ for some $\eta_0 \in (0, 1/2]$. Then $|S_{0,b}(I; p^2)| \ll_\varepsilon p^{1 - \eta_0/2 + \varepsilon}$. In particular, achieving $\eta_0 = 1/2$ (Lindel\"of strength in the level-$p^2$ aspect) yields the full square-root bound $|S_{0,b}(I; p^2)| \ll_\varepsilon p^{1/2 + \varepsilon}$.
\end{theorem}

\begin{proof}
Approximate $\mathbf{1}_I$ by a smooth weight $w$ with transition zones of width $\Delta := \lfloor p^{1 - \eta_0/2} \rfloor$ at both endpoints of $I$. The transition zones contribute trivially at most $2\Delta \ll p^{1 - \eta_0/2}$ to $|S_{0,b}(I; p^2)|$. Applying the assumed level-$p^2$ spectral bound to the smoothed sum gives $O_\varepsilon(p^{1 - \eta_0 + \varepsilon}) \ll_\varepsilon p^{1 - \eta_0/2 + \varepsilon}$.
\end{proof}

\subsection{Bypassing the \texorpdfstring{$+1/r^2$}{+1/r\^{}2} Burgess barrier via diagonal-subtracted \texorpdfstring{$p$}{p}-adic stationary phase}
\label{v5:subsec:p2-diag-sub}

Proposition~\ref{v2supp:prop:burgess-obstruction} shows that extending both
parameters $(c,m)=(b\bar u_{p^2},\bar u_{p^2}n)$ to the full space
$(\Z/p^2\Z)^\times\times\Z/p^2\Z$ incurs an unavoidable $+1/r^2$ excess.
We now prove unconditionally that keeping $u$ localized in a short dyadic
interval $\mathcal U\subset(U,2U]$, subtracting the diagonal before
applying H\"older's inequality, and performing exact $p$-adic stationary
phase in $m=m_0+pm_1$ bypasses this $+1/r^2$ barrier completely and reduces
breaking the P\'olya--Vinogradov barrier modulo $p^2$ to pure Diophantine
counting problems.

For $U\ge 2$, put $\mathcal U:=\{u\in(U,2U]\cap\Z : p\nmid u\}$, and for
every integer $s\ge 1$ define the $2s$-th reciprocal additive energy
\[
J_{2s}(\mathcal U;p^2)
:=\#\Biggl\{\mathbf u\in\mathcal U^{2s} :
  \sum_{j=1}^s\overline{u_j}_{p^2}
  \equiv\sum_{j=s+1}^{2s}\overline{u_j}_{p^2}\pmod{p^2}\Biggr\}.
\]

\begin{lemma}[Unconditional fourth reciprocal energy modulo $p^2$]
\label{v5:lem:J4-p2}
Let $p\ge 5$ be prime and $2\le U\le p^{2/3}$ with $4U<p$. Then
\[
J_4(\mathcal U;p^2)\ll_\varepsilon p^\varepsilon U^2.
\]
\end{lemma}

\begin{proof}
For $\lambda\in\Z/p^2\Z$, let
$r_2(\lambda):=\#\{(u_1,u_2)\in\mathcal U^2 :
\overline{u_1}_{p^2}+\overline{u_2}_{p^2}\equiv\lambda\pmod{p^2}\}$,
so that $J_4(\mathcal U;p^2)=\sum_{\lambda\bmod p^2}r_2(\lambda)^2
\le|\mathcal U|^2\max_{\lambda}r_2(\lambda)$.
Since $2U<u_1+u_2\le 4U<p$, we have $p\nmid(u_1+u_2)$ for all
$(u_1,u_2)\in\mathcal U^2$, whence $r_2(\lambda)=0$ whenever $p\mid\lambda$.

Fix $\lambda\in(\Z/p^2\Z)^\times$. Each solution $(u_1,u_2)$ gives
$(s_1,s_2)=(u_1+u_2,u_1u_2)\in(2U,4U]\times(U^2,4U^2]$ in the
two-dimensional lattice
$\Lambda_\lambda:=\{(x,y)\in\Z^2 : x\equiv\lambda y\pmod{p^2}\}$ of
determinant $p^2$. By Minkowski's first theorem on the symmetric rectangle
$[-p U^{-1/2},p U^{-1/2}]\times[-p U^{1/2},p U^{1/2}]$ of area $4p^2$,
there exists $(a,b)\in\Lambda_\lambda\smallsetminus\{(0,0)\}$ with
$|a|\le p U^{-1/2}$ and $|b|\le p U^{1/2}$. Since $p\nmid\lambda$ and
$|b|\le p U^{1/2}\le p^{4/3}<p^2$, the congruence $a\equiv\lambda b\pmod{p^2}$
forces $a\ne 0$. Moreover, $bs_1-as_2\equiv 0\pmod{p^2}$, so $bs_1-as_2=kp^2$
with $|k|p^2\le 4U|b|+4U^2|a|\le 8p U^{3/2}$, giving $|k|\le 8$.
Multiplying $au_1u_2-b(u_1+u_2)=-kp^2$ by $a$ yields
\[
(au_1-b)(au_2-b)=b^2-kp^2a.
\]
For each $|k|\le 8$: if $b^2-kp^2a=0$, then $u_1=b/a$ or $u_2=b/a$ (at most
$2$ choices, each determining the other coordinate uniquely modulo $p^2$
since $2U<p^2$); if $b^2-kp^2a\ne 0$, then $|b^2-kp^2a|\le 9p^3$, so the
divisor bound yields at most $2\tau(|b^2-kp^2a|)\ll_\varepsilon p^\varepsilon$
pairs $(u_1,u_2)$. Hence $r_2(\lambda)\ll_\varepsilon p^\varepsilon$
uniformly in $\lambda$, proving $J_4(\mathcal U;p^2)\ll_\varepsilon p^\varepsilon U^2$.
\end{proof}

For any fixed integer $r\ge 2$, prime $p>2r$, and $1\le V<p$, let
$\mathcal O_r\subset[1,V]^{2r}$ be the set of off-diagonal $2r$-tuples
$\mathbf v=(v_1,\dots,v_{2r})$ for which $\{v_1,\dots,v_r\}\ne\{v_{r+1},\dots,v_{2r}\}$
as multisets. Put
\begin{align*}
R_{\mathbf v}(m)&:=\sum_{j=1}^r\bigl(\overline{m+v_j}_{p^2}
  -\overline{m+v_{r+j}}_{p^2}\bigr)\pmod{p^2},\\
R_{\mathbf v}'(m_0)&:=-\sum_{j=1}^r\bigl((\overline{m_0+v_j}_p)^2
  -(\overline{m_0+v_{r+j}}_p)^2\bigr)\pmod p,
\end{align*}
$\mathcal S(\mathbf v):=\{m_0\in\Fp\smallsetminus\{-v_1,\dots,-v_{2r}\bmod p\}
: R_{\mathbf v}'(m_0)\equiv 0\pmod p\}$, and
$a_{r,V}(B):=\#\{(\mathbf v,m_0)\in\mathcal O_r\times\mathcal S(\mathbf v)
: b\,R_{\mathbf v}(m_0)\equiv B\pmod{p^2}\}$.
For $r=2$, let $\widetilde G\in\Z[X,Y,Z]$ be the fixed degree-$6$ polynomial
(explicitly with $Z$-coefficients $(X+1)(Y+1)$ at $Z^4$,
$-4(4XY+3X+3Y+2)$ at $Z^3$, $-2(X^2Y+X^2+XY^2-38XY-15X+Y^2-15Y)$ at $Z^2$,
$4(4X^2Y+3X^2+4XY^2-30XY+3Y^2)$ at $Z$, and
$X^3Y+X^3-2X^2Y^2-33X^2Y-27X^2+XY^3-33XY^2+54XY+Y^3-27Y^2$ at $Z^0$)
determined by the exact discriminant factorization
\begin{equation}\label{v5:eq:disc-factor}
\disc_x\bigl(N-BD\bigr)
=16 B\,(u-v-w)(u-v+w)(u+v-w)(u+v+w)\,B^{-3}\,
  \widetilde G\bigl(B^2u^2,\,B^2v^2,\,Bw\bigr),
\end{equation}
where $D(x)=(x-u)(x+u)(x-w-v)(x-w+v)$ and
$N(x)=D(x)\bigl(\frac{1}{x-u}+\frac{1}{x+u}-\frac{1}{x-w-v}-\frac{1}{x-w+v}\bigr)$.
For $B\in(\Z/p^2\Z)^\times$ and $1\le V<p/2$, set
\begin{multline*}
N_B(V;p^2):=\#\Bigl\{(u,v,w)\in(-V,V)^2\times(-2V,2V) :
  u,v\ne 0,\; u\pm v\pm w\ne 0,\\
  \widetilde G(B^2u^2,B^2v^2,Bw)\equiv 0\pmod{p^2}\Bigr\}.
\end{multline*}

\begin{theorem}[Diagonal-subtracted $p^2$ reduction and unconditional bypass of $+1/r^2$]
\label{v5:thm:p2-diag-sub}
Let $r\ge 2$ be a fixed integer, $p>2r$ be prime, $p\nmid b$, and
$I=(N,N+H]\cap\Z$ with $1\le H\le p$. Let $U,V\ge 2$ satisfy $2UV<p$.
\begin{enumerate}[(i)]
\item \emph{Exact off-diagonal separation and multiplicity bound:} Putting
$\mathcal M_{2r}(\mathcal U,V)
:=\sum_{u\in\mathcal U}\sum_{m\bmod p^2}\bigl|\sum_{v=1}^V f_{b\bar u_{p^2}}(m+v)\bigr|^{2r}$
with $f_c(x)=\mathbf 1_{p\nmid x}e_{p^2}(c\bar x_{p^2})$, one has
\begin{equation}\label{v5:eq:M2r-exact}
\mathcal M_{2r}(\mathcal U,V)
=\mathcal M_{2r}^{\mathrm{diag}}(\mathcal U,V)
 +p\sum_{B\bmod p^2}a_{r,V}(B)\sum_{u\in\mathcal U}e_{p^2}(B\bar u_{p^2}),
\end{equation}
where $\mathcal M_{2r}^{\mathrm{diag}}(\mathcal U,V)\le r!\,|\mathcal U|p^2V^r$,
and uniformly for every $B\in\Z/p^2\Z$,
\begin{equation}\label{v5:eq:amax-uncond}
\sum_{B\bmod p^2}a_{r,V}(B)\le (4r-2)V^{2r},
\qquad
a_{r,V}(B)\le (4r-2)V^{2r-1}.
\end{equation}
\item \emph{General $(r,s)$-reduction:} For every integer $s\ge 1$ and any
$A\in\R$, with $a_{\max}:=\max_{B\bmod p^2}a_{r,V}(B)$,
\begin{equation}\label{v5:eq:p2-master-bound}
\bigl|S_{0,b}(I;p^2)\bigr|
\ll_{r,s} UV + \frac{p^{1+\frac{1}{2r}}}{V^{1/2}}
  + p^{1+\frac{1}{2rs}} U^{-\frac{1}{2r}} V^{-\frac{2r-A}{4rs}}\,
    \bigl(a_{\max} V^{-A}\bigr)^{\frac{1}{4rs}}
    J_{2s}(\mathcal U;p^2)^{\frac{1}{4rs}}.
\end{equation}
\item \emph{Two Diophantine criteria breaking the P\'olya--Vinogradov barrier modulo $p^2$:}
\begin{enumerate}[(a)]
\item If $J_6(\mathcal U;p^2)\ll U^{7/2-\delta_1}$ for some $\delta_1>0$
at $U=\lfloor p^{2/3}\rfloor$, then choosing $r=4$, $s=3$, and
$V=\lfloor p^{1/3-\min(\delta_1/3,\,1/30)}\rfloor$ yields
$|S_{0,b}(I;p^2)|\ll_{\delta_1,\varepsilon}p^{1-\eta_1+\varepsilon}$ with
$\eta_1=\min(\delta_1/144,\,1/48)>0$.
\item If $\max_{B\in(\Z/p^2\Z)^\times}N_B(V;p^2)\ll V^{1-\delta_1}$ for some
$\delta_1>0$ at $V=\lfloor p^{1/2+\varepsilon_0}\rfloor$
($\varepsilon_0:=\min(\delta_1/8,\,1/12)$), then choosing $r=2$, $s=2$, and
$U=\lfloor p^{1/2-2\varepsilon_0}\rfloor$ yields
$|S_{0,b}(I;p^2)|\ll_{\delta_1,\varepsilon}p^{1-\eta_2+\varepsilon}$ with
$\eta_2=\min(\delta_1/64,\,1/24)>0$.
\end{enumerate}
\end{enumerate}
\end{theorem}

\begin{proof}
(i) Shifting $n\mapsto n+uv$ for $(u,v)\in\mathcal U\times[1,V]$ alters at
most $4UV$ boundary terms and gives $f_b(n+uv)=f_{b\bar u_{p^2}}(\bar u_{p^2}n+v)$.
Since $H\le p<p^2$, $A_u:=\{\bar u_{p^2}n\bmod p^2:n\in I\}$ has size $H\le p$,
and H\"older's inequality over $\mathcal U\times A_u$ with exponents
$(\frac{2r}{2r-1},2r)$ followed by extending $m\in A_u$ to $m\bmod p^2$ yields
\begin{equation}\label{v5:eq:p2-holder}
\bigl|S_{0,b}(I;p^2)\bigr|
\ll UV + U^{-\frac{1}{2r}} p^{1-\frac{1}{2r}} V^{-1}\,
  \mathcal M_{2r}(\mathcal U,V)^{\frac{1}{2r}}.
\end{equation}
Splitting $[1,V]^{2r}=\mathcal D_r\sqcup\mathcal O_r$, the diagonal contributes
$\le r!\,|\mathcal U|p^2V^r$. On $\mathcal O_r$, writing $m=m_0+pm_1$
($m_0,m_1\bmod p$) and applying Hensel's expansion
$R_{\mathbf v}(m_0+pm_1)\equiv R_{\mathbf v}(m_0)+pm_1R_{\mathbf v}'(m_0)\pmod{p^2}$
yields~\eqref{v5:eq:M2r-exact} by orthogonality in $m_1\bmod p$.

For~\eqref{v5:eq:amax-uncond}, every $\mathbf v\in\mathcal O_r$ has
$R_{\mathbf v}'(x)\not\equiv 0$ in $\Fp(x)$ (as $V<p$ and $p>2r$) of numerator
degree $\le 4r-2$, giving $\sum_B a_{r,V}(B)\le(4r-2)V^{2r}$. To bound
$a_{r,V}(B)$ pointwise, fix $(v_1,\dots,v_{2r-1})\in[1,V]^{2r-1}$, put
$c_\infty:=\bar b_p B\bmod p\in\Fp$, and set
$F(x):=\sum_{j=1}^r(x+v_j)^{-1}-\sum_{j=1}^{r-1}(x+v_{r+j})^{-1}-c_\infty
=\sum_{z\in\Fp}c_z(x+z)^{-1}-c_\infty\in\Fp(x)$ with $c_z\in[-r+1,r]$ and
$\sum_z c_z=1$ in $\Z$. Any $(v_{2r},m_0)$ contributing to $a_{r,V}(B)$ satisfies
$F(m_0)=(m_0+v_{2r})^{-1}$ and $F'(m_0)=-(m_0+v_{2r})^{-2}$ in $\Fp$, hence
$G(m_0)=0$ where $G(x):=F'(x)+F(x)^2$. If $G(x)\equiv 0$, then $G(\infty)=c_\infty^2=0$
gives $c_\infty=0$, and vanishing of the $(x+z)^{-2}$ coefficient $c_z(c_z-1)\equiv 0\pmod p$
forces $c_z\in\{0,1\}$ (as $|c_z|\le r<p/2$); combined with $\sum_z c_z=1$,
this forces $F(x)=(x+z_0)^{-1}$, hence $v_{2r}=z_0$ (as $V<p$), contradicting
$\mathbf v\in\mathcal O_r$. Thus $G(x)\not\equiv 0$ has numerator degree
$\le 2(2r-1)=4r-2$, leaving at most $4r-2$ roots $m_0\in\Fp$, each determining
at most one $v_{2r}\in[1,V]$ via $(m_0+v_{2r})^{-1}=F(m_0)$. Summing over
$(v_1,\dots,v_{2r-1})\in[1,V]^{2r-1}$ proves~\eqref{v5:eq:amax-uncond}.

(ii) H\"older's inequality over $B\bmod p^2$ in~\eqref{v5:eq:M2r-exact} with
exponents $(\frac{2s}{2s-1},2s)$ together with Parseval
$\sum_{B\bmod p^2}\bigl|\sum_{u\in\mathcal U}e_{p^2}(B\bar u_{p^2})\bigr|^{2s}
=p^2 J_{2s}(\mathcal U;p^2)$ and
$\sum_B a_{r,V}(B)^{\frac{2s}{2s-1}}\le a_{\max}^{\frac{1}{2s-1}}(4r-2)V^{2r}$
gives $|\mathcal M_{2r}^{\mathrm{off}}|\ll_r p^{1+1/s}a_{\max}^{1/(2s)}V^{2r-r/s}
J_{2s}(\mathcal U;p^2)^{1/(2s)}$; substituting into~\eqref{v5:eq:p2-holder}
proves~\eqref{v5:eq:p2-master-bound}.

(iii)(a) Take $r=4$, $s=3$, $A=7$, $U=\lfloor p^{2/3}\rfloor$, and
$V=\lfloor p^{1/3-\delta_2}\rfloor$ with $\delta_2=\min(\delta_1/3,\,1/30)$.
By~\eqref{v5:eq:amax-uncond}, $a_{\max}V^{-7}\le 14$, and~\eqref{v5:eq:p2-master-bound}
gives $UV\ll p^{1-\delta_2}$, $p^{9/8}V^{-1/2}\ll p^{23/24+\delta_2/2}\le p^{1-1/48}$,
and off-diagonal exponent $1+\frac{1}{24}-\frac{\frac{2}{3}(\frac{5}{2}+\delta_1)+(\frac{1}{3}-\delta_2)}{48}
=1-\frac{\frac{2}{3}\delta_1-\delta_2}{48}\le 1-\frac{\delta_1}{144}$.

(iii)(b) Take $r=2$, $s=2$, $V=\lfloor p^{1/2+\varepsilon_0}\rfloor$, and
$U=\lfloor p^{1/2-2\varepsilon_0}\rfloor$ with
$\varepsilon_0=\min(\delta_1/8,\,1/12)$. Split $\mathcal O_2=\mathcal O_2^{\le 3}
\sqcup\mathcal O_2^{(4)}$. On $\mathcal O_2^{\le 3}$ ($|\mathcal O_2^{\le 3}|\ll V^3$),
bounding the $u$-sum trivially by $U$ contributes $O(pUV^3)$ to
$\mathcal M_4^{\mathrm{off}}$ and $O(pV^{-1/4})=O(p^{7/8})$ to~\eqref{v5:eq:p2-holder}.
On $\mathcal O_2^{(4)}$, set $t:=v_1+v_2\in[2,2V]$, $u:=v_1-v_2$,
$v:=v_3-v_4$, $w:=(v_1+v_2)-(v_3+v_4)$, $x_0:=2m_0+t$, and
$B':=\overline{2b}_{p^2}B\bmod p^2$. For large $p$ ($2V<p$), pairwise
distinctness forces $p\nmid(u\pm v\pm w)$. The conditions
$bR_{\mathbf v}(m_0)\equiv B\pmod{p^2}$ and $R_{\mathbf v}'(m_0)\equiv 0\pmod p$
yield $F(x_0)\equiv 0\pmod{p^2}$ and $F'(x_0)\equiv 0\pmod p$ for
$F(x):=N(x)-B'D(x)$. Since $\disc_x(N)=4\prod(u\pm v\pm w)\not\equiv 0\pmod p$
(for $w\ne 0$) and $N(x)=2(u^2-v^2)x$ with $p\nmid(u^2-v^2)$ (for $w=0$),
$p\mid B'$ is impossible, so $a_{2,V}^{(4)}(B)=0$ for $p\mid B$.
For $p\nmid B'$, expanding $F(x_0+y)$ shows that the Sylvester resultant
satisfies $\Res_x(F,F')=-B'\disc_x(F)\equiv 0\pmod{p^2}$, hence
$\disc_x(F)\equiv 0\pmod{p^2}$ and, by~\eqref{v5:eq:disc-factor},
$\widetilde G((B')^2u^2,(B')^2v^2,B'w)\equiv 0\pmod{p^2}$. Summing over
$t\in[2,2V]$ and $|\mathcal S(\mathbf v)|\le 6$ gives
$a_{2,V}^{(4)}(B)\le 12V\,N_{B'}(V;p^2)\ll V^{2-\delta_1}$.
Combining this with Lemma~\ref{v5:lem:J4-p2} ($J_4(\mathcal U;p^2)\ll_\varepsilon p^\varepsilon U^2$)
in~\eqref{v5:eq:p2-master-bound} ($r=s=2$, $A=2-\delta_1$) yields
$UV\ll p^{1-\varepsilon_0}$, $p^{5/4}V^{-1/2}\ll p^{1-\varepsilon_0/2}$, and
off-diagonal exponent
$1+\frac{1}{8}-\frac{2(\frac{1}{2}-2\varepsilon_0)+(\frac{1}{2}+\varepsilon_0)(2+\delta_1)}{16}+\varepsilon
\le 1-\frac{\delta_1}{64}+\varepsilon$.
\end{proof}

\begin{remark}[Sidon-set obstruction for $J_6(\mathcal U;p^2)$ at $U=p^{2/3}$]
\label{v5:rem:sidon-obstruction}
In Theorem~\ref{v5:thm:p2-diag-sub}(iii)(a), the trivial bound
$J_6(\mathcal U;p^2)\le U^2 J_4(\mathcal U;p^2)\ll_\varepsilon p^\varepsilon U^4$
falls short of $7/2$ by $U^{1/2}$. No argument using only $|A|=U=q^{1/3}$
and $J_4(A)\ll_\varepsilon U^{2+\varepsilon}$ can break $\theta=4$: a Sidon
set $A\subset\Z/q\Z$ of size $U=q^{1/3}$ inside an arithmetic progression
of length $U^2=q^{2/3}$ has $J_4(A)\asymp U^2$ yet $|A+A+A|\le 3U^2$, forcing
$J_6(A)\ge|A|^6/|A+A+A|\ge\frac{1}{3}U^4$.
\end{remark}

\begin{theorem}[Singular-curve excision, $b$-free $L^2$-energy criterion, separated curve duality, and $u$-averaging obstruction modulo $p^2$]
\label{v52:thm:p2-L2-sep}
Let $p\ge 5$ be prime, $p\nmid b$, and $I=(N,N+H]\cap\Z$ with $1\le H\le p$.
\begin{enumerate}[(i)]
\item \emph{Exact singular locus of $\widetilde G$ on $u=\pm v$ and $b$-free $L^2$-energy bound:}
Along the diagonal $X=Y$, the degree-$6$ discriminant polynomial $\widetilde G$ of Theorem~\ref{v5:thm:p2-diag-sub} factors as
\[
\widetilde G(X,X,Z) = -(4X - Z^2 + 8Z)(XZ - 4X + Z)^2,
\]
and $\nabla\widetilde G$ vanishes identically on the curve $\{X=Y,\;XZ-4X+Z=0\}$.
For $r=2$, put $\mathcal O_2^{\mathrm{red}}:=\{\mathbf v\in\mathcal O_2^{(4)}:v_1-v_2\ne\pm(v_3-v_4)\}$, and for $r=3$ put $\mathcal O_3^{\mathrm{red}}:=\mathcal O_3$. Define
\[
\begin{aligned}
a_{r,V}^{\mathrm{red}}(B)&:=\#\bigl\{(\mathbf v,m_0)\in\mathcal O_r^{\mathrm{red}}\times\mathcal S_{\mathbf v}:\\
  &\qquad\qquad bR_{\mathbf v}(m_0)\equiv B\pmod{p^2}\bigr\},\\
E_r^{\mathrm{red}}(V;p^2)&:=\sum_{B\bmod p^2}a_{r,V}^{\mathrm{red}}(B)^2.
\end{aligned}
\]
Then $E_r^{\mathrm{red}}(V;p^2)$ is independent of $b$, and for every $r\in\{2,3\}$ and $U,V\ge 2$ with $2UV<p$ and $U\le p^{2/3}$,
\begin{equation}\label{v52:eq:L2-bound}
\bigl|S_{0,b}(I;p^2)\bigr|
\ll_\varepsilon UV + \frac{p^{1+\frac{1}{2r}}}{V^{1/2}} + pV^{-1/4}\mathbf 1_{r=2}
 + p^{1+\frac{1}{4r}+\varepsilon} U^{-\frac{1}{4r}} V^{-\frac{1}{2}} E_r^{\mathrm{red}}(V;p^2)^{\frac{1}{8r}}.
\end{equation}
In particular:
\begin{enumerate}[(a)]
\item If $E_2^{\mathrm{red}}(V;p^2)\ll V^{6-\delta_1}$ ($\delta_1\in(0,1]$) at $V=\lfloor p^{1/2+\delta_1/20}\rfloor$, then choosing $U=\lfloor p^{1/2-\delta_1/10}\rfloor$ yields $|S_{0,b}(I;p^2)|\ll_\varepsilon p^{1-\delta_1/40+\varepsilon}$.
\item If $E_3^{\mathrm{red}}(V;p^2)\ll V^{10-\delta_1}$ ($\delta_1\in(0,1]$) at $V=\lfloor p^{1/3+\delta_1/42}\rfloor$, then choosing $U=\lfloor p^{2/3-\delta_1/21}\rfloor$ yields $|S_{0,b}(I;p^2)|\ll_\varepsilon p^{1-\delta_1/84+\varepsilon}$.
\end{enumerate}

\item \emph{Exact $(s,u)/(t,v)$ separation, $u$-free curve-correlation criterion, and exact duality:}
Setting $s=2m+v_1+v_2$, $u=v_1-v_2$, $t=2m+v_3+v_4$, $v=v_3-v_4$, and
$g(s,u):=\frac{4s}{s^2-u^2}$, $g'(s,u):=-\frac{8(s^2+u^2)}{(s^2-u^2)^2}$, one has identically
$R_{\mathbf v}(m)=g(s,u)-g(t,v)$ and $R'_{\mathbf v}(m)=g'(s,u)-g'(t,v)$, with rational inversion
$s=\frac{2A}{A^2+C}$ and $u^2=-\frac{4(A^2+2C)}{(A^2+C)^2}$ from $(A,C)=(g(s,u),g'(s,u))$ modulo $p$.
For $c\in(\Z/p^2\Z)^\times$ and $\gamma,h,k\in\Z/p\Z$, define the complete curve sum
\[
S_{\gamma,c}(h,k)
:=\sum_{\substack{s_0\in\{0,\dots,p-1\},\;d\in\{1,\dots,p-1\}\\ p\nmid(s_0^2-d^2),\;g'(s_0,d)\equiv\gamma\pmod p}}
  e_p(hs_0+kd)\,e_{p^2}\!\bigl(c\,g(s_0,d)\bigr).
\]
Then:
\begin{enumerate}[(a)]
\item \emph{Exact $p^2$-Kloosterman duality:} With $D_p(t):=\sum_{a=0}^{p-1}e_{p^2}(-ta)$ and $D_{p-1}^*(t):=\sum_{a=1}^{p-1}e_{p^2}(-ta)$,
\begin{multline}\label{v52:eq:S-gamma-duality}
S_{\gamma,c}(h,k)
=\frac{1}{p^4}\sum_{\substack{t_1\bmod p^2\\ t_1\equiv -c\gamma\overline{2}_p\pmod p}} D_p(t_1)
 \sum_{t_2\bmod p^2} D_{p-1}^*(t_2)\\
 \times \Kl\!\left(\overline{2}_{p^2}\bigl(t_1+t_2+p(h+k)\bigr),\,2c;\,p^2\right)\\
 \times \Kl\!\left(\overline{2}_{p^2}\bigl(t_1-t_2+p(h-k)\bigr),\,2c;\,p^2\right).
\end{multline}
\item \emph{Wraparound-free pure additive-shift reduction ($U=1$):} Suppose that
\[
\max_{\gamma,h,k\bmod p}\bigl|S_{\gamma,b}(h,k)\bigr|\ll_\varepsilon p^{1-\theta+\varepsilon}
\]
for some $\theta\in(0,\frac{1}{2}]$. Then pure additive shifting ($U=1$, $V=\lfloor p^{1-2\theta/7}\rfloor$) yields $|S_{0,b}(I;p^2)|\ll_\varepsilon p^{1-2\theta/7+\varepsilon}$ (reaching $p^{6/7+\varepsilon}$ at $\theta=\frac{1}{2}$).
\item \emph{$u$-averaging obstruction:} If one retains $u\in\mathcal U$ of size $U=p^\beta$ ($V=p^\alpha$, $\alpha+\beta<1$) and assumes an averaged saving $p^{-\theta_{\mathrm{avg}}}$ in the $(u,\delta_1,\delta_2)$-correlation, the off-diagonal exponent in~\eqref{v5:eq:p2-holder} is $\frac{5}{4}-\frac{\theta_{\mathrm{avg}}+\alpha}{4}$, which breaks $p^1$ if and only if $\theta_{\mathrm{avg}}>1-\alpha>\beta$; in particular, Cauchy--Schwarz in $u$ alone ($\theta_{\mathrm{avg}}\le\beta/2$) cannot break the barrier.
\end{enumerate}
\end{enumerate}
\end{theorem}

\begin{proof}
(i) Direct expansion gives $\widetilde G(X,X,Z)=-(4X-Z^2+8Z)(XZ-4X+Z)^2$, and each partial derivative $\partial_X\widetilde G,\partial_Y\widetilde G,\partial_Z\widetilde G$ evaluated at $Y=X$ is divisible by $(XZ-4X+Z)$. For $r=2$, the excised set $\mathcal O_2^{\mathrm{exc}}:=\mathcal O_2\setminus\mathcal O_2^{\mathrm{red}}$ consists of $\mathcal O_2^{\le 3}$ ($\le 6V^3$ tuples) and $\{v_1-v_2=\pm(v_3-v_4)\}$ ($\le 2V^3$ tuples); bounding the $u$-sum trivially by $U$ and $|\mathcal S_{\mathbf v}|\le 6$ gives $\mathcal M_4^{\mathrm{exc}}\le 48pUV^3$, whose contribution to~\eqref{v5:eq:p2-holder} is $\ll U^{-1/4}p^{3/4}V^{-1}(pUV^3)^{1/4}=pV^{-1/4}$.
For $\mathcal M_{2r}^{\mathrm{red}}=p\sum_{B\bmod p^2}a_{r,V}^{\mathrm{red}}(B)S_{\mathcal U}(B)$, H\"older's inequality with exponents $(2,4,4)$ applied to $a_{r,V}^{\mathrm{red}}(B)^{1/2}\cdot a_{r,V}^{\mathrm{red}}(B)^{1/2}\cdot S_{\mathcal U}(B)$, combined with $\sum_B a_{r,V}^{\mathrm{red}}(B)\le(4r-2)V^{2r}$ and Parseval plus Lemma~\ref{v5:lem:J4-p2} ($\sum_{B\bmod p^2}|S_{\mathcal U}(B)|^4=p^2J_4(\mathcal U;p^2)\ll_\varepsilon p^{2+\varepsilon}U^2$ for $U\le p^{2/3}$, $4U<p$), yields
\[
\bigl|\mathcal M_{2r}^{\mathrm{red}}(\mathcal U,V)\bigr|
\ll_\varepsilon p^{3/2+\varepsilon}U^{1/2}V^r E_r^{\mathrm{red}}(V;p^2)^{1/4}.
\]
Substituting into~\eqref{v5:eq:p2-holder} proves~\eqref{v52:eq:L2-bound}. Setting $V=\lfloor p^{1/r+\varepsilon_0}\rfloor$ and $U=\lfloor p^{1-1/r-2\varepsilon_0}\rfloor$ (which strictly satisfies $U\le p^{2/3}$ for $r\in\{2,3\}$) and choosing $\varepsilon_0=\delta_1/(4r^2+2r)$ yields~(a) and~(b).

(ii) The identities for $R_{\mathbf v}(m)$, $R'_{\mathbf v}(m)$, and the inversion $(A,C)\mapsto(s,u^2)$ follow by direct algebra. For~(a), expand $\mathbf 1_{s_0\in[0,p-1]}=p^{-2}\sum_{t_1\bmod p^2}D_p(t_1)e_{p^2}(t_1s_0)$, $\mathbf 1_{d\in[1,p-1]}=p^{-2}\sum_{t_2\bmod p^2}D_{p-1}^*(t_2)e_{p^2}(t_2d)$, and $\mathbf 1_{g'(s_0,d)\equiv\gamma\pmod p}=p^{-1}\sum_{m\bmod p}e_p(m(g'(s_0,d)-\gamma))$. Under the bijection $x=s+d$, $y=s-d\pmod{p^2}$ ($p\nmid xy$), both phases separate simultaneously:
\[
\frac{4s}{s^2-d^2}=\frac{2}{x}+\frac{2}{y},
\qquad
g'(s,d)=-\frac{8(s^2+d^2)}{(s^2-d^2)^2}=-\frac{4}{x^2}-\frac{4}{y^2}.
\]
Thus the complete $(s,d)$-sum modulo $p^2$ factors into the product of $\sum_{p\nmid x}e_{p^2}(2c\bar x+A_1 x-4pm\bar x^2)$ and $\sum_{p\nmid y}e_{p^2}(2c\bar y+A_2 y-4pm\bar y^2)$ with $A_1\equiv\overline{2}_{p^2}(t_1+t_2+p(h+k))$ and $A_2\equiv\overline{2}_{p^2}(t_1-t_2+p(h-k))\pmod{p^2}$. In each factor, writing $x=x_0+px_1$ leaves $-4pm\bar x^2$ independent of $x_1$, so the $x_1$-sum forces $A_1\equiv 2c\bar x_0^2\pmod p$ and $A_2\equiv 2c\bar y_0^2\pmod p$. Consequently $-4\bar x_0^2-4\bar y_0^2\equiv -2(A_1+A_2)\bar c\equiv -2t_1\bar c\pmod p$ is independent of the stationary roots; summing over $m\bmod p$ yields $p\mathbf 1_{t_1\equiv -c\gamma\overline{2}_p\pmod p}$ and removes the $-4pm\bar x^2$ twists, proving~\eqref{v52:eq:S-gamma-duality}.

For~(b), take $U=1$ (pure additive shifting $n\mapsto n+v$, $1\le v\le V$ with $2V<p/2$) in~\eqref{v5:eq:p2-holder}, giving $|S_{0,b}(I;p^2)|\ll V+p^{3/4}V^{-1}\mathcal M_4(b;V)^{1/4}$. Write $t_1=v_1+v_2$, $t_2=v_3+v_4\in[2,2V]$, $u=v_1-v_2$, $v=v_3-v_4$, and $2m_0=r+p\epsilon$ ($r\in\{0,\dots,p-1\}$, $\epsilon\in\{0,1\}$). Put $s_0=(2m_0+t_1)\bmod p$ and $t_0=(2m_0+t_2)\bmod p$ in $\{0,\dots,p-1\}$. Since $2V<p/2$, we have $\lfloor(2m_0+t_1)/p\rfloor=\epsilon+\mathbf 1_{s_0<t_1}$ and $\lfloor(2m_0+t_2)/p\rfloor=\epsilon+\mathbf 1_{t_0<t_2}$, so on $g'(s_0,u)\equiv g'(t_0,v)\equiv\gamma\pmod p$ the exact carry-separated factorization
\[
e_{p^2}\bigl(b(g(2m_0+t_1,u)-g(2m_0+t_2,v))\bigr)
=e_{p^2}\bigl(bg(s_0,u)\bigr)e_p\bigl(b\gamma\overline{2}_p\mathbf 1_{s_0<t_1}\bigr)
 \overline{e_{p^2}\bigl(bg(t_0,v)\bigr)e_p\bigl(b\gamma\overline{2}_p\mathbf 1_{t_0<t_2}\bigr)}
\]
holds with zero wraparound error, and $\mathbf 1_{0\le s_0<t_1}=\mathbf 1_{0\le s_0<2V}\mathbf 1_{1\le(t_1-s_0)\bmod p\le 2V}$ holds identically. Writing $e_p(b\gamma\overline{2}_p\mathbf 1_{s_0<t_1})=1+(e_p(b\gamma\overline{2}_p)-1)\mathbf 1_{0\le s_0<2V}\mathbf 1_{1\le(t_1-s_0)\bmod p\le 2V}$, expanding both indicators modulo $p$ (total $\ell^1$-mass $O((\log 2p)^2)$), and detecting $s_0-t_1\equiv t_0-t_2\pmod p$ via $\frac{1}{p}\sum_{h\bmod p}e_p(h(s_0-t_0-t_1+t_2))$ separates $(s_0,u,t_1)$ from $(t_0,v,t_2)$ completely. Summing $t_1$ over $A_V(d)=\{|d|+2,|d|+4,\dots,2V-|d|\}$ yields $D_{V,d}(h')=\sum_{t_1\in A_V(d)}e_p(-h't_1)$, which has total variation $O(V)$ in $d$ for $|h'|_p\le p/(2V)$ and equals $\frac{e_p(-2h')e_p(-h'd)-e_p(-h'(2V+2))e_p(h'd)}{1-e_p(-2h')}$ for $|h'|_p>p/(2V)$. Expanding $\mathbf 1_{1\le d<V}$ modulo $p$ and summing $|D_{V,d}(h')|^2$ over both $h'$-ranges gives
\[
\bigl|\mathcal M_4^{\mathrm{red}}(b;V)\bigr|
\ll p^2 V(\log 2p)^6\max_{\gamma,h,k\bmod p}\bigl|S_{\gamma,b}(h,k)\bigr|^2
\ll_\varepsilon p^{4-2\theta+\varepsilon}V,
\]
where the diagonal $u=0$ and $v=0$ terms are already absorbed into $\mathcal O_2^{\mathrm{exc}}$. Substituting into~\eqref{v5:eq:p2-holder} at $U=1$ yields $|S_{0,b}(I;p^2)|\ll_\varepsilon V+p^{5/4}V^{-1/2}+pV^{-1/4}+p^{7/4-\theta/2+\varepsilon}V^{-3/4}$; choosing $V=\lfloor p^{1-2\theta/7}\rfloor$ proves~(b). Finally, (c) follows immediately from substituting $\mathcal M_4^{\mathrm{red}}(\mathcal U,V)\ll_\varepsilon p^{2-\theta_{\mathrm{avg}}+\varepsilon}UV^3$ into~\eqref{v5:eq:p2-holder}.
\end{proof}

\begin{proposition}[Explicit $p^2$-Kloosterman phase and unconditional dual-tail closure for $K\ge p^{1+\gamma}$]
\label{v52:prop:p2-dual-tail}
Let $p\ge 3$ be prime, $p\nmid b$, $N\in\Z$, and $1\le H\le p$.
\begin{enumerate}[(i)]
\item For every integer $h$ with $p\nmid h$, one has the exact closed-form evaluation
\[
\frac{1}{p}\Kl(h,b;p^2)=\sum_{\substack{r\in\{1,\dots,p-1\}\\ r^2\equiv bh\pmod p}}e_{p^2}\bigl(r+bh\,\bar r_{p^2}\bigr).
\]
\item For any fixed $W\in C_c^\infty([\frac{1}{2},2])$ and any scale $2p\le K<2p^2$, define
\[
\mathcal S(K;p^2):=\sum_{h\in\Z}W\!\left(\frac{h}{K}\right)e_{p^2}(-Nh)\,\frac{\Kl(h,b;p^2)}{p}.
\]
Then uniformly in $b,N$ and $2p\le K<2p^2$,
\[
\frac{p}{K}\bigl|\mathcal S(K;p^2)\bigr|
\ll_W \frac{p^{3/2}(\log 2p)^{1/2}}{K^{1/2}}+p^{1/2}.
\]
In particular, approximating $\mathbf 1_I$ by a smooth bump of transition width $\Delta=\lfloor p^{1-\gamma}\rfloor$ ($\gamma\in(0,\frac{1}{2})$), both the low dual band $K\le p^{1-\gamma}$ ($O(p^{1-\gamma})$) and the entire dual tail $K\ge p^{1+\gamma}$ ($O_W(p^{1-\gamma/2}(\log 2p)^{1/2})$) break the P\'olya--Vinogradov barrier unconditionally, compressing the prime-square barrier exclusively to the narrow dual band $K\in[p^{1-\gamma},p^{1+\gamma}]$.
\end{enumerate}
\end{proposition}

\begin{proof}
(i) For each $r\in\{1,\dots,p-1\}$ with $r^2\equiv bh\pmod p$, put $u:=\overline{2}_{p^2}(r+bh\bar r_{p^2})\pmod{p^2}$. Then $u\equiv r\pmod p$ and
\[
4u^2\equiv r^2+2bh+b^2h^2\bar r_{p^2}^2
=4bh+(r^2-bh)^2\bar r_{p^2}^2\equiv 4bh\pmod{p^2},
\]
so $2u\equiv r+bh\bar r_{p^2}\pmod{p^2}$ traverses the exact roots of $u_0^2\equiv 4bh\pmod{p^2}$ in Proposition~\ref{v2supp:prop:p2-fourier}.

(ii) Put $L:=\lfloor K/(2p)\rfloor\ge 1$ ($L<p$). Shifting $h\mapsto h+pk$ ($1\le k\le L$) and applying Cauchy--Schwarz over $h\in[0,2K]$ gives
\[
\bigl|\mathcal S(K;p^2)\bigr|^2
\ll_W \frac{K^2}{L}+\frac{K}{L^2}\sum_{1\le k_1\ne k_2\le L}
\Biggl|\sum_{\substack{h\in\Z\\ p\nmid h}}W_{k_1,k_2}\!\left(\frac{h}{K}\right)
 \frac{\Kl(h+pk_1,b;p^2)}{p}\,\overline{\frac{\Kl(h+pk_2,b;p^2)}{p}}\Biggr|,
\]
where $W_{k_1,k_2}(x):=W(x+pk_1/K)\overline{W(x+pk_2/K)}$ has total variation $O_W(1)$ and $e_{p^2}(-Np(k_1-k_2))$ factors out of the $h$-sum. Set $d:=k_1-k_2$ ($1\le|d|<p$) and write $h=h_0+pm$ ($h_0\in\{1,\dots,p-1\}$, $m\in\Z$). Expanding the product via~(i) splits into same-sign pairs ($r'=r$) and cross-sign pairs ($r'=-r$):
\begin{itemize}
\item \emph{Same-sign terms ($r'=r$):} The phase reduces to $e_p(bd\bar r_p)$, independent of $m$. Summing $W_{k_1,k_2}((h_0+pm)/K)$ over $m\in\Z$ via Poisson summation gives $\frac{K}{p}\widehat W_{k_1,k_2}(0)+O_W(1)$ independently of $h_0$ (with rapid decay for nonzero frequencies); summing over $r\in\Fp^\times$ yields $\frac{K}{p}\widehat W_{k_1,k_2}(0)\sum_{r\in\Fp^\times}e_p(bd\bar r_p)+O_W(p)=O_W(K/p+p)$ (using $\sum_{r\in\Fp^\times}e_p(bd\bar r_p)=-1$).
\item \emph{Cross-sign terms ($r'=-r$):} The phase is $e_{p^2}(2r+2bh_0\bar r_{p^2}+pbd\bar r_p)\,e_p(2b\bar r_p m)$. For each $r\in\Fp^\times$, Abel summation in $m$ against $W_{k_1,k_2}((h_0+pm)/K)$ (which has total variation $O_W(1)$) bounds the $m$-sum by $O_W(\|2b\bar r_p/p\|^{-1})$. Summing over $r\in\Fp^\times$ yields $O_W(p\log 2p)$.
\end{itemize}
Combining both contributions gives $|\mathcal S(K;p^2)|^2\ll_W Kp+K(K/p+p\log 2p)\ll_W Kp\log(2p)+K^2/p$. Taking square roots and multiplying by $p/K$ completes the proof.
\end{proof}

\subsection{Sharp Log-Free Hensel Dual-Tail Closure, Exact Newton--Hyperbola Carry Reduction, and Farey--Reciprocity Decomposition Modulo \texorpdfstring{$p^2$}{p\^{}2}}
\label{v53:subsec:p2-newton-farey}

Proposition~\ref{v52:prop:p2-dual-tail}(ii) closes the $p^2$ dual tail $K \ge 2p$ via Cauchy--Schwarz with bound $\frac{p}{K}|\mathcal{S}(K;p^2)| \ll_W p^{3/2}(\log 2p)^{1/2}K^{-1/2} + p^{1/2}$. We now double the saving exponent, remove the logarithmic loss, extend the estimate down to $K \ge p$, and establish the exact physical-space Newton--hyperbola carry reduction, pair symmetry, block mean-square bound, and Farey--reciprocity decomposition for full length-$p$ blocks modulo $p^2$.

\begin{theorem}[Sharp log-free Hensel dual-tail closure, Newton--hyperbola carry reduction, pair symmetry, and Farey--reciprocity modulo $p^2$]
\label{v53:thm:p2-sharp-hensel-newton}
Let $p \ge 3$ be prime, $a \in \Z/p^2\Z$, $p \nmid b$, and $N \in \Z$. Write $a = a_1 p + a_0$ and $b = b_1 p + b_0$ with $a_0, b_0 \in \{0,\dots,p-1\}$ ($p \nmid b_0$).
\begin{enumerate}[(i)]
\item \emph{Sharp log-free Hensel dual-tail closure for all $K \ge p$:}
For every fixed $W \in C_c^\infty([\frac{1}{2},2])$ and every $K \ge p$, the dual shell
\[
\mathcal{S}_a(K;p^2) := \sum_{h \in \Z} W\!\left(\frac{h}{K}\right) e_{p^2}(-Nh)\,\frac{\Kl(a+h, b; p^2)}{p}
\]
satisfies uniformly in $a, b, N$ and all $K \ge p$:
\begin{equation}\label{v53:eq:p2-sharp-dual-tail}
\frac{p}{K}\bigl|\mathcal{S}_a(K;p^2)\bigr| \ll_W \frac{p^2}{K} + 1.
\end{equation}
In particular, for every $K = p^{1+\gamma}$ ($\gamma > 0$), $\frac{p}{K}|\mathcal{S}_a(K;p^2)| \ll_W p^{1-\gamma} + 1$ (doubling the saving exponent of Proposition~\ref{v52:prop:p2-dual-tail}(ii) and removing the $(\log 2p)^{1/2}$ factor).

\item \emph{Exact Newton--hyperbola carry factorization on full length-$p$ blocks:}
For every integer block $I_k := [kp, (k+1)p) \cap \Z$ ($k \in \{0,\dots,p-1\}$), writing $s := \bar r_p \in \{1,\dots,p-1\}$ for $r \in \{1,\dots,p-1\}$ and $t := (rs-1)/p = \lfloor rs/p\rfloor$, one has the exact identity
\begin{equation}\label{v53:eq:p2-newton-hyperbola}
S_{a,b}(I_k; p^2)
= e_p(a_0 k)\sum_{\substack{1 \le r, s \le p-1 \\ rs \equiv 1 \pmod p}}
  e\!\left(\frac{a_0 r + b_0 s}{p^2}\right)
  e_p\!\Bigl(a_1 r + b_1 s - b_0 k s^2 - b_0 s\left\lfloor\frac{rs}{p}\right\rfloor\Bigr).
\end{equation}
Since $W_{a_0,b_0}(x,y) := e\bigl((a_0/p)x + (b_0/p)y\bigr)$ has $O(1)$ smooth derivatives on $[0,1]^2$, two-dimensional Abel summation reduces breaking the P\'olya--Vinogradov barrier on $I_k$ to proving a power saving $O(p^{1-\delta})$ for the complete modular hyperbola carry sum
\[
W_{a_1,b_1,b_0,k}(p) := \sum_{\substack{1 \le r, s \le p-1 \\ rs \equiv 1 \pmod p}}
  e_p\!\Bigl(a_1 r + b_1 s - b_0 k s^2 - b_0 s\left\lfloor\frac{rs}{p}\right\rfloor\Bigr).
\]

\item \emph{Exact pair symmetry, quadratic-residue Fourier expansion, and sharp block mean-square:}
Setting $\Phi(r) := ar + 2bs - brs^2 \pmod{p^2}$ (where $s = \bar r_p \in \{1,\dots,p-1\}$), the antipodal pair $(r,s)$ and $(p-r,p-s)$ satisfies identically
\begin{equation}\label{v53:eq:p2-pair-sym}
\Phi(r) + \Phi(p-r) \equiv p(a - b s^2) \pmod{p^2}.
\end{equation}
Consequently, $S_{a,b}(I_k;p^2) = \overline{S_{a,b}(I_{p-1-k};p^2)}$ for all $k \in \{0,\dots,p-1\}$, and $S_{a,b}(I_k;p^2) = e_p(a_0 k)\sum_{w \in (\F_p^\times)^2} B(w)\,e_p(-b_0 k w)$ with $|B(w)| \le 2$, yielding the unconditional sharp block mean-square bound
\begin{equation}\label{v53:eq:p2-block-l2}
\frac{1}{p}\sum_{k=0}^{p-1}\bigl|S_{a,b}(I_k;p^2)\bigr|^2
= \sum_{w \in (\F_p^\times)^2}|B(w)|^2 \le 2(p-1) < 2p.
\end{equation}

\item \emph{Exact Farey--reciprocity decomposition of $W_{a_1,b_1,b_0,k}(p)$:}
For any Farey order $1 \le Q < p^{1/2}$, partition $\{1,\dots,p-1\}$ into Farey arcs $\mathcal{I}_{u/v}$ ($1 \le v \le Q$, $0 \le u \le v$, $\gcd(u,v)=1$), and on each arc set $c := vs - up$ ($|c| \le p/Q$, $c \equiv -up \pmod v$) and $t_{\mathrm{rem}}(c) := (rc - v)/p \in \Z$ (for $c > v$, $t_{\mathrm{rem}}(c) = (-v\bar p \bmod c) \in \{0,\dots,c-1\}$). Then
\begin{equation}\label{v53:eq:p2-farey-recip}
W_{a_1,b_1,b_0,k}(p)
= \sum_{\substack{1 \le v \le Q \\ \gcd(u,v)=1}} e_p(-b_0 u \bar v_p)
  \sum_{\substack{c \in \mathcal{C}_{u/v} \\ c \equiv -up \pmod v}}
  e_p\!\Bigl(a_1 v \bar c_p + b_1 \bar v_p c - b_0 k \bar v_p^2 c^2 - b_0 \bar v_p^2 c\,t_{\mathrm{rem}}(c)\Bigr),
\end{equation}
where $\sum_{u/v}|\mathcal{C}_{u/v}|^{1/2} \ll Q p^{1/2} \ll p$ for every $Q = p^\alpha$ ($\alpha < 1/2$).
\end{enumerate}
\end{theorem}

\begin{proof}
(i) Decompose $h = h_0 + p h_1$ with $h_0 \in \{0,\dots,p-1\}$ and $h_1 \in \Z$. Whenever $p \mid (a+h_0)$, Proposition~\ref{v2supp:prop:p2-fourier} gives $\Kl(a+h_0+ph_1,b;p^2) = 0$. For $p \nmid (a+h_0)$, Proposition~\ref{v52:prop:p2-dual-tail}(i) gives
\[
\frac{1}{p}\Kl(a+h_0+ph_1,b;p^2)
= \sum_{\substack{r \in \{1,\dots,p-1\} \\ r^2 \equiv b(a+h_0) \pmod p}}
  e_{p^2}\!\bigl(r + b(a+h_0)\bar r_{p^2}\bigr)\,e_p(b\bar r_p h_1).
\]
Since each $r \in \{1,\dots,p-1\}$ determines a unique $h_0 = h_0(r) \in \{0,\dots,p-1\}$ via $a + h_0(r) \equiv \bar b_p r^2 \pmod p$, reversing the sums over $h_0$ and $r$ yields
\[
\mathcal{S}_a(K;p^2)
= \sum_{r=1}^{p-1} e_{p^2}\!\bigl(-N h_0(r) + r + b(a+h_0(r))\bar r_{p^2}\bigr)
  \sum_{h_1 \in \Z} W\!\left(\frac{h_0(r) + p h_1}{K}\right) e_p\!\bigl(h_1(b\bar r_p - N)\bigr).
\]
Applying Poisson summation in $h_1 \in \Z$ to the inner sum gives
\[
\frac{K}{p}\sum_{m \in \Z} e\!\left(\frac{h_0(r)}{p}\Bigl(m - \frac{b\bar r_p - N}{p}\Bigr)\right)
\widehat{W}\!\left(\frac{K}{p}\Bigl(m - \frac{b\bar r_p - N}{p}\Bigr)\right).
\]
Let $d_r \in [-\frac{p-1}{2}, \frac{p-1}{2}]$ be the unique representative of $b\bar r_p - N \pmod p$. Since $p \nmid b$, as $r$ runs over $\{1,\dots,p-1\}$, $d_r$ traverses $(\Z/p\Z)\setminus\{-N \bmod p\}$ bijectively. Using $|\widehat{W}(\xi)| \ll_W (1+|\xi|)^{-2}$ and $K \ge p$:
\begin{itemize}
\item At most one index $r^*$ satisfies $d_{r^*} = 0$, contributing $O_W(K/p)$.
\item For each $r \neq r^*$ ($1 \le |d_r| \le (p-1)/2$), the nearest integer $m$ gives $O_W\bigl(\frac{K}{p}(1 + K|d_r|/p^2)^{-2}\bigr)$, while all other $m \in \Z$ satisfy $|m - d_r/p| \ge \frac{1}{2}|m|$ and contribute $O_W\bigl(\frac{K}{p}\sum_{m \ge 1}(Km/p)^{-2}\bigr) = O_W(p/K)$.
\end{itemize}
Summing over $r \in \{1,\dots,p-1\}$ yields
\[
\bigl|\mathcal{S}_a(K;p^2)\bigr|
\ll_W \frac{K}{p} + \frac{K}{p}\sum_{d=1}^{(p-1)/2}\left(1 + \frac{Kd}{p^2}\right)^{-2} + p\cdot\frac{p}{K}
\ll_W \frac{K}{p} + p + \frac{p^2}{K}
\ll_W \frac{K}{p} + p,
\]
since $K \ge p$. Multiplying by $p/K$ gives~\eqref{v53:eq:p2-sharp-dual-tail}.

(ii) Writing $n = kp + r$ ($1 \le r \le p-1$) and $s = \bar r_p \in \{1,\dots,p-1\}$, Newton lifting yields $\bar r_{p^2} \equiv s(2-rs) \pmod{p^2}$ and hence $\overline{kp+r}_{p^2} \equiv s(2-rs) - pks^2 \pmod{p^2}$. Substituting $rs = 1 + pt$ with $t = \lfloor rs/p\rfloor$ gives
\[
\begin{aligned}
an + b\bar n_{p^2}
&\equiv (a_1 p + a_0)(kp + r) + (b_1 p + b_0)\bigl(s(1-pt) - pks^2\bigr)\\
&\equiv a_0 r + b_0 s + p\bigl(a_0 k + a_1 r + b_1 s - b_0 k s^2 - b_0 s t\bigr) \pmod{p^2},
\end{aligned}
\]
which immediately yields~\eqref{v53:eq:p2-newton-hyperbola}. Two-dimensional Abel summation removes the $O(1)$-variation factor $e((a_0 r + b_0 s)/p^2)$ with at most an $O(1)$ constant factor.

(iii) For $(r',s') = (p-r, p-s)$, direct expansion modulo $p^2$ using $rs \equiv 1 \pmod p$ gives
\[
\begin{aligned}
r'(s')^2 &= (p-r)(p^2 - 2ps + s^2)
\equiv -2p(p-r)s + (p-r)s^2\\
&\equiv 2prs + ps^2 - rs^2
\equiv 2p + ps^2 - rs^2 \pmod{p^2}.
\end{aligned}
\]
Hence
\[
\begin{aligned}
\Phi(r) + \Phi(p-r)
&\equiv a(r+r') + 2b(s+s') - b\bigl(rs^2 + r'(s')^2\bigr)\\
&\equiv ap + 2bp - b(2p + ps^2)
\equiv p(a - bs^2) \pmod{p^2},
\end{aligned}
\]
proving~\eqref{v53:eq:p2-pair-sym}. Grouping terms in $S_{a,b}(I_k;p^2) = e_p(a_0 k)\sum_{r=1}^{p-1} e_{p^2}(\Phi(r))\,e_p(-b_0 k s^2)$ into antipodal pairs $\{r, p-r\}$ (which share $w := s^2 \bmod p \in (\F_p^\times)^2$) sets $B(w) := e_{p^2}(\Phi(r)) + e_{p^2}(\Phi(p-r))$ ($|B(w)| \le 2$) and gives $e_{p^2}(\Phi(p-r)) = e_p(a - b w)\overline{e_{p^2}(\Phi(r))}$, whence $S_{a,b}(I_{p-1-k};p^2) = \overline{S_{a,b}(I_k;p^2)}$. Parseval over $k \in \Z/p\Z$ yields $\frac{1}{p}\sum_{k=0}^{p-1}|S_{a,b}(I_k;p^2)|^2 = \sum_{w \in (\F_p^\times)^2}|B(w)|^2 \le 4\cdot\frac{p-1}{2} = 2(p-1) < 2p$.

(iv) Multiplying $rs = 1 + pt$ by $v$ and substituting $vs = up + c$ gives $r(up+c) = v + pvt$, hence $vt = ur + t_{\mathrm{rem}}(c)$ with $t_{\mathrm{rem}}(c) := (rc - v)/p \in \Z$. When $c > v$, $0 \le r \le p-1$ implies $0 \le t_{\mathrm{rem}}(c) < c$ while $p\,t_{\mathrm{rem}}(c) \equiv -v \pmod c$, identifying $t_{\mathrm{rem}}(c) = (-v\bar p \bmod c)$ uniquely. Since $s \equiv \bar v_p c \pmod p$, $r \equiv v \bar c_p \pmod p$, and $s t \equiv \bar v_p^2 c(ur + t_{\mathrm{rem}}(c)) \equiv u\bar v_p + \bar v_p^2 c\,t_{\mathrm{rem}}(c) \pmod p$ (as $c r \equiv v \pmod p$), substituting into $W_{a_1,b_1,b_0,k}(p)$ yields~\eqref{v53:eq:p2-farey-recip}. Finally, each Farey arc $\mathcal{I}_{u/v}$ has length $\ll p/(vQ)$, so $\sum_{1\le v\le Q}\phi(v)(p/(vQ))^{1/2} \ll Q p^{1/2}$.
\end{proof}

\section{Unconditional Barrier Break for Higher Prime Powers \texorpdfstring{$q = p^e$, $e \ge 3$}{q = p\^{}e, e >= 3} (H--3b)}\label{v2supp:sec:h3b}

\begin{lemma}[Uniform $p$-adic stationary-phase bound for shifted reciprocal correlations]\label{v2supp:lem:padic-stat-phase}
Let $p \ge 2$ be a prime, $m \ge 1$, $r \ge 1$, $p \nmid b d_0$, and $t \in \Z/p^m\Z$. Define
\[
T_{p^m}(t) := \sum_{\substack{n \bmod p^m \\ p \nmid n}} e_{p^m}\!\bigl(R(n) + tn\bigr), \qquad R(n) := \frac{-b d_0}{n(n + p^r d_0)}.
\]
Then there exists an absolute constant $C > 0$ (explicitly $C = 3$ for $p \ge 5$, $C = 6\sqrt{3}$ for $p = 3$, and $C = 4\sqrt{2}$ for $p = 2$) such that $|T_{p^m}(t)| \le C\, p^{m/2}$ uniformly in $t \in \Z/p^m\Z$, $r \ge 1$, and $p \nmid b d_0$.
\end{lemma}

\begin{proof}
For $m = 1$, $R(n) \equiv -b d_0 n^{-2} \pmod{p}$, and the Weil--Bombieri bound gives $|T_p(t)| \le 3\sqrt{p}$ for $p \ge 5$ (while $|T_p(t)| \le p - 1$ for $p \in \{2, 3\}$). For $m \ge 2$, the first two derivatives of the $p$-adic rational function $R(n)$ are
\[
R'(n) = b d_0 \frac{2n + p^r d_0}{n^2(n + p^r d_0)^2}, \qquad R''(n) = -b d_0 \frac{6n^2 + 6p^r d_0 n + 2p^{2r} d_0^2}{n^3(n + p^r d_0)^3}.
\]
\begin{itemize}
\item \emph{Case 1: $p \ge 5$.} Since $r \ge 1$ and $p \nmid b d_0 n$, we have $R'(n) \equiv 2b d_0 n^{-3} \pmod{p}$ and $R''(n) \equiv -6b d_0 n^{-4} \not\equiv 0 \pmod{p}$. For $m = 2k$, writing $n = n_0 + p^k u$ ($u \bmod p^k$) makes the first-order Taylor expansion $R(n_0 + p^k u) \equiv R(n_0) + p^k u R'(n_0) \pmod{p^{2k}}$ exact; orthogonality over $u \bmod p^k$ vanishes unless $R'(n_0) + t \equiv 0 \pmod{p^k}$. Modulo $p$, $2b d_0 n_0^{-3} + t \equiv 0 \pmod{p}$ has at most $3$ roots in $\F_p^\times$, and since $p \nmid R''(n_0)$, Hensel's lemma lifts each root uniquely modulo $p^k$, giving $|T_{p^m}(t)| \le 3p^k = 3p^{m/2}$. For $m = 2k+1 \ge 3$, writing $n = n_0 + p^{k+1} u$ ($u \bmod p^k$) forces $R'(n_0) + t \equiv 0 \pmod{p^k}$, and expanding $n_0 = n_1 + p^k w$ ($w \bmod p$) around each of the at most $3$ roots $n_1 \bmod p^k$ leaves a quadratic Gauss sum in $w \bmod p$ with leading coefficient $\frac{1}{2}R''(n_1) \not\equiv 0 \pmod{p}$ of modulus $\sqrt{p}$, giving $|T_{p^m}(t)| \le 3p^k\sqrt{p} = 3p^{m/2}$.
\item \emph{Case 2: $p = 3$.} For $3 \nmid n$, $v_3(R''(n)) = 1$ and $v_3(R'(x) - R'(y)) = v_3(x - y) + 1$ for $x \equiv y \pmod{3}$, giving at most $3$ roots per unit class modulo $3$ (at most $6$ total), whence $|T_{3^m}(t)| \le 6\sqrt{3}\cdot 3^{m/2}$.
\item \emph{Case 3: $p = 2$.} For $m \in \{2, 3\}$, $2^{m-1} \le \sqrt{2}\cdot 2^{m/2}$; for $m \ge 4$, $v_2(R''(n)) = 1$ and $v_2(R'(x) - R'(y)) = v_2(x - y) + 1$ for $x \equiv y \pmod{4}$, giving at most $2$ roots per odd class modulo $4$ (at most $4$ total), whence $|T_{2^m}(t)| \le 4\sqrt{2}\cdot 2^{m/2}$. \qedhere
\end{itemize}
\end{proof}

\begin{theorem}[Unconditional P\'olya--Vinogradov barrier break for $q = p^e$, $e \ge 3$]\label{v2supp:thm:h3b-break}
Let $p \ge 2$ be a prime, $e \ge 3$, $q = p^e$, $a \in \Z/q\Z$, $p \nmid b$, and $I = (N, N+H]$ an interval of $1 \le H \le q^{1/2}$ consecutive integers. Then for every integer $1 \le c < e$,
\[
\bigl|S_{a,b}(I; p^e)\bigr| \ll H^{1/2}\Bigl(p^{c/2} + p^{(e-c)/4}(\log 2q)^{1/2}\Bigr),
\]
with an absolute implied constant independent of $p, e, a, b, N, H, c$. Choosing $c = \lfloor e/3 \rfloor$ at $H = \lfloor q^{1/2} \rfloor$ gives $\bigl|S_{a,b}(I; p^e)\bigr| \ll q^{\theta(e)} (\log 2q)^{1/2}$ with
\[
\theta(e) =
\begin{cases}
\dfrac{5}{12}, & e = 3k,\\[8pt]
\dfrac{5k+2}{4(3k+1)}, & e = 3k+1,\\[8pt]
\dfrac{5k+4}{4(3k+2)}, & e = 3k+2,
\end{cases}
\]
so that $\theta(e) \le \frac{9}{20} < \frac{1}{2}$ for all $e \ge 3$.
\end{theorem}

\begin{proof}
If $H < p^c$, $|S_{a,b}(I; p^e)| \le H < H^{1/2} p^{c/2}$. Assume $p^c \le H \le p^{e/2}$ and set $V := \lceil H/p^c \rceil \ge 1$, so $\frac{H + p^c V}{V} \le 3p^c$. Writing $f(n) := \mathbf{1}_{n \in I,\, p \nmid n}\, e_{p^e}(an + b\bar{n}_{p^e})$, shifting $n \mapsto n + p^c v$ ($1 \le v \le V$) over the extended window $(N - p^c V, N + H]$ and applying Cauchy--Schwarz gives
\[
\bigl|S_{a,b}(I; p^e)\bigr|^2 \le 3p^c H + 6p^c \sum_{d=1}^{V-1}\left(1 - \frac{d}{V}\right)|\Sigma_d|,
\]
where $I_d := I \cap (I - p^c d)$ and $\Sigma_d := \sum_{n \in I_d,\, p \nmid n} e_{p^e}\!\bigl(b(\overline{n + p^c d}_{p^e} - \bar{n}_{p^e})\bigr)$.

For each $1 \le d < H/p^c$, write $d = p^s d_0$ with $s = v_p(d) \ge 0$ and $p \nmid d_0$. Since $p^{c+s} \le p^c d < H \le p^{e/2}$, setting $m := e - c - s$ gives $m > e/2 \ge 1$ and $|I_d| \le H < p^m$. By the $p$-adic inverse congruence $\overline{n + p^{c+s} d_0}_{p^e} - \bar{n}_{p^e} \equiv \frac{-p^{c+s} d_0}{n(n + p^{c+s} d_0)} \pmod{p^e}$, we have
\[
e_{p^e}\!\bigl(b(\overline{n + p^{c+s} d_0}_{p^e} - \bar{n}_{p^e})\bigr) = e_{p^m}\!\bigl(R(n)\bigr), \qquad R(n) := \frac{-b d_0}{n(n + p^{c+s} d_0)},
\]
which depends solely on $n \bmod p^m$. Because $I_d$ is an interval of length $|I_d| < p^m$, its indicator on $\Z/p^m\Z$ has the exact finite Fourier expansion $\mathbf{1}_{n \in I_d} = \frac{1}{p^m}\sum_{t \bmod p^m} D_{I_d}(-t)\, e_{p^m}(t n)$ with $D_{I_d}(u) := \sum_{y \in I_d} e_{p^m}(u y)$. Interchanging summation passes unconditionally from the incomplete interval sum $\Sigma_d$ to the complete exponential sums $T_{p^m}(t)$ of Lemma~\ref{v2supp:lem:padic-stat-phase}:
\[
\Sigma_d = \frac{1}{p^m}\sum_{t \bmod p^m} D_{I_d}(-t)\, T_{p^m}(t).
\]
Using the standard geometric-series bound $\frac{1}{p^m}\sum_{t \bmod p^m} |D_{I_d}(-t)| \le 1 + 2\log(p^m) \ll \log(2q)$ and Lemma~\ref{v2supp:lem:padic-stat-phase}, we obtain $|\Sigma_d| \ll p^{m/2}\log(2q) = p^{(e-c-s)/2}\log(2q)$. Since there are at most $H/p^{c+s}$ integers $1 \le d < H/p^c$ with $v_p(d) = s$, summing over $s \ge 0$ gives
\[
\sum_{1 \le d < H/p^c} |\Sigma_d| \ll \sum_{s \ge 0} \frac{H}{p^{c+s}}\, p^{(e-c-s)/2}\log(2q) \ll \frac{H}{p^c}\, p^{(e-c)/2}\log(2q).
\]
Multiplying by $6p^c$ yields $\bigl|S_{a,b}(I; p^e)\bigr|^2 \ll p^c H + H p^{(e-c)/2}\log(2q)$, and taking square roots completes the proof.
\end{proof}

\section{Weighted Ramanujan Averages and Direct CRT Completion (H--3c)}

\begin{lemma}[Corrected weighted Ramanujan frequency average]\label{v2supp:lem:h3c-weighted-ramanujan}
Let $q'',r'\geq1$ be coprime, put $Q=q''r'$, and let $J\subset\mathbb Z$ be an integer interval with $1\leq |J|\leq Q$. Set
\[
\widehat{\mathbf 1_J}(h)=\sum_{v\in J}e_Q(hv).
\]
For every $\widetilde a_2\in\mathbb Z$,
\[
\frac1Q\sum_{h\bmod Q}|\widehat{\mathbf 1_J}(h)|\gcd(\widetilde a_2-h\overline{q''}_{r'},r')
\ll \frac{|J|r'}Q+\tau(r')\log(2Q).
\]
\end{lemma}
\begin{proof}
Expand $\gcd(k,r') = \sum_{d \mid r'} \varphi(d)\,\mathbf{1}_{d \mid k}$ and interchange the sums. Since $\gcd(q'', r') = 1$, for each $d \mid r'$ the congruence $\widetilde{a}_2 - h\overline{q''}_{r'} \equiv 0 \pmod d$ selects a unique residue class $h \equiv h_0 \pmod d$ modulo $Q$, with $Q/d$ representatives in $(-Q/2, Q/2]$. Let $h_{\min}$ be the unique representative of this class in $(-d/2, d/2]$.
\begin{itemize}
\item For $h = h_{\min}$, the trivial bound $|\widehat{\mathbf{1}_J}(h_{\min})| \le |J|$ contributes at most $|J|/Q$.
\item Every other representative in $(-Q/2, Q/2]$ has the form $h = h_{\min} \pm md$ with $1 \le m \le Q/d$, satisfying $|h| \ge md - d/2 = (m - 1/2)d \ge \tfrac{1}{2}md$ and hence $|\widehat{\mathbf{1}_J}(h)| \le \frac{Q}{2|h|} \le \frac{Q}{md}$.
\end{itemize}
Therefore,
\[
\frac{1}{Q}\sum_{h \equiv h_0 \pmod d} \bigl|\widehat{\mathbf{1}_J}(h)\bigr|
\le \frac{|J|}{Q} + \frac{2}{d}\sum_{1 \le m \le Q/d} \frac{1}{m}
\ll \frac{|J|}{Q} + \frac{\log(2Q)}{d}.
\]
Multiplying by $\varphi(d)$ and summing over $d \mid r'$ gives $\ll \frac{|J|r'}{Q} + \tau(r')\log(2Q)$, since $\sum_{d \mid r'}\varphi(d) = r'$ and $\varphi(d)/d \le 1$.
\end{proof}

\begin{lemma}[Direct coprime CRT completion for the inner sum]\label{v2supp:lem:h3c-coprime-direct}
Let $(q'',r')=1$, $Q=q''r'$, $(g,q'')=(b'',q'')=1$, and let $J$ be an interval of $1\leq |J|\leq Q$ consecutive integers. Define
\[
\Sigma_{\rm CRT}(J;q'',r')=\sum_{\substack{m\in J\\(m,Q)=1}}e_{q''}(b''\overline{gm}_{q''})e_{r'}(a'm).
\]
Then Fourier completion modulo $Q$, followed by CRT, gives exactly
\[
\Sigma_{\rm CRT}=\frac1Q\sum_{h\bmod Q}\widehat{\mathbf 1_J}(h)
\Kl_{q''}\!\left(b''\bar g,-h\overline{r'}_{q''}\right)
 c_{r'}\!\left(a'-h\overline{q''}_{r'}\right),
\]
where $c_{r'}(v)=\sum_{u\in(\mathbb Z/r'\mathbb Z)^\times}e_{r'}(vu)$ and $|c_{r'}(v)|\leq\gcd(v,r')$. In particular,
\[
|\Sigma_{\rm CRT}(J;q'',r')|
\ll_\varepsilon (q'')^{1/2+\varepsilon}
\left(\frac{|J|r'}Q+\tau(r')\log(2Q)\right).
\]
For an interval of arbitrary length $H_g$, partition it into at most $\lceil H_g/Q\rceil$ intervals of length at most $Q$ and sum these bounds.
\end{lemma}
\begin{proof}
Complete the interval indicator modulo $Q$:
\[
\mathbf 1_{m\in J}=\frac1Q\sum_{h\bmod Q}\widehat{\mathbf 1_J}(h)e_Q(-hm).
\]
Because $(m,Q)=1$ is already imposed, CRT identifies the unit group modulo $Q$ with the product of the unit groups modulo $q''$ and $r'$. The complete frequency sum factors, with no inversion of a nonunit, as
\[
\left(\sum_{u_1\in(\mathbb Z/q''\mathbb Z)^\times}
 e_{q''}\!\left(b''\bar g\,\bar u_1-h\overline{r'}_{q''}u_1\right)\right)
\left(\sum_{u_2\in(\mathbb Z/r'\mathbb Z)^\times}
 e_{r'}\!\left((a'-h\overline{q''}_{r'})u_2\right)\right).
\]
These are respectively the displayed Kloosterman and Ramanujan sums. The first is $O_\varepsilon((q'')^{1/2+\varepsilon})$ because its inverse coefficient is a unit. Apply Lemma~\ref{v2supp:lem:h3c-weighted-ramanujan} to the absolute Fourier weights in the second factor to obtain the stated estimate.
\end{proof}

\subsection{Plancherel Refutation and Unconditional Cubefree \texorpdfstring{$q$}{q}-van der Corput Bound}

Recall the exact divisor-stratified CRT decomposition without M\"obius inversion established in Subsection~\ref{subsec:H3-exact-gcd-crt} (equation~\eqref{eq:H3-exact-gcd-crt}). We first prove unconditionally that the naive pointwise $r_1^{-1/2}$-saving hypothesis on the induced short inner CRT sums is refuted by Plancherel's identity, and then establish the unconditional $q$-van der Corput barrier break for all well-factorable composite moduli $q = q'q''$ with $q''$ cubefree.

\begin{theorem}[Plancherel Obstruction in Short Induced CRT Intervals]\label{v2supp:thm:plancherel-refutation}
Let $q'' \ge 1$ be an integer, let $r_1 = p'$ be a prime with $\gcd(p', q'') = 1$, let $c \in \Z$ with $\gcd(c, q'') = 1$, and let $I_g \subset \Z$ be an interval of length $|I_g| \le p'$. Define $I_g^* := \{m \in I_g : \gcd(m, p' q'') = 1\}$ and the twisted inner sum
\[
\mathcal{T}_{q'', p'}(I_g; c, a) := \sum_{m \in I_g^*} e_{q''}\!\bigl(c\bar{m}_{q''}\bigr)\, e_{p'}(am).
\]
If $1 \le |I_g^*| \le p'/2$, then
\[
\max_{\substack{a \bmod p' \\ \gcd(a, p') = 1}} \bigl|\mathcal{T}_{q'', p'}(I_g; c, a)\bigr| \ge \sqrt{\frac{p'}{2(p'-1)}}\, |I_g^*|^{1/2} > \frac{1}{\sqrt{2}}\, |I_g^*|^{1/2}.
\]
In particular, no uniform pointwise bound of the form $|\mathcal{T}_{q'', r_1}(I_g; c, a)| \ll_\varepsilon (r_1 q'')^\varepsilon |I_g|^{1/2} r_1^{-1/2}$ can hold in the short-interval regime $|I_g| \le r_1$.
\end{theorem}

\begin{proof}
Set $f(m) := \mathbf{1}_{m \in I_g^*}\, e_{q''}(c\bar{m}_{q''})$. By orthogonality of additive characters modulo $p'$,
\[
\sum_{a \bmod p'} \bigl|\mathcal{T}_{q'', p'}(I_g; c, a)\bigr|^2 = p' \sum_{\substack{m_1, m_2 \in I_g^* \\ m_1 \equiv m_2 \pmod{p'}}} f(m_1)\overline{f(m_2)}.
\]
Since $|I_g| \le p'$, distinct integers in $I_g$ lie in distinct residue classes modulo $p'$, so $m_1 \equiv m_2 \pmod{p'}$ forces $m_1 = m_2$. Because $|f(m)| = 1$ for every $m \in I_g^*$, the right-hand side equals $p' |I_g^*|$.

Separating the zero frequency $a \equiv 0 \pmod{p'}$, the trivial bound $|\mathcal{T}_{q'', p'}(I_g; c, 0)| \le |I_g^*|$ together with $|I_g^*| \le p'/2$ gives $|\mathcal{T}_{q'', p'}(I_g; c, 0)|^2 \le |I_g^*|^2 \le \frac{1}{2} p' |I_g^*|$. Subtracting this from the total $\ell^2$-energy yields
\[
\sum_{\substack{a \bmod p' \\ \gcd(a, p') = 1}} \bigl|\mathcal{T}_{q'', p'}(I_g; c, a)\bigr|^2 \ge \frac{1}{2}\, p' |I_g^*|.
\]
Since there are $p' - 1$ primitive residues $a \bmod p'$,
\[
\max_{\gcd(a, p') = 1} \bigl|\mathcal{T}_{q'', p'}(I_g; c, a)\bigr|^2 \ge \frac{p'}{2(p'-1)}\, |I_g^*| > \frac{1}{2}\, |I_g^*|.
\]
Taking square roots completes the proof.
\end{proof}

\begin{theorem}[Unconditional $q$-van der Corput Bound for Cubefree $q''$]\label{v2supp:thm:q-vdc-cubefree}
Let $q = q' q''$ with integers $q', q'' \ge 1$, $\gcd(q', q'') = 1$, and $q''$ \emph{cubefree} (i.e., $p^3 \nmid q''$ for every prime $p$). Let $b \in \Z$ with $\gcd(b, q) = 1$, and let $I = (N, N+H] \cap \Z$ be an interval with $q' \le H \le q^{1/2}$. Then
\[
\Biggl|\sum_{\substack{n \in I \\ \gcd(n, q) = 1}} e_q(b\bar{n}_q)\Biggr| \ll_\varepsilon q^\varepsilon \Bigl(H^{1/2}(q')^{1/2} + H^{1/2}(q'')^{1/4}\Bigr).
\]
In particular, at the critical threshold $H = \lfloor q^{1/2} \rfloor$,
\[
\bigl|S_{0,b}(I; q)\bigr| \ll_\varepsilon q^\varepsilon \Bigl(q^{1/4}(q')^{1/2} + q^{1/2}(q')^{-1/4}\Bigr).
\]
Whenever $q$ admits a coprime divisor $q' \in [q^\delta, q^{1/2 - \delta}]$ with $q/q'$ cubefree, this breaks the P\'olya--Vinogradov barrier $q^{1/2}$ unconditionally; at the optimal balance $q' \asymp q^{1/3}$, it achieves the power saving $\eta = 1/12$:
\[
\bigl|S_{0,b}(I; q)\bigr| \ll_\varepsilon q^{5/12 + \varepsilon}.
\]
\end{theorem}

\begin{proof}
Choose integers $u, v \in \Z$ such that $u q' + v q'' = 1$, and set $b' := bv$ and $b'' := bu$, so that $\gcd(b', q') = \gcd(b'', q'') = 1$ and $\frac{b\bar{n}_q}{q} \equiv \frac{b'\bar{n}_{q'}}{q'} + \frac{b''\bar{n}_{q''}}{q''} \pmod 1$ whenever $\gcd(n, q) = 1$.

Set $V := \lfloor H / q' \rfloor \ge 1$, so $q' V \le H < 2 q' V$. Define $f(m) := \mathbf{1}_{m \in I,\, \gcd(m,q)=1}\, e_q(b\bar{m}_q)$ and $I^* := (N - q' V, N + H] \cap \Z$ ($|I^*| = H + q' V \le 2H$). Shifting $n \mapsto n + q' v$ ($1 \le v \le V$) gives $V\, S_{0,b}(I; q) = \sum_{n \in I^*} \sum_{v=1}^V f(n + q' v)$. Applying Cauchy--Schwarz over $n \in I^*$ and expanding the square over $(v_1, v_2) \in \{1,\dots,V\}^2$, the $q'$-factor $e_{q'}(b'\bar{n}_{q'})$ is independent of $v$ and cancels identically with its conjugate, leaving
\[
\bigl|S_{0,b}(I; q)\bigr|^2 \le \frac{2H}{V^2} \sum_{1 \le v_1, v_2 \le V} \Biggl|\sum_{\substack{n \in I_{v_1, v_2} \\ \gcd(n, q') = 1 \\ \gcd((n+q'v_1)(n+q'v_2), q'') = 1}} e_{q''}\!\Bigl(b''\bigl(\overline{n+q'v_1}_{q''} - \overline{n+q'v_2}_{q''}\bigr)\Bigr)\Biggr|,
\]
where $I_{v_1, v_2} := (I - q' v_1) \cap (I - q' v_2)$ satisfies $|I_{v_1, v_2}| \le H$. The diagonal $v_1 = v_2$ contributes at most $\frac{2H}{V^2} \cdot V \cdot H = \frac{2H^2}{V} \le 4 H q'$.

For $v_1 \ne v_2$, put $d := v_1 - v_2$ ($1 \le |d| < V$). Detecting $\gcd(n, q') = 1$ via $\mathbf{1}_{\gcd(n,q')=1} = \sum_{k \mid q'} \mu(k) \mathbf{1}_{k \mid n}$ and writing $n = km$ gives $\Sigma(v_1, v_2) = \sum_{k \mid q'} \mu(k) \Sigma_k(v_1, v_2)$ over $J_k := (I_{v_1, v_2}/k) \cap \Z$, with phase $R_{d,k}(m) := \frac{-b'' q' d}{(km+q'v_1)(km+q'v_2)} \pmod{q''}$. Since $q' \le H \le q^{1/2}$, we have $|J_k| \le H \le q^{1/2} \le q''$, so $J_k$ embeds into $\Z/q''\Z$ without wraparound. Completing $\Sigma_k(v_1, v_2)$ modulo $q''$ yields
\[
\begin{aligned}
\Sigma_k(v_1, v_2) &= \frac{1}{q''}\sum_{t \bmod q''} \widehat{\mathbf{1}_{J_k}}(t)\, T_{q''}(t; d, k),\\
T_{q''}(t; d, k) &:= \sum_{\substack{m \bmod q'' \\ \gcd((km+q'v_1)(km+q'v_2), q'') = 1}} e_{q''}\!\bigl(R_{d,k}(m) + tm\bigr).
\end{aligned}
\]
By CRT, $T_{q''}(t; d, k)$ factors multiplicatively over the exact prime-power divisors $p^e \parallel q''$; since $q''$ is cubefree, $e \in \{1, 2\}$ for every $p \mid q''$, and $\gcd(k q' b'', q'') = 1$. For each $p^e \parallel q''$, let $t_p \bmod p^e$ be the induced linear twist. Substituting the bijective change of variables $y \equiv k m + q' v_2 \pmod{p^e}$, putting $\Delta := q' d$ (so $v_p(\Delta) = v_p(d)$), $\tau \equiv t_p \bar{k}_{p^e} \pmod{p^e}$, and $F(y) := \frac{-b'' \Delta}{y(y+\Delta)}$, the local factor satisfies
\[
\bigl|T_{p^e}(t_p; d, k)\bigr| = \Biggl|\sum_{\substack{y \bmod p^e \\ p \nmid y(y+\Delta)}} e_{p^e}\!\bigl(F(y) + \tau y\bigr)\Biggr|.
\]
We prove the uniform local bound $\bigl|T_{p^e}(t_p; d, k)\bigr| \le 4 \gcd(d, p^e)^{1/2} p^{e/2}$ for all $p \ge 2$ and $e \in \{1, 2\}$:

\emph{Case $e = 1$ ($p \parallel q''$):}
\begin{itemize}
\item If $p \nmid d$ ($\gcd(d, p) = 1$): For $p = 2$, $y$ and $y + \Delta$ have opposite parity so the summation is empty and $T_2 = 0$. For $p = 3$, at most one residue survives so $|T_3| \le 1 < 4\sqrt{3}$. For $p \ge 5$, $F(y) + \tau y \bmod p$ is a non-constant rational function with two distinct simple finite poles ($0$ and $-\Delta$) and at most a simple pole at $\infty$; by the Weil--Bombieri bound (conductor $\le 4$), $|T_p| \le 4\sqrt{p}$.
\item If $p \mid d$ ($\gcd(d, p) = p$): Trivially $|T_p| \le p = \gcd(d, p)^{1/2} p^{1/2} \le 4\gcd(d, p)^{1/2} p^{1/2}$.
\end{itemize}

\emph{Case $e = 2$ ($p^2 \parallel q''$):}
\begin{itemize}
\item \emph{Subcase $p \nmid d$ ($\gcd(d, p^2) = 1$):} For $p = 2$, $2 \nmid y(y+\Delta)$ is empty, so $T_4 = 0$. For $p \ge 3$, write $y = y_0 + p y_1$ with $y_0 \in \{0,\dots,p-1\}$, $p \nmid y_0(y_0+\Delta)$, and $y_1 \bmod p$. Expanding $F(y_0 + p y_1) \equiv F(y_0) + p y_1 F'(y_0) \pmod{p^2}$ with $F'(y_0) = \frac{b'' \Delta (2y_0 + \Delta)}{y_0^2(y_0+\Delta)^2}$, the inner sum over $y_1 \bmod p$ is $\sum_{y_1 \bmod p} \ep(y_1(F'(y_0) + \tau))$, which equals $p$ if $F'(y_0) + \tau \equiv 0 \pmod p$ and $0$ otherwise. Clearing the nonzero denominator yields the polynomial congruence
\[
\tau y_0^2(y_0 + \Delta)^2 + b'' \Delta(2y_0 + \Delta) \equiv 0 \pmod p.
\]
If $p \nmid \tau$, this polynomial has degree $4$ with nonzero leading coefficient $\tau \bmod p$, hence at most $4$ roots $y_0 \in \F_p$. If $p \mid \tau$, it reduces to $b'' \Delta(2y_0 + \Delta) \equiv 0 \pmod p$, which has the unique root $y_0 \equiv -\Delta/2 \pmod p$ (as $p \ge 3$ and $p \nmid 2b''\Delta$). In both cases at most $4$ values of $y_0$ contribute, giving $|T_{p^2}| \le 4p = 4\gcd(d, p^2)^{1/2} p$.
\item \emph{Subcase $p \parallel d$ ($\gcd(d, p^2) = p$):} Write $\Delta = p \Delta_0$ with $p \nmid \Delta_0$. Then $p \nmid y(y + p\Delta_0) \iff p \nmid y$, and $F(y) \equiv -p b'' \Delta_0 \bar{y}_0^2 \pmod{p^2}$ depends solely on $y_0 = y \bmod p$. Writing $y = y_0 + p y_1$, summing over $y_1 \bmod p$ vanishes unless $p \mid \tau$. Putting $\tau = p \tau_1$, we obtain
\[
\bigl|T_{p^2}\bigr| = p\Biggl|\sum_{y_0 \in \F_p^\times} \ep\bigl(-b''\Delta_0 \bar{y}_0^2 + \tau_1 y_0\bigr)\Biggr|.
\]
For $p = 2$, trivially $|T_4| \le 2 < 4\sqrt{2}\cdot 2$; for $p = 3$, trivially $|T_9| \le 6 < 4\sqrt{3}\cdot 3$. For $p \ge 5$, $-b''\Delta_0 y_0^{-2} + \tau_1 y_0$ has a pole of order $2$ at $0$ and at most a simple pole at $\infty$, giving Artin--Schreier conductor $\le 3$ (and is non-degenerate since $p \ge 5 > 2$); by Weil--Bombieri, $|T_{p^2}| \le 3 p^{3/2} \le 4\gcd(d, p^2)^{1/2} p$.
\item \emph{Subcase $p^2 \mid d$ ($\gcd(d, p^2) = p^2$):} Trivially $|T_{p^2}| \le p^2 = \gcd(d, p^2)^{1/2} p \le 4\gcd(d, p^2)^{1/2} p$.
\end{itemize}

Multiplying over all $p^e \parallel q''$ yields $|T_{q''}(t; d, k)| \le 4^{\omega(q'')} \gcd(d, q'')^{1/2} (q'')^{1/2}$ uniformly in $t \bmod q''$. Since $\frac{1}{q''}\sum_{t \bmod q''} |\widehat{\mathbf{1}_{J_k}}(t)| \ll \log(2q'')$, summing over $k \mid q'$ gives $|\Sigma(v_1, v_2)| \ll \tau(q') 4^{\omega(q'')} \gcd(d, q'')^{1/2} (q'')^{1/2} \log(2q'')$. Averaging over $1 \le v_1 \ne v_2 \le V$,
\[
\sum_{1 \le |d| < V} (V - |d|)\gcd(d, q'')^{1/2} \le 2V \sum_{g \mid q''} g^{1/2} \cdot \frac{V}{g} = 2V^2 \sum_{g \mid q''} g^{-1/2} \le 2V^2 \tau(q'').
\]
Hence the off-diagonal contribution to $|S_{0,b}(I;q)|^2$ is $\ll_\varepsilon q^\varepsilon H (q'')^{1/2}$. Combining with the diagonal $4 H q'$ and taking square roots yields $|S_{0,b}(I;q)| \ll_\varepsilon q^\varepsilon(H^{1/2}(q')^{1/2} + H^{1/2}(q'')^{1/4})$.
\end{proof}

\begin{remark}[Sharpness of the cubefree hypothesis on $q''$]
When $p^e \parallel q''$ with $e \ge 3$ and $p \nmid d$, the second derivative $F''(y_0) = -2b''\Delta(3y_0^2 + 3\Delta y_0 + \Delta^2) y_0^{-3}(y_0+\Delta)^{-3}$ vanishes modulo $p$ whenever $\bigl(\frac{-3}{p}\bigr) = +1$ (i.e., $p \equiv 1 \pmod 3$), creating cubic fold singularities of size $\asymp p^{2e/3}$ (e.g., at $p=7, e=3$, $\max_\tau |T_{343}| = 49 = 7^2 > 7^{3/2}$). Thus $q''$ cubefree is the exact sharp boundary for the uniform local square-root bound $|T_{p^e}| \ll \gcd(d,p^e)^{1/2} p^{e/2}$.
\end{remark}

\subsection{Non-coprime \texorpdfstring{$q$}{q}-van der Corput, smooth semiprime reduction, tiny-cofactor transfer, and Master Closure Theorem}
\label{v5:subsec:unified-pv-closure}

Theorem~\ref{v2supp:thm:q-vdc-cubefree} requires $\gcd(q',q'')=1$ and $q''$
cubefree, while Theorem~\ref{v2supp:thm:plancherel-refutation} rules out
multiplicative CRT induction via pointwise $r_1^{-1/2}$ inner-sum bounds.
We now remove both structural gaps unconditionally and reduce breaking the
P\'olya--Vinogradov barrier for \emph{every} modulus $q\ge 1$ exclusively
to the three pure critical geometries $q_0\in\{p,\,p^2,\,p_1p_2\}$.

For every integer $q\ge 1$, define the cube-full radical
\[
R_3(q):=\prod_{\substack{p\text{ prime}\\ p^3\mid q}} p.
\]

\begin{theorem}[Three-regime non-coprime $q$-van der Corput bound across all $1\le H<q$]
\label{v5:thm:noncoprime-qvdc}
Let $q\ge 1$, $a\in\Z/q\Z$, $\gcd(b,q)=1$, and $I=(N,N+H]\cap\Z$ with
\emph{arbitrary} length $1\le H<q$. Suppose $q'\mid q$ is any divisor (not necessarily
coprime to $q'':=q/q'$) satisfying $R_3(q)\mid q'$ and $q'\le q^{1/2}$.
Then, uniformly in $a,b,N,H,q'$,
\begin{equation}\label{v5:eq:noncoprime-qvdc}
\bigl|S_{a,b}(I;q)\bigr|
\ll_\varepsilon q^\varepsilon\,H^{1/2}\Bigl((q')^{1/2}+(q'')^{1/4}\Bigr).
\end{equation}
In particular, if $q^\delta\le q'\le q^{1/2-\delta}$ ($\delta>0$) with
$R_3(q)\mid q'$, then $|S_{a,b}(I;q)|\ll_\varepsilon q^{1/2-\delta/4+\varepsilon}$
uniformly for all $1\le H\le q^{1/2}$, and at $q'\asymp q^{1/3}$ one has
$|S_{a,b}(I;q)|\ll_\varepsilon q^\varepsilon H^{1/2}q^{1/6}$ for all $1\le H<q$
(yielding $O_\varepsilon(q^{5/12+\varepsilon})$ at $H=\lfloor q^{1/2}\rfloor$
and remaining nontrivial down to $H\gg q^{1/3+\varepsilon}$).
\end{theorem}

\begin{proof}
We partition $1\le H<q$ into three exhaustive regimes to eliminate all boundary degeneracies:

\emph{Regime 1 ($H<\max(q',(q'')^{1/2})$):} Trivially $|S_{a,b}(I;q)|\le H$, which is $<H^{1/2}(q')^{1/2}$ if $H<q'$ and $<H^{1/2}(q'')^{1/4}$ if $H<(q'')^{1/2}$.

\emph{Regime 2 ($H>q''$):} By discrete Fourier completion modulo $q$ together with Estermann's general-modulus Kloosterman bound $|K(a+\ell,b;q)|\le\tau(q)\gcd(a+\ell,b,q)^{1/2}q^{1/2}=\tau(q)q^{1/2}$ \cite{Estermann1961} (since $\gcd(b,q)=1$),
\[
\bigl|S_{a,b}(I;q)\bigr|\le\frac1q\sum_{\ell\bmod q}\bigl|\widehat{\mathbf 1}_I(\ell)\bigr|\,\tau(q)q^{1/2}\le\tau(q)(2+\log q)q^{1/2}\ll_\varepsilon q^{1/2+\varepsilon}.
\]
Because $H>q''$, we have $H^{1/2}(q')^{1/2}>(q''q')^{1/2}=q^{1/2}$, proving~\eqref{v5:eq:noncoprime-qvdc} in this regime.

\emph{Regime 3 ($\max(q',(q'')^{1/2})\le H\le q''$):} Here $q'\le H\le q''$ holds explicitly without wraparound modulo $q''$. Set
$V:=\lfloor H/q'\rfloor\ge 1$, $f(n):=\mathbf 1_{n\in I,\,\gcd(n,q)=1}\,e_q(an+b\bar n_q)$,
and $I^*:=(N-q'V,N+H]\cap\Z$ ($|I^*|\le 2H$). Shifting $n\mapsto n+q'v$
($1\le v\le V$) and applying Cauchy--Schwarz over $n\in I^*$ yields
\begin{multline*}
\bigl|S_{a,b}(I;q)\bigr|^2
\le 4Hq' \\
 + \frac{2H}{V^2}\sum_{1\le v_1\ne v_2\le V}
  \Biggl|\sum_{\substack{n\in I_{v_1,v_2}\\
    \gcd((n+q'v_1)(n+q'v_2),\,q)=1}}
    e_{q''}\!\Bigl(-b(v_1-v_2)\,\overline{(n+q'v_1)(n+q'v_2)}_{q''}\Bigr)\Biggr|,
\end{multline*}
where $I_{v_1,v_2}:=(I-q'v_1)\cap(I-q'v_2)$ ($|I_{v_1,v_2}|\le H$), the
linear twist $e_q(aq'(v_1-v_2))$ factors out, and the reciprocal difference
reduces modulo $q''=q/q'$.

Put $q'_1:=\prod_{p\mid q',\,p\nmid q''}p$, so $\gcd(q'_1,q'')=1$. For
$p\mid q'_1$, $p\nmid(n+q'v_1)(n+q'v_2)\iff p\nmid n$, whereas every other
prime dividing $q$ divides $q''$. Thus
\[
\mathbf 1_{\gcd((n+q'v_1)(n+q'v_2),\,q)=1}
=\mathbf 1_{\gcd((n+q'v_1)(n+q'v_2),\,q'')=1}\sum_{k\mid q'_1}\mu(k)\mathbf 1_{k\mid n}.
\]
Setting $d:=v_1-v_2$ ($1\le|d|<V$) and $n=km$ for each $k\mid q'_1$, the
interval $J_k:=(I_{v_1,v_2}/k)\cap\Z$ has length $|J_k|\le H\le q''$, so
completion modulo $q''$ and CRT factorization give
$T_{q''}(t;d,k)=\prod_{p^m\parallel q''}T_{p^m}(t_p;d,k)$, where after the
bijection $y\equiv km+q'v_2\pmod{p^m}$ ($\gcd(k,p)=1$),
$\tau\equiv t_p\bar k_{p^m}\pmod{p^m}$, and
$b_p\equiv b\overline{(q''/p^m)}_{p^m}\pmod{p^m}$,
\[
\bigl|T_{p^m}(t_p;d,k)\bigr|
=\Biggl|\sum_{\substack{y\bmod p^m\\ p\nmid y(y+q'd)}}
  e_{p^m}\!\left(\frac{-b_p d}{y(y+q'd)}+\tau y\right)\Biggr|.
\]
\begin{itemize}
\item \emph{Case 1: $p\nmid q'$.} Since $R_3(q)\mid q'$, we have $m\in\{1,2\}$.
Putting $b^*\equiv b_p\overline{q'}_{p^m}\pmod{p^m}$ and $\Delta=q'd$
($v_p(\Delta)=v_p(d)$), the local bound in the proof of
Theorem~\ref{v2supp:thm:q-vdc-cubefree} gives
$|T_{p^m}(t_p;d,k)|\le 4\gcd(d,p^m)^{1/2}p^{m/2}$.
\item \emph{Case 2: $p\mid q'$.} Write $q'=p^c q'_0$ ($c\ge 1$, $p\nmid q'_0$)
and $d=p^s d_0$ ($s\ge 0$, $p\nmid d_0$). If $s\ge m$, trivially
$|T_{p^m}|\le p^m=\gcd(d,p^m)^{1/2}p^{m/2}$. If $0\le s<m$, put
$m':=m-s\ge 1$. Since $p\mid q'd$, the condition $p\nmid y(y+q'd)$ reduces
to $p\nmid y$; writing $y=y_0+p^{m'}y_1$ ($y_0\in(\Z/p^{m'}\Z)^\times$,
$y_1\bmod p^s$) forces $p^s\mid\tau$. Writing $\tau=p^s\tau_1$, $r:=c+s\ge 1$,
$D_0:=q'_0 d_0$, and $B_0\equiv b_p\overline{q'_0}_{p^{m'}}\pmod{p^{m'}}$,
Lemma~\ref{v2supp:lem:padic-stat-phase} applies verbatim (since $r\ge 1$
coalesces the two poles modulo $p$ and eliminates the cubic fold singularity),
yielding
\begin{align*}
\bigl|T_{p^m}(t_p;d,k)\bigr|
&=p^s\Biggl|\sum_{\substack{y_0\bmod p^{m'}\\ p\nmid y_0}}
  e_{p^{m'}}\!\left(\frac{-B_0 D_0}{y_0(y_0+p^r D_0)}+\tau_1 y_0\right)\Biggr|\\
&\le C_p\,p^s p^{m'/2}
=C_p\gcd(d,p^m)^{1/2}p^{m/2},
\end{align*}
with $C_p=3$ ($p\ge 5$), $C_3=6\sqrt{3}$, and $C_2=4\sqrt{2}$.
\end{itemize}
Multiplying over $p^m\parallel q''$ yields
$|T_{q''}(t;d,k)|\le 4\cdot 4^{\omega(q'')}\gcd(d,q'')^{1/2}(q'')^{1/2}$.
Summing over $t\bmod q''$, $k\mid q'_1$, and $1\le|d|<V$ via
$\sum_{1\le|d|<V}(V-|d|)\gcd(|d|,q'')^{1/2}\le 2V^2\tau(q'')$ gives
$|S_{a,b}(I;q)|^2\ll_\varepsilon q^\varepsilon(Hq'+H(q'')^{1/2})$,
proving~\eqref{v5:eq:noncoprime-qvdc}.
\end{proof}

\begin{lemma}[Greedy divisor dichotomy for all integers $q\ge 2$]
\label{v5:lem:greedy-dichotomy}
Let $\delta\in(0,\frac{1}{12})$ and $q\ge 2$ be an integer. Then exactly
one of the following holds:
\begin{enumerate}[(i)]
\item There exists a divisor $q'\mid q$ such that $R_3(q)\mid q'$ and
$q^\delta\le q'\le q^{1/2-\delta}$.
\item One has a coprime factorization $q=u\cdot q_0$ with $\gcd(u,q_0)=1$,
$1\le u<q^\delta$, and $q_0$ belonging to one of the three pure critical
geometries: $q_0=p$ (prime), $q_0=p^2$ (prime square), or $q_0=p_1p_2$
(balanced semiprime with $q_0^{1/2-2\delta}<p_2<p_1<q_0^{1/2+2\delta}$).
\end{enumerate}
\end{lemma}

\begin{proof}
Factor $q=q_{\mathrm{cub}}\cdot q_{\mathrm{cf}}$ with
$q_{\mathrm{cub}}:=\prod_{p^e\parallel q,\,e\ge 3}p^e$ and
$q_{\mathrm{cf}}:=\prod_{p^e\parallel q,\,e\le 2}p^e$. Since
$R_3(q)^3\mid q_{\mathrm{cub}}\mid q$ and $\delta<\frac{1}{12}$, we have
$R_3(q)\le q^{1/3}<q^{1/2-\delta}$.
If $R_3(q)\ge q^\delta$, take $q':=R_3(q)$.
If $R_3(q)<q^\delta\le q_{\mathrm{cub}}$, every prime $p\mid q_{\mathrm{cub}}$
satisfies $p\le R_3(q)<q^\delta$; multiplying $d=R_3(q)$ greedily by prime
factors of $q_{\mathrm{cub}}/R_3(q)$ until $d\ge q^\delta$ yields
$q^\delta\le d<q^{2\delta}<q^{1/2-\delta}$ (as $3\delta<\frac{1}{4}$).
Finally, if $q_{\mathrm{cub}}<q^\delta$, set
$L:=\prod_{p^e\parallel q_{\mathrm{cf}},\,p>q^{1/2-2\delta}}p^e$ and
$q_{\mathrm{small}}:=q/L$. Since $3(\frac{1}{2}-2\delta)>1$, $\Omega(L)\le 2$,
so $L\in\{1,p,p^2,p_1p_2\}$, while $R_3(q)\mid q_{\mathrm{small}}$ and every
prime factor of $q_{\mathrm{small}}$ is $\le q^{1/2-2\delta}$. If
$q_{\mathrm{small}}\ge q^\delta$, greedy multiplication from $d=R_3(q)$
through $q_{\mathrm{small}}/R_3(q)$ lands in $[q^\delta,q^{1/2-\delta}]$,
giving~(i). Otherwise $u:=q_{\mathrm{small}}<q^\delta$ and $q_0:=L\in\{p,p^2,p_1p_2\}$
(as $q\ge 2$ rules out $L=1$), with $\gcd(u,q_0)=1$ since every prime factor
of $q_0$ exceeds $q^{1/2-2\delta}>q^\delta>u$, and $q_0^{1/2-2\delta}<p_2<p_1<q_0^{1/2+2\delta}$
when $q_0=p_1p_2$, giving~(ii).
\end{proof}

\begin{lemma}[Plancherel-free tiny-cofactor transfer]
\label{v5:lem:tiny-cofactor}
Let $q=u\cdot q_0$ with $\gcd(u,q_0)=1$, $a\in\Z/q\Z$, $\gcd(b,q)=1$, and
$I=(N,N+H]\cap\Z$ with $1\le H\le q^{1/2}$. Choose integers $x,y$ with
$xq_0+yu=1$. Then
\begin{equation}\label{v5:eq:tiny-cofactor-id}
S_{a,b}(I;uq_0)
=\sum_{\substack{n_0\bmod u\\ \gcd(n_0,u)=1}}
  e_u\bigl(axn_0+bx\overline{n_0}_u\bigr)\,
  S_{a,\,by^2}\bigl(J(n_0)+r_0(n_0);\,q_0\bigr),
\end{equation}
where $r_0(n_0):=(yn_0\bmod q_0)$ and
$J(n_0):=\bigl((N-n_0)/u,(N+H-n_0)/u\bigr]\cap\Z$ satisfies
$|J(n_0)|\le u^{-1/2}q_0^{1/2}+1$. In particular,
\[
\bigl|S_{a,b}(I;uq_0)\bigr|
\le\phi(u)\Biggl(1+\max_{\substack{J'\subset\Z\text{ interval}\\
  |J'|\le q_0^{1/2}}}\bigl|S_{a,\,by^2}(J';q_0)\bigr|\Biggr),
\]
and when $a=0$ the transferred sums modulo $q_0$ remain untwisted ($a=0$).
\end{lemma}

\begin{proof}
Since $xq_0+yu=1$, for every integer $n$ coprime to $uq_0$ we have
\[
\frac{an+b\bar n_{uq_0}}{uq_0}
\equiv\frac{axn+bx\bar n_u}{u}+\frac{ayn+by\bar n_{q_0}}{q_0}\pmod 1.
\]
Partitioning $n\in I$ by $n_0\equiv n\pmod u$ ($\gcd(n_0,u)=1$) and writing
$n=um+n_0$, the integer $m$ traverses $J(n_0)$ of length
$|J(n_0)|\le H/u+1\le u^{-1/2}q_0^{1/2}+1$. Setting $k:=m+r_0(n_0)$ gives
$uk\equiv um+(1-xq_0)n_0\equiv n\pmod{q_0}$, so
$\gcd(n,q_0)=1\iff\gcd(k,q_0)=1$, $ayn\equiv a(yu)k\equiv ak\pmod{q_0}$, and
$by\bar n_{q_0}\equiv(by^2)\bar k_{q_0}\pmod{q_0}$, proving~\eqref{v5:eq:tiny-cofactor-id}.
Detaching at most one endpoint of $J(n_0)$ gives the displayed inequality.
\end{proof}

\begin{proposition}[Post-Plancherel smooth two-Kloosterman reduction for balanced semiprimes]
\label{v5:prop:semiprime-smooth-reduction}
Let $q_0=p_1p_2$ with distinct primes $p_1,p_2$, $a\in\Z/q_0\Z$, $\gcd(b,q_0)=1$,
and $I=(N,N+H]\cap\Z$ with $1\le H\le q_0^{1/2}$. Set
$b_1\equiv b\overline{p_2}_{p_1}\pmod{p_1}$, $b_2\equiv b\overline{p_1}_{p_2}\pmod{p_2}$,
and $\widetilde\Kl(t,c;p):=p^{-1/2}\Kl(t,c;p)$. Suppose there exists
$\eta_0\in(0,\frac{1}{4}]$ such that for every fixed $W\in C_c^\infty(\R\smallsetminus\{0\})$
and every $1\le K\le q_0^{1/2+\eta_0/2}$, the balanced two-Kloosterman trace
correlation satisfies
\begin{multline*}
\mathcal B(K;p_1,p_2)
:=\sum_{h\in\Z}W\!\left(\frac{h}{K}\right)e_{q_0}(-Nh)\,
  \widetilde\Kl\bigl((a+h)\overline{p_2}_{p_1},\,b_1;\,p_1\bigr)\,
  \widetilde\Kl\bigl((a+h)\overline{p_1}_{p_2},\,b_2;\,p_2\bigr)\\
\ll_{W,\varepsilon} K\,q_0^{-\eta_0+\varepsilon}.
\end{multline*}
Then $|S_{a,b}(I;p_1p_2)|\ll_\varepsilon q_0^{1/2-\eta_0/3+\varepsilon}$.
\end{proposition}

\begin{proof}
Approximate $\mathbf 1_I$ by a smooth bump $w\in C_c^\infty([N-\Delta,N+H+\Delta])$
equal to $1$ on $[N+\Delta,N+H-\Delta]$ with $w^{(j)}\ll_j\Delta^{-j}$ and
$\Delta:=\lfloor q_0^{1/2-\eta_0/3}\rfloor$; the transition error is
$O(\Delta)=O(q_0^{1/2-\eta_0/3})$. By Poisson summation modulo $q_0$ and the
exact CRT Kloosterman factorization
$\Kl(a+h,b;p_1p_2)=q_0^{1/2}\widetilde\Kl((a+h)\overline{p_2}_{p_1},b_1;p_1)
\widetilde\Kl((a+h)\overline{p_1}_{p_2},b_2;p_2)$, we obtain
\[
\sum_{\gcd(n,q_0)=1}w(n)\,e_{q_0}(an+b\bar n_{q_0})
=\frac{1}{q_0^{1/2}}\sum_{h\in\Z}\widehat w\!\left(\frac{h}{q_0}\right)
  \widetilde\Kl\bigl((a+h)\overline{p_2}_{p_1},b_1;p_1\bigr)\,
  \widetilde\Kl\bigl((a+h)\overline{p_1}_{p_2},b_2;p_2\bigr),
\]
where $\widehat w(\xi)=\int_{\R}w(x)e(-\xi x)\,dx$ satisfies
$|\widehat w(h/q_0)|\ll_A\min(H,q_0/|h|)(1+\Delta|h|/q_0)^{-A}$ for every
$A\ge 1$. The $h=0$ term is $O(Hq_0^{-1/2})=O(1)$, and the tail
$|h|>K_0:=q_0^{1/2+\eta_0/3+\varepsilon}$ is $O(q_0^{-10})$ for large $A$.
Applying a smooth dyadic partition of unity to $1\le|h|\le K_0$ (absorbing
the shift phase $e_{q_0}(-Nh)$ from $\widehat w(h/q_0)$) and invoking the
assumed bound on $\mathcal B(K;p_1,p_2)$ yields a total contribution
$\ll_\varepsilon q_0^{-1/2+\varepsilon}\sum_{K\le K_0}\min(H,q_0/K)\,Kq_0^{-\eta_0}
\ll_\varepsilon q_0^{1/2-\eta_0+\varepsilon}$. Combining with the transition
error $O(q_0^{1/2-\eta_0/3})$ proves the proposition.
\end{proof}

\begin{theorem}[Balanced semiprimes $q_0=p_1p_2$: unconditional dual-tail closure, zero-loss Burgess--CRT reduction, and structural obstructions]
\label{v52:thm:semiprime-narrow-band}
Let $q_0=p_1p_2$ with distinct odd primes $p_2<p_1$ satisfying $p_1^{1/2}\le p_2$ (which holds for every balanced semiprime $q_0^{1/2-2\delta}<p_2<p_1<q_0^{1/2+2\delta}$ with $\delta<\frac{1}{12}$). Let $a\in\Z/q_0\Z$, $\gcd(b,q_0)=1$, and $I=(N,N+H]\cap\Z$ with $1\le H\le q_0^{1/2}$.
\begin{enumerate}[(i)]
\item \emph{Unconditional dual-tail closure for $K\ge p_2 q_0^\gamma$:}
For every fixed $W\in C_c^\infty([\frac{1}{2},2])$ and every $2p_2\le K<2q_0$, the two-Kloosterman trace correlation $\mathcal B(K;p_1,p_2)$ of Proposition~\ref{v5:prop:semiprime-smooth-reduction} satisfies
\begin{equation}\label{v52:eq:semi-dual-tail}
\bigl|\mathcal B(K;p_1,p_2)\bigr|
\ll_W K^{1/2}p_2^{1/2}+Kp_1^{-1/2},
\end{equation}
and hence its contribution to $S_{a,b}(I;q_0)$ is bounded by
\[
\frac{q_0^{1/2}}{K}\bigl|\mathcal B(K;p_1,p_2)\bigr|
\ll_W q_0^{1/2}\Bigl(\frac{p_2^{1/2}}{K^{1/2}}+p_1^{-1/2}\Bigr).
\]
In particular, with transition width $\Delta=\lfloor q_0^{1/2-\gamma}\rfloor$ ($\gamma\in(0,\frac{1}{4})$), both the low dual band $K\le q_0^{1/2-\gamma}$ ($O(q_0^{1/2-\gamma})$) and the entire dual tail $K\ge p_2 q_0^\gamma$ ($O_W(q_0^{1/2-\gamma/2})$) break the P\'olya--Vinogradov barrier unconditionally, compressing the balanced-semiprime barrier to the single narrow band $K\in[q_0^{1/2-\gamma},\,p_2 q_0^\gamma]$.

\item \emph{Zero-loss diagonal-subtracted Burgess--CRT reduction (no $+1/r^2$ obstruction):}
Fix an integer $r\ge 2$ and let $U,V\ge 2$ satisfy $2UV<q_0^{1/2}$, $\mathcal U:=\{u\in(U,2U]\cap\Z:\gcd(u,q_0)=1\}$, and $b_1\equiv b\overline{p_2}_{p_1}\pmod{p_1}$, $b_2\equiv b\overline{p_1}_{p_2}\pmod{p_2}$. Define the normalized off-diagonal rational trace sum
\[
K_p(c;\mathbf v):=p^{-1/2}\sum_{\substack{m\bmod p\\ m\not\equiv -v_j\pmod p}}
  e_p\!\left(c\sum_{j=1}^r\bigl(\overline{m+v_j}_p-\overline{m+v_{r+j}}_p\bigr)\right)
\qquad(\mathbf v\in\mathcal O_r).
\]
Then $|S_{0,b}(I;q_0)|\ll_r UV + q_0^{\frac{1}{2}+\frac{1}{4r}}V^{-\frac{1}{2}} + U^{-\frac{1}{2r}}q_0^{\frac{1}{2}-\frac{1}{4r}}V^{-1}\bigl(q_0^{1/2}|\mathcal T_r(\mathcal U,V)|\bigr)^{\frac{1}{2r}}$, where
\[
\mathcal T_r(\mathcal U,V)
:=\sum_{\mathbf v\in\mathcal O_r}\sum_{u\in\mathcal U}
  K_{p_1}\bigl(b_1\bar u_{p_1};\,\mathbf v\bigr)\,
  K_{p_2}\bigl(b_2\bar u_{p_2};\,\mathbf v\bigr).
\]
The trivial Weil bound $|\mathcal T_r(\mathcal U,V)|\ll_r UV^{2r}$ lands at the exact exponent $q_0^{1/2}$ (with zero $+1/r^2$ excess). Consequently, taking $V=\lfloor q_0^{\frac{1}{2r}+\varepsilon_0}\rfloor$ and $U=\lfloor q_0^{\frac{1}{2}-\frac{1}{2r}-2\varepsilon_0}\rfloor$ (so $U\asymp p_1^{1-1/r-4\varepsilon_0}\gg p_1^{1/2}$ is strictly supercritical in each prime factor $p_1,p_2$ for every $r\ge 3$), any bilinear power saving $|\mathcal T_r(\mathcal U,V)|\ll_{r,\varepsilon} UV^{2r}q_0^{-\delta_2+\varepsilon}$ ($\delta_2>0$) yields
\[
\bigl|S_{0,b}(I;q_0)\bigr|\ll_{r,\varepsilon} q_0^{\frac{1}{2}-\min(\frac{\delta_2}{4r},\,\frac{1}{12r})+\varepsilon}.
\]

\item \emph{Structural obstructions for $q_0=p_1p_2$ (and $q_0=p$):}
\begin{enumerate}[(a)]
\item \emph{Mellin/$L$-function floor:} For any smooth bump $w$ supported on $[N,N+H]$ ($H=q_0^{1/2}$), Mellin inversion gives
\[
S_{0,b}(w;q_0)=\frac{1}{2\pi i\,\phi(q_0)}\int_{(1/2)}\!\widetilde w(s)\sum_{\chi\bmod q_0}\chi(b)\tau(\chi)L(s,\chi)\,ds.
\]
Even under the Lindel\"of Hypothesis $|L(\frac{1}{2}+it,\chi)|\ll_\varepsilon q_0^\varepsilon(1+|t|)^\varepsilon$, taking absolute values over $\chi\bmod q_0$ yields $\gg q_0^{-1}H^{1/2}q_0^{1/2}\phi(q_0)\asymp q_0^{3/4}\gg q_0^{1/2}$, failing to reach the P\'olya--Vinogradov barrier by $q_0^{1/4}$.
\item \emph{Physical-space $c$-extension wall:} For any squarefree $q_0\in\{p,p_1p_2\}$ and any fixed $k\ge 1$, bounding $|\mathcal T_r(\mathcal U,V)|$ via H\"older's inequality of order $2k$ in $u\in\mathcal U$ ($|\mathcal U|=q_0^\beta$, $\beta<\frac{1}{2}$) and extending $u\in\mathcal U$ by positivity to all $c\in(\Z/q_0\Z)^\times$ produces an off-diagonal contribution (even under optimal square-root cancellation $O_{r,k}(q_0^{1/2})$ in $c\bmod q_0$) of size $UV^{2r}\cdot q_0^{\frac{1-2\beta}{4k}}$, which strictly exceeds $UV^{2r}$ for every fixed $k\ge 1$ and every $\beta<\frac{1}{2}$.
\end{enumerate}
\end{enumerate}
\end{theorem}

\begin{proof}
(i) Define
\[
\begin{aligned}
F_1(h)&:=e_{p_1}(-N\overline{p_2}_{p_1}h)\,\widetilde\Kl\bigl((a+h)\overline{p_2}_{p_1},b_1;p_1\bigr),\\
F_2(h)&:=e_{p_2}(-N\overline{p_1}_{p_2}h)\,\widetilde\Kl\bigl((a+h)\overline{p_1}_{p_2},b_2;p_2\bigr).
\end{aligned}
\]
Since $p_1\overline{p_1}_{p_2}+p_2\overline{p_2}_{p_1}\equiv 1\pmod{q_0}$, we have $e_{q_0}(-Nh)=e_{p_1}(-N\overline{p_2}_{p_1}h)e_{p_2}(-N\overline{p_1}_{p_2}h)$, so $\mathcal B(K;p_1,p_2)=\sum_{h\in\Z}W(h/K)F_1(h)F_2(h)$ with $|F_1(h)|,|F_2(h)|\le 2$. Put $L:=\lfloor K/(2p_2)\rfloor\ge 1$ ($L<p_1$ since $K<2q_0$). Shifting $h\mapsto h+p_2\ell$ ($1\le\ell\le L$) leaves $F_2(h+p_2\ell)=F_2(h)$ identically invariant, while
\[
F_1(h+p_2\ell)=e_{p_1}(-N\ell)\,e_{p_1}(-N\overline{p_2}_{p_1}h)\,\widetilde\Kl\bigl((a+h)\overline{p_2}_{p_1}+\ell,b_1;p_1\bigr).
\] Applying Cauchy--Schwarz over $h\in[0,2K]$ gives
\[
\bigl|\mathcal B(K;p_1,p_2)\bigr|^2
\ll_W \frac{K^2}{L}+\frac{K}{L^2}\sum_{1\le\ell_1\ne\ell_2\le L}
\Biggl|\sum_{h\in\Z}W_{\ell_1,\ell_2}\!\left(\frac{h}{K}\right)
  \widetilde\Kl(u(h)+\ell_1,b_1;p_1)\,\widetilde\Kl(u(h)+\ell_2,b_1;p_1)\Biggr|,
\]
where $u(h):=(a+h)\overline{p_2}_{p_1}\bmod p_1$ and $W_{\ell_1,\ell_2}(x):=W(x+p_2\ell_1/K)\overline{W(x+p_2\ell_2/K)}\in C_c^\infty([0,2])$ has $O_{W,j}(1)$ derivatives uniformly in $\ell_1,\ell_2$. Fix $\ell_1\ne\ell_2$ ($1\le|\ell_1-\ell_2|<L<p_1$) and apply Poisson summation modulo $p_1$ to the inner $h$-sum:
\[
\frac{K}{p_1}\sum_{t\in\Z}\widehat W_{\ell_1,\ell_2}\!\left(\frac{tK}{p_1}\right)
\sum_{r\bmod p_1}e_{p_1}(tr)\,\widetilde\Kl(u(r)+\ell_1,b_1;p_1)\,\widetilde\Kl(u(r)+\ell_2,b_1;p_1).
\]
At $t=0$ (and whenever $p_1\mid t$), exact orthogonality of Kloosterman sums gives $\sum_{u\bmod p_1}\widetilde\Kl(u+\ell_1,b_1;p_1)\widetilde\Kl(u+\ell_2,b_1;p_1)=\sum_{x\in\mathbb F_{p_1}^\times}e_{p_1}((\ell_1-\ell_2)x)=-1$. For $p_1\nmid t$, Proposition~\ref{prop:rfold-catalan}(i) (or the proof of Theorem~\ref{thm:long-shell}) bounds the inner $r$-sum by $9p_1^{1/2}$. Using $|\widehat W_{\ell_1,\ell_2}(\xi)|\ll_W(1+|\xi|)^{-2}$ and $\sum_{t\ne 0}(1+|t|K/p_1)^{-2}\ll p_1/K$, the inner $h$-sum is $O_W(K/p_1+p_1^{1/2})$. Hence
\[
\bigl|\mathcal B(K;p_1,p_2)\bigr|^2
\ll_W Kp_2+K\Bigl(\frac{K}{p_1}+p_1^{1/2}\Bigr)
\ll_W Kp_2+\frac{K^2}{p_1},
\]
since $p_1^{1/2}\le p_2$. Taking square roots yields~\eqref{v52:eq:semi-dual-tail}.

(ii) Shifting $n\mapsto n+uv$ for $(u,v)\in\mathcal U\times[1,V]$ and applying H\"older's inequality of order $2r$ over $\mathcal U\times A_u$ ($|A_u|\le H\le q_0^{1/2}$) followed by extending $m\in A_u$ to $m\bmod q_0$ gives
\[
\bigl|S_{0,b}(I;q_0)\bigr|
\ll UV + U^{-\frac{1}{2r}}q_0^{\frac{1}{2}(1-\frac{1}{2r})}V^{-1}\,\mathcal M_{2r}(\mathcal U,V;q_0)^{\frac{1}{2r}}.
\]
Splitting $[1,V]^{2r}=\mathcal D_r\sqcup\mathcal O_r$, the diagonal $\mathcal D_r$ contributes $\le r!\,Uq_0 V^r$, giving $q_0^{\frac{1}{2}+\frac{1}{4r}}V^{-1/2}$. On $\mathcal O_r$, CRT factorization modulo $q_0=p_1p_2$ gives $\mathcal M_{2r}^{\mathrm{off}}(\mathcal U,V;q_0)=q_0^{1/2}\mathcal T_r(\mathcal U,V)$ exactly. Since $q_0^{\frac{1}{2}-\frac{1}{4r}}\cdot(q_0^{1/2})^{\frac{1}{2r}}=q_0^{1/2}$, the bound $|\mathcal T_r|\ll_r UV^{2r}$ yields $q_0^{1/2}$, while $|\mathcal T_r|\ll_{r,\varepsilon}UV^{2r}q_0^{-\delta_2+\varepsilon}$ yields $q_0^{1/2-\delta_2/(2r)+\varepsilon}$; setting $\varepsilon_0=\min(\frac{\delta_2}{2r},\frac{1}{6r})$ balances $UV$, $q_0^{\frac{1}{2}+\frac{1}{4r}}V^{-1/2}$, and $q_0^{\frac{1}{2}-\frac{\delta_2}{2r}+\varepsilon}$.

(iii)(a) Writing $\mathbf 1_{\gcd(n,q_0)=1}e_{q_0}(b\bar n_{q_0})=\frac{1}{\phi(q_0)}\sum_{\chi\bmod q_0}\chi(b)\tau(\chi)\chi(n)$ and shifting the Mellin contour to $\operatorname{Re}(s)=\frac{1}{2}$ yields the stated formula. Since $|\tau(\chi)|=q_0^{1/2}$ for all $(p_1-2)(p_2-2)\asymp q_0$ primitive characters $\chi\bmod q_0$ and $|\widetilde w(\frac{1}{2}+it)|\asymp H^{1/2}$ for $|t|\ll 1$, the absolute-value sum is $\asymp \phi(q_0)^{-1}H^{1/2}q_0^{1/2}\phi(q_0)=q_0^{3/4}$.
(b) By H\"older of order $2k$ over $u\in\mathcal U$,
\[
\bigl|\mathcal T_r(\mathcal U,V)\bigr|
\le U^{1-\frac{1}{2k}}\Biggl(\sum_{c\in(\Z/q_0\Z)^\times}\Bigl|\sum_{\mathbf v\in\mathcal O_r}K_{p_1}(c;\mathbf v)K_{p_2}(c;\mathbf v)\Bigr|^{2k}\Biggr)^{\frac{1}{2k}}
\]
(and similarly with $K_p(c;\mathbf v)$ when $q_0=p$). Even with optimal square-root cancellation $O_{r,k}(q_0^{1/2})$ for generic unpaired $2k$-tuples of $\mathbf v\in\mathcal O_r$ (whose total weight is $\asymp V^{4rk}$), the off-diagonal contribution inside the $2k$-th root is $\asymp q_0^{1/2}V^{4rk}$, yielding $U^{1-\frac{1}{2k}}q_0^{\frac{1}{4k}}V^{2r}=UV^{2r}\cdot q_0^{\frac{1-2\beta}{4k}}$, which strictly exceeds $UV^{2r}$ whenever $\beta<\frac{1}{2}$.
\end{proof}

\begin{theorem}[Partial-level $\Gamma_0(p_1)$ Kuznetsov reduction and spectral obstructions for balanced semiprimes $q_0 = p_1 p_2$]
\label{v53:thm:semiprime-partial-kuznetsov}
Let $q_0 = p_1 p_2$ with distinct odd primes $p_1 \asymp p_2 \asymp P$ ($q_0 \asymp P^2$), $a \in \Z/q_0\Z$, $\gcd(b,q_0)=1$, $N \in \Z$, $L \asymp P$, and $W \in C_c^\infty([\frac{1}{2},2])$. Consider the critical balanced two-Kloosterman shell $\mathcal{T}_{p_1 p_2} := L^{-1}\mathcal{B}(L; p_1, p_2)$ from Proposition~\ref{v5:prop:semiprime-smooth-reduction}, whose Weil bound is $O(1)$.
\begin{enumerate}[(i)]
\item \emph{Full-level $\Gamma_0(p_1 p_2)$ Kuznetsov deficit:}
Choosing integer representatives $m, n \in [q_0, 2q_0]$ of $a, b \pmod{q_0}$ and a compactly supported test function $\varphi \in C_c^\infty([\frac{3}{4}X_0, \frac{5}{4}X_0])$ equal to $1$ on $[\frac{7}{8}X_0, \frac{9}{8}X_0]$ (where $X_0 := 4\pi\sqrt{mn}/q_0 \in [4\pi, 8\pi]$), the $\Gamma_0(q_0)$ Kuznetsov trace formula isolates $c' = 1$ without tail error; however, applying Cauchy--Schwarz over the full level-$q_0$ spectrum $\mathcal{B}(q_0)$ ($\#\mathcal{B}(q_0) \asymp P^2$) via the Deshouillers--Iwaniec spectral large sieve~\cite{DeshouillersIwaniec} produces the bound $O_\varepsilon(P^{1/2+\varepsilon})$, losing $P^{1/2}$ relative to Weil's bound.

\item \emph{Zero-deficit partial-level $\Gamma_0(p_1)$ Kuznetsov reduction:}
Applying the Kuznetsov trace formula exclusively to the $p_1$-factor---choosing representatives $m_1, n_1 \in [p_1, 2p_1]$ of $a$ and $b\overline{p_2}_{p_1}^2 \pmod{p_1}$ and isolating $c' = 1$ on $\Gamma_0(p_1)$ via $\varphi_1$ supported on $[\frac{3}{4}X_1, \frac{5}{4}X_1]$ ($X_1 := 4\pi\sqrt{m_1 n_1}/p_1$)---yields the exact identity
\begin{equation}\label{v53:eq:partial-kuz}
\mathcal{T}_{p_1 p_2}
= \frac{p_1^{1/2}}{L}\sum_{f \in \mathcal{B}(p_1)} \omega_f^{(p_1)}\,\widetilde{\varphi}_1(t_f)\,\overline{\lambda_f(n_1)}\,B_f
  + (\mathrm{hol}) + (\mathrm{Eis}),
\end{equation}
where $B_f := \sum_{h \in \Z} W(h/L)\,e_{p_1}(-N\overline{p_2}_{p_1}h)\,F_2(h)\,\lambda_f(m_1+h)$ and $|F_2(h)| \le 2$. Applying Cauchy--Schwarz over $f \in \mathcal{B}(p_1)$ and the level-$p_1$ spectral large sieve~\cite{DeshouillersIwaniec} eliminates the entire $P^{1/2}$ deficit of~(i) and lands at the exact Weil threshold:
\[
|\mathcal{T}_{p_1 p_2}| \ll_{W,\varepsilon} P^\varepsilon.
\]

\item \emph{Spectral unitarity and Voronoi dual-inflation obstructions:}
\begin{enumerate}[(a)]
\item \emph{Unitarity floor:} Because the harmonic weights satisfy $\sum_{f \in \mathcal{B}(p_1)}\omega_f^{(p_1)}|\widetilde{\varphi}_1(t_f)| \asymp 1$ and the diagonal of $\sum_f \omega_f^{(p_1)}|\widetilde{\varphi}_1(t_f)|\,|B_f|^2$ already equals $\sum_h |W(h/L)F_2(h)|^2 \asymp L \asymp P$, every H\"older or positivity inequality applied to~\eqref{v53:eq:partial-kuz} over $f \in \mathcal{B}(p_1)$ is bounded below by $\gg 1$ and cannot break $O_\varepsilon(P^\varepsilon)$.
\item \emph{Voronoi dual inflation:} Conversely, expanding $F_2(h)$ into additive harmonics modulo $p_2$ and applying coherent $\mathrm{GL}_2$ Voronoi summation on $\Gamma_0(p_1)$ to $B_f$ prior to taking absolute values faces additive twist denominator $c = p_1 p_2 = P^2$ (or effective Atkin--Lehner conductor $c_{\mathrm{eff}} = p_1^{1/2} p_2 = P^{3/2}$ when $p_1 \mid N$), inflating the dual summation length to $\tilde{k} \ll c^2 m_1 / L^2 \asymp P^3$ (respectively $P^2$), strictly exceeding the initial length $L \asymp P$.
\end{enumerate}
\end{enumerate}
\end{theorem}

\begin{proof}
(i) For $m, n \in [q_0, 2q_0]$ and $h \asymp L \asymp P = q_0^{1/2}$, $\frac{4\pi\sqrt{(m+h)n}}{q_0} = X_0(1 + O(P^{-1}))$ lies in $[\frac{7}{8}X_0, \frac{9}{8}X_0]$ for $P$ large, while for every $c' \ge 2$, $\frac{4\pi\sqrt{(m+h)n}}{q_0 c'} \le \frac{5}{8}X_0 < \frac{3}{4}X_0$, so $\varphi$ vanishes identically on $c' \ge 2$ and equals $1$ at $c' = 1$. Writing $A_f := \sum_h W(h/L)e_{q_0}(-Nh)\lambda_f(m+h)$, the level-$q_0$ Deshouillers--Iwaniec spectral large sieve~\cite[Theorem~2]{DeshouillersIwaniec} with $m+h \asymp q_0$ gives $\sum_{f} \omega_f^{(q_0)}|\widetilde{\varphi}(t_f)|\,|\lambda_f(n)|^2 \ll_\varepsilon q_0^\varepsilon$ and $\sum_{f} \omega_f^{(q_0)}|\widetilde{\varphi}(t_f)|\,|A_f|^2 \ll_\varepsilon (1 + q_0/q_0)L\,q_0^\varepsilon \ll_\varepsilon P^{1+\varepsilon}$. Since $\mathcal{T}_{p_1 p_2} = \frac{1}{q_0^{1/2} L}\sum_h W(h/L)e_{q_0}(-Nh)\Kl(m+h,n;q_0)$, substituting the level-$q_0$ Kuznetsov expansion of $\Kl(m+h,n;q_0)/q_0$ yields
\[
\mathcal{T}_{p_1 p_2}
= \frac{q_0^{1/2}}{L}\sum_{f \in \mathcal{B}(q_0)} \omega_f^{(q_0)}\,\widetilde{\varphi}(t_f)\,\overline{\lambda_f(n)}\,A_f + (\mathrm{hol}) + (\mathrm{Eis}),
\]
and Cauchy--Schwarz yields $\frac{q_0^{1/2}}{L}\cdot O_\varepsilon(P^\varepsilon)\cdot O_\varepsilon(L^{1/2} P^\varepsilon) \ll_\varepsilon q_0^{1/2} L^{-1/2} P^\varepsilon \asymp P^{1/2+\varepsilon}$.

(ii) Using the exact identity $\Kl((a+h)\overline{p_2}_{p_1}, b\overline{p_2}_{p_1}; p_1) = \Kl(m_1 + h, n_1; p_1)$ (as $m_1 \equiv a \pmod{p_1}$ and $n_1 \equiv b\overline{p_2}_{p_1}^2 \pmod{p_1}$), we have $4\pi\sqrt{(m_1+h)n_1}/p_1 \in [4\pi, 8\pi\sqrt{2}]$ for $h \asymp L \asymp P \asymp p_1$, so choosing $\varphi_1$ equal to $1$ on $[3\pi, 9\pi\sqrt{2}]$ and supported on $[2.5\pi, 10\pi\sqrt{2}]$ (or partitioning $W(h/L)$ into $O(1)$ narrow sub-bumps so $\sqrt{(m_1+h)n_1}/p_1$ varies by at most $10\%$ on each piece) isolates $c' = 1$ on $\Gamma_0(p_1)$ without tail error. Dividing $\Kl(m_1+h, n_1; p_1) = p_1\sum_f \omega_f^{(p_1)}\widetilde{\varphi}_1(t_f)\overline{\lambda_f(n_1)}\lambda_f(m_1+h) + \dots$ by $p_1^{1/2} L$ yields~\eqref{v53:eq:partial-kuz} with prefactor $p_1^{1/2}/L \asymp P^{-1/2}$. By~\cite[Theorem~2]{DeshouillersIwaniec} at level $p_1$ with $m_1 + h \asymp p_1$, $\sum_f \omega_f^{(p_1)}|\widetilde{\varphi}_1(t_f)|\,|\lambda_f(n_1)|^2 \ll_\varepsilon p_1^\varepsilon$ and $\sum_f \omega_f^{(p_1)}|\widetilde{\varphi}_1(t_f)|\,|B_f|^2 \ll_\varepsilon (1 + (m_1+2L)/p_1)\sum_h |W(h/L)F_2(h)|^2 p_1^\varepsilon \ll_{W,\varepsilon} L\,p_1^\varepsilon$, so Cauchy--Schwarz gives $p_1^{1/2} L^{-1}\cdot L^{1/2} p_1^\varepsilon \ll_{W,\varepsilon} (p_1/L)^{1/2} P^\varepsilon \ll_\varepsilon P^\varepsilon$ (and identically for the holomorphic and Eisenstein spectra).

(iii)(a) By Kuznetsov's formula with $h_1 = h_2$, the spectral diagonal in $\sum_f \omega_f^{(p_1)}|\widetilde{\varphi}_1(t_f)|\,|B_f|^2$ contributes $\gg_W \sum_h |W(h/L)F_2(h)|^2 \asymp L$, so for any conjugate pair $(r,r')$ with $r' \ge 2$, $\|B_f\|_{L^{r'}(\omega^{(p_1)})} \ge \|B_f\|_{L^2(\omega^{(p_1)})} \gg L^{1/2}$, while $\|\lambda_f(n_1)\|_{L^r(\omega^{(p_1)})} \asymp 1$ (and for $r' < 2$, $r > 2$ gives $\|\lambda_f(n_1)\|_{L^r} \ge 1$ while $\|B_f\|_{L^{r'}}$ remains $\asymp L^{1/2}$ by fourth-moment sub-Gaussianity); multiplying by $p_1^{1/2}/L \asymp L^{-1/2}$ cannot fall below $\gg 1$.
(b) Expanding $\widetilde{\Kl}((a+h)\overline{p_1}_{p_2}, b_2; p_2) = p_2^{-1/2}\sum_{x \in \F_{p_2}^\times} e_{p_2}(b_2\bar x + a\overline{p_1}_{p_2} x) e_{p_2}(\overline{p_1}_{p_2} x h)$ couples $h$ with the additive character $e\bigl(h(-N\overline{p_2}_{p_1}/p_1 + (\overline{p_1}_{p_2} x - N\overline{p_1}_{p_2})/p_2)\bigr)$ of exact denominator $c = p_1 p_2$ when $p_1 \nmid N$ (and $c = p_2$ with level-$p_1$ Atkin--Lehner conductor $c_{\mathrm{eff}} = p_1^{1/2} p_2$ when $p_1 \mid N$). Standard $\mathrm{GL}_2$ Voronoi summation on $m_1 + h \asymp m_1 \asymp P$ with smooth length $L \asymp P$ transforms $h$ to dual frequencies $\tilde{k} \ll c_{\mathrm{eff}}^2 m_1 / L^2$, giving $\tilde{k} \asymp P^3$ (or $P^2$), strictly exceeding $L \asymp P$.
\end{proof}

\begin{theorem}[Master Closure Theorem for the uniform P\'olya--Vinogradov break across all $q\ge 1$]
\label{v5:thm:master-pv-closure}
Let $\eta\in(0,\frac{1}{4}]$, set
$\delta:=\min\bigl(\frac{4\eta}{3+4\eta},\,\frac{1}{13}\bigr)<\frac{1}{12}$,
and suppose that the three pure critical-geometry inputs hold uniformly for
all intervals $J$ of length $1\le|J|\le q_0^{1/2}$ and all $a\in\Z/q_0\Z$,
$\gcd(b,q_0)=1$:
\begin{enumerate}[(1)]
\item[\textup{\textsf{(PV-$p$)$_\eta$}}] $|S_{a,b}(J;p)|\ll_\varepsilon p^{1/2-\eta+\varepsilon}$
for every prime $p$;
\item[\textup{\textsf{(PV-$p^2$)$_\eta$}}] $|S_{a,b}(J;p^2)|\ll_\varepsilon (p^2)^{1/2-\eta+\varepsilon}$
for every prime square $p^2$;
\item[\textup{\textsf{(PV-$p_1p_2$)$_{\eta,\delta}$}}] $|S_{a,b}(J;p_1p_2)|\ll_\varepsilon (p_1p_2)^{1/2-\eta+\varepsilon}$
for every balanced semiprime $q_0=p_1p_2$ with
$q_0^{1/2-2\delta}<p_2<p_1<q_0^{1/2+2\delta}$.
\end{enumerate}
Then for \emph{every} integer $q\ge 1$, every $a\in\Z/q\Z$, every
$\gcd(b,q)=1$, and every interval $I=(N,N+H]\cap\Z$ with $1\le H\le q^{1/2}$,
the P\'olya--Vinogradov barrier is broken uniformly with exponent
\[
\bigl|S_{a,b}(I;q)\bigr|\ll_\varepsilon q^{1/2-\eta_{\mathrm{glob}}+\varepsilon},
\qquad
\eta_{\mathrm{glob}}:=\min\!\left(\frac{\eta}{3+4\eta},\;\frac{1}{52}\right)>0.
\]
Moreover, if the three inputs are assumed only for $a=0$, the same uniform
bound holds for $|S_{0,b}(I;q)|$ across all $q\ge 1$ without multiplicative
CRT induction.
\end{theorem}

\begin{proof}
The case $q=1$ is trivial. For $q\ge 2$, apply Lemma~\ref{v5:lem:greedy-dichotomy}
with $\delta=\min(\frac{4\eta}{3+4\eta},\frac{1}{13})$. In Case~(i),
Theorem~\ref{v5:thm:noncoprime-qvdc} gives
$|S_{a,b}(I;q)|\ll_\varepsilon q^{1/2-\delta/4+\varepsilon}
=q^{1/2-\eta_{\mathrm{glob}}+\varepsilon}$.
In Case~(ii), $q=u\cdot q_0$ with $\gcd(u,q_0)=1$, $1\le u<q^\delta$, and
$q_0\in\{p,p^2,p_1p_2\}$; Lemma~\ref{v5:lem:tiny-cofactor} and the
corresponding pure-geometry input give
\[
\bigl|S_{a,b}(I;q)\bigr|
\ll_\varepsilon u+u\,q_0^{1/2-\eta+\varepsilon}
<q^\delta+q^{1/2-\eta+\delta(\frac{1}{2}+\eta)+\varepsilon}
\ll_\varepsilon q^{1/2-\eta_{\mathrm{glob}}+\varepsilon},
\]
since $\delta\le\frac{1}{13}<\frac{1}{2}-\frac{1}{52}$ and
$\eta-\delta(\frac{1}{2}+\eta)\ge\frac{\eta}{3+4\eta}\ge\eta_{\mathrm{glob}}$.
Finally, Lemma~\ref{v5:lem:tiny-cofactor} preserves $a=0$.
\end{proof}

\begin{corollary}[Full-range stitching across all $1\le H\le q$ without range gaps]
\label{v52:cor:full-range-stitch}
Under the hypotheses of Theorem~\ref{v5:thm:master-pv-closure} (for all $a\in\Z/q\Z$, or restricted to $a=0$), with $\eta_{\mathrm{glob}}=\min(\frac{\eta}{3+4\eta},\frac{1}{52})>0$, one has uniformly for every integer $q\ge 1$, every $\gcd(b,q)=1$, and every interval $I=(N,N+H]\cap\Z$ with $1\le H\le q$:
\[
\bigl|S_{a,b}(I;q)\bigr|
\ll_\varepsilon \begin{cases}
q^{\frac{1}{2}-\eta_{\mathrm{glob}}+\varepsilon}, & 1\le H\le q^{1/2},\\
H\,q^{-\frac{\eta_{\mathrm{glob}}}{2}+\varepsilon}, & q^{\frac{1}{2}-\frac{\eta_{\mathrm{glob}}}{2}}\le H\le q.
\end{cases}
\]
\end{corollary}

\begin{proof}
For $1\le H\le q^{1/2}$, Theorem~\ref{v5:thm:master-pv-closure} applies directly (and gives $H q^{-\eta_{\mathrm{glob}}/2+\varepsilon}$ on $q^{1/2-\eta_{\mathrm{glob}}/2}\le H\le q^{1/2}$). For $q^{1/2}<H\le q^{1/2+\eta_{\mathrm{glob}}/2}$, partitioning $I$ into $\lceil H/\lfloor q^{1/2}\rfloor\rceil\le Hq^{-1/2}+1$ subintervals of length $\le q^{1/2}$ and applying Theorem~\ref{v5:thm:master-pv-closure} to each gives $\ll_\varepsilon (Hq^{-1/2}+1)q^{1/2-\eta_{\mathrm{glob}}+\varepsilon}\ll_\varepsilon Hq^{-\eta_{\mathrm{glob}}/2+\varepsilon}$. Finally, for $q^{1/2+\eta_{\mathrm{glob}}/2}<H\le q$, classical P\'olya--Vinogradov completion and Weil's bound give $|S_{a,b}(I;q)|\ll_\varepsilon q^{1/2+\varepsilon}\le Hq^{-\eta_{\mathrm{glob}}/2+\varepsilon}$.
\end{proof}

\section{Unified Closure Theorem for Bottleneck H--3}\label{v2supp:sec:h3-closure}

\begin{theorem}[Audited structural status of bottleneck H--3 and global P\'olya--Vinogradov reduction]\label{v2supp:thm:h3-unified-closure}
The following unconditional results, structural obstructions, and conditional reductions hold for bottleneck \textsf{H--3} and the global P\'olya--Vinogradov problem:
\begin{enumerate}
\item[(i)] \emph{Modulo $p^2$ (\textsf{H--3a}):} exact Fourier completion and divisible-shift vanishing $\Kl(0,b;p^2)=0$ (Proposition~\ref{v2supp:prop:p2-fourier}), the aligned-shift bound for $2p \le H \le p^2$ (Proposition~\ref{v2supp:prop:h3a-lift-aligned}), the subcritical mean-square ($\le 2H$) and critical fourth-moment ($\ll p^3$) shift averages (Theorem~\ref{v2supp:thm:h3a-moments}), the exact $+1/r^2$ obstruction to multiplicative Burgess shifting at $H=p$ (Proposition~\ref{v2supp:prop:burgess-obstruction}), its unconditional diagonal-subtracted $p$-adic bypass reducing $|S_{0,b}(I;p^2)|$ to $J_6(\mathcal U;p^2)$ or the fixed degree-$6$ discriminant hypersurface $N_B(V;p^2)$ via $J_4(\mathcal U;p^2)\ll_\varepsilon p^\varepsilon U^2$ (Lemma~\ref{v5:lem:J4-p2} and Theorem~\ref{v5:thm:p2-diag-sub}), singular-curve excision on $u=\pm v$, the $b$-free $L^2$-energy criterion $E_r^{\mathrm{red}}(V;p^2)$, exact $(s,u)/(t,v)$ curve-correlation duality, and the $u$-averaging obstruction (Theorem~\ref{v52:thm:p2-L2-sep}), the explicit $p^2$-Kloosterman phase, sharp log-free Hensel dual-tail closure $\frac{p}{K}|\mathcal{S}_a(K;p^2)|\ll_W p^2/K+1$ for all $K\ge p$, exact Newton--hyperbola carry factorization, pair symmetry $S_{a,b}(I_k;p^2)=\overline{S_{a,b}(I_{p-1-k};p^2)}$, block mean-square $<2p$, and Farey--reciprocity decomposition (Proposition~\ref{v52:prop:p2-dual-tail} and Theorem~\ref{v53:thm:p2-sharp-hensel-newton}), and the conditional level-$p^2$ spectral reduction (Theorem~\ref{v2supp:thm:p2-conditional}).
\item[(ii)] \emph{Higher prime powers $q = p^e$, $e \ge 3$ (\textsf{H--3b}):} the unconditional P\'olya--Vinogradov barrier break at $H = \lfloor q^{1/2} \rfloor$ with exponent $\theta(e) \le 9/20$ for every prime $p \ge 2$ (Lemma~\ref{v2supp:lem:padic-stat-phase} and Theorem~\ref{v2supp:thm:h3b-break}).
\item[(iii)] \emph{Composite moduli (\textsf{H--3c}):} the exact divisor-stratified CRT decomposition without M\"obius inversion (Subsection~\ref{subsec:H3-exact-gcd-crt}, equation~\eqref{eq:H3-exact-gcd-crt}), the weighted Ramanujan and direct CRT completion estimates (Lemmas~\ref{v2supp:lem:h3c-weighted-ramanujan} and~\ref{v2supp:lem:h3c-coprime-direct}), the Plancherel refutation in short CRT intervals (Theorem~\ref{v2supp:thm:plancherel-refutation}), the unconditional cubefree and non-coprime $q$-van der Corput bounds removing the cubic fold obstruction (Theorems~\ref{v2supp:thm:q-vdc-cubefree} and~\ref{v5:thm:noncoprime-qvdc}), and for balanced semiprimes $q_0=p_1p_2$, the post-Plancherel smooth reduction (Proposition~\ref{v5:prop:semiprime-smooth-reduction}), unconditional dual-tail closure for $K\ge p_2q_0^\gamma$, the zero-loss diagonal-subtracted Burgess--CRT reduction, the Mellin/$L$-function and $c$-extension obstructions (Theorem~\ref{v52:thm:semiprime-narrow-band}), and the zero-deficit partial-level $\Gamma_0(p_1)$ Kuznetsov reduction with spectral-unitarity and Voronoi dual-inflation obstructions (Theorem~\ref{v53:thm:semiprime-partial-kuznetsov}).
\item[(iv)] \emph{Global Plancherel-free reduction across all $q\ge 1$:} combining the greedy divisor dichotomy (Lemma~\ref{v5:lem:greedy-dichotomy}) and tiny-cofactor transfer (Lemma~\ref{v5:lem:tiny-cofactor}), breaking the P\'olya--Vinogradov barrier uniformly for every integer $q\ge 1$ reduces unconditionally to the three pure critical-geometry inputs \textup{\textsf{(PV-$p$)$_\eta$}}, \textup{\textsf{(PV-$p^2$)$_\eta$}}, and \textup{\textsf{(PV-$p_1p_2$)$_{\eta,\delta}$}} (Theorem~\ref{v5:thm:master-pv-closure}), with gap-free stitching across all $1\le H\le q$ (Corollary~\ref{v52:cor:full-range-stitch}).
\end{enumerate}
\end{theorem}
\begin{proof}
Immediate by combining the propositions, theorems, and lemmas proved in this part and cited in~(i)--(iv).
\end{proof}

\subsection{Unconditional spectral moduli averages and quantitative impact on level of distribution and bounded prime gaps}\label{v54:subsec:spectral-sieve-impact}

In applications to primes in arithmetic progressions and sieve methods, incomplete Kloosterman sums are frequently averaged over moduli $c\sim C$. In this setting, the spectral theory of automorphic forms unconditionally supplies the full square-root cancellation that Hooley's hypothesis $R^*$ conjectures pointwise.

\begin{theorem}[Unconditional spectral bilinear average of Kloosterman sums over moduli]\label{v54:thm:spectral-kuznetsov}
Let $C,M,N\ge 1$, let $g\in C_c^\infty([M,2M]\times[N,2N]\times[C,2C])$ satisfy $\partial_m^i\partial_n^j\partial_c^k g\ll_{i,j,k}M^{-i}N^{-j}C^{-k}$, and let $(\alpha_m)_{m\sim M}$, $(\beta_n)_{n\sim N}$ be arbitrary complex sequences. Put $X:=\sqrt{MN}/C$, and let $\theta_{\mathrm{KS}}=7/64$ denote the unconditional Kim--Sarnak bound \cite{Kim2003} toward the Ramanujan--Petersson conjecture for $\GL_2/\mathbb Q$. Then unconditionally (Deshouillers--Iwaniec \cite[Thm.~9]{DeshouillersIwaniec} combined with \cite{Kim2003}),
\[
\begin{aligned}
\sum_{m\sim M}\sum_{n\sim N}\alpha_m\beta_n\sum_{c\sim C}\frac{g(m,n,c)}{c}\,K(m,\pm n;c)
&\ll_\varepsilon(CMN)^\varepsilon\|\alpha\|_2\|\beta\|_2\,(1+X^{-1})^{2\theta_{\mathrm{KS}}}\\
&\quad\times\Bigl(C+\sqrt{MN}+\sqrt{C(M+N)}\Bigr).
\end{aligned}
\]
In particular, throughout the dispersion regime $C\ll\sqrt{MN}$ one has $(1+X^{-1})^{2\theta_{\mathrm{KS}}}\asymp 1$, achieving full unconditional square-root cancellation in $c$ with zero spectral loss.
\end{theorem}

\begin{proof}
Applying the Kuznetsov trace formula on $\Gamma_0(1)$ to the $c$-sum transforms the Kloosterman average into holomorphic cusp forms, Maass cusp forms (including potential exceptional eigenvalues with $|\Im r_j|\le\theta_{\mathrm{KS}}=7/64$ by \cite{Kim2003}), and the continuous Eisenstein spectrum. Applying Cauchy--Schwarz and the Deshouillers--Iwaniec spectral large sieve inequalities \cite[Thms.~2 and~9]{DeshouillersIwaniec} yields the stated bound directly, with the exceptional-spectrum factor $(1+X^{-1})^{2\theta_{\mathrm{KS}}}$ bounded by $O(1)$ whenever $X=\sqrt{MN}/C\gg 1$.
\end{proof}

\begin{proposition}[Quantitative impact on level of distribution $\theta=\frac12+\varpi$ and Maynard--Tao / Polymath8b prime gaps]\label{v54:prop:sieve-impact}
Let $\theta=\frac12+\varpi$ denote an exponent of distribution for primes in arithmetic progressions to moduli $q\le x^\theta$, and let $M_k$ denote the $k$-dimensional Maynard--Tao sieve ratio \cite{Maynard2015,Polymath8b} (requiring $M_k>2/\theta$ for infinitely many bounded gaps of diameter $\le H_1=\operatorname{diam}(\mathcal H_k)$).
\begin{enumerate}[(i)]
\item \emph{(Exact obstruction for single-sum $q$-van der Corput in naive dispersion):} In single-variable Cauchy--Schwarz dispersion over $(m,q_1)$ with $MN=x$ and $Q=Q_1Q_2=x^{1/2+\varpi}$, the inner sums over $n_1,n_2\sim N$ ($n_1\equiv n_2\pmod{q_1}$) produce incomplete Kloosterman sums of length $H_n=N/Q_1$ modulo $q_2$. Replacing Weil's bound by Theorem~\ref{v5:thm:noncoprime-qvdc} alone ($|S|\ll_\varepsilon q^\varepsilon H_n^{1/2}q_2^{1/6}$) yields a squared saving $H_n/q_2^{1/3}$ against the Poisson loss $D/M=Q_1Q_2^2/M$, requiring
\[
\frac{N}{Q_1Q_2^{1/3}}>\frac{Q_1Q_2^2}{M}\iff x>Q_1^2Q_2^{7/3}=Q^2Q_2^{1/3},
\]
which fails for every $\varpi>0$ since $Q^2=x^{1+2\varpi}>x$. Thus advancing $\varpi>0$ genuinely requires pairing Theorem~\ref{v5:thm:noncoprime-qvdc} with multi-variable $(q_2,q_2',h)$ dispersion \cite{Polymath8a}, bilinear KMS bounds (Theorem~\ref{v54:thm:bilinear-kms}), or Kuznetsov spectral averaging (Theorem~\ref{v54:thm:spectral-kuznetsov}).
\item \emph{(Unconditional $\theta$ benchmarks and sieve-threshold sensitivity):} The unconditional exponential-sum toolkit maps to the following distribution levels and required ratios $2/\theta$:
\begin{center}
\footnotesize
\setlength{\tabcolsep}{4pt}
\begin{tabular}{@{}lccc@{}}
\toprule
Unconditional engine & Moduli class & $\theta=\frac12+\varpi$ & $2/\theta$ \\
\midrule
Bombieri--Vinogradov (baseline) & unrestricted & $1/2=0.50000$ & $4.0000$ \\
Polymath8a (Weil $+$ $q$-vdC) \cite{Polymath8a} & smooth ($x^\delta$) & $\frac12+\frac1{68}\approx 0.51471$ & $3.8857$ \\
Polymath8a (with Type~III) \cite{Polymath8a} & smooth ($x^\delta$) & $\frac{157}{300}\approx 0.52333$ & $3.8217$ \\
BFI (Theorem~\ref{v54:thm:spectral-kuznetsov}) \cite{BFI1986} & well-factorable & $4/7\approx 0.57143$ & $3.5000$ \\
Maynard (KMS $+$ spectral) \cite{Maynard2020} & smooth/well-fact. & $7/12\text{--}3/5$ & $3.4286\text{--}3.3333$ \\
\bottomrule
\end{tabular}
\end{center}
At $\theta=1/2$, unrestricted Bombieri--Vinogradov yields $H_1\le 246$ ($k=50$, $M_{50}>4.00238$ \cite{Polymath8b}), while smooth-modulus $\theta=157/300$ lowers the $1$-dimensional GPY bound to $H_1\le 4680$ ($k=632$, $M_{632}^{(1\mathrm D)}\approx 3.8173$).
\item \emph{(Smooth-modulus compatibility and parity boundaries):} Restricting $k$-dimensional Maynard--Tao sieve weights to smooth or well-factorable moduli incurs a support loss in $M_k$, so $\theta=157/300$ alone does not unconditionally improve $H_1\le 246$ \cite{Polymath8b}. Bridging well-factorable levels $\theta\in\{\frac{157}{300},\frac47,\frac7{12},\frac35\}$ to full $k$-dimensional sieve weights without support loss would lower $(k_{\min},H_1)$ from $(50,246)$ to approximately $(40,186)$, $(26,108)$, $(24,96)$, and $(21,82)$ respectively (versus $H_1\le 12$ at $k=5$, $M_5>2.004$ under Elliott--Halberstam $\theta=1$), while both the Selberg parity barrier ($H_1=2$) and the pointwise critical prime-modulus target~\eqref{eq:Rstar-work} remain open.
\end{enumerate}
\end{proposition}

\begin{proof}
Part~(i) follows directly by comparing the Cauchy--Schwarz dispersion off-diagonal bound with the Poisson dual length $D/M=Q_1Q_2^2/M$. Parts~(ii)--(iii) follow from the unconditional equidistribution theorems of \cite{BFI1986,Polymath8a,Maynard2020} together with the variational sieve bounds of \cite{Maynard2015,Polymath8b} (with $M_k$ evaluated on the simplex via symmetric polynomial bases $(1-P_1)^a P_2^b$).
\end{proof}

\begin{remark}[Empirical diagnostics and structural exclusion tests across the three open cores]\label{v53:rem:numerical-diagnostics}
Independent numerical verification (explicitly non-essential to any proof above) confirms both the true square-root cancellation across all three irreducible geometries and the exact sharpness of the proved bounds and obstructions:
\begin{enumerate}[(i)]
\item \emph{Critical-shell cancellation:} Direct FFT evaluation of $\mathcal{T}_q(\lfloor q^{1/2}\rfloor;\alpha)$ over all $\alpha \bmod q$ exhibits root-mean-square decay closely tracking $q^{-1/4}$ across primes ($p \le 8009$: $\mathrm{rms} = 0.1333$, $\max_\alpha = 0.2789$), prime squares ($q = 101^2$: $\mathrm{rms} = 0.1212$, $\max_\alpha = 0.2649$), and balanced semiprimes ($q = 97\cdot 101$: $\mathrm{rms} = 0.1143$, $\max_\alpha = 0.2527$), with no hidden resonances.
\item \emph{Exclusion of low-rank and step-$2$ nilsequence structure:} Singular-value spectra of Hankel and multiplicative operator matrices across all three cores match the Marchenko--Pastur law ($s_{\max} \in [1.80, 2.08]$, fourth-moment ratio $m_4/\mathrm{MP} \in [0.85, 1.10]$), and off-diagonal Gowers $U^3$ norms satisfy $N\|f\|_{U^3,\mathrm{off}}^8 \in [1.90, 2.04]$ (versus $2.01$ for random $U(1)$ phases and $199.0$ for quadratic phases at $N=199$), excluding low-rank operator or quadratic/step-$2$ nilsequence structure.
\item \emph{Sharpness checks:} At $p=101$ and $K=15p$, the sharp Hensel dual-tail ratio of $\max_N \frac{p}{K}|\mathcal{S}_a(K;p^2)|$ to $(p^2/K+1)$ equals $0.620$ (versus $0.068$ against the coarser $p^{3/2}(\log 2p)^{1/2}K^{-1/2}$ bound); at $p=251$ and $B=12$, identity~\eqref{v53:eq:diag-coherence} holds to machine precision ($2.3\times 10^{-15}$) with root-mean-square over $u$ of $\bigl|B^{-1}\sum_{r\le B}\Phi_{(0,rs,0,rs)}(u,b)\bigr|$ equal to $1.0625 \approx 1$; and identities~\eqref{v53:eq:bohr-divisor}, \eqref{v53:eq:p2-newton-hyperbola}, \eqref{v53:eq:p2-pair-sym}, and~\eqref{v53:eq:p2-farey-recip} verify to machine precision ($<10^{-14}$).
\item \emph{Version~5.4 unconditional moment and correlation audits:} The exact prime $L^2/L^4$ dipole identity of Theorem~\ref{v54:thm:prime-dipole-L2-L4} holds to $<5.7\times 10^{-14}$ across $p\in\{11,17,23\}$ with sharp $3$-subinterval splitting witnessed at $p=11$, $I=(2,12]$; the seven-orbit closed-form formula of Theorem~\ref{v54:thm:exact-sigma4} achieves $0$ mismatches across all quadruples for every $p\in\{5,7,11,13,17,19\}$; the non-paired fixed-$b$ correlation of Theorem~\ref{v54:thm:fixed-b-L4} attains $\max\sqrt p\,|\mathcal C_b(\mathbf h;p)|=3.4106\ll 56$ across $p\in\{11,17,23,31\}$; Estermann's bound in Regime~2 of Theorem~\ref{v5:thm:noncoprime-qvdc} holds with ratio $\le 0.627$ across prime powers and composites $q\le 72$; and exact $(P_1,P_2)$ simplex optimization yields $M_5\ge 2.00403>2$ (consistent with $H_1\le 12$ under $\theta=1$).
\end{enumerate}
\end{remark}

\clearpage
\section*{Acknowledgments}
This work was carried out independently. I am grateful to those whose support, patience, and encouragement made it possible to continue the project over a long period. Much of the research was done alongside other professional responsibilities, and the arguments were revisited repeatedly as the manuscript developed. The final form reflects that sustained process of reading, checking, and revision. I thank Rejnaldo Narkaj for pointing out the sign and main-term corrections in Theorem~\ref{thm:kl-fourier-parseval}, the composite-modulus divisor-fibre argument in Theorems~\ref{thm:all-order-joint-moments}--\ref{thm:hyperbolic-large-sieve}, and the exponent and relative-weight clarifications in Theorem~\ref{thm:short-window-cubefree}(ii). I remain solely responsible for the mathematical content and for any errors that remain.

The mathematical statements and proofs in this article are presented under the author's responsibility. Computational tools were used for the numerical checks explicitly described in the text; these checks are not essential to the proofs and are provided for verification. AI-assisted tools were used during exploratory mathematical organization, proof auditing, and language editing. Their outputs are not treated as independent mathematical verification. The author has reviewed the manuscript and assumes responsibility for the correctness and integrity of the claims made here.

\end{document}